\ifdefined\CompanionLabels\else
\documentclass[11pt]{article}
\fi
\usepackage[letterpaper,margin=1in]{geometry}
\usepackage{amsmath,amssymb,amsthm,mathtools,bm}
\usepackage{microtype,booktabs,longtable,array,enumitem}
\usepackage{tocloft}
\usepackage[round,authoryear]{natbib}
\makeatletter
\def\bib@undated{nd}
\AddToHook{cmd/NAT@parse/after}{%
  \ifx\NAT@date\bib@undated\def\NAT@date{n.d.}\fi}
\makeatother
\usepackage{xcolor}
\usepackage{pgfplots}
\pgfplotsset{compat=1.18}
\usepgfplotslibrary{groupplots}
\usepackage[colorlinks=true,allcolors=black,citecolor=blue,pagebackref]{hyperref}
\renewcommand*{\backrefalt}[4]{%
  \ifcase#1\relax
  \or {\footnotesize (Cited on page~#2.)}%
  \else {\footnotesize (Cited on pages~#2.)}%
  \fi}
\hypersetup{bookmarksdepth=3,pdftitle={Separation-Dependent Minimax Rates for Finite Location–Scale Gaussian Mixtures},pdfsubject={Inverse inequalities, heat-equation geometry, and statistical rates for Gaussian mixtures}}
\numberwithin{equation}{section}
\newtheorem{theorem}{Theorem}[section]
\newtheorem{lemma}[theorem]{Lemma}
\newtheorem{proposition}[theorem]{Proposition}
\newtheorem{corollary}[theorem]{Corollary}
\theoremstyle{definition}\newtheorem{definition}[theorem]{Definition}
\newtheorem{assumption}{Assumption}[section]
\newtheorem{example}[theorem]{Example}
\theoremstyle{remark}\newtheorem{remark}[theorem]{Remark}
\newtheorem*{unnumberedremark}{Remark}
\newcommand{\appendixcontents}{%
  \begingroup
  \hypersetup{linktoc=all}%
  \let\linkedref\ref
  \def\ref{\linkedref*}%
  \ifdefined\CompanionLabels\else
    \fontsize{10}{11.7}\selectfont
    \setlength{\cftbeforesecskip}{5pt}%
  \fi
  \tableofcontents
  \endgroup}
\newenvironment{proofbody}
  {\par\pushQED{\qed}\normalfont\noindent\ignorespaces}
  {\popQED\par}

\newcommand{\R}{\mathbb R}

\newcommand{\E}{\mathbb E}

\newcommand{\cD}{\mathcal D}
\newcommand{\supp}{\operatorname{supp}}
\newcommand{\Lip}{\operatorname{Lip}}
\newcommand{\TV}{\operatorname{TV}}
\newcommand{\KL}{\operatorname{KL}}

\newcommand{\diag}{\operatorname{diag}}
\newcommand{\rank}{\operatorname{rank}}

\newcommand{\dd}{\,\mathrm d}
\newcommand{\1}{\mathbf 1}

\newcommand{\ph}{\varphi}
\newcommand{\dout}{\Delta_{\mathrm{out}}}

\newcommand{\Mom}{\mathsf M}
\newcommand{\poly}{\mathsf P}
\newcommand{\T}{\mathsf T}

\newcommand{\bigO}{O}
\setlist[enumerate]{leftmargin=*,itemsep=3pt}
\ifdefined\CompanionLabels
  \CompanionLabels
\fi
\ifdefined\SupplementOnly
  \hypersetup{pdftitle={Supplement to Separation-Dependent Minimax Rates for Finite Location–Scale Gaussian Mixtures}}
  \title{Supplement to \emph{Separation-Dependent Minimax Rates for\\Finite Location--Scale Gaussian Mixtures}}
\else
\title{Separation-Dependent Minimax Rates for\\Finite Location--Scale Gaussian Mixtures}
\fi
\author{%
  \begin{tabular}{@{}cccc@{}}
    Huy Nguyen & Dung Le & Alessandro Rinaldo & Nhat Ho
  \end{tabular}%
}
\date{\today}
\hypersetup{pdfauthor={Huy Nguyen, Dung Le, Alessandro Rinaldo, Nhat Ho}}
\makeatletter
\renewcommand{\@maketitle}{%
  \begin{center}
    {\LARGE\@title\par}
    \vspace*{.2in}
    {\large\@author\par}
    \vspace*{.2in}
    \begin{tabular}{c}
      Department of Statistics and Data Science\\
      The University of Texas at Austin
    \end{tabular}\par
    \vspace*{.2in}
    \@date
  \end{center}%
}
\makeatother
\begin{document}
\addtocontents{toc}{\protect\setcounter{tocdepth}{-1}}
\maketitle
\ifdefined\SupplementOnly
\appendix
\addtocontents{toc}{\protect\setcounter{tocdepth}{10}}
\setcounter{section}{5}
\noindent
Appendices~\ref{sec:toolkit}--\ref{sec:geometrytools} establish
the analytic and moment inequalities used in the proofs in
Appendices~\ref{sec:sharedproofs}--\ref{sec:statproofs} of the article.
Appendix~\ref{app:arbitrarygroups} extends the multi-cluster bounds
to clusters with arbitrary internal gaps.
\begingroup
\small
\appendixcontents
\endgroup
\else
\vspace{.1in}
\begin{abstract}
We study how component separation affects parameter estimation
in finite multivariate Gaussian mixtures with unknown means and
covariances. We measure separation by the Euclidean distance
between means plus the square root of the Frobenius distance
between covariances. Using the Gaussian heat equation, we derive
inverse inequalities that bound the $1$-Wasserstein errors of the
joint mixing measure and its marginals in terms of the $L^2$
error of the density.
When the number of components is known, we first consider
well-separated clusters with prescribed sizes and comparable
within-cluster gaps. The separation exponent for a shared
covariance depends only on the smallest cluster size, whereas
that for the mean distribution also depends on the largest.
For arbitrary component configurations, allowing covariances
to differ raises the separation threshold above which the
minimax risks improve on their worst-case rates. Beyond this
threshold, the covariance marginal risk involves one fewer
inverse power of separation than the joint or mean marginal
risk. On compact parameter classes with weights bounded away
from zero, a minimum-distance moment estimator attains these
rates without knowing the separation.
When the number of components is unknown and the mixture is
overfitted, the separation exponents in the upper bounds depend
on the number of fitted components allowed within each cluster
for a shared covariance and near each true component for
unshared covariances. With unrestricted allocation, the exponent
of inverse separation is twice as large for the covariance
marginal as for the mean marginal.
\end{abstract}

\section{Introduction}\label{sec:intro}

Mixture models are widely used both to estimate the distribution
of a heterogeneous population and to identify groups within it
\citep{lindsay1995,mclachlan2000}. Suppose that $X_1,\ldots,X_n$ are independent
observations in $\R^p$ with common density
\[
 p_{F_0}(x)=\int_\Theta f(x\mid\theta)\,dF_0(\theta),
 \qquad x\in\R^p,
\]
where $f(\cdot\mid\theta)$ is a density on $\R^p$ for each $\theta$
in the parameter space $\Theta$, and the \emph{mixing measure} $F_0$
is a probability measure on $\Theta$. Much of the appeal of this
model for density estimation lies in the variety of shapes that
$p_{F_0}$ can take even for simple choices of $f$. A mixture of
two Gaussian densities, for instance, can be skewed or bimodal.
The same representation gives a natural basis for clustering.
To generate each observation, we first draw $\theta$ from $F_0$
and then sample from $f(\cdot\mid\theta)$. When $F_0$ is discrete,
the unobserved values of $\theta$ partition the sample into groups,
one for each atom selected at least once.

In this paper we study finite Gaussian location--scale mixtures,
in which each atom $\theta=(\mu,\Sigma)$ of $F_0$ specifies the
mean vector and covariance matrix of a group. Writing $\delta_z$
for the point mass at $z$ and
$\ph_p(\cdot\,;\mu,\Sigma)$ for the density of $N(\mu,\Sigma)$,
we have
\[
 F_0=\sum_{i=1}^{k_0} w_i\delta_{(\mu_i,\Sigma_i)},
 \qquad
 p_{F_0}(x)=\sum_{i=1}^{k_0} w_i\ph_p(x;\mu_i,\Sigma_i),
\]
where the $k_0$ pairs $(\mu_i,\Sigma_i)$ are distinct and the group
proportions $w_i>0$ sum to one. The weights, means and covariances
are unknown. We take $p$ and $k_0$ to be fixed and
assume that the means are bounded and the covariance eigenvalues
lie in a fixed compact subinterval of $(0,\infty)$.

For finite Gaussian mixtures, the population density $p_{F_0}$
determines the mixing measure $F_0$ uniquely
\citep{teicher1963,yakowitz1968}. Moreover, $p_{F_0}$ can be
estimated in $L^2$ at the parametric rate $n^{-1/2}$ even when
the components are arbitrarily close (Corollary~\ref{cor:densityLtwo}).
A small error in estimating the density can nevertheless conceal
a much larger error in estimating the parameters of the individual
groups. To quantify this loss of accuracy, we study the rates for
estimating $F_0$ and its two marginals in $1$-Wasserstein distance.
For the marginals, $W_1$ uses Euclidean distance between
means and Frobenius distance between covariance matrices.
For the joint measure, $W_1^{\rm par}$ uses the sum of these costs.

The difficulty in recovering $F_0$ is already apparent when all
components share a covariance matrix. If the covariance is known,
estimating the distribution of the means $G_0=\sum_i w_i\delta_{\mu_i}$
amounts to a deconvolution problem with known Gaussian noise
\citep{wu2020,doss2023}. If it is unknown, we must also disentangle
the variation within groups from the variation between their means.
Consider, for instance, the univariate mixture
\[
 P_t=\tfrac12 N(-t,1-t^2)+\tfrac12 N(t,1-t^2),\qquad 0<t<1.
\]
The variance within each group is $1-t^2$ and the variance of the
group means is $t^2$. Their sum is one for every separation $2t$.
By symmetry, the first three moments of $P_t$ therefore agree
with those of $N(0,1)$. The fourth
moment is $3-2t^4$. For $0<t<1/2$, doubling the separation changes
the distribution of the means by $t$ in $W_1$ and the common
variance by $3t^2$. Yet a comparison of $P_t$ and $P_{2t}$ with
$N(0,1)$ (Example~\ref{ex:heatcancel}) shows that their Hellinger
distance $h(P_t,P_{2t})$ is of order $t^4$ as $t\downarrow0$.
Since the squared Hellinger distance for $n$ independent observations is at most
$n h^2(P_t,P_{2t})$, no test can reliably distinguish these
two mixtures when $nt^8\to0$.

For two components on the line with an unknown common variance,
\citet{wu2020} obtained the minimax rate $n^{-1/8}$ for estimating
$G_0$ in $W_1$. At each fixed mixture with distinct means, the
parametric rate $n^{-1/2}$ is attainable
(Theorem~\ref{thm:statsharedglobal}). The minimax rate describes
the worst case over all separations, whereas the constant in the
parametric rate can grow as the means approach one another.
Neither rate tells us how accurately we can estimate $G_0$ when
the separation decreases with the sample size.

The goal of this paper is to characterize separation-dependent
rates of parameter estimation for multivariate Gaussian
location--scale mixtures. We consider both \emph{shared covariance}
($\Sigma_i=\Sigma_0$ for all $i$) and \emph{unshared covariance}
(the $\Sigma_i$ may differ). We allow at most $k$ components in
the fit and study the \emph{exact-specified setting} ($k=k_0$) and the
\emph{over-specified setting} ($k>k_0$). We give bounds that allow arbitrarily
small weights and sharper bounds when the true weights are bounded
away from zero.

\begin{center}
\setlength{\fboxsep}{8pt}
\fbox{\parbox{\dimexpr\linewidth-2\fboxsep-2\fboxrule\relax}{%
\textbf{Research question.} What are the effects of component
separation on the rates for estimating parameters in finite
location--scale Gaussian mixtures?}}
\end{center}

\subsection{Main results}\label{subsec:intromain}

Consider estimating the two-component mixture $P_t$ by a single
standard Gaussian. Writing $\Delta=2t$ for the gap between the
means, we obtain
\[
 W_1\bigl(\delta_0,\tfrac12\delta_{-t}+\tfrac12\delta_t\bigr)
       =\frac{\Delta}{2},
 \qquad
 |1-(1-t^2)|=\frac{\Delta^2}{4}.
\]
The errors in estimating the mean distribution and the common
variance both vanish as the means merge, although the fit assigns
all its mass to their midpoint. To recover the distribution of
the means on the scale of their separation, we would like the
first error to be $o(\Delta)$. To detect the accompanying change
in variance, we would like the second to be $o(\Delta^2)$.
The comparison of $P_t$ and $P_{2t}$ rules out either guarantee
uniformly over these two mixtures when $n\Delta^8\to0$.
Does $n\Delta^8\to\infty$ suffice? With more components, how
does the answer depend on which of them approach one another?

Since we can estimate the density in $L^2$ at rate $n^{-1/2}$
throughout the model, the main difficulty is to quantify how
far a fitted mixing measure $F$ can be from $F_0$ when their
densities are close. We address this question by deriving
\emph{inverse inequalities}. These bound the errors in the
mixing measure and its marginals in terms of the Hellinger or
$L^2$ distance $d(p_F,p_{F_0})$. Write $G_F,V_F$ for the mean
and covariance marginals of $F$, and $G_0,V_0$ for those of $F_0$.

In $P_t$, moving the means by $t$ offsets a variance change
of $t^2$ in the second moment. This motivates the heat distance $\rho$ and the capped
minimum separation $\Delta$ of the true components,
\[
 \rho\bigl((\mu,\Sigma),(\mu',\Sigma')\bigr)
 =\|\mu-\mu'\|_2+\|\Sigma-\Sigma'\|_F^{1/2},
 \qquad
 \Delta=1\wedge\min_{i<j}\rho\bigl((\mu_i,\Sigma_i),(\mu_j,\Sigma_j)\bigr),
\]
where $a\wedge b=\min\{a,b\}$. Under sharing, $\Delta$ is the
minimum Euclidean gap between true means, capped at one. The
Wasserstein costs remain unchanged.

We take $k_0\ge2$ and impose the parameter bounds in
Assumption~\ref{ass:parameters}.
Unless otherwise stated, $w_i\ge w_*>0$ for every true component.
The constants below are independent of $n$ and $\Delta$.

In the \emph{multi-cluster regime}, the true components form $L$
clusters of sizes $s_1,\ldots,s_L$, with the distance between
components in different clusters bounded below by a fixed
$D_0>0$ (Definition~\ref{def:multicluster}). The allocation of fitted atoms
is a separate assumption.
In the \emph{unstructured regime}, we allow arbitrary arrangements
of the true components and all allocations of at most $k$ fitted
atoms.

\paragraph{The exact-specified setting.}
We first study an unknown common covariance when $k=k_0$
(Section~\ref{sec:shared}). Compare the two pairs of means in
Figure~\ref{fig:introgeometry}(b) with the triple and the
singleton in~(c). In~(b), we can decrease the common variance
and still preserve the second moment of each pair by moving its
means farther apart. In~(c), a single Gaussian fitted to the
isolated component admits no such adjustment. It provides
information about the variance even as the other three means merge.

More generally, fix $A,a_*>0$ and suppose that each cluster
$\ell$ contains $s_\ell$ true and $s_\ell$ fitted means.
Both sets lie within $A\Delta$ of the same center, with gaps
at least $a_*\Delta$ within either set. Assume that the fitted
weights are bounded away from zero and that the fitted covariance
$\Sigma$ satisfies $\|\Sigma-\Sigma_0\|_F\le A\Delta^2$.
Let $s_-=\min_\ell s_\ell$ and
$s_+=\max_\ell s_\ell$. For $s_+\ge2$ and sufficiently small $\Delta$,
Theorem~\ref{thm:sharedmulti} gives
\[
 d(p_F,p_{F_0})\ge c\left\{
 \Delta^{\max\{2s_+-2,\,2s_--1\}}W_1(G_F,G_0)
 +\Delta^{2s_--2}\|\Sigma-\Sigma_0\|_F\right\},
\]
for some $c>0$. The smallest cluster determines the power for
covariance recovery. For the mean distribution, the power is $2s_+-2$ if the sizes differ
and $2s_+-1$ if they are all equal. Thus, passing from~(b) to~(c)
removes the factor $\Delta^{-2}$ from the variance bound but
increases the mean bound by a factor of $\Delta^{-1}$.

\begin{figure}[!htbp]
\centering
\small
\newcommand{\meanlocations}[1]{%
 \begin{tikzpicture}[x=8pt,y=1pt,baseline=-0.48ex]
 \draw[line width=.4pt,black!55] (-0.6,0)--(17.6,0);
 \foreach \xx in {#1} \fill (\xx,0) circle[radius=2.1pt];
 \end{tikzpicture}}
\setlength{\tabcolsep}{3pt}
\renewcommand{\arraystretch}{1.45}
\begin{tabular*}{\linewidth}{@{\extracolsep{\fill}}llccc@{}}
\toprule
 & True means & Locations at $\Delta=1/16$ &
 $W_1(\widehat G_n,G_0)$ & $|\widehat\Sigma_n-\Sigma_0|$\\
\midrule
(a)& $\{0,\Delta,2\Delta,3\Delta\}$ & \meanlocations{0,1,2,3}
   & $n^{-1/2}\Delta^{-7}$ & $n^{-1/2}\Delta^{-6}$\\
(b)& $\{0,\Delta,1,1+\Delta\}$ & \meanlocations{0,1,16,17}
   & $n^{-1/2}\Delta^{-3}$ & $n^{-1/2}\Delta^{-2}$\\
(c)& $\{0,\Delta,2\Delta,1\}$ & \meanlocations{0,1,2,16}
   & $n^{-1/2}\Delta^{-4}$ & $n^{-1/2}$\\
(d)& $\{0,\Delta,\sqrt{\Delta},1\}$ & \meanlocations{0,1,4,16}
   & \textemdash & \textemdash\\
\bottomrule
\end{tabular*}
\caption{Four equally weighted components on the line with an unknown
common variance and the same minimum gap $\Delta$, $0<\Delta<1/4$.
The last two columns give bounds in probability for the estimated
mean distribution $\widehat G_n$ and variance $\widehat\Sigma_n$
under the allocation and normalization conditions of
Theorem~\ref{thm:sharedmulti} and a density error of order $n^{-1/2}$
in probability. In~(d) the three merging
means have no common scale.}
\label{fig:introgeometry}
\end{figure}

The budget $k=k_0$ alone does not ensure the required allocation. In~(c), for
example, a fit with four atoms could assign two to each cluster.
There is a further difficulty in Figure~\ref{fig:introgeometry}(d).
The first three means must belong to the same cluster as
$\Delta\to0$, yet their diameter $\sqrt{\Delta}$ can be arbitrarily
large relative to their smallest gap. Theorem~\ref{thm:sharedglobal}
covers both situations. For every fit with at most $k_0$ atoms,
even with arbitrarily small fitted weights, it gives
\[
 d(p_F,p_{F_0})\ge c\left\{
 \Delta^{2k_0-1}W_1(G_F,G_0)
 +\Delta^{2k_0-2}\|\Sigma-\Sigma_0\|_F\right\}.
\]
These are the powers obtained when all $k_0$ means form a single
cluster, as in~(a). For $P_t$ and $P_{2t}$ the two terms on the
right are both of order $t^4$, the order of the Hellinger
distance. Hence even for two components neither power can be
reduced uniformly.

Section~\ref{sec:free} allows the covariance matrices to vary
across components. To compare the two covariance models, consider
a single cluster of $k_0$ components. In both mixtures, measure
the mean and covariance displacements from a common center in
units of $\Delta$ and $\Delta^2$, respectively. Assume that the
resulting parameter pairs are bounded and separated in heat
distance within each mixture, with weights bounded away from zero
(Definition~\ref{def:cluster}). Match the components by the
permutation in \eqref{eq:coordinatelosses}. Write $L_w,L_\mu,L_\Sigma$
for the sums of the absolute weight errors, Euclidean mean errors
and Frobenius covariance errors in the original units, counting
a shared covariance only once. Our bounds take the form
\begin{equation}\label{eq:master-intro}
 d(p_F,p_{F_0})\ge c\{\Delta^R L_w+\Delta^{R-1}L_\mu+\Delta^{R-2}L_\Sigma\},
\end{equation}
where $R=2k_0$ under sharing and $R=4k_0-2$ without sharing
(Remarks~\ref{rem:sharedcluster} and~\ref{rem:freecluster}).
The successive powers of $\Delta$ arise because converting
normalized errors back to the original units multiplies mean
errors by $\Delta$ and covariance errors by $\Delta^2$.

With unshared covariances, a perturbation in one cluster can leave
every other cluster unchanged. Accordingly,
Theorem~\ref{thm:freemulti} gives \eqref{eq:master-intro} for
each normalized cluster of size $s_\ell\ge2$ with $R=4s_\ell-2$.
Here we match the $s_\ell$ true and $s_\ell$ fitted components
using their conditional weights. The errors in cluster
masses and in the parameters of singletons are bounded by a
constant times the density distance, independently of $\Delta$.

The uniform order $4k_0-2$ in the unshared model has a useful
interpretation in terms of sign changes
\citep{karlin1968,hummel1984,zhangzhang2026}. On the line, the
difference of two distinct mixture densities with at most
$k_0$ components each changes sign at most $4k_0-2$ times.
Consequently the two mixtures must differ in some moment through
degree $4k_0-2$ (Lemma~\ref{lem:zeros}).

Can the powers in \eqref{eq:master-intro} be improved near a
given configuration? In the expansion of a cluster density about
its center, the coefficients of the Gaussian derivatives of
order $j$ are proportional to $\Delta^j$ times polynomials in
the normalized parameters, the \emph{heat moments}. Recovering
the parameters from moments of lower degree therefore improves
the bound. At an interior configuration, the optimal local order
is the smallest $R$ for which the map to the heat moments through
degree $R$ has a Jacobian of full column rank
(Proposition~\ref{prop:localorder}).
For two components this order can be four, five or six
(Theorem~\ref{thm:bivariateorders}). For example, take two means in $\R^2$ that differ by
$(t,0)$, with $t>0$. The covariance differences $\diag(0,t^2)$
and $\diag(t^2,0)$ give the same heat distance $2t$, yet the
local orders are four and five, respectively. If the means coincide and the covariances
differ, the order is six.

In the unstructured regime, Theorem~\ref{thm:unstructured}
controls the joint law directly. For every fit with at most $k_0$ atoms,
\[
 d(p_F,p_{F_0})\ge c\left\{
 \Delta^{4k_0-3}W_1^{\rm par}(F,F_0)
 +\Delta^{4k_0-4}W_1(V_F,V_0)\right\}.
\]
Projecting a coupling onto the means gives the same bound for
$W_1(G_F,G_0)$ as for the joint loss. The covariance bound improves by one power of the inverse separation.

\paragraph{The over-specified setting.}
An extra fitted component introduces another way for two mixtures
to have nearly identical densities. For instance, replacing a
standard Gaussian by $P_t$ splits its mass between two components
and preserves the first three moments. With a common covariance,
however, reducing the variance in one direction affects every
component. To compensate for the reduction, the fit must spread
its means in that direction near each true mean.

In Section~\ref{sec:sharedoverfit}, we first allocate
$K_\ell\ge s_\ell$ fitted slots to cluster $\ell$, with
$\sum_\ell K_\ell\le k$.
For $L\ge2$ each fitted atom must lie within $D_0/4$ of its
assigned cluster. We allow the gaps within each cluster to
shrink at different rates. Among disjoint balls of sufficiently
small radius about its $s_\ell$ true means, at least one contains
at most
$\lfloor K_\ell/s_\ell\rfloor$ fitted atoms. This count limits
the change in the common covariance. Since every cluster constrains
the same matrix, we take the smallest of the covariance bounds
obtained from the individual cluster sizes, budgets and minimum
gaps (Theorem~\ref{thm:sharedclusterbudget}).

Without a prescribed allocation, the corresponding count is
$r=\lfloor k/k_0\rfloor$. Theorem~\ref{thm:sharedoverfitglobal}
gives
\[
 W_1(G_F,G_0)\le C\frac{d(p_F,p_{F_0})^{1/(2r)}}{\Delta^{k/r-1}},
 \qquad
 \|\Sigma-\Sigma_0\|_F\le
 C\frac{d(p_F,p_{F_0})^{1/r}}{\Delta^{2k/r-2}}.
\]
Thus, as $k$ increases, the exponents of the density distance
change only when the budget permits one more fitted atom near
\emph{every} true mean. The powers of the inverse separation can
increase even before that happens.

With unshared covariances, all the extra atoms can be used to
split a single component while leaving the others unchanged.
Once each true component in cluster $\ell$ has a fitted atom
in its own neighborhood, as many as $K_\ell-s_\ell+1$ fitted
atoms can lie in any one neighborhood. In
Section~\ref{sec:freeoverfit}, we show that this count governs
recovery within the cluster (Theorem~\ref{thm:overfitmulti}).
In the unstructured regime it becomes $m_*=k-k_0+1$. Theorem~\ref{thm:freeoverfitglobal}(i)
then gives
\[
 W_1^{\rm par}(F,F_0)\le
 C\frac{d(p_F,p_{F_0})^{1/(2m_*)}}{\Delta^{2(k_0-1)/m_*}},
 \qquad
 W_1(V_F,V_0)\le
 C\frac{d(p_F,p_{F_0})^{1/m_*}}{\Delta^{4(k_0-1)/m_*}}.
\]

The joint bound allows for the largest possible split.
We can say more about individual components. Fix $0<\eta<1/2$
and consider the ball in heat distance of radius $\eta\Delta$
about each true atom. Let $W_j$ be the fitted mass in ball $j$,
$m_j$ the number of distinct fitted atoms of positive mass there
and $W_0$ the mass outside all the balls.
Theorem~\ref{thm:freeoverfitglobal}(ii) yields
\[
 W_0+\sum_j|W_j-w_j|\le
 C_\eta\frac{d(p_F,p_{F_0})}{\Delta^{2(k_0+k)-2}},
\]
even for arbitrarily small true weights. Under the lower bound
on the true weights, $d(p_F,p_{F_0})\le c_\eta\Delta^{2(k_0+k)-2}$
ensures that $W_j\ge w_j/2$ for every $j$. In particular,
$1\le m_j\le m_*$. Part~(iii) bounds the mean and covariance
errors averaged with respect to the conditional fitted weights
in each ball. The exponents of the density distance are $1/(2m_j)$
and $1/m_j$ when $m_j\ge2$, and both are one when $m_j=1$.
For example, with $k_0=2$ and $k=3$, at least one ball must then
contain a single fitted atom. Its mean and covariance errors are
at most $C_\eta d(p_F,p_{F_0})/\Delta^7$ and
$C_\eta d(p_F,p_{F_0})/\Delta^6$, respectively.

\paragraph{Estimation rates and minimax lower bounds.}
In Section~\ref{sec:statistics}, we use the method of moments
\citep{pearson1894} to turn the inverse inequalities into
estimation rates. Over a compact class containing the truth,
we minimize, to within $n^{-1}$, the largest absolute difference
between empirical and model moments through total degree $2k$
under sharing and $4k-2$ otherwise. The resulting estimator
$\widehat F_n$, with marginals $\widehat G_n$ and $\widehat V_n$,
satisfies $\E\|p_{\widehat F_n}-p_{F_0}\|_2^2\le C/n$ uniformly
(Proposition~\ref{prop:momentest} and Corollary~\ref{cor:densityLtwo}).
Thus, whenever an inverse bound holds throughout the fitted class,
a power $0<\alpha\le1$ of the $L^2$ distance yields a factor
$n^{-\alpha/2}$ in the risk bound, with the same dependence on
separation.

In the multi-cluster regime, the bounds in probability require
that the fit satisfy the stated allocation and, where applicable,
normalization conditions with probability tending to one.
Theorems~\ref{thm:statsharedcluster}(i) and~\ref{thm:statfreecluster}(i)
give the rates for $k=k_0$, including those in
Figure~\ref{fig:introgeometry}. For $k>k_0$,
Theorem~\ref{thm:sharedallocatedrisk}(i) allows a prescribed
budget for each cluster, and Theorem~\ref{thm:freeallocatedrisk}(i)
shows how bounds on the number of fitted atoms near each true
component can improve the joint rate.

Part~(ii) of each theorem gives the minimax rates on
classes with prescribed centers, cluster sizes and scale. Here
$\Delta$ denotes the prescribed scale, comparable to the smallest
gap in each nonsingleton cluster. For instance, consider a cluster
of size $s_\ell\ge2$ with unshared covariances. For the two
classes in Theorem~\ref{thm:statfreecluster}(ii), let
$R_\ell=4s_\ell-2$ on the full normalized class and
$R_\ell=3s_\ell-1$ near a scalar reference with distinct means
and equal variances. The minimax risks for the conditional mean
and covariance distributions are, respectively, of orders
\[
 \Delta\wedge\frac{n^{-1/2}}{\Delta^{R_\ell-1}}
 \qquad\text{and}\qquad
 \Delta^2\wedge\frac{n^{-1/2}}{\Delta^{R_\ell-2}}.
\]
The first term in each minimum is attainable by placing all
the conditional mass at the prescribed center.

Table~\ref{tab:introrates} compares the rates for the joint
mixing measure and its two marginals. In panel~A the first two rows give
the minimax rates when the centers, cluster sizes, masses and
scale $\Delta$ are known and $s_+\ge2$. With unshared covariances,
the largest order $R=\max_{\ell:\,s_\ell\ge2}R_\ell$ determines
all three rates. If the cluster masses are free to vary and
$L\ge2$, estimating them adds a term of order $n^{-1/2}$ to the
joint risk and to each marginal risk for which the centers
differ in that coordinate.

The last two rows of panel~A describe a fit that can use extra
atoms. With a shared covariance, let $\Delta_\ell$ be the capped
minimum gap between true means in cluster $\ell$, with
$\Delta_\ell=1$ for a singleton, and put
$r_\ell=\lfloor K_\ell/s_\ell\rfloor$. Since each cluster
constrains the common covariance, we take the minimum of the
covariance bounds over clusters. For the mean distribution
we take the maximum.
With unshared covariances, we require every fitted atom to lie
within heat distance $\eta\Delta$ of a true component, where
$\Delta$ is the capped minimum separation. Here $m_j$ denotes
the number of slots allowed near component $j$. Write
$m_+=\max_j m_j$ and $T=2(k_0+\sum_j m_j)-2$, where
$\sum_j m_j\le k$. Under the assumptions of the first two rows
of panel~A, an estimator can leave the extra slots empty and
attain the same minimax rates even when $k>k_0$
(Theorems~\ref{thm:sharedallocatedrisk}(ii)
and~\ref{thm:freeallocatedrisk}(ii)).

In panel~B the estimator uses only the budget $k$. In each row,
both bounds improve once $\Delta$ exceeds the first term in the
mean bound.

\begin{table}[!htbp]
\centering
\small
\caption{Separation-dependent rates for parameter estimation in
finite Gaussian mixtures with unknown means and covariances.
The middle column applies separately to the joint mixing measure
and the mean marginal, under the losses
$W_1^{\rm par}(\widehat F_n,F_0)$ and
$W_1(\widehat G_n,G_0)$, respectively. The last column applies
to the covariance marginal under the loss
$W_1(\widehat V_n,V_0)$.
In each panel, the first two rows give minimax rates over
the specified parameter classes, and the last two give upper
bounds in the over-specified setting. We assume $k_0\ge2$
and $w_i\ge w_*$ with $0<w_*<1/k_0$.
All rates hold up to constants independent of $n$ and
the separation parameters.}
\label{tab:introrates}
\medskip
\setlength{\tabcolsep}{3pt}
\renewcommand{\arraystretch}{1.32}
\begin{tabular*}{\linewidth}{@{\extracolsep{\fill}}lcc@{}}
\toprule
Covariance (theorems) & Joint and mean rates & Covariance rates\\
\midrule
\multicolumn{3}{@{}l}{\textbf{A. Multi-cluster regime}}\\
\multicolumn{3}{@{}l}{\emph{Exact-specified setting} ($k=k_0$)
\quad Minimax rates with prescribed clusters and known masses}\\[5pt]
Shared (\ref{thm:statsharedcluster}(ii), \ref{thm:sharedallocatedrisk}(ii)) &
 $\Delta\wedge\dfrac{n^{-1/2}}{\Delta^{\max\{2s_+-2,\,2s_--1\}}}$ &
 $\Delta^2\wedge\dfrac{n^{-1/2}}{\Delta^{2s_--2}}$\\[7pt]
Unshared (\ref{thm:statfreecluster}(ii), \ref{thm:freeallocatedrisk}(ii)) &
 $\Delta\wedge\dfrac{n^{-1/2}}{\Delta^{R-1}}$ &
 $\Delta^2\wedge\dfrac{n^{-1/2}}{\Delta^{R-2}}$\\[7pt]
\multicolumn{3}{@{}l}{\emph{Over-specified setting} ($k>k_0$)
\quad Upper bounds with prescribed allocation}\\[5pt]
Shared (\ref{thm:sharedallocatedrisk}(i)) &
 $\displaystyle\max_\ell\left\{n^{-1/(4K_\ell)}\wedge
 \frac{n^{-1/(4r_\ell)}}{\Delta_\ell^{K_\ell/r_\ell-1}}\right\}$ &
 $\displaystyle\min_\ell\left\{n^{-1/(2K_\ell)}\wedge
 \frac{n^{-1/(2r_\ell)}}{\Delta_\ell^{2K_\ell/r_\ell-2}}\right\}$\\[12pt]
Unshared (\ref{thm:freeallocatedrisk}(i)) &
 $n^{-1/(2T)}\wedge\dfrac{n^{-1/(4m_+)}}{\Delta^{T/(2m_+)-1}}$ &
 $n^{-1/T}\wedge\dfrac{n^{-1/(2m_+)}}{\Delta^{T/m_+-2}}$\\[7pt]
\midrule
\multicolumn{3}{@{}l}{\textbf{B. Unstructured regime}}\\
\multicolumn{3}{@{}l}{\emph{Exact-specified setting} ($k=k_0$)
\quad Upper bounds attaining the minimax rates}\\[5pt]
Shared (\ref{thm:statsharedglobal}, \ref{thm:sharedextrarisks}(ii)) &
 $n^{-1/(4k_0)}\wedge \dfrac{n^{-1/2}}{\Delta^{2k_0-1}}$ &
 $n^{-1/(2k_0)}\wedge \dfrac{n^{-1/2}}{\Delta^{2k_0-2}}$\\[7pt]
Unshared (\ref{thm:globalnonsharedrisk}) &
 $n^{-1/(8k_0-4)}\wedge \dfrac{n^{-1/2}}{\Delta^{4k_0-3}}$ &
 $n^{-1/(4k_0-2)}\wedge \dfrac{n^{-1/2}}{\Delta^{4k_0-4}}$\\[7pt]
\multicolumn{3}{@{}l}{\emph{Over-specified setting} ($k>k_0$)
\quad Upper bounds with unrestricted allocation}\\[5pt]
Shared (\ref{thm:sharedextrarisks}(i)) &
 $n^{-1/(4k)}\wedge \dfrac{n^{-1/(4r)}}{\Delta^{k/r-1}}$ &
 $n^{-1/(2k)}\wedge \dfrac{n^{-1/(2r)}}{\Delta^{2k/r-2}}$\\[7pt]
Unshared (\ref{thm:fixedtruthrisk}(i)) &
 $n^{-1/[4(k_0+k-1)]}\wedge \dfrac{n^{-1/(4m_*)}}{\Delta^{2(k_0-1)/m_*}}$ &
 $n^{-1/[2(k_0+k-1)]}\wedge \dfrac{n^{-1/(2m_*)}}{\Delta^{4(k_0-1)/m_*}}$\\[7pt]
\bottomrule
\end{tabular*}
\par\medskip
\begin{minipage}{\linewidth}
\small
\emph{Panel A, prescribed clusters.} Here $\Delta$ is the common
cluster scale, $s_-$ and $s_+$ are the smallest and largest
cluster sizes, and $R=\max_{\ell:\,s_\ell\ge2}R_\ell$.
On the full normalized class, $R=4s_+-2$.

\smallskip
\emph{Panel A, prescribed allocation.} With a shared covariance, cluster $\ell$
has $K_\ell$ slots, $r_\ell=\lfloor K_\ell/s_\ell\rfloor$ and
capped minimum gap $\Delta_\ell$ (one for a singleton).
If $K_\ell=s_\ell$, one may replace the second term in its mean
bound by $n^{-1/2}\Delta_\ell^{1-2s_\ell}$. With unshared
covariances, $\Delta$ is the capped minimum separation and
component $j$ has $m_j$ slots. Set $m_+=\max_j m_j$ and
$T=2(k_0+\sum_j m_j)-2$. If $m_+=1$, replace the second term
in the joint and mean bounds by $n^{-1/2}\Delta^{1-T}$.

\smallskip
The last two rows of panel~A bound the expected losses if the fit
respects the allocation on every sample. If the probability of
this event tends to one, they give rates in probability.

\smallskip
\emph{Panel B.} Here $\Delta$ is the capped minimum separation,
$r=\lfloor k/k_0\rfloor$ and $m_*=k-k_0+1$.
For $k=k_0$, replacing $\Delta$ by $\delta$ gives the minimax
rates over mixtures with $\Delta\ge\delta$ for sufficiently
large $n$ and sufficiently small $\delta>0$.
\end{minipage}
\end{table}

Returning to the two-component example, the first row of panel~B gives
\[
 \E W_1(\widehat G_n,G_0)\le
 C\left(n^{-1/8}\wedge\frac{n^{-1/2}}{\Delta^3}\right),
 \qquad
 \E|\widehat\Sigma_n-\Sigma_0|\le
 C\left(n^{-1/4}\wedge\frac{n^{-1/2}}{\Delta^2}\right),
\]
where $\widehat\Sigma_n$ estimates the common variance. Dividing the two
bounds by $\Delta$ and $\Delta^2$, respectively, gives the same
upper bound $C(n\Delta^8)^{-1/2}$ on both relative risks. Thus
$n\Delta^8\to\infty$ suffices to recover both parameters on the
scales identified at the outset.

The last two rows of panel~B also reveal the effect of a single extra
component. For $k_0=2$, $k=3$ and $\Delta\ge n^{-1/16}$, the
mean bound is of order $n^{-1/4}\Delta^{-2}$ under sharing and
$n^{-1/8}\Delta^{-1}$ without sharing. The two transition scales in these rows also
govern when the mass bounds guarantee that the fit represents
every true component. With probability tending to one, every true
mean has a fitted mean within $\eta\Delta$ if
$\sqrt n\,\Delta^{2k}\to\infty$ under sharing
(Theorem~\ref{thm:sharedoverfitglobal}(ii)). Without sharing,
the corresponding conclusion holds in heat distance between
parameter pairs if $\sqrt n\,\Delta^{2(k_0+k)-2}\to\infty$
(Theorem~\ref{thm:freeoverfitglobal}(ii)).

Which of these rates are optimal? Fix $0<w_*<1/k_0$ and consider
all truths with $k_0$ components, weights at least $w_*$ and
separation at least $\delta$. When $k_0$ is known, the first two
rows of panel~B in Table~\ref{tab:introrates}, with $\Delta$ replaced by
$\delta$, give the minimax rates for all three losses, uniformly
for sufficiently large $n$ and sufficiently small $\delta>0$
(Theorems~\ref{thm:globalnonsharedrisk}(ii),
\ref{thm:sharedextrarisks}(ii) and~\ref{thm:fixedtruthrisk}(ii)).
For a shared variance on the line, the first terms recover the
worst-case rates of \citet{wu2020}.

The last two rows of panel~B give upper bounds for an estimator that uses
only the budget $k$. Under the sharpness conditions of
Theorems~\ref{thm:sharedoverfitglobal} and~\ref{thm:freeoverfitglobal},
the separation powers in the inverse inequalities are optimal
at the stated density exponents. To prove this, we may compare
a $k_0$-atom truth with a $k$-atom fit. For a minimax lower
bound, the two-point method \citep{vdvaart1998,tsybakov2009}
requires two $k_0$-atom truths in the class under consideration.
Indeed, knowing $k_0$ allows an estimator to leave the extra slots
empty and attain the rates in the first two rows of panel~B even when $k>k_0$.

We summarize the main contributions of this paper as follows.
\begin{itemize}[label=$\bullet$]
\item Using the Gaussian heat equation and moment comparisons, we
derive separation-dependent inverse inequalities in the
exact-specified setting. We show that the smallest cluster governs
recovery of a shared covariance, while the smallest and largest
cluster sizes together determine the bound for the mean distribution.
With unshared covariances, we characterize the optimal local order
of recovery. For two components, we give a geometric classification
of this order in every dimension.

\item In the over-specified setting, we determine how the allocation
of extra fitted atoms affects parameter recovery. To offset a
decrease in a shared covariance, the fit must spread its means near
every true mean. With unshared covariances, it can use all the extra
atoms to split a single component. We show why the sharp exponents
in the unstructured regime depend on $\lfloor k/k_0\rfloor$ and
$k-k_0+1$, respectively, and determine the separation powers
needed to retain these exponents as the components merge.

\item Combining these inequalities with minimum-distance moment
estimation, we obtain rates for the joint mixing measure and its
mean and covariance marginals. We establish matching minimax bounds
for prescribed cluster classes. In the unstructured regime, when
$k_0$ is known and the true weights are bounded away from zero,
our estimator attains the minimax rates for every sufficiently
small lower bound on separation without using that bound.
\end{itemize}

\subsection{Related work}\label{subsec:related}

\paragraph{From density estimation to parameter recovery.}
For strongly identifiable finite mixtures, a pointwise parametric
rate can coexist with a slower local minimax rate.
\citet{heinrich2018}
established this distinction in revisiting the work of
\citet{chen1995}.
\citet{nguyen2013} related
Wasserstein distances between mixing measures to distances between
their densities. We ask how the constants in such comparisons
depend on the distances between atoms. Related results under strong
identifiability give rates for several parameter types
\citep{ho2016strong} and for individual groups of atoms
\citep{le2026partial}. In the Gaussian location--scale family, the
dependence between mean and covariance derivatives precludes a direct
application of those results.

The literature on density estimation includes likelihood and
Bayesian methods for Gaussian mixtures
\citep{wongshen1995,genovese2000,ghosal2001}.
For infinite Gaussian location mixtures,
\citet{hundrieser2026npmle}
established sharp Hellinger rates for density estimation, and
\citet{nguyen2026locallatent}
showed that certain local features of the mixing measure can be
estimated much faster than the entire measure.
\citet{bariletto2026}
studied recovery under an unknown common scale. When both location
and scale vary, \citet{le2026barriers} showed that the Gaussian heat equation can lead to distinct
mixing measures with identical densities. For finite mixtures, the
same equation explains why distinct densities can be so close.

\paragraph{Separation with a known covariance.}
Determining how many components are present can require fewer
observations than locating their means. For Gaussian location
mixtures with identity covariance, \citet{gassiat2026order}
characterized the exponential rates at which the probabilities of
overestimating and underestimating the number of components can
simultaneously decay. Their results allow unbounded means.
For bounded means, \citet{liu2026selection} obtained the same
dependence of the required sample size on dimension and separation
using finitely many Fourier measurements.

For example, consider mixtures of at most two components with
identity covariance, bounded means, weights at least $1/3$ and
distinct means at least $\Delta$ apart. In fixed dimension, as
$\Delta\downarrow0$, the minimax sample size for deciding between
one and two components with error probability at most $1/10$ is
of order $\Delta^{-4}$ \citep[Theorem~2.14]{liu2026selection}.
Even if we know that there are two components, locating both
means to within a sufficiently small fixed fraction of $\Delta$
at the same confidence level requires order $\Delta^{-6}$ observations
\citep[Proposition~3.7 and Theorem~3.9]{liu2026selection}.

The Wasserstein loss $W_1$ accounts for both the locations of
the means and the masses assigned to them. In one dimension,
\citet{wu2020} obtained the minimax rate $n^{-1/(4k_0-2)}$ for
this loss and faster rates for separated groups. \citet{doss2023}
determined the additional cost of estimating the subspace spanned
by the means when the dimension grows. At fixed dimension, the
worst-case rate gives the same bound for all four configurations
in Figure~\ref{fig:introgeometry}. \citet{nguyen2026geometry}
showed how the arrangement of the means affects recovery at a
given minimum separation.

For Gaussian location mixtures with equal weights and a known
common covariance, \citet[Corollary~4(ii)]{hundrieser2025local}
studied how separation between clusters affects recovery within
each cluster. Their local minimax bound allows the cluster centers
to approach one another as $n$ grows. In their loss, the weight
on the error within a given cluster includes a factor $\delta^s$
for each other cluster of size $s$ whose center is at distance
$\delta$ from the given center. When the centers are fixed and
distinct, their result yields a local upper bound of order
$n^{-1/(2s_+)}$ on the expected $W_1$ error for the mixing
measure, where $s_+$ is the size of the largest cluster.

Cluster size also plays a role in Gaussian mixtures of experts,
where the means are functions of a covariate.
\citet[Corollaries~5.3 and~5.6]{nguyen2026routing} showed that,
under dense routing, the largest cluster of experts determines
the separation power in their multi-cluster bound. Under sparse
routing, the power on each retained region depends on the number
of active experts. Extending the bound to all regions incurs an
additional error controlled by the probability of the omitted
regions.

\paragraph{An unknown common covariance.}
\citet[Section~6.2]{nguyen2026geometry} asked how the separation
bounds change when the covariances are unknown. When the components
share an unknown covariance, the smallest cluster can also affect
the rate for estimating the mean distribution
(Theorem~\ref{thm:statsharedcluster}). Even for two components on
the line, an unknown common variance changes the minimax $W_1$
rate for the mean distribution from $n^{-1/6}$ to $n^{-1/8}$.
In one dimension, \citet{wu2020} obtained both separation-free
rates in the first row of panel~B in Table~\ref{tab:introrates}. Their results also give the
variance power $2k_0-2$. Suppose each of two mixtures has $k_0$ means
separated by at least $\Delta$. Proposition~6 of their expanded
version bounds the variance error, up to a constant, by
$\Delta^{-(2k_0-2)}$ times the largest discrepancy among the first
$2k_0$ observation moments. With the true weights bounded
below, the same bound follows from their results under separation
of the truth alone (Lemma~\ref{lem:wuonesided}).

For the distribution of the means, their bound on $W_1$ involves
the square root of the same quantity and requires no lower bound on
the weights. For two components, a discrepancy of order $n^{-1/2}$
in the first four moments thus gives a bound of order
$n^{-1/4}\Delta^{-1}$.
With the true weights bounded below, we obtain a bound linear in
the moment discrepancy, of order $n^{-1/2}\Delta^{-3}$. This bound
is of smaller order whenever $n^{1/8}\Delta\to\infty$. Theorem~\ref{thm:sharedglobal} allows
an unknown full covariance matrix and imposes neither separation
nor a lower bound on the fitted weights.

\paragraph{Unshared covariances.}
\citet[Theorem~3.7]{hardt2015} studied two univariate components with weights bounded
away from zero. They use the mean, the variance and four polynomials
in the moments that are invariant under addition of independent
Gaussian noise. Suppose $0<|\mu_1-\mu_2|\le1$ and the largest error
in these six quantities is sufficiently small compared with
$|\mu_1-\mu_2|^6$. Their result bounds the errors in the
individual means and variances by this moment error multiplied,
up to constants, by $|\mu_1-\mu_2|^{-5}$ and $|\mu_1-\mu_2|^{-4}$,
respectively.
\citet{giard2025} derived recovery guarantees under a minimum separation
condition for multivariate mixtures with unknown diagonal covariances.
Moment and projection methods for learning Gaussian mixtures
already accommodate full covariance matrices
\citep{kalai2010,moitra2010,belkin2015}. The bounds in Table~\ref{tab:introrates}
concern transport losses for arbitrary fixed component counts. They quantify the
effect of a shrinking gap even when two components differ only in
their covariances.

The geometry of the Gaussian moment map has also been studied
from the perspective of algebraic identifiability and polynomial
systems \citep{amendola2017,agostini2020,lindberg2025}. Even for
two components, the number of moments needed for local recovery
depends on the geometry of the pair.
\citet{amendola2016} showed that in dimension two the map to moments
through degree four has rank eleven at a generic pair, equal to the
number of free parameters. For any dimension, Theorem~\ref{thm:bivariateorders} classifies
the pairs according to whether degree four, five or six first gives
full column rank. General bounds for polynomial maps
\citep{basu2006,basu2024} address the existence of an inverse
modulus under suitable hypotheses. The separation powers here follow
from direct comparisons of Gaussian moments.

\paragraph{Over-specified setting.}
\citet{ho2016}
related the rate of parameter estimation to the number of terms
that can cancel when several fitted components approximate a single
Gaussian. These cancellations are an instance of the singularity
structures studied by \citet{ho2019}. Related phenomena arise in
locally conic models and in tests of homogeneity with an unknown
common variance \citep{dacunha1997,chenchen2003}.
\citet{zhangzhang2026} proved that, for $m\ge2$ fitted components with positive
weights, the Ho--Nguyen system admits nontrivial cancellations through
order $2m-1$, and only the trivial solution through order $2m$.
For a shared covariance, a variance adjustment that permits
cancellation in one group must also work in every other group. This
constraint explains why $\lfloor k/k_0\rfloor$ replaces $k-k_0+1$
in the fixed-separation rates in panel~B of Table~\ref{tab:introrates}. The moment estimators
allow arbitrarily small fitted weights in both models.

\paragraph{Moment matching and lower bounds.}
\citet[Proposition~7.1]{gandhi2016} constructed two $k_0$-component
Gaussian mixtures that agree in their first $4k_0-3$ moments. All
means in their construction coincide, so the two mean distributions
are identical. Lemma~\ref{lem:allcountmatching} matches the same
number of moments while separating the mean distributions.
For a prescribed minimum gap, we need finer control over how far
apart the alternatives are. Lemma~\ref{lem:pairedall} constructs
two paths along which this distance tends to zero while the
moments continue to agree and the gaps within each normalized
mixture stay bounded below.

\subsection{Organization of the paper}\label{subsec:introorg}

Section~\ref{sec:setting} defines the models, losses and notions of
separation. Sections~\ref{sec:shared} and~\ref{sec:free} give inverse
bounds in the exact-specified setting with shared and unshared covariances,
respectively. Sections~\ref{sec:sharedoverfit} and~\ref{sec:freeoverfit}
treat the over-specified setting in the same order. Each section considers the
multi-cluster regime followed by the unstructured regime.
Section~\ref{sec:statistics} presents the estimation rates and
lower bounds. Section~\ref{sec:scope} discusses open questions.
Appendices~\ref{sec:sharedproofs}--\ref{sec:statproofs} give the
proofs for Sections~\ref{sec:shared}--\ref{sec:statistics}, respectively.
\ifdefined\ArticleOnly
The supplement continues the appendix numbering.
\fi
Appendices~\ref{sec:toolkit}--\ref{sec:geometrytools} collect the
analytic and moment inequalities used in these proofs.
Appendix~\ref{app:arbitrarygroups} extends the multi-cluster
bounds to arbitrary within-cluster geometry.

\section{Preliminaries}\label{sec:setting}

\subsection{Notation}\label{subsec:notation}

Throughout, $p\ge1$ denotes the fixed dimension and $n$ the sample
size. We write $k_0\ge1$ for the number of distinct atoms of the
true mixing measure and $k\ge k_0$ for the fitted budget, that is,
the maximum number of atoms allowed in the fit.

We write $\|\cdot\|_2$ for the Euclidean norm of a vector or
the $L^2$ norm of a function with respect to Lebesgue measure.
Let $\mathbb S_p$ denote the space of real symmetric $p\times p$
matrices, equipped with the Frobenius norm $\|\cdot\|_F$, and let
$I_p$ be the identity matrix. For $A,B\in\mathbb S_p$, we write
$A\preceq B$ if $B-A$ is positive semidefinite and $A\prec B$ if
it is positive definite. For a multi-index $\alpha\in\mathbb N_0^p$,
where $\mathbb N_0=\{0,1,\ldots\}$, we use
\[
 |\alpha|=\sum_{j=1}^p\alpha_j,\qquad
 \alpha!=\prod_{j=1}^p\alpha_j!,\qquad
 x^\alpha=\prod_{j=1}^p x_j^{\alpha_j},\qquad
 \partial_x^\alpha=\prod_{j=1}^p\partial_{x_j}^{\alpha_j}.
\]

We write $a\wedge b=\min\{a,b\}$ and $a\vee b=\max\{a,b\}$.
Empty products equal one. For nonnegative quantities $a$ and $b$,
we write $a\lesssim b$ or $b\gtrsim a$ if $a\le Cb$ for some
constant $C>0$, and $a\asymp b$ if both $a\lesssim b$ and
$b\lesssim a$. Constants may change from line to line and may
depend on the dimension, the component counts and the fixed bounds
in the statement. They are independent of $n$ and of any separation
scale displayed in the bound. We indicate additional dependence by
a subscript or state it explicitly.

\paragraph{Mixing measures and mixture densities.}
For a parameter space $\Theta$, let $\mathcal P_k(\Theta)$ be the
set of probability measures supported on at most $k$ points of
$\Theta$. We denote the support of $P$ by $\supp P$ and the point
mass at $z$ by $\delta_z$. An atom is a distinct support point of
positive mass. A \emph{slot} is an index in a labeled representation
of the measure. Several slots may represent the same atom, and a
slot of weight zero contributes no mass. We write $\mathfrak S_s$
for the permutation group on $\{1,\ldots,s\}$.

For $M>0$ and $0<\underline v<\overline v<\infty$, let
\[
 \Theta_p=\{(\mu,\Sigma)\in\R^p\times\mathbb S_p:
   \|\mu\|_2\le M,\quad
   \underline v I_p\preceq\Sigma\preceq\overline v I_p\}.
\]
For $\mu\in\R^p$ and $\Sigma\succ0$, denote the density of
$N(\mu,\Sigma)$ by
\[
 \ph_p(x;\mu,\Sigma)
 =(2\pi)^{-p/2}\det(\Sigma)^{-1/2}
   \exp\{-\tfrac12(x-\mu)^{\mathsf T}\Sigma^{-1}(x-\mu)\}.
\]
When $p=1$, we write $\ph=\ph_1$ and denote the variance by $v$.
The Frobenius distance between two variances $v$ and $\widetilde v$
then reduces to $|v-\widetilde v|$.

In the shared covariance model, both the distribution $G$ of the
means and the common covariance matrix $\Sigma$ are unknown. The
mixing measure and the corresponding density are
\begin{equation}\label{eq:sharedmodel}
 G=\sum_iw_i\delta_{\mu_i},\qquad
 p_{G,\Sigma}(x)=\int\ph_p(x;\mu,\Sigma)\,dG(\mu).
\end{equation}
Allowing the covariance matrix to vary across components gives
the unshared covariance model,
\begin{equation}\label{eq:freemodel}
 F=\sum_iw_i\delta_{(\mu_i,\Sigma_i)},\qquad
 p_F(x)=\int\ph_p(x;\mu,\Sigma)\,dF(\mu,\Sigma).
\end{equation}
In either representation the weights are nonnegative and sum to
one. Write $\theta_i=(\mu_i,\Sigma_i)$ for a parameter pair.
The mean and covariance marginals of $F$ are
$G_F=\sum_iw_i\delta_{\mu_i}$ and $V_F=\sum_iw_i\delta_{\Sigma_i}$,
respectively. Distinct atoms of $F$ may share a mean or a
covariance matrix. Under sharing, $F=G\otimes\delta_\Sigma$.

\paragraph{Density distances and moments.}
For densities $f,g$ on $\R^p$, the squared Hellinger and $L^2$
distances are
\[
 h^2(f,g)=\frac12\int_{\R^p}(\sqrt f-\sqrt g)^2\,dx,\qquad
 \|f-g\|_2^2=\int_{\R^p}(f-g)^2\,dx.
\]
We use $d(f,g)$ for either $h(f,g)$ or $\|f-g\|_2$. Each bound
stated in terms of $d$ holds for both distances, possibly with
different constants. For an integer $R\ge0$, define the
raw-moment discrepancy
\begin{equation}\label{eq:rawmomentdiscrepancy}
 \mathfrak m_R(f,g)=\max_{|\alpha|\le R}
       \left|\int_{\R^p}x^\alpha\{f(x)-g(x)\}\,dx\right|.
\end{equation}
All these moments exist for finite Gaussian mixtures. The term
with $|\alpha|=0$ vanishes because $f$ and $g$ have the same
mass. For fixed $R$ and a bounded number of components,
Lemma~\ref{lem:rawLtwo} gives $\mathfrak m_R(f,g)\le C_R d(f,g)$
under Assumption~\ref{ass:parameters}. We state explicitly when
a bound holds with $\mathfrak m_R$ in place of $d$.

\paragraph{Component separation.}
To measure separation, we put a mean displacement of size $t$
and a covariance change of size $t^2$ on the same scale. The
Gaussian heat equation gives the reason for this choice
(Section~\ref{subsec:heatexpansions}).

\begin{definition}[Separation]\label{def:delta}
For two Gaussian parameter pairs, define the heat distance by
\begin{equation}\label{eq:rho}
 \rho((\mu,\Sigma),(\widetilde\mu,\widetilde\Sigma))
   =\|\mu-\widetilde\mu\|_2+\|\Sigma-\widetilde\Sigma\|_F^{1/2}.
\end{equation}
For a mixing measure with at least two atoms, define its minimum
separation and its separation capped at one by
\begin{align}
 \Delta_{\rm sep}(G)&=\min_{i\ne j}\|\mu_i-\mu_j\|_2,
 &\Delta_{\rm loc}(G)&=1\wedge\Delta_{\rm sep}(G),
       \label{eq:mdlocsep}\\
 \Delta_{\rm sep}(F)&=\min_{i\ne j}
           \rho\bigl((\mu_i,\Sigma_i),(\mu_j,\Sigma_j)\bigr),
 &\Delta_{\rm par}(F)&=1\wedge\Delta_{\rm sep}(F).
       \label{eq:mdparsep}
\end{align}
The minima range over distinct atoms of positive mass.
For a measure with one atom, both separations equal one by convention.
\end{definition}

In the shared covariance model, we identify a mean $\mu$ with
the pair $(\mu,\Sigma)$, so that
\[
 \rho(\mu,\nu)=\rho((\mu,\Sigma),(\nu,\Sigma))=\|\mu-\nu\|_2.
\]
The minimum gap describes the closest pair of atoms. To distinguish
an isolated pair from a larger group of nearby atoms, we also
record a partition of the true support.

\begin{definition}[Multi-cluster structure]\label{def:multicluster}
Let the true mixing measure have $k_0$ distinct atoms and fix
$1\le L\le k_0$. A \emph{multi-cluster structure} is a partition
of its support into $L$ nonempty sets
$\mathcal C_1,\ldots,\mathcal C_L$ satisfying the following
condition. If $L\ge2$, then for a fixed $D_0>0$ independent of
$\Delta_{\rm sep}$,
\[
 \min_{1\le\ell<h\le L}
 \min_{\substack{x\in\mathcal C_\ell\\y\in\mathcal C_h}}
 \rho(x,y)\ge D_0.
\]
For $L=1$ the separation condition is vacuous. Write
$s_\ell=|\mathcal C_\ell|$, so that $\sum_{\ell=1}^L s_\ell=k_0$.
\end{definition}

The lower bound $D_0$ in Definition~\ref{def:multicluster} applies
only to true atoms in different clusters. Within a cluster, the
gaps may tend to zero. Thus a multi-cluster structure need not
satisfy the uniform separation condition in
Assumption~\ref{ass:trueseparation}.

In the \emph{multi-cluster regime}, we fix such a partition of the
true support and specify how the fitted components are allocated
across clusters. The budget $k$ bounds the total number of fitted
atoms but does not determine this allocation.

In the \emph{exact-specified setting} ($k=k_0$), the multi-cluster
bounds in Sections~\ref{subsec:sharedmulti} and~\ref{subsec:freemulti}
require exactly $s_\ell$ fitted atoms in the cluster containing
$s_\ell$ true atoms. This permits a one-to-one matching within
each cluster.
We impose Assumption~\ref{ass:normalized} on both lists, using the
original mixture weights under shared covariance and the conditional
weights within each cluster under unshared covariances.

In the \emph{over-specified setting} ($k>k_0$),
Sections~\ref{subsec:sharedoverfitmulti} and~\ref{subsec:freeoverfitmulti}
prescribe a budget of fitted slots for each cluster. Several
fitted atoms may approximate a single true atom, and the gaps
within a cluster may shrink at different rates. Some results
further specify the allocation of slots to individual true atoms.
Under sharing, a bound on the ratio of the cluster diameter to
its minimum gap yields additional bounds for the mean distribution.

In the \emph{unstructured regime}, we allow arbitrary arrangements
of the true atoms and all allocations of at most $k$ fitted atoms
in either setting. The bounds depend on the capped minimum
separation of the true atoms in Definition~\ref{def:delta}.
The transport bounds allow arbitrarily small fitted weights.
In the over-specified setting, a fitted atom of small weight can
lie far from every true atom even when the densities are close.
We therefore also study the total fitted mass near each true atom
and the weighted errors of the fitted components in its neighborhood.

\paragraph{Transport losses.}
For probability measures $P,Q$, let $\Pi(P,Q)$ be the set of
probability measures with marginals $P$ and $Q$. For a cost
function $c$, write
\[
 W_{1,c}(P,Q)=\inf_{\pi\in\Pi(P,Q)}\int c(z,\widetilde z)\,d\pi(z,\widetilde z).
\]
We use $W_1$ for the Wasserstein distance with Euclidean cost
between means or Frobenius cost between covariances. For the joint
distance $W_1^{\rm par}$, the cost of matching $(\mu,\Sigma)$ to
$(\widetilde\mu,\widetilde\Sigma)$ is
$\|\mu-\widetilde\mu\|_2+\|\Sigma-\widetilde\Sigma\|_F$.
For two mixing measures $F,\widetilde F$ and $q\ge1$, the
Wasserstein distance induced by the heat distance is
\begin{equation}\label{eq:heatwasserstein}
 W_{q,\rho}(F,\widetilde F)
 =\left\{\inf_{\pi\in\Pi(F,\widetilde F)}
                \int\rho(\theta,\widetilde\theta)^q\,d\pi\right\}^{1/q}.
\end{equation}
Here $\theta$ and $\widetilde\theta$ denote mean--covariance pairs.
The heat distance extends to $\R^p\times\mathbb S_p$ because
$\sqrt{x+y}\le\sqrt{x}+\sqrt{y}$ for $x,y\ge0$. This extension
allows us to compare covariance increments that may be indefinite.

\paragraph{True and fitted mixtures.}
In inverse bounds that hold uniformly over pairs of mixtures,
we use a tilde for the fit. When the true mixture has exactly
$k_0$ atoms and the fit has at most $k$, we write
\begin{equation}\label{eq:overfitsetting}
 \begin{aligned}
 G&=\sum_{j=1}^{k_0}w_j\delta_{\mu_j},
 &\widetilde G&\in\mathcal P_k(\{\mu:\|\mu\|_2\le M\}),
      &&\text{shared covariance},\\
 F&=\sum_{j=1}^{k_0}w_j\delta_{\theta_j},
 &\widetilde F&\in\mathcal P_k(\Theta_p),
      &&\text{component-specific covariances},
 \end{aligned}
\end{equation}
Here $\theta_j=(\mu_j,\Sigma_j)$, $w_j>0$ and $\sum_jw_j=1$.
We write $\widetilde w_i$ and $\widetilde\mu_i$ for the fitted
weights and means. The common covariances are $\Sigma$ and
$\widetilde\Sigma$ under sharing. In the unshared model, the
fitted covariances are $\widetilde\Sigma_i$.

In the unstructured regime, we write $\Delta$ for the capped
minimum separation of the true atoms,
\begin{equation}\label{eq:overfitdelta}
 \Delta=
 \begin{cases}
  \Delta_{\rm loc}(G),&\text{shared covariance},\\
  \Delta_{\rm par}(F),&\text{component-specific covariances}.
 \end{cases}
\end{equation}
For a fixed truth, we use $(G_0,\Sigma_0)$ or $F_0$ for the
truth and $(G,\Sigma)$ or $F$ for the fit. We then write
$w_j^0$ for the true weights, $\mu_j^0$ or
$\theta_j^0=(\mu_j^0,\Sigma_j^0)$ for the true atoms and
$\Delta_0$ for their capped minimum separation. In
Section~\ref{sec:statistics}, hats denote estimators.

\subsection{Assumptions}\label{subsec:assumptions}

We impose the following compactness assumption throughout
Sections~\ref{sec:shared}--\ref{sec:statistics}. The remaining
assumptions apply only when invoked.

\begin{assumption}[Bounds on means and covariances]\label{ass:parameters}
Every mean--covariance pair in the true and fitted mixtures belongs
to $\Theta_p$. Thus, for fixed $M>0$ and
$0<\underline v<\overline v<\infty$, each mean has Euclidean norm
at most $M$ and each covariance matrix has all its eigenvalues in
$[\underline v,\overline v]$.
\end{assumption}

The next two assumptions concern the true mixing measure.

\begin{assumption}[Lower bound on true weights]\label{ass:trueweights}
The true mixing measure has exactly $k_0$ distinct atoms, each of
mass at least $w_*$ for a fixed $w_*>0$.
\end{assumption}

\begin{assumption}[Uniform separation of true atoms]\label{ass:trueseparation}
The capped minimum separation of the true atoms in
\eqref{eq:overfitdelta} is at least $\delta_0$ for some fixed $\delta_0>0$.
\end{assumption}

Assumption~\ref{ass:trueweights} alone allows $\Delta$ to tend
to zero. For instance, in the shared covariance model on the
line, $G=\tfrac12\delta_0+\tfrac12\delta_t$ satisfies
Assumption~\ref{ass:trueweights} with $w_*=1/2$ for every
$0<t<1\wedge M$, whereas Assumption~\ref{ass:trueseparation}
requires $t\ge\delta_0$ since $\Delta=t$.
Neither assumption restricts the weights or the separation of the
fitted atoms.

The last assumption concerns a list of $s\ge1$ components in a
cluster. Given a center $(m,\Sigma_c)$ and a scale $0<\Delta\le1$,
write
\begin{equation}\label{eq:normalization}
 \mu_i=m+\Delta a_i,\qquad
 \Sigma_i=\Sigma_c+\Delta^2 B_i.
\end{equation}
Here $\Delta$ is a prescribed scale and need not equal the gap in
\eqref{eq:overfitdelta}. The vectors $a_i$ and matrices $B_i$ are
the normalized displacements from the center. Each application
specifies whether $w_i$ is the original mixture weight or the
conditional weight within the cluster.

\begin{assumption}[Bounds within a normalized cluster]\label{ass:normalized}
For fixed $A,a_*,w_*>0$,
\[
 \begin{aligned}
 w_i\ge w_*,\qquad \|a_i\|_2\le A,\qquad \|B_i\|_F\le A
    &\qquad (1\le i\le s),\\
 \|a_i-a_j\|_2+\|B_i-B_j\|_F^{1/2}\ge a_*
    &\qquad (1\le i<j\le s).
 \end{aligned}
\]
\end{assumption}

For $s=1$, only the weight and coordinate bounds apply.
For $s\ge2$, the minimum gap and the diameter of the cluster
in heat distance are both comparable to $\Delta$. In particular,
Assumption~\ref{ass:normalized} allows the components to merge as
$\Delta\to0$.

\paragraph{Uniformity.}
In a \emph{fixed-truth} bound, the constant may depend on the
true mixing measure and, under sharing, the common covariance.
In particular, it may depend on all the gaps between true atoms.
A \emph{separated-class} bound holds uniformly under
Assumptions~\ref{ass:trueweights} and~\ref{ass:trueseparation},
with a constant that may depend on $w_*$ and $\delta_0$.
A \emph{fully uniform} bound allows both the true weights and
the gaps to tend to zero. The closure of the class of truths
with $k_0$ atoms then includes measures with fewer atoms.

\paragraph{Sampling model.}
In Section~\ref{sec:statistics}, $X_1,\ldots,X_n$ are independent
observations with common density $p_{G_0,\Sigma_0}$ or $p_{F_0}$.
The feasible class for the minimum-distance moment estimator is
fixed before observing the data and contains the truth. It may
depend on $n$.

\subsection{Normalized clusters and matched losses}\label{subsec:normalized}

The heat distance assigns the same cost to a mean displacement
of size $\Delta$ as to a covariance displacement of size $\Delta^2$
(Figure~\ref{fig:heatball}). We use these scales to match the
components of two clusters of the same size.

\begin{definition}[Normalized cluster]\label{def:cluster}
An $s$-component normalized cluster is a probability mixture
with representation \eqref{eq:normalization} satisfying
Assumption~\ref{ass:normalized}. The center ranges over a fixed
compact set with positive-definite covariance. Two clusters
being compared use the same center and scale. In the shared
model, $B_i=B$ for every $i$, so the gap condition reduces to
$\|a_i-a_j\|_2\ge a_*$ for $i\ne j$.
\end{definition}

Write $\theta=(w_i,a_i,B_i)_{i=1}^s$ for the \emph{normalized shape}
of the cluster, recording the common matrix $B$ only once in the
shared model. The increments $B_i$ may be indefinite, provided
the parameters in \eqref{eq:normalization} belong to $\Theta_p$.
At a given center $(m,\Sigma_c)$ and scale $\Delta$, the cluster
has density
\[
 p_{\theta,\Delta}(x)
   =\sum_{i=1}^s w_i\ph_p(x;m+\Delta a_i,\Sigma_c+\Delta^2B_i).
\]
The map in \eqref{eq:normalization} multiplies both $W_{q,\rho}$
and the $W_1$ distance between the mean marginals by $\Delta$.
It multiplies the $W_1$ distance between the covariance marginals
by $\Delta^2$ (Lemma~\ref{lem:heatlosscomparison}).

We call a normalized shape an \emph{interior normalized reference}
if it satisfies the weight, coordinate and separation inequalities
strictly, subject to the model identities. The upper bounds allow
equality. Perturbations used to prove sharpness must stay in the
specified class.

\begin{figure}[htbp]
\centering
\begin{tikzpicture}
\begin{axis}[
 width=.65\textwidth,height=5.1cm,
 axis lines=middle,xmin=-1.15,xmax=1.15,ymin=-1.15,ymax=1.15,
 xlabel={$u/\Delta$},ylabel={$v/\Delta^2$},
 xlabel style={at={(axis description cs:1,.48)},anchor=west},
 ylabel style={at={(axis description cs:.5,1)},anchor=south},
 xtick={-1,1},ytick={-1,1},tick label style={font=\small},
 samples=101,clip=false]
\addplot[blue!65!black,thick,domain=-1:1,fill=blue!6]
 {(1-abs(x))^2} \closedcycle;
\addplot[blue!65!black,thick,domain=-1:1,fill=blue!6]
 {-(1-abs(x))^2} \closedcycle;
\end{axis}
\end{tikzpicture}
\caption{A scalar slice of the heat-adapted ball
$|u|+\sqrt{|v|}\le\Delta$, displayed in normalized coordinates.
Here $u$ and $v$ are mean and signed variance differences, with
physical scales $\Delta$ and $\Delta^2$. The boundary is
$v/\Delta^2=\pm(1-|u|/\Delta)^2$.}\label{fig:heatball}
\end{figure}
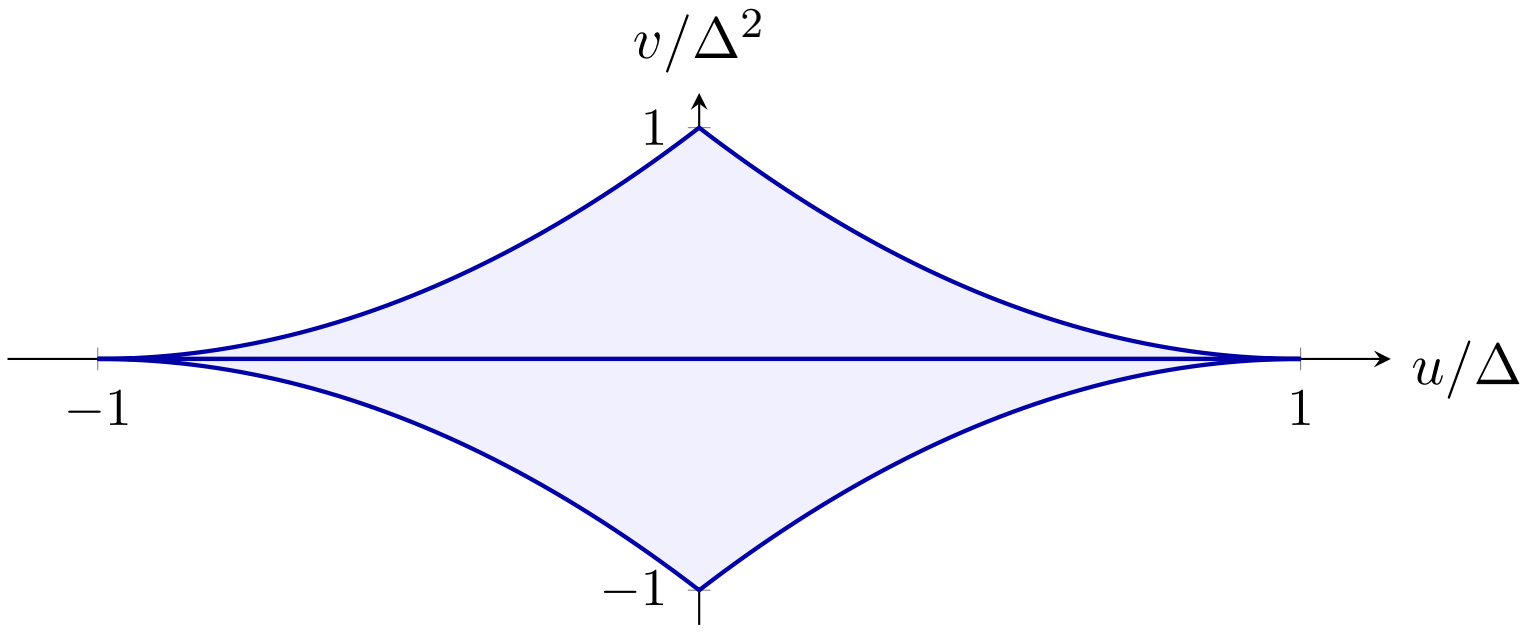

\paragraph{Matched losses.}
For two clusters of size $s$, we choose a single matching for
the weights, means and covariances. In the unshared and shared
models, respectively, the normalized losses are
\begin{align}
 E_\Delta(F,\widetilde F)
 &=\min_{\pi\in\mathfrak S_s}\sum_{i=1}^s
 \left\{|w_i-\widetilde w_{\pi(i)}|
 +\frac{\|\mu_i-\widetilde\mu_{\pi(i)}\|_2}{\Delta}
 +\frac{\|\Sigma_i-\widetilde\Sigma_{\pi(i)}\|_F}{\Delta^2}\right\},
 \label{eq:Efree}\\
 E_\Delta^{\rm sh}((G,\Sigma),(\widetilde G,\widetilde\Sigma))
 &=\min_{\pi\in\mathfrak S_s}\sum_{i=1}^s
 \left\{|w_i-\widetilde w_{\pi(i)}|
 +\frac{\|\mu_i-\widetilde\mu_{\pi(i)}\|_2}{\Delta}\right\}
 +\frac{\|\Sigma-\widetilde\Sigma\|_F}{\Delta^2}.
 \label{eq:Eshared}
\end{align}
Let $\pi$ be a minimizing permutation, breaking ties according
to a fixed ordering of $\mathfrak S_s$. Define
\begin{equation}\label{eq:coordinatelosses}
 \begin{aligned}
 L_w&=\sum_i|w_i-\widetilde w_{\pi(i)}|,&
 L_\mu&=\sum_i\|\mu_i-\widetilde\mu_{\pi(i)}\|_2,\\
 L_\Sigma&=\sum_i\|\Sigma_i-\widetilde\Sigma_{\pi(i)}\|_F
       &&\text{in the unshared model},
 \end{aligned}
\end{equation}
and set $L_\Sigma=\|\Sigma-\widetilde\Sigma\|_F$ in the shared model.
Outside a normalized cluster, we use the same losses whenever a
theorem specifies a unique matching.

In either model, the minimized loss is
$L_w+\Delta^{-1}L_\mu+\Delta^{-2}L_\Sigma$. Substituting
\eqref{eq:normalization} eliminates the center and scale, leaving
a function of the two normalized shapes that we denote by
$e(\theta,\widetilde\theta)$. Each matched component contributes
its full displacement to $L_\mu$ and, in the unshared model, to
$L_\Sigma$. A component of vanishing weight can therefore have
a negligible effect on the density and still contribute a fixed
amount to these losses. This explains the lower bound on weights
in Assumption~\ref{ass:normalized}.

\paragraph{Separation powers.}
Let $f$ and $g$ be the densities of two clusters with normalized
shapes $\theta$ and $\widetilde\theta$. An inverse bound of the
form $d(f,g)\ge c\Delta^R e(\theta,\widetilde\theta)$ gives
\[
 L_w\lesssim d(f,g)\Delta^{-R},\qquad
 L_\mu\lesssim d(f,g)\Delta^{-(R-1)},\qquad
 L_\Sigma\lesssim d(f,g)\Delta^{-(R-2)}.
\]
Thus the separation powers for the weights, means and covariances
are $R$, $R-1$ and $R-2$, respectively. A H\"older exponent
describes the power of the density error, as in
$W_1\le C d(f,g)^{1/R}$.

We call a separation power sharp if no smaller power holds
uniformly on the stated class or normalized neighborhood, with
the other powers fixed when several scales occur. Sharpness of
a H\"older exponent rules out a larger exponent. These statements
concern deterministic inverse bounds. Section~\ref{sec:statistics}
treats minimax lower bounds.

\subsection{Heat expansions and the meaning of the order}\label{subsec:heatexpansions}

Which power of $\Delta$ governs the recovery of a normalized
shape? The difficulty is that a change in covariance can cancel
the second-order effect of a change in mean. Indeed, for a symmetric
matrix $H$, the directional derivative of the Gaussian density
with respect to $\Sigma$ satisfies the heat equation
\begin{equation}\label{eq:matrixheat}
 D_\Sigma[H]\ph_p
 =\frac12\sum_{r,s=1}^pH_{rs}
                   \partial_{\mu_r}\partial_{\mu_s}\ph_p.
\end{equation}
In upper-triangular coordinates, the derivative with respect to
$\Sigma_{rr}$ is $\partial_{\mu_r}^2\ph_p/2$. For $r<s$, varying
$\Sigma_{rs}$ changes two symmetric entries, giving
$\partial_{\mu_r}\partial_{\mu_s}\ph_p$.

\paragraph{Heat moments.}
For $a,t\in\R^p$ and $B\in\mathbb S_p$, define the heat polynomials
and the corresponding moments of a normalized shape by
\begin{equation}\label{eq:mdheatpoly}
 e^{a^{\mathsf T}t+t^{\mathsf T}Bt/2}
 =\sum_{\alpha\in\mathbb N_0^p}\poly_\alpha(a,B)\frac{t^\alpha}{\alpha!},
 \qquad
 \Mom_\alpha(\theta)=\sum_iw_i\poly_\alpha(a_i,B_i).
\end{equation}
For $B$ positive semidefinite, $\poly_\alpha(a,B)$ is the
$\alpha$th moment of $N(a,B)$. The polynomial remains well defined
for indefinite $B$. Replacing $t$ by $\Delta t$ in
\eqref{eq:mdheatpoly} gives
$\poly_\alpha(\Delta a,\Delta^2 B)=\Delta^{|\alpha|}\poly_\alpha(a,B)$.
We call $|\alpha|$ the \emph{heat order}.

For each fixed integer $R\ge1$ and all sufficiently small $\Delta$,
Lemma~\ref{lem:mdanalytic} gives the density expansion
\begin{equation}\label{eq:mainheatexpansion}
 p_{\theta,\Delta}
   =\sum_{|\alpha|\le R}\frac{\Delta^{|\alpha|}}{\alpha!}
       \Mom_\alpha(\theta)\partial_m^\alpha
                          \ph_p(\cdot;m,\Sigma_c)
       +\mathcal R_{R,\Delta}(\theta).
\end{equation}
There exists $\Delta_{\rm an}>0$, depending only on the compact
sets of centers and shapes, such that for $0<\Delta\le\Delta_{\rm an}$,
\[
 \|\mathcal R_{R,\Delta}(\theta)
          -\mathcal R_{R,\Delta}(\widetilde\theta)\|_2
       \le C_R\Delta^{R+1}e(\theta,\widetilde\theta).
\]
Thus, if two shapes agree in their heat moments through order
$R-1$, the first possible difference in their expansions occurs
at order $\Delta^R$. We use this observation to construct pairs
of mixtures that establish sharpness.

\paragraph{Recovery from heat moments.}
For the inverse bound, we use an exact identity.
By Lemma~\ref{lem:heatoperator}, the polynomial
$Q_\alpha(x)=\poly_\alpha(x-m,-\Sigma_c)$ satisfies
\[
 \int Q_\alpha(x)(p_{\theta,\Delta}-p_{\widetilde\theta,\Delta})(x)\,dx
 =\Delta^{|\alpha|}
       \{\Mom_\alpha(\theta)-\Mom_\alpha(\widetilde\theta)\}.
\]
For $|\alpha|\le R$, Lemma~\ref{lem:rawLtwo} bounds the absolute
value of the left-hand side by
$C_R d(p_{\theta,\Delta},p_{\widetilde\theta,\Delta})$.
Hence, if the moments through order $R$ admit a Lipschitz inverse
up to relabeling on the class under consideration, then
\[
 d(p_{\theta,\Delta},p_{\widetilde\theta,\Delta})
 \ge c\Delta^R e(\theta,\widetilde\theta).
\]
This bound holds for every $0<\Delta\le1$ for which both parameter
lists lie in $\Theta_p$ (Lemma~\ref{lem:generaltransfer}).

In one dimension, write $\ph_{m,v}=\ph_1(\cdot;m,v)$. The heat
equation becomes $\partial_v\ph_{m,v}=\partial_m^2\ph_{m,v}/2$,
and \eqref{eq:mdheatpoly} reduces to
\begin{equation}\label{eq:heatpolys}
 \poly_r(a,b)=r!\sum_{\alpha+2\beta=r}
           \frac{a^\alpha b^\beta}{\alpha!\beta!2^\beta},
 \qquad
 \Mom_r(\theta)=\sum_iw_i\poly_r(a_i,b_i).
\end{equation}
In particular, $\poly_2(a,b)=a^2+b$. For two equally weighted
components with $a=\pm1$ and $b=-1$, the second heat moment vanishes,
as do the odd moments by symmetry. Since
$\poly_4(a,b)=a^4+6a^2b+3b^2$, the fourth heat moment is $-2$.
The next example gives the corresponding density expansion along
any direction in $\R^p$.

\begin{example}[Cancellation of the second heat order]\leavevmode\label{ex:heatcancel}
Let $f_0=\ph_p(\cdot;m,\Sigma_0)$ for an interior point
$(m,\Sigma_0)\in\Theta_p$, and fix a unit vector $u\in\R^p$.
For sufficiently small $|t|$, splitting the mean symmetrically
while keeping the covariance fixed gives
\[
 g_t=\tfrac12\ph_p(\cdot;m+tu,\Sigma_0)
       +\tfrac12\ph_p(\cdot;m-tu,\Sigma_0),\qquad
 g_t-f_0=\frac{t^2}{2}(u^{\mathsf T}\partial_m)^2f_0
                                      +O_{L^2}(t^4).
\]
Now reduce the common covariance by $t^2uu^{\mathsf T}$ and set
\[
 f_t=\tfrac12\ph_p(\cdot;m+tu,\Sigma_0-t^2uu^{\mathsf T})
       +\tfrac12\ph_p(\cdot;m-tu,\Sigma_0-t^2uu^{\mathsf T}).
\]
This adjustment cancels the term of order $t^2$. The fourth heat
moment in the direction $u$ gives the coefficient $-2/4!=-1/12$,
so that
\begin{equation}\label{eq:heatcancel}
 f_t-f_0=-\frac{t^4}{12}(u^{\mathsf T}\partial_m)^4
                  \ph_p(\cdot;m,\Sigma_0)+O_{L^2}(t^6).
\end{equation}
For $\zeta=u^{\mathsf T}\Sigma_0^{-1}u$, as $t\to0$ we have
\begin{equation}\label{eq:heatcancelhellingerconstants}
 \frac{h(g_t,f_0)}{t^2}\longrightarrow\frac{\zeta}{4},
 \qquad
 \frac{h(f_t,f_0)}{t^4}\longrightarrow\frac{\zeta^2}{4\sqrt3}.
\end{equation}
Both splits move the mean distribution by $|t|$ in $W_1$.
Changing the covariance by $t^2$ in Frobenius norm reduces both
the $L^2$ and Hellinger distances from order $t^2$ to order $t^4$.
Here $2|t|$ is the gap between the fitted means. The true mixing
measure has a single atom, so its capped separation is one by
Definition~\ref{def:delta}. Appendix~\ref{proof:heatcancel}
gives the proof.
\end{example}

\section{Shared variance in the exact-specified setting}\label{sec:shared}

In the exact-specified setting ($k=k_0$) with an unknown common covariance,
let $(G,\Sigma)$ denote the true mixture and
$(\widetilde G,\widetilde\Sigma)$ the fitted mixture. We bound
$d(p_{G,\Sigma},p_{\widetilde G,\widetilde\Sigma})$ from below in terms of
$W_1(G,\widetilde G)$ and $\|\Sigma-\widetilde\Sigma\|_F$.
For clusters separated by a fixed positive distance,
Section~\ref{subsec:sharedmulti} shows that the separation power
for covariance recovery depends on the smallest cluster size, while
the power for mean recovery depends on both the smallest and largest
cluster sizes. Section~\ref{subsec:sharedunstructured} treats arbitrary
configurations of the true means.

\subsection{Multi-cluster regime}\label{subsec:sharedmulti}\label{subsec:groupsetting}

Let $G=\sum_{j=1}^{k_0}w_j\delta_{\mu_j}$ have distinct means
and positive weights. Fix a partition of its support as in
Definition~\ref{def:multicluster}. Since the covariance is common
to all components, the separation between clusters is measured
in Euclidean distance. We denote the smallest and largest cluster
sizes by
\[
 s_-=\min_{1\le\ell\le L}s_\ell,\qquad
 s_+=\max_{1\le\ell\le L}s_\ell .
\]

\paragraph{Comparison with a fitted mixture.}
For a known common covariance, \citet[Theorems~1(b) and~2(b)]{nguyen2026geometry}
give global bounds on $W_1(G,\widetilde G)$ for a single cluster
and for several separated clusters, respectively. Under their
assumptions on the true means, both bounds hold for any allocation
of the $k_0$ fitted atoms. They extend to fits with fewer atoms
by continuity. Indeed, add the missing atoms at distinct unused
true means and rescale the original weights proportionally.
As the total mass of the added atoms tends to zero, both $W_1$
and the Hellinger distance between the mixture densities converge
to their values for the original fit.

When the common covariance is unknown, we use a smallest cluster
to recover it. The role of the fitted allocation is clearest for
a singleton.
If both mixtures place one atom in that cluster, the conditional
covariance of the observations equals the common covariance in
each mixture. If the fit splits the atom, the spread of the fitted
means can offset a decrease in the common covariance.

For example, take $p=1$, $0<b<M$ and
$\underline v<v<\overline v$. Write
$S_m(t)=(\delta_{m-t}+\delta_{m+t})/2$ and consider the true
and fitted measures
\[
 G=\tfrac12\delta_0+\tfrac14\delta_b+\tfrac14 S_b(\Delta),
 \qquad
 \widetilde G=\tfrac12 S_0(\Delta/\sqrt{2})+\tfrac12 S_b(\Delta).
\]
For sufficiently small $\Delta$, the two true clusters $\{0\}$ and
$\{b-\Delta,b,b+\Delta\}$ are at distance $b-\Delta\ge b/2$.
Thus Definition~\ref{def:multicluster} holds with $D_0=b/2$.
Both measures have four atoms and assign mass $1/2$ to each
cluster. The allocation changes from $(1,3)$ to $(2,2)$, and
the variances of the means within the two
clusters change from $(0,\Delta^2/2)$ to $(\Delta^2/2,\Delta^2)$.
Thus taking $\widetilde v=v-\Delta^2/2$ preserves the variance of the
observations within each cluster. By symmetry about the respective
centers, the first and third centered moments vanish. The expansions
in \eqref{eq:mainheatexpansion} therefore agree through degree
three in each cluster, giving
\[
 d(p_{G,v},p_{\widetilde G,\widetilde v})=O(\Delta^4),
 \qquad |v-\widetilde v|=\Delta^2/2.
\]
For the first bound, use the remainders in
Lemma~\ref{lem:mdanalytic} and, for Hellinger distance,
\eqref{eq:Hellweighted} within each cluster and convexity of
squared Hellinger distance under mixing. Since $s_-=1$, the
covariance bound in Theorem~\ref{thm:sharedmulti}(i) would require
$|v-\widetilde v|\lesssim d(p_{G,v},p_{\widetilde G,\widetilde v})$, which fails as
$\Delta\downarrow0$.

We therefore require $\widetilde G$ to have exactly $s_\ell$ atoms in
cluster $\ell$. This also permits the matching in
Theorem~\ref{thm:sharedmulti}(ii). Section~\ref{subsec:sharedunstructured}
treats arbitrary fits with bounds depending on the total budget.

As in Example~\ref{ex:heatcancel}, this cancellation motivates
measuring mean displacements in units of $\Delta$ and covariance
increments in units of $\Delta^2$. By the Gaussian heat
equation~\eqref{eq:matrixheat}, the normalized heat moment of order
$r$ then enters \eqref{eq:mainheatexpansion} with a factor $\Delta^r$.

For distinct centers $m_1,\ldots,m_L\in\R^p$ and a common scale
$\Delta\in(0,1]$, write
\begin{equation}\label{eq:sharedclusterpair}
 \begin{aligned}
 G&=\sum_{\ell=1}^L\sum_{i=1}^{s_\ell} w_{\ell i}\delta_{\mu_{\ell i}},
 &\mu_{\ell i}&=m_\ell+\Delta a_{\ell i},\\
 \widetilde G&=\sum_{\ell=1}^L\sum_{i=1}^{s_\ell}\widetilde w_{\ell i}
                     \delta_{\widetilde\mu_{\ell i}},
 &\widetilde\mu_{\ell i}&=m_\ell+\Delta\widetilde a_{\ell i}.
 \end{aligned}
\end{equation}
The means indexed by $\ell$ in the first line form $\mathcal C_\ell$.
The common covariance is $\Sigma$ in the true mixture and
$\widetilde\Sigma=\Sigma+\Delta^2 B$ in the fit. The weights sum to one
in each mixture. Assumption~\ref{ass:parameters} applies to the
physical parameters. In cluster $\ell$, we apply
Assumption~\ref{ass:normalized} to each of the two lists
\[
 (w_{\ell i},a_{\ell i},0)_{i=1}^{s_\ell},\qquad
 (\widetilde w_{\ell i},\widetilde a_{\ell i},B)_{i=1}^{s_\ell}.
\]
The weights here are the original mixture weights, so the two
lists may have different total masses. Both lists belong to a
fixed compact class of normalized configurations. In a smallest
cluster, Lemma~\ref{lem:mdmomentinverse} therefore bounds $\|B\|_F$
by the discrepancies in heat moments through degree $2s_-$, with
a constant independent of $\Delta$. This bound holds even when
the two normalized configurations are far apart.

\paragraph{The cluster scale and the minimum separation.}
The scale $\Delta$ in \eqref{eq:sharedclusterpair} describes the
spread of the means within each cluster. By
Assumption~\ref{ass:normalized}, every within-cluster gap in
either mixture lies in $[a_*\Delta,2A\Delta]$. For $L\ge2$ and $\ell\ne h$,
Definition~\ref{def:multicluster} and the triangle inequality give
\[
 \|m_\ell-m_h\|_2\ge D_0-2A\Delta,\qquad
 \|\widetilde\mu_{\ell i}-\widetilde\mu_{h j}\|_2\ge D_0-4A\Delta .
\]
Both gaps are at least $D_0/2$ when $\Delta\le D_0/(8A)$.

Suppose $s_+\ge2$. For $L\ge2$ and $\Delta$ in this range,
every within-cluster gap is at most $D_0/4$. A closest pair of
true means must therefore lie in the same cluster. This also holds
for $L=1$. In either case,
\[
 a_*\Delta\le\Delta_{\rm sep}(G)
 =\Delta\min_{\ell:\,s_\ell\ge2}\ \min_{1\le i<j\le s_\ell}
          \|a_{\ell i}-a_{\ell j}\|_2
 \le 2A\Delta.
\]
Thus $\Delta\asymp\Delta_{\rm sep}(G)$ and each cluster has
diameter at most $(2A/a_*)\Delta_{\rm sep}(G)$. If every cluster
is a singleton, the true means admit any scale $0<\Delta\le1$
by taking $m_\ell=\mu_{\ell1}$ and $a_{\ell1}=0$. The bounds on
the fit and the covariance increment still apply at the chosen scale.

\paragraph{Losses.}
Let $W_\ell=\sum_iw_{\ell i}$ and
$\widetilde W_\ell=\sum_i\widetilde w_{\ell i}$ be the true and fitted
cluster masses, which may differ. We compare the individual atoms
by the normalized matching error
\[
 e_\ell=\min_{\pi\in\mathfrak S_{s_\ell}}\sum_{i=1}^{s_\ell}
 \{|w_{\ell i}-\widetilde w_{\ell\pi(i)}|
   +\|a_{\ell i}-\widetilde a_{\ell\pi(i)}\|_2\}.
\]
We measure the covariance error separately. For the global
bounds, define
\[
 r_{\rm loc}=
 \begin{cases}
  \max\{2s_+-2,\,2s_--1\},& s_+\ge2,\\
  0,&s_+=1,
 \end{cases}
 \qquad r_\Sigma=2s_--2.
\]

\begin{theorem}[Shared covariance across clusters]\label{thm:sharedmulti}
Let $k=k_0$ and let $(G,\Sigma)$ and $(\widetilde G,\widetilde\Sigma)$
satisfy Assumption~\ref{ass:parameters}. Suppose the support of
$G$ admits a partition as in Definition~\ref{def:multicluster}
for which \eqref{eq:sharedclusterpair} holds with
$\widetilde\Sigma=\Sigma+\Delta^2 B$. In each cluster, impose
Assumption~\ref{ass:normalized} on both lists of atoms, using the
original mixture weights and the respective covariance increments
$0$ and $B$.

Let $d$ be either the Hellinger or the $L^2$ distance. There exist
$c,C>0$ and $0<\Delta_0\le1$ such that parts~(i) and~(ii) hold
uniformly over all such pairs for $0<\Delta\le\Delta_0$. These
constants depend only on $p$, the cluster sizes, the bounds in
Assumptions~\ref{ass:parameters} and~\ref{ass:normalized} and,
when $L\ge2$, $D_0$. In that case we take $\Delta_0\le D_0/(8A)$.

\begin{enumerate}[label=(\roman*)]
\item \emph{Global recovery.} We have
\begin{equation}\label{eq:sharedmulti}
 d(p_{G,\Sigma},p_{\widetilde G,\widetilde\Sigma})\ge c\left\{\Delta^{r_{\rm loc}}W_1(G,\widetilde G)
              +\Delta^{r_\Sigma}\|\Sigma-\widetilde\Sigma\|_F\right\}.
\end{equation}

\item \emph{Recovery within each cluster.} For every $\ell$,
the cluster masses satisfy
\[
 |W_\ell-\widetilde W_\ell|
 \le C d(p_{G,\Sigma},p_{\widetilde G,\widetilde\Sigma}).
\]
If $s_\ell\ge2$, then
\[
 e_\ell\le C d(p_{G,\Sigma},p_{\widetilde G,\widetilde\Sigma})\Delta^{-q_\ell},\qquad
 q_\ell=\max\{2s_\ell-1,\,2s_-\}.
\]
If $s_\ell=1$, then
\[
 \|\mu_{\ell1}-\widetilde\mu_{\ell1}\|_2
 \le C d(p_{G,\Sigma},p_{\widetilde G,\widetilde\Sigma}).
\]

\item \emph{Sharpness of the global bounds.}
In the full covariance model, fix distinct centers $m_1,\ldots,m_L$
in the interior of the mean ball and an interior covariance
$\Sigma$. Let $G_\Delta$ be the true measure in
\eqref{eq:sharedclusterpair} with fixed weights and
$a_{\ell i}=z_{\ell i}u$ for fixed scalars $z_{\ell i}$ and a
fixed unit vector $u$. Suppose the true weights and normalized
means satisfy the bounds in Assumption~\ref{ass:normalized}
strictly. When $L\ge2$, choose $D_0>0$ so that the true partition
satisfies Definition~\ref{def:multicluster} for all sufficiently
small $\Delta$.

For each $\Delta$, hold $(G_\Delta,\Sigma)$ fixed and let
$\mathcal A_\Delta$ consist of the fits
$(\widetilde G,\widetilde\Sigma)$ satisfying the hypotheses of
part~(i) at these centers and this scale, with
$d(p_{G_\Delta,\Sigma},p_{\widetilde G,\widetilde\Sigma})>0$.
Then, as $\Delta\downarrow0$,
\[
 \begin{aligned}
 \sup_{(\widetilde G,\widetilde\Sigma)\in\mathcal A_\Delta}
       \frac{W_1(G_\Delta,\widetilde G)}{d(p_{G_\Delta,\Sigma},p_{\widetilde G,\widetilde\Sigma})}
       &\asymp \Delta^{-r_{\rm loc}},\\
 \sup_{(\widetilde G,\widetilde\Sigma)\in\mathcal A_\Delta}
       \frac{\|\Sigma-\widetilde\Sigma\|_F}{d(p_{G_\Delta,\Sigma},p_{\widetilde G,\widetilde\Sigma})}
       &\asymp \Delta^{-r_\Sigma}.
 \end{aligned}
\]
The constants in these comparisons may depend on the reference
configuration.
\end{enumerate}
\end{theorem}

The proof of Theorem~\ref{thm:sharedmulti} is given in
Appendix~\ref{proof:sharedmulti}.

Part~(i) relates the two separation powers to different features
of the partition. A smallest cluster determines the power
$2s_--2$ for the common covariance. If at least one cluster is
a singleton, the covariance error is bounded linearly by
$d(p_{G,\Sigma},p_{\widetilde G,\widetilde\Sigma})$, independently
of the gaps in the other clusters. For the mean
distribution, equal cluster sizes $s\ge2$ give $r_{\rm loc}=2s-1$,
whereas unequal sizes give $r_{\rm loc}=2s_+-2$. When $s_+\ge2$,
we may replace $\Delta$ by $\Delta_{\rm sep}(G)$ in the rates
in all three parts, up to constants.

Part~(ii) distinguishes recovery of a cluster's total mass from
recovery of its individual atoms. The mass error is linear in the
density distance for every cluster. Within a nonsingleton cluster
$\ell$, the proof uses moments through degree $2s_-$ to recover
the common covariance and through degree $2s_\ell-1$ to recover
the weights and means given that covariance
(Lemma~\ref{lem:mdmomentinverse}). The larger degree determines
$q_\ell$. Under a permutation attaining $e_\ell$, the individual
weight errors are at most
$C d(p_{G,\Sigma},p_{\widetilde G,\widetilde\Sigma})\Delta^{-q_\ell}$.
The corresponding mean errors gain a factor of $\Delta$ when
we return to the original coordinates.

To see how these local bounds yield the mean-distribution bound
in part~(i), transport the mass common to the two mixtures within
each cluster and move the excess mass between clusters. This gives
\[
 W_1(G,\widetilde G)\lesssim
 \sum_{\ell=1}^L |W_\ell-\widetilde W_\ell|
 +\Delta\sum_{\ell=1}^L e_\ell .
\]
A singleton contributes at most $C d(p_{G,\Sigma},p_{\widetilde G,\widetilde\Sigma})$.
For $s_+\ge2$, the largest value of $q_\ell-1$ among the
nonsingleton clusters is precisely $r_{\rm loc}$.

\hyperref[proof:sharedmultisharp]{Part~(iii)} shows that neither separation power in
\eqref{eq:sharedmulti} can be reduced on the stated class.
At each scale the true mixture is fixed, and only the fit varies
in the two suprema. Different fits may attain the two orders.
These comparisons establish deterministic sharpness.
Theorem~\ref{thm:statsharedcluster}(ii) uses the same perturbations
as pairs of possible truths to derive minimax lower bounds for
prescribed clusters.

\paragraph{Example.}
In one dimension, fix $0<b<M/2$ and take
\[
 \mathcal C_1=\{-b\},\qquad
 \mathcal C_2=\{0,\Delta\},\qquad
 \mathcal C_3=\{b-\Delta,b,b+\Delta\}.
\]
For $0<\Delta\le1\wedge(b/4)$, the closest true means are
$\Delta$ apart, and the distance between any two clusters is at
least $b-2\Delta\ge b/2$. Thus Definition~\ref{def:multicluster}
holds with $D_0=b/2$. Take centers $-b,0,b$, equal true weights
and an interior variance. The bounds on the true weights and
normalized means are strict for $w_*<1/6$, $a_*<1$ and $A>1$.

For an admissible fit and sufficiently small $\Delta$, part (ii)
bounds the matched mean errors in the three clusters, respectively,
by constant multiples of
\[
 d(p_{G,\Sigma},p_{\widetilde G,\widetilde\Sigma}),\qquad
 \Delta^{-2}d(p_{G,\Sigma},p_{\widetilde G,\widetilde\Sigma}),\qquad
 \Delta^{-4}d(p_{G,\Sigma},p_{\widetilde G,\widetilde\Sigma}).
\]
The singleton controls the common variance to order
$d(p_{G,\Sigma},p_{\widetilde G,\widetilde\Sigma})$, while the three-atom cluster
determines the global bound
$W_1(G,\widetilde G)\lesssim\Delta^{-4}d(p_{G,\Sigma},p_{\widetilde G,\widetilde\Sigma})$.
Part (iii) shows that both global powers are sharp for this family.

\begin{remark}[One cluster under shared covariance]\label{rem:sharedcluster}
For $L=1$ the separation condition in
Definition~\ref{def:multicluster} is vacuous and both cluster
masses equal one. If $k_0\ge2$, then $s_-=s_+=k_0$ and
$q_1=2k_0$. Taking the true covariance as the reference gives
$E_\Delta^{\rm sh}=e_1+\|B\|_F$. Hence parts~(i) and~(ii) of
Theorem~\ref{thm:sharedmulti} imply, for $0<\Delta\le\Delta_0$,
\begin{equation}\label{eq:sharedcluster}
 \begin{aligned}
 d(p_{G,\Sigma},p_{\widetilde G,\widetilde\Sigma})
 &\ge c\Delta^{2k_0} E_\Delta^{\rm sh}\\
 &=c\{\Delta^{2k_0}L_w+\Delta^{2k_0-1}L_\mu+\Delta^{2k_0-2}L_\Sigma\}.
 \end{aligned}
\end{equation}
Lemmas~\ref{lem:mdmomentinverse} and~\ref{lem:generaltransfer} extend
\eqref{eq:sharedcluster} to every physically admissible
$0<\Delta\le1$ and allow the raw-moment discrepancy
$\mathfrak m_{2k_0}(p_{G,\Sigma},p_{\widetilde G,\widetilde\Sigma})$
in place of $d(p_{G,\Sigma},p_{\widetilde G,\widetilde\Sigma})$.
Both mixtures may range
over the shared class in Definition~\ref{def:cluster} with a
common center and scale. Indeed, for covariance increments $B_0$
and $B_1$, recentering at the first covariance replaces these
increments by $0$ and $B_1-B_0$, with $\|B_1-B_0\|_F\le2A$.

For $k_0=2$, the powers for weights, means and covariance are
$4$, $3$ and $2$, respectively. For $k_0=1$, the first two raw
moments give a linear bound on $L_\mu+L_\Sigma$ for either
density distance or $\mathfrak m_2$.
For $k_0\ge2$, the heat order $2k_0$ and the mean and covariance
powers $2k_0-1$ and $2k_0-2$ are sharp on interior full-covariance
classes. The curve used to prove Theorem~\ref{thm:sharedmulti}(iii)
in Appendix~\ref{proof:sharedmultisharp} applies at every interior
scalar reference with distinct means. Collinear embeddings establish
worst-case sharpness in higher dimensions.
\end{remark}

\subsection{Unstructured}\label{subsec:sharedunstructured}

The true means may now approach one another at different rates.
Only their smallest gap enters the bounds. The fitted weights
and gaps may be arbitrarily small.

\begin{theorem}[Separation-dependent recovery with a shared covariance]
\label{thm:sharedglobal}
Let $k=k_0\ge2$ and let $(G,\Sigma)$ and
$(\widetilde G,\widetilde\Sigma)$ satisfy Assumption~\ref{ass:parameters}.
Suppose the true measure $G$ satisfies Assumption~\ref{ass:trueweights}
and the fit $\widetilde G$ has at most $k_0$ atoms. Put
$\Delta=\Delta_{\rm loc}(G)$ as in \eqref{eq:mdlocsep}.
For $d$ equal to the Hellinger or the $L^2$ distance, we have
\begin{align}
 W_1(G,\widetilde G)
 &\le C\min\left\{
 \frac{d(p_{G,\Sigma},p_{\widetilde G,\widetilde\Sigma})}{\Delta^{2k_0-1}},
 d(p_{G,\Sigma},p_{\widetilde G,\widetilde\Sigma})^{1/(2k_0)}\right\},
                                      \label{eq:sharedW}\\
 \|\Sigma-\widetilde\Sigma\|_F
 &\le C\min\left\{
 \frac{d(p_{G,\Sigma},p_{\widetilde G,\widetilde\Sigma})}{\Delta^{2k_0-2}},
 d(p_{G,\Sigma},p_{\widetilde G,\widetilde\Sigma})^{1/k_0}\right\}.
                                      \label{eq:sharedv}
\end{align}
The terms linear in the density distance give the inverse bound
\begin{equation}\label{eq:sharedcombined}
 d(p_{G,\Sigma},p_{\widetilde G,\widetilde\Sigma})\ge c\{\Delta^{2k_0-1}W_1(G,\widetilde G)
       +\Delta^{2k_0-2}\|\Sigma-\widetilde\Sigma\|_F\}.
\end{equation}
All three inequalities hold with
$\mathfrak m_{2k_0}(p_{G,\Sigma},p_{\widetilde G,\widetilde\Sigma})$
in place of $d(p_{G,\Sigma},p_{\widetilde G,\widetilde\Sigma})$.
The constants depend only on $p$, $k_0$, $w_*$ and the bounds in
Assumption~\ref{ass:parameters}.

\emph{Sharpness.} The powers $2k_0-1$ and $2k_0-2$ in
\eqref{eq:sharedcombined} are sharp on full-covariance classes
containing the interior perturbations of Remark~\ref{rem:sharedcluster}.
The H\"older exponents in \eqref{eq:sharedW} and \eqref{eq:sharedv}
are sharp when the true weight constraint admits the $k_0$-node
Gaussian quadrature weights.
\end{theorem}

The proof is in Appendix~\ref{proof:sharedglobal}. The constructions
for the separation powers and the H\"older exponents appear in
Appendices~\ref{proof:sharedmultisharp} and~\ref{proof:sharedquadrature},
respectively.

For fixed $\Delta>0$, both errors are bounded by a constant times
the density distance. The two terms in each minimum agree when
\[
 d(p_{G,\Sigma},p_{\widetilde G,\widetilde\Sigma})=\Delta^{2k_0}.
\]
At this threshold, the bounds on the mean and covariance errors
are of orders $\Delta$ and $\Delta^2$, respectively. The linear
terms give the sharper bounds below the threshold and the
H\"older terms above it.

The alternatives in Remark~\ref{rem:sharedcluster} attain these
orders simultaneously. Substituting them into
\eqref{eq:sharedcombined} shows why decreasing either separation
power would violate the inequality as $\Delta\to0$.

Theorem~\ref{thm:sharedmulti} can improve these powers when the clusters
remain separated and the fit has the prescribed allocation.
For scalar variance, Lemma~\ref{lem:wuonesided} recovers the same
variance power from the comparisons of \citet{wu2020}. The proof
here uses projections to obtain linear recovery of the mean
distribution and to compare two full covariance matrices without
imposing an ordering on them.

\begin{remark}[Diagonal and isotropic covariance restrictions]\label{rem:isotropicextension}
All upper bounds remain valid under a diagonal restriction or under
$\Sigma_i=v_iI_p$. These two restrictions have different implications
for sharpness. The scalar embedding in Lemma~\ref{lem:embedding} uses
$\Sigma_i=\operatorname{diag}(v_i,v_\perp,\ldots,v_\perp)$.
Consequently every lower bound obtained from that embedding remains
valid with unknown diagonal covariances. In particular, the global
transport exponents for both models, the unequal-budget exponents,
and the global unshared minimax rates remain sharp in the diagonal
models. A moment estimator restricted to the compact diagonal class
has the same upper bounds.

For $p\ge2$, the same embedding generally leaves the isotropic
model. If the means are confined to a known proper affine subspace
and the shared covariance is $vI_p$, any unit projection orthogonal
to that subspace is a single Gaussian with known mean and unknown
variance. Its variance has a separation-independent linear inverse.
Thus a shared scalar variance in several dimensions can be easier
than an unrestricted covariance, and the stated lower constructions
do not establish optimality in every isotropic model.
\end{remark}

\section{Unshared variance in the exact-specified setting}\label{sec:free}

We now allow each component to have its own unknown covariance
matrix and keep the fitted budget at $k=k_0$. Two components with
the same mean may then be distinguished by their covariances.
We measure separation by the heat distance $\rho$ in \eqref{eq:rho}.

In the multi-cluster regime, the number of components in a cluster
determines a uniform bound on the number of moments needed for
recovery. We show how the relative positions of the means and
covariances can reduce this number. In the unstructured regime,
we allow arbitrary configurations of the true and fitted atoms.

\subsection{Multi-cluster regime}\label{subsec:freemulti}

How does the difficulty of recovering a cluster depend on the
relative positions of its components? On the line, two components
at heat distance $\Delta$ may have a common mean and variances
that differ by $\Delta^2$, or a common variance and means that
differ by $\Delta$. In the first case, local recovery requires
moments through degree six. In the second, degree five suffices.
We first give sharp bounds that hold uniformly over the normalized
class. We then determine when the geometry of a given cluster
permits a smaller local order.

\subsubsection{Inverse bounds and sharpness}\label{subsubsec:freebounds}

Let $F$ be a mixing measure with $k_0$ distinct atoms
$(\mu_i,\Sigma_i)$ of positive weight. Fix a partition of its
support as in Definition~\ref{def:multicluster}. Here the heat
distance $\rho$ in \eqref{eq:rho} measures separation between
mean--covariance pairs. Thus $s_\ell$ counts the distinct pairs
in $\mathcal C_\ell$, even if several have the same mean.

\paragraph{Comparison with a fitted mixing measure.}
As in Section~\ref{subsec:sharedmulti}, we impose a separate
condition on the allocation of the fitted atoms. We require
$\widetilde F$ to have exactly $s_\ell$ atoms in the cluster
corresponding to $\mathcal C_\ell$. Write
\begin{equation}\label{eq:freeclusterpair}
 \begin{aligned}
 F&=\sum_{\ell=1}^L W_\ell F_\ell,
 & F_\ell&=\sum_{i=1}^{s_\ell}q_{\ell i}
                   \delta_{(\mu_{\ell i},\Sigma_{\ell i})},\\
 \widetilde F&=\sum_{\ell=1}^L\widetilde W_\ell\widetilde F_\ell,
 &\widetilde F_\ell&=\sum_{i=1}^{s_\ell}\widetilde q_{\ell i}
                   \delta_{(\widetilde\mu_{\ell i},\widetilde\Sigma_{\ell i})}.
 \end{aligned}
\end{equation}
The cluster masses $W_\ell$ and $\widetilde W_\ell$ may differ.
Within each cluster, $F_\ell$ and $\widetilde F_\ell$ are probability
measures with conditional weights $q_{\ell i}$ and $\widetilde q_{\ell i}$,
respectively, and $\supp F_\ell=\mathcal C_\ell$.

To compare the two contributions to the density, we expand each
about the same center $c_\ell=(m_\ell,\Sigma_\ell)$. At scale
$0<\Delta\le1$, the normalized coordinates in \eqref{eq:normalization}
are given by
\[
 \begin{aligned}
 \mu_{\ell i}&=m_\ell+\Delta a_{\ell i},
 &\Sigma_{\ell i}&=\Sigma_\ell+\Delta^2 B_{\ell i},\\
 \widetilde\mu_{\ell i}&=m_\ell+\Delta\widetilde a_{\ell i},
 &\widetilde\Sigma_{\ell i}&=\Sigma_\ell+\Delta^2\widetilde B_{\ell i}.
 \end{aligned}
\]
In Section~\ref{subsec:sharedmulti}, the moments of a smallest
cluster suffice to control the common covariance. Here we must
recover the covariance increments separately in each cluster.

\paragraph{The cluster scale and the minimum separation.}
By Assumption~\ref{ass:normalized}, every atom in cluster $\ell$
of either mixture lies within heat distance $(A+\sqrt A)\Delta$
of $c_\ell$. The heat distance between two distinct atoms of the
same mixture in that cluster lies in
$[a_*\Delta,2(A+\sqrt A)\Delta]$. For $L\ge2$, take
$\Delta\le D_0/\{4(A+\sqrt A)\}$. Every such gap is then at most
$D_0/2$, while Definition~\ref{def:multicluster} separates
true atoms in different clusters by at least $D_0$.

If at least one cluster contains two or more atoms, a closest
pair of true atoms therefore lies in the same cluster. This
also holds for $L=1$. In either case,
\[
 a_*\Delta\le\Delta_{\rm sep}(F)\le 2(A+\sqrt A)\Delta.
\]
If every cluster is a singleton, we may center each cluster at
its true atom for any $0<\Delta\le1$. In this case the fitted
atoms must still satisfy the normalized bounds at that scale.

\paragraph{Losses.}
The zeroth coefficient in the expansion of a cluster contribution
is its mass. We therefore measure $|W_\ell-\widetilde W_\ell|$
separately from the error in the conditional distribution.
For $s_\ell\ge2$, denote the normalized shapes of $F_\ell$ and
$\widetilde F_\ell$ by $\theta_\ell$ and $\widetilde\theta_\ell$.
Their matched error, as in \eqref{eq:Efree}, is
\begin{equation}\label{eq:grouploss}
 E_\ell=\min_{\pi\in\mathfrak S_{s_\ell}}\sum_{i=1}^{s_\ell}
 \left\{|q_{\ell i}-\widetilde q_{\ell\pi(i)}|
 +\|a_{\ell i}-\widetilde a_{\ell\pi(i)}\|_2
 +\|B_{\ell i}-\widetilde B_{\ell\pi(i)}\|_F\right\}.
\end{equation}
Write $L_{w,\ell},L_{\mu,\ell},L_{\Sigma,\ell}$ for the errors
in \eqref{eq:coordinatelosses} under the same matching, using
conditional weights and the original means and covariances.
For a singleton we compare its mean and covariance directly.

\paragraph{Moment orders.}
For a cluster of $s\ge2$ components, moments through degree
$4s-2$ suffice uniformly. To see why this order can be necessary,
consider again two components with a common mean. If we vary
the mixing proportion and the two variances, all odd moments
about the common mean remain zero. Up to degree five, only
the second and fourth moments can detect changes in these three
parameters. Their differential therefore has a nontrivial kernel.

More generally, we ask whether every nonzero infinitesimal change
in the normalized parameters changes some moment through degree $R$.
For a normalized shape $\theta$ with $s$ components, let
$J_R^{(p)}(\theta)$ be the Jacobian of
$(\Mom_\alpha(\theta):1\le|\alpha|\le R)$ with respect to the
first $s-1$ conditional weights, all mean coordinates and the
upper-triangular entries of all covariance increments. The last
weight is one minus the sum of the others. We use Euclidean norms
in these coordinates and write
\[
 \sigma_{\min}(J)=\inf_{\|u\|_2=1}\|Ju\|_2 .
\]
We call $\theta$ \emph{regular for order $R$} if
$J_R^{(p)}(\theta)$ has full column rank. A uniform local bound
requires a positive lower bound on its smallest singular value.
When $p=1$, write $J_R=J_R^{(1)}$. The matrix $J_{3s-1}$ is
square since there are $3s-1$ independent parameters.

\begin{theorem}[Sharp recovery bounds within separated clusters]\label{thm:freemulti}
Let $k=k_0$ and let $F$ and $\widetilde F$ satisfy
Assumption~\ref{ass:parameters}. Suppose the support of $F$
admits a partition as in Definition~\ref{def:multicluster}
for which \eqref{eq:freeclusterpair} holds. For each $\ell$,
assume $W_\ell,\widetilde W_\ell\ge w_0>0$ and let
$F_\ell,\widetilde F_\ell$ be normalized clusters of size $s_\ell$
as in Definition~\ref{def:cluster}, with a common center $c_\ell$.
Use the same scale $\Delta$ for all clusters and impose the weight
bound in Assumption~\ref{ass:normalized} on the conditional weights
$q_{\ell i},\widetilde q_{\ell i}$. Let $d$ be either the
Hellinger or the $L^2$ distance.

\begin{enumerate}[label=(\roman*)]
\item \emph{Uniform bounds.} Set $R_\ell=4s_\ell-2$ for each
$\ell$ with $s_\ell\ge2$. There exist $c>0$ and
$0<\Delta_0\le1$ such that, uniformly over all such pairs and
$0<\Delta\le\Delta_0$,
\begin{equation}\label{eq:freemulti}
 \begin{aligned}
 d(p_F,p_{\widetilde F})\ge c\bigg\{&
 \sum_{\ell=1}^L|W_\ell-\widetilde W_\ell|
 +\sum_{\ell:s_\ell\ge2}\Delta^{R_\ell}E_\ell\\
 &+\sum_{\ell:s_\ell=1}\bigl(\|\mu_{\ell1}-\widetilde\mu_{\ell1}\|_2
 +\|\Sigma_{\ell1}-\widetilde\Sigma_{\ell1}\|_F\bigr)\bigg\}.
 \end{aligned}
\end{equation}

\item \emph{Local bounds.} Select any subset of the nonsingleton
clusters. For each selected cluster $\ell$, fix an integer
$1\le R_\ell<4s_\ell-2$ and a constant $\kappa_\ell>0$. Retain
$R_\ell=4s_\ell-2$ in the other nonsingleton clusters. There
exist $c,\Delta_0>0$ and radii $\eta_\ell>0$ such that
\eqref{eq:freemulti} holds with these orders for
$0<\Delta\le\Delta_0$ whenever, in every selected cluster,
\[
 \sigma_{\min}\bigl(J_{R_\ell}^{(p)}(\theta_\ell)\bigr)
        \ge\kappa_\ell,\qquad E_\ell\le\eta_\ell.
\]

\item \emph{Sharpness of the uniform bounds.}
In the full covariance model, fix the cluster sizes, distinct
centers $c_1,\ldots,c_L$ in the interior of $\Theta_p$ and
positive masses $W_1,\ldots,W_L$ summing to one. There exist
fixed positive constants $A,a_*,w_*,w_0$ and, when $L\ge2$,
$D_0$ for which the following holds. For each $\ell$ with
$s_\ell\ge2$, take the suprema over pairs $F,\widetilde F$
in part~(i) with these centers, masses and scale $\Delta$,
subject to $\widetilde W_j=W_j$ for all $j$,
$\widetilde F_j=F_j$ for $j\ne\ell$ and $d(p_F,p_{\widetilde F})>0$.
Both $F_\ell$ and $\widetilde F_\ell$ may vary. Then, as
$\Delta\downarrow0$,
\[
 \begin{aligned}
 \sup_{F,\widetilde F}
 \frac{L_{w,\ell}}{d(p_F,p_{\widetilde F})}
     &\asymp\Delta^{-(4s_\ell-2)},\\
 \sup_{F,\widetilde F}
 \frac{L_{\mu,\ell}}{d(p_F,p_{\widetilde F})}
     &\asymp\Delta^{-(4s_\ell-3)},\\
 \sup_{F,\widetilde F}
 \frac{L_{\Sigma,\ell}}{d(p_F,p_{\widetilde F})}
     &\asymp\Delta^{-(4s_\ell-4)}.
 \end{aligned}
\]
\end{enumerate}
In part~(i), $c$ and $\Delta_0$ depend only on $p$, the cluster
sizes, the compact set of centers, the bounds in
Assumptions~\ref{ass:parameters} and~\ref{ass:normalized}, $w_0$
and, when $L\ge2$, $D_0$. In part~(ii), the constants may also
depend on the chosen orders and singular value bounds. Each
$\eta_\ell$ can be chosen using only the fixed class bounds,
$R_\ell$ and $\kappa_\ell$. For $L\ge2$, we take
$\Delta_0\le D_0/\{4(A+\sqrt A)\}$ in both parts. The comparison
constants in part~(iii) may depend on the fixed centers, masses
and class bounds.
\end{theorem}

The proof of Theorem~\ref{thm:freemulti} is given in
Appendix~\ref{proof:freemulti}.

Part~(i) controls the mass of every cluster and both parameters of
a singleton linearly in the density distance. For $s_\ell\ge2$,
the identity
$E_\ell=L_{w,\ell}+\Delta^{-1}L_{\mu,\ell}
+\Delta^{-2}L_{\Sigma,\ell}$ gives
\[
 \Delta^{R_\ell}L_{w,\ell}
 +\Delta^{R_\ell-1}L_{\mu,\ell}
 +\Delta^{R_\ell-2}L_{\Sigma,\ell}
 \lesssim d(p_F,p_{\widetilde F}).
\]
The powers for the conditional weights, means and covariances
are therefore $4s_\ell-2$, $4s_\ell-3$ and $4s_\ell-4$.
Only the size of the cluster under consideration enters these
powers. In the shared model, the smallest cluster also enters the
bound through estimation of the common covariance.

Part~(ii) applies separately to each cluster. If the rank and
proximity conditions hold in cluster $\ell$, the three powers
there become $R_\ell$, $R_\ell-1$ and $R_\ell-2$. The fits in
the other clusters need only satisfy the assumptions of part~(i).
Section~\ref{subsubsec:localgeometry} determines the smallest such
order and gives an explicit classification for two components.

Part~(iii) shows that all three powers are sharp over the class in
part~(i), even when the two mixtures agree outside a single
cluster and have the same cluster masses. The proof uses two
constructions in Appendix~\ref{app:constructions}.
Lemma~\ref{lem:commonmeansharp} gives the sharp weight and covariance
powers by varying the weights and variances at a common mean.
Since the mean distribution stays fixed along this curve,
we use Lemma~\ref{lem:allcountmatching} for the mean power.
Its two mixtures agree in their heat moments through degree
$4s_\ell-3$, yet their means differ under every matching.
These comparisons concern the inverse inequality.
Section~\ref{sec:statistics} derives minimax lower bounds by
testing between such alternatives.

Appendix~\ref{app:arbitrarygroups} retains the prescribed groups
and allows the gaps within each group to shrink at different rates.
The individual fitted weights may then approach zero.

\begin{remark}[One cluster with component-specific covariances]\label{rem:freecluster}
For $L=1$ the separation condition in
Definition~\ref{def:multicluster} is vacuous and both cluster
masses equal one. If $k_0\ge2$, then
$E_1=E_\Delta(F,\widetilde F)$. With $R=R_1$,
Theorem~\ref{thm:freemulti}(i)--(ii) gives
$d(p_F,p_{\widetilde F})\ge c\Delta^R E_\Delta(F,\widetilde F)$
for sufficiently small $\Delta$ under the corresponding hypotheses.
For the normalized clusters of Definition~\ref{def:cluster},
Lemmas~\ref{lem:mdmomentinverse} and~\ref{lem:generaltransfer}
extend these bounds to every physically admissible $0<\Delta\le1$.

\emph{Uniform order.} Taking $R=4k_0-2$ gives, for every pair of shapes,
\begin{equation}\label{eq:freeuniform}
 d(p_F,p_{\widetilde F})\ge c\Delta^{4k_0-2}E_\Delta(F,\widetilde F).
\end{equation}
\emph{Regular orders.} If
$\sigma_{\min}(J_R^{(p)}(\theta))\ge\kappa>0$, there are
$c_0,\eta>0$ such that
\begin{equation}\label{eq:freeregular}
 E_\Delta(F,\widetilde F)\le\eta
 \quad\Longrightarrow\quad
 d(p_F,p_{\widetilde F})\ge c_0\kappa\Delta^R E_\Delta(F,\widetilde F).
\end{equation}
For fixed degree and compact bounds, $c_0$ is independent of $\kappa$,
and $\eta$ may depend on $\kappa$. In particular, $R=3k_0-1$ applies
at every reference with $B_1=\cdots=B_{k_0}$ and distinct normalized
means. On compact classes of such references with separated means
and weights bounded below, $\kappa$ can be chosen uniformly.
The candidate covariances may vary independently.

At either order, the corresponding matched comparison implies
\begin{equation}\label{eq:freeW}
 d(p_F,p_{\widetilde F})\ge c\Delta^{R-1}W_1^{\rm par}(F,\widetilde F).
\end{equation}
All three comparisons also hold with $\mathfrak m_R(p_F,p_{\widetilde F})$ in place of
$d(p_F,p_{\widetilde F})$ at the respective order. The constants are uniform over the
specified class or neighborhood, with the stated dependence on the
rank bound in the local case. For $k_0=1$, the physical mean and
covariance errors are bounded linearly by either density distance
or by $\mathfrak m_2$.

\emph{Sharpness.} The uniform powers follow from
Theorem~\ref{thm:freemulti}(iii) with $L=1$. The regular order
$3k_0-1$ and its mean and covariance powers are worst-case sharp
in every fixed dimension on collinear subfamilies with equal
covariances at the reference. The construction for case~(\ref{case:freelocal}) in the proof
of Theorem~\ref{thm:statfreecluster}(ii)
(Appendix~\ref{proof:statfreecluster}) applies at every interior
scalar reference with equal variances and distinct means.
\end{remark}

\subsubsection{Geometry-dependent local orders}\label{subsubsec:localgeometry}

For a sufficiently close fit in normalized coordinates,
Theorem~\ref{thm:freemulti}(ii) permits any order $R_\ell$ at which
the heat-moment Jacobian of the true cluster has full column rank.
What is the smallest possible $R_\ell$? How does it depend on the
geometry of the true components? We answer the first question for
arbitrary cluster sizes and the second for two components.

Consider a cluster of $s$ components with normalized parameter
$\theta$, positive weights and distinct parameter pairs. The
\emph{smallest local heat order} is the first degree at which the
heat-moment Jacobian has full column rank. More precisely, write
\[
 d_{s,p}=s\{1+p+p(p+1)/2\}-1,\qquad
 r_\star(\theta)=\min\{R\ge1:\rank J_R^{(p)}(\theta)=d_{s,p}\}.
\]
Relabeling the components leaves $r_\star(\theta)$ unchanged.
Lemma~\ref{lem:mdmomentinverse} gives $r_\star(\theta)\le4s-2$.

\begin{proposition}[Optimal local heat order]\label{prop:localorder}
Fix an interior normalized shape $\theta_0$ with $s$ distinct
mean--covariance pairs and positive weights. Put
$r=r_\star(\theta_0)$. Let the common center range over a fixed
compact subset of the interior of $\Theta_p$. For either the
Hellinger or the $L^2$ distance $d$, there exist $c,\eta>0$
such that, for every fitted shape $\theta$ with $s$ components,
\begin{equation}\label{eq:localorderinverse}
 d(p_{\theta_0,\Delta},p_{\theta,\Delta})
       \ge c\Delta^r e(\theta_0,\theta),
 \qquad 0<\Delta\le1,
\end{equation}
whenever $e(\theta_0,\theta)\le\eta$ and both physical parameter
lists satisfy Assumption~\ref{ass:parameters}. The constants can
be chosen uniformly over references of order $r$ with fixed
compactness bounds and a common positive lower bound on
$\sigma_{\min}(J_r^{(p)}(\theta_0))$.

For each fixed $\theta_0$, no real exponent $q<r$ can replace
$r$ in \eqref{eq:localorderinverse} with $c$ and $\eta$ positive
and independent of $\Delta$.
\end{proposition}

The proof is given in Appendix~\ref{proof:localorder}.
Thus $r_\star(\theta_\ell)$ is the smallest order for the full
normalized loss in cluster $\ell$. When this order is below
$4s_\ell-2$, Theorem~\ref{thm:freemulti}(ii) gives the
corresponding improvement under its rank and proximity conditions.
To see why a smaller order fails, take a nonzero direction in the
kernel of $J_{r-1}^{(p)}(\theta_0)$. In this direction the derivatives
of all heat moments below degree $r$ vanish, while at least one
moment of degree $r$ has nonzero derivative. Its contribution to
the density expansion carries the factor $\Delta^r$.

For two components we can determine this order directly from
the differences between their means and covariances.

\begin{theorem}[Geometric classification of two-component local orders]\label{thm:bivariateorders}
Let $\theta$ be a normalized two-component mixture in dimension
$p\ge1$, with positive weights and distinct pairs $(a_1,B_1)$ and
$(a_2,B_2)$. In defining $r_\star(\theta)$, we allow the two
covariance matrices to vary independently. Set
$\xi=a_2-a_1$, $D=B_2-B_1$ and
$\lambda_{\mathrm{crit}}=\sqrt{(3+2\sqrt6)/45}$. Then
\begin{equation}\label{eq:twogeometryclassification}
 r_\star(\theta)=
 \begin{cases}
 4,&\xi\ne0,\quad D\notin\R \xi\xi^\top,\\
 5,&\xi\ne0,\quad D=\lambda \xi\xi^\top,\quad
                         \lambda\ne\pm\lambda_{\mathrm{crit}},\\
 6,&\xi\ne0,\quad D=\lambda \xi\xi^\top,\quad
                         \lambda=\pm\lambda_{\mathrm{crit}},\\
 6,&\xi=0.
 \end{cases}
\end{equation}
For $p\ge2$, configurations of order four form an open dense
subset of the parameter space. For $p=1$, only orders five and
six occur. Whenever $r_\star(\theta)\ge5$,
$\rank J_4^{(p)}(\theta)=d_{2,p}-1$. If $r_\star(\theta)=6$,
then $\rank J_5^{(p)}(\theta)=d_{2,p}-1$ and
$\rank J_6^{(p)}(\theta)=d_{2,p}$.
\end{theorem}

The proof is given in Appendix~\ref{proof:bivariateorders}.
For distinct means, order four suffices unless
\[
 \Sigma_2-\Sigma_1
 =\lambda(\mu_2-\mu_1)(\mu_2-\mu_1)^\top
\]
for some scalar $\lambda$. Indeed, rescaling multiplies both
$D$ and $\xi\xi^\top$ by $\Delta^2$. On the line the proportionality
condition always holds for distinct means. In any dimension, equal
covariances and distinct means give order five, even though the
fitted covariances may vary independently. Coincident means give
order six, as do the two critical values of $\lambda$.

For example, in dimension two fix $\xi=(1,0)^\top$. The order
is four for $D=\diag(0,1)$ and five for $D=\diag(1,0)$, although
the mean gap and the Frobenius norm of the covariance difference
are the same. Taking $D=\diag(\lambda_{\mathrm{crit}},0)$ raises
the order to six.

For a two-component cluster satisfying the hypotheses of
Theorem~\ref{thm:freemulti}(ii), multiply each entry below by
$d(p_F,p_{\widetilde F})$ to obtain an upper bound, up to a
constant, on the corresponding matched loss.
\begin{center}
\begin{tabular}{@{}cccc@{}}
\toprule
Local order $R_\ell$ & Weights $L_{w,\ell}$ & Means $L_{\mu,\ell}$
                     & Covariances $L_{\Sigma,\ell}$\\
\midrule
$4$ & $\Delta^{-4}$ & $\Delta^{-3}$ & $\Delta^{-2}$\\
$5$ & $\Delta^{-5}$ & $\Delta^{-4}$ & $\Delta^{-3}$\\
$6$ & $\Delta^{-6}$ & $\Delta^{-5}$ & $\Delta^{-4}$\\
\bottomrule
\end{tabular}
\end{center}

Proposition~\ref{prop:localorder} establishes optimality for the
full normalized loss. Sharpness for a particular coordinate requires
a perturbation that changes that coordinate. For example, varying
only weights and variances at a common mean leaves the mean
distribution fixed. In Appendix~\ref{app:constructions},
Propositions~\ref{prop:fourthordercurve} and~\ref{prop:pairedsix}
give the fourth- and sixth-order alternatives used for the minimax
lower bounds in Corollary~\ref{cor:geometryrisks}.
Appendix~\ref{app:conditioning} also quantifies the deterioration
of the fourth-order bound and of the Fisher information as a
family of configurations approaches order five.

\subsection{Unstructured regime}\label{subsec:freeunstructured}

We now allow the true components to approach one another at
different rates. As in Theorem~\ref{thm:sharedglobal}, the bounds
depend only on the smallest gap between true components. Here we
measure this gap in the heat distance~\eqref{eq:rho}, since two
components with the same mean can have different covariances.

To compare individual components when the fit has fewer than
$k_0$ atoms, append zero-weight slots to the list of fitted atoms
until it has length $k_0$. Assign each added slot an arbitrary
parameter pair in $\Theta_p$. Define the physical matching loss by
\begin{equation}\label{eq:physicalmatchedloss}
 E^{\rm phys}(F,\widetilde F)=\min_\pi\sum_{i=1}^{k_0}
 \{|w_i-\widetilde w_{\pi(i)}|+
 \|\mu_i-\widetilde\mu_{\pi(i)}\|_2+
 \|\Sigma_i-\widetilde\Sigma_{\pi(i)}\|_F\}.
\end{equation}
Here $\pi$ ranges over $\mathfrak S_{k_0}$. Padding leaves all
transport distances unchanged.

\begin{theorem}[Separation-dependent recovery with component-specific covariances]
\label{thm:unstructured}
Let $k=k_0\ge2$ and let $F,\widetilde F$ satisfy
Assumption~\ref{ass:parameters}. Suppose the true measure $F$
satisfies Assumption~\ref{ass:trueweights} and the fit
$\widetilde F$ has at most $k_0$ atoms. Put $R=4k_0-2$ and
$\Delta=\Delta_{\rm par}(F)$ as in \eqref{eq:mdparsep}.
Let $d$ denote either the Hellinger or the $L^2$ distance.
\begin{enumerate}[label=(\roman*)]
\item \emph{Transport and matching losses.} We have
\begin{align}
 W_1^{\rm par}(F,\widetilde F)
 &\le C\min\{d(p_F,p_{\widetilde F})\Delta^{-(R-1)},
                                      d(p_F,p_{\widetilde F})^{1/R}\},
                                  \label{eq:unstructuredmin}\\
 W_1(V_F,V_{\widetilde F})
 &\le C\min\{d(p_F,p_{\widetilde F})\Delta^{-(R-2)},
                                      d(p_F,p_{\widetilde F})^{2/R}\},
                                  \label{eq:unstructuredcov}\\
 E^{\rm phys}(F,\widetilde F)
 &\le C d(p_F,p_{\widetilde F})\Delta^{-R}.
                                  \label{eq:unstructuredlinear}
\end{align}
The bound in \eqref{eq:unstructuredmin} also holds for the mean
marginal $W_1(G_F,G_{\widetilde F})$. Inequality~\eqref{eq:unstructuredlinear}
holds for every choice of padding in \eqref{eq:physicalmatchedloss}.

\item \emph{Resolution of individual components.}
Fix $0<\eta<1/4$. There exists $c_0>0$ such that, if
$d(p_F,p_{\widetilde F})\le c_0\Delta^R$, then $\widetilde F$
has exactly $k_0$ atoms, each of weight at least $w_*/2$.
Each heat ball of radius $\eta\Delta$ about a true atom contains
exactly one fitted atom. Under this matching, the errors in
\eqref{eq:coordinatelosses} satisfy
\begin{equation}\label{eq:unstructuredcoordinates}
 \Delta^R L_w+\Delta^{R-1}L_\mu+\Delta^{R-2}L_\Sigma
       \le C d(p_F,p_{\widetilde F}).
\end{equation}
\end{enumerate}
Both parts hold with $\mathfrak m_R(p_F,p_{\widetilde F})$ in
place of $d(p_F,p_{\widetilde F})$. The constants depend only on
$p$, $k_0$, $w_*$ and the bounds in Assumption~\ref{ass:parameters}.
In part~(ii) they may also depend on $\eta$.

\emph{Sharpness.} On the full-covariance class, the powers of
$\Delta^{-1}$ in \eqref{eq:unstructuredmin}--\eqref{eq:unstructuredlinear}
are sharp, as are the H\"older exponents $1/R$ and $2/R$ in
\eqref{eq:unstructuredmin} and \eqref{eq:unstructuredcov}, respectively.
For both joint transport and the mean marginal, $R-1$ and $1/R$
are sharp even when all true weights equal $1/k_0$.
\end{theorem}

The proof is in Appendix~\ref{proof:unstructured}.

Part~(i) applies even when the fit has fewer atoms than the truth.
The bound on the joint loss also holds for the mean marginal
by projection. The covariance marginal admits a sharper bound.
At $d(p_F,p_{\widetilde F})=\Delta^R$,
the two terms in each minimum agree, giving bounds of order
$\Delta$ for joint transport and $\Delta^2$ for covariance
transport. Below this threshold the linear terms give the sharper
bounds, and above it the H\"older terms do.

Part~(ii) explains how the same scale determines when we can
match individual components. If a heat ball of radius $\eta\Delta$
about a true atom contained no fitted atom, transporting the mass
of that true atom alone would contribute at least $w_*(\eta\Delta)^R$
to $W_{R,\rho}(F,\widetilde F)^R$. The estimate in
Appendix~\ref{proof:unstructured} rules this out for
$d(p_F,p_{\widetilde F})\le c_0\Delta^R$ with $c_0$ sufficiently
small. The $k_0$ balls are disjoint, so the budget forces exactly
one fitted atom in each. The resulting matching yields the factors
$\Delta^{-R}$, $\Delta^{-(R-1)}$ and $\Delta^{-(R-2)}$ for the
weight, mean and covariance errors, respectively. Sharpness in
part~(i) alone does not imply sharpness of these coordinate bounds
under the additional condition in part~(ii).

%

\section{Shared variance in the over-specified setting}\label{sec:sharedoverfit}

Suppose that $k>k_0$. A fitted mixture can approximate one true
component by several components whose means are close together.
Their spread can compensate for a decrease in the common
covariance. Since the same decrease must be possible throughout
the mixture, the allocation of fitted components matters even
for recovery of a single covariance matrix.

Section~\ref{subsec:sharedoverfitmulti} first specifies how many
fitted slots belong to each cluster. We then refine the bounds
when the allocation to individual true means is known.
Section~\ref{subsec:sharedoverfitunstructured} allows arbitrary
fits and gives the dependence on the minimum true separation.
The proofs are in Appendix~\ref{sec:sharedoverfitproofs}.

\subsection{Multi-cluster regime}\label{subsec:sharedoverfitmulti}

Let $(G,\Sigma)$ and $(\widetilde G,\widetilde\Sigma)$ be the true and fitted
mixtures in \eqref{eq:overfitsetting}. Fix a partition of the
true support as in Definition~\ref{def:multicluster}. Write
$J_\ell=\{j:\mu_j\in\mathcal C_\ell\}$ and $s_\ell=|J_\ell|$.
For each cluster, define its minimum separation, capped at one, by
\begin{equation}\label{eq:sharedassignedgap}
 \Delta_\ell=
 \begin{cases}
  1\wedge\displaystyle\min_{\substack{j,h\in J_\ell\\j\ne h}}
       \|\mu_j-\mu_h\|_2,&s_\ell\ge2,\\
  1,&s_\ell=1.
 \end{cases}
\end{equation}
The gaps within a cluster may shrink at different rates. In
particular, its diameter can be much larger than $\Delta_\ell$.
We use the term \emph{cluster} for a subset $\mathcal C_\ell$
of the true support and \emph{group} for the fitted slots assigned
to an individual true mean.

\paragraph{Allocation to clusters.}
Assign $K_\ell\ge s_\ell$ fitted slots to $\mathcal C_\ell$,
with $K=\sum_\ell K_\ell\le k$. For $L\ge2$, each assigned mean
must lie within distance $D_0/4$ of its cluster. For $L=1$, only
the compact parameter bounds apply. Fitted weights may vanish
and fitted means may coincide. Denote the true and fitted cluster
masses by $\omega_\ell,\widetilde\omega_\ell$ and the corresponding
conditional mean laws by $G_\ell,\widetilde G_\ell$ when defined.

How much can the common covariance change if we know only the
number of fitted slots in each cluster? Consider the $s_\ell$
disjoint balls of radius $\Delta_\ell/4$ about the true means
in $\mathcal C_\ell$. At least one ball contains at most
$r_\ell=\lfloor K_\ell/s_\ell\rfloor$ slots from that cluster.
When the density error is small enough to distinguish the true
means, this count limits the change in covariance. At larger
errors the entire cluster may contribute to the cancellation,
and the relevant count is $K_\ell$.

Two comparisons give transport bounds that are uniform over the
gaps. We can treat cluster $\ell$ in isolation, using moments
through degree $2K_\ell$. Alternatively, we can use the smallest
cluster budget $K_-=\min_\ell K_\ell$ to control the covariance.
We then need moments of the conditional mean laws only through
degree $b_\ell$. The resulting orders are
\[
 b_\ell=\begin{cases}
 2s_\ell-1,&K_\ell=s_\ell,\\
 2s_\ell,&K_\ell>s_\ell,
 \end{cases}
 \qquad b_+=\max_\ell b_\ell,\qquad
 q_\ell=\min\{2K_\ell,K_-b_\ell\}.
\]

\begin{theorem}[Shared covariance with an allocation to clusters]
\label{thm:sharedclusterbudget}
Let $(G,\Sigma)$ and $(\widetilde G,\widetilde\Sigma)$ satisfy
Assumption~\ref{ass:parameters} and let $G$ satisfy
Assumption~\ref{ass:trueweights}. Fix a partition as in
Definition~\ref{def:multicluster} and an allocation $(K_\ell)$
as above. Let $d$ be either the Hellinger or the $L^2$ distance.
The bounds hold uniformly with constants depending only on
$p$, the counts, the bounds in the two assumptions and,
if $L\ge2$, $D_0$. Bounds using \eqref{eq:sharedtruediameter}
may also depend on $A$.
\begin{enumerate}[label=(\roman*)]
\item \emph{Global recovery.} For arbitrary gaps within clusters,
\begin{align}
 \|\Sigma-\widetilde\Sigma\|_F
 &\lesssim\min_\ell\left\{
 d(p_{G,\Sigma},p_{\widetilde G,\widetilde\Sigma})^{1/K_\ell}
 \wedge\Delta_\ell^2
 \left(\frac{d(p_{G,\Sigma},p_{\widetilde G,\widetilde\Sigma})}{\Delta_\ell^{2K_\ell}}\right)^{1/r_\ell}
 \right\},\label{eq:sharedgapcov}\\
 W_1(G,\widetilde G)
 &\lesssim\max_\ell\left\{
 d(p_{G,\Sigma},p_{\widetilde G,\widetilde\Sigma})^{1/(2K_\ell)}
 \wedge\Delta_\ell
 \left(\frac{d(p_{G,\Sigma},p_{\widetilde G,\widetilde\Sigma})}{\Delta_\ell^{2K_\ell}}\right)^{1/(2r_\ell)}
 \right\}.\label{eq:sharedgapmean}
\end{align}
If $K_\ell=s_\ell$, the second term in the corresponding
minimum in \eqref{eq:sharedgapmean} can be replaced by
$\Delta_\ell^{1-2s_\ell}d(p_{G,\Sigma},p_{\widetilde G,\widetilde\Sigma})$.
Uniformly over all internal gaps,
\begin{equation}\label{eq:sharedclusterbudget}
 \begin{aligned}
 \sum_\ell|\omega_\ell-\widetilde\omega_\ell|
    +\|\Sigma-\widetilde\Sigma\|_F^{K_-}&\lesssim d(p_{G,\Sigma},p_{\widetilde G,\widetilde\Sigma}),\\
 W_1(G,\widetilde G)&\lesssim d(p_{G,\Sigma},p_{\widetilde G,\widetilde\Sigma})^{1/\max_\ell q_\ell}.
 \end{aligned}
\end{equation}

\item \emph{Conditional recovery.} There exists $c>0$ such that
if $d(p_{G,\Sigma},p_{\widetilde G,\widetilde\Sigma})\le c$, then $\widetilde\omega_\ell\ge\omega_\ell/2$ for every
$\ell$ and
\begin{align}
 \left\|\int x\,\dd(G_\ell-\widetilde G_\ell)(x)\right\|_2
   +W_1(G_\ell,\widetilde G_\ell)^{q_\ell}
   &\lesssim d(p_{G,\Sigma},p_{\widetilde G,\widetilde\Sigma}),\label{eq:sharedclusterconditional}\\
 W_{2h}(G_\ell,\widetilde G_\ell)^{2h}
   &\lesssim \Delta_\ell^{-2(K_\ell-h)}d(p_{G,\Sigma},p_{\widetilde G,\widetilde\Sigma})
     +\|\Sigma-\widetilde\Sigma\|_F^h
     \label{eq:clusterlocalpower}
\end{align}
for every integer $1\le h\le K_\ell$.

Suppose further that for some fixed $A>0$,
\begin{equation}\label{eq:sharedtruediameter}
 \operatorname{diam}(\mathcal C_\ell)\le A\Delta_\ell
 \qquad (1\le\ell\le L).
\end{equation}
If $K_\ell>s_\ell$, then
\begin{equation}\label{eq:clusterextraslots}
 \begin{aligned}
 W_1(G_\ell,\widetilde G_\ell)
 &\lesssim\|\Sigma-\widetilde\Sigma\|_F^{1/2}\\
 &\quad+\left\{d(p_{G,\Sigma},p_{\widetilde G,\widetilde\Sigma})^{1/(2s_\ell)}
   \wedge\Delta_\ell^{1-s_\ell}d(p_{G,\Sigma},p_{\widetilde G,\widetilde\Sigma})^{1/2}\right\}.
 \end{aligned}
\end{equation}
If $K_\ell=s_\ell\ge2$, then
\begin{equation}\label{eq:clusterequalcounts}
 \begin{aligned}
 W_1(G_\ell,\widetilde G_\ell)
 &\lesssim\left\{\|\Sigma-\widetilde\Sigma\|_F^{1/2}
   \wedge\Delta_\ell^{-1}\|\Sigma-\widetilde\Sigma\|_F\right\}\\
 &\quad+\left\{d(p_{G,\Sigma},p_{\widetilde G,\widetilde\Sigma})^{1/(2s_\ell-1)}
   \wedge\Delta_\ell^{2-2s_\ell}d(p_{G,\Sigma},p_{\widetilde G,\widetilde\Sigma})\right\}.
 \end{aligned}
\end{equation}
If $K_\ell=s_\ell=1$, the first term of
\eqref{eq:sharedclusterconditional} is $W_1(G_\ell,\widetilde G_\ell)$.
Consequently, under \eqref{eq:sharedtruediameter},
\begin{equation}\label{eq:clusteruniform}
 W_1(G,\widetilde G)\lesssim d(p_{G,\Sigma},p_{\widetilde G,\widetilde\Sigma})^{1/\max\{2K_-,b_+\}}
 \quad\text{if some }K_\ell\ge2 .
\end{equation}
If all $K_\ell=1$, the global bound is linear.

\item \emph{Sharpness.} Put
\[
 r_*=\min_\ell r_\ell,\qquad
 K_*=\min_{\ell:\,r_\ell=r_*}K_\ell,\qquad
 \Delta=\min_\ell\Delta_\ell .
\]
If some $K_\ell>s_\ell$, the optimal density exponents at every
fixed interior truth are $1/(2r_*)$ for $W_1$ and $1/r_*$
for covariance recovery. For such allocations, uniformly over
the true gaps,
\begin{align}
 \|\Sigma-\widetilde\Sigma\|_F&\lesssim
     \Delta^{-2(K_*/r_*-1)}d(p_{G,\Sigma},p_{\widetilde G,\widetilde\Sigma})^{1/r_*},
       \label{eq:clusteroptimalcov}\\
 W_1(G,\widetilde G)&\lesssim
     \Delta^{-\{\max(2K_*,b_+)/(2r_*)-1\}}d(p_{G,\Sigma},p_{\widetilde G,\widetilde\Sigma})^{1/(2r_*)}.
       \label{eq:clusteroptimalmean}
\end{align}
The first inequality holds for arbitrary gaps and the second
assumes \eqref{eq:sharedtruediameter}.

For the uniform sharpness assertions, assume the mean ball
contains $L$ interior centers separated by more than $D_0$ if
$L\ge2$. It suffices that $w_*\le k_0^{-1}\min_\ell s_\ell 2^{1-b_\ell}$
and, when \eqref{eq:sharedtruediameter} is imposed, that
$A\ge\max_\ell(s_\ell-1)$. If some cluster has extra slots
and some cluster has at least two true means, neither inverse-gap
power in \eqref{eq:clusteroptimalcov}--\eqref{eq:clusteroptimalmean}
can be decreased at the stated density exponent.

For all allocations, the covariance bound \eqref{eq:sharedgapcov}
is sharp in the worst case at prescribed sufficiently small
nonsingleton gaps. The uniform covariance exponent $1/K_-$
is sharp. The mean exponent in \eqref{eq:clusteruniform} is sharp
under \eqref{eq:sharedtruediameter}. The mean exponent in
\eqref{eq:sharedclusterbudget} is sharp for arbitrary gaps whenever
$\max_\ell q_\ell=\max\{2K_-,b_+\}$ or all $K_\ell=1$.
\end{enumerate}
All conclusions hold with $\mathfrak m_{2K}(p_{G,\Sigma},p_{\widetilde G,\widetilde\Sigma})$
in place of $d(p_{G,\Sigma},p_{\widetilde G,\widetilde\Sigma})$, with possibly different constants.
\end{theorem}

The proof of Theorem~\ref{thm:sharedclusterbudget} is given in
Appendix~\ref{proof:sharedclusterbudget}. Sharpness here and in
Proposition~\ref{prop:sharedallocation} concerns the deterministic
inverse inequalities. The statistical risks are studied in
Section~\ref{sec:statistics}.

Part~(i) takes the minimum over clusters for covariance recovery
because each cluster constrains the same matrix. A single cluster
can account for most of the transport cost, which explains the
maximum in \eqref{eq:sharedgapmean}. The two bounds for cluster
$\ell$ agree when $d(p_{G,\Sigma},p_{\widetilde G,\widetilde\Sigma})=\Delta_\ell^{2K_\ell}$. Below this
threshold the separation of the true means improves recovery in a
nonsingleton cluster.

Part~(ii) separates two sources of transport error. A change in
the common covariance may be offset by a spread of the fitted
means. Even with the covariance held fixed, an extra slot allows
a fitted component to split. This accounts for the square root
of the density distance in \eqref{eq:clusterextraslots}. At equal
counts, sufficiently accurate moments force a matching, giving
the linear term in \eqref{eq:clusterequalcounts}. Condition
\eqref{eq:sharedtruediameter} concerns only the truth. It holds
automatically when every cluster contains at most two true means,
with $A=\max\{1,2M\}$.

Part~(iii) gives the cost of retaining the fixed-truth exponents
as the true means merge. The smallest value of $r_\ell$ determines
these exponents. Among clusters attaining that value, the one
with the fewest slots gives the best covariance bound in terms
of the minimum gap. For example, suppose each cluster contains
$s\ge2$ true means and receives $sm$ fitted slots, with $m\ge2$.
Equations~\eqref{eq:sharedgapcov} and~\eqref{eq:sharedgapmean} give
\begin{equation}\label{eq:clusterbalanced}
 \begin{aligned}
 W_1(G,\widetilde G)&\lesssim\Delta^{-(s-1)}d(p_{G,\Sigma},p_{\widetilde G,\widetilde\Sigma})^{1/(2m)},\\
 \|\Sigma-\widetilde\Sigma\|_F&\lesssim\Delta^{-(2s-2)}d(p_{G,\Sigma},p_{\widetilde G,\widetilde\Sigma})^{1/m}.
 \end{aligned}
\end{equation}
Both powers are sharp even for equal true weights. The bounds
in \eqref{eq:clusterbalanced} require neither an allocation to
individual true means nor \eqref{eq:sharedtruediameter}.

\paragraph{Unequal cluster budgets.}
Take $(s_1,s_2)=(2,2)$ and $(K_1,K_2)=(2,4)$.
Here \eqref{eq:sharedclusterbudget} gives the exponent $1/8$
for mean recovery. The first cluster controls the covariance
by \eqref{eq:sharedgapcov}. Applying \eqref{eq:clusterlocalpower}
with $h=1,2$ in the first cluster and \eqref{eq:clusterextraslots}
in the second gives, with $\Delta=\Delta_1\wedge\Delta_2$,
\[
 \begin{aligned}
 W_1(G,\widetilde G)&\lesssim d(p_{G,\Sigma},p_{\widetilde G,\widetilde\Sigma})^{1/4}
       \wedge\Delta^{-1}d(p_{G,\Sigma},p_{\widetilde G,\widetilde\Sigma})^{1/2},\\
 \|\Sigma-\widetilde\Sigma\|_F&\lesssim d(p_{G,\Sigma},p_{\widetilde G,\widetilde\Sigma})^{1/2}
       \wedge\Delta_1^{-2}d(p_{G,\Sigma},p_{\widetilde G,\widetilde\Sigma}) .
 \end{aligned}
\]
The uniform exponent $1/4$ is optimal. To see this, choose two
interior centers $c_1,c_2$ on the line more than $D_0$ apart
and an interior variance $v$. With
$S_c(t)=(\delta_{c-t}+\delta_{c+t})/2$, take
\[
 G_t=\tfrac12\sum_{\ell=1}^2 S_{c_\ell}(t),\quad
 \widetilde G_t=\tfrac12\sum_{\ell=1}^2 S_{c_\ell}(\sqrt2\,t),\quad
 \widetilde v_t=v-t^2 .
\]
The second fitted cluster uses repeated slots. In each cluster
the two conditional observation laws are symmetric about the
same center and have variance $v+t^2$. Their moments agree
through degree three and the fourth moments differ by $6t^4$
in absolute value. Lemmas~\ref{lem:mdanalytic} and~\ref{lem:rawLtwo}
and the ordered coupling on the line give
\[
 d(p_{G_t,v},p_{\widetilde G_t,\widetilde v_t})\asymp t^4,\qquad
 W_1(G_t,\widetilde G_t)=(\sqrt2-1)t,\qquad |\widetilde v_t-v|=t^2 .
\]
Since $\Delta_1=\Delta_2=2t$ for small $t$, the example also
attains both separation powers.

\begin{remark}[Connection to the exact-specified setting]\label{rem:clusterexactfit}
Take $K_\ell=s_\ell$ for every $\ell$. Suppose
\eqref{eq:sharedtruediameter} holds and all nonsingleton gaps
are comparable to a common scale $\Delta$. For
$s_+=\max_\ell s_\ell\ge2$ and $s_-=\min_\ell s_\ell$,
\eqref{eq:sharedgapcov} and \eqref{eq:clusterequalcounts} give
\[
 \begin{aligned}
 W_1(G,\widetilde G)&\lesssim
   \Delta^{-\max\{2s_+-2,\,2s_--1\}}d(p_{G,\Sigma},p_{\widetilde G,\widetilde\Sigma}),\\
 \|\Sigma-\widetilde\Sigma\|_F&\lesssim\Delta^{-(2s_--2)}d(p_{G,\Sigma},p_{\widetilde G,\widetilde\Sigma}) .
 \end{aligned}
\]
Indeed, a smallest cluster gives the covariance bound. Its
contribution to mean transport costs one additional inverse
power of $\Delta$, whereas the second term of
\eqref{eq:clusterequalcounts} costs at most $2s_+-2$ powers.
When all clusters are singletons both bounds are linear.
This recovers the global powers in Theorem~\ref{thm:sharedmulti}(i)
without a lower bound on fitted weights, separation of fitted
means or a prescribed $O(\Delta^2)$ covariance change.
Theorem~\ref{thm:sharedmulti}(ii) also gives matching bounds
on its normalized class.
\end{remark}

\paragraph{Allocation to individual true means.}
A cluster budget can mask a substantial difference between fits.
Consider two true means and four fitted slots. If two slots are
assigned to each mean, both groups can offset a change in covariance
by spreading their means. Under the allocation $(1,3)$ the first
group has no such freedom. At a fixed interior truth the exponents
for mean transport and covariance recovery improve from $(1/4,1/2)$
to $(1/2,1)$. The next proposition also controls the mass and
conditional mean of each fitted group.

Partition the fitted slots into groups $I_j$, with $m_j=|I_j|\ge1$
slots assigned to $\mu_j$ and $\sum_{j\in J_\ell}m_j=K_\ell$.
Let $r_-=\min_jm_j$ be the smallest group size. Write
$W_j=\sum_{i\in I_j}\widetilde w_i$ for the group mass and
$u_i=\widetilde\mu_i-\mu_j$ for $i\in I_j$. When $W_j>0$, let
$\bar\mu_j=W_j^{-1}\sum_{i\in I_j}\widetilde w_i\widetilde\mu_i$.

\begin{proposition}[Allocation to individual true means]
\label{prop:sharedallocation}
Suppose both mixtures satisfy Assumption~\ref{ass:parameters} and
$G$ satisfies Assumption~\ref{ass:trueweights}. Fix a partition
as in Definition~\ref{def:multicluster} and an allocation $(m_j)$
as above. Let $d$ be either the Hellinger or the $L^2$ distance.
There exist $\eta,c,C>0$, depending only on $p$, the counts,
the bounds in Assumptions~\ref{ass:parameters} and~\ref{ass:trueweights}
and, if $L\ge2$, $D_0$, such that the following bounds hold
uniformly whenever
\[
 \|u_i\|_2\le\eta\Delta_\ell
 \qquad (j\in J_\ell,\ i\in I_j,\ 1\le\ell\le L).
\]
\begin{enumerate}[label=(\roman*)]
\item \emph{Covariance, spread and transport.} We have
\begin{equation}\label{eq:sharedallocationspread}
 \begin{aligned}
 &\|\Sigma-\widetilde\Sigma\|_F^{r_-}
  +\sum_j\sum_{i\in I_j} \widetilde w_i\|u_i\|_2^{2r_-}
  +W_{2r_-}(G,\widetilde G)^{2r_-}\\
 &\qquad\le C\left(\max_\ell\Delta_\ell^{-2(K_\ell-r_-)}\right)
                     d(p_{G,\Sigma},p_{\widetilde G,\widetilde\Sigma}).
 \end{aligned}
\end{equation}
If every $m_j=1$, then
\begin{equation}\label{eq:sharedassignedlinear}
 W_1(G,\widetilde G)\le C\left(\max_\ell\Delta_\ell^{1-2K_\ell}\right)
                     d(p_{G,\Sigma},p_{\widetilde G,\widetilde\Sigma}).
\end{equation}

\item \emph{Group masses and conditional means.} For each $\ell$,
\begin{equation}\label{eq:sharedallocationmass}
 \sum_{j\in J_\ell}|W_j-w_j|
 \le C\Delta_\ell^{-2K_\ell}d(p_{G,\Sigma},p_{\widetilde G,\widetilde\Sigma}).
\end{equation}
If $d(p_{G,\Sigma},p_{\widetilde G,\widetilde\Sigma})\le c\Delta_\ell^{2K_\ell}$,
then $W_j\ge w_j/2$ for every $j\in J_\ell$ and
\begin{equation}\label{eq:sharedallocationcentroid}
 \max_{j\in J_\ell}\|\bar\mu_j-\mu_j\|_2
 \le C\Delta_\ell^{1-2K_\ell}d(p_{G,\Sigma},p_{\widetilde G,\widetilde\Sigma}).
\end{equation}

\item \emph{Sharpness.} If some $m_j\ge2$, the exponents $1/(2r_-)$
for $W_1$ and $1/r_-$ for the covariance error in part~(i) are
optimal at every fixed interior truth. This holds even for fits
with exactly $m_j$ distinct atoms of positive weight in every group.

Suppose next that all $s_\ell=s\ge2$ and all $m_j=m\ge2$.
Assume that the mean ball contains $L$ interior centers whose
pairwise distances exceed $D_0$ when $L\ge2$. Then the power
$2(sm-m)$ in \eqref{eq:sharedallocationspread} cannot be decreased
for either the covariance or the transport term, even with equal
true weights.
\end{enumerate}
All conclusions hold with $\mathfrak m_{2K}(p_{G,\Sigma},p_{\widetilde G,\widetilde\Sigma})$
in place of $d(p_{G,\Sigma},p_{\widetilde G,\widetilde\Sigma})$, with possibly
different constants.
\end{proposition}

The proof of Proposition~\ref{prop:sharedallocation} is given in
Appendix~\ref{proof:sharedallocation}.
Taking roots in part~(i) and using $W_1\le W_{2r_-}$ gives
\begin{equation}\label{eq:sharedallocationmean}
 \begin{aligned}
 W_1(G,\widetilde G)&\lesssim
 \left(\max_\ell\Delta_\ell^{1-K_\ell/r_-}\right)
 d(p_{G,\Sigma},p_{\widetilde G,\widetilde\Sigma})^{1/(2r_-)},\\
 \|\Sigma-\widetilde\Sigma\|_F&\lesssim
 \left(\max_\ell\Delta_\ell^{2-2K_\ell/r_-}\right)
 d(p_{G,\Sigma},p_{\widetilde G,\widetilde\Sigma})^{1/r_-}.
 \end{aligned}
\end{equation}
In every cluster $\min_{j\in J_\ell}m_j\le\lfloor K_\ell/s_\ell\rfloor$,
so $r_-\le r_*$. When the inequality is strict, the individual
counts give larger density exponents at a fixed truth, as in the
allocation $(1,3)$ above. Both covariance matrices may range over
the full set in Assumption~\ref{ass:parameters}.

Part~(ii) gives a separate threshold for each cluster. Once the
group mass is bounded below, its first centered moment controls
the conditional mean linearly in the density distance. Individual
fitted means can be farther away. For example, two equally weighted
fitted means at offsets $u$ and $-u$ have the correct conditional
mean, although transporting their conditional law to the true
mean costs $\|u\|_2$.

Part~(iii) shows that the gains at a fixed interior truth persist
when every slot must correspond to a distinct positive-mass atom.
Under a balanced allocation the powers in \eqref{eq:clusterbalanced}
remain sharp even if each true mean receives exactly $m$ slots.

\begin{remark}[Separated true means and a single true component]\label{rem:sharedsplit}
Under Assumption~\ref{ass:trueseparation}, take
$\mathcal C_j=\{\mu_j\}$ for $1\le j\le k_0$. Then $L=k_0$,
$\Delta_j=1$ and, for $k_0\ge2$, one may take $D_0=\delta_0$.
For any fixed truth, choose the weight and separation bounds
from that truth. The fitted neighborhoods may then be taken
to have a common radius smaller than $\Delta_{\rm loc}(G)/4$.
Proposition~\ref{prop:sharedallocation} gives
\[
 \begin{aligned}
 W_1(G,\widetilde G)&\lesssim d(p_{G,\Sigma},p_{\widetilde G,\widetilde\Sigma})^{1/(2r_-)},\\
 \|\Sigma-\widetilde\Sigma\|_F+\sum_j\sum_{i\in I_j}\widetilde w_i\|u_i\|_2^2
   &\lesssim d(p_{G,\Sigma},p_{\widetilde G,\widetilde\Sigma})^{1/r_-}
 \end{aligned}
\]
by Jensen's inequality. The same bounds hold with the moment
discrepancy through degree $2K$. The group mass and conditional
mean bounds are linear, as is the transport bound if all $m_j=1$.

For $k_0=1$ and $m_1=m$, the bounds hold throughout the compact
model. Indeed, Lemma~\ref{lem:sharedpowered} and the unique coupling
to $\delta_{\mu_1}$ give
\[
 \sum_{i=1}^m \widetilde w_i\|u_i\|_2^{2m}+\|\Sigma-\widetilde\Sigma\|_F^m
 \lesssim\mathfrak m_{2m}(p_{G,\Sigma},p_{\widetilde G,\widetilde\Sigma})
 \lesssim d(p_{G,\Sigma},p_{\widetilde G,\widetilde\Sigma}).
\]
The last inequality follows from Lemma~\ref{lem:rawLtwo}. For
$m=1$, the first two observation moments control both parameter
errors linearly. For $m\ge2$, the construction in
Proposition~\ref{prop:sharedallocation}(iii) gives sharpness at each
interior true pair.
\end{remark}

\paragraph{Why the gaps enter the bounds.}
In one dimension, take $0<b<M$, $\underline v<v<\overline v$ and
$a>0$. With $S_x(t)$ as above, consider
\[
 \begin{aligned}
 G_t&=\tfrac12 S_0(t)+\tfrac12\delta_b,
     &v_t&=v,\\
 \widetilde G_t&=\tfrac12 S_0(t\sqrt{1+a^2})+\tfrac12 S_b(at),
     &\widetilde v_t&=v-a^2t^2 .
 \end{aligned}
\]
For small $t>0$, the true clusters $\{-t,t\}$ and $\{b\}$ are
at least $b/2$ apart. The fitted allocation is $(1,1,2)$. Taking
$a$ sufficiently small ensures the localization in
Proposition~\ref{prop:sharedallocation}. Within each cluster the two
observation laws are symmetric about the same center and have the
same variance, $v+t^2$ in the first cluster and $v$ in the second.
Their heat expansions agree through degree three. By
Lemma~\ref{lem:mdanalytic} and \eqref{eq:Hellweighted}, both
distances are $O(t^4)$ within each cluster. The triangle inequality
for $L^2$ and joint convexity of squared Hellinger distance give
the same bounds for the mixtures. The fourth observation moments
differ by $2(a^2+a^4)t^4$ in absolute value, so
Lemma~\ref{lem:rawLtwo} gives the reverse bound. The ordered coupling
on the line now yields
\[
 \begin{aligned}
 d(p_{G_t,v_t},p_{\widetilde G_t,\widetilde v_t})&\asymp t^4,\qquad |\widetilde v_t-v_t|=a^2t^2,\\
 W_1(G_t,\widetilde G_t)&=\tfrac t2\bigl(\sqrt{1+a^2}-1+a\bigr).
 \end{aligned}
\]
Here $r_-=1$. Ignoring the gap $2t$ would give bounds of order
$t^2$ for the mean error and $t^4$ for the variance error.
Including the gap in \eqref{eq:sharedallocationmean} gives the
correct orders $t$ and $t^2$.

For $L\ge2$, prescribing the allocation excludes fitted atoms far
from every true mean. We next allow such atoms and bound their
total mass.

\subsection{Unstructured regime}\label{subsec:sharedoverfitunstructured}

As the true means approach one another, how close must the two
densities be to ensure that each true mean has a fitted mean
nearby? For $k_0\ge2$ and true weights bounded away from zero,
the general bound guarantees this at the same scale at which
separation begins to improve the parameter bounds.

\begin{theorem}[Separation-dependent recovery in the over-specified setting]
\label{thm:sharedoverfitglobal}
Let $1\le k_0<k$. In the shared-covariance model, let the true
pair $(G,\Sigma)$ and the fitted pair $(\widetilde G,\widetilde\Sigma)$
satisfy Assumption~\ref{ass:parameters}. Suppose
$G=\sum_{j=1}^{k_0}w_j\delta_{\mu_j}$ has $k_0$ distinct atoms
and $\widetilde G$ has at most $k$ atoms. Put
$r=\lfloor k/k_0\rfloor$ and $\Delta=\Delta_{\rm loc}(G)$ as in
\eqref{eq:overfitdelta}. Let $d$ denote either the Hellinger
or the $L^2$ distance.
\begin{enumerate}[label=(\roman*)]
\item \emph{Mean distribution and common covariance.}
If $G$ satisfies Assumption~\ref{ass:trueweights}, then
\begin{equation}\label{eq:sharedunstructuredgap}
 \begin{aligned}
 W_1(G,\widetilde G)
 &\le C\min\left\{
     d(p_{G,\Sigma},p_{\widetilde G,\widetilde\Sigma})^{1/(2k)},
     \frac{d(p_{G,\Sigma},p_{\widetilde G,\widetilde\Sigma})^{1/(2r)}}{\Delta^{k/r-1}}\right\},\\
 \|\Sigma-\widetilde\Sigma\|_F
 &\le C\min\left\{
     d(p_{G,\Sigma},p_{\widetilde G,\widetilde\Sigma})^{1/k},
     \frac{d(p_{G,\Sigma},p_{\widetilde G,\widetilde\Sigma})^{1/r}}{\Delta^{2k/r-2}}\right\}.
 \end{aligned}
\end{equation}

\item \emph{Mass recovery and occupancy.}
Fix $0<\eta<1/2$. For each $j$, let $W_j$ be the mass that
$\widetilde G$ assigns to $B(\mu_j,\eta\Delta)$ and let $m_j$
be the number of fitted atoms in this ball. Put $W_0=1-\sum_jW_j$.
Without any lower bound on the weights, we have
\begin{equation}\label{eq:overfitresolutionshared}
 W_0+\sum_j|W_j-w_j|
 \le C_\eta\min\{1,\,d(p_{G,\Sigma},p_{\widetilde G,\widetilde\Sigma})\Delta^{-2k}\}.
\end{equation}
Under Assumption~\ref{ass:trueweights}, there is a constant $c_\eta>0$
such that $d(p_{G,\Sigma},p_{\widetilde G,\widetilde\Sigma})\le c_\eta\Delta^{2k}$
implies
\[
 W_j\ge w_j/2,\qquad 1\le m_j\le k-k_0+1\quad(1\le j\le k_0),
 \qquad \min_jm_j\le r.
\]
If $\widetilde\Sigma\succeq\Sigma$, the power of $\Delta$ improves
from $2k$ to $2k_0$ in both the mass bound and the occupancy condition.
\end{enumerate}
Both parts hold with
$\mathfrak m_{2k}(p_{G,\Sigma},p_{\widetilde G,\widetilde\Sigma})$
in place of $d(p_{G,\Sigma},p_{\widetilde G,\widetilde\Sigma})$.
Under $\widetilde\Sigma\succeq\Sigma$, the improved bound and
threshold in part~(ii) require moments only through degree $2k_0$.
The constants depend only on $p,k_0,k$ and the bounds in
Assumption~\ref{ass:parameters}. They may also depend on $\eta$
in part~(ii) and on $w_*$ wherever Assumption~\ref{ass:trueweights}
is imposed.

\emph{Sharpness.} Suppose an interior base pair is available.
The exponents $1/(2k)$ and $1/k$ in the first terms of the
minima in \eqref{eq:sharedunstructuredgap} are sharp uniformly
over the class in part~(i). At each fixed interior truth, the
optimal exponents for the mean distribution and common covariance
are $1/(2r)$ and $1/r$, respectively. For $k_0\ge2$, neither
separation power $k/r-1$ nor $2k/r-2$ can be reduced at these
exponents. The examples have exactly $k$ distinct fitted atoms
of positive mass. The uniform examples allow equal true weights,
fixed positive fitted weights and diagonal covariances.

For $k_0\ge2$ and each fixed $0<\eta<1/2$, the powers $2k$ and
$2k_0$ in part~(ii) are optimal for both mass recovery and
occupancy in their respective classes, for all sufficiently small
fixed lower bounds on the true weights. The same sharpness
conclusions hold for the moment bounds.
\end{theorem}

The proof is in Appendix~\ref{proof:sharedoverfitglobal}.

Part~(i) follows from Theorem~\ref{thm:sharedclusterbudget}(i)
by taking all true means in a single cluster. This choice leaves
the fitted means unrestricted within the parameter space.
For $k_0\ge2$, the two terms in each minimum agree when
$d(p_{G,\Sigma},p_{\widetilde G,\widetilde\Sigma})=\Delta^{2k}$.
At this threshold the bounds for the mean distribution and
common covariance are of orders $\Delta$ and $\Delta^2$,
respectively. Below the threshold, the second terms give the
sharper bounds. If $k_0=1$, then $\Delta=1$ and $r=k$, so the
two terms in each minimum coincide.

Part~(ii) explains the role of $r$. If no fitted mean lies in
$B(\mu_j,\eta\Delta)$, then $W_j=0$ and the left side of
\eqref{eq:overfitresolutionshared} is at least $w_j$.
Under Assumption~\ref{ass:trueweights}, a density distance below
a sufficiently small multiple of $\Delta^{2k}$ therefore guarantees
that every ball contains a fitted atom. Since the balls are
disjoint, at least one contains between one and $r$ fitted atoms.
The number of atoms in this ball limits how much the common
covariance can change.

When $\widetilde\Sigma\succeq\Sigma$, factoring out the Gaussian
with covariance $\Sigma$ leaves $G$ and
$\widetilde G*N(0,\widetilde\Sigma-\Sigma)$. Since $G$ has only
$k_0$ atoms, Lemma~\ref{lem:sharedpowered} controls transport of
order $2k_0$. This accounts for the improved power in part~(ii).

The sharpness assertions concern deterministic comparisons.
Section~\ref{subsec:statsharedover} treats statistical risk.

\paragraph{Two true means and three fitted means.}
Take $k_0=2$ and $k=3$. Let
$H=(\delta_{-1}+\delta_1)/2$. The three-node Gaussian
quadrature rule for $H*N(0,1)$ is
\[
 Q=\tfrac15\delta_{-\sqrt5}+\tfrac35\delta_0
                         +\tfrac15\delta_{\sqrt5}.
\]
Take the true and fitted mean laws to be the images of $H$ and
$Q$ under $x\mapsto tx$, with variances $v$ and $v-t^2$ for a
fixed interior $v$. In normalized coordinates the variance
increments are $0$ and $-1$. Both laws have vanishing odd heat
moments and second and fourth heat moments equal to one. Their
sixth heat moments are $1$ and $50-15(10)+45(2)-15=-25$.
Thus the density distance is of order $t^6$, the mean transport
is of order $t$ and the variance error is $t^2$. Since $r=1$ and
$\Delta=2t$ for small $t$, the second terms in
\eqref{eq:sharedunstructuredgap} have orders
$t^3/(2t)^2$ and $t^6/(2t)^4$, respectively.
This example attains both bounds at the transition scale.

For $0<\eta<1/2$, neither true ball contains a fitted atom.
Thus $W_0+\sum_j|W_j-w_j|=2$, whereas the absolute sixth
raw-moment difference is $26t^6$. Any power smaller than six
in Theorem~\ref{thm:sharedoverfitglobal}(ii) would force both
mass deficits to vanish and both balls to be occupied.

\begin{corollary}[Recovery at a fixed truth]\label{cor:sharedfixed}
Let $k\ge k_0\ge1$. Fix a shared-covariance truth
$(G_0,\Sigma_0)$ with exactly $k_0$ atoms and consider all
fits $(G,\Sigma)$ with at most $k$ atoms. Both mixtures satisfy
Assumption~\ref{ass:parameters}. For $k>k_0$ and
$r=\lfloor k/k_0\rfloor$,
\begin{equation}\label{eq:sharedfixed}
 \begin{aligned}
 W_1(G,G_0)&\le C(G_0,\Sigma_0)d(p_{G,\Sigma},p_{G_0,\Sigma_0})^{1/(2r)},\\
 \|\Sigma-\Sigma_0\|_F&\le C(G_0,\Sigma_0)d(p_{G,\Sigma},p_{G_0,\Sigma_0})^{1/r}.
 \end{aligned}
\end{equation}
At $k=k_0$, both bounds are linear in $d(p_{G,\Sigma},p_{G_0,\Sigma_0})$.
The conclusions hold for either density distance and for
$\mathfrak m_{2k}(p_{G,\Sigma},p_{G_0,\Sigma_0})$.
The constants can be chosen uniformly over truths satisfying
Assumptions~\ref{ass:trueweights} and~\ref{ass:trueseparation}.
\end{corollary}

The proof is in Appendix~\ref{proof:sharedfixed}.
For $k>k_0$ the exponents change only at multiples of $k_0$.
For example, with three true means and five fitted slots, at
least one true mean has a single nearby fitted atom once the
fit is sufficiently accurate. This gives linear covariance
recovery. A split near another mean gives the exponent $1/2$
for mean transport.

\section{Unshared variance in the over-specified setting}\label{sec:freeoverfit}

Consider two true components and three fitted atoms. One component
can split into two while the other remains unchanged. Under sharing,
the unsplit component constrains the common covariance. With unshared
covariances, the split component can change its covariance independently
and determine the error of the entire mixture.

Section~\ref{subsec:freeoverfitmulti} gives bounds for a prescribed
allocation of fitted slots to clusters and then considers individual
component budgets when the true atoms merge at a common scale.
Section~\ref{subsec:freeoverfitunstructured} allows
arbitrary fits with at most $k$ atoms. The proofs are in
Appendix~\ref{sec:freeoverfitproofs}.

\subsection{Multi-cluster regime}\label{subsec:freeoverfitmulti}

Let $F=\sum_{j=1}^{k_0}w_j\delta_{\theta_j}$ and
$\widetilde F=\sum_i\widetilde w_i\delta_{\widetilde\theta_i}$
be the true and fitted mixing measures in \eqref{eq:overfitsetting}.
We write $\theta_j=(\mu_j,\Sigma_j)$ and
$\widetilde\theta_i=(\widetilde\mu_i,\widetilde\Sigma_i)$.
Partition the true support as in Definition~\ref{def:multicluster}.
Since distinct components may have the same mean, we measure
separation in the heat distance $\rho$ of \eqref{eq:rho}.
For a cluster $\mathcal C_\ell$ of size $s_\ell$, put
\[
 \Delta_\ell=
 \begin{cases}
  1\wedge\displaystyle\min_{\substack{\theta,\theta'\in\mathcal C_\ell\\
                                      \theta\ne\theta'}}
       \rho(\theta,\theta'), &s_\ell\ge2,\\
  1,&s_\ell=1.
 \end{cases}
\]
The gaps within a cluster may shrink at different rates.

\paragraph{Allocation to clusters.}
Allocate $K_\ell\ge s_\ell$ fitted slots to $\mathcal C_\ell$,
with $K=\sum_\ell K_\ell\le k$. Each fitted atom occupies a slot
in exactly one cluster. Slots may be left unused. For
$L\ge2$, each fitted atom must lie within heat distance $D_0/4$
of a true atom in its cluster. For $L=1$ there is no such
restriction. Write $\omega_\ell,\widetilde\omega_\ell$ for the
true and fitted cluster masses and $F_\ell,\widetilde F_\ell$
for the conditional mixing measures whenever defined.

Define
\[
 T_\ell=2(s_\ell+K_\ell)-2,\qquad m_{\ell,*}=K_\ell-s_\ell+1.
\]
The signed difference within cluster $\ell$ has at most
$s_\ell+K_\ell$ atoms, so we compare moments through degree
$T_\ell$. Once each true atom has a fitted atom in its own
disjoint neighborhood, at most $m_{\ell,*}$ fitted atoms can
lie in any one of these neighborhoods.
In Theorem~\ref{thm:sharedclusterbudget}, the least populated
neighborhood constrains the common covariance. Here we must
allow all $K_\ell-s_\ell$ extra slots to be used near a single
true atom.

\begin{theorem}[Unshared covariances with an allocation to clusters]
\label{thm:overfitmulti}
Let $1\le k_0<k$. Suppose $F$ and $\widetilde F$ satisfy
Assumption~\ref{ass:parameters} and $F$ satisfies
Assumption~\ref{ass:trueweights}. Fix a partition as in
Definition~\ref{def:multicluster} and an allocation $(K_\ell)$
as above. Let $d$ denote either Hellinger or $L^2$ distance.
The constants depend only on $p$, the counts, the bounds in
the two assumptions and, if $L\ge2$, $D_0$, with additional
dependence on $\eta$ where indicated.
\begin{enumerate}[label=(\roman*)]
\item \emph{Global recovery.}
We have $\sum_\ell|\widetilde\omega_\ell-\omega_\ell|
\lesssim d(p_F,p_{\widetilde F})$ and
\begin{align}
 W_1^{\rm par}(F,\widetilde F)
 &\lesssim \max_\ell\left\{
 d(p_F,p_{\widetilde F})^{1/T_\ell}\wedge
 \Delta_\ell\left(\frac{d(p_F,p_{\widetilde F})}
 {\Delta_\ell^{T_\ell}}\right)^{1/(2m_{\ell,*})}\right\},
 \label{eq:unsharedclusterjoint}\\
 W_1(V_F,V_{\widetilde F})
 &\lesssim \max_\ell\left\{
 d(p_F,p_{\widetilde F})^{2/T_\ell}\wedge
 \Delta_\ell^2\left(\frac{d(p_F,p_{\widetilde F})}
 {\Delta_\ell^{T_\ell}}\right)^{1/m_{\ell,*}}\right\}.
 \label{eq:unsharedclustercov}
\end{align}
The bound in \eqref{eq:unsharedclusterjoint} also holds for
$W_1(G_F,G_{\widetilde F})$. For each $\ell$ with $K_\ell=s_\ell$,
replace $1/(2m_{\ell,*})$ by one in the second term of
\eqref{eq:unsharedclusterjoint}.

\item \emph{Conditional recovery.}
There exists $0<c\le1$ such that if $d(p_F,p_{\widetilde F})\le c$,
then $\widetilde\omega_\ell\ge\omega_\ell/2$ for every $\ell$.
For each $\ell$, the bounds in
\eqref{eq:unsharedclusterjoint}--\eqref{eq:unsharedclustercov}
then hold for $F_\ell,\widetilde F_\ell$ and their marginals
with only the $\ell$th term on the right and the same full
density distance $d(p_F,p_{\widetilde F})$.

Fix $0<\eta<1/2$. For $\theta_j\in\mathcal C_\ell$, let $I_j$
index the distinct fitted atoms of positive mass assigned to
cluster $\ell$ with $\rho(\widetilde\theta_i,\theta_j)<\eta\Delta_\ell$.
Put $h_j=|I_j|$ and $W_j=\sum_{i\in I_j}\widetilde w_i$.
There exists $0<c_\eta\le c$ such that, for each $\ell$, if
$d(p_F,p_{\widetilde F})\le c_\eta\Delta_\ell^{T_\ell}$, then
every $\theta_j\in\mathcal C_\ell$ satisfies
\[
 1\le h_j\le m_{\ell,*},\qquad W_j\ge w_j/2,\qquad
 |W_j-w_j|\lesssim_\eta
       \frac{d(p_F,p_{\widetilde F})}{\Delta_\ell^{T_\ell}}.
\]
Under the same condition, with $q_{ji}=\widetilde w_i/W_j$,
\begin{equation}\label{eq:unsharedclustererrors}
 \begin{aligned}
 \sum_{i\in I_j}q_{ji}\|\widetilde\mu_i-\mu_j\|_2
 &\lesssim_\eta \Delta_\ell
   \left(\frac{d(p_F,p_{\widetilde F})}{\Delta_\ell^{T_\ell}}\right)^{1/(2h_j)},\\
 \sum_{i\in I_j}q_{ji}\|\widetilde\Sigma_i-\Sigma_j\|_F
 &\lesssim_\eta \Delta_\ell^2
   \left(\frac{d(p_F,p_{\widetilde F})}{\Delta_\ell^{T_\ell}}\right)^{1/h_j}.
 \end{aligned}
\end{equation}
If $h_j=1$, replace the mean exponent $1/(2h_j)$ by one.

\item \emph{Sharpness.}
At a fixed truth, the density exponents in
\eqref{eq:unsharedclustererrors} are sharp for every interior
atom $\theta_j\in\mathcal C_\ell$ and $2\le h_j\le m_{\ell,*}$.
If all true atoms are interior and $\max_\ell m_{\ell,*}\ge2$,
the optimal density exponents at this truth are
$1/(2\max_\ell m_{\ell,*})$ for joint and mean transport and
$1/\max_\ell m_{\ell,*}$ for covariance transport.

For $s_\ell\ge2$, the powers of $\Delta_\ell^{-1}$ in the second
terms of the conditional transport bounds in part~(ii) are optimal
at the stated density exponents. This assertion holds on classes
containing the pairs of Lemma~\ref{lem:allcountmatching} with
counts $s_\ell,K_\ell$ in that cluster and all other clusters fixed.
\end{enumerate}
All upper bounds and thresholds hold with
$\mathfrak m_{2(K+k_0)-2}(p_F,p_{\widetilde F})$ in place of
$d(p_F,p_{\widetilde F})$, with possibly different constants.
\end{theorem}

The proof of Theorem~\ref{thm:overfitmulti} is given in
Appendix~\ref{proof:overfitmulti}.

Part~(i) takes a maximum over clusters for both losses. Changing
one cluster alone can account for the entire error in either
marginal. The minimum in \eqref{eq:sharedgapcov} is possible
because each cluster bounds the change in the same covariance matrix.

Part~(ii) gives a separate threshold for each cluster. For
$s_\ell\ge2$, the two terms in each minimum agree at
$d(p_F,p_{\widetilde F})=\Delta_\ell^{T_\ell}$. Below this scale,
if $K_\ell>s_\ell$, the powers of $\Delta_\ell^{-1}$ are
$2(s_\ell-1)/m_{\ell,*}$ for joint and mean transport and
$4(s_\ell-1)/m_{\ell,*}$ for covariance transport. If
$K_\ell=s_\ell$, both bounds are linear in the density distance,
with separation powers $4s_\ell-3$ and $4s_\ell-4$, respectively.

In the example
at the start of this section, $s_\ell=2$ and $K_\ell=3$, so
$T_\ell=8$ and $m_{\ell,*}=2$. For
$d(p_F,p_{\widetilde F})\le c\wedge\Delta_\ell^8$,
\[
 \begin{aligned}
 W_1(G_{F_\ell},G_{\widetilde F_\ell})
 \le W_1^{\rm par}(F_\ell,\widetilde F_\ell)
 &\lesssim \Delta_\ell^{-1}d(p_F,p_{\widetilde F})^{1/4},\\
 W_1(V_{F_\ell},V_{\widetilde F_\ell})
 &\lesssim \Delta_\ell^{-2}d(p_F,p_{\widetilde F})^{1/2}.
 \end{aligned}
\]
If $d(p_F,p_{\widetilde F})\le c_\eta\Delta_\ell^8$, each true atom
has a fitted atom nearby. At least one of the two neighborhoods
then contains just one fitted atom, and both of its displacement
bounds are linear in the density distance.

Part~(iii) distinguishes two sharpness statements. Splitting one
component at a fixed truth establishes the density exponents in
\eqref{eq:unsharedclustererrors}. Varying the true components
within one cluster establishes the separation powers for transport
between the conditional laws. Both statements concern deterministic
inverse bounds. Section~\ref{subsec:statfreeover} treats statistical
risks.

\begin{remark}[One true component with component-specific covariances]\label{rem:overfit}
Take $L=s_1=k_0=1$ and $K_1=k=m\ge2$ in
Theorem~\ref{thm:overfitmulti}. Then $\Delta_1=1$, $T_1=2m$
and $m_{1,*}=m$. We can also bound the displacement moments.
Write the true and fitted mixing measures as
\[
 F=\delta_{(\mu,\Sigma)},\qquad
 \widetilde F=\sum_{i=1}^m q_i\delta_{(\mu+u_i,\Sigma+T_i)},
 \qquad q_i\ge0,\quad\sum_iq_i=1.
\]
Uniformly over all true and fitted pairs in $\Theta_p$,
\begin{equation}\label{eq:overfit}
 d(p_F,p_{\widetilde F})
 \ge c\sum_iq_i\{\|u_i\|_2^{2m}+\|T_i\|_F^m\}.
\end{equation}
Indeed, the unique coupling to the true atom gives
\[
 W_{2m,\rho}(F,\widetilde F)^{2m}
 =\sum_i q_i\bigl(\|u_i\|_2+\|T_i\|_F^{1/2}\bigr)^{2m}.
\]
Since $F-\widetilde F$ has at most $m+1$ support points,
\eqref{eq:cancelcostupper} and Lemma~\ref{lem:globalheatmoment}
with $N=m+1$ bound this cost by $C\mathfrak m_{2m}(p_F,p_{\widetilde F})$,
even if some fitted pairs coincide or have zero weight.
Lemma~\ref{lem:rawLtwo} then gives \eqref{eq:overfit}.
Taking $T_i=D$ for every $i$ recovers Remark~\ref{rem:sharedsplit}.
The construction in Appendix~\ref{proof:sharedquadrature} gives
sharpness at every interior true pair. For $m=1$, the first two
raw moments control $\|u_1\|_2+\|T_1\|_F$ linearly.

H\"older's inequality gives
\[
 \begin{aligned}
 \sum_iq_i\|u_i\|_2&\lesssim d(p_F,p_{\widetilde F})^{1/(2m)},\\
 \sum_iq_i\|T_i\|_F&\lesssim d(p_F,p_{\widetilde F})^{1/m}.
 \end{aligned}
\]
These are the marginal transport losses to the true point masses.
If $q_i\ge q_*>0$, the same bounds hold for the respective maximum
offsets with extra factors $q_*^{-1/(2m)}$ and $q_*^{-1/m}$.
An atom of vanishing mass can retain a large offset. For $m=2$
the marginal exponents are $1/4$ and $1/2$. When both mixtures
have two varying components, the uniform heat order is six
(Remark~\ref{rem:freecluster}).
\end{remark}

\paragraph{True centers merging at a specified scale.}
Suppose the true atoms approach a common center at scale
$\delta$ and we assign at most $m_j$ fitted atoms to true atom
$j$. The next proposition gives explicit powers of $\delta$ for
both covariance models. For unshared covariances, part~(i)
also follows from Theorem~\ref{thm:overfitmulti}(ii) with
$L=1$ and $\Delta_1\asymp\delta$. Indeed, we may replace $h_j$
in \eqref{eq:unsharedclustererrors} by its upper bound $m_j$
under the small-error condition. Part~(ii) exploits sharing to
reduce the required moment order.

\begin{proposition}[Groups at a common outer scale in the over-specified setting]
\label{prop:overfitscaled}
Let $k_0\ge2$, $m_j\ge1$, $K=\sum_jm_j\le k$, and
$T=2(K+k_0)-2$. Let $F$ and $\widetilde F$ be the true and
fitted measures in \eqref{eq:overfitsetting}. For $0<\delta\le1$,
suppose the true pairs are
\begin{equation}\label{eq:overfitscaledcenters}
 \theta_j=(m+\delta a_j,\Sigma_c+\delta^2 B_j),\qquad
 \|a_j\|_2,\|B_j\|_F\le A,
\end{equation}
where the formal centers $(a_j,B_j)$ have heat gaps at least
$a_*>0$ and $m,\Sigma_c$ range over fixed compact sets. Suppose
both mixtures satisfy Assumption~\ref{ass:parameters} and $F$
satisfies Assumption~\ref{ass:trueweights}.
There are constants $\eta,c,C>0$, independent of $\delta$,
for which the following assertion holds. Assign at most $m_j$
fitted atoms to true atom $j$, assign every fitted atom, and require
\[
 \|\widetilde\mu_{ji}-\mu_j\|_2+
             \|\widetilde\Sigma_{ji}-\Sigma_j\|_F^{1/2}\le\eta\delta.
\]
The fitted weights are nonnegative and sum to one. Write
$W_j=\sum_i\widetilde w_{ji}$ for the fitted mass in group $j$
and, when $W_j>0$, put $q_{ji}=\widetilde w_{ji}/W_j$. Assume
$\mathfrak m_T(p_F,p_{\widetilde F})\le c\delta^T$. Under
covariance sharing it suffices to impose the alternative moment
condition given below.
\begin{enumerate}[label=(\roman*)]
\item \emph{Group masses and fitted offsets.} We have
\begin{align}
 \sum_j|W_j-w_j|&\le C\delta^{-T}\mathfrak m_T(p_F,p_{\widetilde F}),\label{eq:scaledmass}\\
 \sum_iq_{ji}\|\widetilde\mu_{ji}-\mu_j\|_2
       &\le C\delta\left(\frac{\mathfrak m_T(p_F,p_{\widetilde F})}{\delta^T}\right)^{1/(2m_j)},\label{eq:scaledmean}\\
 \sum_iq_{ji}\|\widetilde\Sigma_{ji}-\Sigma_j\|_F
       &\le C\delta^2\left(\frac{\mathfrak m_T(p_F,p_{\widetilde F})}{\delta^T}\right)^{1/m_j}.\label{eq:scaledcov}
\end{align}
Here $W_j\ge w_*/2$ for every $j$.
For $m_j=1$, replace the exponents $1/(2m_j)$ and $1/m_j$ by one.
\item \emph{Shared-covariance refinement.} Suppose the true and
fitted mixtures have common covariances $\Sigma$ and
$\widetilde\Sigma$, respectively, and mean laws $G$ and
$\widetilde G$. Set $r_-=\min_jm_j$. If
$\mathfrak m_{2K}(p_{G,\Sigma},p_{\widetilde G,\widetilde\Sigma})\le c\delta^{2K}$,
the preceding bounds, including those for singletons, hold with
$2K$ in place of $T$ and $(p_{G,\Sigma},p_{\widetilde G,\widetilde\Sigma})$
in place of $(p_F,p_{\widetilde F})$. In addition,
\begin{equation}\label{eq:scaledshared}
 \begin{aligned}
 \|\Sigma-\widetilde\Sigma\|_F&\le C\delta^2
 \left(\frac{\mathfrak m_{2K}(p_{G,\Sigma},p_{\widetilde G,\widetilde\Sigma})}{\delta^{2K}}\right)^{1/r_-},\\
 W_1(G,\widetilde G)&\le C\delta
 \left(\frac{\mathfrak m_{2K}(p_{G,\Sigma},p_{\widetilde G,\widetilde\Sigma})}{\delta^{2K}}\right)^{1/(2r_-)}.
 \end{aligned}
\end{equation}
If all $m_j=1$, replace the last exponent by one.
\end{enumerate}
All conclusions remain valid if, in both the hypotheses and the
bounds, we replace each moment discrepancy by the Hellinger or
$L^2$ distance between the corresponding densities, after
adjusting the constants and the small-error threshold.
\end{proposition}

The proof is given in Appendix~\ref{proof:overfitscaled}.
The normalized gap and diameter assumptions give
$\Delta_{\rm par}(F)\asymp\delta$ on this class. For example,
\eqref{eq:scaledmean} equals
$C\mathfrak m_T(p_F,p_{\widetilde F})^{1/(2m_j)}\delta^{1-T/(2m_j)}$, and
\eqref{eq:scaledcov} equals
$C\mathfrak m_T(p_F,p_{\widetilde F})^{1/m_j}\delta^{2-T/m_j}$.

Under sharing, $(m_1,m_2)=(1,2)$ gives
$\|\Sigma-\widetilde\Sigma\|_F\le C d(p_{G,\Sigma},p_{\widetilde G,\widetilde\Sigma})\delta^{-4}$ and
$W_1(G,\widetilde G)\le C\sqrt{d(p_{G,\Sigma},p_{\widetilde G,\widetilde\Sigma})}\,\delta^{-2}$ for either density discrepancy,
provided $d(p_{G,\Sigma},p_{\widetilde G,\widetilde\Sigma})\delta^{-6}$ is sufficiently small.
For $L=1$, Proposition~\ref{prop:sharedallocation} gives the
global bounds in \eqref{eq:scaledshared} without a small-error
condition or a bound on the normalized diameter. Indeed,
$\Delta_1\asymp\delta$ under \eqref{eq:overfitscaledcenters}
in the shared model, and we may reduce the fitted neighborhoods
by a fixed factor. If $s\ge2$ true means receive $sm$ slots
in total, $m\ge2$, \eqref{eq:clusterbalanced} gives the sharp
powers $s-1$ and $2s-2$ without prescribing individual counts.
Proposition~\ref{prop:sharedallocation}(iii) shows that both
powers remain sharp when each mean receives $m$ slots. Under
component-specific covariances the factor $\delta^{-T}$ comes
from recovering the separate signed group moment vectors.

\subsection{Unstructured regime}\label{subsec:freeoverfitunstructured}

With unshared covariances, each true component can split
independently of the others. We now allow an arbitrary allocation
of the fitted atoms and ask how accurately each true component
can be recovered.

Write $F=\sum_{j=1}^{k_0}w_j\delta_{\theta_j}$ and
$\widetilde F=\sum_i\widetilde w_i\delta_{\widetilde\theta_i}$
for the true and fitted measures, respectively, listing only
distinct atoms of positive mass in each. Here
$\theta_j=(\mu_j,\Sigma_j)$ and
$\widetilde\theta_i=(\widetilde\mu_i,\widetilde\Sigma_i)$.
Let $\Delta=\Delta_{\rm par}(F)$ as in \eqref{eq:overfitdelta}.
Fix $0<\eta<1/2$ and, for each $1\le j\le k_0$, put
\[
 I_j=\{i:\rho(\widetilde\theta_i,\theta_j)<\eta\Delta\},
 \qquad m_j=|I_j|,\qquad W_j=\sum_{i\in I_j}\widetilde w_i.
\]
The heat balls of radius $\eta\Delta$ about the true atoms are
disjoint. The $j$th ball contains $m_j$ fitted atoms of total
mass $W_j$. Let $W_0=1-\sum_j W_j$ denote the fitted mass outside
these balls.

\begin{theorem}[Recovery with component-specific covariances in the over-specified setting]
\label{thm:freeoverfitglobal}
Let $1\le k_0<k$. Suppose $F$ has $k_0$ atoms, $\widetilde F$
has at most $k$ atoms and both measures satisfy
Assumption~\ref{ass:parameters}. Let $d$ denote either the
Hellinger or the $L^2$ distance. Put
\[
 m_*=k-k_0+1,\qquad R=2(k_0+k)-2.
\]
\begin{enumerate}[label=(\roman*)]
\item \emph{Joint and marginal transport.}
If $F$ satisfies Assumption~\ref{ass:trueweights}, then
\begin{equation}\label{eq:freeoverfitgapheat}
 \Delta^{4(k_0-1)} W_{2m_*,\rho}(F,\widetilde F)^{2m_*}
 \le C d(p_F,p_{\widetilde F}).
\end{equation}
In particular,
\begin{align}
 W_1(G_F,G_{\widetilde F})\le W_1^{\rm par}(F,\widetilde F)
 &\le C\min\left\{
 d(p_F,p_{\widetilde F})^{1/R},
 \frac{d(p_F,p_{\widetilde F})^{1/(2m_*)}}{\Delta^{2(k_0-1)/m_*}}
 \right\},\label{eq:freeoverfitgapjoint}\\
 W_1(V_F,V_{\widetilde F})
 &\le C\min\left\{
 d(p_F,p_{\widetilde F})^{2/R},
 \frac{d(p_F,p_{\widetilde F})^{1/m_*}}{\Delta^{4(k_0-1)/m_*}}
 \right\}.\label{eq:freeoverfitgapcov}
\end{align}

\item \emph{Mass recovery and occupancy.}
Without any lower bound on the weights, we have
\begin{equation}\label{eq:overfitresolutionfree}
 W_0+\sum_j|W_j-w_j|
 \le C_\eta\frac{d(p_F,p_{\widetilde F})}{\Delta^R}.
\end{equation}
If $F$ satisfies Assumption~\ref{ass:trueweights}, there exists
$c_\eta>0$ such that $d(p_F,p_{\widetilde F})\le c_\eta\Delta^R$
implies
\[
 W_j\ge w_j/2,\qquad 1\le m_j\le m_*\quad(1\le j\le k_0),
 \qquad \min_jm_j\le\lfloor k/k_0\rfloor.
\]

\item \emph{Componentwise parameter recovery.}
Suppose $F$ satisfies Assumption~\ref{ass:trueweights} and
$d(p_F,p_{\widetilde F})\le c_\eta\Delta^R$, with $c_\eta$ as in
part~(ii). Then, for each $1\le j\le k_0$,
\begin{align}
 \sum_{i\in I_j}\frac{\widetilde w_i}{W_j}
       \|\widetilde\mu_i-\mu_j\|_2
 &\le C_\eta\Delta
 \left(\frac{d(p_F,p_{\widetilde F})}{\Delta^R}\right)^{1/(2m_j)},
 \label{eq:freeoverfitgroupmean}\\
 \sum_{i\in I_j}\frac{\widetilde w_i}{W_j}
       \|\widetilde\Sigma_i-\Sigma_j\|_F
 &\le C_\eta\Delta^2
 \left(\frac{d(p_F,p_{\widetilde F})}{\Delta^R}\right)^{1/m_j}.
 \label{eq:freeoverfitgroupcov}
\end{align}
If $m_j=1$, the exponent $1/(2m_j)$ in \eqref{eq:freeoverfitgroupmean}
can be replaced by one.
\end{enumerate}
All three parts, including the conditions on the density distance,
hold with $\mathfrak m_R(p_F,p_{\widetilde F})$ in place of
$d(p_F,p_{\widetilde F})$. The constants depend only on $p,k_0,k$
and the bounds in Assumption~\ref{ass:parameters}. They may also
depend on $\eta$ in parts~(ii) and~(iii) and on $w_*$ wherever
Assumption~\ref{ass:trueweights} is imposed. Individual fitted
weights may be arbitrarily small.

\emph{Sharpness.} For $k_0\ge2$, the powers of $\Delta^{-1}$ in
\eqref{eq:freeoverfitgapheat}--\eqref{eq:freeoverfitgapcov} are optimal
at the displayed density exponents. For such $k_0$ and all
sufficiently small fixed $\eta>0$, the power $R$ in
\eqref{eq:overfitresolutionfree} and in the occupancy condition
is also optimal. The same sharpness conclusions hold for the
moment bounds. These assertions hold on classes containing the
examples of Lemma~\ref{lem:allcountmatching}, including all
sufficiently small fixed lower bounds on the true weights.
The examples have diagonal covariances and apply in every fixed
dimension.
\end{theorem}

The proof of Theorem~\ref{thm:freeoverfitglobal} is given in
Appendix~\ref{proof:freeoverfitglobal}.


Part~(i) gives bounds uniform over all allocations. Once every
ball is occupied, at most $m_*=k-k_0+1$ fitted atoms can lie in
any one ball.
Recovering the moments in a ball of radius proportional
to $\Delta$ costs a factor $\Delta^{-R}$. Returning the local
transport cost of order $2m_*$ to the original coordinates
contributes $\Delta^{2m_*}$. The difference
$R-2m_*=4(k_0-1)$ accounts for the power in
\eqref{eq:freeoverfitgapheat}. For $k_0\ge2$ the two terms in
each minimum agree at $d(p_F,p_{\widetilde F})=\Delta^R$.

Part~(ii) controls the fitted mass in each ball even when the
true weights approach zero. If the $j$th ball is empty, its
contribution to the left side of \eqref{eq:overfitresolutionfree}
is $w_j$. Under Assumption~\ref{ass:trueweights}, the bound rules
out empty balls once $d(p_F,p_{\widetilde F})\le c_\eta\Delta^R$.

Part~(iii) uses the actual count $m_j$ in each ball. If $m_j=1$,
the bounds for both errors in that ball are linear in
$d(p_F,p_{\widetilde F})$, even when another component splits.
Setting $k=k_0$ and $m_j=1$ in these bounds gives the separation
powers in Theorem~\ref{thm:unstructured}(ii). In general, it
remains open whether the separation powers in
\eqref{eq:freeoverfitgroupmean}--\eqref{eq:freeoverfitgroupcov}
are optimal for prescribed counts.

\begin{unnumberedremark}[A fitted atom away from the true support]
Let $g_0,g_1$ be admissible Gaussian densities with distinct
means and the same covariance. Fit $f_t=(1-t)g_0+tg_1$ to $g_0$,
where $0<t<1$. Since $f_t-g_0=t(g_1-g_0)$ and
$\int g_1^2/g_0<\infty$, \eqref{eq:HellL2}--\eqref{eq:Hellweighted}
give $h(f_t,g_0)\asymp\|f_t-g_0\|_2\asymp t$.
The true mean has a fitted atom at its location, yet the second
fitted mean stays a fixed distance away. The bounds on $W_0$ in
\eqref{eq:overfitresolutionshared} and \eqref{eq:overfitresolutionfree}
control the mass of such atoms.
\end{unnumberedremark}

\begin{corollary}[Recovery at a fixed truth]\label{cor:fixedtruth}
Let $k\ge k_0\ge1$. Fix $F_0$ with exactly $k_0$ atoms and
consider all fits $F$ with at most $k$ atoms. Both measures
satisfy Assumption~\ref{ass:parameters}. For $k>k_0$, put
$m_*=k-k_0+1$ and $R=2(k_0+k)-2$. Then
\begin{equation}\label{eq:fixedtruthheat}
 W_{2m_*,\rho}(F,F_0)^{2m_*}
 \le C(F_0)\mathfrak m_R(p_F,p_{F_0})
 \le C'(F_0)d(p_F,p_{F_0}).
\end{equation}
Consequently,
\begin{equation}\label{eq:fixedtruthordinary}
 \begin{aligned}
 W_1(G_F,G_{F_0})\le W_1^{\rm par}(F,F_0)
     &\le C(F_0)d(p_F,p_{F_0})^{1/(2m_*)},\\
 W_1(V_F,V_{F_0})&\le C(F_0)d(p_F,p_{F_0})^{1/m_*}.
 \end{aligned}
\end{equation}
For $k=k_0$ all three ordinary losses have a linear bound.
The ordinary bounds also hold with $\mathfrak m_{2(k_0+k)-2}(p_F,p_{F_0})$
in place of $d(p_F,p_{F_0})$. All constants can be chosen
uniformly under Assumptions~\ref{ass:trueweights}
and~\ref{ass:trueseparation}.

For $k>k_0$, the heat order and the exponents in
\eqref{eq:fixedtruthordinary} are sharp at every fixed truth
with an atom in the interior of $\Theta_p$. The alternatives
can have exactly $k$ fitted atoms.
\end{corollary}

The proof is in Appendix~\ref{proof:fixedtruth}. For a fixed
truth the minimum weight and separation are positive constants.
The upper bounds therefore follow from
Theorem~\ref{thm:freeoverfitglobal}(i) when $k>k_0$.
The sharpness construction splits one interior atom into $m_*$
atoms and leaves all other components unchanged.

For example, with $k_0=3$ and $k=5$, we have $m_*=3$ and $R=14$.
Under Assumption~\ref{ass:trueweights}, the two terms in each
of \eqref{eq:freeoverfitgapjoint} and \eqref{eq:freeoverfitgapcov}
agree at $d(p_F,p_{\widetilde F})=\Delta^{14}$. Below this threshold,
the bounds for the joint and covariance-marginal errors are
$\Delta^{-4/3}d(p_F,p_{\widetilde F})^{1/6}$ and
$\Delta^{-8/3}d(p_F,p_{\widetilde F})^{1/3}$, respectively,
up to constants.

The sharpness results are deterministic. The fitted law in the
construction has $k>k_0$ atoms, whereas a two-point minimax lower
bound over $k_0$-atom truths requires both laws to have $k_0$ atoms.
Theorem~\ref{thm:fixedtruthrisk}(i) gives the statistical upper bounds.

\section{Statistical consequences}\label{sec:statistics}

Sections~\ref{sec:shared}--\ref{sec:freeoverfit} bound parameter
errors in terms of the discrepancy between two mixture densities.
We now ask how accurately the parameters can be estimated from
$n$ independent observations. We treat the exact-specified setting in
Sections~\ref{subsec:statsharedexact} and~\ref{subsec:statfreeexact}
and the over-specified setting in Sections~\ref{subsec:statsharedover}
and~\ref{subsec:statfreeover}. In each pair we consider shared
covariance first. Within each model the multi-cluster regime
precedes the unstructured regime.

We give the available minimax lower bounds alongside the rates
they justify. In our testing arguments both alternatives must
belong to the stated class of possible truths. This distinction
matters in the over-specified setting, where a sharp inverse bound can compare
two mixtures with different numbers of components.

\paragraph{The moment estimator.}
We fit the mixture by matching a finite collection of empirical
moments. We specify the feasible class and the moment degree before
observing the data. The class may depend on $n$ and must contain
the truth.

\begin{proposition}[Moment minimum-distance estimation]\label{prop:momentest}
Fix a moment degree $R\ge1$ and a nonempty compact parameter class
$\mathcal K$ of labeled mixtures with at most $k$ slots. Suppose every mixture in
$\mathcal K$ satisfies Assumption~\ref{ass:parameters} and
$X_1,\ldots,X_n$ are independent with common density
$p_{\vartheta_0}$ for some $\vartheta_0\in\mathcal K$.
Write $m_\alpha(\vartheta)$ for the corresponding Gaussian
raw moment and define
\[
 \widehat m_\alpha=\frac1n\sum_{j=1}^nX_j^\alpha,
 \qquad Q_n(\vartheta)=\max_{1\le|\alpha|\le R}
                     |m_\alpha(\vartheta)-\widehat m_\alpha|.
\]
There is a measurable estimator in $\mathcal K$ satisfying
$Q_n(\widehat\vartheta_n)\le\inf_{\mathcal K}Q_n+n^{-1}$.
For every such estimator and every fixed integer $s\ge1$,
\begin{equation}\label{eq:momenthighrisk}
 \sup_{\vartheta_0\in\mathcal K}
       \E_{\vartheta_0}\mathfrak m_R(p_{\widehat\vartheta_n},p_{\vartheta_0})^{2s}
       \le C_s n^{-s},\qquad n\ge1.
\end{equation}
The constants depend on the fixed moment degree, parameter box,
and $s$. In particular, $\mathfrak m_R(p_{\widehat\vartheta_n},p_{\vartheta_0})=O_P(n^{-1/2})$
uniformly over truths in $\mathcal K$.

For the singleton class $k=1$, take $R=2$. In either covariance
model, the same estimator satisfies
\[
 \|\widehat\mu_n-\mu_0\|_2+
 \|\widehat\Sigma_n-\Sigma_0\|_F=O_P(n^{-1/2})
\]
uniformly over the compact class. The expected sum of these two
losses and the expected squared heat distance are also bounded
by $Cn^{-1/2}$.
\end{proposition}

The proof is in Appendix~\ref{proof:momentest}.
If the inverse bounds a loss by $C\mathfrak m_R^\alpha$ for
$0<\alpha\le1$, then \eqref{eq:momenthighrisk} and Jensen's
inequality bound its expectation by $C'n^{-\alpha/2}$. Any dependence
on separation in the inverse bound carries over to the risk.

\paragraph{Density estimation.}
The same estimator attains the parametric rate for the density
even when the true components merge.

\begin{corollary}[Parametric density risk in $L^2$]
\label{cor:densityLtwo}
Fix $k\ge1$. Let $\mathcal K$ be a nonempty compact class of
labeled mixtures with at most $k$ slots satisfying
Assumption~\ref{ass:parameters}. The covariances may be shared
or component-specific, and zero weights are allowed. Use the
measurable approximate moment minimizer of
Proposition~\ref{prop:momentest} through total degree $R=2k$ for shared covariance and $R=4k-2$ for component-specific covariances,
with objective error at most $n^{-1}$, and write $\widehat p_n$
for its density. If the truth belongs to $\mathcal K$, then
\begin{equation}\label{eq:densityLtworisk}
 \sup_{\vartheta_0\in\mathcal K}
 \E_{\vartheta_0}\|\widehat p_n-p_{\vartheta_0}\|_2^2
 \le\frac Cn,\qquad n\ge1.
\end{equation}
In particular, its $L^2$ error is uniformly $O_P(n^{-1/2})$,
without separation or positive lower bounds on component weights.

The conclusion also holds if one uses the higher degree $4k-2$ in the shared model.
Let $\cD_k$ denote either the full shared-covariance density class
or the full component-specific density class with at most $k$
components in the parameter box. For either choice,
\begin{equation}\label{eq:densityLtwominimax}
 \inf_{\widetilde p_n}\sup_{p_0\in\cD_k}
       \E_{p_0}\|\widetilde p_n-p_0\|_2^2\asymp n^{-1},
\end{equation}
where the infimum is over measurable $L^2$-valued estimators.
The constants depend only on the fixed box, $p$, and $k$.
\end{corollary}

The proof is in Appendix~\ref{proof:densityLtwo}.
The squared $L^2$ risk has the same order in both models. We use
\eqref{eq:densityLtworisk} to apply the multi-cluster bounds with
$d$ equal to the $L^2$ distance. A uniform $L^2$ upper bound
need not give a Hellinger upper bound when a vanishing component has
heavier tails than the limiting density. Example~\ref{ex:hellingertails}
in Appendix~\ref{app:hellingertails} gives the exact Gaussian covariance
condition for this obstruction. The known-common-covariance model
has a parametric Hellinger theory \citep[Theorem~1.2]{doss2023}.
For unknown covariances, Proposition~\ref{prop:net} in
Appendix~\ref{proof:net} gives a Hellinger bound for a finite-net
likelihood estimator.

\paragraph{Parameter estimation.}
Unless otherwise specified, we use the estimator in
Proposition~\ref{prop:momentest} with the degrees in
Corollary~\ref{cor:densityLtwo}. In a prescribed regular neighborhood
a smaller degree may suffice. A multi-cluster inverse applies only
when the fit satisfies its allocation and neighborhood conditions.
These can be imposed in the optimization. For a bound in probability
it also suffices to verify them with probability tending to one.

For $\vartheta=(w_i,\mu_i,\Sigma_i)_i$, write
$G_\vartheta=\sum_iw_i\delta_{\mu_i}$ and
$V_\vartheta=\sum_iw_i\delta_{\Sigma_i}$ for its mean and covariance
marginals. The distance $W_1$ on the latter space uses Frobenius cost.
Under sharing $V_\vartheta$ is a point mass. Each infimum in a
marginal risk ranges over all measurable estimators of that marginal.

\subsection{Shared covariance in the exact-specified setting}\label{subsec:statsharedexact}

\paragraph{Multi-cluster regime.}
The smallest cluster limits how much the common covariance can
change. Estimating the distribution of the means also requires
estimating the mass of each cluster. An error in a cluster mass
forces us to transport probability between clusters, even when
the means within each cluster are arbitrarily close.

\begin{theorem}[Estimation in clusters with a shared covariance]
\label{thm:statsharedcluster}
Let $k=k_0\ge2$ and let $s_1,\ldots,s_L$ be positive integers
with $\sum_{\ell=1}^L s_\ell=k_0$. Use the degree-$2k_0$ moment
estimator of Proposition~\ref{prop:momentest} in the shared model.
Let $r_{\rm loc}$ and $r_\Sigma$ be as in
Section~\ref{subsec:sharedmulti}.

\begin{enumerate}[label=(\roman*)]
\item \emph{Prescribed allocation.}
Suppose the true pair $(G_0,\Sigma_0)$ and the fit
$(\widehat G_n,\widehat\Sigma_n)$ satisfy the hypotheses of
Theorem~\ref{thm:sharedmulti}(i)--(ii) with probability tending
to one. Then
\[
 W_1(\widehat G_n,G_0)=O_P(n^{-1/2}\Delta^{-r_{\rm loc}}),
 \qquad
 \|\widehat\Sigma_n-\Sigma_0\|_F=O_P(n^{-1/2}\Delta^{-r_\Sigma}).
\]
Each cluster mass and each singleton mean have error $O_P(n^{-1/2})$.
For $s_\ell\ge2$, the normalized error satisfies
$e_\ell=O_P(n^{-1/2}\Delta^{-q_\ell})$ with
$q_\ell=\max\{2s_\ell-1,2s_-\}$.

\item \emph{Minimax risks for prescribed clusters.}
Fix distinct centers $m_1,\ldots,m_L$ in the interior of the mean
ball and an interior covariance $\Sigma_c$. Let
$\mathcal K_\Delta$ consist of all shared mixtures with
\[
 G_\vartheta=\sum_{\ell=1}^L\sum_{i=1}^{s_\ell}
       w_{\ell i}\delta_{m_\ell+\Delta a_{\ell i}},
 \qquad
 \Sigma_\vartheta=\Sigma_c+\Delta^2 B,\qquad
 V_\vartheta=\delta_{\Sigma_\vartheta},
\]
satisfying Assumption~\ref{ass:parameters} and, in each cluster,
Assumption~\ref{ass:normalized} with the original weights and the
same $B$ for all atoms. Suppose the normalized class contains a
reference with $B=0$ and $a_{\ell i}=z_{\ell i}u$ for scalars
$z_{\ell i}$ and a unit vector $u$, at which all inequalities in
Assumption~\ref{ass:normalized} are strict.

Allow $B$ to vary over all symmetric matrices subject to these
bounds. Uniformly for $n\ge1$ and all sufficiently small $\Delta>0$,
\[
 \begin{aligned}
 \inf_{\widehat G}\sup_{\vartheta\in\mathcal K_\Delta}
   \E_\vartheta W_1(\widehat G,G_\vartheta)
 &\asymp \frac{\1_{\{L\ge2\}}}{\sqrt n}
   +\min\{\Delta,n^{-1/2}\Delta^{-r_{\rm loc}}\},\\
 \inf_{\widehat V}\sup_{\vartheta\in\mathcal K_\Delta}
   \E_\vartheta W_1(\widehat V,V_\vartheta)
 &\asymp \min\{\Delta^2,n^{-1/2}\Delta^{-r_\Sigma}\}.
 \end{aligned}
\]
The moment estimator fitted over $\mathcal K_\Delta$ attains
both upper bounds. If the cluster masses are fixed at their
reference values and known to the estimator, the same conclusions
hold on this restricted class with the first term in the mean
risk omitted.
\end{enumerate}
\end{theorem}

The proof is in Appendix~\ref{proof:statsharedcluster}.
In part~(i), each cluster mass can be estimated at the parametric
rate even when the individual weights are poorly determined.
Part~(ii) gives the minimax rates when the centers, the scale
$\Delta$ and the covariance neighborhood are specified in advance.
For $s_+\ge2$, this scale is comparable to the minimum true gap.

The two terms in the mean risk have different origins. Within
a cluster, the cost of moving one unit of mass is at most
$2A\Delta$. Between clusters, it is bounded away from zero.
Thus, when $L\ge2$ and $\Delta=o(n^{-1/2})$, knowing the cluster
masses improves the mean risk from order $n^{-1/2}$ to order
$\Delta$. The covariance rate is the same in both cases.

\paragraph{Unstructured regime.}
We now allow the moment estimator to range over the entire
compact model. Neither the cluster centers nor the scale are
specified.

\begin{theorem}[Global risks with a shared covariance]
\label{thm:statsharedglobal}
Let $k=k_0\ge2$. Use the degree-$2k_0$ moment estimator
$(\widehat G_n,\widehat\Sigma_n)$ over the shared model with at most $k_0$ atoms satisfying
Assumption~\ref{ass:parameters}. Uniformly over this model,
\[
 \E W_1(\widehat G_n,G_0)\le C n^{-1/(4k_0)},\qquad
 \E\|\widehat\Sigma_n-\Sigma_0\|_F\le C n^{-1/(2k_0)}.
\]
If $G_0$ satisfies Assumption~\ref{ass:trueweights}, put
$\Delta=\Delta_{\rm loc}(G_0)$. Then
\begin{equation}\label{eq:statsharedexact}
 \begin{aligned}
 \E W_1(\widehat G_n,G_0)
 &\le C\min\{n^{-1/(4k_0)},n^{-1/2}\Delta^{-(2k_0-1)}\},\\
 \E\|\widehat\Sigma_n-\Sigma_0\|_F
 &\le C\min\{n^{-1/(2k_0)},n^{-1/2}\Delta^{-(2k_0-2)}\}.
 \end{aligned}
\end{equation}
The two separation-free rates are minimax optimal on the full
shared model.
With both suprema over that model and both infima over measurable
estimators of the respective targets, as $n\to\infty$,
\[
 \inf_{\widehat G}\sup_{(G_0,\Sigma_0)}
 \E W_1(\widehat G,G_0)\asymp n^{-1/(4k_0)},\qquad
 \inf_{\widehat\Sigma}\sup_{(G_0,\Sigma_0)}
 \E\|\widehat\Sigma-\Sigma_0\|_F\asymp n^{-1/(2k_0)}.
\]
\end{theorem}

The proof is in Appendix~\ref{proof:statsharedglobal}.
The two terms in each minimum agree at $\Delta=n^{-1/(4k_0)}$.
At a fixed truth with $k_0$ distinct atoms, both risks are
$O(n^{-1/2})$. The estimator uses neither the true separation
nor a weight lower bound.

\subsection{Unshared covariance in the exact-specified setting}\label{subsec:statfreeexact}

\paragraph{Multi-cluster regime.}
With a shared covariance, a single well-resolved cluster can
improve estimation in every other cluster. When each component
has its own covariance, the separation powers within a cluster
depend on the size and geometry of that cluster alone.

Write $F=\sum_{\ell=1}^L W_\ell F_\ell$ as in
\eqref{eq:freeclusterpair}, with $s_\ell$ components in cluster
$\ell$ and common scale $\Delta$. We estimate the mean and
covariance marginals $G_\ell$ and $V_\ell$ of $F_\ell$ without
observing the cluster labels. For $s_\ell\ge2$, the matching
in \eqref{eq:grouploss} gives
\begin{equation}\label{eq:clusterlossdecomposition}
 E_\ell=L_{w,\ell}+\Delta^{-1}L_{\mu,\ell}
                  +\Delta^{-2}L_{\Sigma,\ell}.
\end{equation}

\paragraph{Prescribed clusters.}
For the minimax comparison, fix $\Delta$ and distinct centers
$c_\ell=(m_\ell,\Sigma_\ell)$ in the interior of $\Theta_p$.
Let $\mathcal K_\Delta$ consist of all mixtures obtained by
varying the normalized shapes independently over fixed nonempty
compact sets satisfying Assumption~\ref{ass:normalized} with
conditional weights. The masses satisfy $W_\ell\ge w_0>0$ and
$\sum_\ell W_\ell=1$. They are either fixed and known or free
to vary under these constraints. Choose the orders $R_\ell$ so
that every pair in $\mathcal K_\Delta$ satisfies the hypotheses
of Theorem~\ref{thm:freemulti}(i) or (ii).

The upper bounds hold for any such class. We prove matching
lower bounds for cluster $\ell$ with $s_\ell\ge2$ under either
of the following choices of its shape set.
\begin{enumerate}[label=(\alph*),ref=\alph*]
\item\label{case:freefull} \emph{Full normalized class.}
Take the full class in Assumption~\ref{ass:normalized} with
$w_*<1/s_\ell$, sufficiently large $A$ and sufficiently small
$a_*>0$. Here $R_\ell=4s_\ell-2$.
\item\label{case:freelocal} \emph{Neighborhood of an equal-variance reference.}
Take a sufficiently small closed neighborhood of a scalar
reference with distinct means and equal variance increments,
embedded by Lemma~\ref{lem:embedding} if $p>1$. Assume strict
inequalities in Assumption~\ref{ass:normalized} at the reference
and allow the covariances to vary independently in the
neighborhood. Here $R_\ell=3s_\ell-1$.
\end{enumerate}

\begin{theorem}[Estimation in clusters with unshared covariances]
\label{thm:statfreecluster}
Let $k=k_0\ge2$ and fix positive cluster sizes $s_1,\ldots,s_L$
summing to $k_0$. Use the moment estimator of
Proposition~\ref{prop:momentest} through degree $4k_0-2$.
In each nonsingleton cluster, take $R_\ell=4s_\ell-2$ or an
order allowed by Theorem~\ref{thm:freemulti}(ii).

\begin{enumerate}[label=(\roman*)]
\item \emph{Prescribed allocation.}
Suppose the truth and the fit satisfy the hypotheses of
Theorem~\ref{thm:freemulti}(i) or (ii) at the chosen orders with
probability tending to one. The errors in each cluster mass and
in the mean and covariance of every singleton are $O_P(n^{-1/2})$.
For $s_\ell\ge2$,
\begin{equation}\label{eq:statfreeallocation}
 E_\ell=O_P(n^{-1/2}\Delta^{-R_\ell}).
\end{equation}

\item \emph{Minimax risks for prescribed clusters.}
Fit over $\mathcal K_\Delta$. Uniformly over this class, for
$n\ge1$ and sufficiently small $\Delta>0$, the expected errors
in the cluster masses and singleton parameters are at most
$Cn^{-1/2}$. For each $s_\ell\ge2$,
\begin{equation}\label{eq:statfreenormalized}
 \sup_{F\in\mathcal K_\Delta}\E_F E_\ell
 \le C\min\{1,n^{-1/2}\Delta^{-R_\ell}\}.
\end{equation}
If the shape set for cluster $\ell$ is as in
(\ref{case:freefull}) or (\ref{case:freelocal}), then
\begin{align}
 \inf_{\widehat G_\ell}\sup_{F\in\mathcal K_\Delta}
       \E_F W_1(\widehat G_\ell,G_\ell)
 &\asymp\min\{\Delta,n^{-1/2}\Delta^{-(R_\ell-1)}\},\label{eq:lowermean}\\
 \inf_{\widehat V_\ell}\sup_{F\in\mathcal K_\Delta}
       \E_F W_1(\widehat V_\ell,V_\ell)
 &\asymp\min\{\Delta^2,n^{-1/2}\Delta^{-(R_\ell-2)}\}.\label{eq:lowercov}
\end{align}
In both cases, the moment estimator attains these rates, and
the right side of \eqref{eq:statfreenormalized} gives the minimax
rate for the sorted conditional weights under $\ell_1$ loss.
\end{enumerate}
All comparison constants are independent of $n$ and $\Delta$.
\end{theorem}

The proof is in Appendix~\ref{proof:statfreecluster}.
In part~(i), the prescribed allocation and any local conditions
need only hold with probability tending to one. In part~(ii),
fitting over $\mathcal K_\Delta$ enforces them on every sample.
Compactness bounds $E_\ell$ by a constant even when the sampling
error is too large to resolve the components. This accounts for
the minimum in \eqref{eq:statfreenormalized}.

By \eqref{eq:clusterlossdecomposition}, the right side of
\eqref{eq:statfreenormalized} bounds the expected error in the
conditional weights. Multiplying it by $\Delta$ or $\Delta^2$
gives the corresponding bound for the means or covariances.
These last two rates also bound the expected $W_1$ errors of
the fitted $G_\ell$ and $V_\ell$ throughout $\mathcal K_\Delta$.

The geometry of the cluster determines how small a separation
the sample can resolve. For two components, $R_\ell=6$ in
(\ref{case:freefull}) and $R_\ell=5$ in (\ref{case:freelocal}).
The two terms in each minimax rate agree at
$\Delta=n^{-1/(2R_\ell)}$. Above this threshold the powers
of $\Delta^{-1}$ for the mean and covariance marginals are
$5$ and $4$ in the full class, and $4$ and $3$ near the
equal-variance reference.

\begin{unnumberedremark}[One cluster]
For $L=1$, the upper bounds in Theorem~\ref{thm:statfreecluster}(ii)
hold with moment degree $R_1$ throughout the physically admissible
range $0<\Delta\le1$.
\end{unnumberedremark}

\paragraph{From conditional to full marginals.}
Under the assumptions of Theorem~\ref{thm:statfreecluster}(ii),
suppose a nonsingleton cluster of maximal order $R_\ell$
satisfies (\ref{case:freefull}) or (\ref{case:freelocal}).
For known masses, the minimax risks for $G_F$ and $V_F$ have
the orders in
\eqref{eq:lowermean} and \eqref{eq:lowercov} for that cluster.
If the masses are unknown and $w_0<1/L$, add $n^{-1/2}$ to the
mean rate when the $m_\ell$ are not all equal, and to the covariance
rate when the $\Sigma_\ell$ are not all equal. Indeed, an error
in a cluster mass requires transport over a fixed distance only
in a marginal that separates the corresponding centers.
Appendix~\ref{proof:statfreecluster} gives the argument.

\paragraph{Examples of local orders.}
The next result illustrates the role of the reference configuration.
In each example we vary one cluster while keeping the others fixed.
For the exceptional two-component configuration the two alternatives
agree in their first five moments at each perturbation size. The
common values may depend on the sample size.

\begin{corollary}[Statistical consequences of exact moment cancellations]\label{cor:geometryrisks}
In the setting of Theorem~\ref{thm:statfreecluster}(ii), fix a
cluster $\ell$ with $s_\ell\ge2$. Suppose its prescribed set contains
the indicated paths from Appendix~\ref{app:constructions}.
\begin{enumerate}[label=(\roman*)]
\item \emph{Fourth-order two-component curve.}
For $p\ge2$ and $s_\ell=2$, take a sufficiently small compact
neighborhood of the reference in
Proposition~\ref{prop:fourthordercurve}(ii). Then
\eqref{eq:lowermean} and \eqref{eq:lowercov} hold with $R_\ell=4$.

\item \emph{Sixth-order scalar paired paths.}
For $s_\ell=2$, take the two paths in
Proposition~\ref{prop:pairedsix} or a compact normalized neighborhood
containing them. The mean and covariance minimax risks in
\eqref{eq:lowermean} and \eqref{eq:lowercov} are of orders
\begin{equation}\label{eq:exceptionalrisk}
 \min\{\Delta,n^{-1/2}\Delta^{-5}\},\qquad
 \min\{\Delta^2,n^{-1/2}\Delta^{-4}\},
\end{equation}
respectively. The first rate is also minimax for estimating
$F_\ell$ under ordinary joint transport.

\item \emph{Common-mean curves.}
For the curve in Lemma~\ref{lem:commonmeansharp} with $s=s_\ell$,
or any compact normalized class containing it,
\begin{equation}\label{eq:commonmeanrisk}
 \inf_{\widehat V_\ell}\sup_{F\in\mathcal K_\Delta}
     \E_F W_1(\widehat V_\ell,V_\ell)
 \asymp\min\{\Delta^2,n^{-1/2}\Delta^{-(4s_\ell-4)}\}.
\end{equation}
\end{enumerate}
The scalar examples extend to every fixed dimension by
Lemma~\ref{lem:embedding}. The moment estimator in
Theorem~\ref{thm:statfreecluster}(ii) attains all these rates.
\end{corollary}

The proof is in Appendix~\ref{proof:geometryrisks}.
For two components, parts~(i) and~(ii) give examples of orders
four and six. The equal-variance reference in
case~(\ref{case:freelocal}) of Section~\ref{subsec:statfreeexact}
gives order five.
In part~(iii), the mean distribution is constant along the curve,
so this construction gives a lower bound only for the covariance
marginal. All three examples use fixed normalized classes. If the
reference varies with $n$, the inverse constant matters.

For example, along the family \eqref{eq:transversefamily} in
Appendix~\ref{app:conditioning}, the normalized mean gap stays equal
to one, yet the fourth-order inverse constant grows as $|\tau|^{-3}$
as $\tau$ tends to zero (Proposition~\ref{prop:cubicconditioning}). When $\Delta<|\tau|^3$, the comparison neighborhood in
Corollary~\ref{cor:cubicfisher}(i) has radius $r_0|\tau|^3$.
Using this inverse along a varying reference requires localization
on that shrinking neighborhood. When $|\tau|^3\le\Delta$,
the same corollary gives a fixed-radius neighborhood and the
combined coefficient has fifth order. Thus deterioration of the
fourth-order Jacobian does not force every useful inverse
neighborhood to shrink. Part (ii) records the associated
information loss. The smallest eigenvalue of the information matrix has order
$\Delta^8(|\tau|^3+\Delta)^2$ in normalized coordinates.
Neither this infinitesimal calculation nor the local inverse alone
is a finite-sample minimax lower bound. Such a bound requires
admissible alternatives at the testing scale, as in Corollary~\ref{cor:geometryrisks}.

\paragraph{Unstructured regime.}
We now allow the $k_0$ true components to approach one another
at different rates. Since distinct components can have the same
mean, we measure separation by the minimum heat distance, capped
at one as in \eqref{eq:mdparsep}. For instance, two components
with the same mean and covariances at Frobenius distance $h^2$
have heat distance $h$. We also consider the physical matching
loss $E^{\rm phys}$ in \eqref{eq:physicalmatchedloss}, which
compares the weights, means and covariances under one permutation.

\begin{theorem}[Unshared covariances in the unstructured regime]
\label{thm:globalnonsharedrisk}
Let $k=k_0\ge2$ and put $R=4k_0-2$. Denote by $\widehat F_n$
the degree-$R$ moment estimator of Proposition~\ref{prop:momentest}
over $\mathcal P_{k_0}(\Theta_p)$.
\begin{enumerate}[label=(\roman*)]
\item \emph{Upper bounds.}
Write $\Delta_0=\Delta_{\rm par}(F_0)$. For $n\ge1$, uniformly
over $F_0$ satisfying Assumption~\ref{ass:trueweights},
\begin{align}
 \E_{F_0} W_1^{\rm par}(\widehat F_n,F_0)
 &\le C\min\{n^{-1/(2R)},n^{-1/2}\Delta_0^{-(R-1)}\},
 \label{eq:globalseparatedrisks}\\
 \E_{F_0} W_1(V_{\widehat F_n},V_{F_0})
 &\le C\min\{n^{-1/R},n^{-1/2}\Delta_0^{-(R-2)}\},
 \label{eq:globalseparatedcov}\\
 \E_{F_0} E^{\rm phys}(\widehat F_n,F_0)
 &\le C\min\{1,n^{-1/2}\Delta_0^{-R}\}.
 \label{eq:globalseparatedmatch}
\end{align}
The bound in \eqref{eq:globalseparatedrisks} also holds for
$\E_{F_0}W_1(G_{\widehat F_n},G_{F_0})$.

\item \emph{Minimax risks.}
Fix $0<w_*<1/k_0$. Take the suprema over all $F_0$ satisfying
Assumption~\ref{ass:trueweights} and $\Delta_{\rm par}(F_0)\ge\delta$.
Uniformly for sufficiently large $n$ and sufficiently small $\delta>0$,
\begin{equation}\label{eq:globalseparatedminimax}
 \begin{aligned}
 \inf_{\widehat F}\sup_{F_0}\E_{F_0} W_1^{\rm par}(\widehat F,F_0)
 &\asymp\min\{n^{-1/(2R)},n^{-1/2}\delta^{-(R-1)}\},\\
 \inf_{\widehat G}\sup_{F_0}\E_{F_0} W_1(\widehat G,G_{F_0})
 &\asymp\min\{n^{-1/(2R)},n^{-1/2}\delta^{-(R-1)}\},\\
 \inf_{\widehat V}\sup_{F_0}\E_{F_0} W_1(\widehat V,V_{F_0})
 &\asymp\min\{n^{-1/R},n^{-1/2}\delta^{-(R-2)}\},\\
 \inf_{\widehat F}\sup_{F_0}\E_{F_0} E^{\rm phys}(\widehat F,F_0)
 &\asymp\min\{1,n^{-1/2}\delta^{-R}\}.
 \end{aligned}
\end{equation}
For the three transport losses, the infima range over all
measurable estimators of the respective targets. For the matching
loss, the estimator returns $k_0$ slots, with zero weights allowed
as in \eqref{eq:physicalmatchedloss}. The estimator in part~(i)
attains all four rates.
\end{enumerate}
\end{theorem}

The proof is in Appendix~\ref{proof:globalnonsharedrisk}.
In part~(i), $\Delta_0$ is the separation of the true components.
The estimator uses neither $\Delta_0$ nor $w_*$. Once $\Delta_0$
exceeds $n^{-1/(2R)}$, the powers of $\Delta_0^{-1}$ are $R-1$
for joint transport and the mean marginal, $R-2$ for the covariance
marginal and $R$ for matching individual components.

In part~(ii), $\delta$ is a lower bound on separation throughout
the class. The same estimator attains the minimax rates for every
admissible $\delta$ without knowing it. When $\delta\le n^{-1/(2R)}$,
all three transport risks tend to zero, but the minimax matching
risk stays bounded away from zero. Transferring mass between two
nearby atoms can change their weights substantially at little
transport cost.

\subsection{Shared covariance in the over-specified setting}\label{subsec:statsharedover}

\paragraph{Multi-cluster regime.}
Fix a partition as in Definition~\ref{def:multicluster}, with
$s_\ell$ true means in cluster $\mathcal C_\ell$.
In Theorem~\ref{thm:statsharedcluster}(i) the fit places exactly
$s_\ell$ atoms in this cluster. We now assign the cluster
$K_\ell\ge s_\ell$ slots. Extra slots let the fit spread the mass of a true component over several
nearby means. To offset a decrease in the common covariance,
it must increase the dispersion of the means in every cluster.

As in \eqref{eq:sharedassignedgap}, let $\Delta_\ell$ be the
minimum distance between distinct true means in $\mathcal C_\ell$,
capped at one, and set $\Delta_\ell=1$ for a singleton. Write
$r_\ell=\lfloor K_\ell/s_\ell\rfloor$. This is the largest
number of slots that can be assigned to every true mean in
cluster $\ell$ simultaneously.

\begin{theorem}[Shared covariance in the multi-cluster regime]
\label{thm:sharedallocatedrisk}
Let $1\le k_0<k$, $\sum_\ell s_\ell=k_0$, $K_\ell\ge s_\ell\ge1$
and $\sum_\ell K_\ell\le k$. Impose Assumption~\ref{ass:parameters}
and use the degree-$2k$ moment estimator of
Proposition~\ref{prop:momentest} in the shared model.

\begin{enumerate}[label=(\roman*)]
\item \emph{Prescribed allocation.}
Suppose $G_0$ satisfies Assumption~\ref{ass:trueweights}.
If the fit satisfies the allocation conditions of
Theorem~\ref{thm:sharedclusterbudget}(i) with probability tending
to one, then
\begin{equation}\label{eq:sharedallocatedgaps}
 \begin{aligned}
 W_1(\widehat G_n,G_0)
 &=O_P\!\left(\max_\ell\left\{
 n^{-1/(4K_\ell)}\wedge
 \Delta_\ell\left(\frac{n^{-1/2}}{\Delta_\ell^{2K_\ell}}\right)^{1/(2r_\ell)}
 \right\}\right),\\
 \|\widehat\Sigma_n-\Sigma_0\|_F
 &=O_P\!\left(\min_\ell\left\{
 n^{-1/(2K_\ell)}\wedge
 \Delta_\ell^2\left(\frac{n^{-1/2}}{\Delta_\ell^{2K_\ell}}\right)^{1/r_\ell}
 \right\}\right).
 \end{aligned}
\end{equation}
For each $\ell$ with $K_\ell=s_\ell$, one may replace the second
term in the corresponding mean bound by
$n^{-1/2}\Delta_\ell^{1-2s_\ell}$.
The mean bound also holds for joint transport. The bounds are
uniform if the probability of allocation failure tends to zero
uniformly. They hold in expectation if the allocation holds on
every sample.

\item \emph{Minimax risks for prescribed clusters.}
Let $k_0\ge2$. Take $\mathcal K_\Delta$ and the interior
reference of Theorem~\ref{thm:statsharedcluster}(ii).
Each truth has $s_\ell$ means in cluster $\ell$, with
$\Delta_\ell\asymp\Delta$ whenever $s_\ell\ge2$. Let
$r_{\rm loc}$ and $r_\Sigma$ be as in Section~\ref{subsec:sharedmulti}.
Uniformly for $n\ge1$ and all sufficiently small $\Delta>0$,
\begin{equation}\label{eq:sharedprescribedminimax}
 \begin{aligned}
 \inf_{\widehat G}\sup_{\vartheta\in\mathcal K_\Delta}
   \E_\vartheta W_1(\widehat G,G_\vartheta)
 &\asymp \frac{\1_{\{L\ge2\}}}{\sqrt n}
   +\min\{\Delta,n^{-1/2}\Delta^{-r_{\rm loc}}\},\\
 \inf_{\widehat V}\sup_{\vartheta\in\mathcal K_\Delta}
   \E_\vartheta W_1(\widehat V,V_\vartheta)
 &\asymp \min\{\Delta^2,n^{-1/2}\Delta^{-r_\Sigma}\}.
 \end{aligned}
\end{equation}
The joint minimax risk has the same order as the mean risk.
The degree-$2k$ moment estimator fitted over $\mathcal K_\Delta$
attains all three rates.
\end{enumerate}
\end{theorem}

The proof is in Appendix~\ref{proof:sharedallocatedrisk}.
In part~(i), separation improves the bound in cluster $\ell$
once $\Delta_\ell$ exceeds $n^{-1/(4K_\ell)}$ and $s_\ell\ge2$.
Every cluster constrains the same covariance matrix, so we take
the minimum of the covariance bounds. An error in any one
cluster can contribute to the mean loss.

The separation in part~(ii) is the same as in
Theorem~\ref{thm:statsharedcluster}. For $s_\ell\ge2$,
Assumption~\ref{ass:normalized} gives
$a_*\Delta\le\Delta_\ell\le2A\Delta$ for small $\Delta$.
If $s_+\ge2$, the fixed separation between clusters implies
that a closest pair of true means lies in the same cluster.
Writing $\mu_1,\ldots,\mu_{k_0}$ for the atoms of $G_\vartheta$,
we obtain, uniformly over $\vartheta\in\mathcal K_\Delta$,
\[
 \Delta_{\rm sep}(G_\vartheta)
 =\min_{1\le i<j\le k_0}\|\mu_i-\mu_j\|_2
 =\min_\ell\Delta_\ell\asymp\Delta .
\]
When all clusters are singletons, $\Delta$ specifies only the
size of the prescribed parameter neighborhood.

Part~(i) bounds the error of a fit that may use all $K_\ell$
slots. In part~(ii)
the statistician knows the true cluster sizes and may leave
the extra slots empty. For example, suppose every cluster
contains two true means and receives four slots. At fixed
$\Delta>0$, \eqref{eq:sharedallocatedgaps} gives orders
$n^{-1/8}$ and $n^{-1/4}$ for the mean and covariance errors,
respectively. Both minimax risks in
\eqref{eq:sharedprescribedminimax} are of order $n^{-1/2}$.
Consequently, a minimax lower bound on this class cannot in
general match the rates in \eqref{eq:sharedallocatedgaps}.

\paragraph{Unstructured regime.}
We now allow the fit to allocate its $k$ slots freely. Among
disjoint neighborhoods of the $k_0$ true means, at least one
contains at most $\lfloor k/k_0\rfloor$ fitted atoms. This count
governs the separation powers in the two risk bounds below.

\begin{theorem}[Shared covariance in the unstructured regime]
\label{thm:sharedextrarisks}
Let $1\le k_0<k$ and impose Assumption~\ref{ass:parameters}.
Fit the shared model with at most $k$ atoms by the moment estimator
of Proposition~\ref{prop:momentest} with degree $2k$ or $4k-2$.
Write $F_0=G_0\otimes\delta_{\Sigma_0}$ and
$\widehat F_n=\widehat G_n\otimes\delta_{\widehat\Sigma_n}$.
\begin{enumerate}[label=(\roman*)]
\item \emph{Upper bounds.}
Write $\Delta_0=\Delta_{\rm loc}(G_0)$ and $r=\lfloor k/k_0\rfloor$.
For $n\ge1$, uniformly over $F_0$ with $G_0$ satisfying
Assumption~\ref{ass:trueweights},
\begin{equation}\label{eq:sharedgaprisk}
 \begin{aligned}
 \E W_1(\widehat G_n,G_0)
   &\le C\min\{n^{-1/(4k)},\,
       \Delta_0^{1-k/r}n^{-1/(4r)}\},\\
 \E\|\widehat\Sigma_n-\Sigma_0\|_F
   &\le C\min\{n^{-1/(2k)},\,
       \Delta_0^{2-2k/r}n^{-1/(2r)}\}.
 \end{aligned}
\end{equation}
The first bound also holds for
$\E W_1^{\rm par}(\widehat F_n,F_0)$.

\item \emph{Minimax risks.}
Suppose $k_0\ge2$ is known and fix $0<w_*<1/k_0$.
Take the suprema over all $F_0$ with $G_0$ satisfying
Assumption~\ref{ass:trueweights} and $\Delta_{\rm loc}(G_0)\ge\delta$.
Uniformly for sufficiently large $n$ and sufficiently small $\delta>0$,
\begin{equation}\label{eq:sharedoverfitminimax}
 \begin{aligned}
 \inf_{\widehat F}\sup_{F_0}\E_{F_0} W_1^{\rm par}(\widehat F,F_0)
 &\asymp\min\{n^{-1/(4k_0)},n^{-1/2}\delta^{-(2k_0-1)}\},\\
 \inf_{\widehat G}\sup_{F_0}\E_{F_0} W_1(\widehat G,G_0)
 &\asymp\min\{n^{-1/(4k_0)},n^{-1/2}\delta^{-(2k_0-1)}\},\\
 \inf_{\widehat V}\sup_{F_0}\E_{F_0} W_1(\widehat V,\delta_{\Sigma_0})
 &\asymp\min\{n^{-1/(2k_0)},n^{-1/2}\delta^{-(2k_0-2)}\}.
 \end{aligned}
\end{equation}
The infima range over all measurable estimators returning at most
$k$ atoms for the respective targets. The last rate also holds
for estimating $\Sigma_0$ in Frobenius norm. Fitting at most
$k_0$ atoms with either moment degree attains all three rates.
\end{enumerate}
\end{theorem}

The proof is in Appendix~\ref{proof:sharedextrarisks}.
In part~(i), the estimator uses neither $k_0$ nor the separation
$\Delta_0$ of the true means. For $k_0\ge2$, both bounds improve
with separation once $\Delta_0$ exceeds $n^{-1/(4k)}$. The powers
of $n$ above this threshold change only when the budget allows
an additional atom near every true mean.

In part~(ii), $\delta$ is a lower bound on the separation
throughout the class. Knowing $k_0$ allows the estimator to leave
$k-k_0$ slots empty. The transition occurs at $\delta=n^{-1/(4k_0)}$,
and the estimator attains all three rates without knowing $\delta$.
Whether the fit in part~(i) attains these rates without knowing
$k_0$ remains open.

\begin{remark}[The number of components in a minimax comparison]
\label{rem:possibletruths}
Both alternatives in the lower bounds for
Theorems~\ref{thm:sharedallocatedrisk}(ii)
and~\ref{thm:sharedextrarisks}(ii) have exactly $k_0$ components.
In Appendix~\ref{app:fixedsplits}, splitting the components of a
fixed mixture gives the powers of $n$ in \eqref{eq:sharedgaprisk}
at fixed positive separation. The resulting mixture has more than
$k_0$ components and lies outside both minimax classes.
\end{remark}

\subsection{Unshared covariance in the over-specified setting}\label{subsec:statfreeover}

\paragraph{Multi-cluster regime.}
With component-specific covariances the fit can split one
component without changing any of the others. We first quantify
how the number of slots assigned to each true component affects
the error of the fit. We then compare these bounds with the
minimax risks when the true cluster sizes are prescribed.

Write $F_0=\sum_{j=1}^{k_0}w_j^0\delta_{\theta_j^0}$, where
$\theta_j^0=(\mu_j^0,\Sigma_j^0)$. Since two components can have
the same mean, we measure separation in both coordinates. For
$k_0\ge2$, the capped minimum separation in \eqref{eq:mdparsep} is
\[
 \Delta_0=\Delta_{\rm par}(F_0)
 =1\wedge\min_{1\le j<h\le k_0}
 \left\{\|\mu_j^0-\mu_h^0\|_2+
              \|\Sigma_j^0-\Sigma_h^0\|_F^{1/2}\right\}.
\]
Set $\Delta_0=1$ for $k_0=1$.

For part~(i), fix $0<\eta<1/2$. Group $j$ consists of the
fitted atoms $\theta$ with $\rho(\theta,\theta_j^0)<\eta\Delta_0$.
These balls are disjoint. Write $w_{ji}$, $\mu_{ji}$ and
$\Sigma_{ji}$ for the weight, mean and covariance of fitted atom
$i$ in group $j$. Set $u_{ji}=\mu_{ji}-\mu_j^0$,
$T_{ji}=\Sigma_{ji}-\Sigma_j^0$, $W_j=\sum_i w_{ji}$
and $q_{ji}=w_{ji}/W_j$ when $W_j>0$. Assign $m_j\ge1$ slots to
component $j$ and write
\[
 K=\sum_{j=1}^{k_0}m_j,\qquad m_+=\max_j m_j,\qquad T=2(K+k_0)-2 .
\]

\begin{theorem}[Unshared covariances in the multi-cluster regime]
\label{thm:freeallocatedrisk}
Let $1\le k_0<k$. Impose Assumption~\ref{ass:parameters} and use
the degree-$(4k-2)$ moment estimator $\widehat F_n$ of
Proposition~\ref{prop:momentest}.

\begin{enumerate}[label=(\roman*)]
\item \emph{Prescribed allocation.}
Let $K\le k$ and suppose $F_0$ satisfies Assumption~\ref{ass:trueweights}.
Assume that, with probability tending to one, every fitted atom
lies in one of the prescribed balls and the ball about
$\theta_j^0$ contains at most $m_j$ fitted atoms for every $j$.
Then
\begin{equation}\label{eq:freeallocatedgaps}
 \begin{aligned}
 W_1^{\rm par}(\widehat F_n,F_0)
 &=O_P\!\left(n^{-1/(2T)}\wedge
       \Delta_0\left(\frac{n^{-1/2}}{\Delta_0^T}\right)^{1/(2m_+)}\right),\\
 W_1(V_{\widehat F_n},V_{F_0})
 &=O_P\!\left(n^{-1/T}\wedge
       \Delta_0^2\left(\frac{n^{-1/2}}{\Delta_0^T}\right)^{1/m_+}\right),\\
 \sum_{j=1}^{k_0}|W_j-w_j^0|
 &=O_P\!\left(1\wedge\frac{n^{-1/2}}{\Delta_0^T}\right).
 \end{aligned}
\end{equation}
The joint bound also holds for the mean marginal. If $m_+=1$,
replace the exponent $1/(2m_+)$ by one.

If $\sqrt n\,\Delta_0^T\to\infty$, then with probability tending
to one $W_j\ge w_j^0/2$ for every $j$, and
\begin{equation}\label{eq:freeallocatedconditional}
 \begin{aligned}
 \sum_i q_{ji}\|u_{ji}\|_2
 &=O_P\!\left(\Delta_0
      \left(\frac{n^{-1/2}}{\Delta_0^T}\right)^{1/(2m_j)}\right),\\
 \sum_i q_{ji}\|T_{ji}\|_F
 &=O_P\!\left(\Delta_0^2
      \left(\frac{n^{-1/2}}{\Delta_0^T}\right)^{1/m_j}\right).
 \end{aligned}
\end{equation}
For $m_j=1$, replace the exponent $1/(2m_j)$ by one.
These bounds are uniform if the allocation probability tends to
one uniformly and, where required, $\sqrt n\,\Delta_0^T$ diverges
uniformly. If the allocation holds on every sample, the bounds
in \eqref{eq:freeallocatedgaps} also hold in expectation.

\item \emph{Minimax risks for prescribed clusters.}
Take $\mathcal K_\Delta$ and the orders $R_\ell$ of
Theorem~\ref{thm:statfreecluster}(ii). Every truth has exactly
$s_\ell$ components in cluster $\ell$, with $\sum_\ell s_\ell=k_0$.
Suppose at least one cluster contains two or more components.
Let $R=\max_{\ell:\,s_\ell\ge2}R_\ell$ and assume that a cluster
attaining this maximum satisfies (\ref{case:freefull}) or
(\ref{case:freelocal}) in Section~\ref{subsec:statfreeexact}.

For known cluster masses, uniformly for $n\ge1$ and all
sufficiently small $\Delta>0$,
\begin{equation}\label{eq:freeprescribedminimax}
 \begin{aligned}
 \inf_{\widehat F}\sup_{F\in\mathcal K_\Delta}
       \E_F W_1^{\rm par}(\widehat F,F)
 &\asymp \min\{\Delta,n^{-1/2}\Delta^{-(R-1)}\},\\
 \inf_{\widehat G}\sup_{F\in\mathcal K_\Delta}
       \E_F W_1(\widehat G,G_F)
 &\asymp \min\{\Delta,n^{-1/2}\Delta^{-(R-1)}\},\\
 \inf_{\widehat V}\sup_{F\in\mathcal K_\Delta}
       \E_F W_1(\widehat V,V_F)
 &\asymp \min\{\Delta^2,n^{-1/2}\Delta^{-(R-2)}\}.
 \end{aligned}
\end{equation}
If the cluster masses are free to vary subject to the lower bound
$w_0<1/L$ in Theorem~\ref{thm:statfreecluster}(ii), add
$n^{-1/2}$ to the joint rate for $L\ge2$. For each marginal, add the
same term precisely when at least two cluster centers differ
in that coordinate. The infima range over
all measurable estimators of the respective targets. The
degree-$(4k-2)$ moment estimator fitted over $\mathcal K_\Delta$
attains all three rates.
\end{enumerate}
\end{theorem}

The proof is in Appendix~\ref{proof:freeallocatedrisk}.
With $L=1$ and $K_1=K$, Theorem~\ref{thm:overfitmulti} allows
up to $K-k_0+1$ fitted atoms near one true atom once every
neighborhood is occupied. The allocation in part~(i) reduces
this upper bound to $m_+$, which can be strictly smaller.

In part~(i), for $k_0\ge2$ the two terms in each minimum agree at
$\Delta_0=n^{-1/(2T)}$. Above this scale, the number of slots
assigned to a component determines the rate in
\eqref{eq:freeallocatedconditional}. The largest of these counts
governs the joint bound. For example, at a fixed positive
separation, assigning four slots to two components as $(2,2)$
gives a joint bound of order $n^{-1/8}$, whereas the allocation
$(1,3)$ gives $n^{-1/12}$.

In part~(ii), the closest pair of true components lies in
a single cluster for sufficiently small $\Delta$. Thus
$a_*\Delta\le\Delta_0\le 2(A+\sqrt A)\Delta$ by
Section~\ref{subsec:freemulti}. A cluster of size $s_\ell\ge2$
has order $4s_\ell-2$ on the full class~(\ref{case:freefull})
and $3s_\ell-1$ in the neighborhood~(\ref{case:freelocal})
of Section~\ref{subsec:statfreeexact}.

The supremum in \eqref{eq:freeprescribedminimax} keeps the true
cluster sizes fixed. The estimator may leave the extra slots
empty and attain the rates of Theorem~\ref{thm:statfreecluster}(ii).
For fixed $\Delta>0$, all three minimax risks are of order
$n^{-1/2}$. Hence the slower rates in part~(i) cannot in general
be minimax on $\mathcal K_\Delta$.

The effect of estimating the cluster masses depends on the
loss. For instance, suppose two clusters have the same mean
center and different covariance centers. Moving mass between
them costs order one per unit in the joint and covariance
distances. In the mean marginal the same transfer costs at
most order $\Delta$ per unit.

\paragraph{Unstructured regime.}
We now fit over $\mathcal P_k(\Theta_p)$ without prescribing an
allocation. Once each true atom receives one fitted component,
all $k-k_0$ remaining components can be assigned to a single atom.
The risk bounds below also cover samples for which some true atom
receives no fitted component.

\begin{theorem}[Unshared covariances in the unstructured regime]
\label{thm:fixedtruthrisk}
Let $1\le k_0<k$. Denote by $\widehat F_n$ the degree-$(4k-2)$
moment estimator of Proposition~\ref{prop:momentest} over
$\mathcal P_k(\Theta_p)$.
\begin{enumerate}[label=(\roman*)]
\item \emph{Upper bounds.}
Write $\Delta_0=\Delta_{\rm par}(F_0)$, $m_*=k-k_0+1$ and
$R_0=2(k_0+k)-2$. For $n\ge1$, uniformly over $F_0$ satisfying
Assumption~\ref{ass:trueweights},
\begin{align}
 \E_{F_0} W_{2m_*,\rho}(\widehat F_n,F_0)^{2m_*}
 &\le C\frac{n^{-1/2}}{\Delta_0^{4(k_0-1)}},
 \label{eq:freegapriskheat}\\
 \E_{F_0} W_1^{\rm par}(\widehat F_n,F_0)
 &\le C\min\left\{n^{-1/(2R_0)},\,
     \frac{n^{-1/(4m_*)}}{\Delta_0^{2(k_0-1)/m_*}}\right\},
 \label{eq:freegaprisk}\\
 \E_{F_0} W_1(V_{\widehat F_n},V_{F_0})
 &\le C\min\left\{n^{-1/R_0},\,
     \frac{n^{-1/(2m_*)}}{\Delta_0^{4(k_0-1)/m_*}}\right\}.
 \label{eq:freegapriskcov}
\end{align}
The bound in \eqref{eq:freegaprisk} also holds for
$\E_{F_0}W_1(G_{\widehat F_n},G_{F_0})$.

\item \emph{Minimax risks.}
Suppose $k_0\ge2$ is known and put $R=4k_0-2$. Fix $0<w_*<1/k_0$.
Take the suprema over all $F_0$ satisfying Assumption~\ref{ass:trueweights}
and $\Delta_{\rm par}(F_0)\ge\delta$. Uniformly for sufficiently
large $n$ and sufficiently small $\delta>0$,
\begin{equation}\label{eq:freeoverfitminimax}
 \begin{aligned}
 \inf_{\widehat F}\sup_{F_0}\E_{F_0} W_1^{\rm par}(\widehat F,F_0)
 &\asymp\min\{n^{-1/(2R)},n^{-1/2}\delta^{-(R-1)}\},\\
 \inf_{\widehat G}\sup_{F_0}\E_{F_0} W_1(\widehat G,G_{F_0})
 &\asymp\min\{n^{-1/(2R)},n^{-1/2}\delta^{-(R-1)}\},\\
 \inf_{\widehat V}\sup_{F_0}\E_{F_0} W_1(\widehat V,V_{F_0})
 &\asymp\min\{n^{-1/R},n^{-1/2}\delta^{-(R-2)}\}.
 \end{aligned}
\end{equation}
The infima range over all measurable estimators returning at most
$k$ atoms for the respective targets. The degree-$(4k-2)$ moment
estimator fitted over $\mathcal P_{k_0}(\Theta_p)$ attains all
three rates.
\end{enumerate}
\end{theorem}

The proof is in Appendix~\ref{proof:fixedtruthrisk}.
In part~(i), the estimator uses neither $k_0$ nor the separation
$\Delta_0$ of the true components. For $k_0\ge2$, the two terms
in each minimum agree at $\Delta_0=n^{-1/(2R_0)}$. Above this
threshold, the power of $\Delta_0^{-1}$ is twice as large for
the covariance marginal as for the mean marginal. Indeed, a
displacement of heat distance $t$ changes the mean by at most
$t$ and the covariance by at most $t^2$.

In part~(ii), $\delta$ bounds the separation from below throughout
the class. Knowing $k_0$ allows the estimator to leave $k-k_0$
slots empty. The three minimax rates are therefore the same as in
Theorem~\ref{thm:globalnonsharedrisk}(ii), with a transition at
$\delta=n^{-1/(2R)}$. Whether the estimator in part~(i) attains
these rates without knowing $k_0$ remains open.

\paragraph{Sharpness.}
The sharpness results in Theorem~\ref{thm:overfitmulti}(iii)
and Theorem~\ref{thm:freeoverfitglobal}(i)--(ii) concern
deterministic inverse bounds.
The statistical lower bounds in Appendix~\ref{app:fixedsplits}
compare a mixture with $k_0$ distinct atoms to one obtained by
splitting an interior atom. At fixed positive separation of the
original atoms, a split into $m_+\ge2$ atoms gives the powers of
$n$ in the two transport bounds in \eqref{eq:freeallocatedgaps}.
A split into $m_*$ atoms gives the corresponding powers in
\eqref{eq:freegaprisk} and \eqref{eq:freegapriskcov}. The split
mixture has more than $k_0$ atoms. It therefore lies outside both
minimax classes in Theorems~\ref{thm:freeallocatedrisk}(ii)
and~\ref{thm:fixedtruthrisk}(ii).

\begin{remark}[Parameter recovery from density estimates]\label{rem:transfer}
Suppose a mixture estimator has Hellinger or $L^2$ error
$O_P(\varepsilon_n)$ for a deterministic sequence $\varepsilon_n>0$.
In each of Sections~\ref{sec:shared}--\ref{sec:freeoverfit},
replacing the density error in an inverse bound by $\varepsilon_n$
gives the corresponding parameter rate in probability, provided
the inverse constant is uniform and the hypotheses hold with
probability tending to one. In particular, the fit must satisfy
any required allocation and neighborhood conditions.

Proposition~\ref{prop:net} in Appendix~\ref{proof:net} gives a
likelihood estimator over a finite net with Hellinger error
$O_P(\sqrt{\log n/n})$. For a term with density exponent
$0<\alpha\le1$, this changes $n^{-\alpha/2}$ in the moment
bound to $(\log n/n)^{\alpha/2}$ and leaves the separation
power unchanged. Appendix~\ref{app:densitytransfer} gives
the argument and its extension to posterior contraction.
\end{remark}

\section{Discussion}\label{sec:scope}

We have studied how accurately one can estimate the mixing measure
of a finite Gaussian mixture as its components approach one another.
Using the Gaussian heat equation, we quantify how changes in the
unknown covariances can mask changes in the distribution of the means.
The resulting inverse inequalities yield separation-dependent rates
for the minimum-distance moment estimator in both the multi-cluster
and unstructured regimes. In the exact-specified setting with unshared covariances
and $k_0\ge2$, this estimator attains the global minimax Wasserstein
rate $n^{-1/(8k_0-4)}$ for both the joint mixing measure and its
mean marginal, and the faster rate $n^{-1/(4k_0-2)}$ for the
covariance marginal. For either covariance model with known
$k_0\ge2$ and a fixed weight floor $0<w_*<1/k_0$, fitting at most
$k_0$ atoms attains the minimax rates for every sufficiently small
lower bound on separation without using that bound.
In the over-specified setting, the group with the fewest
fitted atoms limits how much a shared covariance can change.
When the number of true components in each cluster is prescribed,
the minimax risks depend on the separation of the true means
and are unchanged by an increase in the fitted budget.
Without a prescribed allocation, the sharp
inverse exponents at a fixed interior truth depend on
$\lfloor k/k_0\rfloor$. With unshared covariances, the
corresponding count is $k-k_0+1$, since all the extra fitted atoms
can be used to split a single true component.

The rates within a prescribed cluster depend on its normalized
geometry. Can an estimator attain these rates without knowing
the partition, the scale or the relevant moment order?
A remaining question is
how accurately one can estimate the parameters when the true
configuration approaches a point where the moment Jacobian loses
rank. A second direction is adaptation to the number of components.
Can a single estimator, given only the budget $k$, attain the
minimax rates simultaneously for every $k_0\le k$? The sharpness
examples in the over-specified setting allow one mixture to have
more than $k_0$ components and hence do not settle this question.
One approach would be to select the smallest number of components
for which the fitted moments agree with the empirical moments to
within sampling error.

\newpage
\appendix
\addtocontents{toc}{\protect\setcounter{tocdepth}{10}}
\pdfbookmark[1]{Appendix contents}{appendix-contents}
\begin{center}
  \Large\bfseries
  Appendices for\\[.5em]
  ``Separation-Dependent Minimax Rates for\\
  Finite Location--Scale Gaussian Mixtures''
\end{center}
\appendixcontents

\section{Proofs for shared covariance in the exact-specified setting}\label{sec:sharedproofs}

A smallest group bounds the common covariance. Substituting this
bound into the other groups' moment equations controls their means.
To establish sharpness, we vary the common covariance while
preserving the lower moments in each group. For unstructured
supports we use a nonnegative polynomial on the true support and
interpolate location-transport tests.

\subsection{Proof of Theorem~\ref{thm:sharedmulti} (multi-cluster regime)}\label{app:sharedclusters}\label{proof:sharedmulti}

\subsubsection{Inverse bounds in parts (i) and (ii)}
\begin{proofbody}
We first bound the coefficients of the density expansion using
the separation of the true clusters. The coefficients of a
smallest cluster control the common covariance. With this bound
in hand, we recover the weights and means in each cluster and
then construct a coupling of the two mixing measures.

\textit{Step 1. Recover the coefficients of the density expansion.}

Use a common scale $\Delta$ and normalized common covariance increment $B$. For $|\alpha|\le2s_\ell$, set
\[
 A_{\ell\alpha}
 =\sum_i\widetilde w_{\ell i}\poly_\alpha(\widetilde a_{\ell i},B)
       -\sum_iw_{\ell i}a_{\ell i}^\alpha,\qquad
 T=\sum_\ell\sum_{|\alpha|\le2s_\ell}
                         \Delta^{|\alpha|}|A_{\ell\alpha}|.
\]
The zeroth coefficient is $A_{\ell0}=\widetilde W_\ell-W_\ell$.
Every center satisfies $\|m_\ell\|_2\le M+A$. For $L\ge2$,
Definition~\ref{def:multicluster} and \eqref{eq:sharedclusterpair}
give $\|m_\ell-m_h\|_2\ge D_0-2A\Delta\ge D_0/2$ for $\ell\ne h$,
by the choice of $\Delta_0$. Lemma~\ref{lem:mdanalytic} therefore
gives a uniform positive Gram bound for the mean derivatives of
orders up to $2s_\ell$ at $(m_\ell,\Sigma)$, $1\le\ell\le L$.
For $L=1$, compactness alone gives the same conclusion.

Lemma~\ref{lem:mdmomentinverse} applies to positive unnormalized
weights when moment zero is retained. Its inverse is global on the
compact separated normalized class, even for distant pairs. Choose $\ell_*$ with $s_{\ell_*}=s_-$.
Apply its shared-covariance assertion to the two normalized lists
$(w_{\ell_*i},a_{\ell_*i},0)$ and
$(\widetilde w_{\ell_*i},\widetilde a_{\ell_*i},B)$ to obtain
\[
 \|B\|_F
 \le C\max_{|\alpha|\le2s_-}|A_{\ell_*\alpha}|
 \le C\Delta^{-2s_-}T.
\]
The last inequality follows from $0<\Delta\le1$: for each retained
degree, $\Delta^{- |\alpha|}\le\Delta^{-2s_-}$.
Use the group error $e_\ell$ defined in the statement.
For $|\alpha|\le2s_\ell-1$, the identity
\[
 \poly_\alpha(a,B)-a^\alpha
     =\int_0^1 D_B\poly_\alpha(a,tB)[B]\,dt
\]
and bounded polynomial derivatives on the normalized box give
$|\poly_\alpha(a,B)-a^\alpha|\le C\|B\|_F$.
Multiplication by the bounded weights and summation show that the
discrete moment difference of group $\ell$ is at most
$|A_{\ell\alpha}|+C\|B\|_F$. Its discrete inverse through degree
$2s_\ell-1$ therefore yields
\[
 \begin{aligned}
 e_\ell
 &\le C\left\{\max_{|\alpha|\le2s_\ell-1}
                       |A_{\ell\alpha}|+\|B\|_F\right\}\\
 &\le C\{\Delta^{-(2s_\ell-1)}+\Delta^{-2s_-}\}T.
 \end{aligned}
\]
The second inequality uses $\Delta\le1$ and the definition of $T$.
We justify the difference remainder on the whole normalized class.
For $r=2s_\ell$, write $\mathcal R_{\ell,r}(a,C)$ for the
remainder after degree $r$ in the expansion of
$\ph_p(\cdot;m_\ell+\Delta a,\Sigma+\Delta^2C)$
at $(m_\ell,\Sigma)$. Lemma~\ref{lem:mdanalytic} gives
\[
 \begin{aligned}
 \|\mathcal R_{\ell,r}(a,C)\|_2&\le C_r\Delta^{r+1},\\
 \|\mathcal R_{\ell,r}(a,C)
           -\mathcal R_{\ell,r}(a',C')\|_2
 &\le C_r\Delta^{r+1}
                 (\|a-a'\|_2+\|C-C'\|_F).
 \end{aligned}
\]
These are derivative bounds on an enlarged convex coordinate box.
The segment used to integrate a derivative need not satisfy a
component-separation condition. The fixed bound on $B$ and a
sufficiently small $\Delta_0$ place all its physical covariances
in the analytic neighborhood of $\Sigma$. Hence these constants remain
uniform for pairs with large normalized coordinate error.
Relabel the group by a permutation attaining $e_\ell$. Its exact
mixture remainder is
\[
 \begin{aligned}
 \mathcal E_\ell
 &=\sum_i(\widetilde w_{\ell i}-w_{\ell i})
                    \mathcal R_{\ell,r}(a_{\ell i},0)\\
 &\quad+\sum_i\widetilde w_{\ell i}
   \{\mathcal R_{\ell,r}(\widetilde a_{\ell i},B)
                     -\mathcal R_{\ell,r}(a_{\ell i},0)\}.
 \end{aligned}
\]
The two remainder inequalities, the triangle inequality, and
$\sum_i\widetilde w_{\ell i}\le1$ give
$\|\mathcal E_\ell\|_2
\le C\Delta^{2s_\ell+1}(e_\ell+\|B\|_F)$.
Substituting the two inverse estimates gives
\[
 \begin{aligned}
 \sum_\ell\|\mathcal E_\ell\|_2
 &\le C\sum_\ell
       \{\Delta^2+\Delta^{2s_\ell-2s_-+1}\}T\\
 &\le CL(\Delta^2+\Delta)T,
 \end{aligned}
\]
because $s_\ell\ge s_-$. In the finite derivative sum the coefficient
of derivative $\alpha$ is $\Delta^{|\alpha|}A_{\ell\alpha}/\alpha!$.
All factorials are bounded in terms of the fixed group sizes and
dimension. The uniform Gram bound and \eqref{eq:macrocoercivity}
therefore give a lower bound $c_1T$ for the $L^2$ norm of this
sum, where $c_1>0$ is independent of $\Delta$. Subtracting the
remainder yields
\[
 \|p_{\widetilde G,\widetilde\Sigma}-p_{G,\Sigma}\|_2
 \ge \{c_1-CL(\Delta+\Delta^2)\}T\ge c_1T/2
\]
after reducing $\Delta_0$ so that $CL(\Delta_0+\Delta_0^2)\le c_1/2$.
By \eqref{eq:HellL2}, we conclude that $T\le C d(p_{G,\Sigma},p_{\widetilde G,\widetilde\Sigma})$ for
either density distance.
Since $|A_{\ell0}|\le T$, this proves the group-mass conclusion.
The bound for $e_\ell$ follows from its preceding inverse estimate
and $\Delta^{-a}+\Delta^{-b}\le2\Delta^{-\max\{a,b\}}$.

\textit{Step 2. Convert the coefficient bound to physical losses.}
Use the labels attaining $e_\ell$ and divide the group weights by
their totals. The triangle inequality gives
\[
 \begin{aligned}
 \sum_i\left|\frac{w_{\ell i}}{W_\ell}
              -\frac{\widetilde w_{\ell i}}{\widetilde W_\ell}\right|
 &\le\frac{\sum_i|w_{\ell i}-\widetilde w_{\ell i}|}{W_\ell}
        +\frac{|W_\ell-\widetilde W_\ell|}{W_\ell}\\
 &\le\frac{2}{W_\ell}
                   \sum_i|w_{\ell i}-\widetilde w_{\ell i}|
 \le Ce_\ell.
 \end{aligned}
\]
Both totals are bounded below. Lemma~\ref{lem:transport}, applied
to these conditional probability measures, bounds their normalized
location transport by $Ce_\ell$. Push its coupling forward by
$a\mapsto m_\ell+\Delta a$ and multiply its mass by
$\min(W_\ell,\widetilde W_\ell)\le1$. The resulting partial
coupling has cost at most $C\Delta e_\ell$ and exhausts the
smaller group mass. Since both full measures have mass one, the
remaining mass on each side is exactly
$\frac12\sum_\ell|W_\ell-\widetilde W_\ell|
=\frac12\sum_\ell|A_{\ell0}|$. Couple that mass across the
full support, whose diameter is at most $2M$. Therefore
\begin{equation}\label{eq:clustertransport}
 W_1(G,\widetilde G)\le C\sum_\ell|A_{\ell0}|+C\Delta\sum_\ell e_\ell.
\end{equation}
Substituting the estimates from Step 1 gives
\[
 \begin{aligned}
 W_1(G,\widetilde G)&\le C d(p_{G,\Sigma},p_{\widetilde G,\widetilde\Sigma})
       \{1+\Delta^{-(2s_+-2)}+\Delta^{-(2s_--1)}\},\\
 \|\Sigma-\widetilde\Sigma\|_F&=\Delta^2\|B\|_F
       \le C d(p_{G,\Sigma},p_{\widetilde G,\widetilde\Sigma})\Delta^{-(2s_--2)}.
 \end{aligned}
\]
When $s_+\ge2$, these bounds imply \eqref{eq:sharedmulti}.
The separate singleton assertion is stronger than the generic
normalized-coordinate estimate, and follows from the first heat
moments without a second density expansion. Let $s_\ell=1$,
put $u_\ell=\Delta a_{\ell1}$ and
$\widetilde u_\ell=\Delta\widetilde a_{\ell1}$, and write
$\boldsymbol A_{\ell,1}=(A_{\ell,e_r})_{r=1}^p$, where $e_r$
is the $r$th coordinate multiindex. Since
$\poly_{e_r}(a,B)=a_r$, these coefficients give the exact identity
\[
 \widetilde W_\ell(\widetilde u_\ell-u_\ell)
 =\Delta\boldsymbol A_{\ell,1}-A_{\ell0}u_\ell.
\]
The definition of $T$ gives
$\Delta\|\boldsymbol A_{\ell,1}\|_2\le T$ and
$|A_{\ell0}|\le T$. The normalized mean bound gives
$\|u_\ell\|_2\le C\Delta\le C$. Dividing only by
the group mass $\widetilde W_\ell$, which is bounded below,
therefore yields
\[
 \|\widetilde\mu_{\ell1}-\mu_{\ell1}\|_2
 =\|\widetilde u_\ell-u_\ell\|_2
 \le CT\le C d(p_{G,\Sigma},p_{\widetilde G,\widetilde\Sigma}).
\]
No restriction has been made on the sizes of the other groups.

If all groups are singletons, match the smaller of the two masses
at the corresponding means and transport the remaining mass across
the bounded support. This costs at most
\[
 C\sum_\ell|A_{\ell0}|
   +\sum_\ell\min(W_\ell,\widetilde W_\ell)
                 \|\widetilde\mu_{\ell1}-\mu_{\ell1}\|_2
 \le CT.
\]
Since $s_-=1$, the covariance estimate in Step 1 also gives
$\|\Delta^2B\|_F\le CT$. The bound for $T$ proves the
claimed linear inequality for the sum of the two physical losses.
\end{proofbody}

\subsubsection{Sharpness in part (iii)}\label{proof:sharedmultisharp}
\begin{proofbody}
Part~(i) gives the upper bounds on the two suprema. To prove the
reverse bounds, fix the true family in part~(iii). If $L\ge2$,
we may take $D_0=\tfrac12\min_{\ell\ne h}\|m_\ell-m_h\|_2>0$.
Each true mean lies within $A\Delta$ of its center, so
Definition~\ref{def:multicluster} holds for all sufficiently small
$\Delta$. At each scale we keep $(G_\Delta,\Sigma)$ fixed and
vary the fitted pair $(\widetilde G_t,\widetilde\Sigma(t))$ along
smooth curves starting at $(G_\Delta,\Sigma)$. Write the fitted
means and covariance along each curve as
\[
 \widetilde\mu_{\ell i}(t)=m_\ell+\Delta a_{\ell i}(t)u,
 \qquad \widetilde\Sigma(t)=\Sigma+\Delta^2 b(t)uu^{\mathsf T},
\]
where $a_{\ell i}(t)$ and $b(t)$ are scalars with
$a_{\ell i}(0)=z_{\ell i}$ and $b(0)=0$. Since
$\|u\|_2=\|uu^{\mathsf T}\|_F=1$, the scalar radius and separation
conditions coincide with those along the direction $u$ in (iii).

\emph{Covariance error.}
Set $b(t)=t$ in every cluster and keep each mass $W_\ell$ fixed.
Within cluster $\ell$, suppress the cluster index, write $s=s_\ell$
and let $q_i=w_{\ell i}/W_\ell$ be the conditional weights.
We choose the weights and nodes so that the first $2s-1$
conditional heat moments remain fixed. In independent weight
coordinates, the map
\[
 (q,a,b)\longmapsto
 \bigl(\Mom_1(q,a,b),\ldots,\Mom_{2s-1}(q,a,b),b\bigr)
\]
has a block triangular differential at $(q,z,0)$. Its first
diagonal block is the discrete moment differential, which is
invertible by Lemma~\ref{lem:momentinverse}. Lemma~\ref{lem:inversecurve}
therefore gives a smooth curve $(q(t),a(t),t)$ with the required
moments and displacement $O(|t|)$. For $s=1$ the weight and node
stay fixed.

To identify the first changing moment, put $Q(x)=\prod_i(x-z_i)$.
Since $Q^2$ is monic of degree $2s$ and has a double zero at each
node, \eqref{eq:sharedtangentfunctional} gives
\[
 \left.\frac{\mathrm d}{\mathrm d t}\Mom_{2s}(q(t),a(t),t)\right|_{t=0}
 =\frac12\sum_i q_i(Q^2)''(z_i)
 =\sum_i q_i Q'(z_i)^2>0.
\]
Thus the discrepancy at degree $2s$ is comparable to $|t|$.
By \eqref{eq:triangular}, replacing $0$ and $t$ by $b_0$ and
$b_0+t$ preserves both the lower moment equalities and the
difference at degree $2s$. The same curve therefore works at
any interior scalar reference increment $b_0$.

Multiplying the conditional weights by $W_\ell$ restores the
original mass of each cluster. The strict bounds in (iii) allow
a common interval $|t|\le t_0$ independent of $\Delta$ on which
all weight, location and covariance constraints hold in normalized
coordinates. Interiority of the physical centers and covariance
then ensures admissibility for all sufficiently small $\Delta$.

Write $\partial_u=u^{\mathsf T}\partial_m$.
The matrix heat equation gives
$D_\Sigma[uu^{\mathsf T}]=\partial_u^2/2$.
Consequently the scalar moment cancellations remain exact in the
multivariate density expansion: a scalar coefficient of heat degree
$r$ multiplies $\Delta^r\partial_u^r/r!$ at the physical center.
The fixed positive group mass simply multiplies that coefficient.
The finite family $(\partial_u^r\ph_p(\cdot;m_\ell,\Sigma))
_{\ell,\,0\le r\le2s_\ell}$ is linearly independent.
Indeed, expand each directional derivative into the multiindex
derivatives in Lemma~\ref{lem:mdanalytic}. A zero combination would force
all its polynomial coefficients to vanish by Gaussian derivative
independence, and $(u^{\mathsf T}z)^r$ is a nonzero homogeneous
polynomial for every $r$. Its Gram matrix is therefore positive
definite. The associated coefficient bound controls the coefficient
in a smallest group, whose magnitude is at least
$c|t|\Delta^{2s_-}$; the summed difference remainder is
$O(|t|\Delta^{2s_-+1})$ by Lemma~\ref{lem:mdanalytic}.
Absorbing that remainder proves the $L^2$ lower bound. Summing the
individual group expansions proves the matching upper bound.

For the Hellinger upper bound, write the density difference as
$\sum_\ell f_\ell$ and the reference density as
$\sum_\ell p_\ell$, retaining each group's mass in these
subdensities. Pointwise Cauchy--Schwarz gives
\[
 \frac{(\sum_\ell f_\ell)^2}{\sum_\ell p_\ell}
 \le\sum_\ell\frac{f_\ell^2}{p_\ell}.
\]
Each $p_\ell$ has its own uniform Gaussian lower envelope by
Lemma~\ref{lem:mdanalytic}. Integrating over $\R^p$ and using the
weighted group expansions proves the upper Hellinger bound.
The compact density comparison gives its lower bound from $L^2$.
Thus $d(p_{G_\Delta,\Sigma},p_{\widetilde G_t,\widetilde\Sigma(t)})\asymp|t|\Delta^{2s_-}$ and
$\|\Sigma-\widetilde\Sigma(t)\|_F=|t|\Delta^2$, which rules out a
smaller covariance power in every fixed dimension.

\emph{Mean transport.}
If all sizes equal $s\ge2$, the same curve changes each group's
conditional second location moment by exactly $-t$.
We give an explicit global transport test, since the individual
group transports need not add under an optimal global coupling.
Fix a selected group $\ell$ and a smooth cutoff
$\chi_\ell:\R^p\to[0,1]$ equal to one on a neighborhood of
$m_\ell$ and zero on neighborhoods of every other center.
These neighborhoods can be disjoint because the centers are fixed
and distinct. Choose a smooth compactly supported function
$\psi:\R\to\R$ equal to $a^2$ on the fixed interval
containing all normalized nodes of group $\ell$ along the curve.
Define
\[
 \Psi_{\ell,\Delta}(x)
 =\Delta\chi_\ell(x)
     \psi\!\left(\frac{u^{\mathsf T}(x-m_\ell)}{\Delta}\right).
\]
The product and chain rules give the uniform bound
\[
 \|\nabla\Psi_{\ell,\Delta}(x)\|_2
 \le\Delta\|\nabla\chi_\ell\|_\infty\|\psi\|_\infty
       +\|\chi_\ell\|_\infty\|\psi'\|_\infty
 \le C,\qquad 0<\Delta\le1.
\]
For sufficiently small $\Delta$, this test is zero on every other
group and equals $\Delta a^2$ on the selected group's support.
Since its mass $W_\ell$ is fixed, its expectation difference is
exactly $-W_\ell\Delta t$. Integrating the Lipschitz inequality
against any coupling therefore gives
$W_1(G_\Delta,\widetilde G_t)\ge W_\ell\Delta|t|/C$.
Together with the density order $|t|\Delta^{2s}$, this forces the
location power to be at least $2s-1$.

To check the matched mean loss, we must also rule out a change
in weights alone. In the same cluster, set $P(x)=x^{s-2}Q(x)$.
Applying the preserved moments to $\T_{-t}P$ and using
Lemma~\ref{lem:heatoperator} gives
\[
 \sum_i q_i(t)P(a_i(t))=\sum_i q_i(\T_{-t}P)(z_i).
\]
The right side is a polynomial in $t$ with leading coefficient
$(-1)^{s-1}(2s-2)!/\{2^{s-1}(s-1)!\}$, since $P$ is monic of
degree $2s-2$. Hence it is nonzero for all sufficiently small
$t\ne0$. As $P$ vanishes at every original node, the two node
sets differ. For any such fixed $t$, minimizing over the finitely
many matchings gives a physical mean loss of at least $c_t\Delta$.
The normalized covariance change is $|t|$.

If the sizes are unequal, then $s_+\ge s_-+1$, so
$r_{\rm loc}=2s_+-2$. Vary only a largest group, keep $b=0$,
and use its conditional discrete moment inverse to preserve degrees
$0,\ldots,2s_+-2$ while changing degree $2s_+-1$ by $t$.
Its group mass remains fixed. The discrete differential is invertible
by Lemma~\ref{lem:momentinverse}, so this curve exists and has
coordinate displacement $O(|t|)$. In the preceding test construction,
take $\psi$ equal to $a^{2s_+-1}$ on the normalized support interval
and compactly supported elsewhere. The same gradient estimate gives
a uniform Lipschitz constant, and the expectation difference is
$W_\ell\Delta t$. Hence global mean transport is at least
$c\Delta|t|$. Matching within the changing group gives the reverse
bound. The first changing density coefficient multiplies
$\partial_u^{2s_+-1}$ at that center and is nonzero. Its norm and
the weighted remainder bounds give
$d(p_{G_\Delta,\Sigma},p_{\widetilde G_t,\widetilde\Sigma(t)})\asymp|t|\Delta^{2s_+-1}$. Therefore a location power below
$2s_+-2$ is impossible. Both constructions work for every fixed
configuration of distinct interior physical centers in $\R^p$,
provided the class contains the stipulated interior normalized
shapes.

If all groups are singletons, the common-covariance curve already
gives $d(p_{G_\Delta,\Sigma},p_{\widetilde G_t,\widetilde\Sigma(t)})\asymp\Delta^2|t|$ and covariance loss
$\Delta^2|t|$. For the mean loss, fix the weights and covariance
and change the normalized mean of one group by $tu$. Its first
density coefficient is the nonzero directional derivative times
$W_\ell\Delta t$, with difference remainder
$O(\Delta^2|t|)$. The same weighted estimates give
$d(p_{G_\Delta,\Sigma},p_{\widetilde G_t,\widetilde\Sigma(t)})\asymp\Delta|t|$. The localized test above with $\psi(a)=a$
on the normalized support interval gives mean transport at least
$c\Delta|t|$, and matching gives the reverse bound. For each
loss, a negative separation power would contradict these orders
as $\Delta\downarrow0$.

For each loss, choose a sufficiently small fixed $t\ne0$ on the
corresponding curve. For every sufficiently small $\Delta$, the
resulting fit belongs to $\mathcal A_\Delta$. Dividing the loss
by the density distance gives lower bounds of order
$\Delta^{-r_{\rm loc}}$ and $\Delta^{-r_\Sigma}$, respectively,
for the two suprema.
\end{proofbody}

\subsection{Unstructured regime}\label{app:sharedglobal}

\subsubsection{Scalar moment comparisons}

We first derive the scalar variance bound from the moment
comparisons of \citet{wu2020}. We then give a direct polynomial
argument that controls both the variance and the location law.

\begin{lemma}[True separation in the scalar variance comparison]
\label{lem:wuonesided}
Fix $k_0\ge2$, $M>0$, $0<v_-\le v_+<\infty$, and $w_*>0$.
Let $G=\sum_{i=1}^{k_0} w_i\delta_{\mu_i}$ have exactly $k_0$
distinct atoms in $[-M,M]$, each with weight at least $w_*$.
Let $\widetilde G$ have at most $k_0$
atoms in the same interval, with arbitrary probability weights.
For $v,\widetilde v\in[v_-,v_+]$, put
\[
 \Delta=\min\{1,\min_{i\ne j}|\mu_i-\mu_j|\}.
\]
Then
\[
 |v-\widetilde v|
 \le C\min\left\{
 \frac{\mathfrak m_{2k_0}(p_{G,v},p_{\widetilde G,\widetilde v})}{\Delta^{2k_0-2}},
 \mathfrak m_{2k_0}(p_{G,v},p_{\widetilde G,\widetilde v})^{1/k_0}\right\},
\]
where $C$ depends only on $k_0,M,v_-,v_+,w_*$.
This is a consequence of Propositions~3 and~6 of the expanded
arXiv version of \citet{wu2020}.
\end{lemma}

\begin{proof}
After a fixed rescaling, Proposition~3 of \citet{wu2020} gives
\begin{equation}\label{eq:wupreliminary}
 \begin{aligned}
 W_1(G,\widetilde G)&\le
 C\mathfrak m_{2k_0}(p_{G,v},p_{\widetilde G,\widetilde v})^{1/(2k_0)},\\
 |v-\widetilde v|&\le
 C\mathfrak m_{2k_0}(p_{G,v},p_{\widetilde G,\widetilde v})^{1/k_0}.
 \end{aligned}
\end{equation}
For a fit with fewer than $k_0$ atoms, add distinct atoms with
vanishing total mass and rescale the original weights. Both
$W_1$ and the moments in \eqref{eq:wupreliminary} are continuous
under this approximation.

If $\mathfrak m_{2k_0}(p_{G,v},p_{\widetilde G,\widetilde v})
\le c\Delta^{2k_0}$ for sufficiently small $c$, then
$W_1(G,\widetilde G)<w_*\Delta/4$. Each open interval of radius
$\Delta/4$ about a true atom must contain a fitted atom, since
otherwise moving the mass of that true atom alone would cost at
least $w_*\Delta/4$. The intervals are disjoint, so the budget
forces exactly one fitted atom in each. Both laws now have gaps
at least $\Delta/2$. Proposition~6 of \citet{wu2020} with
$L=k_0$ and $\gamma=\Delta/2$ gives
\[
 |v-\widetilde v|\le C\Delta^{-(2k_0-2)}
 \mathfrak m_{2k_0}(p_{G,v},p_{\widetilde G,\widetilde v}).
\]
For larger discrepancies, this inequality follows directly from
the second bound in \eqref{eq:wupreliminary} by raising
$\mathfrak m_{2k_0}(p_{G,v},p_{\widetilde G,\widetilde v})
>c\Delta^{2k_0}$ to the power $-(k_0-1)/k_0$.
\end{proof}

We now prove both the location and variance bounds directly. The
polynomial argument retains individual products of support gaps;
this is the information needed for linear location recovery.

\begin{lemma}[Polynomial shared-variance inversion]\label{lem:sharedmom}
Let $p=1$ and $k_0\ge2$. Suppose $(G,v)$ and
$(\widetilde G,\widetilde v)$ satisfy Assumption~\ref{ass:parameters}
and each mixing measure has at most $k_0$ atoms. With
$\mathfrak m_{2k_0}(p_{G,v},p_{\widetilde G,\widetilde v})$ in
place of the density distance, the second terms in
\eqref{eq:sharedW} and \eqref{eq:sharedv} bound the respective
errors uniformly over all such pairs. If $G$ also satisfies
Assumption~\ref{ass:trueweights}, both inequalities hold with
the stated minima and $\Delta=\Delta_{\rm loc}(G)$.
\end{lemma}

\begin{proof}
Suppose the observation moments through degree $2k_0$ differ by at
most $\varepsilon$. We prove the bounds for every such tolerance.
The global bound first locates the candidate atoms when the moment
error is small relative to separation. In that regime, the positive
witness must retain each node's product of gaps. Those same factors
occur in the interpolation estimate and cancel in the integrated
heat correction, giving a bound linear in $\varepsilon$.

\textit{Step 1: remove the smaller variance and prove global bounds.}
Relabel the two mixtures temporarily so that their variances are $v_+\ge v_-$. Let $A$ and $B$ be their location mixing measures, respectively, let $p_+$ and $p_-$ denote the corresponding densities, and put $t=v_+-v_-$. Let $F$ be the law of $Z+\sqrt t\,N$, where $Z\sim A$, $N\sim N(0,1)$ are independent. For a polynomial $P$ of degree at most $2k_0$, define
\begin{equation}\label{eq:Lambda}
 \Lambda(P)=\int (\T_{-v_-}P)(x)(p_+-p_-)(x)\,dx.
\end{equation}
The polynomial semigroup identity in Lemma~\ref{lem:heatoperator} gives
\[
 \Lambda(P)=\int \T_{v_+}\T_{-v_-}P\,dA
             -\int \T_{v_-}\T_{-v_-}P\,dB
           =\int P\,d(F-B).
\]
All operators in this identity act on the finite-dimensional space
of polynomials of degree at most $2k_0$, where the inverse heat
transform is algebraically defined. Write $\|P\|_{\rm coef}=\sum_r|p_r|$ if $P(x)=\sum_rp_rx^r$. The coefficient bound in Lemma~\ref{lem:heatoperator}, and the fact that the zeroth moments agree, imply
\begin{equation}\label{eq:Lambdabound}
 |\Lambda(P)|\le C\varepsilon\|P\|_{\rm coef},\qquad \deg P\le2k_0.
\end{equation}
Here and below constants in this lemma depend only on $k_0,M,\underline v,\overline v$, and, for the separated conclusion, $w_*$. They do not depend on the number of distinct candidate atoms.

\textit{A positive polynomial bounds the variance difference.}
Write $B=\sum_{j=1}^m\beta_j\delta_{x_j}$ with distinct nodes, $1\le m\le k_0$, and let $Q(x)=\prod_{j=1}^m(x-x_j)$. Since $Q^2$ vanishes on $B$ and is nonnegative,
\begin{equation}\label{eq:Qwitness}
 0\le\int Q^2\,dF=\Lambda(Q^2)\le C\varepsilon.
\end{equation}
Indeed, $\|Q^2\|_{\rm coef}\le(1+M)^{2m}$, so the last constant is uniform. Conditional on $Z=z$, Lemma~\ref{lem:Hermitenorm} gives
\[
 \E Q(z+\sqrt t\,N)^2\ge m!t^m.
\]
Integrating with respect to $A$ proves $m!t^m\le C\varepsilon$. Consequently, if $0<\varepsilon\le1$, then
\begin{equation}\label{eq:roughvariance}
 t\le C\varepsilon^{1/m}\le C\varepsilon^{1/k_0}.
\end{equation}
The second inequality uses $m\le k_0$ and $\varepsilon\le1$. If $\varepsilon=0$, this same argument gives $t=0$.

\textit{Obtain a location bound without separation.}
Take a real smooth $1$-Lipschitz function $\psi$ with $\psi(0)=0$; such tests suffice by Lemma~\ref{lem:transport}. For $0<h\le1$, use the mollified function $\psi_h$ and its Hermite interpolant $P_h$ from Lemma~\ref{lem:smoothinterp}, at the $m$ nodes of $B$. Since $P_h=\psi_h$ on $B$, the triangle inequality, the interpolation remainder, and \eqref{eq:Qwitness} give
\begin{align}
 \left|\int\psi\,d(F-B)\right|
 &\le 2\|\psi-\psi_h\|_\infty
       +|\Lambda(P_h)|+\int|\psi_h-P_h|\,dF\notag\\
 &\le C h+C\varepsilon h^{-(2m-2)}
                +C h^{1-2m}\int Q^2\,dF\notag\\
 &\le C\{h+\varepsilon h^{-(2m-2)}+\varepsilon h^{-(2m-1)}\}.
 \label{eq:roughWcalculation}
\end{align}
For $0<\varepsilon\le1$, set $h=\varepsilon^{1/(2m)}$. The three terms are respectively $\varepsilon^{1/(2m)}$, $\varepsilon^{1/m}$, and $\varepsilon^{1/(2m)}$. Taking the supremum over $\psi$ yields
\[
 W_1(F,B)\le C\varepsilon^{1/(2m)}.
\]
The coupling $(Z,Z+\sqrt t\,N)$ gives $W_1(A,F)\le\sqrt t\,\E|N|$. Combining this coupling bound with \eqref{eq:roughvariance} and
the transport triangle inequality gives
\begin{equation}\label{eq:roughW}
 W_1(A,B)\le C\varepsilon^{1/(2m)}\le C\varepsilon^{1/(2k_0)}.
\end{equation}
If $\varepsilon=0$, first take $h\downarrow0$ in \eqref{eq:roughWcalculation}; this gives $F=B$, and $t=0$ gives $A=B$. If $\varepsilon>1$, both asserted H\"older estimates follow after increasing $C$, because $W_1(A,B)\le2M$ and $t\le\overline v-\underline v$.

\textit{Step 2: retain separation in the polynomial witnesses.}
Return to the true mixing measure $G$, which has $k_0$ atoms of weight at least $w_*$. Put $\Delta=\Delta_{\rm loc}(G)$. We first treat
\begin{equation}\label{eq:smallmomentregime}
 \varepsilon\le c_0\Delta^{2k_0},
\end{equation}
where $c_0>0$ will depend only on the stated compactness and weight
constants. Fix $0<\eta\le1/8$ and set $\eta'=\eta/2$. Equations \eqref{eq:roughW} and \eqref{eq:roughvariance} imply
\[
 W_1(G,\widetilde G)\le C_1c_0^{1/(2k_0)}\Delta,
 \qquad \sqrt t\le C_2c_0^{1/(2k_0)}\Delta.
\]
Choose $c_0>0$ so that
\[
 2C_1c_0^{1/(2k_0)}/\eta'\le w_*/2,
 \qquad C_2c_0^{1/(2k_0)}\le\eta/2.
\]
Lemma~\ref{lem:transportpartition}, applied on mean space with
truth $G$, candidate $\widetilde G$, radius factor $\eta'$,
and power one, gives
\[
 \widetilde G(A_0)+\sum_j|\widetilde G(A_j)-w_j|
 \le 2(\eta'\Delta)^{-1}W_1(G,\widetilde G)\le w_*/2,
\]
where $A_j=B(\mu_j,\eta'\Delta)$ and $A_0$ is their
complement. Since $k=k_0$, the candidate support has
exactly one atom in each ball, and every fitted weight is at least
$w_*/2$. The second inequality in the choice of $c_0$ controls
the Gaussian perturbation used below.

Both $A$ and $B$ consequently have $k_0$ atoms, with weights bounded below. Label $B$ by $x_j$ and $A$ by $z_j$, and put $u_j=z_j-x_j$, $\delta=\Delta/2$. The candidate gaps are at least $(1-2\eta')\Delta\ge\delta$, and the true gaps are at least $\Delta\ge\delta$. The preceding choices ensure
\begin{equation}\label{eq:matchedsmall}
 |u_j|\le\eta\delta,\qquad \sqrt t\le\eta\delta,
 \qquad \min_{i\ne j}|x_i-x_j|\ge\delta.
\end{equation}
The requirements imposed on $c_0$ are finitely many fixed positive
upper bounds, so they can be satisfied simultaneously.

\textit{Retain the individual products of gaps in the positive witness.}
Let $\alpha_j$ be the weights of $A$ and define
\[
 \Gamma_j=\prod_{i\ne j}|x_j-x_i|.
\]
On the event $|N|\le1$, \eqref{eq:matchedsmall} gives $|u_j+\sqrt tN|\le2\eta\delta$. For $i\ne j$,
\[
 |z_j+\sqrt tN-x_i|
 \ge |x_j-x_i|-2\eta\delta
 \ge(1-2\eta)|x_j-x_i|.
\]
It follows that
\[
 Q(z_j+\sqrt tN)^2
 \ge(1-2\eta)^{2k_0-2}\Gamma_j^2(u_j+\sqrt tN)^2
 \quad\hbox{on }\{|N|\le1\}.
\]
Symmetry of $N$ makes the truncated cross term zero. With $p_0=\Pr(|N|\le1)>0$ and $p_2=\E[N^2\mathbf1_{\{|N|\le1\}}]>0$, integration yields
\begin{equation}\label{eq:weightedwitness}
 \sum_j\alpha_j\Gamma_j^2(u_j^2+t)
 \le C\int Q^2\,dF\le C\varepsilon.
\end{equation}
Since $\Gamma_j\ge\delta^{k_0-1}$ and $\sum_j\alpha_j=1$, this proves
\begin{equation}\label{eq:refinedvariance}
 t\le C\varepsilon\delta^{-(2k_0-2)}.
\end{equation}
For location recovery, we retain the weighted form
\eqref{eq:weightedwitness}. Its factors $\Gamma_j^2$ will cancel
the corresponding interpolation factors; using only their minimum
at this stage would weaken the resulting exponent.

\textit{Interpolate the transport test and integrate the heat equation.}
Let $P$ be the paired interpolant in Lemma~\ref{lem:pairedinterp} for a smooth $1$-Lipschitz test $\psi$ with $\psi(0)=0$. It agrees with $\psi$ at all $x_j,z_j$. Thus
\begin{align}
 \int\psi\,d(A-B)
 &=\int P\,d(A-B)\notag\\
 &=\Lambda(P)-\sum_j\alpha_j\{\T_tP(z_j)-P(z_j)\}.
 \label{eq:transportheatidentity}
\end{align}
The first term is bounded by $C\varepsilon\delta^{-(2k_0-2)}$, by \eqref{eq:Lambdabound} and \eqref{eq:Pcoef}. For the second term, the polynomial heat equation gives the exact identity
\[
 \T_tP(z_j)-P(z_j)=\frac12\int_0^t\E P''(z_j+\sqrt sN)\,ds.
\]
The expectation bound \eqref{eq:heatPsecond} applies for every $0\le s\le t$, by \eqref{eq:matchedsmall}. Therefore
\begin{align*}
 \sum_j\alpha_j|\T_tP(z_j)-P(z_j)|
 &\le C t\delta^{-(2k_0-1)}\sum_j\alpha_j\Gamma_j^2\\
 &\le C\varepsilon\delta^{-(2k_0-1)},
\end{align*}
where the last inequality uses
$t\sum_j\alpha_j\Gamma_j^2\le C\varepsilon$ from
\eqref{eq:weightedwitness}. Since $\delta\le1$, the first term of \eqref{eq:transportheatidentity} has the same upper bound. Taking the transport supremum gives
\begin{equation}\label{eq:refinedW}
 W_1(A,B)\le C\varepsilon\delta^{-(2k_0-1)}
             \le C\varepsilon\Delta^{-(2k_0-1)}.
\end{equation}
Equation \eqref{eq:refinedvariance} similarly gives the desired power $2k_0-2$ for the variance.

\textit{Step 3: cover the complementary regime.}
Suppose $\varepsilon>c_0\Delta^{2k_0}$. Then
\[
 \varepsilon^{1/(2k_0)}
 \le c_0^{-(2k_0-1)/(2k_0)}\varepsilon\Delta^{-(2k_0-1)},
 \qquad
 \varepsilon^{1/k_0}
 \le c_0^{-(k_0-1)/k_0}\varepsilon\Delta^{-(2k_0-2)}.
\]
Both inequalities follow by dividing by their left sides and using
$(\varepsilon/\Delta^{2k_0})^{(2k_0-1)/(2k_0)}>c_0^{(2k_0-1)/(2k_0)}$ and its corresponding exponent $(k_0-1)/k_0$. The H\"older bounds in Step 1 therefore imply the separation estimates also in this regime. Both the H\"older and linear bounds now hold throughout the model.
Taking the larger of their constants gives the stated minimum and
completes the proof.
\end{proof}

\subsubsection{Proof of Theorem~\ref{thm:sharedglobal}}\label{proof:sharedglobal}
\begin{proofbody}
We first lift Lemma~\ref{lem:sharedmom} to arbitrary dimension.
For the moment bounds used in Theorem~\ref{thm:statsharedglobal},
we begin with any two pairs satisfying Assumption~\ref{ass:parameters}
with at most $k_0$ atoms each. We impose Assumption~\ref{ass:trueweights}
only when we use the minimum gap of $G$.

\textit{Step 1. Projection onto a common direction.}
List all nonzero differences between means in the union of the two
supports. If $\Sigma\ne\widetilde\Sigma$, also list the symmetric
matrix $\Sigma-\widetilde\Sigma$.
Lemma~\ref{lem:goodprojection} provides a unit direction $u$ and
a constant $c_*>0$, depending only on $p,k_0$, such that
\[
 |u^{\mathsf T}(\mu-\mu')|\ge c_*\|\mu-\mu'\|_2,
 \qquad
 |u^{\mathsf T}(\Sigma-\widetilde\Sigma)u|
       \ge c_*\|\Sigma-\widetilde\Sigma\|_F.
\]
The first inequality holds for all pairs in that union. The second
is automatic if the covariance difference is zero. Decrease $c_*$
to at most one. Let $G_u,\widetilde G_u$ be the projected location
laws and put $v_u=u^{\mathsf T}\Sigma u$,
$\widetilde v_u=u^{\mathsf T}\widetilde\Sigma u$.
The means remain in $[-M,M]$ and the variances in
$[\underline v,\overline v]$. Projection preserves each location
weight and the number of distinct means. Moreover,
\[
 W_1(G,\widetilde G)\le c_*^{-1}W_1(G_u,\widetilde G_u),
 \qquad
 \|\Sigma-\widetilde\Sigma\|_F
       \le c_*^{-1}|v_u-\widetilde v_u|.
\]
The transport inequality follows by lifting the projected coupling
entry by entry, as in Lemma~\ref{lem:projectiontransport}.
If $G$ satisfies Assumption~\ref{ass:trueweights}, the capped
separation $\Delta_u$ of $G_u$ satisfies $\Delta_u\ge c_*\Delta$
since $c_*\le1$.

The observation-moment version of \eqref{eq:projectionmomentbound},
with $R=2k_0$, bounds the projected discrepancy by
\[
 \mathfrak m_{2k_0}(p_{G_u,v_u},p_{\widetilde G_u,\widetilde v_u})
 \le p^{k_0}\mathfrak m_{2k_0}(p_{G,\Sigma},p_{\widetilde G,\widetilde\Sigma}).
\]
This holds for the
direction just chosen, since the coefficient bound is uniform on
the unit sphere. Apply Lemma~\ref{lem:sharedmom} to
these scalar mixtures. The H\"older bounds and the two lifting
inequalities above give, uniformly over the full class,
\[
 \begin{aligned}
 W_1(G,\widetilde G)&\le C\mathfrak m_{2k_0}(p_{G,\Sigma},p_{\widetilde G,\widetilde\Sigma})^{1/(2k_0)},\\
 \|\Sigma-\widetilde\Sigma\|_F&\le C\mathfrak m_{2k_0}(p_{G,\Sigma},p_{\widetilde G,\widetilde\Sigma})^{1/k_0}.
 \end{aligned}
\]
Under the true weight floor, its separated inequalities also give
\[
 \begin{aligned}
 W_1(G,\widetilde G)&\le C\mathfrak m_{2k_0}(p_{G,\Sigma},p_{\widetilde G,\widetilde\Sigma})\Delta^{-(2k_0-1)},\\
 \|\Sigma-\widetilde\Sigma\|_F
          &\le C\mathfrak m_{2k_0}(p_{G,\Sigma},p_{\widetilde G,\widetilde\Sigma})\Delta^{-(2k_0-2)}.
 \end{aligned}
\]
Substitution of $\Delta_u\ge c_*\Delta$ changes only the
constants. Taking the smaller bound for each loss proves every
raw-moment assertion for $k_0\ge2$. This argument also covers $p=1$,
where one may take $u=1$. It requires no restriction on fitted
weights, and projected scalar variances can be compared regardless
of the ordering of the original covariance matrices.

\textit{Step 2. Density distances.}
Lemma~\ref{lem:rawLtwo}, with $N=2k_0$, derivative order zero, and
moment degree $2k_0$, gives
for either distance
\[
 \mathfrak m_{2k_0}(p_{G,\Sigma},p_{\widetilde G,\widetilde\Sigma})
 \le C_M d(p_{G,\Sigma},p_{\widetilde G,\widetilde\Sigma}).
\]
For a bound with error exponent $a>0$, this substitution multiplies
its constant by $C_M^a$. It is therefore valid for both terms in
each minimum. Adding the two separated inequalities after
multiplication by their separation powers gives
\eqref{eq:sharedcombined} with $c=(C_1+C_2)^{-1}$, where
$C_1$ and $C_2$ are the constants in the two inequalities.

\textit{Step 3. Sharpness.}
Take $L=1$ and fix a small $t\ne0$ in the construction for
Theorem~\ref{thm:sharedmulti}(iii). The true separation is
comparable to $\Delta$, the density discrepancy has order
$\Delta^{2k_0}$, and the mean transport and covariance difference
have orders $\Delta$ and $\Delta^2$, respectively. These orders
exclude smaller separation powers in \eqref{eq:sharedcombined}.

In Appendix~\ref{proof:sharedquadrature}, take the $k_0$-atom
quadrature mixture as the truth and the single Gaussian as the
fit. The quadrature weights satisfy the assumed weight floor
whenever $w_*$ is at most their minimum. The same three orders
then exclude larger H\"older exponents in \eqref{eq:sharedW}
and \eqref{eq:sharedv}. Lemma~\ref{lem:embedding} preserves the
orders in both constructions in every fixed dimension.
\end{proofbody}

\subsubsection{The case of a single Gaussian}\label{proof:singleton}
For $k_0=1$, the first moment vector and second raw-moment
matrix are $\mu$ and $\Sigma+\mu\mu^{\mathsf T}$. Entrywise
comparison and the triangle inequality yield
\begin{align*}
 \|\mu-\widetilde\mu\|_2&\le\sqrt p\,\mathfrak m_2(p_{G,\Sigma},p_{\widetilde G,\widetilde\Sigma}),\\
 \|\Sigma-\widetilde\Sigma\|_F
 &\le p\mathfrak m_2(p_{G,\Sigma},p_{\widetilde G,\widetilde\Sigma})+
             \|\mu\mu^{\mathsf T}-\widetilde\mu\widetilde\mu^{\mathsf T}\|_F\\
 &\le p\mathfrak m_2(p_{G,\Sigma},p_{\widetilde G,\widetilde\Sigma})+
       (\|\mu\|_2+\|\widetilde\mu\|_2)
                                    \|\mu-\widetilde\mu\|_2\\
 &\le(p+2M\sqrt p)\mathfrak m_2(p_{G,\Sigma},p_{\widetilde G,\widetilde\Sigma}).
\end{align*}
The penultimate line uses
$\mu\mu^{\mathsf T}-\widetilde\mu\widetilde\mu^{\mathsf T}
=(\mu-\widetilde\mu)\mu^{\mathsf T}
+\widetilde\mu(\mu-\widetilde\mu)^{\mathsf T}$ and
$\|ab^{\mathsf T}\|_F=\|a\|_2\|b\|_2$.
Lemma~\ref{lem:rawLtwo} again gives either density version.

\subsubsection{Justification of Remark~\ref{rem:isotropicextension}}
\begin{proofbody}
The product embedding in Lemma~\ref{lem:embedding} uses diagonal
matrices throughout each scalar family. It therefore proves the
asserted diagonal sharpness. Restriction of the upper inequalities
to this submodel preserves their constants. The moment estimator's
proof uses only compactness, inclusion of the truth, and those moment
inequalities; restricting its minimization to diagonal matrices
therefore preserves its risk bounds.

Let all means of $G$ and $\widetilde G$ lie in a known affine space $m_*+V$, with $V$
a proper linear subspace. Choose a unit $u\in V^\perp$ and put
$a=u^{\mathsf T}m_*$. Every projected component has mean $a$
and variance $v$ when its covariance is $vI_p$. Hence its mixture
is exactly $N(a,v)$ and
\[
 v-\widetilde v
   =\int (u^{\mathsf T}x-a)^2\{p_{G,vI_p}(x)-p_{\widetilde G,\widetilde v I_p}(x)\}\,dx.
\]
The polynomial has degree two. Its coefficient norm is uniformly
bounded: $\sum_j|u_j|\le\sqrt p$ and $|a|\le M$, the latter
because every admissible mean has projection $a$. Expanding its
square therefore gives
\[
 \begin{aligned}
 |v-\widetilde v|&\le(p+2M\sqrt p+M^2)
 \mathfrak m_2(p_{G,vI_p},p_{\widetilde G,\widetilde v I_p})\\
 &\le C d(p_{G,vI_p},p_{\widetilde G,\widetilde v I_p}),
 \end{aligned}
\]
where the last inequality is Lemma~\ref{lem:rawLtwo}. This proves
the linear bound for both density distances directly, with no
separation factor. The full-covariance lower construction therefore
cannot establish sharpness for every isotropic restriction.
\end{proofbody}

\section{Proofs for unshared covariances in the exact-specified setting}\label{sec:freeproofs}

We prove the multi-cluster bounds, identify the local moment
orders, and then treat the unstructured regime.
Appendix~\ref{app:constructions} gives the alternatives used
both for sharpness of the inverse bounds and for the minimax
lower bounds in Section~\ref{sec:statistics}.
Appendix~\ref{app:conditioning} studies how the local constants
deteriorate near equal covariances.

\subsection{Proof of Theorem~\ref{thm:freemulti} (multi-cluster regime)}\label{app:freegroups}\label{proof:freemulti}

\begin{proofbody}
\emph{Parts (i) and (ii).}

For each nonsingleton cluster use the order $R_\ell$ specified
in the corresponding part of the theorem. Write
$\ph_\ell=\ph_p(\cdot;m_\ell,\Sigma_\ell)$. We first bound the
parameter loss in each cluster by the coefficients of the
expansion about its center. We then use separation of the centers
to bound these coefficients by the density distance.

\emph{Nonsingleton clusters.}
For $s_\ell\ge2$, let $m_{\ell\alpha}=\Mom_\alpha(\theta_\ell)$
and $\widetilde m_{\ell\alpha}=\Mom_\alpha(\widetilde\theta_\ell)$.
Put
\[
 A_{\ell\alpha}=W_\ell m_{\ell\alpha}
                 -\widetilde W_\ell\widetilde m_{\ell\alpha},
 \qquad
 T_\ell=\sum_{|\alpha|\le R_\ell}\Delta^{|\alpha|}|A_{\ell\alpha}|.
\]
The coefficient of degree zero is
$A_{\ell0}=W_\ell-\widetilde W_\ell$. For each $\alpha$,
\[
 W_\ell(m_{\ell\alpha}-\widetilde m_{\ell\alpha})
     =A_{\ell\alpha}-A_{\ell0}\widetilde m_{\ell\alpha}.
\]
Since $W_\ell\ge w_0$ and the normalized moments are bounded,
\[
 \sum_{|\alpha|\le R_\ell}\Delta^{|\alpha|}
       |m_{\ell\alpha}-\widetilde m_{\ell\alpha}|\le C T_\ell.
\]
Apply Lemma~\ref{lem:mdmomentinverse} at order $4s_\ell-2$
in every nonsingleton cluster in part~(i) and in the unselected
clusters in part~(ii). For each selected cluster use its local
inverse at order $R_\ell$, choosing the radius $\eta_\ell$
according to the singular value bound $\kappa_\ell$.
Since $\Delta^{R_\ell}\le\Delta^{|\alpha|}$ for
$|\alpha|\le R_\ell$, both choices give
\begin{equation}\label{eq:clusterTloss}
 |W_\ell-\widetilde W_\ell|+\Delta^{R_\ell}E_\ell\le C T_\ell.
\end{equation}
By \eqref{eq:mdheatexpansion}, the coefficient of
$\partial_m^\alpha\ph_\ell$ in the expansion of the density
difference is $\Delta^{|\alpha|}A_{\ell\alpha}/\alpha!$.
To bound the remainder, first change the mass and then change
the conditional law. The absolute and difference bounds in
Lemma~\ref{lem:mdanalytic} and \eqref{eq:clusterTloss} give an
$L^2$ remainder of at most
\[
 C\Delta^{R_\ell+1}(|W_\ell-\widetilde W_\ell|+E_\ell)
 \le C'\Delta T_\ell .
\]

\emph{Singleton clusters.}
For $s_\ell=1$, write $u=\mu_{\ell1}-m_\ell$ and
$V=\Sigma_{\ell1}-\Sigma_\ell$, and define $\widetilde u$ and
$\widetilde V$ in the same way. Taylor expansion in the physical
parameters and \eqref{eq:matrixheat} give
\[
 \ph_p(\cdot;m_\ell+u,\Sigma_\ell+V)
 =\ph_\ell+u^\mathsf T\partial_m\ph_\ell
       +\tfrac12\sum_{a,b}V_{ab}\partial_{m_a m_b}\ph_\ell+R(u,V).
\]
Both parameter offsets have norm at most $C\Delta$. The uniform
$L^2$ bound on second derivatives in Lemma~\ref{lem:mdanalytic}
therefore gives $\|R(u,V)\|_2\le C\Delta^2$ and, by integrating
the derivative of the remainder along the segment between the offsets,
\[
 \|R(u,V)-R(\widetilde u,\widetilde V)\|_2
 \le C\Delta(\|u-\widetilde u\|_2+\|V-\widetilde V\|_F).
\]
In this case set
\[
 T_\ell=|W_\ell-\widetilde W_\ell|
 +\|W_\ell u-\widetilde W_\ell\widetilde u\|_2
 +\|W_\ell V-\widetilde W_\ell\widetilde V\|_F.
\]
This is comparable to the sum of the absolute coefficients of
the distinct derivatives through order two. Subtracting
$(W_\ell-\widetilde W_\ell)\widetilde u$ from the vector
difference and using $W_\ell\ge w_0$ bounds
$\|u-\widetilde u\|_2$ by $C T_\ell$. The same argument applies to
the covariance increments. Thus the difference of the two
mass-weighted remainders has norm at most $C\Delta T_\ell$.

\emph{Combining the clusters.}
Each true atom is within heat distance $(A+\sqrt A)\Delta$ of
its center by Assumption~\ref{ass:normalized}. For $L\ge2$,
Definition~\ref{def:multicluster} gives
\[
 \rho(c_\ell,c_h)\ge D_0-2(A+\sqrt A)\Delta\ge D_0/2
 \qquad(\ell\ne h)
\]
for sufficiently small $\Delta$. On this compact class of centers,
Lemma~\ref{lem:mdanalytic} and \eqref{eq:macrocoercivity} bound the
$L^2$ norm of the finite expansion below by $c\sum_\ell T_\ell$.
The bound is uniform over the finitely many derivative orders.
For $L=1$ compactness and derivative independence give the same
conclusion. Summing the remainder bounds yields
\[
 \|p_F-p_{\widetilde F}\|_2\ge(c-C\Delta)\sum_\ell T_\ell.
\]
Choose $\Delta_0$ so that $C\Delta_0\le c/2$.
The singleton bounds and \eqref{eq:clusterTloss} now prove
\eqref{eq:freemulti} for $L^2$. The Hellinger bound follows
from \eqref{eq:HellL2}.

\emph{Part (iii).}
For $s_\ell\ge2$, part~(i) bounds $\Delta^{4s_\ell-2}E_\ell$
by a constant times the density distance. Substituting the three
terms in \eqref{eq:grouploss} gives the upper bounds on the
suprema. For the reverse bounds, fix $\ell$ and keep all masses
and all conditional laws outside cluster $\ell$ the same in the
two mixtures.

Adding the unchanged clusters can only decrease the Hellinger
distance between the two contributions of cluster $\ell$. Indeed,
for $a,u,v\ge0$,
\[
 \big|\sqrt{a+u}-\sqrt{a+v}\big|\le|\sqrt u-\sqrt v|.
\]
Apply this inequality pointwise with
$a=\sum_{j\ne\ell}W_jp_{F_j}$, $u=W_\ell p_{F_\ell}$ and
$v=W_\ell p_{\widetilde F_\ell}$. For the $L^2$ distance the
unchanged terms cancel. Thus
\begin{equation}\label{eq:freeclustercomparison}
 \begin{aligned}
 h(p_F,p_{\widetilde F})
 &\le \sqrt{W_\ell}\,h(p_{F_\ell},p_{\widetilde F_\ell}),\\
 \|p_F-p_{\widetilde F}\|_2
 &=W_\ell\|p_{F_\ell}-p_{\widetilde F_\ell}\|_2.
 \end{aligned}
\end{equation}

For the weight and covariance losses, take the reference and a
fixed sufficiently small nonzero $t$ on the curve of
Lemma~\ref{lem:commonmeansharp} with $s=s_\ell$.
Equations~\eqref{eq:commonmeandensity}--\eqref{eq:commonmeanlosses}
give
\[
 d(p_{F_\ell},p_{\widetilde F_\ell})\asymp\Delta^{4s_\ell-2},
 \qquad L_{w,\ell}\asymp1,\qquad L_{\Sigma,\ell}\asymp\Delta^2.
\]
For the mean loss, use the pair of
Lemma~\ref{lem:allcountmatching} with $k_+=k_-=s_\ell$.
The conditional density distance has the same order. The two
normalized multisets of means differ, so the minimum sum of
their distances over the finitely many permutations is positive.
Hence $L_{\mu,\ell}\asymp\Delta$ under the matching in
\eqref{eq:grouploss}. Lemma~\ref{lem:embedding} places both
constructions at the prescribed center $c_\ell$ along an
eigenvector of $\Sigma_\ell$ and preserves all these orders.

We verify that a single choice of class bounds suffices. In every
unchanged cluster choose a fixed normalized shape with positive
conditional weights and distinct pairs. There are only finitely
many shapes as $\ell$ and the choice of loss vary. We may thus
fix $A<\infty$ and $a_*,w_*>0$ in Assumption~\ref{ass:normalized}
for all of them, and take $w_0=\min_j W_j$. Interiority gives
physical admissibility for small $\Delta$. For $L\ge2$, take
$D_0=\tfrac12\min_{j\ne h}\rho(c_j,c_h)>0$. Each true atom lies
within heat distance $(A+\sqrt A)\Delta$ of its center. Hence
two true atoms in different clusters are at least
$2D_0-2(A+\sqrt A)\Delta\ge D_0$ apart for all sufficiently
small $\Delta$. This verifies Definition~\ref{def:multicluster}.
For $L=1$ the separation condition is vacuous.
The pairs therefore satisfy part~(i), which also makes their
density distances positive. Dividing each displayed loss by
the corresponding upper bound from \eqref{eq:freeclustercomparison}
proves the three lower bounds.
\end{proofbody}

\subsection{Local heat orders}\label{app:localorder}

\subsubsection{Proof of Proposition~\ref{prop:localorder}}\label{proof:localorder}
\begin{proofbody}
Full rank gives the local inverse.
Lemma~\ref{lem:rankcertificate} quantifies the singular value bound
and the radius of inversion in terms of a nonzero minor and derivative
bounds. To show that the exponent is necessary, choose a direction
annihilated by all lower-order moments.
The perturbation size will depend on $\Delta$, making the quadratic
parameter remainder smaller than the first detectable heat term.

\textit{Step 1: choose a neighborhood and quantify its inverse.}
Use $s-1$ independent weights and the upper-triangular covariance
coordinates, as in the definition of $J_r^{(p)}$. The moment map
is polynomial on the entire ambient coordinate space. Choose an
enlarged bounded box containing a ball of a fixed radius around
every reference in the stipulated compact class. We first prove
the inverse for admissible endpoints in such a ball; the joining
segments need not satisfy the normalized class constraints.
Shrink the radius below a fixed fraction of the minimum ordinary
pair gap, so that the identity matching to the reference is the
unique nearby matching. The normalized heat-gap floor gives a
positive lower bound for this ordinary gap: if
$x+\sqrt y\ge a_*$ with $x,y\ge0$, then either
$x\ge a_*/2$ or $y\ge a_*^2/4$, and hence
$x+y\ge\min\{a_*/2,a_*^2/4\}$. There are fixed
$c_e,C_e>0$ such that
\[
 c_e\|v\|_2\le e(\theta_0,\theta_0+v)
                         \le C_e\|v\|_2
\]
on a smaller ball. Indeed, the matched loss is a sum of finitely
many coordinate norms; the omitted last weight is a fixed linear
combination of the other weights. The Frobenius norm on symmetric
matrices and the Euclidean norm on their upper-triangular entries
are equivalent with factors at most $\sqrt2$. The distinct
reference pairs separate this matching from the other finitely
many permutations at $v=0$, and continuity preserves that
separation on a small ball.

Write $\mathcal M_r(\theta)=(\Mom_\alpha(\theta))_{1\le|\alpha|\le r}$
and $\kappa=\sigma_{\min}(J_r^{(p)}(\theta_0))>0$.
This map is polynomial. On a closed coordinate ball containing
every joining segment under consideration, let $L$ bound the
operator norm of its second derivative. The integral Taylor formula
gives
\[
 \mathcal M_r(\theta_0+v)-\mathcal M_r(\theta_0)
 =J_r^{(p)}(\theta_0)v
  +\int_0^1(1-t)D^2\mathcal M_r(\theta_0+tv)[v,v]\,dt.
\]
Taking Euclidean norms and using the reverse triangle inequality
yields
\[
 \|\mathcal M_r(\theta_0+v)-\mathcal M_r(\theta_0)\|_2
 \ge\kappa\|v\|_2-\tfrac12L\|v\|_2^2
 \ge\tfrac12\kappa\|v\|_2
\]
whenever $L\|v\|_2\le\kappa$. If $L=0$, this restriction
is unnecessary. With $N_r=\binom{p+r}{p}-1$ moment coordinates,
$\|z\|_\infty\ge\|z\|_2/\sqrt{N_r}$, so
\[
 \max_{1\le|\alpha|\le r}
 |\Mom_\alpha(\theta_0+v)-\Mom_\alpha(\theta_0)|
 \ge\frac{\kappa}{2C_e\sqrt{N_r}}
                         e(\theta_0,\theta_0+v).
\]
Lemma~\ref{lem:generaltransfer} converts this moment inequality
to \eqref{eq:localorderinverse} for every admissible
$0<\Delta\le1$. The ball and its inverse constant are
independent of $\Delta$. The enlarged box, polynomial Hessian
bound, and norm-equivalence constants are uniform on the compact
reference class. A fixed positive lower bound on $\kappa$
therefore gives a common radius and inverse constant for admissible
endpoints. This conclusion does not require a common strict margin
to the boundary of the normalized class.

\textit{Step 2: a direction invisible below degree $r$.}
Minimality of $r$ supplies a Euclidean unit vector
$u\in\ker J_{r-1}^{(p)}(\theta_0)$. If $r=1$, take $J_0$ to have no rows.
The matrix $J_r^{(p)}(\theta_0)$ is injective, so $J_r^{(p)}(\theta_0)u\ne0$.
For the lower construction, now use interiority of the fixed
reference. Choose $b_0>0$ so that the closed ball of radius
$b_0$ about $\theta_0$ lies both in the inverse neighborhood
and in the prescribed normalized class. Such a radius exists
because every weight, coordinate, and separation inequality has
strict slack at $\theta_0$. It may depend on these margins.
For $|t|\le b_0$, the line $\theta(t)=\theta_0+tu$ is
therefore admissible. Its total weight remains one because the
last weight is eliminated in these coordinates. Polynomial Taylor expansion, with bounded
second derivatives on the ball, gives
\[
 |\Mom_\alpha(\theta(t))-\Mom_\alpha(\theta_0)|
 \le\begin{cases}Ct^2,&1\le|\alpha|<r,\\ C|t|,&|\alpha|=r.
 \end{cases}
\]
The zeroth difference vanishes because total mass is fixed. Inserting
these bounds into the finite heat expansion through degree $r$ gives,
in both the ordinary and Gaussian-weighted $L^2$ norms,
\begin{align*}
 \|p_{\theta(t),\Delta}-p_{\theta_0,\Delta}\|
 &\le C\left(t^2\sum_{j=1}^{r-1}\Delta^j
                  +|t|\Delta^r+|t|\Delta^{r+1}\right)\\
 &\le C'\{t^2\Delta+|t|\Delta^r\}.
\end{align*}
An empty sum is zero. The last inequality uses $\Delta\le1$ and the fixed
finite number of degrees. The lower density envelope converts the weighted
norm bound to the same upper bound for Hellinger distance.

\textit{Step 3: exclude every smaller exponent.}
Set $t=\Delta^r$ and reduce $\Delta_0$ so that this line stays in the ball.
Then $t^2\Delta\le |t|\Delta^r$ and
$e(\theta_0,\theta(t))\ge c|t|$. For either density distance and any
$q<r$,
\[
 \frac{d(p_{\theta(t),\Delta},p_{\theta_0,\Delta})}
      {\Delta^q e(\theta_0,\theta(t))}
 \le C\Delta^{r-q}\longrightarrow0.
\]
Hence no inverse inequality with exponent $q$ can hold with a
positive constant and normalized neighborhood independent of
$\Delta$. It remains to check the full physical parameter box.
Interiority of the center gives a fixed $a>0$ such that
$\|m\|_2\le M-a$ and
$(\underline v+a)I_p\preceq\Sigma_c\preceq(\overline v-a)I_p$.
Bound every normalized coordinate along the line by $A_0$.
Since $\|B\|_{\rm op}\le\|B\|_F$, decreasing $\Delta_0$
so that $A_0\Delta_0\le a$ and $A_0\Delta_0^2\le a$ yields
\[
 \|m+\Delta a_i(t)\|_2\le M,\qquad
 \underline v I_p\preceq\Sigma_c+\Delta^2B_i(t)
                         \preceq\overline v I_p.
\]
These choices are uniform on compact sets of interior centers.
Thus the alternatives used to exclude a smaller exponent are
admissible in $\Theta_p$, completing the optimality proof.
\end{proofbody}

\subsubsection{The exceptional two-component shape}

A scalar two-component mixture has five free parameters. The next
calculation identifies the configurations with distinct means at
which the first five moments fail to distinguish all five directions.
It supplies the scalar case of Theorem~\ref{thm:bivariateorders}.

\begin{proposition}[An exceptional two-component shape]\label{prop:exceptional}
Let $w_1,w_2>0$ with $w_1+w_2=1$, and consider the scalar
normalized pairs $(a_1,b_1)=(0,0)$ and $(a_2,b_2)=(d,\tau)$,
where $d\ne0$. Temporarily treating both weights as independent,
the Jacobian of $(\Mom_0,\ldots,\Mom_5)$ with respect to
$(w_1,a_1,b_1,w_2,a_2,b_2)$ has determinant, up to the sign
of the column order,
\begin{equation}\label{eq:exceptiondet}
 w_1^2w_2^2\,d\{d^8+18d^4\tau^2-135\tau^4\}.
\end{equation}
It has rank five when
\begin{equation}\label{eq:exceptionratio}
 \left(\frac{\tau}{d^2}\right)^2=\frac{3+2\sqrt6}{45}.
\end{equation}
After imposing the mass-one constraint, the fifth-order moment
Jacobian has rank four, and the sixth-order Jacobian has rank five.
Thus the local heat order is six. Every nonzero null direction has
nonzero weight, mean, and variance blocks, as verified in the proof.
Consequently,
uniform bounds with weight, location, and variance powers smaller
than $6,5,4$, respectively, fail on classes containing these interior
shapes, despite their positive weights and positive normalized
heat separation.
\end{proposition}

\begin{proof}
\textit{Step 1: compute the determinant with all heat factors retained.}
From the generating function in \eqref{eq:heatpolys}, coefficient comparison gives
\[
 \partial_a\poly_r=r\poly_{r-1},\qquad
 \partial_b\poly_r=\tfrac12r(r-1)\poly_{r-2},
\]
where negative-index polynomials are zero. At $(a_1,b_1)=(0,0)$, the first component's columns in rows $0,1,2$ have diagonal entries $1,w_1,w_1$ and are zero in rows $3,4,5$. Expanding along these three columns and factoring $w_2$ out of the other mean and variance columns gives
\[
 \det D\Mom_{0:5}=w_1^2w_2^2
 \det\begin{pmatrix}
 P_3&3P_2&3P_1\\ P_4&4P_3&6P_2\\ P_5&5P_4&10P_3
 \end{pmatrix},\qquad P_r=\poly_r(d,\tau).
\]
Expansion along the first row gives
\[
 40P_3^3-60P_2P_3P_4+18P_2^2P_5+15P_1P_4^2-12P_1P_3P_5.
\]
Using $P_1=d$, $P_2=d^2+\tau$, $P_3=d^3+3d\tau$,
$P_4=d^4+6d^2\tau+3\tau^2$, and $P_5=d^5+10d^3\tau+15d\tau^2$,
the expansion has the following monomial coefficients:
\[
\begin{array}{c|rrrrr}
 &d^9&d^7\tau&d^5\tau^2&d^3\tau^3&d\tau^4\\\hline
 40P_3^3&40&360&1080&1080&0\\
 -60P_2P_3P_4&-60&-600&-1800&-1800&-540\\
 18P_2^2P_5&18&216&648&720&270\\
 15P_1P_4^2&15&180&630&540&135\\
 -12P_1P_3P_5&-12&-156&-540&-540&0\\\hline
 \text{sum}&1&0&18&0&-135
\end{array}
\]
This proves \eqref{eq:exceptiondet}. With $y=\tau^2/d^4\ge0$, its nontrivial zero condition is $135y^2-18y-1=0$. The two roots are $(3\pm2\sqrt6)/45$; only the plus root is nonnegative. This gives \eqref{eq:exceptionratio}.

\textit{Step 2: determine the rank and nonzero coordinate groups.}
The minor of the bottom block using rows $3,4$ and its last two columns equals
\[
 18P_2^2-12P_1P_3
 =18(d^4+2d^2\tau+\tau^2)-12(d^4+3d^2\tau)
 =6(d^4+3\tau^2)>0.
\]
At the critical ratio the bottom block therefore has rank exactly two. The leading three independent columns imply that the full matrix has rank five. The differential injectivity part of Lemma~\ref{lem:momentinverse} with $s=2$ says that rows $0,\ldots,6$ have full column rank. Consequently, every nonzero vector annihilated by rows $0,\ldots,5$
has a nonzero sixth-moment derivative. Its row-zero equation imposes zero total weight change, so it is also a legitimate tangent in the normalized model.

We verify that such a tangent changes each coordinate group.
Write the tangent functional as
\[
 L(P)=\sum_{i=1}^2\{A_i\T_{b_i}P(a_i)
                   +B_i\T_{b_i}P'(a_i)+C_i\T_{b_i}P''(a_i)\},
\]
where $A_i=\dot w_i$, $B_i=w_i\dot a_i$, and $C_i=w_i\dot b_i/2$. Suppose $L$ vanishes on all polynomials of degree at most five. If $B_1=B_2=0$, its degree-zero and degree-one equations give $A_1+A_2=0$ and $dA_2=0$. Thus both $A_i=0$. Its degree-two and degree-three equations then give $2(C_1+C_2)=0$ and $6dC_2=0$, hence both $C_i=0$. This contradicts a nonzero tangent.

If $C_1=C_2=0$, use degrees zero through three. After eliminating the first component's value and first-derivative columns, the remaining two columns on degrees two and three have determinant
\[
 \det\begin{pmatrix}P_2&2P_1\\P_3&3P_2\end{pmatrix}
 =3P_2^2-2P_1P_3=d^4+3\tau^2>0.
\]
Thus all $A_i,B_i$ would be zero. Finally, if $A_1=A_2=0$, write $P'=Q$; as $P$ ranges over degrees one through four, $Q$ ranges over all polynomials of degrees zero through three. The functional becomes $\sum_i\{B_i\T_{b_i}Q(a_i)+C_i\T_{b_i}Q'(a_i)\}$. The same determinant forces all $B_i,C_i$ to be zero. Thus every nonzero null tangent has a nonzero weight block, mean
block, and variance block.

\textit{Step 3: deduce sharpness from the density differential.}
Fix such a tangent $u$ and an interior critical normalized shape
$\theta$, as required for the asserted sharpness class. In
independent weight coordinates consider $\theta+tu$; total mass
remains one. Interiority gives strict slack in the actual weight,
coordinate, and separation inequalities. Continuity therefore
provides $t_0>0$, independent of $\Delta$, such that the line
stays in that class for $|t|\le t_0$. Positivity and distinctness
alone would not ensure the prescribed weight and gap floors.

Choose an interior physical center $(m,v_c)$ with margin $a>0$
from the mean and both variance boundaries. Let $A_0$ bound all
normalized mean and variance coordinates on the line segment.
For $A_0\Delta_0\le a$ and $A_0\Delta_0^2\le a$,
every physical pair lies in $\Theta_1$ whenever
$|t|\le t_0$ and $0<\Delta\le\Delta_0$. In particular,
negative normalized variance increments cause no difficulty;
the physical variances satisfy both compact bounds.

Let $\dot p_\Delta$ be the density derivative at $t=0$. Differentiating the norm-valued heat expansion, justified by the shape derivative bounds in Lemma~\ref{lem:heat}, gives
\[
 \dot p_\Delta
 =\frac{\Delta^6}{6!}\dot\Mom_6\,D_\mu^6\ph(\cdot;m,v_c)
       +O_{L^2}(\Delta^7),\qquad \dot\Mom_6\ne0.
\]
The same upper remainder bound holds in the weighted norm. Hence $\|\dot p_\Delta\|_2\asymp\Delta^6$ and its weighted norm is at most $C\Delta^6$. For fixed $\Delta$, norm differentiability gives $(p_{\theta+tu,\Delta}-p_{\theta,\Delta})/t\to\dot p_\Delta$. The weighted Hellinger inequality consequently implies
\[
 \limsup_{t\to0}\frac{h(p_{\theta+tu,\Delta},p_{\theta,\Delta})}{|t|}
 \le C\Delta^6.
\]
The matched weight, location, and variance losses divided by $|t|$ converge to positive constants times $1,\Delta,\Delta^2$, respectively. A proposed uniform bound with weight power $r_w<6$ would therefore imply $c\Delta^{r_w}\le C\Delta^6$: first divide by $|t|$, next let $t\to0$, and only then let $\Delta\downarrow0$. Letting $\Delta\downarrow0$ contradicts $r_w<6$. The same
argument gives $r_\mu+1\ge6$ and $r_v+2\ge6$. Thus the powers $6,5,4$ are individually necessary. This argument does not assert an exact finite curve preserving five moments through the singular shape.
\end{proof}

\subsubsection{Proof of Theorem~\ref{thm:bivariateorders}}\label{app:twoorders}\label{proof:bivariateorders}

\begin{proofbody}
We first determine which perturbations leave all moments through
degree four unchanged to first order. For distinct means, the
remaining rank calculation reduces to the scalar case of
Proposition~\ref{prop:exceptional}. We treat coincident means
separately.

Put $n=d_{2,p}=p^2+3p+1$. We first remove the fixed mean $a_1$
and covariance increment $B_1$ of the reference. On generating
functions this operation is multiplication by
$\exp(-a_1^\top z-z^\top B_1z/2)$. Through any fixed total
degree it induces an invertible triangular transformation of the
moment rows, with diagonal entries one. The transformation is
fixed at the reference before differentiation. Hence it preserves
the rank of every truncated moment differential, even though
$B_1$ need not be positive semidefinite. We may therefore assume
$(a_1,B_1)=(0,0)$ and $(a_2,B_2)=(\xi,D)$.

Write
\[
 \ell(z)=\xi^\top z,\qquad q(z)=\tfrac12z^\top Dz,
 \qquad E(z)=e^{\ell(z)+q(z)}.
\]
Absorb the two positive reference weights into the mean and
covariance tangent coefficients. Every tangent in the mass-one
parameter chart then has a unique differential generating function
\begin{equation}\label{eq:twogeometrytangent}
 H(z)=u(1-E(z))+L_1(z)+Q_1(z)+(L(z)+Q(z))E(z),
\end{equation}
where $u\in\R$, $L_1,L$ are homogeneous linear polynomials,
and $Q_1,Q$ are homogeneous quadratic polynomials. In particular,
$Q_i$ includes the factor $1/2$ in $z^\top\dot B_i z/2$;
the off-diagonal coefficients are unrestricted. Positivity of
the weights makes this correspondence with tangent coordinates
invertible. The kernel of $J_R^{(p)}$ consists exactly of the
choices for which all homogeneous parts of $H$ through degree
$R$ vanish: passing from coefficients to raw moments multiplies
rows by nonzero multi-index factorials.

The first four homogeneous parts of $E$ are
\[
 E_1=\ell,\qquad A:=E_2=q+\ell^2/2,\qquad
 E_3=\ell C,\quad C:=q+\ell^2/6,\qquad
 E_4=q^2/2+\ell^2q/2+\ell^4/24.
\]
The degree-one and degree-two equations determine
\begin{equation}\label{eq:twogeometryeliminate}
 L_1=u\ell-L,\qquad Q_1=uA-L\ell-Q.
\end{equation}
After this elimination, the degree-three and degree-four equations are
\begin{equation}\label{eq:twogeometry34}
 \ell Q+AL-u\ell C=0,
 \qquad AQ+\ell CL-uE_4=0.
\end{equation}
We solve these polynomial identities without choosing individual
moment rows.

\emph{Coincident means.}
If $\xi=0$, then $\ell=0$ and $q\ne0$, since the parameter
pairs are distinct. The degree-three identity is $qL=0$.
The polynomial ring over $\R$ has no zero divisors, so $L=0$.
The degree-four identity then gives $Q=uq/2$; consequently
$L_1=0$ and $Q_1=uq/2$. These formulas leave precisely one
free scalar $u$ through degree four. All odd homogeneous parts
vanish for this tangent, so the kernel remains one-dimensional
through degree five. At degree six its coefficient is
\[
 -u\frac{q^3}{6}+\frac{uq}{2}\frac{q^2}{2}
       =\frac{u q^3}{12}.
\]
This polynomial is zero only when $u=0$. Thus the ranks at
degrees four, five, and six are $n-1,n-1,n$, respectively.

\emph{Distinct means with a nonproportional covariance difference.}
Suppose now that $\ell\ne0$ and $q$ is not a scalar multiple
of $\ell^2$. First assume $q$ is not divisible by $\ell$.
A nonzero linear polynomial is prime: after an invertible linear
change of variables its quotient ring is the polynomial ring in
$p-1$ variables, which has no zero divisors. Since $A$ restricts
to $q$ on $\ell=0$, $\ell$ does not divide $A$. The first
identity in \eqref{eq:twogeometry34} implies that $\ell$ divides
$AL$, and therefore divides $L$. Homogeneity gives $L=\alpha\ell$
for some $\alpha\in\R$, and the same identity gives
$Q=uC-\alpha A$. Substituting into the second identity yields
\begin{equation}\label{eq:twogeometrycoprime}
 u\left(\frac{q^2}{2}+\frac{\ell^2q}{6}+\frac{\ell^4}{24}\right)
 -\alpha\left(q^2+\frac{\ell^4}{12}\right)=0.
\end{equation}
Indeed, $AC-E_4=q^2/2+\ell^2q/6+\ell^4/24$ and
$\ell^2C-A^2=-q^2-\ell^4/12$. Restriction to the
hyperplane $\ell=0$ gives $(u/2-\alpha)(q|_{\ell=0})^2=0$.
Here $q|_{\ell=0}$ is not the zero polynomial, so
$\alpha=u/2$. Equation~\eqref{eq:twogeometrycoprime} reduces
to $u\ell^2q/6=0$, implying $u=0$. Hence $\alpha=0$,
$L=Q=0$, and \eqref{eq:twogeometryeliminate} also gives
$L_1=Q_1=0$.

It remains to consider $q=\ell h$, where $h$ is linear and
not proportional to $\ell$. Dividing the first equation of
\eqref{eq:twogeometry34} by the nonzero polynomial $\ell$ gives
\[
 Q=u\ell(h+\ell/6)-L(h+\ell/2).
\]
Substitution into the second equation and division by $\ell$
give
\begin{equation}\label{eq:twogeometrydivisible}
 u\ell\left(\frac{h^2}{2}+\frac{\ell h}{6}
                         +\frac{\ell^2}{24}\right)
       -L\left(h^2+\frac{\ell^2}{12}\right)=0.
\end{equation}
Because $\ell,h$ are independent linear forms, they extend
to linear coordinates on $\R^p$. In these coordinates the
coefficient of any remaining variable in
\eqref{eq:twogeometrydivisible} is its coefficient in $-L$
times the nonzero polynomial $h^2+\ell^2/12$. Those
coefficients must be zero. Thus $L=\alpha\ell+\beta h$.
Comparing, in order, the coefficients of $h^3$, $\ell^3$,
and $\ell^2h$ gives
\[
 -\beta=0,\qquad u/24-\alpha/12=0,
 \qquad u/6-\beta/12=0.
\]
It follows that $u=\alpha=\beta=0$, and all tangent
coefficients again vanish. This proves full column rank at
degree four whenever $D\notin\R \xi\xi^\top$.

Degree three cannot have full column rank at any reference
with $\xi\ne0$. To see this directly, take $u=1$, $L=0$,
and $Q=C$, and define $L_1,Q_1$ by
\eqref{eq:twogeometryeliminate}. The degree-three equation
holds, while the tangent is nonzero because $u=1$.
Consequently the smallest order in the preceding cases is
exactly four, rather than merely at most four.

\emph{Distinct means with a proportional covariance difference.}
Suppose $D=\lambda \xi\xi^\top$. Rotate coordinates so that
$\xi=(b,0,\ldots,0)$ with $b=\|\xi\|_2>0$, and put
$\tau=\lambda b^2$. An invertible spatial linear change
preserves every truncated rank: it induces invertible maps
both on homogeneous moment polynomials and on the mean and
symmetric-covariance tangent coordinates. At this reference,
the second exponential is $e^{bs+\tau s^2/2}$, depending
only on $s=z_1$. Grouping \eqref{eq:twogeometrytangent}
by monomials in the remaining variables gives
\[
 H(z)=A_0(s)+\sum_{j=2}^p z_j A_j(s)
                  +\sum_{2\le j\le \ell\le p}z_jz_\ell A_{j\ell}(s).
\]
These blocks involve disjoint tangent coordinates. The first
has five coordinates: the mass-zero weight change, two axial
mean changes, and two axial variance changes. Each $A_j$
has four coordinates, with basis
$1,e^{bs+\tau s^2/2},s,se^{bs+\tau s^2/2}$; these
come from the two transverse means and two mixed covariances.
Each $A_{j\ell}$ has two coordinates, with basis
$1,e^{bs+\tau s^2/2}$, from the two corresponding transverse
covariances. Nonzero constant factors, including the diagonal
factor $1/2$, can be absorbed into these coordinates.
Through total degree $R$, the blocks use degrees $1,\ldots,R$,
$0,\ldots,R-1$, and $0,\ldots,R-2$, respectively. Coefficients
of different transverse monomials cannot cancel each other,
so their ranks add.

For $R\ge4$, every four-coordinate block has full rank.
Indeed, its derivatives of orders zero through three give
the matrix
\[
 \begin{pmatrix}
 1&1&0&0\\
 0&b&1&1\\
 0&b^2+\tau&0&2b\\
 0&b^3+3b\tau&0&3b^2+3\tau
 \end{pmatrix},
\]
whose determinant is
$-\{3(b^2+\tau)^2-2b(b^3+3b\tau)\}
=-(b^4+3\tau^2)\ne0$.
Each two-coordinate block has full rank already from degrees
zero and one, since its determinant is $b\ne0$.
Their total contribution is
$4(p-1)+p(p-1)=n-5$. For $p=1$ both sums are empty
and this contribution is zero.

We record explicitly the scalar ranks of $A_0$. In unrestricted
weight coordinates the moment differential through degree four
has rank five. The first component's value, mean, and variance
columns are independent in degrees zero through two. After
eliminating them, the second component's mean and variance
columns in degrees three and four have, apart from nonzero
weight factors, determinant $6(b^4+3\tau^2)>0$, as computed
in the proof of Proposition~\ref{prop:exceptional}. Restricting
to the mass-zero tangent and omitting its identically zero
mass row reduces this rank by one. Hence the rank of $A_0$
through degree four is exactly four for every $\tau$.
Through degree five, the unrestricted determinant is
\[
 w_1^2w_2^2 b\bigl(b^8+18b^4\tau^2-135\tau^4\bigr).
\]
Since $b\ne0$, it vanishes precisely when
$\lambda^2=\tau^2/b^4=(3+2\sqrt6)/45$; the other
root of $135y^2-18y-1$ is negative. Off this exceptional
set the mass-zero rank is five. On the exceptional set it
is four through degree five and five through degree six,
by Proposition~\ref{prop:exceptional}. Adding the transverse
ranks proves the stated orders five and six. The same
calculation shows that $J_4^{(p)}$ has rank $n-1$ in
every proportional case and that the exceptional fifth-order
rank is $n-1$.

The fourth-order set is open for $p\ge2$. On $\xi\ne0$,
the scalar projection of $D$ onto the line $\R \xi\xi^\top$ is
\[
 \lambda(\xi,D)=\frac{\langle D,\xi\xi^\top\rangle_F}{\|\xi\|_2^4},
\]
and the residual $D-\lambda(\xi,D)\xi\xi^\top$ is continuous.
Its nonzero set is therefore open. It is dense as well:
when $\xi\ne0$, the line $\R \xi\xi^\top$ is a proper linear
subspace of the symmetric matrices for $p\ge2$, so an
arbitrarily small covariance perturbation leaves that line.
When $\xi=0$, first make the mean difference nonzero and then,
if needed, make such a covariance perturbation. Distinctness
and positive weights persist under sufficiently small changes.
This proves density in the stated space of references.
This proves \eqref{eq:twogeometryclassification} by the definition
of $r_\star$. Under the interiority hypotheses of
Proposition~\ref{prop:localorder}, these orders are the optimal
local exponents for the full normalized loss.
\end{proofbody}

\subsection{Proof of Theorem~\ref{thm:unstructured} (unstructured regime)}\label{sec:unstructuredproofs}\label{proof:unstructured}

\begin{proofbody}
\textit{Step 1. Moment bounds.}
By \eqref{eq:mdheatpoly}, the Gaussian raw moments are the heat
polynomials evaluated at the physical means and covariances.
Thus, for $R=4k_0-2$, Lemma~\ref{lem:multivariateunstructured}
applied on $\Theta_p$ gives
\[
 W_{R,\rho}(F,\widetilde F)^R
 \le C\mathfrak m_R(p_F,p_{\widetilde F})
\]
for any two mixing measures with at most $k_0$ atoms each.
This estimate requires no lower bound on the weights or gaps.
Lemma~\ref{lem:heatlosscomparison} gives the H\"older terms
in \eqref{eq:unstructuredmin} and \eqref{eq:unstructuredcov}.

Under Assumption~\ref{ass:trueweights}, the same moment inverse
gives the linear terms in both bounds and the matching loss
bound~\eqref{eq:unstructuredlinear} for every padding. Projecting
a joint coupling onto the means gives the mean-marginal bound.
If $\mathfrak m_R(p_F,p_{\widetilde F})\le c_M\Delta^R$ for
sufficiently small $c_M>0$, the matching conclusion of
Lemma~\ref{lem:multivariateunstructured} gives one fitted atom
of weight at least $w_*/2$ in each prescribed ball and the
coordinate bounds in \eqref{eq:unstructuredcoordinates}. This
proves both parts with the moment discrepancy in place of $d$.

\textit{Step 2. Density distances.}
Lemma~\ref{lem:rawLtwo}, with at most $2k_0$ signed components
and degree $R$, gives
$\mathfrak m_R(p_F,p_{\widetilde F})\le C_M d(p_F,p_{\widetilde F})$
for either choice of $d$. Substitution into the moment bounds
proves part~(i). Taking $c_0=c_M/C_M$ ensures that the density
condition in part~(ii) implies the moment condition in Step~1.
The same matching therefore gives \eqref{eq:unstructuredcoordinates}.

\textit{Step 3. Sharpness in part~(i).}
Use Lemma~\ref{lem:commonmeansharp} with $s=k_0$ and take the
reference at $t=0$ as the truth, with weights at least $w_*$.
Fix a sufficiently small $t\ne0$ and let the physical scale
$\Delta$ tend to zero. The distinct variance nodes give true
heat separation comparable to $\Delta$. Along this family
\[
 d(p_{t,\Delta},p_{0,\Delta})\asymp\Delta^R,\qquad L_w\asymp1,
 \qquad W_1(V_{t,\Delta},V_{0,\Delta})\asymp\Delta^2.
\]
For the matched physical loss, we must also exclude a permutation
that could remove this weight discrepancy. Let $w^0=w(0)$ and
partition the finitely many permutations according as
$\pi w^0=w^0$ or $\pi w^0\ne w^0$. In the first class the
weight cost is $\|w(t)-w^0\|_1\asymp|t|$, by the nonzero
weight derivative established in the proof of Lemma~\ref{lem:commonmeansharp}.
In the second class the minimum of $\|w^0-\pi w^0\|_1$ is a
strictly positive number $b$ if that class is nonempty. For
sufficiently small $|t|$, the triangle inequality gives
$\|w(t)-\pi w^0\|_1\ge b/2$ for every such permutation.
Choosing $t\ne0$ this small and then fixing it shows that the
minimum weight discrepancy over all permutations is positive and
independent of $\Delta$. Thus $E^{\rm phys}\ge c_t>0$.

It follows that the power of $\Delta^{-1}$ in
\eqref{eq:unstructuredlinear} cannot be smaller than $R$.
Likewise, the covariance discrepancy of order $\Delta^2$
rules out a separation power below $R-2$ or a H\"older exponent
above $2/R$ in \eqref{eq:unstructuredcov}.

For the mean and joint assertions, fix a sufficiently small
$t>0$ in Lemma~\ref{lem:pairedall} with $s=k_0$ and use the
equally weighted $F_-$ as the truth. At physical scale $\Delta$,
the two mixtures satisfy
\[
 d(p_{F_+},p_{F_-})\asymp\Delta^R,\qquad
 W_1(G_+,G_-)\asymp W_1^{\rm par}(F_+,F_-)\asymp\Delta,
 \qquad\Delta_{\rm par}(F_-)\asymp\Delta.
\]
A mean or joint H\"older exponent $a>1/R$ would imply
$c\Delta\le C\Delta^{Ra}$, which fails as $\Delta\downarrow0$.
A transport separation power $b<R-1$ would likewise imply
$c\Delta\le C\Delta^{R-b}$ and fail. Here only the true weights need
be equal. By reducing $t$, the fitted weights may also be kept
above any prescribed $w_*<1/k_0$. Lemma~\ref{lem:embedding}
preserves both constructions in every fixed dimension. These
comparisons establish sharpness in part~(i) without requiring
the additional matching condition in part~(ii).
\end{proofbody}

\subsection{Moment-matching constructions for sharpness}\label{app:constructions}

A perturbation at a common mean can change weights and covariances
while leaving the mean distribution fixed. To prove sharpness for
the means, we construct pairs that agree in low-order moments and
differ in their means under every matching. In the statistical
lower bounds we also control the distance between the induced
sampling laws.

\subsubsection{Sharpness for weights and covariances}\label{app:commonmean}

The next lemma gives a curve through a prescribed reference.
A fixed nonzero point on the curve suffices for
Theorem~\ref{thm:freemulti}(iii). In Corollary~\ref{cor:geometryrisks}(iii)
we choose the point as a function of the sample size and the
cluster scale.

\begin{lemma}[Moment cancellations at a common mean]\label{lem:commonmeansharp}
Fix $s\ge2$ and an interior scalar normalized reference with
positive weights, common mean $a_i=0$, and distinct variance
coordinates $b_1,\ldots,b_s$. Fix $(m,v_c)$ in the interior of
$\Theta_1$ from Assumption~\ref{ass:parameters}. There exist
$t_0,\Delta_0>0$ and a smooth curve of normalized shapes
$(w_i(t),0,b_i(t))_{i=1}^s$ through the reference at $t=0$
with the following property. Let
\[
 p_{t,\Delta}=\sum_{i=1}^s w_i(t)\ph_1(\cdot;m,v_c+\Delta^2b_i(t)),
 \qquad V_{t,\Delta}=\sum_{i=1}^s w_i(t)\delta_{v_c+\Delta^2b_i(t)}.
\]
Then, uniformly for $0<|t|\le t_0$ and $0<\Delta\le\Delta_0$,
\begin{align}
 d(p_{t,\Delta},p_{0,\Delta})&\asymp |t|\Delta^{4s-2},
                                     \label{eq:commonmeandensity}\\
 L_w&\asymp |t|,\qquad L_\Sigma\asymp\Delta^2|t|,
 \qquad W_1(V_{t,\Delta},V_{0,\Delta})\asymp\Delta^2|t|.
                                     \label{eq:commonmeanlosses}
\end{align}
The matched losses compare the mixtures at $t$ and $0$.
The same conclusions hold in every fixed dimension by embedding along one
coordinate. At each such reference, the moment Jacobian first
has full column rank at degree $4s-2$.
\end{lemma}

\begin{proof}
We vary the distribution of variance increments while fixing
its first $2s-2$ moments. The next moment has heat degree
$2(2s-1)=4s-2$. We show that both the weights and the variance
coordinates change to first order along this curve.

\textit{Step 1: construct a discrete moment curve in the variance coordinate.}
Write $H_t=\sum_{i=1}^sw_i(t)\delta_{b_i(t)}$ and
$S_j(t)=\int b^j\,dH_t(b)$. In the $2s-1$ independent weight and location
coordinates of this discrete measure, the differential of
$(S_1,\ldots,S_{2s-1})$ is invertible at the reference, by the discrete
part of Lemma~\ref{lem:momentinverse}. Lemma~\ref{lem:inversecurve} gives a
smooth curve such that
\begin{equation}\label{eq:variancecurve}
 S_j(t)=S_j(0)\quad(0\le j\le2s-2),\qquad
 S_{2s-1}(t)=S_{2s-1}(0)+t.
\end{equation}
The zeroth identity is the fixed total mass. Restricting to a sufficiently small fixed interval keeps all weights
positive, all variance nodes distinct, and every coordinate in the
interior compact box. Smoothness gives
an upper bound $C|t|$ for their total displacement.

At least one weight derivative and at least one variance derivative
are nonzero at $t=0$.
If all variance derivatives vanished, differentiating the identities for
$j=0,\ldots,s-1$ would give
$\sum_i\dot w_i b_i^j=0$. The Vandermonde matrix on the distinct $b_i$ is
invertible, so all weight derivatives would vanish too, contradicting
$\dot S_{2s-1}=1$. Conversely, if all weight derivatives vanished,
differentiating for $j=1,\ldots,s$ would give
$\sum_i w_i\dot b_i b_i^{j-1}=0$. These identities are available because
$s\le2s-2$ for $s\ge2$. The same Vandermonde argument and positive weights
would force all $\dot b_i=0$, again a contradiction. Continuity of the
nonzero derivative vectors, or the expansion $x(t)-x(0)=t\dot x(0)+o(t)$,
therefore gives separate lower bounds $c|t|$ for weight and variance
coordinate displacement.

\textit{Step 2: use the heat equation to determine the density order.}
With all normalized means zero, the generating function gives
\begin{equation}\label{eq:evenheatmoments}
 \Mom_{2j}(t)=\frac{(2j)!}{2^jj!}\,S_j(t),\qquad
 \Mom_{2j+1}(t)=0.
\end{equation}
Indeed, $\exp(bz^2/2)=\sum_{j\ge0}b^jz^{2j}/(2^jj!)$;
matching the exponential generating coefficients proves the identity.
Set $R=4s-2$. By \eqref{eq:variancecurve}, all heat moment differences
through degree $R-1$ vanish exactly, while
$\Mom_R(t)-\Mom_R(0)=R!t/(2^{2s-1}(2s-1)!)$.
Consequently the finite expansion is
\begin{equation}\label{eq:commonmeanexpansion}
 p_{t,\Delta}-p_{0,\Delta}
 =\frac{t\Delta^{4s-2}}{2^{2s-1}(2s-1)!}
       \partial_m^{4s-2}\ph_1(\cdot;m,v_c)+\mathcal R_{t,\Delta},
 \qquad \|\mathcal R_{t,\Delta}\|\le C|t|\Delta^{4s-1}.
\end{equation}
The remainder bound holds in both the ordinary and the weighted norms,
by the difference form of the heat expansion and the $O(|t|)$ coordinate
displacement. The displayed Gaussian derivative has a positive $L^2$
norm, uniformly for centers in the fixed compact interior set. Choosing $\Delta_0$ sufficiently small makes the remainder at most
half the leading norm, uniformly over the curve interval.
The triangle and reverse triangle inequalities give the two-sided $L^2$
comparison in \eqref{eq:commonmeandensity}. The weighted upper bound and
the lower envelope give the Hellinger upper bound; the compact density
bound gives its lower bound. The physical constraints require both variance bounds, not merely
positive definiteness. Since the stipulated center is interior, choose
$a>0$ with $|m|\le M-a$ and
$\underline v+a\le v_c\le\overline v-a$.
The curve has $|b_i(t)|\le A_0$ for a fixed $A_0<\infty$.
Reducing $\Delta_0$ so that $\Delta_0^2 A_0\le a$ gives
\[
 \underline v\le v_c-\Delta^2A_0
 \le v_c+\Delta^2b_i(t)
 \le v_c+\Delta^2A_0\le\overline v.
\]
The means remain equal to $m$. Hence every physical pair stays in
$\Theta_1$, uniformly in both $t$ and $\Delta$ on the stated ranges.

\textit{Step 3: derive the losses and sharpness.}
Because the reference variance nodes are distinct, every
nonidentity matching has normalized cost bounded away from
zero for small $|t|$. The identity matching costs $O(|t|)$,
so Step~1 gives $L_w\asymp|t|$ and $L_\Sigma\asymp\Delta^2|t|$. To control covariance transport, fix a compact interval containing
every $b_i(t)$. The polynomial $b^{2s-1}$ is Lipschitz
on this interval, with a fixed finite constant, and has a Lipschitz
extension to the line. Its integral difference in \eqref{eq:variancecurve}
is $t$. Transport duality therefore gives
$W_1(H_t,H_0)\ge c|t|$; the matched coupling gives the reverse bound.
The map $b\mapsto v_c+\Delta^2b$ scales transport by $\Delta^2$, proving
the last assertion of \eqref{eq:commonmeanlosses}.

Thus $E_\Delta\asymp|t|$. Comparing \eqref{eq:commonmeandensity} with
these three loss bounds and fixing a nonzero small $t$ excludes a normalized
or weight exponent below $4s-2$ and a covariance exponent below $4s-4$.
At the reference, differentiating the exact cancellations yields a nonzero
tangent in $\ker J_{4s-3}$. Full rank through $4s-2$ follows from
Lemma~\ref{lem:mdmomentinverse}. Hence the local order is exactly $4s-2$.
The embedded product construction of Lemma~\ref{lem:embedding} preserves
the density orders, covariance transport, and normalized parameter losses
in every dimension. Its tangent still annihilates every multivariate
moment of smaller total degree, since its generating function depends only
on the first coordinate. The universal rank bound gives the same exact
local order in the full higher-dimensional parameter space.
\end{proof}

\subsubsection{Exact alternatives near the exceptional shape}

The null direction in Proposition~\ref{prop:exceptional} gives
first-order cancellation. For the minimax lower bounds in
Corollary~\ref{cor:geometryrisks}(ii), we need two mixtures whose
first five moments agree exactly for each perturbation size.
Five-moment matching also underlies the two-component lower
bounds of \citet{hardt2015}. Here we construct the pair near the
exceptional shape and verify the two marginal losses separately.

\begin{proposition}[Exact paired alternatives at order six]
\label{prop:pairedsix}
Put $g=\{4(3+2\sqrt6)/45\}^{1/2}$. There are two smooth
normalized scalar paths $\theta_+(t),\theta_-(t)$, defined for
$0\le t\le t_0$ with fixed $t_0>0$, which both start at
\[
 \theta_+(0)=\theta_-(0)
   =\bigl((1/2,-1,-g),(1/2,1,g)\bigr).
\]
Their weights stay bounded below and their normalized means and
variance coordinates stay distinct. For every $0\le t\le t_0$,
\begin{equation}\label{eq:pairedmoments}
 \Mom_j(\theta_+(t))=\Mom_j(\theta_-(t)),\quad 0\le j\le5,
 \qquad
 |\Mom_6(\theta_+(t))-\Mom_6(\theta_-(t))|\asymp t.
\end{equation}
Embed these paths about any interior scalar physical center by
$\mu_i=m+\Delta a_i$ and $v_i=v_c+\Delta^2b_i$, and write
$F_{\pm,t,\Delta}$ for the resulting mixing measures. Uniformly
for $0<t\le t_0$ and $0<\Delta\le\Delta_0$, with fixed
sufficiently small $\Delta_0>0$,
\begin{align}
 d(p_{+,t,\Delta},p_{-,t,\Delta})&\asymp t\Delta^6,
                                  \label{eq:paireddensity}\\
 W_1(G_{+,t,\Delta},G_{-,t,\Delta})&\asymp t\Delta,
                                  \label{eq:pairedmean}\\
 W_1(V_{+,t,\Delta},V_{-,t,\Delta})&\asymp t\Delta^2.
                                  \label{eq:pairedcov}
\end{align}
Here $G$ and $V$ are the mean and variance marginals, and $d$ is
either Hellinger or $L^2$ distance. The joint ordinary transport
distance is also of order $t\Delta$. The same conclusions hold in
every fixed dimension for the scalar subfamily embedded along one
direction with a common independent Gaussian factor.
\end{proposition}

\begin{proof}
We first keep the first four moments fixed. The fifth moment has
a strict nondegenerate maximum at the exceptional reference, so
we can pair points on opposite sides of this maximum with the
same fifth moment. This common value may vary with $t$. The sixth
moment and both parameter marginals separate the paired points
to first order.

\textit{Step 1: construct a path with four fixed moments.}
Set $c_3=3g$ and $c_4=-2+3g^2$. For $a$ in a sufficiently small
open interval about one, define
\begin{align}
 \gamma(a)&=\left\{\frac{c_3^2-2a^3-c_4a}{6a^2}\right\}^{1/2},
 &\beta(a)&=\frac{c_3}{a}-3\gamma(a),\label{eq:pairgamma}\\
 x_\pm(a)&=\frac{\beta(a)\pm\sqrt{\beta(a)^2+4a}}2,
 &q_-(a)&=\frac{x_+(a)}{x_+(a)-x_-(a)},\quad q_+(a)=1-q_-(a),
 \label{eq:pairnodes}\\
 b_\pm(a)&=1-a+\gamma(a)x_\pm(a).
 &&\label{eq:pairvariances}
\end{align}
The square root in \eqref{eq:pairgamma} is positive at one,
where its value is $g$. Continuity therefore makes these functions
smooth on a fixed smaller interval. There $a>0$, so
$x_-<0<x_+$ and $q_-,q_+>0$. The normalized shape
$\theta(a)=((q_-,x_-,b_-),(q_+,x_+,b_+))$ equals the stated
reference at $a=1$. On a small closed subinterval its weights
are bounded below and both its mean and variance gaps are bounded
below, since their reference values are $2$ and $2g$.

The following calculation uses formal heat moments; no positivity
of the normalized variance increments is required. Let $X$ take
values $x_-,x_+$ with probabilities $q_-,q_+$. Their definitions give
$\E X=0$. Both roots satisfy $x^2=\beta x+a$, whence
\[
 \E X^2=a,\quad \E X^3=a\beta,\quad
 \E X^4=a\beta^2+a^2,\quad
 \E X^5=a\beta^3+2a^2\beta.
\]
For example, each identity follows by multiplying the root equation
by the preceding power of $X$ and taking expectations. Put
$s=1-a$ and $V=s+\gamma X$. Expanding the heat polynomials gives
\begin{align*}
 M_1&=\E X=0,\qquad M_2=\E(X^2+V)=a+s=1,\\
 M_3&=\E(X^3+3XV)=a\beta+3a\gamma=c_3,\\
 M_4&=a\beta^2+a^2+6sa+6\gamma a\beta
                              +3s^2+3\gamma^2a,\\
 M_5&=a\beta^3+2a^2\beta
       +10s a\beta+10\gamma(a\beta^2+a^2)
       +30s\gamma a+15\gamma^2a\beta.
\end{align*}
Here $M_j=\Mom_j(\theta(a))$ and $M_0=1$. Subtracting
$3M_2^2=3$ from the fourth moment and using
$\beta=c_3/a-3\gamma$ yields
\[
 M_4-3=-2a^2+a\beta^2+6a\beta\gamma+3a\gamma^2
       =-2a^2+\frac{c_3^2}{a}-6a\gamma^2=c_4,
\]
where the last equality is exactly \eqref{eq:pairgamma}.
Subtracting $10M_3M_2=10c_3$ from the fifth moment similarly gives
\begin{equation}\label{eq:pairfifth}
 f(a):=M_5-10c_3
   =a\{\beta^3-8a\beta+10\beta^2\gamma
                         +15\beta\gamma^2-20a\gamma\}.
\end{equation}
Thus moments zero through four are constant on this entire path.

\textit{Step 2: pair the two sides of the fifth-moment maximum.}
We retain the derivative calculation to verify that the maximum is
nondegenerate. From \eqref{eq:pairgamma},
\[
 \gamma(a)^2=\frac{c_3^2}{6a^2}-\frac a3-\frac{c_4}{6a},
 \qquad \gamma(1)=g,\qquad\beta(1)=0.
\]
Differentiating this identity twice and then using
$\beta=c_3/a-3\gamma$ gives
\begin{align*}
 A:=\gamma'(1)&=-\frac{15g^2+4}{12g},&
 B:=\beta'(1)&=\frac{3g^2+4}{4g},\\
 C:=\gamma''(1)&=\frac{351g^4-72g^2-16}{144g^3},&
 D:=\beta''(1)&=6g-3C.
\end{align*}
For instance, $2g\gamma'(1)$ is the derivative of the preceding
expression for $\gamma^2$ at one; its second derivative is
$2\gamma'(1)^2+2g\gamma''(1)$. These two equations give $A,C$.
Writing the right side of \eqref{eq:pairfifth} as
$\mathcal F(a,\beta,\gamma)$, the chain rule gives at $(1,0,g)$
\begin{align*}
 f'(1)&=-40g+(15g^2-8)B-20A,\\
 f''(1)&=-40g+2(15g^2-16)B-80A+20gB^2+60gBA
                              +(15g^2-8)D-20C.
\end{align*}
All terms follow by differentiating the five monomials in
$\mathcal F$; in particular $\mathcal F_{\gamma\gamma}(1,0,g)=0$.
Substituting $A,B,C,D$ and collecting powers gives
\begin{align}
 f'(1)&=\frac{135g^4-72g^2-16}{12g}=0,
                                                  \label{eq:paircritical}\\
 f''(1)&=-\frac{6075g^6+1404g^4+336g^2+64}{144g^3}<0.
                                                  \label{eq:paircurvature}
\end{align}
The zero in \eqref{eq:paircritical} uses
$135g^4-72g^2-16=0$, obtained by substituting the stated value of
$g^2$. Every term in the numerator of \eqref{eq:paircurvature}
is positive. The exact arithmetic behind these identities is also
reproduced in the source verification script.

Taylor's integral formula now defines a smooth positive function
near one by
\[
 H(a)=-\int_0^1(1-u)f''(1+u(a-1))\,du,
 \qquad f(1)-f(a)=(a-1)^2H(a),
 \qquad H(1)=-\tfrac12 f''(1)>0.
\]
Define $z(a)=(a-1)\sqrt{H(a)}$. Its derivative at one is
$\sqrt{H(1)}>0$. The one-dimensional inverse function theorem
gives a smooth inverse $a=\chi(z)$ on a fixed interval about zero,
with $\chi(0)=1$ and $\chi'(0)=H(1)^{-1/2}>0$. In particular,
\[
 f(\chi(t))=f(\chi(-t))=f(1)-t^2.
\]
Set $\theta_\pm(t)=\theta(\chi(\pm t))$ and reduce $t_0$ so
that both paths stay in the compact positive-weight interval from
Step 1. The displayed identity and the four constant moments prove
the equality in \eqref{eq:pairedmoments} for degrees zero through five.

The sixth moment separates the two paths. The same root recurrence
gives $\E X^6=a\beta^4+3a^2\beta^2+a^3$, and its heat expansion is
\begin{align*}
 M_6={}&\E X^6+15\{s\E X^4+\gamma\E X^5\}\\
       &+45\{s^2\E X^2+2s\gamma\E X^3+\gamma^2\E X^4\}\\
       &+15\{s^3+3s\gamma^2\E X^2+\gamma^3\E X^3\}.
\end{align*}
Differentiating at one, where $s=\beta=0$, $s'=-1$, and
$\E X^2=\E X^4=\E X^6=1$, gives
\begin{align*}
 M_6'(1)&=-12+45g^2+(30g+15g^3)B+90gA\\
        &=\tfrac34(15g^4-40g^2-16)
          =-24g^2-\tfrac{32}{3}<0.
\end{align*}
The last equality again uses $135g^4=72g^2+16$.
Differentiating the difference of its two compositions at zero gives
\[
 \left.\frac{d}{dt}
   \{M_6(\chi(t))-M_6(\chi(-t))\}\right|_{t=0}
                  =2\chi'(0)M_6'(1)\ne0.
\]
After reducing $t_0$ once more, its absolute difference lies between
$ct$ and $Ct$ throughout $0<t\le t_0$. This proves the remaining
part of \eqref{eq:pairedmoments}. Smoothness on the compact interval
also gives $|\theta_+(t)-\theta_-(t)|_1\le Ct$.

\textit{Step 3: compare physical densities and intrinsic losses.}
Expand both physical densities through heat degree six about the
same center. By Lemma~\ref{lem:heat} and the exact cancellations,
\[
 p_{+,t,\Delta}-p_{-,t,\Delta}
 =\frac{\Delta^6}{6!}
    \{M_6(\chi(t))-M_6(\chi(-t))\}
                  D_\mu^6\ph(\cdot;m,v_c)+\mathcal R,
 \qquad \|\mathcal R\|\le Ct\Delta^7.
\]
The remainder estimate holds in both $L^2$ and the Gaussian-weighted
space because it retains the parameter difference. The leading
derivative has a fixed positive $L^2$ norm, and its scalar coefficient
has magnitude between $ct\Delta^6$ and $Ct\Delta^6$. Choose
$\Delta_0$ so the remainder is at most half the leading lower bound.
This proves the two-sided $L^2$ comparison uniformly in $t$.
The common lower envelope in Lemma~\ref{lem:lowerenvelope} and
the weighted upper bound give $h\le Ct\Delta^6$; inequality
\eqref{eq:HellL2} gives the reverse comparison. Interiorness of the
physical center and boundedness of the normalized paths make all
physical parameters admissible after the same fixed reduction of
$\Delta_0$.

It remains to check each marginal loss. The common reference has
mean nodes $-1,1$, variance nodes $-g,g$, and weights $1/2$.
Both pairs of marginal nodes are distinct. Differentiating
\eqref{eq:pairnodes} at $a=1$ gives
\[
 x_-'(1)=\tfrac12(B-1),\qquad
 x_+'(1)=\tfrac12(B+1)>0,\qquad q_-'(1)=B/4.
\]
The difference of the two mean-node derivatives with respect to
$t$ is $2\chi'(0)x_\pm'(1)$. Since $\chi'(0)>0$, at least
one of these differences is nonzero. The two mean-marginal paths
therefore satisfy the first alternative of
Lemma~\ref{lem:atomicpath}, giving normalized mean transport
comparable to $|t|$.

For the variance nodes, differentiation of
\eqref{eq:pairvariances} gives
\[
 b_-'(1)+b_+'(1)=-2+gB=\frac{3g^2-4}{4}\ne0.
\]
Indeed, $\sqrt6<5/2$ gives $g^2<32/45<1$, making the last
expression negative. Thus some $b_i'(1)$ is nonzero, and the
corresponding paired derivative difference is
$2\chi'(0)b_i'(1)\ne0$. Apply the same lemma to the two
variance-marginal paths to obtain normalized variance transport
comparable to $|t|$. These applications use the smooth paths and
positive weights already established in Steps 1 and 2, and their
intervals can be shortened together once and for all.

Affine rescaling multiplies mean transport by $\Delta$ and
variance transport by $\Delta^2$, proving
\eqref{eq:pairedmean}--\eqref{eq:pairedcov}. Joint transport is
at least the mean-marginal cost. The matched component coupling
bounds it above by $C|t|(\Delta+\Delta^2)\le2C|t|\Delta$:
each matched displacement has this order, the unmatched mass is
$O(|t|)$, and the ordinary parameter diameter is $O(\Delta)$.
Finally,
Lemma~\ref{lem:embedding} preserves these comparisons in the stated
multivariate subfamilies. This completes the proof.
\end{proof}

\subsubsection{An explicit fourth-order configuration}

For two components in dimension two, \citet[Section~6]{amendola2016}
establish that the moment variety through degree four has dimension
eleven. Theorem~\ref{thm:bivariateorders} identifies the real
configurations where the Jacobian loses rank in every dimension.
Full rank gives a local inverse and need not imply global uniqueness.
The Jacobian here includes all nonconstant moments through degree
four. The homogeneous moment forms studied by
\citet[Section~2.2]{blomenhofer2025} use a single degree.

At the following reference the moments through degree three
distinguish nine of the eleven independent directions. Adding
the fourth-degree moments distinguishes the remaining two.
We construct a curve along which the lower moments stay fixed
while the weights, means and covariances all change. This last
property yields sharpness for each coordinate and, after checking
the marginal transport distances, the alternatives used in
Corollary~\ref{cor:geometryrisks}(i).

\begin{proposition}[A fourth-order example and sharpness of the coordinate bounds]
\label{prop:fourthordercurve}
Consider two components with positive weights summing to one
and component-specific covariances.
\begin{enumerate}[label=(\roman*)]
\item \emph{An explicit fourth-order reference.}
For $p=2$, let $w=w_1$ and use the eleven independent coordinates
\begin{equation}\label{eq:bivariatecoordinates}
 \theta=(w,a_{11},a_{12},a_{21},a_{22},
 B_{1,11},B_{1,12},B_{1,22},B_{2,11},B_{2,12},B_{2,22}),
 \qquad w_2=1-w.
\end{equation}
At the reference
\begin{equation}\label{eq:bivariateexample}
 w=\frac25,\quad a_1=(0,0),\quad a_2=(1,1),\quad B_1=0,
 \qquad B_2=\begin{pmatrix}1/5&1/10\\1/10&-3/10\end{pmatrix},
\end{equation}
the ranks are $\rank J_3^{(2)}=9$ and $\rank J_4^{(2)}=11$.
The proof supplies exact minors and a positive lower bound on
the fourth-order smallest singular value.

\item \emph{Fourth-order recovery and sharpness in every $p\ge2$.}
Extend the reference in \eqref{eq:bivariateexample} by setting the
remaining mean coordinates and all covariance entries outside its
upper-left $2\times2$ blocks to zero. Fix a center in the interior
of $\Theta_p$ from Assumption~\ref{ass:parameters}. There are a neighborhood of this normalized
reference in the full component-specific model and a constant $c>0$
such that every pair of shapes $\theta,\widetilde\theta$ in this neighborhood satisfies
\begin{equation}\label{eq:bivariateinverse}
 d(p_{\theta,\Delta},p_{\widetilde\theta,\Delta})\ge c\{\Delta^4L_w+\Delta^3L_\mu+\Delta^2L_\Sigma\}.
\end{equation}
All three losses use the
matching in \eqref{eq:coordinatelosses}. The inequality holds for
every physically admissible $0<\Delta\le1$. There are also
constants $t_0,\Delta_0>0$
and a smooth normalized curve $\theta(t)$ through the reference,
with all moments of total degrees at most three exactly constant,
such that, uniformly for $0<|t|\le t_0$ and
$0<\Delta\le\Delta_0$,
\begin{equation}\label{eq:bivariatecurve}
 d(p_{\theta(t),\Delta},p_{\theta(0),\Delta})\asymp |t|\Delta^4,
 \qquad (L_w,L_\mu,L_\Sigma)\asymp(|t|,\Delta|t|,\Delta^2|t|).
\end{equation}
Here the vector comparison means a separate two-sided comparison in each
coordinate. The location and covariance marginal transport distances are
also comparable to $\Delta|t|$ and $\Delta^2|t|$, respectively. Thus all three
powers in \eqref{eq:bivariateinverse} are necessary on this local class.
\end{enumerate}
All density comparisons hold separately for Hellinger and $L^2$ distance.
The matrix $B_2$ in \eqref{eq:bivariateexample} is a covariance increment.
The physical matrices $\Sigma_c+\Delta^2B_i$ are positive definite for small
$\Delta$.
\end{proposition}

\begin{proof}
\textit{Step 1. Compute a full-rank fourth-order minor.}
Write $P_{rs}(a,B)=\poly_{(r,s)}(a,B)$ and $v=1-w$. Differentiating the
finite-degree coefficients of the generating function gives
\begin{align*}
 \partial_{a_1}P_{rs}&=rP_{r-1,s},&
 \partial_{a_2}P_{rs}&=sP_{r,s-1},\\
 \partial_{B_{11}}P_{rs}&=\tfrac12r(r-1)P_{r-2,s},&
 \partial_{B_{12}}P_{rs}&=rsP_{r-1,s-1},&
 \partial_{B_{22}}P_{rs}&=\tfrac12s(s-1)P_{r,s-2}.
\end{align*}
A negative index means zero. The off-diagonal factor is one because the
term involving $B_{12}$ in the exponent is $B_{12}t_1t_2$.
Thus a Jacobian row consists of $P_{rs}(a_1,B_1)-P_{rs}(a_2,B_2)$ in the
weight column and the five displayed derivatives multiplied by $w$ or $v$
in the corresponding component columns.

Take the rows in the order
\[
 (0,1),(1,0),(0,2),(1,1),(2,0),
 (0,3),(1,2),(2,1),(3,0),(0,4),(1,3).
\]
At \eqref{eq:bivariateexample}, $P_{rs}(0,0)=0$ for $r+s>0$.
Move the five columns for the first component's mean and covariance to the
front, in the order $a_{12},a_{11},B_{1,22},B_{1,12},B_{1,11}$. This column
permutation has sign $-1$. The resulting matrix is block upper triangular.
Its upper-left block is $wI_5$, and its lower-right block, after taking a
factor $v$ from each of its five nonweight columns, is
\[
 C=\frac1{100}
 \begin{pmatrix}
 -10&0&210&0&0&300\\
 -90&70&220&0&200&100\\
 -140&220&120&100&200&0\\
 -160&360&0&300&0&0\\
 53&0&40&0&0&420\\
 -31&10&270&0&210&330
 \end{pmatrix}.
\]
The columns correspond, in order, to the weight, the two coordinates
of $a_2$, and the three upper-triangular coordinates of $B_2$.
For example, the first and fifth entries in the weight column are
\[
 \begin{aligned}
 -P_{03}(a_2,B_2)&=-\{1+3(-3/10)\}=-1/10,\\
 -P_{04}(a_2,B_2)&=-\{1+6(-3/10)+3(9/100)\}=53/100.
 \end{aligned}
\]
The other entries follow by the same substitutions in the five
derivative identities above.

Eliminating below the diagonal of $C$, without row interchanges, gives
successive pivots
\[
 -\frac1{10},\quad\frac7{10},\quad\frac{170}7,\quad
 \frac{72}{85},\quad\frac{1153}{800},\quad-\frac{1752}{1153}.
\]
Their product is $1971/625$. The selected eleven-row minor is therefore
\begin{equation}\label{eq:bivariateminor}
 -w^5v^5\frac{1971}{625}
       =-\frac{15326496}{6103515625}\ne0.
\end{equation}
The first four pivots have product $-36/25$. For the third-order
rank, take the first nine rows and first nine columns in the original
coordinate order. The same block decomposition gives the minor
\begin{equation}\label{eq:bivariatethirdminor}
 w^5v^3\frac{36}{25}=\frac{31104}{9765625}\ne0.
\end{equation}
Thus the third-order rank is nine and the fourth-order rank is eleven.
For the selected eleven-row matrix $A$, summing the squares of its
entries gives $\|A\|_F^2=260569/5000$. Consequently
Lemma~\ref{lem:rankcertificate} yields the explicit positive bound
\[
 \sigma_{\min}(J_4^{(2)}(\theta_0))
 \ge \frac{15326496}{6103515625}
                \left(\frac{5000}{260569}\right)^5>0.
\]
The same lemma gives a certified local radius from polynomial
Hessian bounds. This conservative certificate verifies the
conditioning premise at the displayed reference; it is not a
uniform bound on the entire open dense regular set.
All entries and pivots are rational. The accompanying verification
script independently reconstructs the matrix from the
generating-function recurrence.

\textit{Step 2. Construct the fourth-order curve and verify the coordinate changes.}
In every $p\ge2$, the zero-extended reference still satisfies
$\xi\ne0$ and $D\notin\R \xi\xi^\top$: otherwise its upper-left
$2\times2$ block would satisfy the same proportionality, contrary
to \eqref{eq:bivariateexample}. Theorem~\ref{thm:bivariateorders}
therefore gives full column
rank of $J_4^{(p)}$, including all mean and covariance directions
outside the first two coordinates. The local version of
Lemma~\ref{lem:compactinverse} gives a Lipschitz moment inverse
for every pair in a sufficiently small labeled neighborhood.
Choose the neighborhood within a single matching chart, using the
positive reference gap. Lemma~\ref{lem:generaltransfer} then gives
\eqref{eq:bivariateinverse} for each such pair at every physically
admissible scale. The neighborhood and its inverse constant are
fixed before the scale varies.

Construct the curve first in the eleven bivariate coordinates.
Let $T_3$ denote the vector of their nine nonconstant moments
through degree three. Equation~\eqref{eq:bivariatethirdminor}
makes the square map
\[
 \theta\longmapsto\big(T_3(\theta),B_{2,12},B_{2,22}\big)
\]
locally invertible at the reference. Apply Lemma~\ref{lem:inversecurve} to
keep $T_3$ and $B_{2,22}$ fixed and change $B_{2,12}$ by $t$. The resulting smooth curve is defined on a fixed interval. Solving its linear derivative
system gives, in the coordinate order \eqref{eq:bivariatecoordinates},
\begin{equation}\label{eq:bivariatetangent}
 \dot\theta(0)=\frac1{160}
 (252,600,600,20,20,396,393,381,200,160,0).
\end{equation}
Substitution into the row formulas verifies $J_3\dot\theta(0)=0$;
its last two coordinates are $1,0$, as required. Uniqueness follows from
the invertible nine-column minor, so this vector is the derivative of the
constructed bivariate curve. For $p>2$, extend this entire curve
by keeping every other normalized mean and covariance coordinate
zero. Its formal generating function then depends only on $z_1,z_2$.
Every moment with a positive index in another coordinate is
identically zero, and the remaining moments are exactly the
bivariate moments. Thus all moments of total degree at most three
remain constant in the full dimension, not only along the first
two coordinates. The extended tangent has the displayed eleven
entries and zeros elsewhere; its weight, mean, and covariance
blocks remain nonzero. After shrinking $t_0$, the curve stays in
the full regular neighborhood, weights remain interior, the pairs remain
distinct, and the three coordinate differences are each comparable to
$|t|$ in normalized coordinates. Multiplying mean differences by $\Delta$ and covariance differences
by $\Delta^2$ gives the coordinate comparisons in
\eqref{eq:bivariatecurve}.

We check the physical parameter bounds in the full dimension.
Since the center is interior, choose $a>0$ such that
$\|m\|_2\le M-a$ and
$(\underline v+a)I_p\preceq\Sigma_c
\preceq(\overline v-a)I_p$. On the fixed curve interval, let
$A_0>0$ bound all $\|a_i(t)\|_2$ and $\|B_i(t)\|_F$.
Choose $\Delta_0>0$ with $A_0\Delta_0\le a$ and
$A_0\Delta_0^2\le a$. Then the triangle inequality bounds
every physical mean by $M$, and
$\|B_i(t)\|_{\rm op}\le\|B_i(t)\|_F$ puts every physical
covariance between $\underline v I_p$ and $\overline v I_p$.
This argument permits an arbitrary interior full covariance
center; no block structure is imposed on $\Sigma_c$.

All moment differences through degree three are exactly zero along the
curve. Fourth-degree differences are at most $C|t|$, and the difference
remainder after the fourth-order heat expansion is at most
$C|t|\Delta^5$ in both normed spaces of Lemma~\ref{lem:mdanalytic}.
The triangle inequality and the lower envelope yield
$d(p_{\theta(t),\Delta},p_{\theta(0),\Delta})\le C|t|\Delta^4$. The inverse inequality at this full-rank fourth-order
reference gives $d(p_{\theta(t),\Delta},p_{\theta(0),\Delta})\ge c\Delta^4E_\Delta\ge c'|t|\Delta^4$.

For the marginal transport bounds, the two reference mean nodes
are distinct, as are the two reference covariance matrices. The
first component's velocities from \eqref{eq:bivariatetangent} are
\[
 \dot a_1(0)=\frac1{160}(600,600),\qquad
 \dot B_1(0)=\frac1{160}
             \begin{pmatrix}396&393\\393&381\end{pmatrix}.
\]
For $p>2$ these are extended by zero coordinates and zero matrix
entries, which preserve their Euclidean and Frobenius norms. Both
velocities are therefore nonzero in every dimension under
consideration. The paths are smooth, their weights are positive,
and each starts at the corresponding constant reference measure. Lemma~\ref{lem:atomicpath} therefore gives
normalized transport comparable to $|t|$ in each marginal, using
the Euclidean and Frobenius inner-product spaces, respectively.
Affine scaling multiplies these costs exactly by $\Delta$ and
$\Delta^2$. This verifies both intrinsic losses without relying
on movement of labels alone.
Finally, fixing a nonzero sufficiently small $t$ and letting $\Delta$ tend
to zero rules out any smaller coordinate power in
\eqref{eq:bivariateinverse}.
\end{proof}

\subsubsection{Exact moment matching for arbitrary component counts}\label{app:arbitrarycounts}

For the mean bound in Theorem~\ref{thm:freemulti}(iii), we need
two mixtures with the same number of components whose mean
coordinates differ under every permutation. We allow unequal
counts as well to obtain the sharp exponents in the over-specified setting
in Section~\ref{sec:freeoverfit}. The construction uses fixed
positive weights and therefore applies for a sufficiently small
weight floor depending on the counts. It need not satisfy a
prescribed equal-weight constraint.

\begin{lemma}[Exact moment matching with different mean distributions]
\label{lem:allcountmatching}
Let $k_+,k_-\ge1$, $k_++k_-\ge3$, and put
$R=2(k_++k_-)-2$. There are scalar normalized shapes
$\theta_+,\theta_-$ with exactly $k_+,k_-$ distinct parameter pairs,
respectively, and strictly positive probability weights, such that
\begin{equation}\label{eq:allcountmoments}
 \Mom_j(\theta_+)=\Mom_j(\theta_-),\quad 0\le j<R,
 \qquad \Mom_R(\theta_+)\ne\Mom_R(\theta_-).
\end{equation}
Their mean marginals and variance marginals are both different.
The differential of the map
\[
 (\theta_+,\theta_-)\longmapsto
 \bigl(\Mom_j(\theta_+)-\Mom_j(\theta_-)\bigr)_{j=1}^{R-1}
\]
has full row rank at this pair. If $k_+=k_-$, their multisets of
mean coordinates can also be chosen different.

Fix such a pair and a center $(m,v_c)$ in the interior of
$\Theta_1$ from Assumption~\ref{ass:parameters}. Replace
each $(a,b)$ by $(m+\Delta a,v_c+\Delta^2b)$, keeping its weight,
and denote the resulting measures by $F_{+,\Delta},F_{-,\Delta}$.
Write $p_{\pm,\Delta}$ for their mixture densities and
$G_{\pm,\Delta},V_{\pm,\Delta}$ for their mean and variance
marginals. For all sufficiently small $\Delta>0$,
\begin{align}
 d(p_{+,\Delta},p_{-,\Delta})&\asymp\Delta^R,
                                            \label{eq:allcountdensity}\\
 W_1(G_{+,\Delta},G_{-,\Delta})
 &\asymp W_1^{\rm par}(F_{+,\Delta},F_{-,\Delta})
   \asymp\Delta,                            \label{eq:allcountmean}\\
 W_1(V_{+,\Delta},V_{-,\Delta})&\asymp\Delta^2.
                                            \label{eq:allcountcov}
\end{align}
Here $d$ may be Hellinger or $L^2$ distance. The heat separation
within either nonsingleton measure is comparable to $\Delta$.
For equal component counts, $L_\mu\asymp\Delta$ under every
permutation. All conclusions extend to every fixed dimension by
the scalar embedding of Lemma~\ref{lem:embedding}.
\end{lemma}

\begin{proof}
The induction starts with two components on each side for
equal counts and with Gaussian quadrature for unequal counts.
At each step we add one component to each mixture and match
four more moments. Full row rank allows the existing components
to adjust while preserving the lower moment equalities.
We work with the polynomials in \eqref{eq:heatpolys}, which
allow arbitrary real variance increments. The final rescaling
ensures that the physical variances are positive.

\textit{Step 1: establish the initial pairs and induction hypotheses.}
For component counts $(s_+,s_-)$ with $s_++s_-\ge3$, write $r=2(s_++s_-)-2$.
The induction invariant consists of the following properties: each
shape has its stated number of distinct pairs and positive normalized
weights; moments zero through $r-1$ agree; their difference $c_r$
at degree $r$ is nonzero; both parameter marginals differ; and the
moment-difference differential through degree $r-1$ has full row
rank after its identically zero mass row is omitted; its rows are
precisely degrees $1,\ldots,r-1$. When $s_+=s_-$, also require that the two mean-coordinate
multisets differ. A normalized chart uses all means and variances
and all but one weight on each side, recovering the remaining
weight from the sum-to-one constraint.

For $(s_+,s_-)=(2,2)$, use a fixed small positive $t$ in
Proposition~\ref{prop:pairedsix}. Its proof gives the moment and
marginal assertions. We verify the additional rank assertion.
At the exceptional reference, the differential of moments zero
through four in unrestricted weights has rank five. Indeed, the
first three columns are independent in rows zero through two, and
the minor in rows three and four computed in the proof of
Proposition~\ref{prop:exceptional} equals
$6(d^4+3\tau^2)>0$. Translation and a common formal variance
shift act by invertible triangular operations on these moment
rows, so that calculation applies to the centered reference used
in the paired-path construction. Restricting to the mass-one
chart gives rank four for moments one through four: a linear
relation among their restricted differentials would, on the full
space, be a multiple of the zeroth-moment differential, contradicting
independence of the five rows. This rank persists in a neighborhood.

Along the path $\theta(a)$ of \eqref{eq:pairgamma}--\eqref{eq:pairvariances},
the first four moments are constant and
$\sum_iq_i(a)x_i(a)^2=a$. Thus $\theta'(a)\ne0$ and spans
the one-dimensional kernel of that four-row differential. The fifth
moment derivative along the path is $f'(a)$. Equations
\eqref{eq:paircritical}--\eqref{eq:paircurvature} imply
$f'(a)\ne0$ for all sufficiently small nonzero $a-1$, by
continuity of $f''$ and the fundamental theorem of calculus.
Hence the five-row differential is invertible at either paired
endpoint with sufficiently small $t>0$. Its columns alone give
full row rank to the differential of the difference of the two
moment vectors. Finally, the product of the two mean nodes is
$-a$. The paired values $\chi(t)\ne\chi(-t)$ therefore give
different mean-coordinate multisets. This proves every invariant
for the balanced initial pair.

For $(s_+,s_-)=(1,m)$, $m\ge2$, use the Hermite nodes and positive
weights $(z_i,q_i)$ from Lemma~\ref{lem:quadrature}. Take the
first shape to be $\delta_{(0,0)}$ and the second to be
$\sum_iq_i\delta_{(z_i,-1)}$. Multiplication of the quadrature
generating series by $e^{-t^2/2}$ shows that moments zero through
$2m-1$ agree and that their degree-$2m$ difference is $m!\ne0$;
the calculation is the one in \eqref{eq:quadraturedefect}.
The mean marginals differ because $m\ge2$ distinct nodes with
positive weights cannot form a point mass. The variance marginals
are the different point masses at zero and minus one.

Here the rows one through $2m-1$ of the second shape's normalized
moment differential are independent. To see this, suppose a
linear combination of these differentials vanishes and set
$P(x)=\sum_{j=1}^{2m-1}\lambda_jx^j$ and $Q=\T_{-1}P$.
Mean and variance differentiation give $Q'(z_i)=Q''(z_i)=0$;
weight differentiation gives $Q(z_i)=c$ for a common constant $c$.
Consequently $Q-c$ has a root of multiplicity at least three at
each of the $m$ distinct nodes. Its degree is at most $2m-1<3m$,
so it is identically zero. The polynomial heat operator is
invertible, with inverse $\T_1$, and preserves constants.
It follows that $P$ is constant. As its constant coefficient is
zero, all $\lambda_j$ vanish. This proves the row-rank assertion.
Reversing the two shapes provides the initial pair $(m,1)$.

\textit{Step 2: add one component on each side and cancel four more moments.}
Suppose the invariant holds for $(s_+,s_-)$, and put $r=2q$ with
$q=s_++s_--1$. At the given pair, choose $r-1$ independent coordinate
columns of its moment-difference differential and freeze all other
coordinates. Write $z\in\R^{r-1}$ for the selected coordinates
and $z_0$ for their reference values. Let $P_z,Q_z$ be the two
shapes in this chart and put
\[
 c_j(z)=\Mom_j(P_z)-\Mom_j(Q_z),\qquad c_j=c_j(z_0).
\]
Then $c_1=\cdots=c_{r-1}=0$, $c_r\ne0$, and the matrix
$D_z(c_1,\ldots,c_{r-1})(z_0)$ is invertible. On a fixed
small chart, all old weights remain positive, the old pairs remain
distinct, and all their coordinates are bounded.

Choose fixed positive numbers $B_+\ne B_-$, with $B_+>B_-$
if $c_r>0$ and $B_+<B_-$ if $c_r<0$. For $\eta>0$ form
the two normalized expressions
\begin{align}
 P^\eta&=(1-\eta^r A)P_z+\eta^r A\,
                         \delta_{(u,B_+/\eta^2)},\nonumber\\
 Q^\eta&=(1-\eta^r C)Q_z+\eta^r C\,
                         \delta_{(v,B_-/\eta^2)}.
                                            \label{eq:augmentation}
\end{align}
The four new variables are $A,C,u,v$. Define
$D_j=\Mom_j(P^\eta)-\Mom_j(Q^\eta)$ and the system
\begin{equation}\label{eq:augmentedsystem}
 \Phi(\eta,z,A,C,u,v)
   =(D_1,\ldots,D_{r-1},D_r,D_{r+1},
                           \eta^2D_{r+2},\eta^2D_{r+3}).
\end{equation}
Although the added variance coordinates diverge as $\eta\to0$,
this system has a polynomial extension to $\eta=0$. Explicitly,
the new positive-side contribution to $D_j$ is
\begin{equation}\label{eq:augmentedmonomials}
 \eta^r A\poly_j(u,B_+/\eta^2)
 =A\sum_{\ell=0}^{\lfloor j/2\rfloor}
  \frac{j!\,u^{j-2\ell}B_+^\ell}
       {(j-2\ell)!\ell!2^\ell}\,\eta^{r-2\ell}.
\end{equation}
For $j\le r+1$ every exponent is nonnegative. For $j=r+2,r+3$,
the extra $\eta^2$ in \eqref{eq:augmentedsystem} has the same
effect. The negative-side contribution has the identical property.
The old contributions are
$(1-\eta^r A)\Mom_j(P_z)-(1-\eta^r C)\Mom_j(Q_z)$,
with the additional factor $\eta^2$ in the last two rows.
They too are smooth at zero. We apply the implicit function theorem
to this extended system, not to a measure with an infinite variance.

Write $K_q=(2q-1)!!$. At $\eta=0$, the first $r-1$ rows
are $c_j(z)$, since their new contributions contain a positive
power of $\eta$. At $z=z_0$, the last four rows are
\begin{align}
 c_r+K_q(AB_+^q-CB_-^q),&\qquad
 c_{r+1}+(2q+1)K_q(AuB_+^q-CvB_-^q),\nonumber\\
 K_{q+1}(AB_+^{q+1}-CB_-^{q+1}),&\qquad
 (2q+3)K_{q+1}(AuB_+^{q+1}-CvB_-^{q+1}).
                                            \label{eq:augmentedlimit}
\end{align}
These coefficients follow directly by taking the highest allowed
$\ell$ in \eqref{eq:augmentedmonomials}; for odd degree the
remaining power of the mean is one.

Set
\begin{equation}\label{eq:augmentationsolution}
 L=\frac{-c_r}{K_q(B_+^{-1}-B_-^{-1})}>0,\quad
 A_0=\frac{L}{B_+^{q+1}},\quad C_0=\frac{L}{B_-^{q+1}},\quad
 u_0=v_0=\frac{c_{r+1}}{(2q+1)c_r}.
\end{equation}
The sign choice for $B_+,B_-$ makes $L$ positive.
The third row in \eqref{eq:augmentedlimit} vanishes because
$A_0B_+^{q+1}=C_0B_-^{q+1}=L$. The first vanishes by the
definition of $L$. Equality $u_0=v_0$ makes the fourth row zero;
the second becomes $c_{r+1}-(2q+1)u_0c_r=0$.
Thus \eqref{eq:augmentationsolution} solves the extended system.

Its derivative in $(z,A,C,u,v)$ is invertible there. The upper
right block is zero, and its upper left block is the chosen
invertible core matrix. For the lower right block, use the local
coordinates $(A,C,U,V)=(A,C,Au,Cv)$. This is an invertible change
of variables because its Jacobian determinant is $AC>0$.
After reordering the four rows into even and odd degrees and
removing nonzero row factors, the lower block consists of two
copies of
\[
 \begin{pmatrix}B_+^q&-B_-^q\\
                 B_+^{q+1}&-B_-^{q+1}\end{pmatrix},\qquad
 \det=B_+^qB_-^q(B_+-B_-)\ne0.
\]
The entire derivative is therefore invertible. To specify the
application of the inverse function theorem, collect these $r+3$
selected coordinates in $x=(z,A,C,u,v)$ and let $x_0$ denote
the displayed solution at zero. The smooth extended map
\[
 \Psi(\eta,x)=(\eta,\Phi(\eta,x))
\]
has derivative at $(0,x_0)$ of the block form
\[
 D\Psi(0,x_0)=
 \begin{pmatrix}1&0\\ \partial_\eta\Phi(0,x_0)&D_x\Phi(0,x_0)\end{pmatrix}.
\]
Its determinant is $\det D_x\Phi(0,x_0)\ne0$.
Lemma~\ref{lem:inversecurve}, applied to the target $(\eta,0)$,
therefore gives smooth solutions
$z(\eta),A(\eta),C(\eta),u(\eta),v(\eta)$ near zero with
the stated initial values. This argument concerns only the smooth
extended equations; all mixtures below are evaluated at $\eta>0$. For every sufficiently small positive
$\eta$, all rows of \eqref{eq:augmentedsystem} vanish; multiplication
of its last two rows by the nonzero number $\eta^2$ has not changed
their zero sets. Normalization makes $D_0=0$ as well. Thus moments
through $r+3=2\{(s_++1)+(s_-+1)\}-3$ agree exactly.

We check each remaining invariant before fixing $\eta$.
Continuity gives $A(\eta),C(\eta)>0$ and
$0<\eta^r A(\eta),\eta^r C(\eta)<1$ for small positive
$\eta$. Hence all weights in \eqref{eq:augmentation} are positive.
The new variance coordinates tend to $+\infty$ and are distinct
from one another and from all old bounded variance coordinates.
In particular, each shape gains exactly one distinct pair, and
the two variance marginals differ. The mean coordinates $u,v$
remain bounded, while the new weights tend to zero. Matching
corresponding old nodes and then the residual mass shows that the
new mean marginals converge in $W_1$ to the old ones. Their
distance consequently tends to a strictly positive number.
For equal component counts, the unweighted lists of mean nodes
converge to the old lists with the same extra coordinate $u_0=v_0$
appended. Adding the same coordinate cannot make two different
multisets equal. The minimum sum of node displacements over the
finitely many permutations is continuous and strictly positive
at this limit; it remains positive for small $\eta$.

The next moment is nonzero by a direct calculation, without an
appeal to moment identification. Applying
\eqref{eq:augmentedmonomials} at degree $r+4$ gives
\begin{equation}\label{eq:augmentationdefect}
 \lim_{\eta\downarrow0}\eta^4D_{r+4}
   =K_{q+2}\{A_0B_+^{q+2}-C_0B_-^{q+2}\}
   =K_{q+2}L(B_+-B_-)\ne0.
\end{equation}
All lower powers of $B_\pm$ have a positive remaining power of
$\eta$, and the bounded old contributions also tend to zero
after multiplication by $\eta^4$. This proves the limit and its
nonzero consequence for all sufficiently small positive $\eta$.

Finally, invertibility of the derivative of the extended system
persists at its solutions. For fixed $\eta>0$, undoing the last
two row scalings gives full row rank for the unscaled moment
differences through $r+3$. The augmented shapes are legitimate
local parameterizations of a submanifold of the full product
chart: their new weights recover $A,C$ by division by $\eta^r$,
their new means recover $u,v$, and division of the old weights by
$1-\eta^rA$ or $1-\eta^rC$ recovers the core chart $z$.
Thus the selected coordinate derivative factors through the full
moment derivative, which must itself have full row rank.
All invariants have now been verified. Fix one sufficiently small
positive $\eta$; the resulting coordinates and weights are finite
constants for the next induction step.

Starting from $(2,2)$ and repeating this step reaches every
$(k_0,k_0)$ with $k_0\ge2$. If $k_+<k_-$, start from
$(1,k_--k_++1)$ and repeat $k_+-1$ times; reverse the two
roles if $k_+>k_-$. These finite inductions prove the algebraic
assertions for all stated component counts. In particular, they
produce a fixed positive minimum weight and a fixed finite bound
on the coordinates for each final pair, although neither bound
is asserted uniform in the component counts.

\textit{Step 3: return to physical mixtures and compare the losses.}
Fix the final normalized pair and put
$c_R=\Mom_R(\theta_+)-\Mom_R(\theta_-)\ne0$.
The finite heat expansion of Lemma~\ref{lem:heat} gives
\[
 p_{+,\Delta}-p_{-,\Delta}
   =\frac{c_R\Delta^R}{R!}D_\mu^R\ph_1(\cdot;m,v_c)
       +\mathcal R_\Delta,
 \qquad \|\mathcal R_\Delta\|\le C\Delta^{R+1}
\]
in both $L^2$ and the Gaussian-weighted norm of that lemma.
The derivative in the leading term has strictly positive $L^2$
norm. For sufficiently small fixed $\Delta_0>0$, its norm
dominates twice the remainder for $0<\Delta\le\Delta_0$.
The triangle inequality and its reverse therefore give the two
$L^2$ bounds in \eqref{eq:allcountdensity}. The positive lower
envelope from Lemma~\ref{lem:lowerenvelope} and the weighted
upper estimate give $h\le C\Delta^R$. Inequality
\eqref{eq:HellL2} gives the reverse Hellinger estimate. Since the
center is interior and all final normalized coordinates are fixed
and finite, the physical pairs belong to the prescribed parameter
set after a further fixed reduction of $\Delta_0$.

Affine rescaling multiplies mean-marginal $W_1$ exactly by
$\Delta$ and variance-marginal $W_1$ exactly by $\Delta^2$:
push any coupling forward by the affine map and pull any coupling
back by its inverse. The two normalized marginal distances are
strictly positive, proving their asserted orders. Projection
bounds joint transport below by mean transport. Conversely, all
physical atoms lie within ordinary parameter distance $C\Delta$
of one another, so every coupling has cost at most $C\Delta$.
This proves the joint comparison. Heat distances scale exactly
by $\Delta$; the fixed positive minimum heat gap in either
nonsingleton support proves the separation assertion. For equal
counts, the positive minimum matching cost between the normalized
mean multisets proves $L_\mu\ge c\Delta$ under every permutation,
and boundedness of the means gives the upper estimate.

Lemma~\ref{lem:embedding} proves the conclusions in every fixed
dimension. Its common independent Gaussian factor preserves the
Hellinger distance and multiplies the $L^2$ distance by a fixed
positive constant. The mean and covariance coordinates vary along
one direction, so their transport losses retain their scalar
orders. All choices of auxiliary scales were fixed before
$\Delta\downarrow0$, as required for these comparisons.
\end{proof}

Lemma~\ref{lem:allcountmatching} gives a fixed pair at each
component count. For a statistical lower bound with prescribed
separation, we also need pairs that approach one another while
the gaps within each mixture stay bounded below in normalized
coordinates. We construct such pairs by first finding a direction
that preserves the lower moments to first order. We then vary
both the reference and the direction to obtain exact equalities.

\begin{lemma}[Paired alternatives at fixed normalized separation]
\label{lem:pairedall}
Let $s\ge2$ and $R=4s-2$. There are two smooth paths of scalar
normalized shapes $\theta_+(t),\theta_-(t)$ with $s$ components,
coinciding at $t=0$, such that for $0\le t\le t_0$,
\[
 \Mom_j(\theta_+(t))=\Mom_j(\theta_-(t))\quad(0\le j<R),
 \qquad
 |\Mom_R(\theta_+(t))-\Mom_R(\theta_-(t))|\asymp t.
\]
Their coordinates are bounded and their minimum heat gaps are
bounded below by a positive constant. The weights on the minus
path equal $1/s$. On the plus path their $\ell_1$ distance from
the uniform vector is comparable to $t$. For any $0<w_*<1/s$,
we may choose $t_0>0$ so that all weights exceed $w_*$.

Rescale the paths about a fixed interior center by
\eqref{eq:normalization}. Denote the resulting measures by
$F_+,F_-$ and their marginals by $G_\pm,V_\pm$. Uniformly in
$0<t\le t_0$ and all sufficiently small $\Delta>0$,
\[
 d(p_{F_+},p_{F_-})\asymp t\Delta^R,\qquad
 W_1(G_+,G_-)\asymp t\Delta,\qquad
 W_1(V_+,V_-)\asymp t\Delta^2 .
\]
These conclusions hold for either density distance and extend to
every fixed dimension by Lemma~\ref{lem:embedding}.
\end{lemma}

\begin{proof}
\emph{Step 1. A system of equations for the direction.}
At distinct pairs $(a_i,b_i)$, write $d_i$ for the weight
velocity and $e_i,f_i$ for the mean and variance velocities
multiplied by the weight. Impose $\sum_i d_i=0$. For $j\ge1$ let
\[
 H_j=\sum_{i=1}^s
  \bigl(d_i\poly_j+e_i\partial_a\poly_j+f_i\partial_b\poly_j\bigr)(a_i,b_i),
 \qquad Q=\sum_{i=1}^s(d_i a_i^2+2e_i a_i).
\]
Thus $H_j$ is the derivative of the $j$th heat moment and $Q$
is the derivative of the second moment of the means. We seek
nodes and velocities for which, with $r=4s-2$,
\[
 H_1=\cdots=H_{r-1}=0,\qquad H_r\ne0,\qquad Q\ne0,
 \qquad (d_1,\ldots,d_s)\ne0.
\]
We require in addition that the differential of
$(H_1,\ldots,H_{r-1})$ in the nodes and velocities have full row
rank on the constraint $\sum_i d_i=0$.

For $s=2$, take $(0,0)$ and $(1,\tau)$ with $\tau>0$ as in
\eqref{eq:exceptionratio}. Let $J(\tau)$ map the five independent
velocities to $(H_1,\ldots,H_5)$. By
Proposition~\ref{prop:exceptional}, $J(\tau)$ has rank four,
and any nonzero kernel vector $v$ has $d_2\ne0$ and $H_6\ne0$.
If $Q=d_2+2e_2=0$, then $H_3=0$ gives
$f_2=(1-3\tau)d_2/6$, whence $H_4=-2\tau d_2\ne0$.
Finally, up to sign $\det J(\tau)=1+18\tau^2-135\tau^4$
by \eqref{eq:exceptiondet}, after removing the mass row and the
weight factors. This zero is simple, so $J'(\tau)v$ lies outside
the range of $J(\tau)$. Indeed, in a basis ending in $v$ only
the derivative of the last column contributes to the derivative
of the determinant. Varying $\tau$ therefore supplies the fifth
independent direction.

\emph{Step 2. Add a component.}
Suppose the requirements hold for $s$ components. Set $q=r/2$
and $K_j=(2j-1)!!$. Choose $r-1$ independent coordinates in the
old variables for which the differential in Step~1 is invertible.
For $\eta>0$, add the pair $(u,\eta^{-2})$ with velocities
$(\eta^r x,\eta^r y,\eta^{r-2}z)$ and subtract $\eta^r x$
from $d_1$ to preserve total mass. The new derivatives are
\[
 \widetilde H_j=H_j-\eta^r x\poly_j(a_1,b_1)
  +\eta^r\bigl(x\poly_j+y\partial_a\poly_j+
                     \eta^{-2}z\partial_b\poly_j\bigr)(u,\eta^{-2}).
\]
We set to zero the $r+3$ entries of
\[
 (\widetilde H_1,\ldots,\widetilde H_{r+1},
                   \eta^2\widetilde H_{r+2},\eta^2\widetilde H_{r+3}).
\]
By \eqref{eq:heatpolys}, the highest powers of $b$ in
$\poly_{2j}(u,b)$ and $\poly_{2j+1}(u,b)$ are
$K_j b^j$ and $(2j+1)K_j u b^j$, respectively. Thus these
equations extend polynomially to $\eta=0$. The first $r-1$
entries there are the old equations. The last four are
\[
 \begin{aligned}
 &H_r+K_q(x+qz),\\
 &H_{r+1}+(r+1)K_q\{u(x+qz)+y\},\\
 &K_{q+1}\{x+(q+1)z\},\\
 &(r+3)K_{q+1}\{u(x+(q+1)z)+y\}.
 \end{aligned}
\]
They vanish at
\[
 z=H_r/K_q,\quad x=-(q+1)z,\quad y=0,\quad
 u=\frac{H_{r+1}}{(r+1)H_r}.
\]
The even rows determine $(x,z)$ with an invertible derivative.
With these variables fixed, the odd rows have derivative in
$(y,u)$ proportional row by row to $(1,-z)$ and $(1,0)$.
Since $z\ne0$, the full differential in the selected old
coordinates and $(x,z,y,u)$ is block triangular with invertible
diagonal blocks.

The implicit function theorem gives solutions with an invertible
derivative in the selected coordinates for all sufficiently small
$\eta>0$. Undoing the two row scalings preserves rank. By the
chain rule, the differential in all admissible nodes and velocities
therefore has full row rank as well. The next
derivative satisfies
\[
 \lim_{\eta\downarrow0}\eta^4\widetilde H_{r+4}
       =K_{q+2}\{x+(q+2)z\}=K_{q+2}z\ne0,
\]
where $x,z$ on the right are the limiting values. The new mean
$u$ stays bounded, so the change in $Q$ tends to zero. The weight
velocity remains nonzero, and the new variance coordinate is
distinct from all the old ones. Fix one such $\eta$ before
continuing. This proves the requirements for $s+1$ components
since $4(s+1)-2=r+4$.

\emph{Step 3. From derivatives to exact moment equalities.}
For the final $s$ let $\xi$ collect the nodes and velocities of
Step~1. Form the two shapes
\[
 \theta_-(\xi)=(1/s,a_i,b_i)_{i=1}^s,\qquad
 \theta_+(\xi,t)=(1/s+td_i,a_i+st e_i,b_i+st f_i)_{i=1}^s .
\]
For $1\le j<R$ impose the equations
\[
 \frac{\Mom_j(\theta_+(\xi,t))-\Mom_j(\theta_-(\xi))}{t}=0 .
\]
Each quotient extends to a polynomial with value $H_j$ at $t=0$.
At the solution from Steps~1 and~2 the derivative in $\xi$ has
rank $R-1$. The implicit function theorem thus gives a smooth
solution $\xi(t)$ with all but $R-1$ coordinates fixed. Both paths use the resulting
$\xi(t)$. The quotient of order $R$ tends to $H_R\ne0$.
Continuity gives the gap, weight and boundedness assertions on a
fixed short interval. In particular all auxiliary choices are
independent of the physical scale.

Since $\sum_i d_i=0$, both paths have total mass one.
The difference between the second moments of the normalized means
is $tQ+o(t)$, since the two shapes coincide at zero for every
$\xi$. Equality of the second heat moments makes the difference
between the average variance increments its negative. Testing with
$x^2$ on the bounded mean interval and with $b$ on the variance
interval gives lower bounds of order $t$ for both normalized
marginal distances. Matching corresponding atoms and coupling
the residual mass gives the reverse bounds. Rescaling multiplies
these distances by $\Delta$ and $\Delta^2$, respectively.

Finally the density difference has leading term
\[
 \frac{\Delta^R}{R!}\{tH_R+o(t)\}D_\mu^R\ph_1(\cdot;m,v_c)
\]
at a scalar center $(m,v_c)$. The shapes differ by $O(t)$, so
\eqref{eq:diffrem} bounds the remainder by $Ct\Delta^{R+1}$
in both norms of Lemma~\ref{lem:heat}. The derivative has positive
$L^2$ norm. Lemma~\ref{lem:lowerenvelope} and \eqref{eq:HellL2}
now give the Hellinger comparison. Lemma~\ref{lem:embedding}
completes the proof.
\end{proof}

\subsection{Conditioning near an equal-covariance reference}\label{app:conditioning}

Theorem~\ref{thm:bivariateorders} determines the order at each fixed
configuration. To see how the constant can deteriorate, we let
the covariance increments approach equality while keeping the
normalized mean gap equal to one.

\begin{proposition}[Cubic conditioning and the transition between local orders]\label{prop:cubicconditioning}
Fix $p\ge2$ and $0<w_*<1/2$. For $w\in[w_*,1-w_*]$, let
$\theta_\tau$ have weights $(w,1-w)$ and normalized pairs
\begin{equation}\label{eq:transversefamily}
 a_1=0,\qquad a_2=e_1,\qquad B_1=0,\qquad
 B_2=\tau(e_1e_2^{\mathsf T}+e_2e_1^{\mathsf T}).
\end{equation}
There are $\tau_0,c,C>0$, uniform over these weights, such that
\begin{equation}\label{eq:cubicconditioning}
 c|\tau|^3\le\sigma_{\min}(J_4^{(p)}(\theta_\tau))
       \le C|\tau|^3,\qquad
 \sigma_{\min}(J_5^{(p)}(\theta_\tau))\ge c,
 \qquad |\tau|\le\tau_0.
\end{equation}
Thus $r_\star(\theta_\tau)=4$ for $\tau\ne0$, whereas
$r_\star(\theta_0)=5$. On a sufficiently small Euclidean ball
of radius $c_0|\tau|^3$ about $\theta_\tau$ in the independent
parameter chart, any two shapes $\theta,\widetilde\theta$ satisfy
\begin{equation}\label{eq:cubicdensityinverse}
 d(p_{\theta,\Delta},p_{\widetilde\theta,\Delta})\ge c_1\big\{|\tau|^3\Delta^4+\Delta^5\big\}E_\Delta,
 \qquad 0<|\tau|\le\tau_0,\quad 0<\Delta\le1,
\end{equation}
whenever both physical parameter lists satisfy Assumption~\ref{ass:parameters}.
The constants are uniform over a fixed compact physical center class.
The fifth-order bound $d(p_{\theta,\Delta},p_{\widetilde\theta,\Delta})\ge c\Delta^5E_\Delta$ also holds on
a ball of fixed positive radius about each $\theta_\tau$, including
$\tau=0$. These assertions allow every covariance direction in
the candidate shapes. The balls are chosen within the positive-weight
chart; in particular, their candidate weights are at least $w_*/2$.

For a fixed interior physical center, the combined coefficient
has the following sharp infinitesimal interpretation:
\begin{equation}\label{eq:cubicinfinitesimal}
 \liminf_{\substack{\theta\to\theta_\tau\\\theta\ne\theta_\tau}}
 \frac{d(p_{\theta,\Delta},p_{\theta_\tau,\Delta})}
      {e(\theta,\theta_\tau)}
 \asymp \Delta^4\big(|\tau|^3+\Delta\big),
 \qquad |\tau|\le\tau_0,\quad 0<\Delta\le\Delta_0.
\end{equation}
Here the limit is over admissible parameters in the full matched
chart, and $\Delta_0>0$ is fixed sufficiently small. The comparison
is uniform over $w\in[w_*,1-w_*]$ and over compact interior
physical center classes. It concerns the full normalized loss; the matched coordinate
comparisons are stated in Corollary~\ref{cor:cubicfisher}.
\end{proposition}

Along \eqref{eq:transversefamily}, the Frobenius distance from
$B_2-B_1$ to $\R e_1e_1^{\mathsf T}$ is $\sqrt2|\tau|$, whereas the
smallest singular value at order four decays as $|\tau|^3$.
Thus a lower bound linear in this distance fails. The fourth- and
fifth-order terms in \eqref{eq:cubicdensityinverse} have the same
size when $|\tau|^3\asymp\Delta$. This cubic dependence concerns the
specified family. Figure~\ref{fig:jacobiangeometry} compares it with
a family on which the fifth-order Jacobian loses rank.

\begin{figure}[htbp]
\centering
\begin{tikzpicture}
\begin{groupplot}[
 group style={group size=2 by 1,horizontal sep=1.35cm},
 width=.46\textwidth,height=5.9cm,
 tick label style={font=\scriptsize},label style={font=\small},
 title style={font=\small},legend style={font=\scriptsize,draw=none,fill=none},
 grid=major,grid style={gray!18},axis line style={gray!70},
 ylabel={$\sigma_{\min}(J_R^{(2)})$},
]
\nextgroupplot[title={(a) Cubic loss of conditioning},xlabel={$\tau$},
 xmode=log,ymode=log,xmin=.001,xmax=.2,ymin=1e-9,ymax=.1,
 legend pos=north west]
\addplot[blue!75!black,thick] coordinates {
(0.001,6.40716161227e-09)
(0.00105441190308,7.51097305072e-09)
(0.00111178446136,8.80494579974e-09)
(0.00117227876972,1.03218400196e-08)
(0.00123606468853,1.21000595698e-08)
(0.00130332132056,1.41846242436e-08)
(0.00137423751394,1.66283094816e-08)
(0.00144901239236,1.9492982412e-08)
(0.00152785591422,2.28511680336e-08)
(0.00161098946215,2.67878851821e-08)
(0.00169864646463,3.14027987471e-08)
(0.00179107305144,3.68127426068e-08)
(0.00188852874473,4.31546771295e-08)
(0.00199128718776,5.05891560836e-08)
(0.00209963691323,5.9304390684e-08)
(0.00221388215346,6.95210136057e-08)
(0.00233434369463,8.14976635016e-08)
(0.0024613597775,9.55375313056e-08)
(0.00259528704717,1.11996033925e-07)
(0.00273650155445,1.31289809427e-07)
(0.00288539981181,1.53907261217e-07)
(0.00304239990673,1.80420917882e-07)
(0.00320794267559,2.11501921198e-07)
(0.00338249294155,2.47937008623e-07)
(0.00356654081967,2.90648419537e-07)
(0.00376060309309,3.40717228344e-07)
(0.00396522466412,3.9941069403e-07)
(0.00418098008425,4.68214317118e-07)
(0.00440847516738,5.48869413665e-07)
(0.00464834869093,6.43417155064e-07)
(0.00490127418939,7.54250185292e-07)
(0.00516796184557,8.84173118132e-07)
(0.00544916048465,1.03647344033e-06)
(0.00574565967682,1.21500460843e-06)
(0.0060582919543,1.42428343346e-06)
(0.00638793514896,1.66960420648e-06)
(0.00673551485719,1.95717243783e-06)
(0.00710200703881,2.29426157484e-06)
(0.0074884407575,2.6893966374e-06)
(0.00789590107023,3.15256938442e-06)
(0.00832553207402,3.69549041048e-06)
(0.00877854011834,4.33188449313e-06)
(0.00925619719247,5.07783658649e-06)
(0.00975984449702,5.95219711435e-06)
(0.0102908962099,6.9770566844e-06)
(0.0108508434571,8.17830205983e-06)
(0.0114412584997,9.5862672256e-06)
(0.0120637991483,1.12364957205e-05)
(0.0127202134183,1.31706331268e-05)
(0.0134123444381,1.5437471777e-05)
(0.0141421356237,1.80941734261e-05)
(0.0149116361367,2.12076999239e-05)
(0.0157230066369,2.48564869005e-05)
(0.0165785253502,2.91324012549e-05)
(0.0174805944649,3.41430299232e-05)
(0.0184317468767,4.00143551363e-05)
(0.0194346533014,4.68938802981e-05)
(0.0204921297733,5.49542808872e-05)
(0.0216071455525,6.43976665704e-05)
(0.0227828314622,7.54605542044e-05)
(0.0240224886796,8.841966677e-05)
(0.0253295980055,0.000103598690707)
(0.0267078296373,0.00012137614377)
(0.028161053475,0.000142194527509)
(0.0296933499874,0.00016657096289)
(0.0313090216691,0.000195109534298)
(0.0330126051218,0.000228515596114)
(0.0348088837922,0.000267612326674)
(0.0367029014035,0.000313359846015)
(0.0386999761176,0.00036687724516)
(0.0408057154674,0.000429467903858)
(0.0430260321026,0.000502648497981)
(0.0453671603914,0.000588182113351)
(0.0478356739257,0.000688115884126)
(0.0504385039793,0.000804823553926)
(0.0531829589694,0.000941053306975)
(0.0560767449785,0.00109998112242)
(0.0591279873915,0.0012852697523)
(0.0623452537109,0.00150113319376)
(0.0657375776135,0.00175240619767)
(0.0693144843155,0.00204461790538)
(0.0730860173183,0.00238406810923)
(0.0770627666093,0.00277790387192)
(0.0812558983974,0.00323419330311)
(0.0856771864659,0.00376199218524)
(0.0903390452322,0.00437139789483)
(0.095254564606,0.00507358374704)
(0.100437546744,0.00588080560726)
(0.105902544803,0.00680637151881)
(0.111664903807,0.00786456438121)
(0.11774080373,0.00907050759095)
(0.124147304932,0.0104399642242)
(0.130902396056,0.0119890619481)
(0.138025044543,0.0137339384585)
(0.14553524989,0.0156903058403)
(0.153454099802,0.0178729367601)
(0.161803829408,0.0202950807804)
(0.170607883692,0.0229678254118)
(0.179890983325,0.0258994239826)
(0.189679194075,0.0290946212333)
(0.2,0.0325540175577)
};\addlegendentry{$R=4$}
\addplot[orange!85!black,thick,dashed] coordinates {
(0.001,1e-09)
(0.00105441190308,1.17227876972e-09)
(0.00111178446136,1.37423751394e-09)
(0.00117227876972,1.61098946215e-09)
(0.00123606468853,1.88852874473e-09)
(0.00130332132056,2.21388215346e-09)
(0.00137423751394,2.59528704717e-09)
(0.00144901239236,3.04239990673e-09)
(0.00152785591422,3.56654081967e-09)
(0.00161098946215,4.18098008425e-09)
(0.00169864646463,4.90127418939e-09)
(0.00179107305144,5.74565967682e-09)
(0.00188852874473,6.73551485719e-09)
(0.00199128718776,7.89590107023e-09)
(0.00209963691323,9.25619719247e-09)
(0.00221388215346,1.08508434571e-08)
(0.00233434369463,1.27202134183e-08)
(0.0024613597775,1.49116361367e-08)
(0.00259528704717,1.74805944649e-08)
(0.00273650155445,2.04921297733e-08)
(0.00288539981181,2.40224886796e-08)
(0.00304239990673,2.8161053475e-08)
(0.00320794267559,3.30126051218e-08)
(0.00338249294155,3.86999761176e-08)
(0.00356654081967,4.53671603914e-08)
(0.00376060309309,5.31829589694e-08)
(0.00396522466412,6.23452537109e-08)
(0.00418098008425,7.30860173183e-08)
(0.00440847516738,8.56771864659e-08)
(0.00464834869093,1.00437546744e-07)
(0.00490127418939,1.1774080373e-07)
(0.00516796184557,1.38025044543e-07)
(0.00544916048465,1.61803829408e-07)
(0.00574565967682,1.89679194075e-07)
(0.0060582919543,2.22356892272e-07)
(0.00638793514896,2.60664264113e-07)
(0.00673551485719,3.05571182845e-07)
(0.00710200703881,3.58214610288e-07)
(0.0074884407575,4.19927382645e-07)
(0.00789590107023,4.922719555e-07)
(0.00832553207402,5.77079962363e-07)
(0.00877854011834,6.76498588311e-07)
(0.00925619719247,7.93044932824e-07)
(0.00975984449702,9.29669738186e-07)
(0.0102908962099,1.08983209693e-06)
(0.0108508434571,1.27758702979e-06)
(0.0114412584997,1.4976881515e-06)
(0.0120637991483,1.75570802367e-06)
(0.0127202134183,2.05817924198e-06)
(0.0134123444381,2.41275982966e-06)
(0.0141421356237,2.82842712475e-06)
(0.0149116361367,3.31570507005e-06)
(0.0157230066369,3.88693066028e-06)
(0.0165785253502,4.55656629243e-06)
(0.0174805944649,5.34156592745e-06)
(0.0184317468767,6.26180433383e-06)
(0.0194346533014,7.34058028071e-06)
(0.0204921297733,8.60520642052e-06)
(0.0216071455525,1.00877007959e-05)
(0.0227828314622,1.18255974783e-05)
(0.0240224886796,1.38628968631e-05)
(0.0253295980055,1.62511796795e-05)
(0.0267078296373,1.90509129212e-05)
(0.028161053475,2.23329807614e-05)
(0.0296933499874,2.61804792112e-05)
(0.0313090216691,3.06908199604e-05)
(0.0330126051218,3.5978196665e-05)
(0.0348088837922,4.21764761233e-05)
(0.0367029014035,4.94425875411e-05)
(0.0386999761176,5.79604956946e-05)
(0.0408057154674,6.79458585854e-05)
(0.0430260321026,7.96514875102e-05)
(0.0453671603914,9.33737477851e-05)
(0.0478356739257,0.000109460062178)
(0.0504385039793,0.000128317707024)
(0.0531829589694,0.000150424123723)
(0.0560767449785,0.000176339006695)
(0.0591279873915,0.000206718473823)
(0.0623452537109,0.000242331678172)
(0.0657375776135,0.000284080281552)
(0.0693144843155,0.000333021282961)
(0.0730860173183,0.000390393779881)
(0.0770627666093,0.000457650339986)
(0.0812558983974,0.000536493777522)
(0.0856771864659,0.000628920265478)
(0.0903390452322,0.000737269875068)
(0.095254564606,0.000864285822099)
(0.100437546744,0.00101318392022)
(0.105902544803,0.0011877339995)
(0.111664903807,0.00139235535169)
(0.11774080373,0.00163222861869)
(0.124147304932,0.00191342695703)
(0.130902396056,0.00224306979914)
(0.138025044543,0.00262950310454)
(0.14553524989,0.00308251066437)
(0.153454099802,0.00361356180929)
(0.161803829408,0.00423610179211)
(0.170607883692,0.00496589219728)
(0.179890983325,0.0058214099956)
(0.189679194075,0.0068243153477)
(0.2,0.008)
};\addlegendentry{$\tau^3$ (guide)}
\nextgroupplot[title={(b) A critical proportional difference},xlabel={$\tau$},xmin=0,xmax=.75,ymin=0,
 legend pos=north east,xtick={0,.2,.6},extra x ticks={0.418966439535},
 extra x tick labels={$\tau_*$},extra x tick style={grid=major}]
\addplot[blue!75!black,thick] coordinates {
(0,0.0269253827022)
(0.0025,0.0268410277612)
(0.005,0.026761265354)
(0.0075,0.0266860631337)
(0.01,0.0266153839658)
(0.0125,0.0265491860354)
(0.015,0.0264874229571)
(0.0175,0.0264300438878)
(0.02,0.0263769936423)
(0.0225,0.0263282128102)
(0.025,0.0262836378761)
(0.0275,0.0262432013408)
(0.03,0.0262068318438)
(0.0325,0.0261744542883)
(0.035,0.0261459899656)
(0.0375,0.0261213566817)
(0.04,0.0261004688843)
(0.0425,0.0260832377891)
(0.045,0.0260695715079)
(0.0475,0.0260593751757)
(0.05,0.0260525510773)
(0.0525,0.0260489987743)
(0.055,0.0260486152313)
(0.0575,0.0260512949405)
(0.06,0.0260569300463)
(0.0625,0.0260654104683)
(0.065,0.026076624023)
(0.0675,0.0260904565444)
(0.07,0.0261067920021)
(0.0725,0.0261255126191)
(0.075,0.0261464989864)
(0.0775,0.0261696301764)
(0.08,0.0261947838543)
(0.0825,0.0262218363864)
(0.085,0.0262506629478)
(0.0875,0.0262811376262)
(0.09,0.0263131335238)
(0.0925,0.0263465228577)
(0.095,0.026381177056)
(0.0975,0.0264169668529)
(0.1,0.0264537623805)
(0.1025,0.026491433258)
(0.105,0.0265298486785)
(0.1075,0.0265688774927)
(0.11,0.0266083882903)
(0.1125,0.0266482494789)
(0.115,0.0266883293593)
(0.1175,0.0267284961992)
(0.12,0.0267686183037)
(0.1225,0.026808564083)
(0.125,0.0268482021179)
(0.1275,0.0268874012222)
(0.13,0.0269260305033)
(0.1325,0.0269639594191)
(0.135,0.0270010578335)
(0.1375,0.0270371960689)
(0.14,0.0270722449563)
(0.1425,0.0271060758831)
(0.145,0.0271385608387)
(0.1475,0.0271695724575)
(0.15,0.02719898406)
(0.1525,0.0272266696913)
(0.155,0.0272525041584)
(0.1575,0.0272763630639)
(0.16,0.0272981228396)
(0.1625,0.0273176607763)
(0.165,0.027334855053)
(0.1675,0.0273495847641)
(0.17,0.0273617299437)
(0.1725,0.0273711715899)
(0.175,0.0273777916862)
(0.1775,0.0273814732218)
(0.18,0.0273821002102)
(0.1825,0.0273795577062)
(0.185,0.0273737318223)
(0.1875,0.0273645097422)
(0.19,0.0273517797345)
(0.1925,0.0273354311644)
(0.195,0.0273153545038)
(0.1975,0.0272914413417)
(0.2,0.0272635843917)
(0.2025,0.0272316774996)
(0.205,0.0271956156498)
(0.2075,0.0271552949706)
(0.21,0.0271106127383)
(0.2125,0.0270614673814)
(0.215,0.0270077584828)
(0.2175,0.026949386782)
(0.22,0.0268862541763)
(0.2225,0.0268182637214)
(0.225,0.0267453196314)
(0.2275,0.0266673272778)
(0.23,0.0265841931884)
(0.2325,0.0264958250454)
(0.235,0.0264021316833)
(0.2375,0.0263030230855)
(0.24,0.0261984103815)
(0.2425,0.0260882058433)
(0.245,0.0259723228808)
(0.2475,0.0258506760378)
(0.25,0.025723180987)
(0.2525,0.0255897545252)
(0.255,0.0254503145676)
(0.2575,0.0253047801423)
(0.26,0.0251530713845)
(0.2625,0.0249951095305)
(0.265,0.0248308169112)
(0.2675,0.0246601169457)
(0.27,0.0244829341349)
(0.2725,0.0242991940544)
(0.275,0.0241088233481)
(0.2775,0.0239117497206)
(0.28,0.0237079019305)
(0.2825,0.0234972097832)
(0.285,0.0232796041236)
(0.2875,0.0230550168287)
(0.29,0.0228233808006)
(0.2925,0.0225846299585)
(0.295,0.0223386992318)
(0.2975,0.0220855245528)
(0.3,0.0218250428485)
(0.3025,0.0215571920341)
(0.305,0.0212819110048)
(0.3075,0.020999139629)
(0.31,0.0207088187405)
(0.3125,0.0204108901312)
(0.315,0.0201052965442)
(0.3175,0.0197919816658)
(0.32,0.0194708901189)
(0.3225,0.0191419674554)
(0.325,0.0188051601495)
(0.3275,0.0184604155899)
(0.33,0.0181076820737)
(0.3325,0.0177469087986)
(0.335,0.0173780458567)
(0.3375,0.017001044227)
(0.34,0.0166158557695)
(0.3425,0.0162224332176)
(0.345,0.0158207301723)
(0.3475,0.015410701095)
(0.35,0.0149923013016)
(0.3525,0.0145654869559)
(0.355,0.0141302150633)
(0.3575,0.0136864434647)
(0.36,0.0132341308301)
(0.3625,0.012773236653)
(0.365,0.0123037212442)
(0.3675,0.0118255457259)
(0.37,0.0113386720261)
(0.3725,0.0108430628726)
(0.375,0.0103386817877)
(0.3775,0.00982549308258)
(0.38,0.00930346185182)
(0.3825,0.00877255396805)
(0.385,0.00823273607673)
(0.3875,0.00768397559098)
(0.39,0.00712624068644)
(0.3925,0.00655950029634)
(0.395,0.00598372410656)
(0.3975,0.00539888255079)
(0.4,0.00480494680584)
(0.4025,0.00420188878698)
(0.405,0.00358968114338)
(0.4075,0.00296829725364)
(0.41,0.00233771122146)
(0.4125,0.00169789787132)
(0.415,0.00104883274429)
(0.4175,0.000390492093968)
(0.418966439535,0)
(0.42,0.000277147117556)
(0.4225,0.000954107223593)
(0.425,0.00164040985669)
(0.4275,0.00233607595232)
(0.43,0.00304112575254)
(0.4325,0.0037555788095)
(0.435,0.00447945398886)
(0.4375,0.00521276947316)
(0.44,0.005955542765)
(0.4425,0.0067077906902)
(0.445,0.0074695294008)
(0.4475,0.008240774378)
(0.45,0.00902154043497)
(0.4525,0.0098118417195)
(0.455,0.0106116917167)
(0.4575,0.0114211032513)
(0.46,0.0122400884903)
(0.4625,0.013068658945)
(0.465,0.0139068254729)
(0.4675,0.0147545982805)
(0.47,0.0156119869242)
(0.4725,0.0164790003128)
(0.475,0.0173556467088)
(0.4775,0.0182419337301)
(0.48,0.0191378683509)
(0.4825,0.0200434569037)
(0.485,0.0209587050796)
(0.4875,0.0218836179299)
(0.49,0.0228181998663)
(0.4925,0.0237624546622)
(0.495,0.0247163854527)
(0.4975,0.025679994735)
(0.5,0.026653284369)
(0.5025,0.0276362555766)
(0.505,0.0286289089423)
(0.5075,0.0296312444124)
(0.51,0.0306432612946)
(0.5125,0.0316649582574)
(0.515,0.0326963333292)
(0.5175,0.0337373838973)
(0.52,0.0347881067063)
(0.5225,0.0358484978573)
(0.525,0.0369185528055)
(0.5275,0.0379982663591)
(0.53,0.0390876326765)
(0.5325,0.0401866452644)
(0.535,0.0412952969753)
(0.5375,0.0424135800044)
(0.54,0.0435414858869)
(0.5425,0.0446790054948)
(0.545,0.0458261290331)
(0.5475,0.0469828460361)
(0.55,0.0481491453638)
(0.5525,0.0493250151968)
(0.555,0.0505104430325)
(0.5575,0.0517054156798)
(0.56,0.052909919254)
(0.5625,0.0541239391715)
(0.565,0.0553474601436)
(0.5675,0.056580466171)
(0.57,0.0578229405368)
(0.5725,0.0590748657999)
(0.575,0.0603362237882)
(0.5775,0.0616069955904)
(0.58,0.0628871615491)
(0.5825,0.0641767012516)
(0.585,0.0654755935218)
(0.5875,0.0667838164113)
(0.59,0.0681013471895)
(0.5925,0.0694281623339)
(0.595,0.0707642375201)
(0.5975,0.0721095476106)
(0.6,0.0734640666437)
(0.6025,0.074827767822)
(0.605,0.0762006234999)
(0.6075,0.077582605171)
(0.61,0.078973683455)
(0.6125,0.0803738280838)
(0.615,0.081783007887)
(0.6175,0.0832011907774)
(0.62,0.084628343735)
(0.6225,0.0860644327915)
(0.625,0.087509423013)
(0.6275,0.0889632784827)
(0.63,0.0904259622833)
(0.6325,0.0918974364778)
(0.635,0.0933776620902)
(0.6375,0.0948665990851)
(0.64,0.0963642063473)
(0.6425,0.0978704416595)
(0.645,0.0993852616801)
(0.6475,0.10090862192)
(0.65,0.102440476717)
(0.6525,0.103980779212)
(0.655,0.105529481326)
(0.6575,0.107086533724)
(0.66,0.108651885799)
(0.6625,0.110225485632)
(0.665,0.111807279971)
(0.6675,0.113397214194)
(0.67,0.114995232278)
(0.6725,0.116601276768)
(0.675,0.118215288742)
(0.6775,0.119837207771)
(0.68,0.12146697189)
(0.6825,0.12310451755)
(0.685,0.124749779589)
(0.6875,0.126402691182)
(0.69,0.128063183803)
(0.6925,0.129731187181)
(0.695,0.131406629256)
(0.6975,0.133089436128)
(0.7,0.134779532011)
(0.7025,0.136476839184)
(0.705,0.138181277938)
(0.7075,0.139892766522)
(0.71,0.141611221088)
(0.7125,0.143336555636)
(0.715,0.145068681951)
(0.7175,0.146807509545)
(0.72,0.148552945593)
(0.7225,0.150304894868)
(0.725,0.152063259675)
(0.7275,0.15382793978)
(0.73,0.15559883234)
(0.7325,0.157375831828)
(0.735,0.159158829961)
(0.7375,0.160947715614)
(0.74,0.162742374749)
(0.7425,0.164542690325)
(0.745,0.166348542214)
(0.7475,0.168159807116)
(0.75,0.169976358466)
};\addlegendentry{$R=5$}
\addplot[orange!85!black,thick,dashed] coordinates {
(0,0.0501769777645)
(0.0025,0.0501439869176)
(0.005,0.0501206990932)
(0.0075,0.0501069437998)
(0.01,0.0501025443992)
(0.0125,0.0501073186757)
(0.015,0.050121079387)
(0.0175,0.0501436347979)
(0.02,0.0501747891966)
(0.0225,0.0502143433934)
(0.025,0.0502620952017)
(0.0275,0.0503178399022)
(0.03,0.050381370689)
(0.0325,0.0504524790984)
(0.035,0.0505309554201)
(0.0375,0.0506165890913)
(0.04,0.050709169073)
(0.0425,0.0508084842097)
(0.045,0.0509143235711)
(0.0475,0.0510264767774)
(0.05,0.0511447343084)
(0.0525,0.0512688877946)
(0.055,0.0513987302938)
(0.0575,0.0515340565502)
(0.06,0.0516746632393)
(0.0625,0.0518203491963)
(0.065,0.0519709156306)
(0.0675,0.0521261663256)
(0.07,0.0522859078241)
(0.0725,0.0524499496006)
(0.075,0.0526181042205)
(0.0775,0.0527901874869)
(0.08,0.0529660185744)
(0.0825,0.0531454201527)
(0.085,0.0533282184982)
(0.0875,0.0535142435953)
(0.09,0.0537033292277)
(0.0925,0.0538953130605)
(0.095,0.0540900367128)
(0.0975,0.0542873458219)
(0.1,0.0544870901)
(0.1025,0.0546891233833)
(0.105,0.0548933036731)
(0.1075,0.0550994931719)
(0.11,0.0553075583126)
(0.1125,0.0555173697815)
(0.115,0.0557288025377)
(0.1175,0.0559417358259)
(0.12,0.0561560531859)
(0.1225,0.0563716424578)
(0.125,0.0565883957838)
(0.1275,0.0568062096057)
(0.13,0.057024984661)
(0.1325,0.0572446259748)
(0.135,0.0574650428502)
(0.1375,0.0576861488564)
(0.14,0.0579078618152)
(0.1425,0.0581301037851)
(0.145,0.0583528010453)
(0.1475,0.0585758840774)
(0.15,0.058799287547)
(0.1525,0.059022950284)
(0.155,0.0592468152628)
(0.1575,0.0594708295818)
(0.16,0.0596949444426)
(0.1625,0.0599191151293)
(0.165,0.0601433009877)
(0.1675,0.0603674654046)
(0.17,0.060591575787)
(0.1725,0.0608156035425)
(0.175,0.0610395240587)
(0.1775,0.0612633166842)
(0.18,0.0614869647096)
(0.1825,0.061710455349)
(0.185,0.061933779722)
(0.1875,0.0621569328363)
(0.19,0.0623799135713)
(0.1925,0.0626027246617)
(0.195,0.0628253726819)
(0.1975,0.063047868031)
(0.2,0.0632702249185)
(0.2025,0.0634924613504)
(0.205,0.0637145991156)
(0.2075,0.0639366637728)
(0.21,0.0641586846384)
(0.2125,0.0643806947738)
(0.215,0.0646027309735)
(0.2175,0.0648248337534)
(0.22,0.0650470473391)
(0.2225,0.0652694196541)
(0.225,0.0654920023083)
(0.2275,0.0657148505861)
(0.23,0.0659380234338)
(0.2325,0.066161583448)
(0.235,0.0663855968616)
(0.2375,0.0666101335309)
(0.24,0.066835266921)
(0.2425,0.0670610740903)
(0.245,0.067287635675)
(0.2475,0.0675150358708)
(0.25,0.0677433624153)
(0.2525,0.067972706567)
(0.255,0.0682031630843)
(0.2575,0.068434830202)
(0.26,0.0686678096059)
(0.2625,0.0689022064056)
(0.265,0.0691381291052)
(0.2675,0.0693756895716)
(0.27,0.0696150029999)
(0.2725,0.0698561878765)
(0.275,0.0700993659399)
(0.2775,0.0703446621373)
(0.28,0.0705922045792)
(0.2825,0.0708421244905)
(0.285,0.0710945561578)
(0.2875,0.0713496368734)
(0.29,0.071607506876)
(0.2925,0.0718683092872)
(0.295,0.0721321900442)
(0.2975,0.0723992978284)
(0.3,0.0726697839904)
(0.3025,0.0729438024703)
(0.305,0.0732215097136)
(0.3075,0.0735030645837)
(0.31,0.0737886282689)
(0.3125,0.0740783641857)
(0.315,0.0743724378774)
(0.3175,0.0746710169087)
(0.32,0.0749742707547)
(0.3225,0.0752823706873)
(0.325,0.0755954896554)
(0.3275,0.0759138021622)
(0.33,0.0762374841371)
(0.3325,0.0765667128047)
(0.335,0.0769016665486)
(0.3375,0.0772425247723)
(0.34,0.0775894677555)
(0.3425,0.0779426765075)
(0.345,0.0783023326167)
(0.3475,0.0786686180974)
(0.35,0.0790417152334)
(0.3525,0.0794218064186)
(0.355,0.079809073996)
(0.3575,0.0802037000931)
(0.36,0.0806058664572)
(0.3625,0.0810157542873)
(0.365,0.0814335440659)
(0.3675,0.0818594153892)
(0.37,0.0822935467974)
(0.3725,0.0827361156033)
(0.375,0.0831872977225)
(0.3775,0.0836472675026)
(0.38,0.0841161975545)
(0.3825,0.0845942585829)
(0.385,0.0850816192204)
(0.3875,0.0855784458614)
(0.39,0.086084902499)
(0.3925,0.0866011505648)
(0.395,0.0871273487699)
(0.3975,0.0876636529504)
(0.4,0.0882102159157)
(0.4025,0.0887671872999)
(0.405,0.089334713418)
(0.4075,0.0899129371257)
(0.41,0.0905019976834)
(0.4125,0.0911020306251)
(0.415,0.0917131676321)
(0.4175,0.0923355364114)
(0.418966439535,0.0927058790599)
(0.42,0.0929692605791)
(0.4225,0.0936144595492)
(0.425,0.094271248428)
(0.4275,0.0949397379131)
(0.43,0.0956200341986)
(0.4325,0.0963122388852)
(0.435,0.0970164488963)
(0.4375,0.097732756399)
(0.44,0.0984612487313)
(0.4425,0.0992020083337)
(0.445,0.099955112687)
(0.4475,0.100720634255)
(0.45,0.101498640432)
(0.4525,0.102289193494)
(0.455,0.103092350562)
(0.4575,0.103908163555)
(0.46,0.104736679165)
(0.4625,0.105577938823)
(0.465,0.106431978677)
(0.4675,0.10729882957)
(0.47,0.10817851702)
(0.4725,0.109071061211)
(0.475,0.10997647698)
(0.4775,0.110894773809)
(0.48,0.11182595582)
(0.4825,0.112770021777)
(0.485,0.11372696508)
(0.4875,0.114696773771)
(0.49,0.115679430538)
(0.4925,0.116674912722)
(0.495,0.117683192323)
(0.4975,0.118704236008)
(0.5,0.119738005123)
(0.5025,0.120784455703)
(0.505,0.121843538486)
(0.5075,0.12291519892)
(0.51,0.123999377182)
(0.5125,0.125096008186)
(0.515,0.126205021601)
(0.5175,0.127326341858)
(0.52,0.128459888171)
(0.5225,0.129605574546)
(0.525,0.130763309794)
(0.5275,0.131932997544)
(0.53,0.133114536258)
(0.5325,0.134307819241)
(0.535,0.135512734653)
(0.5375,0.136729165522)
(0.54,0.137956989756)
(0.5425,0.139196080151)
(0.545,0.140446304407)
(0.5475,0.141707525133)
(0.55,0.142979599863)
(0.5525,0.144262381063)
(0.555,0.145555716146)
(0.5575,0.146859447479)
(0.56,0.148173412396)
(0.5625,0.149497443213)
(0.565,0.150831367235)
(0.5675,0.152175006776)
(0.57,0.153528179171)
(0.5725,0.15489069679)
(0.575,0.156262367061)
(0.5775,0.157642992482)
(0.58,0.15903237065)
(0.5825,0.160430294279)
(0.585,0.16183655123)
(0.5875,0.163250924536)
(0.59,0.164673192435)
(0.5925,0.166103128408)
(0.595,0.167540501214)
(0.5975,0.168985074937)
(0.6,0.170436609026)
(0.6025,0.171894858356)
(0.605,0.173359573277)
(0.6075,0.174830499677)
(0.61,0.176307379055)
(0.6125,0.177789948585)
(0.615,0.179277941203)
(0.6175,0.18077108569)
(0.62,0.182269106764)
(0.6225,0.183771725181)
(0.625,0.18527865784)
(0.6275,0.186789617902)
(0.63,0.188304314909)
(0.6325,0.189822454919)
(0.635,0.19134374064)
(0.6375,0.192867871583)
(0.64,0.194394544218)
(0.6425,0.195923452139)
(0.645,0.197454286241)
(0.6475,0.198986734901)
(0.65,0.200520484175)
(0.6525,0.202055218002)
(0.655,0.203590618412)
(0.6575,0.205126365751)
(0.66,0.20666213891)
(0.6625,0.208197615567)
(0.665,0.209732472433)
(0.6675,0.21126638551)
(0.67,0.212799030359)
(0.6725,0.214330082369)
(0.675,0.215859217039)
(0.6775,0.217386110271)
(0.68,0.218910438656)
(0.6825,0.22043187978)
(0.685,0.221950112531)
(0.6875,0.223464817404)
(0.69,0.224975676821)
(0.6925,0.226482375444)
(0.695,0.2279846005)
(0.6975,0.229482042099)
(0.7,0.230974393559)
(0.7025,0.232461351724)
(0.705,0.233942617289)
(0.7075,0.235417895119)
(0.71,0.23688689456)
(0.7125,0.238349329754)
(0.715,0.239804919943)
(0.7175,0.24125338977)
(0.72,0.242694469572)
(0.7225,0.244127895661)
(0.725,0.245553410601)
(0.7275,0.246970763474)
(0.73,0.248379710131)
(0.7325,0.249780013432)
(0.735,0.25117144348)
(0.7375,0.252553777828)
(0.74,0.253926801687)
(0.7425,0.255290308106)
(0.745,0.256644098142)
(0.7475,0.257987981014)
(0.75,0.259321774242)
};\addlegendentry{$R=6$}
\addplot[only marks,mark=*,mark size=2pt,blue!75!black] coordinates {(0.418966439535,0)};
\end{groupplot}
\end{tikzpicture}
\caption{Moment conditioning changes with the normalized covariance
configuration. In both panels $w=2/5$, $a_1=0$, $a_2=(1,0)$,
and $B_1=0$. In (a), $B_2$ has zero diagonal and off-diagonal
entries $\tau$. The log--log plot compares the fourth-order
singular value with a cubic guide; Proposition~\ref{prop:cubicconditioning}
proves its exact order $|\tau|^3$. In (b),
$B_2=\operatorname{diag}(\tau,0)$, and
$\tau_*=\{(3+2\sqrt6)/45\}^{1/2}$. The fifth-order smallest singular value
vanishes at $\tau_*$, whereas the sixth-order Jacobian has full rank.
The curves numerically evaluate the moment Jacobians in the coordinates
of \eqref{eq:bivariatecoordinates}. Singular values depend on this
coordinate convention. The ranks and the cubic conditioning law
are established by the exact calculations in the proofs.}\label{fig:jacobiangeometry}
\end{figure}
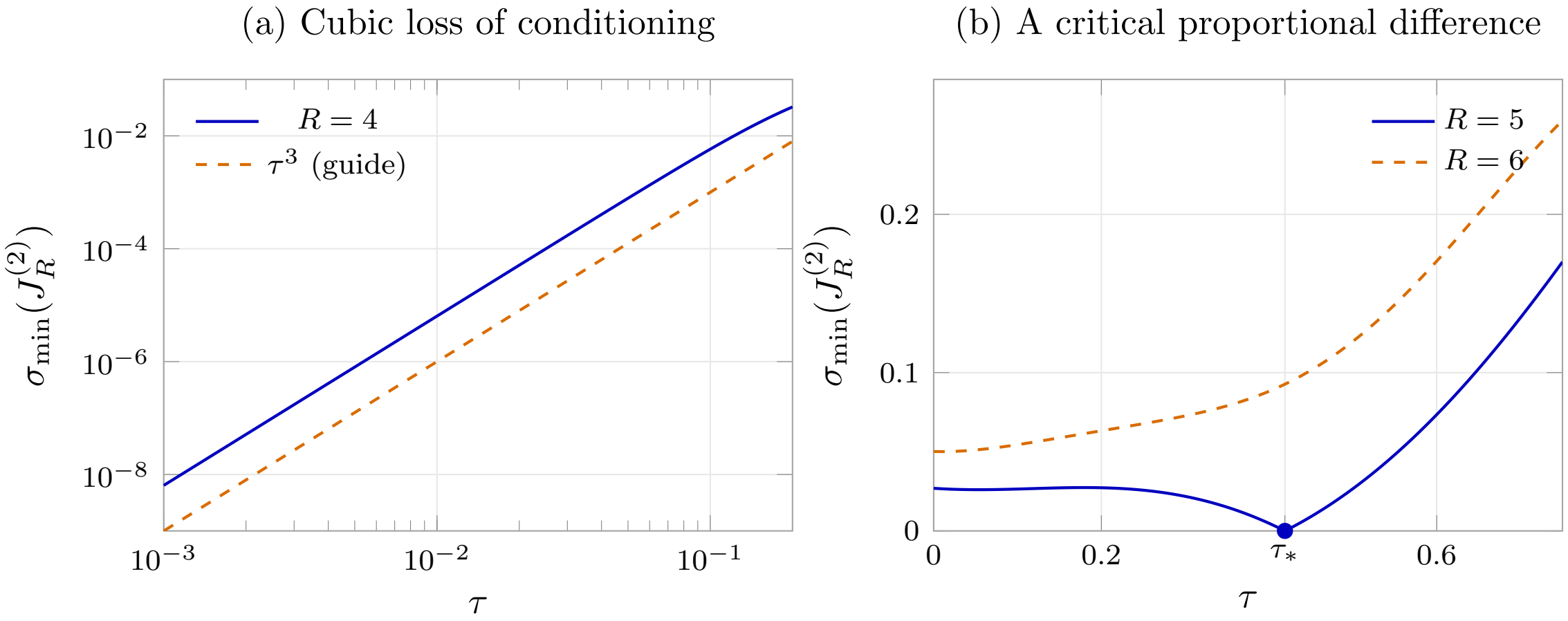

\subsubsection{Proof of Proposition~\ref{prop:cubicconditioning}}
\begin{proofbody}
\emph{The fourth-order differential.}
In dimension two put $s=z_1$, $y=z_2$ and $E=\exp(s+\tau sy)$.
In \eqref{eq:twogeometrytangent} write
\[
 L=\alpha s+\beta y,\qquad
 Q=q_{20}s^2+q_{11}sy+q_{02}y^2.
\]
Passing to these coefficients multiplies the mean and covariance
velocities by the reference weights, with an additional factor
$1/2$ on diagonal covariance entries. Passing to raw moments
multiplies rows by multi-index factorials. These changes and
their inverses are uniformly bounded since $w,1-w\ge w_*$.

Eliminate $L_1,Q_1$ using the rows of degrees one and two as in
\eqref{eq:twogeometryeliminate}. The coefficients of $s^3,s^2y,sy^2$ are
\[
 q_{20}+\frac\alpha2-\frac u6,\qquad
 q_{11}+\frac\beta2+\tau\alpha-u\tau,\qquad
 q_{02}+\tau\beta.
\]
These rows eliminate $q_{20},q_{11},q_{02}$ with unit pivots.
The remaining fourth-order coefficients are
\begin{equation}\label{eq:cubicreducedrows}
 \begin{array}{c|cccc}
  \text{monomial}&s^4&s^3y&s^2y^2&sy^3\\ \hline
  \text{coefficient}&(u-2\alpha)/24&(2u\tau-\beta)/12&
            \tau^2(u/2-\alpha)&-\tau^2\beta .
 \end{array}
\end{equation}
Selecting $s^4,s^3y,sy^3$ gives the minor on $(u,\alpha,\beta)$
\begin{equation}\label{eq:cubicminor}
 \begin{pmatrix}
  1/24&-1/12&0\\
  \tau/6&0&-1/12\\
  0&0&-\tau^2
 \end{pmatrix},
 \qquad \det=-\frac{\tau^3}{72}.
\end{equation}
The eight preceding pivots are one. Restoring the row factorials
and tangent coordinates gives a raw-moment minor of magnitude
$82944\,w^5(1-w)^5|\tau|^3/(16\cdot72)
=72w^5(1-w)^5|\tau|^3$.
All entries are bounded, so the product of singular values gives
$\sigma_{\min}(J_4^{(2)}(\theta_\tau))\ge c|\tau|^3$.

For the reverse bound and the density comparison below, take $u=1$ and
\begin{align*}
 L_1&=s/2-2\tau y,&
 Q_1&=s^2/12-\tau sy/2+2\tau^2y^2,\\
 L&=s/2+2\tau y,&
 Q&=-s^2/12-\tau sy/2-2\tau^2y^2.
\end{align*}
The terms through degree three vanish. Equation~\eqref{eq:cubicreducedrows}
leaves only $-2\tau^3sy^3$ at degree four. The corresponding
tangent $v_\tau$ in the original coordinates has norm comparable
to one and its only possibly nonzero raw moment through degree
four is $-12\tau^3$ at index $(1,3)$.

For $p>2$, collect coefficients of monomials in $z_3,\ldots,z_p$.
The constant block is the bivariate differential. Each linear
monomial gives the six columns $1,E,s,sE,y,yE$, truncated at
degree three. At $\tau=0$, the first four have derivative matrix
\[
 \begin{pmatrix}
 1&1&0&0\\0&1&1&1\\0&1&0&2\\0&1&0&3
 \end{pmatrix},\qquad \det=-1.
\]
The rows $y,sy$ separate the last two columns. For each quadratic
monomial the constant and $s$ rows separate $1,E$. The blocks
use disjoint coordinates and rows. By continuity all additional
blocks retain full column rank with a uniform singular value bound
for small $|\tau|$. Extending $v_\tau$ by zero therefore proves
the fourth-order comparison in \eqref{eq:cubicconditioning}
for every fixed $p$.

\emph{Uniform neighborhoods.}
At $\tau=0$, Theorem~\ref{thm:bivariateorders} gives full rank at
order five. Compactness of the weight interval and continuity give
the uniform fifth-order bound in \eqref{eq:cubicconditioning}.
The moment maps have bounded Hessians on a fixed neighborhood.
By Lemma~\ref{lem:compactinverse}, the fourth-order inverse has
constant $C|\tau|^{-3}$ on a ball of radius $c_0|\tau|^3$ for
$\tau\ne0$, and the fifth-order inverse has constant $C$ on a
fixed ball. The unit mean gap and weight floor allow both balls
to lie in a single matching chart with weights at least $w_*/2$.
Lemma~\ref{lem:generaltransfer} gives the respective density
coefficients $c|\tau|^3\Delta^4$ and $c\Delta^5$ for all admissible
scales. Their maximum bounds half their sum, proving
\eqref{eq:cubicdensityinverse} and the lower bound in
\eqref{eq:cubicinfinitesimal}, including the fifth-order case
at $\tau=0$.

\emph{Attainment along a line.}
Set $\theta(\eta)=\theta_\tau+\eta v_\tau$ in the independent
chart. Boundedness of $v_\tau$, the mean gap and the weight
margin give a common interval about zero on which the labels
remain matched. For compact interior centers, the mean and
covariance offsets are uniformly $O(\Delta)$ and $O(\Delta^2)$,
so the line is admissible for sufficiently small $\Delta$.

Put $g=\ph_p(\cdot;m,\Sigma_c)$ and $r=\ph_p(\cdot;m,3\Sigma_c/4)$.
Differentiate \eqref{eq:mdheatexpansion} through order five along
the line. The envelopes in Lemma~\ref{lem:mdanalytic} justify
norm differentiation, and its difference bound controls the
derivative of the remainder. The moment calculation above gives
\begin{equation}\label{eq:cubicdensityderivative}
 \left.\frac{\partial}{\partial\eta}p_{\theta(\eta),\Delta}
                  \right|_{\eta=0}
 =-2\tau^3\Delta^4\partial_{m_1}\partial_{m_2}^3g
   +\Delta^5\sum_{|\alpha|=5}
       \frac{D\Mom_\alpha(\theta_\tau)v_\tau}{\alpha!}
                            \partial_m^\alpha g
   +\mathcal R,
\end{equation}
where $\|\mathcal R\|_2+\|\mathcal R\|_{L^2(r^{-1}dx)}
\le C\Delta^6$. Every fifth-degree coefficient is uniformly
bounded on the compact shape box, so both derivative norms are at
most $C\Delta^4(|\tau|^3+\Delta)$. Since
$p_{\theta_\tau,\Delta}\ge c r$, \eqref{eq:Hellweighted}
gives the same upper bound for the limiting Hellinger quotient
as for the $L^2$ quotient. Finally,
$e(\theta(\eta),\theta_\tau)\asymp|\eta|$ because the weight
velocity is one. Taking this line in the liminf proves
\eqref{eq:cubicinfinitesimal}.
\end{proofbody}

\subsubsection{Finite neighborhoods and Fisher information}
The two inverse bounds also determine a comparison neighborhood
across the transition. Their infinitesimal form determines the least
information eigenvalue. Keep the physical center and $\Delta$
fixed and use the independent normalized coordinates of
Proposition~\ref{prop:cubicconditioning}. Their Fisher information is
\begin{equation}\label{eq:cubicfisherdefinition}
 \mathcal I_\Delta(\theta)
 =\int\frac{\nabla_\theta p_{\theta,\Delta}(x)
                  \nabla_\theta p_{\theta,\Delta}(x)^{\mathsf T}}
                 {p_{\theta,\Delta}(x)}\,dx.
\end{equation}

\begin{corollary}[Density and information across the conditioning transition]
Fix $p\ge2$, $0<w_*<1/2$,\label{cor:cubicfisher} and a compact class of interior
physical centers. For the family $\theta_\tau$ in
\eqref{eq:transversefamily}, there are
$\tau_0,\Delta_0,r_0,c,C>0$, uniform over
$w\in[w_*,1-w_*]$ and these centers, with the following
properties for $|\tau|\le\tau_0$ and $0<\Delta\le\Delta_0$.
\begin{enumerate}[label=(\roman*)]
\item \emph{Density comparison on a neighborhood.} Set
\begin{equation}\label{eq:cubictransitionradius}
 r_{\tau,\Delta}=r_0
 \begin{cases}
 |\tau|^3,&\Delta<|\tau|^3,\\
 1,&\Delta\ge|\tau|^3.
 \end{cases}
\end{equation}
Any two admissible shapes in the Euclidean ball of radius
$r_{\tau,\Delta}$ about $\theta_\tau$, in the independent
normalized chart, satisfy
\begin{equation}\label{eq:cubictransitioninverse}
 d(p_{\theta,\Delta},p_{\widetilde\theta,\Delta})
 \ge c\Delta^4\big(|\tau|^3+\Delta\big)
                         e(\theta,\widetilde\theta).
\end{equation}
Here $d$ is either density distance. In particular, the radius is
fixed throughout $|\tau|^3\le\Delta$, including $\tau=0$.
The displayed radii are sufficient; their optimality is not asserted.

\item \emph{Information in the full normalized chart.}
The matrix in \eqref{eq:cubicfisherdefinition} is finite and
\begin{equation}\label{eq:cubicfisherorder}
 c\Delta^8\big(|\tau|^3+\Delta\big)^2
 \le\lambda_{\min}\{\mathcal I_\Delta(\theta_\tau)\}
 \le C\Delta^8\big(|\tau|^3+\Delta\big)^2.
\end{equation}
All covariance directions are included in this matrix.

\item \emph{Sharp infinitesimal coefficients for matched coordinates.}
Use the common nearby matching and the losses in
\eqref{eq:coordinatelosses}. Write $L^{(0)}=L_w$,
$L^{(1)}=L_\mu$, and $L^{(2)}=L_\Sigma$. These losses refer
to the physical mixtures at scale $\Delta$. For $j=0,1,2$,
\begin{equation}\label{eq:cubiccoordinateconditioning}
 \liminf_{\substack{\theta\to\theta_\tau\text{ admissible}\\
                    L^{(j)}(\theta,\theta_\tau)>0}}
 \frac{d(p_{\theta,\Delta},p_{\theta_\tau,\Delta})}
      {L^{(j)}(\theta,\theta_\tau)}
 \asymp\Delta^{4-j}(|\tau|^3+\Delta).
\end{equation}
The comparison is uniform over the same weights, centers, and
scales, for either density distance.
\end{enumerate}
\end{corollary}

When $|\tau|^3\le\Delta$, part~(i) gives a fixed neighborhood
because the fifth-order term controls the sum of the two terms.
Part~(ii) measures sensitivity to changes in the normalized shape
at a given physical scale. The least information eigenvalue has
order $\Delta^8|\tau|^6$ for $|\tau|^3\ge\Delta$ and $\Delta^{10}$
for $|\tau|^3\le\Delta$. Part~(iii) verifies the sharpness of the
infinitesimal comparison for each matched coordinate separately.
The finite-sample lower bounds in Section~\ref{sec:statistics}
require pairs of alternatives at a positive testing distance.

\subsubsection{Proof of Corollary~\ref{cor:cubicfisher}}
\begin{proofbody}
\emph{Part (i).}
Choose $r_0$ small enough for both balls in
Proposition~\ref{prop:cubicconditioning} to lie in a common
matching chart. When $\Delta<|\tau|^3$, use the fourth-order
bound on the ball of radius $r_0|\tau|^3$. When
$\Delta\ge|\tau|^3$, use the fifth-order bound on the fixed
ball of radius $r_0$. In either case the larger of
$|\tau|^3\Delta^4$ and $\Delta^5$ controls their sum up to a
factor of two. This proves \eqref{eq:cubictransitioninverse}.

\emph{Part (ii).}
For $r=\ph_p(\cdot;m,3\Sigma_c/4)$,
Lemma~\ref{lem:mdanalytic} gives $p_{\theta_\tau,\Delta}\ge c r$
and differentiability in $L^2(r^{-1}dx)$ along every tangent $v$.
Thus the derivative also exists in
$L^2(p_{\theta_\tau,\Delta}^{-1}dx)$. Cauchy--Schwarz gives
finiteness of the information entries, and
Lemma~\ref{lem:weightedhellingerexpansion} gives
\begin{equation}\label{eq:cubicfishertangent}
 \lim_{\eta\downarrow0}
 \frac{h^2(p_{\theta_\tau+\eta v,\Delta},
                     p_{\theta_\tau,\Delta})}{\eta^2}
 =\frac18\int
       \frac{\{D_\theta p_{\theta_\tau,\Delta}[v]\}^2}
            {p_{\theta_\tau,\Delta}}\,dx
 =\frac18v^{\mathsf T}\mathcal I_\Delta(\theta_\tau)v.
\end{equation}
For fixed $\tau,\Delta$, the radius in part~(i) is positive.
Apply that bound along the line and use
$e(\theta_\tau+\eta v,\theta_\tau)\asymp|\eta|\|v\|_2$.
Every unit vector has Rayleigh quotient at least
$c\Delta^8(|\tau|^3+\Delta)^2$. The weighted derivative bound
in \eqref{eq:cubicdensityderivative} gives the reverse inequality
for $v_\tau/\|v_\tau\|_2$, proving \eqref{eq:cubicfisherorder}.

\emph{Part (iii).}
Since $e(\theta,\theta_\tau)\ge\Delta^{-j}L^{(j)}$ under the
common matching, part~(i) gives all three lower bounds.
For the upper bounds use the same line $\theta(\eta)$ as in
Proposition~\ref{prop:cubicconditioning}. Its weight velocity
is one, and the coefficients of $s$ and $s^2$ in $L_1,Q_1,L,Q$
give
\[
 ((\dot a_1)_1,(\dot a_2)_1)
   =\left(\frac1{2w},\frac1{2(1-w)}\right),\qquad
 ((\dot B_1)_{11},(\dot B_2)_{11})
   =\left(\frac1{6w},-\frac1{6(1-w)}\right).
\]
Consequently $L^{(j)}(\theta(\eta),\theta_\tau)\ge
c\Delta^j|\eta|$ for each $j$. Dividing the directional
density bound from \eqref{eq:cubicdensityderivative} by these
losses proves \eqref{eq:cubiccoordinateconditioning} for both
distances. All constants are uniform over the stated classes.
\end{proofbody}

\section{Proofs for shared covariance in the over-specified setting}\label{sec:sharedoverfitproofs}

For a prescribed allocation, we first separate the contributions
of the clusters and then those of the true means in each cluster.
For an arbitrary fit we apply this argument to the entire true
support as one cluster. The moment comparison in
Lemma~\ref{lem:sharedpowered} and the quadrature rule in
Lemma~\ref{lem:smoothedquadrature} apply in both regimes.

\subsection{Multi-cluster regime}\label{app:allocation}

\subsubsection{Preliminary results}

We first show how to recover the moments of a group of nearby
components without dividing by gaps inside that group. The proof
uses the polynomial comparison of \citet{wu2020} and Hermite
interpolation as in Appendix~\ref{app:interpolation}. A smooth
cutoff selects the group. Its derivatives account for the
dependence on the distance to other groups.

Recall from Lemma~\ref{lem:heatoperator} that on the line $\T_t P(x)=\E P(x+\sqrt t Z)$ for $t\ge0$
and $Z\sim N(0,1)$. On polynomials this operator has the finite
expansion $\T_t P=\sum_{a\ge0}(t/2)^a P^{(2a)}/a!$, which
also defines it for negative $t$. On any fixed polynomial space the
operator and its inverse $\T_{-t}$ are uniformly bounded
for bounded $t$.

\begin{lemma}[Polynomial tests on one group]\label{lem:sharedlocaltests}
Let $A,B$ be probability measures on a bounded interval, each with
at most $N$ atoms. Suppose the observation laws with mixing measures
$A,B$ and variances $v,v+t$, respectively, have raw moments through
degree $2N$ differing by at most $\beta$, where $v,t\ge0$ are
bounded. Partition each list into corresponding groups, allowing empty groups. Let $A_j,B_j$
be the restrictions to one group, with their original masses.
Suppose the union of their supports is at distance at least
$\gamma h$ from every other group, where $0<h\le1$ and $\gamma>0$
is fixed. For a polynomial $P$ of degree at most $2N$, put
\[
 \Lambda_j(P)=\int P\,\dd A_j-\int\T_t P\,\dd B_j .
\]
If $h=1$, then $|\Lambda_j(P)|\le C\beta$ for all polynomials with
coefficients bounded by one. If the group lies within $C_0 h$ of $x_j$,
then, for $0\le a\le 2N$,
\begin{equation}\label{eq:sharedlocaltest}
 |\Lambda_j((x-x_j)^a)|\le C\beta h^{a-2N}.
\end{equation}
The constants depend only on $N$, the parameter bounds, $\gamma$ and,
for the second claim, $C_0$. The separation requirement is vacuous
for a single group.
\end{lemma}

\begin{proof}
Set $H=B*N(0,t)$. Applying $\T_{-v}$ to polynomials shows
that the moments of $A-H$ through degree $2N$ are bounded by $C\beta$.
Let $Q$ be a monic polynomial of degree $N$ whose roots are the
atoms of $A$, repeating roots as needed. Its coefficients are bounded.
Since $Q$ vanishes on $A$, Lemma~\ref{lem:Hermitenorm} gives
\begin{equation}\label{eq:sharedlocalwitness}
 N!t^N\le\int Q^2\,\dd H\le C\beta .
\end{equation}
The first inequality follows by conditioning on the mean in $B$
and retaining the degree-$N$ Hermite coefficient of the polynomial
$Q(x+\sqrt t Z)$ in $Z$.

For a smooth bounded test function $f$, put
$\|f\|_{C^{2N}}=\max_{0\le j\le2N}\|f^{(j)}\|_\infty$
and assume this norm is finite.
Interpolate $f$ at the roots of $Q^2$, with multiplicities, by a
polynomial $P_f$ of degree at most $2N-1$. The divided difference
formula and the interpolation remainder in Lemma~\ref{lem:Hermiteinterp} give
\[
 \|P_f\|_{\rm coef}\le C\|f\|_{C^{2N}},\qquad
 |f(x)-P_f(x)|\le\frac{\|f^{(2N)}\|_\infty}{(2N)!}Q(x)^2 ,
\]
where the first norm is the sum of absolute coefficients.
The coefficient bound follows by expanding the Newton form on
bounded nodes. Integrate against $A-H$ and use \eqref{eq:sharedlocalwitness}.
Taylor expansion of $f(x+\sqrt t Z)$ through degree $2N-1$ has
expected remainder bounded by $C t^N\|f^{(2N)}\|_\infty$. Therefore
\begin{equation}\label{eq:sharedsmoothcomparison}
 \left|\int f\,\dd A-
    \sum_{a=0}^{N-1}\frac{(t/2)^a}{a!}\int f^{(2a)}\,\dd B\right|
 \le C\beta\|f\|_{C^{2N}} .
\end{equation}

Take a smooth cutoff equal to one near the supports of $A_j,B_j$
and zero near all other atoms. Convolving the indicator of the
$\gamma h/3$ neighborhood of the chosen group with a smooth
probability kernel supported on $[-\gamma h/6,\gamma h/6]$ gives
such a cutoff, with derivatives of order $i$ bounded by $C_i h^{-i}$.
If there is only one group, take $\gamma=1$.
Multiply the cutoff by $P$ when $h=1$, or by $(x-x_j)^a$ in the
second case. Its $C^{2N}$ norm is at most $C$ or $Ch^{a-2N}$,
respectively. The derivatives at the atoms agree with those of the
polynomial in the chosen group and vanish elsewhere. The omitted
term of order $2N$ in the polynomial heat transform is bounded by
\eqref{eq:sharedlocalwitness}. Substituting in \eqref{eq:sharedsmoothcomparison} proves the claims.
\end{proof}

\paragraph*{Separating the clusters.}
We begin the proofs of Theorem~\ref{thm:sharedclusterbudget} and
Proposition~\ref{prop:sharedallocation} with the same reduction.
In either case cluster $\ell$ has $s_\ell$ true atoms and
$K_\ell\ge s_\ell$ fitted slots. Use the cluster masses
$\omega_\ell,\widetilde\omega_\ell$ and conditional laws $G_\ell,\widetilde G_\ell$
defined before Theorem~\ref{thm:sharedclusterbudget}.
Suppose the raw observation moments through degree $2K$ differ
by at most $\beta$. It suffices to prove the bounds for any
such tolerance. We may assume $\beta$ is below a fixed positive
constant. For larger errors the unconditional bounds follow from
compactness since $\Delta_\ell\le1$ and $K_\ell\ge r_-$ in
Proposition~\ref{prop:sharedallocation}. Lemma~\ref{lem:rawLtwo} gives
the two density versions, after adjusting the constants and the
thresholds.

Lemma~\ref{lem:goodprojection} supplies a constant $\lambda>0$
depending only on $p$ and the counts. For each pair of mixtures,
it gives a unit vector $u$ such that
\[
 |u^\mathsf T z|\ge\lambda\|z\|_2,\qquad
 |u^\mathsf T(\widetilde\Sigma-\Sigma)u|\ge\lambda\|\Sigma-\widetilde\Sigma\|_F .
\]
Here $z$ ranges over all differences of the true and fitted
locations in their combined list, the differences between the two
conditional cluster means, and the vectors $\bar\mu_j-\mu_j$
when individual groups are prescribed. Include each conditional
difference only when it is defined. By the multinomial formula
the projected observation moments differ by at most $C\beta$.
Lemma~\ref{lem:projectiontransport} lifts any coupling of the
projected means to the original supports, increasing distances
by at most a factor $\lambda^{-1}$.

For $L\ge2$ the combined projected supports of different clusters
are separated by at least $\lambda D_0/2$. This follows from
Definition~\ref{def:multicluster} and the fitted neighborhoods,
taking $\eta\le D_0/4$ in Proposition~\ref{prop:sharedallocation}.
For $L=1$ no separation is needed. Apply
Lemma~\ref{lem:sharedlocaltests} with $N=K$ and $h=1$.
Order the two projected mean laws by increasing component
variance and write $t=|u^\mathsf T(\widetilde\Sigma-\Sigma)u|$ for the
difference. Take $A_\ell,B_\ell$ to be their restrictions to the
cluster in this order and $\omega_A,\omega_B$ their respective
masses. Testing the constant polynomial yields
\[
 |\omega_\ell-\widetilde\omega_\ell|\le C\beta .
\]
For sufficiently small $\beta$ we have
$\widetilde\omega_\ell\ge\omega_\ell/2\ge w_*/2$. For each monomial $P$
of degree at most $2K_\ell$,
\[
 \left|\frac{\int P\,\dd A_\ell}{\omega_A}
       -\frac{\int\T_t P\,\dd B_\ell}{\omega_B}\right|
 \le \frac{|\Lambda_\ell(P)|}{\omega_A}
    +\frac{|\omega_A-\omega_B|}{\omega_A\omega_B}
        \left|\int\T_tP\,\dd B_\ell\right|\le C\beta .
\]
The first moment gives the conditional mean bound in
\eqref{eq:sharedclusterconditional} by the choice of $u$.
Restoring the smaller projected variance by the triangular heat
transform shows that the two conditional observation laws have
moment differences at most $C\beta$ through degree $2K_\ell$.
Apply Lemma~\ref{lem:sharedpowered} on the line and lift the
coupling to obtain
\begin{equation}\label{eq:sharedclusterpower}
 W_{2K_\ell}(G_\ell,\widetilde G_\ell)^{2K_\ell}
       +\|\Sigma-\widetilde\Sigma\|_F^{K_\ell}\le C\beta .
\end{equation}
Weight the conditional coupling by
$\min\{\omega_\ell,\widetilde\omega_\ell\}$ in each cluster. The remaining
mass is $\tfrac12\sum_\ell|\omega_\ell-\widetilde\omega_\ell|\le C\beta$.
Its transport cost at any fixed positive power is $O(\beta)$ by
boundedness of the means.
\paragraph*{Resolving individual true means.}
We next give a common argument for the two allocations. Throughout,
$\beta$ is a tolerance for moment discrepancies, and $t$ is the
absolute difference of the two projected component variances. The following
lemma also applies to a single conditional comparison, with its own
moment tolerance.

\begin{lemma}[Recovery near separated true means]\label{lem:conditionalgroups}
On the line let $P=\sum_{j=1}^s p_j\delta_{x_j}$ and $Q$ be
probability laws with bounded supports. Suppose $p_j\ge w_*$,
$|x_i-x_j|\ge\lambda\delta$ for $i\ne j$, $0<\delta\le1$,
and $Q$ has $n\ge s$ slots. Suppose the corresponding Gaussian
observation laws have bounded component variances differing by $t$ in
absolute value, and moment discrepancies at most $\beta$ through
degree $2n$. There are disjoint intervals $U_j$ centered at $x_j$
with radii in $[\lambda\delta/8,\lambda\delta/4]$ for which the
following assertions hold.

Let $A_j,B_j$ be the restrictions of $P,Q$ to $U_j$, in order
of increasing component variance. With
$\Lambda_j(f)=\int f\,\dd A_j-\int\T_t f\,\dd B_j$,
\begin{equation}\label{eq:sharedallocationlocalmom}
 |\Lambda_j((x-x_j)^a)|\lesssim\beta\delta^{a-2n},
 \qquad 0\le a\le2n .
\end{equation}
For $1\le h\le n$,
\begin{equation}\label{eq:conditionalspread}
 \sum_j\int_{U_j}|y-x_j|^{2h}\dd Q(y)+W_{2h}(P,Q)^{2h}
 \lesssim \beta\delta^{2h-2n}+t^h .
\end{equation}
If some $U_j$ contains at most $h$ fitted slots, then
\begin{equation}\label{eq:conditionalwitness}
 t^h\lesssim \beta\delta^{2h-2n}.
\end{equation}
If every $U_j$ contains at most one fitted slot or if $n=s$,
then $W_1(P,Q)\lesssim\beta\delta^{1-2n}$.
All constants are uniform for fixed $\lambda>0$, counts and
parameter bounds.
\end{lemma}

\begin{proof}
For each $j$ divide the range of possible radii into $n+1$
equal intervals. At least one open interval contains no
distance from $x_j$ to a fitted slot. Take its midpoint as the
radius. Each group is then separated from the other nodes by
a fixed multiple of $\delta$. The remaining fitted slots form
a residual group, which may have positive mass.
Lemma~\ref{lem:sharedlocaltests} with $N=n$ at scale $\delta$
gives \eqref{eq:sharedallocationlocalmom}. Its constant term
shows that $Q(U_j)\ge p_j/2$ for every $j$ if
$\beta\le c\delta^{2n}$ with $c$ sufficiently small.
Lemma~\ref{lem:sharedpowered} gives a coupling $(X,Y)$ of $P,Q$
satisfying
\begin{equation}\label{eq:conditionalbase}
 \E|X-Y|^{2n}+t^n\lesssim\beta .
\end{equation}

Take $a=2h$ in \eqref{eq:sharedallocationlocalmom}. If the true
law is smoothed, its contribution is $p_jt^h\E Z^{2h}$ for
$Z\sim N(0,1)$. If the fitted law is smoothed, its even moment
dominates the unsmoothed one. In either case
\begin{equation}\label{eq:individualspread}
 \int_{U_j}|y-x_j|^{2h}\dd Q(y)
 \lesssim\beta\delta^{2h-2n}+p_jt^h .
\end{equation}
This bounds the cost of pairs with $X=x_j$ and $Y\in U_j$.
Every other pair travels at least $\lambda\delta/8$, so that
$|X-Y|^{2h}\lesssim\delta^{2h-2n}|X-Y|^{2n}$.
Use \eqref{eq:conditionalbase} and sum over $j$ to obtain
\eqref{eq:conditionalspread}.

For \eqref{eq:conditionalwitness}, choose a group with at most
$h$ slots. If the fitted variance is smaller, take a monic
polynomial $R$ of degree $h$ with roots at those slots and
any remaining roots at $x_j$. The fitted integral of $R^2$
vanishes. Its coefficient at $(x-x_j)^a$ is bounded in
modulus by $C\delta^{2h-a}$. By Lemma~\ref{lem:Hermitenorm}
and \eqref{eq:sharedallocationlocalmom},
\[
 p_jh!t^h\le p_j\E R(x_j+\sqrt t Z)^2
       \lesssim\beta\delta^{2h-2n}.
\]
If the fitted variance is larger and $\beta\le c\delta^{2n}$,
the smoothed fitted moment of order $2h$ about $x_j$ is at
least $(p_j/2)t^h\E Z^{2h}$, whereas the true centered moment
vanishes. For $\beta>c\delta^{2n}$, \eqref{eq:conditionalbase}
gives $t^h\lesssim\beta^{h/n}\lesssim\beta\delta^{2h-2n}$.

Finally, if $n=s$ and $\beta\le c\delta^{2n}$, occupancy forces
exactly one fitted slot per interval. Whenever each interval has
at most one slot, the absolute first centered moment bounds the
cost of the pairs within it. Use \eqref{eq:sharedallocationlocalmom}
with $a=1$ and \eqref{eq:conditionalbase} for the remaining
pairs. For $\beta>c\delta^{2n}$ the same bound follows from
$W_1(P,Q)\lesssim\beta^{1/(2n)}\lesssim\beta\delta^{1-2n}$.
\end{proof}

\begin{lemma}[A separated reference law]\label{lem:clusterknownmom}
Let $P'$ have $s\ge2$ atoms in $[-A,A]$ with gaps at least
$\lambda$ and weights at least $w_*$. Let $Q'$ be a probability
law with finite moments through the degree under consideration.
\begin{enumerate}[label=(\roman*)]
\item If moments through $2s$ differ by at most $z\le1$, then
$W_1(P',Q')\lesssim\sqrt z$.
\item If $Q'$ has at most $s$ atoms and moments through $2s-1$
differ by at most a sufficiently small $z$, then
$W_1(P',Q')\lesssim z$.
\end{enumerate}
The constants do not depend on the extent of the fitted support.
\end{lemma}

\begin{proof}
Write $a_i$ for the true nodes and $R(x)=\prod_i(x-a_i)$.
In (i), $\int R^2\dd Q'\lesssim z$. For a nearest true node
$\pi(x)$, the remaining factors have modulus at least
$\lambda/2$, so $|x-\pi(x)|^2\lesssim R(x)^2$. Moving $Q'$
to its nearest nodes therefore costs at most $C\sqrt z$ in $W_1$.
For the Lagrange cardinal polynomial $L_i$ at these true nodes,
\[
 |L_i(x)-L_i(\pi(x))|\le C|R(x)|.
\]
On bounded intervals this follows from the derivative bound for
$L_i$ and the nearest-node estimate. Outside a fixed interval
it follows by comparing degrees and using bounded roots.
Integration shows that the projected masses differ from the true
masses by at most $C(\sqrt z+z)$, including the cost of testing
$L_i$ against $P'-Q'$. Moving that mass on the bounded true
support proves (i).

For (ii), the $s$ by $s$ Hankel matrix of moments of orders
$i+j$, $0\le i,j<s$, for $P'$ is uniformly positive definite by
its Vandermonde factorization. For small $z$ the same holds for
$Q'$, which must therefore have exactly $s$ atoms.
For each law the coefficients below degree $s$ of the monic node
polynomial solve the Hankel system with right side the negative
moments of degrees $s,\ldots,2s-1$. The two coefficient vectors
differ by $O(z)$. On either side of each $a_i$ at distance $Cz$,
$R$ has opposite signs and modulus at least
$Cz(\lambda/2)^{s-1}$ for small $z$. Taking $C$ sufficiently
large preserves these signs for the fitted polynomial. Its nodes
can thus be matched with errors $O(z)$. The Vandermonde system
for the weights then gives errors $O(z)$ as well. The case $z=0$
follows from equality of the polynomials and weights.
\end{proof}

\begin{lemma}[Quadrature at two scales]\label{lem:clustertwoscales}
Let $P$ be a probability law on $s$ distinct, equally spaced
nodes of gap $\delta$ centered about zero, or a point mass at
zero if $s=1$. Let $n\ge s$ and let $Q$ be the $n$-node Gaussian
quadrature rule for $H=P*N(0,t)$, with $t>0$. Take a fixed
interior true variance $v$ and fitted variance $v-t$. For
$\delta$ and $t$ sufficiently small, the nodes of $Q$ have
modulus at most $C(\delta+\sqrt t)$, and
\begin{equation}\label{eq:clustertwoscales}
 d(p_{Q,v-t},p_{P,v})
 \lesssim t^{\lfloor n/s\rfloor}(\delta+\sqrt t)^{2(n-\lfloor n/s\rfloor)} .
\end{equation}
The same bound holds for every fixed finite set of raw moments.
For a singleton take $\delta=0$ in this construction.
\end{lemma}

\begin{proof}
Let $R$ be the monic orthogonal polynomial of degree $n$ for
$H$. Its roots are the quadrature nodes by the construction in
Lemma~\ref{lem:smoothedquadrature}. For a root $z$ write $U(x)=R(x)/(x-z)$.
Orthogonality gives $z=\int xU^2\dd H/\int U^2\dd H$.
Let $Z$ be standard normal. Given a node $a$ of $P$, the substitution
$x=a+\sqrt t Z$ and equivalence of norms on polynomials of
degree at most $n-1$ give
\[
 \E\!\left[|Z|\,U(a+\sqrt t Z)^2\right]
 \le C_n\E U(a+\sqrt t Z)^2 .
\]
This proves the support bound. For a singleton the support
bound is $C\sqrt t$.

The polynomial $R$ minimizes the squared $L^2(H)$ norm among
monic polynomials of degree $n$. As a competitor use
$\prod_{a\in\supp P}(x-a)^{m_a}$, where each $m_a$ is
$\lfloor n/s\rfloor$ or $\lfloor n/s\rfloor+1$, and
$\sum_a m_a=n$. At $x=a+\sqrt t Z$ at least
$\lfloor n/s\rfloor$ factors are $\sqrt t Z$ and the others
are bounded in modulus by $C(\delta+\sqrt t)(1+|Z|)$. Hence
\begin{equation}\label{eq:clusternormbound}
 \int R^2\dd H\lesssim
 t^{\lfloor n/s\rfloor}(\delta+\sqrt t)^{2(n-\lfloor n/s\rfloor)} .
\end{equation}

We explain why the density error has the same upper bound, even
when $t/\delta^2$ tends to zero. Write $f_x(z)=\ph_1(x;z,v-t)$
for the normal density as a function of its mean. Interpolate
$f_x$ and its first derivative at the $n$ nodes by a polynomial
of degree at most $2n-1$. Quadrature is exact on this polynomial
and $p_{P,v}=\int f_x\dd H$. The Hermite remainder gives
\[
 |p_{P,v}(x)-p_{Q,v-t}(x)|
 \le \frac{1}{(2n)!}\int R(z)^2
       \sup_{|y|\le |z|+C(\delta+\sqrt t)}
           |\partial_y^{2n} f_x(y)|\dd H(z).
\]
Fix $0<\epsilon<1/3$. For small bounded $\delta,t$, differentiating
the Gaussian density and using Young's inequality bounds the
supremum by
$C_\epsilon\exp\{-(1-\epsilon)x^2/(2v)+C_\epsilon z^2\}$.
Moreover $p_{P,v}(x)\ge c_\epsilon
\exp\{-(1+\epsilon)x^2/(2v)\}$ since the true means are bounded.
The square of the first envelope divided by the second is
integrable in $x$ because $2(1-\epsilon)>1+\epsilon$.
Both $L^2$ and Hellinger distances are therefore bounded by
$C\int R(z)^2e^{C_\epsilon z^2}\dd H(z)$.
This last integral is at most $C'\int R^2\dd H$. Indeed,
on conditioning on $a$, use
$e^{C_\epsilon(a+\sqrt t Z)^2}\le C e^{Z^2/4}$ for small $t$
and equivalence of the weighted and unweighted Gaussian norms
on polynomials in $Z$ of degree at most $n$. The same envelope
controls all fixed-degree raw moments. This proves \eqref{eq:clustertwoscales}.
\end{proof}

\paragraph*{Sharpness at a fixed truth.}
The same construction proves the fixed-truth assertions in
Theorem~\ref{thm:sharedclusterbudget}(iii) and
Proposition~\ref{prop:sharedallocation}(iii). Use the prescribed
counts $m_j$ in the proposition. For the theorem distribute
$K_\ell$ slots as evenly as possible among the $s_\ell$ true
means of each cluster. Then $\min_jm_j=r_*$. In either case
write $r_-=\min_jm_j$ and suppose some $m_j\ge2$.

Fix an interior truth $(G_0,\Sigma_0)$ and a unit vector $e$. If
$r_-\ge2$, let $\sum_iq_i\delta_{z_i}$ be the $r_-$-node Hermite
quadrature law in Lemma~\ref{lem:quadrature}. Replace each true atom $j$ by
\[
 w_j^0\sum_{i=1}^{r_-}q_i
  \delta_{(\mu_j^0+t z_i e,\,\Sigma_0-t^2ee^{\mathsf T})}.
\]
Every group uses at most its budget $m_j$ and all fitted components
have the same covariance. For small $t$, positivity of the covariance,
interiority of the means, and the prescribed group neighborhoods are
preserved. Quadrature gives, in each group,
\[
 \sum_iq_i\poly_a(z_i,-1)=0\ (1\le a<2r_-),
 \qquad \sum_iq_i\poly_{2r_-}(z_i,-1)=-r_-!.
\]
The multivariate heat coefficients are these scalar coefficients times
the corresponding products of entries of $e$. To keep conditional
densities separate from group masses, write
\[
 f_{j,t}=\sum_{i=1}^{r_-}q_i
   \ph_p(\cdot;\mu_j^0+t z_i e,\Sigma_0-t^2ee^{\mathsf T}),
 \qquad f_{j,0}=\ph_p(\cdot;\mu_j^0,\Sigma_0).
\]
Both functions integrate to one. Their difference is
\[
 f_{j,t}-f_{j,0}=
 -\frac{r_-!}{(2r_-)!}t^{2r_-}
       \partial_e^{2r_-}\ph_p(\cdot;\mu_j^0,\Sigma_0)
       +O_{L^2}(t^{2r_-+1}),
\]
and the same remainder bound holds in the local weighted norm by
Lemma~\ref{lem:mdanalytic}. The full density difference is
$\sum_jw_j^0(f_{j,t}-f_{j,0})$, so its $L^2$ norm is at most
$\sum_jw_j^0\|f_{j,t}-f_{j,0}\|_2=O(t^{2r_-})$.
Finite raw moments have errors
$O(t^{2r_-})$ by their exact polynomial expansions. For the Hellinger
upper bound one can either use these weighted norms or the following
mixture argument. Pointwise Cauchy--Schwarz gives
$\sqrt{(\sum_jw_j^0 f_{j,t})(\sum_jw_j^0f_{j,0})}
\ge\sum_jw_j^0\sqrt{f_{j,t}f_{j,0}}$. After integration,
$h^2(\sum_jw_j^0f_{j,t},\sum_jw_j^0f_{j,0})
\le\sum_jw_j^0h^2(f_{j,t},f_{j,0})=O(t^{4r_-})$.
Thus both density discrepancies are $O(t^{2r_-})$.

For fixed distinct true means and sufficiently
small $t$, the nearest true mean to $\mu_j^0+t z_i e$ is
$\mu_j^0$. Every coupling to the true mean law consequently has
cost at least $t\sum_{j,i}w_j^0q_i|z_i|
=t\sum_iq_i|z_i|$. Sending each split mass to its original atom
attains this cost. The coefficient is positive for $r_-\ge2$.
The covariance difference is exactly $t^2$, since
$\|ee^{\mathsf T}\|_F=1$. A mean exponent larger than
$1/(2r_-)$ or covariance exponent larger than $1/r_-$ would
contradict these losses and the density upper order as $t\downarrow0$.

If $r_-=1$ but some $m_j\ge2$, split one such true mean into
$\mu_j^0\pm te$ with equal halves of its original weight and
leave all covariances unchanged. The mean law moves by exactly
$w_j^0t$ for small $t$. Averaging the two Taylor expansions cancels
the first derivative and leaves an $O(t^2)$ difference in $L^2$
and in the weighted norm, hence in Hellinger. Raw-moment differences
are $O(t^2)$ as well. This excludes every mean exponent greater
than $1/2$. To exclude a covariance exponent greater than one,
keep all true means and weights and change the common covariance to
$\Sigma_0+t ee^{\mathsf T}$. Its Frobenius change is $t$. Bounded covariance derivatives and their local weighted norms give
density and fixed-degree moment differences $O(t)$.

Finally, these examples may use fewer than $m_j$ atoms in some
groups. Apply Lemma~\ref{lem:budgetcompletion} within those groups,
with mean perturbations $\xi(t)=o(t^{2r_-})$ in the first case
and $o(t^2)$ in the second. For the separate covariance example
choose $\xi(t)=o(t)$. The triangle inequality preserves the
discrepancy upper orders, and the reverse triangle inequality preserves
the positive mean lower orders. Covariance marginals are unchanged.
This gives exactly the prescribed fitted counts with positive weights,
while preserving a shared covariance and every neighborhood condition.

\subsubsection{Proof of Theorem~\ref{thm:sharedclusterbudget}}\label{proof:sharedclusterbudget}
\begin{proofbody}
\emph{Parts (i) and (ii). Arbitrary gaps.}
Use the cluster decomposition above with $\beta\le1$.
We already have the cluster mass and conditional mean bounds.
Taking $K_\ell=K_-$ in \eqref{eq:sharedclusterpower} gives the
covariance bound in \eqref{eq:sharedclusterbudget}.

In cluster $\ell$ write $P=\sum_{j=1}^s p_j\delta_{x_j}$ and
$Q$ for the projections of $G_\ell$ and $\widetilde G_\ell$ onto $u$.
Set $s=s_\ell$, $n=K_\ell$ and $\delta=\Delta_\ell$.
The projected true gaps are at least $\lambda\delta$. Apply
Lemma~\ref{lem:conditionalgroups} with tolerance $C\beta$.
Since the intervals are disjoint, one of them contains at most
$r_\ell$ of the $n$ slots. Inequality~\eqref{eq:conditionalwitness}
gives
\[
 \|\Sigma-\widetilde\Sigma\|_F^{r_\ell}\lesssim t^{r_\ell}
       \lesssim\beta\delta^{-2(n-r_\ell)} .
\]
Combining this with \eqref{eq:sharedclusterpower} in each
cluster proves \eqref{eq:sharedgapcov}. Lifting the coupling
in \eqref{eq:conditionalspread} gives \eqref{eq:clusterlocalpower}.
In particular, taking $h=r_\ell$ and using
\eqref{eq:sharedclusterpower} for the other bound gives
\[
 W_1(G_\ell,\widetilde G_\ell)\lesssim
 \beta^{1/(2n)}\wedge\delta(\beta/\delta^{2n})^{1/(2r_\ell)} .
\]
When $n=s$, the last assertion of Lemma~\ref{lem:conditionalgroups}
gives the linear alternative. Combining the conditional couplings
and transporting the unmatched mass at cost $O(\beta)$ proves
\eqref{eq:sharedgapmean}.

\textit{Uniformity over the gaps.}
To exploit the number of true atoms, we remove the projected
variances.
For each monomial, add and subtract its expectation after
applying the same inverse heat operator to both conditional
observation laws. We obtain
\[
 \max_{0\le a\le b_\ell}
 \left|\int x^a\,\dd(P-Q)\right|
 \le C\bigl(\beta+\|\Sigma-\widetilde\Sigma\|_F\bigr).
\]
Indeed, the coefficients of the inverse heat transform are
polynomial in the variance, hence Lipschitz on the compact
variance interval. Here $b_\ell\le 2K_\ell$.

The difference of the two distribution functions has at most
$b_\ell-1$ sign switches, ignoring zero intervals. Indeed, there
are at most $s_\ell+K_\ell-1$ intervals between adjacent nodes.
Also, each positive run starts with an upward jump at an atom of
$P$. If the last run is negative, returning to zero requires a
further upward jump. In either case there are at most $2s_\ell$
runs, hence at most $2s_\ell-1$ switches.

Choose a polynomial of degree $j\le b_\ell-1$ with one root at
each switch, leading coefficient of modulus one and the sign of
the distribution function difference on each nonzero interval.
If the difference is identically zero there is nothing to prove.
Call this polynomial $R$. Its coefficients are uniformly bounded.
Let $(X,Y)$ be the quantile coupling of $P,Q$. As in
Lemma~\ref{lem:sharedpowered}, the probability of crossing a point
$x$ is $|F_P(x)-F_Q(x)|$ almost everywhere, where $F_P,F_Q$ are
the distribution functions. Integration by parts with the
antiderivative of $R$ vanishing at zero gives
\[
 \E\int_{X\wedge Y}^{X\vee Y}|R(x)|\dd x
 =\int |R(x)|\,|F_P(x)-F_Q(x)|\dd x
 \le C\bigl(\beta+\|\Sigma-\widetilde\Sigma\|_F\bigr).
\]
For any interval $I$ of length $h$, rescaling to $[0,1]$ and
bounding the leading coefficient by a constant times the polynomial's
$L^1$ norm give $\int_I |R(x)|\dd x\ge c_j h^{j+1}$.
With $I=[X\wedge Y,X\vee Y]$, boundedness of the supports and
$j+1\le b_\ell$ give a lower bound of $c|X-Y|^{b_\ell}$.
Jensen's inequality and Lemma~\ref{lem:projectiontransport} give
\[
 W_1(G_\ell,\widetilde G_\ell)^{b_\ell}
 \le C\bigl(\beta+\|\Sigma-\widetilde\Sigma\|_F\bigr)
 \le C'\beta^{1/K_-}.
\]
Together with \eqref{eq:sharedclusterpower} this gives
\eqref{eq:sharedclusterconditional} with
$q_\ell=\min\{2K_\ell,K_-b_\ell\}$. Combining the conditional
couplings and transporting the residual mass at cost $O(\beta)$
gives the global transport bound in \eqref{eq:sharedclusterbudget}.

\emph{Part (ii) under \eqref{eq:sharedtruediameter}.}
Keep $s,n,\delta,P,Q$ as above. If
$s=1$, the first two projected observation moments give
$\int(y-x_1)^2\dd Q(y)\lesssim \beta+t$. If $n=1$, the first moment
alone bounds the mean error by $C\beta$. These are the singleton
claims. Suppose henceforth that $s\ge2$.

Choose $a=x_1$. By \eqref{eq:sharedtruediameter}, the true law lies in
$[a-A\delta,a+A\delta]$. Comparing the second moments centered
at $a$ and subtracting the two variances gives
\begin{equation}\label{eq:clusterroughmean}
 W_1(P,Q)\le \int |x-a|\dd(P+Q)(x)
 \lesssim\delta+\sqrt \beta+\sqrt t .
\end{equation}
For the finer comparison, let $P',Q'$ be the laws in coordinates
$(x-a)/\delta$. The true law lies in $[-A,A]$ with gaps at least
$\lambda$. We have no corresponding bound on the normalized fit.

Let $v_0,v$ denote the true and fitted projected observation
variances conditional on the mixing location. On polynomials,
$\T_z f=\sum_{j\ge0}(z/2)^j f^{(2j)}/j!$ is a finite
sum for either sign of $z$. For each $b\le 2n$ and $t\le\delta^2$,
\begin{equation}\label{eq:clusternormalizedmom}
 \max_{0\le j\le b}
 \left|\int x^j\dd(P'-Q')(x)\right|
 \lesssim \beta\delta^{-b}+t/\delta^2 .
\end{equation}
Indeed, test both conditional observation laws against
$\T_{-v}[((\,\cdot-a)/\delta)^j]$. Its coefficients
are bounded by $C\delta^{-j}$ in physical coordinates, so the
difference of expectations costs at most $C\beta\delta^{-j}$.
On the fitted side this recovers the $j$th moment of $Q'$.
On the true side it integrates
$\T_{(v_0-v)/\delta^2}[x^j]$ against $P'$.
The nonconstant terms in the variance parameter contribute
$O(t/\delta^2)$ since $P'$ is bounded. This choice of inverse
transform is what permits distant fitted means.

\textit{Extra slots.}
If $t\le c\delta^2$ and $\beta\le c\delta^{2s}$ for sufficiently
small $c$, use \eqref{eq:clusternormalizedmom} with $b=2s$ and
Lemma~\ref{lem:clusterknownmom}(i). Multiplying by $\delta$ gives
$W_1(P,Q)\lesssim \beta^{1/2}\delta^{1-s}+\sqrt t$.
Here $\beta^{1/2}\delta^{1-s}\le \beta^{1/(2s)}$. Otherwise $\delta$
is bounded by a constant times $\sqrt t$ or $\beta^{1/(2s)}$.
In the latter case $\beta^{1/2}\delta^{1-s}\gtrsim \beta^{1/(2s)}$.
In the former, $\sqrt \beta$ is bounded by both terms of the
minimum in \eqref{eq:clusterextraslots}. The rough bound \eqref{eq:clusterroughmean}
therefore suffices.

\textit{Equal counts.}
For $t\le c\delta^2$ and $\beta\le c\delta^{2s-1}$, apply
Lemma~\ref{lem:clusterknownmom}(ii) with \eqref{eq:clusternormalizedmom} at $b=2s-1$.
This gives $W_1(P,Q)\lesssim \beta\delta^{2-2s}+t/\delta$,
as required. If $\beta>c\delta^{2s-1}$, the second minimum in
\eqref{eq:clusterequalcounts} is comparable to $\beta^{1/(2s-1)}$ and controls
both $\delta$ and $\sqrt \beta$. If $t>c\delta^2$, the first
minimum is comparable to $\sqrt t$ and controls $\delta$.
When only one of these inequalities fails the smallness test,
the other contribution in \eqref{eq:clusterroughmean} is also bounded by
a constant times $\delta$. This proves \eqref{eq:clusterequalcounts}.

These bounds lift to the original space by
Lemma~\ref{lem:projectiontransport}, with $t\le\|\Sigma-\widetilde\Sigma\|_F$.
The covariance contributes at most $C\beta^{1/(2K_-)}$ in
each cluster and the remaining terms are at most $C\beta^{1/b_\ell}$.
Combining the couplings proves \eqref{eq:clusteruniform}.
If all $K_\ell=1$, the conditional mean and mass bounds suffice.

\emph{Part (iii).}
Suppose some $K_\ell>s_\ell$. Every fixed truth satisfies
\eqref{eq:sharedtruediameter} for a sufficiently large $A$.
The fixed-truth examples above apply with $r_-=r_*$.
Choosing a cluster attaining $K_*$ in \eqref{eq:sharedgapcov}
gives \eqref{eq:clusteroptimalcov} for arbitrary gaps.
Under \eqref{eq:sharedtruediameter}, the covariance contribution
in \eqref{eq:clusterextraslots} and \eqref{eq:clusterequalcounts} is
at most $C\|\Sigma-\widetilde\Sigma\|_F^{1/2}$. The remaining
term for a cluster with $b=b_\ell$ is at most
\[
 C\min\{\beta^{1/b},\,\Delta_\ell(\beta/\Delta_\ell^b)^\alpha\},
 \qquad \alpha=\begin{cases}
 1/2,&K_\ell>s_\ell,\\
 1,&K_\ell=s_\ell .
 \end{cases}
\]
If $b\le 2r_*$, use $\beta^{1/b}\le \beta^{1/(2r_*)}$. Otherwise split
at $\beta=\Delta_\ell^b$ and use $\alpha\ge1/(2r_*)$ to obtain
$C\beta^{1/(2r_*)}\Delta_\ell^{1-b/(2r_*)}$. Since $K_*\ge r_*$, this proves
\eqref{eq:clusteroptimalmean}, with the residual mass covered as well.

\textit{Covariance at prescribed gaps.}
Fix interior centers as in the statement. Use a common interior
covariance $vI_p$ and change it to $vI_p-tee^\mathsf T$ for a
unit vector $e$. Within each cluster work along the line through
its center in direction $e$. In orthogonal directions the Gaussian
factors agree, so the scalar bounds apply after translation,
with a fixed multiplier for the $L^2$ norm. Use equally spaced
true means at the prescribed small gaps, each with weight $1/k_0$.
For a sufficiently small tolerance $\beta>0$, set
\[
 t=c\min_\ell\left\{\beta^{1/K_\ell}\wedge
 \Delta_\ell^2(\beta/\Delta_\ell^{2K_\ell})^{1/r_\ell}\right\}.
\]
Use Lemma~\ref{lem:clustertwoscales} with $n=K_\ell$ in each
cluster, keeping its mass fixed.
The density error in that cluster is at most
\[
 C\left(t^{r_\ell}\Delta_\ell^{2(K_\ell-r_\ell)}+t^{K_\ell}\right).
\]
For singletons use $Ct^{K_\ell}$. By the definition of $t$,
the mixture has density discrepancy at most $\beta$ after choosing
the constant sufficiently small. Here we use the triangle
inequality for $L^2$ and joint convexity of squared Hellinger
distance. Fixed-degree moments obey the same bound after
translation. All fitted nodes remain in the assigned clusters'
neighborhoods. Thus \eqref{eq:sharedgapcov} is sharp in the worst case
at prescribed small gaps, even with equal true weights.

\textit{The power determined by $K_*$.}
If all true clusters are singletons, $\Delta=1$ and there is
no gap penalty. Otherwise give every nonsingleton cluster gap
$\Delta\downarrow0$.
Take a common variance decrease $t=\Delta^{2a}$ with $a>1$
large enough that, for every $\ell$,
\begin{equation}\label{eq:clusterslope}
 K_\ell+(a-1)r_\ell\ge K_*+(a-1)r_* .
\end{equation}
Such a choice exists by the definitions of $r_*$ and $K_*$.
Lemma~\ref{lem:clustertwoscales} bounds the density discrepancy of
the whole mixture by $Ct^{r_*}\Delta^{2(K_*-r_*)}$. This proves
necessity of the inverse-gap power in \eqref{eq:clusteroptimalcov}.
We next verify when the same construction moves the mean law
by at least a constant times $\sqrt t$.

If $K_*=K_-$, take $a=1$ in \eqref{eq:clusterslope} instead.
In a cluster with $K_\ell\ge2$, exactness for the second
moment gives a difference of $t$ between the second moments
of the two conditional mean laws about the cluster center.
The supports are within $C\sqrt t$ of that center, so testing
the squared centered coordinate gives conditional mean
transport at least $c\sqrt t$.

If $K_*>K_-$, choose a cluster with $K_\ell=K_-$. In that
cluster $r_\ell>r_*$, hence $r_\ell\ge2$. For a singleton the
same second-moment argument applies. Otherwise take $a>1$ as
in \eqref{eq:clusterslope}. In the chosen cluster the conditional
moment errors through degree $2K_\ell$ are bounded by
$Ct^{r_\ell}\Delta^{2(K_\ell-r_\ell)}$. Apply \eqref{eq:sharedallocationlocalmom}
to this conditional comparison, with that error in place of $\beta$.
Here the true mean law is smoothed and the fitted mean law is
discrete. Write $P=\sum_j p_j\delta_{x_j}$ and $Q$ for the true
and fitted conditional mean laws along $e$, centered at this
cluster. For each true node $x_j$, taking the second and fourth powers in
\eqref{eq:sharedallocationlocalmom} gives
\[
 \begin{aligned}
 \int_{U_j}|y-x_j|^2\dd Q(y)
    &=p_j t+O\!\left(t(t/\Delta^2)^{r_\ell-1}\right),\\
 \int_{U_j}|y-x_j|^4\dd Q(y)
    &=3p_j t^2+O\!\left(t^2(t/\Delta^2)^{r_\ell-2}\right).
 \end{aligned}
\]
The first quantity is bounded below by $ct$ and the second
above by $Ct^2$. By H\"older's inequality,
$\int_{U_j}|y-x_j|\dd Q(y)\gtrsim\sqrt t$. The nearest true
atom on this interval is $x_j$, which gives the required lower
bound for transport.

To pass to a global lower bound, take an optimal $1$-Lipschitz
test on the chosen cluster's combined support, subtract its value
at a support point and set it to zero on all other clusters.
The oscillation within the chosen cluster tends to zero, whereas
the distances to all other clusters stay bounded below. The test
is therefore $1$-Lipschitz on the entire support for small $\Delta$.
The true and fitted cluster masses agree. The global lower bound
$c\sqrt t$ thus forces the inverse-gap power $K_*/r_*-1$ at
exponent $1/(2r_*)$.

\textit{The power determined by $b_+$.}
Write $b=b_+$ and choose a cluster with $b_\ell=b$. Keep the
covariance fixed and the other clusters identical in both mixtures.
Let $\tau>0$ tend to zero.
Place the true conditional law on odd indices and the fitted
conditional law on even indices in $\{0,\ldots,b\}$ with weights
$2^{1-b}\binom{b}{i}$ on their respective indices. The true
law has $s_\ell$ nodes. The fitted law uses $s_\ell$ nodes for
odd $b$ and $s_\ell+1$ for even $b$. Scale by $\tau/2$ and
translate to the chosen center, with cluster masses $s_\ell/k_0$
throughout. The remaining true clusters may use equally spaced
nodes of gap $\tau$. The finite difference identity
\[
 \sum_{i=0}^b(-1)^i\binom{b}{i}i^j=0,\qquad 0\le j<b,
\]
shows that the two laws have matching moments through order
$b-1$. Taylor expansion as in Lemma~\ref{lem:mdanalytic} gives
$O(\tau^b)$ for the density distances and for the moment
discrepancy. Every fitted node in the chosen cluster lies at
least $\tau/2$ from the true support. The cluster has mass
$s_\ell/k_0$, so $W_1(G,\widetilde G)\gtrsim\tau$. Extra slots may
repeat an existing node. When $b_+>2K_*$, the chosen cluster has
at least two true means and $\Delta=\tau$. This gives the
remaining power $b_+/(2r_*)-1$ in \eqref{eq:clusteroptimalmean}.

\textit{Uniform exponents.}
In the quadrature construction take $t=\tau^2$ and all
nonsingleton gaps equal to $\tau\downarrow0$. By
Lemma~\ref{lem:clustertwoscales} all discrepancies are
$O(\tau^{2K_-})$ while the covariance changes by $\tau^2$.
If some $K_\ell\ge2$, the second-moment argument above gives
$W_1(G,\widetilde G)\gtrsim\tau$ in this construction. Together with the
finite difference example, this proves optimality of the exponent
in \eqref{eq:clusteruniform} and hence of the exponent in
\eqref{eq:sharedclusterbudget} whenever the two agree.
If all $K_\ell=1$, translating one mean attains the linear bound.
\end{proofbody}

\subsubsection{Proof of Proposition~\ref{prop:sharedallocation}}\label{proof:sharedallocation}
\begin{proofbody}
\emph{Part (i).}
Use the same projections and conditional comparisons as in
Theorem~\ref{thm:sharedclusterbudget}. Choose $\eta<\lambda/8$
and, for $L\ge2$, also $\eta\le D_0/4$. Each interval in
Lemma~\ref{lem:conditionalgroups} now contains precisely the
projected slots assigned to its true mean. Choose a group of
size $r_-$ in cluster $\ell$. By \eqref{eq:conditionalwitness},
\[
 \|\Sigma-\widetilde\Sigma\|_F^{r_-}\lesssim t^{r_-}
       \lesssim\beta\Delta_\ell^{-2(K_\ell-r_-)} .
\]
Apply \eqref{eq:conditionalspread} with $h=r_-$ in every
cluster. The projection inequality bounds the spread in the
original space after multiplying the conditional spread by the
fitted cluster mass. Lifting and combining the conditional
couplings, including the $O(\beta)$ cost of the unmatched mass,
proves \eqref{eq:sharedallocationspread}. If all $m_j=1$, use
the last assertion of Lemma~\ref{lem:conditionalgroups} instead
to obtain \eqref{eq:sharedassignedlinear}.

\emph{Part (ii).}
Return to the original masses in \eqref{eq:sharedallocationlocalmom}
for $a=0,1$. Multiplying by the corresponding cluster masses
costs an additional $O(\beta)$ since the masses differ by
$O(\beta)$ and all projected locations are bounded.
The case $a=0$ gives \eqref{eq:sharedallocationmass}.
Since $\T_t$ fixes affine functions, $a=1$ gives
\[
 \left\|\sum_{i\in I_j} \widetilde w_i u_i\right\|_2
 \le C\beta\Delta_\ell^{1-2K_\ell}.
\]
Here we used the projection inequality if $W_j>0$, and the
left side vanishes if $W_j=0$. When
$\beta\le c\Delta_\ell^{2K_\ell}$, the mass bound gives
$W_j\ge w_j/2$. Dividing by $W_j$ proves
\eqref{eq:sharedallocationcentroid}.

\emph{Part (iii).}
The fixed-truth construction above gives the claimed exponents
for the prescribed counts. It remains to prove sharpness of the
gap powers while respecting the individual neighborhoods.
Suppose each cluster contains $s\ge2$ true means, with $m\ge2$
slots assigned to each. We first construct a quadrature rule
with exactly this allocation. Choose a scalar probability law $H$
on $s$ equally spaced nodes of gap one, centered at zero with
equal weights. For
$\sigma>0$, consider the $sm$-node Gaussian quadrature rule for
$H*N(0,\sigma^2)$ given by Lemma~\ref{lem:smoothedquadrature}
after rescaling. Its nodes are the roots of the monic orthogonal
polynomial $Q$ of degree $sm$ for this law.

Fix $0<\rho_0<\min\{\eta,1/3\}$. For all sufficiently small
$\sigma$, exactly $m$ roots of $Q$ lie within $\rho_0$ of each
node of $H$. Indeed, the minimizing property of $Q$ gives
\[
 \int Q(x)^2\,\dd(H*N(0,\sigma^2))(x)
 \le\int \prod_{a\in\supp H}(x-a)^{2m}\,\dd(H*N(0,\sigma^2))(x)
 \le C\sigma^{2m}.
\]
The last bound follows by conditioning on the node of $H$.
If only $j<m$ roots lie within $\rho_0$ of some $a$, evaluate
$Q$ at $a+\sigma Z$ for $Z\sim N(0,1)$ and $|Z|\le1$. Every
other factor has modulus at least $\rho_0/2$ when
$\sigma<\rho_0/2$. The product of the $j$ nearby factors is
$\sigma^j$ times a monic polynomial in $Z$ of degree $j$.
On $[-1,1]$ its squared Gaussian integral is bounded below by
$c_j\sigma^{2j}$, by equivalence of norms on polynomials of
bounded degree. This contradicts the preceding bound for small
$\sigma$. The neighborhoods are disjoint and the degree is $sm$,
which proves the count.

Fix such a $\sigma$ and choose interior centers $c_\ell$ with
pairwise Euclidean distances greater than $D_0$ if $L\ge2$.
Give each cluster mass $1/L$. In cluster $\ell$, map the nodes of
$H$ and its smoothed law's quadrature rule by $x\mapsto c_\ell+t x e$
for a fixed unit vector $e$. Use the images of $H$ as the true
conditional laws and those of the rule as the fitted conditional
laws. For an interior covariance $\Sigma=vI_p$ take
$\widetilde\Sigma=\Sigma-\sigma^2 t^2 ee^\mathsf T$. For all sufficiently
small $t>0$ the physical parameters are admissible,
$\Delta_\ell=t$, and the assigned means satisfy the required
neighborhood condition.

This is the construction of Lemma~\ref{lem:clustertwoscales}
with gap $t$, variance decrease $\sigma^2t^2$ and $n=sm$.
Both density distances and the moment discrepancy are thus
$O(t^{2sm})$. The covariance error is $\sigma^2t^2$ and the
two unscaled scalar mean laws have second moments differing
by $\sigma^2$. Their $W_1$ distance is positive. Rescaling and
extending a Lipschitz test by zero to the other clusters as
in the proof of Theorem~\ref{thm:sharedclusterbudget}(iii)
gives $W_1(G,\widetilde G)\gtrsim t$. Since $W_{2m}\ge W_1$, both
the covariance and the transport terms in
\eqref{eq:sharedallocationspread} are at least a constant
times $t^{2m}$. A power smaller than $2sm-2m$ is impossible.
\end{proofbody}

\subsection{Unstructured regime}\label{app:sharedfits}

\subsubsection{Proof of Theorem~\ref{thm:sharedoverfitglobal}}\label{proof:sharedoverfitglobal}
\begin{proofbody}
\emph{Part (i).}
Take the entire true support as $\mathcal C_1$ in
Definition~\ref{def:multicluster}. For $L=1$ there is no
between-cluster separation condition and every fitted mean is
admissible under Assumption~\ref{ass:parameters}. If the fit has
fewer than $k$ atoms, complete the list with zero-weight slots.
The quantities in Theorem~\ref{thm:sharedclusterbudget}(i) are then
\[
 s_1=k_0,\qquad K_1=k,\qquad r_1=r,\qquad \Delta_1=\Delta .
\]
Substituting these values into \eqref{eq:sharedgapmean} and
\eqref{eq:sharedgapcov} gives \eqref{eq:sharedunstructuredgap}
for either density distance and for the moment discrepancy
through degree $2k$. Neither bound uses
\eqref{eq:sharedtruediameter}.

\emph{Part (ii).}
Apply Lemma~\ref{lem:sharedpowered} with $K=k$. This controls
transport of order $q=2k$ without any lower bound on the weights.
If $\widetilde\Sigma\succeq\Sigma$, the first measure $G$ has
only $k_0$ atoms, so the ordered case of the lemma allows
$q=2k_0$. Combining the corresponding moment bound with
\eqref{eq:partitionmass} for the balls $B(\mu_j,\eta\Delta)$ gives
\[
 W_0+\sum_j|W_j-w_j|
 \le 2(\eta\Delta)^{-q} W_q(G,\widetilde G)^q
 \le C_\eta\Delta^{-q}
     \mathfrak m_q(p_{G,\Sigma},p_{\widetilde G,\widetilde\Sigma}).
\]
The left side is at most two, which proves
\eqref{eq:overfitresolutionshared} and its ordered version by
Lemma~\ref{lem:rawLtwo}. Under Assumption~\ref{ass:trueweights},
choose $c_\eta$ small enough that the bound is at most $w_*/2$
whenever the density distance or the corresponding moment
discrepancy is at most $c_\eta\Delta^q$. Then $W_j\ge w_j/2$
for every $j$. Since each ball contains a fitted atom and the
balls are disjoint, $\sum_j m_j\le k$ and $m_j\ge1$. These
inequalities imply both count bounds.

\emph{Sharpness at a fixed truth.}
With $\mathcal C_1$ as in part~(i),
Theorem~\ref{thm:sharedclusterbudget}(iii) gives the fixed-truth
exponents. For the exact counts, distribute the $k$ slots as
evenly as possible among the $k_0$ true means. The smallest
group has size $r$, and at least one group has size at least two.
The alternatives in Proposition~\ref{prop:sharedallocation}(iii)
then give the required lower examples with exactly $k$ distinct
positive-mass atoms.

\emph{Uniform sharpness in part~(i).}
We use the same family to establish the density exponents in
the first terms of \eqref{eq:sharedunstructuredgap} and the
separation powers in the second terms.
Fix $H=\sum_{j=1}^{k_0} w_j\delta_{a_j}$ with distinct real $a_j$
and positive weights. Put $\nu=H*N(0,1)$.
Apply Lemma~\ref{lem:smoothedquadrature} with $b=k$ and
write $Q=\sum_{i=1}^{k}q_i\delta_{x_i}$ for its quadrature
law. Put $c_b=\int Q_b^2\,d\nu>0$. The moment generating
functions have Taylor expansions at zero, since both $H$ and $Q$
have finite support and $\nu$ is Gaussian-smoothed. Exactness and
the defect identity give
\[
 \sum_iq_i e^{x_i z}-e^{z^2/2}\sum_jw_j e^{a_j z}
     =-\frac{c_b}{(2b)!}z^{2b}+O(z^{2b+1}).
\]
Multiplying by $e^{-z^2/2}$, whose constant coefficient is one,
preserves the first nonzero coefficient. Thus the formal fitted
pairs $(x_i,-1)$ and true pairs $(a_j,0)$ have equal heat moments
of degrees zero through $2b-1$, and difference $-c_b$ at degree
$2b$. This is precisely the location--variance cancellation
specified by the heat equation.

Choose an interior scalar base pair $(\mu_*,v_*)$ and put
\[
 G_t=\sum_jw_j\delta_{\mu_*+t a_j},\quad
 \widetilde G_t=\sum_iq_i\delta_{\mu_*+t x_i},\quad
 v_t=v_*,\quad \widetilde v_t=v_*-t^2.
\]
For all small $t>0$ these are admissible mixtures with exactly
$k_0$ and $k$ atoms and fixed positive weights. The
norm-valued heat expansion gives
\[
 p_{\widetilde G_t,\widetilde v_t}-p_{G_t,v_t}
   =-\frac{c_b}{(2b)!}t^{2b}\partial_\mu^{2b}
                 \ph(\cdot;\mu_*,v_*)+O_{L^2}(t^{2b+1}).
\]
The leading derivative is nonzero, so the $L^2$ norm is of order
$t^{2b}$. For the Hellinger upper bound, put
$g_* =\ph(\cdot;\mu_*,3v_*/4)$. Lemma~\ref{lem:mdanalytic}
gives the same expansion in $L^2(g_*^{-1}dx)$ and gives
$p_{G_t,v_t}\ge c g_*$ for small $t$. The latter constant
can be taken uniform: one fixed positive-weight true component
has a uniformly bounded mean shift and a variance strictly larger
than $3v_*/4$, so the minimum of its log density ratio to $g_*$
is bounded below. Consequently \eqref{eq:Hellweighted} gives
\[
 h^2(p_{G_t,v_t},p_{\widetilde G_t,\widetilde v_t})
 \le C\int\frac{(p_{\widetilde G_t,\widetilde v_t}-p_{G_t,v_t})^2}{g_*}\,dx
 \le C't^{4b}.
\]
Equation~\eqref{eq:HellL2} supplies the matching lower bound.
The raw-moment discrepancy through degree $2b$ is also of order
$t^{2b}$, by the triangular heat-moment transformation and the
nonzero degree-$2b$ coefficient.

Since $Q$ has $k>k_0$ distinct atoms, $W_1(H,Q)>0$.
Rescaling gives
\[
 W_1(G_t,\widetilde G_t)=tW_1(Q,H),\qquad |\widetilde v_t-v_t|=t^2.
\]
Together with the discrepancy of order $t^{2k}$, these identities
exclude exponents larger than $1/(2k)$ and $1/k$ in the first
terms of the two minima in \eqref{eq:sharedunstructuredgap}.

For $k_0\ge2$, the true separation is
$\Delta=t\min_{i\ne j}|a_i-a_j|$ for all sufficiently small $t$.
If the inverse-gap powers in the second terms of
\eqref{eq:sharedunstructuredgap} could be replaced by $\alpha$
and $\beta$, respectively, this family would satisfy
\[
 t\lesssim t^{k/r-\alpha},\qquad
 t^2\lesssim t^{2k/r-\beta}.
\]
Letting $t\downarrow0$ forces $\alpha\ge k/r-1$ and
$\beta\ge2k/r-2$. We may take all true weights equal to $1/k_0$,
which meets every feasible lower bound $w_*$. The quadrature
weights are fixed and positive. Lemma~\ref{lem:embedding}
extends the construction to every fixed dimension with diagonal
covariance matrices.

\emph{Sharpness of mass recovery and occupancy.}
Fix $k_0\ge2$ and $0<\eta<1/2$. For the unrestricted model,
take $a_j=\lambda y_j$ in the preceding construction, where the
$y_j$ are distinct and the weights are fixed. As $\lambda\downarrow0$,
the $k$ quadrature nodes converge to the distinct nodes of the
$k$-point rule for $N(0,1)$. Indeed, the moments converge, the
limiting moment matrix is positive definite and the limiting
monic orthogonal polynomial has simple roots. Choose an interval
about zero containing at most one limiting node and no node on
its boundary. Fix $\lambda>0$ small enough that this interval
contains all $k_0$ balls of radius
$\eta\lambda\min_{i\ne j}|y_i-y_j|$ about the $a_j$, and at most
one fitted node. After rescaling by $t$, at least one true ball
is empty of fitted atoms. The deficit in that ball is bounded
below by $\min_jw_j>0$, whereas $\Delta\asymp t$ and both density
distances and the moment discrepancy have order $t^{2k}$.

Under the ordering $\widetilde\Sigma\succeq\Sigma$, use the same
quadrature calculation with $H=\delta_0$ and $b=k_0$ and exchange
the roles of the two laws. The truth now has the $k_0$ standard
Gaussian quadrature nodes scaled by $t$ about $\mu_*$, with common
variance $v_*-t^2$. The fit is a single Gaussian with mean $\mu_*$
and variance $v_*$. It occupies at most one true ball and is
admissible under the budget $k$. The quadrature defect and the
density expansion above give discrepancies of order $t^{2k_0}$
through moment degree $2k_0$ and in both density distances.

In either construction, replacing the relevant power $q$ by any
$\alpha<q$ would force the mass deficit to tend to zero and
would guarantee occupancy for all sufficiently small $t$, since
$t^q=o(\Delta^\alpha)$. Both contradictions persist under the
embedding of Lemma~\ref{lem:embedding}.
\end{proofbody}

\subsubsection{Proof of Corollary~\ref{cor:sharedfixed}}\label{proof:sharedfixed}
\begin{proofbody}
Take the fixed pair $(G_0,\Sigma_0)$ as the truth and
$(G,\Sigma)$ as the fit in the uniform comparisons. Set
$w_*=\min_jw_j^0$ and $\delta_0=\Delta_{\rm loc}(G_0)$.
Both are positive. When $k>k_0$, use the second term of each minimum in
\eqref{eq:sharedunstructuredgap} and absorb the powers of
$\delta_0^{-1}$ into the constant. For $k=k_0\ge2$, use
Theorem~\ref{thm:sharedglobal}. For $k=k_0=1$, use the
\hyperref[proof:singleton]{singleton calculation} in
Appendix~\ref{app:sharedglobal}. The same arguments apply to
moments through degree $2k$. Under Assumptions~\ref{ass:trueweights}
and~\ref{ass:trueseparation}, the same $w_*$ and $\delta_0$
work for the entire class.
\end{proofbody}

\section{Proofs for unshared covariances in the over-specified setting}\label{sec:freeoverfitproofs}

We use the same comparison of moments to separate entire clusters
in Appendix~\ref{app:assignedgroups} and to isolate a neighborhood
of one true atom in Appendix~\ref{app:freefits}.

For a finite signed measure $\nu$ on formal pairs and an integer
$s\ge0$, put
\[
 M_s(\nu)=\max_{|\alpha|\le s}
             \left|\int\poly_\alpha(z)\,\dd\nu(z)\right|.
\]
Thus $M_R(\widetilde F-F)=\mathfrak m_R(p_F,p_{\widetilde F})$ for
physical Gaussian parameters.

Consider a sequence of signed measures
$\nu=\sum_{i=1}^N v_i\delta_{z_i}$ on a fixed compact box.
Suppose that the labels $z_i$ converge in groups $J_\ell$ to
distinct limits $c_\ell$. Write
$\nu_\ell=\sum_{i\in J_\ell}v_i\delta_{z_i-c_\ell}$.
By Lemma~\ref{lem:groupmomentrecovery}, eventually
\begin{equation}\label{eq:isolatedlimitinggroups}
 M_{2N-2}(\nu)\asymp\sum_\ell M_{2|J_\ell|-2}(\nu_\ell).
\end{equation}
The same comparison applies to any union of these groups with its
own total number of labels. The constants may depend on the limiting
centers. The statement allows coincident labels and zero coefficients.

\subsection{Multi-cluster regime}\label{app:assignedgroups}

\subsubsection{Proof of Theorem~\ref{thm:overfitmulti}}\label{proof:overfitmulti}
\begin{proofbody}
We first isolate the moments of each cluster. This reduces
the comparison within a cluster to the bounds of
Theorems~\ref{thm:unstructured} and~\ref{thm:freeoverfitglobal},
proved independently in Appendices~\ref{sec:unstructuredproofs}
and~\ref{app:freefits}.

\emph{Separating the clusters.}
Let $\lambda_\ell$ be the restriction of $F$ to $\mathcal C_\ell$
minus the submeasure of $\widetilde F$ assigned to that cluster.
In particular, $\lambda_\ell$ is defined even if the fitted cluster
is empty. We claim that
\begin{equation}\label{eq:unsharedclusterisolate}
 \sum_\ell M_{T_\ell}(\lambda_\ell)
 \lesssim M_{2(K+k_0)-2}(F-\widetilde F)
 =\mathfrak m_{2(K+k_0)-2}(p_F,p_{\widetilde F}).
\end{equation}
For $L=1$ this is an identity. Suppose $L\ge2$ and take
a sequence violating the inequality by arbitrarily large factors.
In cluster $\ell$ use $s_\ell+K_\ell$ labels, placing unused
slots at true atoms with zero coefficients. By compactness,
pass to a subsequence on which all labels converge. Any two
labels in distinct clusters are at least $D_0/2$ apart.
Hence each group of labels with a common limit belongs to a
single cluster. One cluster may contain several such groups.

Apply \eqref{eq:isolatedlimitinggroups} first to all $K+k_0$
labels and then to the $s_\ell+K_\ell$ labels in each cluster.
The first comparison bounds the sum of the centered moment
norms of all limiting groups by the right side of
\eqref{eq:unsharedclusterisolate}, up to a constant. The second
bounds $M_{T_\ell}(\lambda_\ell)$ by the sum over the groups in
cluster $\ell$. Both comparisons hold with fixed constants
along the subsequence, a contradiction. This argument uses only
the fixed separation between clusters.

\emph{Conditional recovery.}
Degree zero in \eqref{eq:unsharedclusterisolate} gives the mass
bound in part~(i). Since $\omega_\ell\ge w_*$, a sufficiently
small moment discrepancy implies
$\widetilde\omega_\ell\ge\omega_\ell/2$. The identity
\[
 \omega_\ell(F_\ell-\widetilde F_\ell)
 =\lambda_\ell-(\omega_\ell-\widetilde\omega_\ell)\widetilde F_\ell
\]
and boundedness of the moments on $\Theta_p$ now give
\begin{equation}\label{eq:unsharedconditionalmoments}
 \mathfrak m_{T_\ell}(p_{F_\ell},p_{\widetilde F_\ell})
 \lesssim \mathfrak m_{2(K+k_0)-2}(p_F,p_{\widetilde F}).
\end{equation}
Each true conditional weight $w_j/\omega_\ell$ is at least
$w_*$. The capped separation of $F_\ell$ is $\Delta_\ell$.

If $K_\ell>s_\ell$, apply the moment bounds of
Theorem~\ref{thm:freeoverfitglobal} with counts
$s_\ell,K_\ell$. The identity
$T_\ell-2m_{\ell,*}=4(s_\ell-1)$ gives the two separation powers
in \eqref{eq:unsharedclusterjoint}--\eqref{eq:unsharedclustercov}.
By \eqref{eq:unsharedconditionalmoments}, the condition in
part~(ii) of the present theorem, in its moment version, implies
the corresponding condition for cluster $\ell$ after decreasing
$c_\eta$. The number $h_j$ and the ratios $q_{ji}$ are unchanged
by conditioning on the cluster. Applying
Theorem~\ref{thm:freeoverfitglobal}(iii) to the conditional measures
gives \eqref{eq:unsharedclustererrors}, including the improvement
when $h_j=1$.

If $K_\ell=s_\ell\ge2$, apply Theorem~\ref{thm:unstructured}.
For the matching in part~(ii) of that theorem take a radius
factor smaller than $\min\{\eta,1/4\}$. Under the moment condition
each of the $s_\ell$ disjoint balls then contains exactly one
fitted atom, and \eqref{eq:unstructuredcoordinates} gives the
linear displacement bounds. If $K_\ell=s_\ell=1$, the first
two raw moments determine the mean and covariance by Lipschitz
maps on the compact class. For sufficiently small discrepancy
the fitted atom therefore lies in the prescribed ball.

In all cases, to return to the original masses use
\[
 |W_j-w_j|
 \le \widetilde\omega_\ell
     \left|\frac{W_j}{\widetilde\omega_\ell}
              -\frac{w_j}{\omega_\ell}\right|
       +|\widetilde\omega_\ell-\omega_\ell|.
\]
For the first term use \eqref{eq:overfitresolutionfree} when
$K_\ell>s_\ell$ and the matched weight bound in
\eqref{eq:unstructuredcoordinates} when $K_\ell=s_\ell\ge2$.
The term vanishes for $K_\ell=s_\ell=1$ under the moment condition.
Together with \eqref{eq:unsharedclusterisolate} and
\eqref{eq:unsharedconditionalmoments}, this gives the stated
mass error. Choose $c_\eta$ small enough to make the error at
most $w_*/2$.

\emph{Global recovery.}
For each loss, couple the mass
$\omega_\ell\wedge\widetilde\omega_\ell$ within cluster $\ell$
using an optimal coupling of the corresponding conditional laws.
The remaining mass is
$\frac12\sum_\ell|\omega_\ell-\widetilde\omega_\ell|$.
Its cost is at most the diameter of the parameter space times
this mass. For moment discrepancies at most one, each term of
each minimum in part~(i) dominates the discrepancy, since
$T_\ell\ge2m_{\ell,*}$, $\Delta_\ell\le1$ and all discrepancy
exponents are at most one.
Thus the cluster mass error is absorbed in the transport bounds.
Above the fixed threshold for conditioning, compactness suffices.
Projection gives the bound for the mean marginal.
Lemma~\ref{lem:rawLtwo} gives both density versions, including
the thresholds.

\emph{Sharpness at a fixed truth.}
Take $\theta_j\in\mathcal C_\ell$ in the interior and
$2\le h_j\le m_{\ell,*}$. Apply the quadrature construction of
Appendix~\ref{proof:sharedquadrature} to this atom alone. For a
unit vector $e$ and the nodes $z_i$ and weights $q_i$ of
Lemma~\ref{lem:quadrature}, replace $w_j\delta_{\theta_j}$ by
\[
 w_j\sum_{i=1}^{h_j}q_i
   \delta_{(\mu_j+t z_i e,\,\Sigma_j-t^2ee^{\mathsf T})}.
\]
The cluster uses $s_\ell-1+h_j\le K_\ell$ slots. For small $t>0$
all new atoms are admissible and lie in the required neighborhood.
Both density distances are $O(t^{2h_j})$ by the cancellation
through degree $2h_j-1$ proved in that appendix. Adding the
unchanged components preserves this upper order by linearity
for $L^2$ and joint convexity of squared Hellinger distance.
The two conditional errors equal $t\sum_iq_i|z_i|$ and $t^2$,
respectively, with $\sum_iq_i|z_i|>0$.

For each $W_1$ loss the unchanged mass cancels by
Kantorovich--Rubinstein duality. Thus the two marginal losses
equal $w_j$ times the respective conditional errors, and the
joint loss is their sum. Choosing $h_j=\max_\ell m_{\ell,*}$
in a maximizing cluster proves the global assertion at a fixed
interior truth.

\emph{Sharpness as the separation decreases.}
For $s_\ell\ge2$, insert the pair of
Lemma~\ref{lem:allcountmatching} with counts $s_\ell,K_\ell$
at scale $t$ in cluster $\ell$ alone. Keep its mass fixed and
leave the other clusters unchanged. On the classes in part~(iii),
the pairs satisfy the weight and inter-cluster requirements.
All fitted atoms in the chosen cluster approach the same center
as its true atoms, so the allocation condition holds for small
$t$. We have $\Delta_\ell\asymp t$ and
$d(p_F,p_{\widetilde F})=O(t^{T_\ell})$. In particular, the fixed
threshold for conditional transport is met. The conditional
joint and mean losses have order $t$, and the covariance loss
has order $t^2$. A bound with factor
$\Delta_\ell^{-b}d(p_F,p_{\widetilde F})^a$ therefore requires
$b\ge aT_\ell-1$ for joint and mean transport and $b\ge aT_\ell-2$
for covariance transport. These are precisely the powers in
part~(ii), including the case $K_\ell=s_\ell$.
\end{proofbody}

\subsubsection{Proof of Proposition~\ref{prop:overfitscaled}}\label{proof:overfitscaled}
\begin{proofbody}
Under \eqref{eq:overfitscaledcenters}, each heat distance between
distinct true atoms lies between $a_*\delta$ and
$(2A+\sqrt{2A})\delta$. Thus, for the partition with $L=1$,
the capped minimum gap satisfies $\Delta_1\asymp\delta$.
Choose $\eta$ small enough that each fitted atom lies within
$\Delta_1/4$ of its assigned true atom. We may therefore use
the prescribed counts as upper bounds on the numbers of fitted
atoms in these disjoint balls.

\emph{Part (i).}
Apply the moment version of Theorem~\ref{thm:overfitmulti}(ii)
with $s_1=k_0$ and $K_1=K$, so that $T_1=T$. Since
$\Delta_1\asymp\delta$, the moment condition in the proposition
implies the one in the theorem for sufficiently small $c$.
The mass bounds give $W_j\ge w_j/2\ge w_*/2$ and, on summing
over $j$, \eqref{eq:scaledmass}. In \eqref{eq:unsharedclustererrors}
the actual number $h_j$ of distinct fitted atoms of positive mass
satisfies $1\le h_j\le m_j$. The ratio of the moment discrepancy
to $\Delta_1^T$ is at most one, so replacing $h_j$ by $m_j$
weakens the bounds. If $m_j=1$, then $h_j=1$ and the linear
mean bound applies. This proves \eqref{eq:scaledmean}
and \eqref{eq:scaledcov}.

\emph{Part (ii).}
Under covariance sharing, $\Delta_1$ is the capped minimum gap
between the true means. Decrease $\eta$ if necessary and complete
each group to $m_j$ slots by adding zero weights at $\mu_j$.
Proposition~\ref{prop:sharedallocation}(ii), with $L=1$, gives
the mass bounds with moment degree $2K$. Since $W_j\ge w_*/2$,
dividing the contribution of group $j$ in
\eqref{eq:sharedallocationspread} by $W_j$ gives
\[
 \sum_i q_{ji}\|\widetilde\mu_{ji}-\mu_j\|_2^{2r_-}
 +\|\widetilde\Sigma-\Sigma\|_F^{r_-}
 \lesssim \delta^{2r_-}
 \frac{\mathfrak m_{2K}(p_{G,\Sigma},p_{\widetilde G,\widetilde\Sigma})}
      {\delta^{2K}}.
\]
Apply Jensen's inequality to the first term. Since $r_-\le m_j$
and the ratio on the right is at most one, the resulting bounds
imply \eqref{eq:scaledmean} and \eqref{eq:scaledcov} at degree $2K$.
For $m_j=1$, the only fitted mean is the group centroid, so
\eqref{eq:sharedallocationcentroid} gives the linear bound.

Finally, $W_1(G,\widetilde G)\le W_{2r_-}(G,\widetilde G)$.
Thus \eqref{eq:sharedallocationspread} also yields
\eqref{eq:scaledshared}, with the improvement in
\eqref{eq:sharedassignedlinear} when every $m_j=1$.
Lemma~\ref{lem:rawLtwo} gives both density versions after
adjusting the constants in the bounds and thresholds.
\end{proofbody}

\subsection{Unstructured regime}\label{app:freefits}

\subsubsection{Recovering moments in one neighborhood}
In Proposition~\ref{prop:overfitscaled}, the diameter of the true
support is comparable to its minimum separation. In the unstructured
regime, their ratio can be arbitrarily large. The next lemma
recovers the moments of a group inside a ball provided that the
remaining atoms lie outside a slightly larger ball.

For a formal pair $z=(a,B)$ and $t>0$, write
$D_tz=(ta,t^2B)$. By \eqref{eq:mdheatpoly},
$\poly_\alpha(D_tz)=t^{|\alpha|}\poly_\alpha(z)$.

\begin{lemma}[Moments of a group isolated at a given scale]\label{lem:isolatedgroup}
Fix $0<a<b<1$ and a compact box of formal pairs. Let
$\nu=\sum_{i=1}^{N}v_i\delta_{z_i}$, where the $z_i$ lie in this box
and the $v_i$ are real. Labels may coincide. Let $I$ contain the
index $i_0$, put $c=z_{i_0}$, and suppose that for some $0<h\le1$,
\[
 \rho(z_i,c)\le ah\quad(i\in I),\qquad
 \rho(z_i,c)\ge bh\quad(i\notin I).
\]
Then
\begin{equation}\label{eq:isolatedgroup}
 \max_{|\alpha|\le 2|I|-2}
 \left|\sum_{i\in I}v_i\poly_\alpha\bigl(D_{1/h}(z_i-c)\bigr)\right|
 \le C h^{-(2N-2)} M_{2N-2}(\nu).
\end{equation}
The constant depends only on the box, $p,N,a,b$.
\end{lemma}

\begin{proof}
We prove \eqref{eq:isolatedgroup} by induction on $N$. If $I$ contains
all labels, expanding the generating function after translation by
$-c$ expresses every moment of degree $j$ as a bounded linear
combination of moments through degree $j$. The dilation then
multiplies that moment by $h^{-j}$. This proves the assertion for
the full set, including $N=1$.

Suppose $I$ is proper. Put
\[
 s=\max\{h,\,1\wedge\operatorname{diam}_\rho\{z_1,\ldots,z_N\}\},
 \qquad z_i'=D_{1/s}(z_i-c),\qquad h'=h/s.
\]
The $z_i'$ lie in a fixed compact box, and their heat diameter is
at least $b$. Indeed, if $s=h$ an exterior label has distance at
least $b$ from the origin. Otherwise the diameter is at least one.
The left side of \eqref{eq:isolatedgroup} is unchanged in the primed
coordinates. Translation and dilation give
\[
 M_{2N-2}\left(\sum_i v_i\delta_{z_i'}\right)
 \le C s^{-(2N-2)} M_{2N-2}(\nu).
\]
Since $(h')^{-(2N-2)}s^{-(2N-2)}=h^{-(2N-2)}$, it suffices to
prove the comparison on this new box with diameter bounded below.

If the comparison failed there, we could choose, for every $n$,
a configuration violating \eqref{eq:isolatedgroup} with $C=n$.
Drop the primes and pass to a subsequence with fixed $I,i_0$,
convergent labels and convergent scales. There are at least two
distinct limiting centers. Denote their groups by $J_\ell$ and
their translated measures by $\nu_\ell$ as in \eqref{eq:isolatedlimitinggroups}.

If $h$ has a positive limit, no limiting group can meet both
$I$ and its complement, since the two sets are separated by at
least $(b-a)h$. Hence $I$ is a union of whole limiting groups.
The upper bound in \eqref{eq:isolatedlimitinggroups} for that union and the
lower bound for the full list give
\[
 M_{2|I|-2}\left(\sum_{i\in I}v_i\delta_{z_i}\right)
 \le C\sum_{\ell:J_\ell\subseteq I}M_{2|J_\ell|-2}(\nu_\ell)
 \le C' M_{2N-2}(\nu).
\]
Centering and scaling now cost a bounded factor.

If $h\to0$, all labels of $I$ lie in the one limiting group
$J$ containing $i_0$. Other labels may belong to $J$ as well.
Since $|J|<N$, the induction hypothesis for its translated
measure $\nu_J$ bounds the left side of \eqref{eq:isolatedgroup} by
\[
 C h^{-(2|J|-2)} M_{2|J|-2}(\nu_J)
 \le C' h^{-(2N-2)} M_{2N-2}(\nu),
\]
where we used \eqref{eq:isolatedlimitinggroups} and $h\le1$. Either case contradicts
the chosen sequence. In particular, no uniform lower bound on the
distances between distinct limiting centers is needed.
\end{proof}

\subsubsection{Proof of Theorem~\ref{thm:freeoverfitglobal}}\label{proof:freeoverfitglobal}
\begin{proofbody}
We prove parts~(ii) and~(iii) in Steps~1 and~2, respectively.
In Step~3 we use the displacement estimates from Step~2 to
control transport within each ball and bound the remaining cost
separately. This proves part~(i).

We prove the inequalities for the raw moments. Lemma~\ref{lem:rawLtwo} gives
$\mathfrak m_R(p_F,p_{\widetilde F})\le C d(p_F,p_{\widetilde F})$
for both choices of $d$, so the density versions follow by changing
the constants, including the one in the threshold.

\textit{Step 1. Mass recovery and occupancy.}
Fix $0<\eta<1/2$ and take the balls in part~(ii).
The signed measure $F-\widetilde F$ has at most $k_0+k$ support
points. By \eqref{eq:cancelcostupper} and
Lemma~\ref{lem:globalheatmoment} with $N=k_0+k$, its heat moments
through degree $R$ control the transport cost of order $R$.
By \eqref{eq:mdheatpoly}, these moments are the differences of
the corresponding raw moments of the two mixtures.
Lemma~\ref{lem:transportpartition} therefore gives
\begin{equation}\label{eq:freeoverfitballmass}
 W_0+\sum_j|W_j-w_j|
 \le 2(\eta\Delta)^{-R} W_{R,\rho}(F,\widetilde F)^R
 \le C_\eta \Delta^{-R}\mathfrak m_R(p_F,p_{\widetilde F}).
\end{equation}
This proves \eqref{eq:overfitresolutionfree} without any lower
bound on the weights. For use in Step~2, \eqref{eq:partitionwithin}
also gives
\begin{equation}\label{eq:overfitresolutionwithin}
 \sum_j\sum_{i\in I_j}\widetilde w_i
          \rho(\widetilde\theta_i,\theta_j)^R
 \le W_{R,\rho}(F,\widetilde F)^R
 \le C\mathfrak m_R(p_F,p_{\widetilde F}).
\end{equation}

Now assume $w_j\ge w_*$ for all $j$. When
$\mathfrak m_R(p_F,p_{\widetilde F})\le c_\eta\Delta^R$ and
$c_\eta$ is sufficiently small, the right side of
\eqref{eq:freeoverfitballmass} is at most $w_*/2$. Thus each
ball has mass at least $w_j/2$. Since the balls are disjoint,
$m_j\ge1$ and $\sum_j m_j\le k$, giving $m_j\le k-k_0+1$
and $\min_jm_j\le\lfloor k/k_0\rfloor$.

\textit{Step 2. Componentwise parameter recovery.}
Fix $j$ with $m_j\ge1$.
We first prove
\begin{equation}\label{eq:freeoverfitballpower}
 \sum_{i\in I_j}\widetilde w_i
   \left(\frac{\rho(\widetilde\theta_i,\theta_j)}{\Delta}\right)^{2m_j}
 \le C_\eta\Delta^{-R}\mathfrak m_R(p_F,p_{\widetilde F}).
\end{equation}
Fitted atoms can lie arbitrarily close to the boundary of the ball. Divide $[\eta/2,\eta]$ into $k+1$ equal subintervals.
At least one open subinterval $(a,b)$ contains none of the at most
$k$ numbers $\rho(\widetilde\theta_i,\theta_j)/\Delta$. There are
only $k+1$ possible choices of $(a,b)$, so Lemma~\ref{lem:isolatedgroup}
can be used with a common constant.

Set $J=\{i:\rho(\widetilde\theta_i,\theta_j)\le a\Delta\}$ and
$\ell=|J|$. For $i\in I_j\setminus J$ we have
$\rho(\widetilde\theta_i,\theta_j)>a\Delta\ge\eta\Delta/2$.
Hence \eqref{eq:overfitresolutionwithin} gives
\begin{equation}\label{eq:freeoverfitannulus}
 \sum_{i\in I_j\setminus J}\widetilde w_i
 \le \left(\frac{2}{\eta\Delta}\right)^R W_{R,\rho}(F,\widetilde F)^R
 \le C_\eta\Delta^{-R}\mathfrak m_R(p_F,p_{\widetilde F}).
\end{equation}
This bounds their contribution to \eqref{eq:freeoverfitballpower}, since
the normalized distances are at most $\eta<1$.

If $\ell=0$, we are done. Otherwise apply Lemma~\ref{lem:isolatedgroup} to the
labels of $\widetilde F-F$ with $h=\Delta$, center $\theta_j$ and
selected labels given by the true atom $j$ and the $\ell$ fitted atoms
in $J$. Every other true atom is at distance at least $\Delta$.
There are at most $k_0+k$ labels in total. With
$z_i=D_{1/\Delta}(\widetilde\theta_i-\theta_j)$, the positive
degrees in \eqref{eq:isolatedgroup} give
\begin{equation}\label{eq:freeoverfitinner}
 \max_{1\le|\alpha|\le 2\ell}
 \left|\sum_{i\in J}\widetilde w_i\poly_\alpha(z_i)\right|
 \le C_\eta \Delta^{-R}\mathfrak m_R(p_F,p_{\widetilde F}).
\end{equation}
Indeed, the centered true atom is zero in every positive degree.
Replace its mass $w_j$ by $\sum_{i\in J}\widetilde w_i$ in the
centered comparison. This makes moment zero vanish and leaves
\eqref{eq:freeoverfitinner} unchanged.

The resulting signed measure
$\sum_{i\in J}\widetilde w_i(\delta_{z_i}-\delta_0)$ has at most
$\ell+1$ support points in a fixed box. Its negative part is supported at the origin.
Every nonzero displacement must therefore be transported to the
origin. Lemma~\ref{lem:globalheatmoment} with support budget
$\ell+1$ and \eqref{eq:freeoverfitinner} give
\[
 \sum_{i\in J}\widetilde w_i\,\rho(z_i,0)^{2\ell}
 \le C_\eta \Delta^{-R}\mathfrak m_R(p_F,p_{\widetilde F}).
\]
Since $\rho(z_i,0)\le a<1$ and $\ell\le m_j$, increasing the power to
$2m_j$ can only decrease this sum. Combining with \eqref{eq:freeoverfitannulus}
proves \eqref{eq:freeoverfitballpower}.

Divide \eqref{eq:freeoverfitballpower} by $W_j\ge w_*/2$. In the original
coordinates the mean displacement is at most $\rho$ and
the covariance displacement is at most $\rho^2$. The power
mean inequality now gives \eqref{eq:freeoverfitgroupmean} and \eqref{eq:freeoverfitgroupcov}.
For $m_j=1$, if the sole fitted atom belongs to $J$, the first
moments in \eqref{eq:freeoverfitinner} directly control its weighted mean
offset divided by $\Delta$. If it lies outside $J$, use
\eqref{eq:freeoverfitannulus} and its offset bound $\eta\Delta$. Thus the
mean exponent improves to one in either case.

\textit{Step 3. Joint and marginal transport.}
For this step fix $\eta=1/4$. In the small-error range of Step~1,
let $\pi$ minimize the heat transport cost of power $R$ between
$F$ and $\widetilde F$. For pairs at distance less than $\eta\Delta$,
the fitted endpoint lies in the ball of the true endpoint. Since
$m_j\le m_*$, \eqref{eq:freeoverfitballpower} gives
\[
 \begin{aligned}
 \int_{\rho<\eta\Delta}\rho^{2m_*}\,\dd\pi
 &\le \Delta^{2m_*}\sum_j\sum_{i\in I_j}\widetilde w_i
  \left(\frac{\rho(\widetilde\theta_i,\theta_j)}{\Delta}\right)^{2m_j}\\
 &\le C\Delta^{2m_*-R}\mathfrak m_R(p_F,p_{\widetilde F}).
 \end{aligned}
\]
On the remaining pairs, $2m_*\le R$ implies
\[
 \int_{\rho\ge\eta\Delta}\rho^{2m_*}\,\dd\pi
 \le (\eta\Delta)^{2m_*-R} W_{R,\rho}(F,\widetilde F)^R
 \le C\Delta^{2m_*-R}\mathfrak m_R(p_F,p_{\widetilde F}).
\]
In particular, an atom outside all the balls causes no additional
loss of a power of $\Delta$. Taking the infimum at power $2m_*$
and using $R-2m_*=4(k_0-1)$ proves \eqref{eq:freeoverfitgapheat} in this range.

For $\mathfrak m_R(p_F,p_{\widetilde F})>c_\eta\Delta^R$, monotonicity
of Wasserstein distances and the order-$R$ cost bound in Step~1 give
\[
 W_{2m_*,\rho}(F,\widetilde F)^{2m_*}
 \le C\mathfrak m_R(p_F,p_{\widetilde F})^{2m_*/R}
 \le C'\Delta^{2m_*-R}\mathfrak m_R(p_F,p_{\widetilde F}).
\]

This proves \eqref{eq:freeoverfitgapheat} for all errors. Apply
Lemma~\ref{lem:heatlosscomparison} at order $R$ to the cost bound
in Step~1 and at order $2m_*$ to \eqref{eq:freeoverfitgapheat}.
Since $R-2m_*=4(k_0-1)$, taking the smaller bound for each loss
gives \eqref{eq:freeoverfitgapjoint} and \eqref{eq:freeoverfitgapcov}.

\textit{Step 4. Sharpness of the separation powers.}
Let $k_0\ge2$. Apply Lemma~\ref{lem:allcountmatching} with
$k_+=k_0$ and $k_-=k$. For an interior pair $(m,v_c)\in\Theta_1$,
let $F_t$ and $\widetilde F_t$ be the images of the two normalized
measures under $(a,b)\mapsto(m+ta,v_c+t^2b)$. For small $t>0$,
$\Delta_{\rm par}(F_t)\asymp t$. By
\eqref{eq:allcountdensity}--\eqref{eq:allcountcov}, the density,
mean and covariance distances have orders $t^R$, $t$ and $t^2$,
respectively. By \eqref{eq:allcountmoments}, the first nonzero
moment difference occurs at degree $R$, where the map multiplies
it by $t^R$. Thus the raw-moment discrepancy through degree $R$
is also of order $t^R$. Lemma~\ref{lem:embedding} extends this
construction to every fixed dimension.
Both $W_1^{\rm par}$ and $W_{2m_*,\rho}$ are at least the mean
transport distance. Thus a bound of the form
$\Delta^{-\alpha}d(p_F,p_{\widetilde F})^{1/(2m_*)}$ for the mean
or joint error would require $t\lesssim t^{R/(2m_*)-\alpha}$.
Similarly the covariance error would require
$t^2\lesssim t^{R/m_*-\beta}$ at power $\Delta^{-\beta}$. Hence
\[
 \alpha\ge\frac{R}{2m_*}-1=\frac{2(k_0-1)}{m_*},
 \qquad
 \beta\ge\frac{R}{m_*}-2=\frac{4(k_0-1)}{m_*}.
\]
The heat distance $W_{2m_*,\rho}(F_t,\widetilde F_t)$ is of
order $t$, requiring an inverse separation power at least
$R-2m_*$ for its $2m_*$th power. The weights in the construction
are fixed and positive. These comparisons apply to any weight
floor no larger than the smallest true weight in the example.

\textit{Step 5. Sharpness of mass recovery and occupancy.}
The two normalized supports in Step~4 are disjoint. Otherwise
their nonzero signed difference would have at most $k_0+k-1$
distinct pairs. Adding a common variance large enough to make
all variances positive preserves moment matching through degree
$R-1$ and the nonzero difference at degree $R$. Yet
Lemma~\ref{lem:zeros} would detect the difference by degree
$2(k_0+k-1)-2<R-1$, contradicting \eqref{eq:allcountmoments}.

Fix $0<\eta<1/2$ smaller than the minimum heat distance between
the two normalized supports divided by the minimum true heat
gap. The map in Step~4 multiplies all heat distances
by $t$. Thus, for small $t$, every ball of radius $\eta\Delta$
around a true atom is empty of fitted atoms. In particular,
$W_0+\sum_j|W_j-w_j|=2$. Both density distances and the moment
discrepancy are of order $t^R$, and $\Delta\asymp t$. Any smaller
power in \eqref{eq:overfitresolutionfree} would force the left
side to vanish. Any smaller power in the occupancy condition
would force every ball to contain a fitted atom. This argument
establishes sharpness for mass and occupancy, leaving open the
optimal powers for the conditional displacements at prescribed
counts.
\end{proofbody}

\subsubsection{Proof of Corollary~\ref{cor:fixedtruth}}\label{proof:fixedtruth}
\begin{proofbody}
Take $w_*$ to be the smallest weight of $F_0$. For $k>k_0$,
apply Theorem~\ref{thm:freeoverfitglobal}(i) and absorb the powers
of $\Delta_{\rm par}(F_0)^{-1}$ into the constants. This gives
\eqref{eq:fixedtruthheat} and \eqref{eq:fixedtruthordinary}.
For $k=k_0\ge2$, the linear bounds follow from
Theorem~\ref{thm:unstructured}(i). For $k=k_0=1$, they follow
from the \hyperref[proof:singleton]{singleton calculation} in
Appendix~\ref{app:sharedglobal}. Assumptions~\ref{ass:trueweights}
and~\ref{ass:trueseparation} make these constants uniform.

\emph{Sharpness.}
For $k>k_0$, split one interior atom of $F_0$ into $m_*$ atoms
as in the proof of Theorem~\ref{thm:overfitmulti}(iii) in
Appendix~\ref{proof:overfitmulti}. All other atoms stay fixed,
so only the chosen atom needs to be interior. At scale $t>0$
sufficiently small, the resulting measure $F_t$ has
$k_0-1+m_*=k$ distinct atoms. The quadrature cancellation in
Appendix~\ref{proof:sharedquadrature} and the comparison in
Lemma~\ref{lem:rawLtwo} give
\[
 \mathfrak m_R(p_{F_t},p_{F_0})\lesssim d(p_{F_t},p_{F_0})
 \lesssim t^{2m_*},\qquad
 W_1(G_{F_t},G_{F_0})\asymp t,\qquad
 W_1(V_{F_t},V_{F_0})\asymp t^2.
\]
The marginal orders follow from the same split since the unchanged
mass cancels by Kantorovich--Rubinstein duality. Both joint
transport and $W_{q,\rho}$ for every $q\ge1$ dominate the mean
marginal loss. Hence a heat power $q<2m_*$ would imply
$t^q\lesssim t^{2m_*}$ as $t\downarrow0$. The two marginal
orders likewise exclude any increase in the exponents of
\eqref{eq:fixedtruthordinary}.
\end{proofbody}

\section{Proofs of statistical estimation rates and minimax lower bounds}\label{sec:statproofs}

We first record the testing inequalities and the empirical moment
bounds used throughout Section~\ref{sec:statistics}. Appendices~\ref{app:sharedexactrisks}--\ref{app:freeextrarisks}
give the proofs for the four covariance and fitting
settings in the same order as the statements. In each we treat
the upper bounds and the corresponding lower bounds together.
Appendix~\ref{app:densitytransfer} explains how to obtain parameter
rates from density estimates. Appendix~\ref{app:net} gives a
finite-net likelihood estimator to which this argument applies.

\subsection{Elementary information inequalities}

The following lemma records the information bounds with the
Hellinger normalization used in this paper. General testing and
minimax theory are presented in \citet[Chapter~2]{tsybakov2009}.

\begin{lemma}[Information and testing comparisons]\label{lem:information}
For probability measures $P,Q$ with densities $p,q$, write
$\TV(P,Q)=\frac12\int|p-q|$ and $\KL(p,q)=\int p\log(p/q)$.
Then
\begin{equation}\label{eq:informationbounds}
 2h^2(p,q)\le\KL(p,q),\qquad
 \TV(P,Q)\le\sqrt{2}\,h(p,q).
\end{equation}
For the corresponding product measures,
\begin{equation}\label{eq:productTV}
 \TV(P^{\otimes n},Q^{\otimes n})\le\sqrt{2n}\,h(p,q),
 \qquad n\ge1.
\end{equation}
Let $T_0,T_1$ belong to a metric space with metric $d_T$ and
distance $a=d_T(T_0,T_1)>0$, and let $P_0,P_1$ be the
corresponding one-observation laws. For every measurable estimator
$\widehat T$ based on $n$ observations and every $r>0$,
\begin{equation}\label{eq:LeCamderived}
 \max_{i=0,1}\E_{P_i^{\otimes n}}d_T(\widehat T,T_i)^r
 \ge\frac{a^r}{2^{r+1}}
       \{1-\TV(P_0^{\otimes n},P_1^{\otimes n})\}.
\end{equation}
In particular, if the total variation distance between the sample
laws is at most $1/2$, the lower bound is $a/8$ for $r=1$ and
$a^2/16$ for $r=2$.

Finally, let $\vartheta=(w_i,\mu_i,\Sigma_i)_i$ and
$\vartheta'=(w_i',\mu_i',\Sigma_i')_i$ be two labeled Gaussian
mixtures with the same number of slots and parameters in
$\Theta_p$. The weights may vanish and the component parameters
may coincide. For a constant $C$ depending only on $\Theta_p$,
we have
\begin{equation}\label{eq:sqrtweighthellinger}
 h^2(p_\vartheta,p_{\vartheta'})
 \le \frac12\sum_i(\sqrt{w_i}-\sqrt{w_i'})^2
   +C\sum_i\sqrt{w_iw_i'}\,
       \{\|\mu_i-\mu_i'\|_2^2+\|\Sigma_i-\Sigma_i'\|_F^2\}.
\end{equation}
Thus the mixture density is Lipschitz in the square roots of the
weights and the component parameters under Hellinger distance.
\end{lemma}

\begin{proof}
Jensen's inequality gives
$\KL(p,q)\ge-2\log\int\sqrt{pq}\ge 2h^2(p,q)$.
Factoring $p-q$ as $(\sqrt p-\sqrt q)(\sqrt p+\sqrt q)$ and
applying Cauchy--Schwarz gives the second bound in
\eqref{eq:informationbounds}. Since the Hellinger affinity
multiplies under products,
\[
 h^2(P^{\otimes n},Q^{\otimes n})
 =1-\{1-h^2(p,q)\}^n\le n h^2(p,q),
\]
which proves \eqref{eq:productTV}.

For \eqref{eq:LeCamderived}, let $A$ be the event that
$\widehat T$ is closer to $T_1$ than to $T_0$. On $A$ the
distance to $T_0$ is at least $a/2$, and on $A^c$ the same
holds for $T_1$. The sum of the two risks is therefore at least
\[
 (a/2)^r\{P_0^{\otimes n}(A)+P_1^{\otimes n}(A^c)\}
 \ge (a/2)^r\{1-\TV(P_0^{\otimes n},P_1^{\otimes n})\}.
\]
The larger risk is at least half this sum.

For \eqref{eq:sqrtweighthellinger}, let $f_i$ and $g_i$ be the
component densities in slot $i$ of the two mixtures. Pointwise
Cauchy--Schwarz gives
$\sqrt{p_\vartheta p_{\vartheta'}}\ge
\sum_i\sqrt{w_iw_i'}\sqrt{f_i g_i}$. Integrating yields
\[
 h^2(p_\vartheta,p_{\vartheta'})
 \le \frac12\sum_i(\sqrt{w_i}-\sqrt{w_i'})^2
       +\sum_i\sqrt{w_iw_i'}\,h^2(f_i,g_i).
\]
To bound the last term, let $\lambda_1,\ldots,\lambda_p$ be the
eigenvalues of $(\Sigma_i')^{-1/2}\Sigma_i(\Sigma_i')^{-1/2}$.
Integrating the Gaussian log density ratio gives
\[
 2\KL(f_i,g_i)
 =(\mu_i-\mu_i')^{\mathsf T}(\Sigma_i')^{-1}(\mu_i-\mu_i')
    +\sum_{j=1}^p(\lambda_j-1-\log\lambda_j).
\]
On the fixed compact interval of possible eigenvalues,
$x-1-\log x\lesssim(x-1)^2$. Since
$\sum_j(\lambda_j-1)^2\le
\underline v^{-2}\|\Sigma_i-\Sigma_i'\|_F^2$,
\eqref{eq:informationbounds} gives the desired comparison.
\end{proof}

\subsection{Moment estimation and density risk}\label{app:momentrisks}

\subsubsection{Proof of Proposition~\ref{prop:momentest}}\label{proof:momentest}
\begin{proofbody}
\textit{Step 1. Construct a measurable approximate minimizer.}
Let $\mathcal I_R=\{\alpha\in\mathbb N_0^p:1\le|\alpha|\le R\}$.
This is a fixed finite set. Define
\[
 \widehat m_\alpha=\frac1n\sum_{j=1}^nX_j^\alpha,\qquad
 m_\alpha^0=\E X_1^\alpha,\qquad
 Z_n=\max_{\alpha\in\mathcal I_R}
                           |\widehat m_\alpha-m_\alpha^0|.
\]
On the stipulated compact parameter class $\mathcal K$, set
$Q_n(\vartheta)=\max_{\alpha\in\mathcal I_R}
|m_\alpha(\vartheta)-\widehat m_\alpha|$.
Each Gaussian moment is a continuous polynomial in the parameter
coordinates. Choose a countable dense subset
$\{\vartheta_j:j\ge1\}$ of $\mathcal K$. Continuity gives
$\inf_{\mathcal K}Q_n=\inf_{j\ge1}Q_n(\vartheta_j)$. The right
side is measurable because it is the infimum of countably many
measurable random variables. Define the estimator by the first
index $j$ satisfying
$Q_n(\vartheta_j)\le\inf_iQ_n(\vartheta_i)+n^{-1}$.
Such an index exists by the definition of infimum. For each $j$, its selection event is the intersection of this
measurable event with the complements of the finitely many earlier
selection inequalities. The selected index, and hence the estimator,
is measurable. If a deterministic feasible class depends on $n$,
make this selection separately for each $n$. The estimates below
use only the common physical parameter bounds and fixed moment
degree, so their constants remain uniform over such classes.

The same deterministic comparison holds for every measurable
approximate minimizer, not only the one just constructed. Since
the truth is feasible and $Q_n(\vartheta_0)=Z_n$,
\begin{align*}
 \mathfrak m_R(p_{\widehat\vartheta_n},p_{\vartheta_0})
 &\le Q_n(\widehat\vartheta_n)+Z_n\\
 &\le\inf_{\vartheta\in\mathcal K}Q_n(\vartheta)+n^{-1}+Z_n\\
 &\le Q_n(\vartheta_0)+n^{-1}+Z_n=2Z_n+n^{-1}.
\end{align*}
Moment zero is identically one and needs no estimation. This
comparison reduces every risk assertion to a bound on $Z_n$.

\textit{Step 2. Bound the empirical error and all its fixed even moments.}
 Fix an integer $s\ge1$
and an index $\alpha\in\mathcal I_R$, and put
$Y_i=X_i^\alpha-m_\alpha^0$. Uniform Gaussian moments through
degree $2sR$ imply a finite bound
$\sup_{\vartheta_0\in\mathcal K}\E|Y_i|^{2s}\le M_s$.
Indeed, $|a-b|^{2s}\le2^{2s-1}(|a|^{2s}+|b|^{2s})$
and Jensen's inequality bound this centered moment by
$2^{2s}\E|X_i^\alpha|^{2s}$. There are only finitely many
$\alpha$, so the same $M_s$ can be used for all of them.

Expand the even power as a finite sum over ordered index tuples:
\[
 \E\left|\sum_{i=1}^nY_i\right|^{2s}
   =\sum_{i_1,\ldots,i_{2s}=1}^n
                       \E(Y_{i_1}\cdots Y_{i_{2s}}).
\]
A summand vanishes whenever an index occurs exactly once, by
independence and $\E Y_i=0$. Every remaining tuple contains at
most $s$ distinct indices. If its multiplicities are
$m_1,\ldots,m_q\ge2$, with $\sum_{a=1}^q m_a=2s$, then
independence and H\"older's inequality give
\[
 \left|\E(Y_{i_1}\cdots Y_{i_{2s}})\right|
 \le\prod_{a=1}^q \E|Y_1|^{m_a}
 \le\prod_{a=1}^q M_s^{m_a/(2s)}=M_s.
\]
There are at most $n^q q^{2s}$ ordered tuples involving
$q$ distinct indices: first choose an ordered list of the indices,
then assign one list entry to each position. This overcounts
tuples and is therefore an upper bound. Summing over
$1\le q\le s$ gives at most $s^{2s+1}n^s$ tuples for
$n\ge1$. It follows that
\[
 \E|\widehat m_\alpha-m_\alpha^0|^{2s}
       \le M_s s^{2s+1}n^{-s}.
\]
By the definition of $Z_n$, the inequality
$Z_n^{2s}\le\sum_{\alpha\in\mathcal I_R}
|\widehat m_\alpha-m_\alpha^0|^{2s}$ gives
$\E Z_n^{2s}\le C_s n^{-s}$. The deterministic bound
$\mathfrak m_R(p_{\widehat\vartheta_n},p_{\vartheta_0})\le2Z_n+n^{-1}$ and the same two-term power
inequality now imply \eqref{eq:momenthighrisk}, since
$n^{-2s}\le n^{-s}$. The constant is uniform over the truth and is allowed to depend
on $s$. In particular, Markov's inequality gives, for every $K>0$,
\[
 \sup_{\vartheta_0\in\mathcal K}
 \Pr_{\vartheta_0}\{\sqrt n\,\mathfrak m_R(p_{\widehat\vartheta_n},p_{\vartheta_0})>K\}
 \le C_sK^{-2s}.
\]

\textit{Step 3. One Gaussian.}
For $k=1$ the two covariance models coincide. The
\hyperref[proof:singleton]{singleton calculation} in
Appendix~\ref{app:sharedglobal} gives, on every sample,
\[
 \|\widehat\mu_n-\mu_0\|_2+\|\widehat\Sigma_n-\Sigma_0\|_F
 \le C\mathfrak m_2(p_{\widehat\vartheta_n},p_{\vartheta_0}).
\]
By \eqref{eq:momenthighrisk} with $R=2$ and $s=1$, the left
side has expectation at most $Cn^{-1/2}$, uniformly over the
parameter class. Markov's inequality gives the probability bound,
and \eqref{eq:ordinarytoheat} with $q=2$ gives the same expectation
bound for the squared heat distance.
\end{proofbody}

\subsubsection{Proof of Corollary~\ref{cor:densityLtwo}}\label{proof:densityLtwo}
\begin{proofbody}
\textit{Step 1. Upper bound.}
Take $R=2k$ under sharing and $R=4k-2$ otherwise. By
\eqref{eq:momenthighrisk} with $s=1$,
$\E\mathfrak m_R(\widehat p_n,p_{\vartheta_0})^2\le C/n$.

The density difference is a signed sum of at most $2k$ Gaussian
terms. Under sharing, Lemma~\ref{lem:sharedpowered} gives
$\mathfrak m_{4k-2}(\widehat p_n,p_{\vartheta_0})\le
 C\mathfrak m_{2k}(\widehat p_n,p_{\vartheta_0})$.
In either model, the moment differences through degree $4k-2$
are bounded by $C\mathfrak m_R(\widehat p_n,p_{\vartheta_0})$.
Lemma~\ref{lem:finiteLtwo}, with $N=2k$ and $s=0$, therefore yields
$\|\widehat p_n-p_{\vartheta_0}\|_2\le C\mathfrak m_R(\widehat p_n,p_{\vartheta_0})$ pointwise
for every sample. Taking squared expectations proves
\eqref{eq:densityLtworisk}. For every $A>0$, Markov's inequality
also gives
\[
 \sup_{\vartheta_0\in\mathcal K}
 \Pr_{\vartheta_0}\{\sqrt n\|\widehat p_n-p_{\vartheta_0}\|_2>A\}
 \le C/A^2,
\]
which is the asserted uniform stochastic order. Measurability is
supplied by the countable-dense-set construction in
Proposition~\ref{prop:momentest}. To check the density map, every
density in the box obeys
\[
 p_\vartheta(x)\le B_p
 \exp\left\{-\frac{(\|x\|_2-M)_+^2}{2\overline v}\right\},
 \qquad B_p=(2\pi\underline v)^{-p/2}.
\]
Indeed, $\det\Sigma\ge\underline v^p$ and
$(x-\mu)^{\mathsf T}\Sigma^{-1}(x-\mu)
\ge\|x-\mu\|_2^2/\overline v
\ge(\|x\|_2-M)_+^2/\overline v$ for every component;
convex combination preserves the bound. Its right side has an
integrable square. Pointwise continuity of the Gaussian density and
dominated convergence therefore make the density map continuous
into $L^2$, including at zero weights. Its composition with the
measurable parameter estimator is consequently $L^2$-valued measurable.
The same construction on either full class gives the upper bound
in \eqref{eq:densityLtwominimax}.

\textit{Step 2. Prove the matching lower bound within a Gaussian submodel.}
Fix $v_0\in(\underline v,\overline v)$ and let
$p_t(x)=\ph_p(x;te_1,v_0I_p)$, where $e_1$ is the first
coordinate vector. Choose $t_0>0$ so that all means $te_1$ with
$|t|\le t_0$ belong to the parameter box. These singleton
densities belong to both full classes for every $k\ge1$.
Completing the square in the Gaussian products gives
\[
 \int\sqrt{p_t p_0}=e^{-t^2/(8v_0)},\qquad
 \int p_t p_0=(4\pi v_0)^{-p/2}e^{-t^2/(4v_0)},\qquad
 \int p_t^2=\int p_0^2=(4\pi v_0)^{-p/2}.
\]
For example,
$\|x-te_1\|^2+\|x\|^2
=2\|x-(t/2)e_1\|^2+t^2/2$; substitution into each product
reduces the integral to a normalized centered Gaussian.
Thus, in our convention for Hellinger distance,
\[
 h^2(p_t,p_0)=1-e^{-t^2/(8v_0)}\le\frac{t^2}{8v_0},\qquad
 a_t^2:=\|p_t-p_0\|_2^2
 =2(4\pi v_0)^{-p/2}\{1-e^{-t^2/(4v_0)}\}\ge c t^2
\]
for $|t|\le t_0$. The final inequality follows from
$1-e^{-x}=\int_0^x e^{-r}\,dr\ge e^{-x_0}x$ for
$0\le x\le x_0=t_0^2/(4v_0)$.

Write $P_t$ for the probability law with density $p_t$.
Equation~\eqref{eq:productTV} and the preceding Hellinger bound
give
\[
 \TV(P_t^{\otimes n},P_0^{\otimes n})
 \le\sqrt{2n}\,h(p_t,p_0)
 \le\frac{\sqrt n|t|}{2\sqrt{v_0}}.
\]
Choose a fixed $0<c_*\le\min\{t_0,\sqrt{v_0}\}$ and set
$t=c_*/\sqrt n$. Then both Gaussian alternatives are in the
class for every $n\ge1$, their sample total variation is at
most $1/2$, and their squared $L^2$ distance is at least
$c c_*^2/n$. Apply \eqref{eq:LeCamderived} with target metric
$d_T(f,g)=\|f-g\|_2$ on $L^2(\R^p)$ and power $r=2$.
For any measurable $L^2$-valued estimator,
\[
 \max_{j\in\{0,t\}}\E_{P_j^{\otimes n}}
                   \|\widetilde p_n-p_j\|_2^2
 \ge\frac{a_t^2}{8}\{1-\TV(P_t^{\otimes n},P_0^{\otimes n})\}
 \ge\frac{a_t^2}{16}\ge\frac{c'}n.
\]
The supremum over either full density class dominates this
two-point maximum because both alternatives are singleton Gaussian
densities in that class. Taking the infimum over estimators
proves the lower bound on either full density class.
\end{proofbody}

\subsection{Shared covariance in the exact-specified setting}\label{app:sharedexactrisks}

\subsubsection{Proof of Theorem~\ref{thm:statsharedcluster}}\label{proof:statsharedcluster}
\begin{proofbody}
\emph{Part (i).}
On the event in part~(i), apply Theorem~\ref{thm:sharedmulti}(i)--(ii)
with $d$ equal to $L^2$ distance. By \eqref{eq:densityLtworisk}
the density error is $O_P(n^{-1/2})$. Since the complement of the
event has probability tending to zero, all the asserted bounds
follow.

\emph{Part (ii). Upper bounds.}
For sufficiently small $\Delta$, any two elements of
$\mathcal K_\Delta$ satisfy the hypotheses of
Theorem~\ref{thm:sharedmulti}(i)--(ii) with uniform constants.
Indeed, if $L\ge2$, the distance between different clusters is
at least half the minimum distance between the fixed centers.
Taking the first covariance as the reference replaces the two
normalized covariance increments by $0$ and their difference,
whose Frobenius norm is at most $2A$. We may therefore apply the
theorem with $2A$ in place of $A$.

The class is compact in labeled coordinates, so we may fit over
it by Proposition~\ref{prop:momentest}. By Cauchy--Schwarz and
\eqref{eq:densityLtworisk}, the expected $L^2$ error is at most
$Cn^{-1/2}$. Theorem~\ref{thm:sharedmulti}(i)--(ii) now bounds the
expected mean and covariance losses by $Cn^{-1/2}\Delta^{-r_{\rm loc}}$
and $Cn^{-1/2}\Delta^{-r_\Sigma}$, respectively, and the expected
absolute error in each cluster mass by $Cn^{-1/2}$.

Let $W_\ell$ and $\widehat W_\ell$ denote the true and fitted
cluster masses. Couple their common mass within each cluster at
cost at most $2A\Delta$ per unit. The remaining mass is
$\tfrac12\sum_\ell|\widehat W_\ell-W_\ell|$ and travels a
distance at most $2M$. Hence
\[
 W_1(\widehat G_n,G_\vartheta)
 \le 2A\Delta+M\sum_{\ell=1}^L|\widehat W_\ell-W_\ell|,
 \qquad
 \|\widehat\Sigma_n-\Sigma_\vartheta\|_F\le2A\Delta^2.
\]
The sum vanishes for $L=1$ and whenever we fit with the prescribed
cluster masses. Taking expectations and combining the two bounds
for each risk proves the upper estimates.

\emph{Part (ii). Lower bounds within clusters.}
We first keep all cluster masses fixed. Starting at the reference
in part~(ii), use the curves from the proof of
Theorem~\ref{thm:sharedmulti}(iii) in
Appendix~\ref{proof:sharedmultisharp}. The strict inequalities at
the reference and the interiority of the centers and $\Sigma_c$
ensure that, for all sufficiently small $\Delta$, the curves lie
in $\mathcal K_\Delta$ on a common interval $0\le t\le t_0$.
We may therefore treat any two points on a curve as possible truths.

Suppose along such a curve that the densities at $0$ and $t$ have
Hellinger distance at most $Ct\Delta^q$ and that the corresponding
target marginals are at least $ct\Delta^j$ apart in $W_1$. Take
\[
 t=\min\{t_0,c_0n^{-1/2}\Delta^{-q}\},
 \qquad \sqrt{2}Cc_0\le\tfrac12,\quad c_0>0.
\]
By \eqref{eq:productTV}, the two sample laws have total variation
distance at most $1/2$. By \eqref{eq:LeCamderived} with $r=1$,
the larger of the two risks of any estimator is at least
\[
 \frac{c}{8}t\Delta^j
 \ge c'\min\{\Delta^j,n^{-1/2}\Delta^{-(q-j)}\}.
\]

For the covariance marginal, the common perturbation
$\Sigma_c+t\Delta^2uu^{\mathsf T}$ preserves the conditional
heat moments through degree $2s_\ell-1$ in each cluster after
adjusting its weights and means. The proof of
Theorem~\ref{thm:sharedmulti}(iii) gives a Hellinger bound
$Ct\Delta^{2s_-}$, and the distance between the two covariance
marginals equals $t\Delta^2$. Taking $q=2s_-$ and $j=2$ gives
the stated covariance lower bound.

For the mean marginal we use $j=1$. The same appendix provides
the following three choices of the perturbation.
\begin{enumerate}[label=(\alph*)]
\item If all clusters have size $s\ge2$, the covariance curve
changes the conditional second moment of the normalized means
by $-t$ in each cluster. The localized Lipschitz test there gives
global mean transport at least $ct\Delta$. Here $q=2s$.
\item If the sizes differ, vary only a largest cluster, keeping
the covariance fixed. Its first $2s_+-2$ conditional moments
remain fixed and its moment of degree $2s_+-1$ changes by $t$.
The Hellinger distance is at most $Ct\Delta^{2s_+-1}$ and the
same localized test with degree $2s_+-1$ gives mean transport
at least $ct\Delta$. Thus $q=2s_+-1$.
\item If all clusters are singletons, move one mean by $t\Delta u$.
The Hellinger distance is at most $Ct\Delta$ by
\eqref{eq:sqrtweighthellinger}. The change in the expectation
of $x\mapsto u^{\mathsf T}x$ is the mass of this atom times
$t\Delta$, so $q=1$ suffices.
\end{enumerate}
In each case $q-1=r_{\rm loc}$. This proves the lower bound
$\min\{\Delta,n^{-1/2}\Delta^{-r_{\rm loc}}\}$ up to a constant.

\emph{Part (ii). Unknown cluster masses.}
If $L\ge2$, transfer mass $t=c_0n^{-1/2}$ from one reference atom
to an atom in another cluster, keeping all means and the common
covariance fixed. The strict weight bounds ensure admissibility
for $c_0>0$ sufficiently small. By \eqref{eq:sqrtweighthellinger}
the Hellinger distance is at most $Ct$, so we may again bound the
sample total variation by $1/2$. If the two means are $x$ and $y$,
the mean transport cost is exactly $t\|x-y\|_2$. Moving the mass
directly gives the upper bound and the change in the expectation
of $z\mapsto\|z-x\|_2$ gives the reverse bound. Since $\|x-y\|_2$
is bounded away from zero, \eqref{eq:LeCamderived} gives a lower
bound of order $n^{-1/2}$.

The supremum over $\mathcal K_\Delta$ dominates each two-point
risk. Taking the infimum over estimators and using that the maximum
of two nonnegative numbers is at least half their sum proves the
mean lower bound. When the masses are prescribed, the comparisons
within clusters already give both lower bounds.
\end{proofbody}

\subsubsection{Proof of Theorem~\ref{thm:statsharedglobal}}\label{proof:statsharedglobal}
\begin{proofbody}
By Proposition~\ref{prop:momentest} and Cauchy--Schwarz,
\[
 \E\mathfrak m_{2k_0}(p_{\widehat G_n,\widehat\Sigma_n},p_{G_0,\Sigma_0})
 \le Cn^{-1/2}.
\]
Step~1 of the proof of Theorem~\ref{thm:sharedglobal} in
Appendix~\ref{proof:sharedglobal} gives H\"older bounds for all
pairs with at most $k_0$ atoms under Assumption~\ref{ass:parameters}.
Applying Jensen's inequality
with powers $1/(2k_0)$ and $1/k_0$ gives the two uniform risk
bounds. Under Assumption~\ref{ass:trueweights}, the moment version
of Theorem~\ref{thm:sharedglobal} also gives bounds linear in
the expected moment discrepancy. Taking the smaller bound for
each loss proves \eqref{eq:statsharedexact}.

For the lower bounds, apply Theorem~\ref{thm:statsharedcluster}(ii)
with $L=1$, $s_1=k_0$ and $\Delta=n^{-1/(4k_0)}$. Choose an
interior center and covariance, and bounds admitting $k_0$
distinct collinear normalized means and weights $1/k_0$ with
strict slack. For all sufficiently large $n$ the
resulting class lies in the full model. Since $r_{\rm loc}=2k_0-1$
and $r_\Sigma=2k_0-2$, the two marginal lower bounds have orders
$\Delta$ and $\Delta^2$. The latter applies in particular to
point-mass estimators $\delta_{\widehat\Sigma}$, for which
$W_1(\delta_{\widehat\Sigma},\delta_{\Sigma_0})
=\|\widehat\Sigma-\Sigma_0\|_F$. This proves both assertions.
\end{proofbody}

\subsection{Unshared covariance in the exact-specified setting}\label{app:freeexactrisks}

\subsubsection{Proof of Theorem~\ref{thm:statfreecluster}}\label{proof:statfreecluster}
\begin{proofbody}
\emph{Part (i).}
On the stated event, apply \eqref{eq:freemulti} with $d$ equal
to $L^2$ distance. By \eqref{eq:densityLtworisk} the density
error is $O_P(n^{-1/2})$. Since the probability of the complement
tends to zero, this gives \eqref{eq:statfreeallocation} and
the bounds for the cluster masses and singleton parameters.

\emph{Part (ii). Upper bounds.}
The feasible set is compact in labeled coordinates. The truth
and the fitted measure satisfy \eqref{eq:freemulti} on every
sample. Taking expectations and applying Cauchy--Schwarz to
\eqref{eq:densityLtworisk} gives the mass and singleton bounds
and $\sup_{F\in\mathcal K_\Delta}\E_F E_\ell\le
Cn^{-1/2}\Delta^{-R_\ell}$ for $s_\ell\ge2$. Compactness of
the normalized shapes bounds $E_\ell$ by a constant, proving
\eqref{eq:statfreenormalized}. For $L=1$, the moment comparison
in Remark~\ref{rem:freecluster} and \eqref{eq:momenthighrisk}
give the same bound at degree $R_1$ for all admissible scales.

Each term in \eqref{eq:clusterlossdecomposition} is at most
$E_\ell$. Sorting the conditional weights can only decrease
their $\ell_1$ distance relative to the chosen matching.
To bound the two marginal transport losses, match the
common conditional weight of each paired component and couple
the residual mass $L_{w,\ell}/2$ arbitrarily inside the cluster.
The two support diameters are at most $2A\Delta$ and $2A\Delta^2$,
respectively. Hence
\[
 \begin{aligned}
 W_1(\widehat G_\ell,G_\ell)&\le L_{\mu,\ell}+A\Delta L_{w,\ell},\\
 W_1(\widehat V_\ell,V_\ell)&\le L_{\Sigma,\ell}+A\Delta^2 L_{w,\ell}.
 \end{aligned}
\]
The same coupling bounds $W_1^{\rm par}(\widehat F_\ell,F_\ell)$
by the sum of the two right sides.

\emph{Part (ii). Testing within a cluster.}
Fix all masses and all conditional laws except $F_\ell$.
If the two possible conditional densities have Hellinger distance
at most $Ct\Delta^{R_\ell}$, then \eqref{eq:freeclustercomparison}
gives the same upper bound for the full densities. Take
\[
 t=\min\{t_0,c_0 n^{-1/2}\Delta^{-R_\ell}\},
 \qquad 0<c_0\le 1/(2\sqrt{2}C).
\]
By \eqref{eq:productTV} the total variation distance between the
sample laws is at most $1/2$. For any target separated by at
least $ct\Delta^j$ in its loss metric, \eqref{eq:LeCamderived}
therefore bounds the minimax risk below by
\[
 \frac{c}{8}t\Delta^j
 \ge c'\min\{\Delta^j,n^{-1/2}\Delta^{-(R_\ell-j)}\}.
\]
We use $j=0$ for sorted weights, $j=1$ for the mean marginal
and $j=2$ for the covariance marginal. Both alternatives may
depend on $t$.

\emph{The full normalized class.}
Apply Lemma~\ref{lem:pairedall} with $s=s_\ell$ and embed the
two paths about $c_\ell$ by Lemma~\ref{lem:embedding}. The
coordinates are bounded and the normalized gaps stay positive
on a fixed interval. Thus we can choose $A$ large enough and
$a_*$ small enough independently of $n$ and $\Delta$. Shortening
the interval enforces any given $w_*<1/s_\ell$. The centers are
interior and distinct, so the physical parameters are admissible
and the clusters stay separated for small $\Delta$. The lemma
gives all three target separations at $R_\ell=4s_\ell-2$.
Sorting leaves the distance to the uniform weight vector unchanged.

\emph{A neighborhood of an equal-variance reference.}
Write $R=3s_\ell-1$. By Remark~\ref{rem:freecluster}, the moment
Jacobian has full column rank at the reference, including in the
ambient model after embedding. By continuity, a sufficiently
small closed neighborhood satisfies the singular value and
proximity bounds of Theorem~\ref{thm:freemulti}(ii) for every
pair in it.

For the lower bound work in the scalar subfamily. Write
$w_i,a_i,b_0$ for the reference conditional weights, distinct
nodes and common variance increment. Denote the scalar center by
$(m,v_c)$ and the density of the rescaled curve below by
$p_{t,\Delta}$. By
Lemmas~\ref{lem:scalarconfluent} and~\ref{lem:inversecurve}, there
is a smooth curve $\theta(t)=(w_i(t),a_i(t),b_i(t))_i$ through
this reference such that
\begin{equation}\label{eq:freecurve}
 \Mom_r(\theta(t))-\Mom_r(\theta(0))
 =\begin{cases}
  0,&0\le r<R,\\
  t,&r=R.
 \end{cases}
\end{equation}
We verify that the curve moves both marginals. For every polynomial
$P$ of degree at most $R$, apply \eqref{eq:freecurve} to
$\T_{-b_0}P$ and differentiate at zero. The heat transform preserves
the coefficient of $x^R$ and cancels the common reference increment.
Thus, with dots denoting derivatives at zero,
\[
 [x^R]P=\sum_i\left\{\dot w_iP(a_i)+w_i\dot a_iP'(a_i)
                         +\tfrac12w_i\dot b_iP''(a_i)\right\}.
\]
To identify these coefficients, put $H_i(x)=\prod_{j\ne i}(x-a_j)^{-3}$.
In the partial fraction expansion of $P(x)/\prod_j(x-a_j)^3$,
the coefficient of $(x-a_i)^{-1}$ equals $(PH_i)''(a_i)/2$.
Summing over $i$ gives the coefficient of $x^{-1}$ at infinity, namely
$[x^R]P$. By the nonsingularity in \eqref{eq:confluent},
the representation is unique, so
\[
 \dot w_i=\tfrac12H_i''(a_i),\qquad
 w_i\dot a_i=H_i'(a_i),\qquad w_i\dot b_i=H_i(a_i).
\]
At the rightmost node all factors of $H_i$ are positive, with
negative first and positive second derivatives. Hence all three
coordinates have nonzero derivatives there. For small $t$,
the distance between sorted weight vectors is of order $t$.
Any permutation that changes the reference vector has positive
cost at zero, and every permutation preserving it gives the
same distance to that vector.

Lemma~\ref{lem:atomicpath} applied to the normalized means gives
mean transport of order $t$ before rescaling. The reference
variance marginal is a point mass, so its transport cost is exactly
$\Delta^2\sum_i w_i(t)|b_i(t)-b_0|\asymp t\Delta^2$.
By \eqref{eq:freecurve} the leading term of the density difference
is $t\Delta^R D^R\ph(\cdot;m,v_c)/R!$ at the physical center
$(m,v_c)$. Smoothness gives an $O(t)$ parameter displacement.
The remainder is therefore $O(t\Delta^{R+1})$ in both norms
of Lemma~\ref{lem:heat}. Since $D^R\ph$ is nonzero,
Lemma~\ref{lem:lowerenvelope} and \eqref{eq:HellL2} give
$d(p_{t,\Delta},p_{0,\Delta})\asymp t\Delta^R$ for either distance.
By interiority we can keep the curve
inside the prescribed neighborhood on a fixed interval $[0,t_0]$.
Lemma~\ref{lem:embedding} preserves all three losses and the
Hellinger distance. Applying the testing argument with
$R_\ell=3s_\ell-1$ proves the remaining lower bounds.

\emph{Full marginals.}
For the mean marginal take $j=1$ and for the covariance marginal
take $j=2$. Couple the common mass of each cluster using its
conditional coupling. The sum of the expected costs is bounded
by a constant times the rate at the largest nonsingleton order.
Indeed, the rate is nondecreasing in $R_\ell$, and each singleton
cost is bounded in expectation by $C\min\{\Delta^j,n^{-1/2}\}$.
Every admissible order is at least two since the first moment
alone cannot detect a covariance change.
The residual mass is $\tfrac12\sum_\ell|\widehat W_\ell-W_\ell|$.
It vanishes for known masses. Otherwise it has expectation
$O(n^{-1/2})$ and travels a bounded distance, at most $2A\Delta^j$
if all centers agree in that marginal.

When only $F_\ell$ changes, the difference of the two full
marginals is $W_\ell$ times the difference of their conditional
marginals. By Kantorovich--Rubinstein duality their $W_1$
distance is therefore exactly $W_\ell$ times the conditional
distance, even if the projected supports overlap. This proves
the within-cluster lower bound. If two projected centers differ
and $w_0<1/L$, start at equal masses and transfer $c_0/\sqrt n$
from one of these clusters to the other, keeping all shapes fixed.
The projected conditional laws are a fixed positive distance
apart for small $\Delta$, so the same duality gives a target gap
of order $n^{-1/2}$. By \eqref{eq:sqrtweighthellinger} the
Hellinger distance is at most $Cc_0/\sqrt n$. Taking $c_0$
small enough ensures admissibility and sample total variation
at most $1/2$. The larger of the two lower bounds is at least
half their sum.
\end{proofbody}

\subsubsection{Proof of Corollary~\ref{cor:geometryrisks}}\label{proof:geometryrisks}
\begin{proofbody}
Fix the other clusters and the masses as in the proof of
Theorem~\ref{thm:statfreecluster}(ii). We apply its testing
argument to each conditional law.

In (i), Proposition~\ref{prop:fourthordercurve}(ii) gives a
Hellinger upper bound $Ct\Delta^4$ and marginal separations
at least $ct\Delta$ and $ct\Delta^2$. The fourth-order Jacobian
has full column rank in dimension $p$ at the reference, so a
sufficiently small closed neighborhood satisfies the local
hypotheses at order four. The upper bounds hold with all
covariance entries free.

In (ii), \eqref{eq:paireddensity}--\eqref{eq:pairedcov} give
the same target separations with Hellinger bound $Ct\Delta^6$.
Both points lie on the prescribed paths at the chosen $t$.
The uniform order is six. Projection onto the means gives the
joint lower bound, and the conditional coupling above gives the
joint upper bound.

In (iii), \eqref{eq:commonmeandensity}--\eqref{eq:commonmeanlosses}
give Hellinger distance at most $Ct\Delta^{4s_\ell-2}$ and
covariance transport at least $ct\Delta^2$. Taking $j=2$ and
$R_\ell=4s_\ell-2$ yields \eqref{eq:commonmeanrisk} together
with the uniform upper bound. Lemma~\ref{lem:embedding} preserves
the scalar comparisons in (ii) and (iii).
\end{proofbody}

\subsubsection{Proof of Theorem~\ref{thm:globalnonsharedrisk}}\label{proof:globalnonsharedrisk}
\begin{proofbody}
\emph{Part (i).}
By Proposition~\ref{prop:momentest} with $s=1$ and Cauchy--Schwarz,
\[
 \sup_{F_0\in\mathcal P_{k_0}(\Theta_p)}
 \E_{F_0}\mathfrak m_R(p_{\widehat F_n},p_{F_0})\le Cn^{-1/2}.
\]
Apply the moment version of Theorem~\ref{thm:unstructured}(i)
with $\Delta_0=\Delta_{\rm par}(F_0)$. In
\eqref{eq:unstructuredmin} and \eqref{eq:unstructuredcov}, take
expectations of the two terms in each minimum separately. Jensen's
inequality with powers $1/R$ and $2/R$, respectively, gives
\eqref{eq:globalseparatedrisks} and \eqref{eq:globalseparatedcov}.
Projecting a joint coupling onto the means gives the same upper
bound for the mean marginal as for joint transport.

For the matching loss, \eqref{eq:unstructuredlinear} gives
$\E_{F_0}E^{\rm phys}(\widehat F_n,F_0)\le Cn^{-1/2}\Delta_0^{-R}$.
For every padding allowed in \eqref{eq:physicalmatchedloss},
\[
 E^{\rm phys}(\widehat F_n,F_0)
 \le 2+2k_0 M+k_0\sqrt p(\overline v-\underline v).
\]
Taking the smaller bound proves \eqref{eq:globalseparatedmatch}.

\emph{Part (ii).}
Since $\Delta_{\rm par}(F_0)\ge\delta$ throughout the class,
part~(i) gives the four upper bounds in \eqref{eq:globalseparatedminimax}.

For the lower bounds, apply Theorem~\ref{thm:statfreecluster}(ii)
to the full normalized class~(\ref{case:freefull}) with $L=1$,
$s_1=k_0$ and a fixed interior center. Choose the weight floor
$w_*$ of part~(ii) and take the cluster scale to be
\[
 \Delta=b\max\{\delta,n^{-1/(2R)}\},
 \qquad b\ge\max\{1,1/a_*\},
\]
with $b$ fixed. For sufficiently large $n$ and sufficiently small
$\delta>0$, this scale is admissible and every member of the
class satisfies $\Delta_{\rm par}(F_0)\ge 1\wedge(a_*\Delta)
\ge\delta$. The conditional marginals coincide with the full
marginals since $L=1$.

The lower bounds for the sorted weights, mean marginal and
covariance marginal in Theorem~\ref{thm:statfreecluster}(ii)
correspond to $j=0,1,2$, respectively. They have orders
\[
 \min\{\Delta^j,n^{-1/2}\Delta^{-(R-j)}\}
 =b^{-(R-j)}\min\{n^{-j/(2R)},n^{-1/2}\delta^{-(R-j)}\}.
\]
For any padding, the matching loss dominates the $\ell_1$
distance between the sorted weight vectors. The case $j=0$
therefore gives the matching lower bound. Projecting any joint
estimator onto the means gives the joint lower bound from the
case $j=1$. This proves \eqref{eq:globalseparatedminimax}.
\end{proofbody}

\paragraph*{Global minimax rates.}
On the full class $\mathcal P_{k_0}(\Theta_p)$, the moment estimate
in part~(i) of the preceding proof and Step~1 of the proof of
Theorem~\ref{thm:unstructured} give
$\sup_{F_0}\E_{F_0} W_{R,\rho}(\widehat F_n,F_0)^R\lesssim n^{-1/2}$
without a lower bound on the weights. Lemma~\ref{lem:heatlosscomparison}
and Jensen's inequality yield rates $n^{-1/(2R)}$ for joint and
mean transport and $n^{-1/R}$ for covariance transport.
Taking $\delta=n^{-1/(2R)}$ in \eqref{eq:globalseparatedminimax}
gives matching lower bounds on a subclass. The mean lower bound
also gives the rate $n^{-1/(2R)}$ for $W_{R,\rho}$.

\subsection{Shared covariance in the over-specified setting}\label{app:sharedextrarisks}

\subsubsection{Proof of Theorem~\ref{thm:sharedallocatedrisk}}\label{proof:sharedallocatedrisk}
\begin{proofbody}
\emph{Part (i).}
By \eqref{eq:densityLtworisk} and Cauchy--Schwarz,
\[
 \E\|p_{\widehat G_n,\widehat\Sigma_n}-p_{G_0,\Sigma_0}\|_2
 \le Cn^{-1/2}.
\]
On the allocation event, apply \eqref{eq:sharedgapcov} and
\eqref{eq:sharedgapmean} with $d$ equal to $L^2$ distance.
If the density error is at most $B/\sqrt n$ for $B\ge1$, each
term is bounded by $CB$ times the corresponding expression in
\eqref{eq:sharedallocatedgaps}, including the linear refinement
for $K_\ell=s_\ell$. The exceptional probability is at most $C/B$
plus the probability of allocation failure. This proves the
bounds in probability with the asserted uniformity.

Under sharing, the joint loss is the sum of the mean and
covariance losses. In each cluster the two covariance terms
are the squares of the corresponding unrefined mean terms.
If $K_\ell=s_\ell$, the second covariance term is also bounded
by the refined mean term because $\Delta_\ell\le1$. This gives
the joint bound. If the allocation holds on every sample, apply
Jensen's inequality to each power of the density error. For
a minimum take the smaller expectation bound, and for a maximum
bound its expectation by the sum, at a cost of at most $L$.

\emph{Part (ii).}
Consider the pairs of alternatives used to prove
Theorem~\ref{thm:statsharedcluster}(ii) in
Appendix~\ref{proof:statsharedcluster}. Both members of each
pair have exactly $s_\ell$ distinct means in cluster $\ell$.
The tests for the mean and covariance marginals give, respectively,
\[
 \min\{\Delta,n^{-1/2}\Delta^{-r_{\rm loc}}\}
 \quad\text{and}\quad
 \min\{\Delta^2,n^{-1/2}\Delta^{-r_\Sigma}\}
\]
as lower bounds up to constants. For $L\ge2$, the test that
transfers mass between two clusters gives the additional
$n^{-1/2}$ term. These applications of \eqref{eq:LeCamderived}
hold for every measurable estimator, regardless of how many
atoms it may use. This proves the lower bounds in
\eqref{eq:sharedprescribedminimax}.

For the converse, fit the degree-$2k$ moment estimator over
$\mathcal K_\Delta$. This is feasible since $s_\ell\le K_\ell$
for every $\ell$. Represent each candidate by assigning zero
weight to the unused slots. By Corollary~\ref{cor:densityLtwo},
the expected $L^2$ error is at most $Cn^{-1/2}$ uniformly on
$\mathcal K_\Delta$. The upper-bound argument in
Appendix~\ref{proof:statsharedcluster} uses only this density
bound and membership of both mixtures in $\mathcal K_\Delta$.
It therefore gives the two upper bounds in
\eqref{eq:sharedprescribedminimax} for the degree-$2k$ estimator
as well.

Projection onto the means gives the joint lower bound. For the
shared fit the joint loss is the sum of the two marginal losses.
Since $r_\Sigma\le r_{\rm loc}$ and $\Delta\le1$, the covariance
rate is bounded by the mean rate. This proves the joint upper bound.
\end{proofbody}

\subsubsection{Proof of Theorem~\ref{thm:sharedextrarisks}}\label{proof:sharedextrarisks}
\begin{proofbody}
\emph{Part (i).}
The true pair is feasible in the shared model. By
Proposition~\ref{prop:momentest} and Cauchy--Schwarz,
\[
 \E\mathfrak m_{2k}(p_{\widehat G_n,\widehat\Sigma_n},p_{G_0,\Sigma_0})
 \le C n^{-1/2}
\]
for either moment degree, since $2k\le4k-2$. Apply the moment
version of Theorem~\ref{thm:sharedoverfitglobal}(i). Taking
expectations separately for the two terms in each minimum and
applying Jensen's inequality to each power of the moment
discrepancy proves \eqref{eq:sharedgaprisk}. For any shared fit,
\[
 W_1^{\rm par}(\widehat F_n,F_0)
 =W_1(\widehat G_n,G_0)+\|\widehat\Sigma_n-\Sigma_0\|_F,
\]
since every coupling incurs the same covariance cost. The
covariance bound in \eqref{eq:sharedgaprisk} is the square of the
mean bound up to a constant, and the latter is bounded uniformly
for $n\ge1$. This gives the joint bound.

\emph{Part (ii).}
For the upper bounds, restrict the fit to at most $k_0$ atoms.
Applying Proposition~\ref{prop:momentest} on this smaller class
gives the same moment bound through degree $2k_0$ for either
choice of degree. The proof of Theorem~\ref{thm:statsharedglobal}
in Appendix~\ref{proof:statsharedglobal} therefore gives
\eqref{eq:statsharedexact}. Using $\Delta_{\rm loc}(G_0)\ge\delta$
and the joint loss identity above proves the upper bounds in
\eqref{eq:sharedoverfitminimax}. For the covariance marginal, the
estimator is the point mass at the fitted covariance.

For the lower bounds, apply Theorem~\ref{thm:sharedallocatedrisk}(ii)
with $L=1$, $s_1=k_0$, $K_1=k$ and
\[
 \Delta=\max\{\delta,n^{-1/(4k_0)}\}.
\]
Take $m_1=0$, an interior covariance $\Sigma_c$, $a_*=1$ and
$A=k_0$. Fix a unit vector $u$. At the reference with weights
$1/k_0$, normalized means $(2i-k_0-1)u$, $1\le i\le k_0$, and
$B=0$, all inequalities in Assumption~\ref{ass:normalized} are
strict. For sufficiently large $n$ and sufficiently small
$\delta>0$, the class $\mathcal K_\Delta$ is admissible and
every member satisfies $\Delta_{\rm loc}(G_0)\ge\Delta\ge\delta$.
It is thus a subclass of the truths in part~(ii).

Here $r_{\rm loc}=2k_0-1$ and $r_\Sigma=2k_0-2$. Taking $j=1$
for the mean marginal and $j=2$ for the covariance marginal,
we obtain from \eqref{eq:sharedprescribedminimax} lower bounds of order
\[
 \min\{\Delta^j,n^{-1/2}\Delta^{-(2k_0-j)}\}
 =\min\{n^{-j/(4k_0)},n^{-1/2}\delta^{-(2k_0-j)}\}.
\]
They hold for all measurable estimators and hence for those
returning at most $k$ atoms. Restricting $\widehat V$ to point
masses gives the lower bound for the covariance matrix. Projection
onto the means gives the joint lower bound.
\end{proofbody}

\subsubsection{Splitting components at fixed locations}\label{app:fixedsplits}
We give the calculation used in Remark~\ref{rem:possibletruths}
and Section~\ref{subsec:statfreeover}. It concerns a fixed
configuration and applies with either covariance specification.
For shared covariance we take all original covariances equal
and change them simultaneously.

Fix a mixing measure $F_0=\sum_{j=1}^{k_0}w_j^0
\delta_{(\mu_j^0,\Sigma_j^0)}$ with $k_0$ distinct interior atoms
of positive mass under Assumption~\ref{ass:parameters}. Fix a
unit vector $u\in\R^p$ and a nonempty set $J\subseteq\{1,\ldots,k_0\}$.
For $j\in J$, choose integers $m_j\ge1$ and put $m=\min_{j\in J}m_j$.
Suppose
\[
 1\le\sum_{j\in J}(m_j-1)\le k-k_0 .
\]
Let $(z_{ji},q_{ji})_{i=1}^{m_j}$ be the nodes and weights of
the $m_j$-point Hermite rule in Lemma~\ref{lem:quadrature}.
For $t\ge0$ sufficiently small, replace each term indexed by
$j\in J$ in $F_0$ by
\[
 w_j^0\sum_{i=1}^{m_j}q_{ji}
 \delta_{(\mu_j^0+t z_{ji}u,\,\Sigma_j^0-t^2uu^\top)} .
\]
Keep all other atoms unchanged and denote the resulting measure
by $F_t$. For sufficiently small fixed $t_0>0$, let
$\mathcal O=\{F_t:0\le t\le t_0\}$. With only $t$ unknown,
\begin{equation}\label{eq:loweroverfit}
 \begin{aligned}
 \inf_{\widehat G}\sup_{F\in\mathcal O}
     \E_F W_1(\widehat G,G_F)&\asymp n^{-1/(4m)},\\
 \inf_{\widehat V}\sup_{F\in\mathcal O}
     \E_F W_1(\widehat V,V_F)&\asymp n^{-1/(2m)}.
 \end{aligned}
\end{equation}
The minimax risk for $W_1^{\rm par}$ is also of order
$n^{-1/(4m)}$. The lower bounds hold on any class containing
$\mathcal O$.

With a shared covariance, take $J=\{1,\ldots,k_0\}$. Even a
component with $m_j=1$ undergoes the covariance change. Dividing
$K_\ell$ slots as evenly as possible among the $s_\ell$ means
in each cluster gives $m=\min_\ell\lfloor K_\ell/s_\ell\rfloor$.
Without a prescribed allocation, dividing $k$ slots among all
$k_0$ means in the same way gives $m=\lfloor k/k_0\rfloor$,
as in \eqref{eq:sharedgaprisk} at fixed positive separation.
For $k_0=1$ and $m_1=k$
this gives lower bounds on the full shared model with at most
$k$ atoms. For unshared covariances it suffices to split one
component. In both cases only the initial mixture on this path
has at most $k_0$ atoms.

\begin{proof}[Proof of \eqref{eq:loweroverfit}]
Choose $t_0$ small enough that the perturbed pairs remain in
the parameter box and pairs from distinct original atoms stay
distinct. This is possible by interiority and finiteness of the
support. Within each perturbed component the quadrature nodes
are distinct and all weights are positive.

\emph{Lower bounds.}
For $j\in J$ with $m_j\ge2$, the Hellinger distance between the
original Gaussian and its replacement, each normalized to have
mass one, is $O(t^{2m_j})$ by
\eqref{eq:quadraturemultivariateconstant}. For $m_j=1$ the sole
node is zero, and \eqref{eq:sqrtweighthellinger} gives $O(t^2)$
for the covariance change. By joint convexity of squared
Hellinger distance,
\[
 h^2(p_{F_t},p_{F_0})\le C\sum_{j\in J}w_j^0t^{4m_j}
                         \le C't^{4m}.
\]
Coupling each replacement to its original atom yields the upper
bounds in the identities below.
\[
 \begin{aligned}
 W_1(G_{F_t},G_{F_0})
   &=t\sum_{j\in J}w_j^0\sum_i q_{ji}|z_{ji}|,\\
 W_1(V_{F_t},V_{F_0})&=t^2\sum_{j\in J}w_j^0.
 \end{aligned}
\]
For the reverse inequalities, test against distance to the
support of $G_{F_0}$ and against $S\mapsto u^\top S u$,
respectively. Both functions are $1$-Lipschitz. Decreasing $t_0$
if necessary ensures that the original mean is a nearest point
of the support for each shifted mean, even if several original
components share a mean. The first coefficient is positive
because at least one rule has two or more nodes.

Take $t=c n^{-1/(4m)}$ with $c>0$ small enough that $t\le t_0$
and the product total variation in \eqref{eq:productTV} is at
most $1/2$. Applying \eqref{eq:LeCamderived} to each marginal
gives the two lower bounds. Projection onto the mean coordinate
gives the joint lower bound.

\emph{Upper bounds on $\mathcal O$.}
The projected moment of degree $2m$ determines $t^{2m}$ exactly.
For $X$ of density $p_{F_t}$,
\[
 \E_{F_t}(u^\top X)^{2m}-\E_{F_0}(u^\top X)^{2m}
 =-m!\,t^{2m}\sum_{j\in J:\,m_j=m} w_j^0 .
\]
To see this, consider the moment generating function of
$u^\top X$ in component $j\in J$. At argument $z$, the split
multiplies this function by $e^{-t^2z^2/2}\sum_iq_{ji}e^{tzz_{ji}}$.
By \eqref{eq:quadratureexact} and \eqref{eq:quadraturedefect},
this factor agrees with one through degree $2m_j-1$ and has
coefficient $-m_j!t^{2m_j}/(2m_j)!$ at degree $2m_j$.
The original moment generating function has constant term one,
giving the identity after summation.

Apply Proposition~\ref{prop:momentest} on the compact family
$\mathcal O$ at degree $2m$. Since the projected moment is a
fixed linear combination of raw moments, the fitted parameter
$\widehat t$ satisfies
\[
 \sup_{0\le t\le t_0}\E_{F_t}|\widehat t^{\,2m}-t^{2m}|
 \le Cn^{-1/2}.
\]
For $a=1,2$, we have
$|\widehat t^{\,a}-t^a|\le|\widehat t^{\,2m}-t^{2m}|^{a/(2m)}$.
Coupling equal quadrature indices at $t$ and $\widehat t$ bounds
the mean and covariance costs by $C|\widehat t-t|$ and
$C|\widehat t^{\,2}-t^2|$, respectively, and the joint cost by
their sum. Jensen's inequality proves the upper bounds.
\end{proof}

\subsection{Unshared covariance in the over-specified setting}\label{app:freeextrarisks}

\subsubsection{Proof of Theorem~\ref{thm:freeallocatedrisk}}\label{proof:freeallocatedrisk}
\begin{proofbody}
\emph{Part (i).}
Since $T\le 4k-2$, Cauchy--Schwarz and \eqref{eq:momenthighrisk}
give
\[
 \E_{F_0}\mathfrak m_T(p_{\widehat F_n},p_{F_0})\le Cn^{-1/2}.
\]
Work on the allocation event, on which $\widehat F_n$ has at
most $K$ atoms. First suppose $K>k_0$.
By \eqref{eq:cancelcostupper} and Lemma~\ref{lem:globalheatmoment}
applied to $\widehat F_n-F_0$ with $N=K+k_0$ and $2N-2=T$,
the order-$T$ heat transport cost is at most
$C\mathfrak m_T(p_{\widehat F_n},p_{F_0})$.
Lemma~\ref{lem:heatlosscomparison} bounds the joint error by a
constant times $W_{T,\rho}(\widehat F_n,F_0)$ and the covariance
error by its square. For the masses, take the smaller of the
bound in \eqref{eq:freeoverfitballmass} and the trivial bound two.

To obtain the dependence on separation, let $\pi$ be an optimal coupling for $W_{T,\rho}(\widehat F_n,F_0)$.
We show that the same coupling satisfies
\[
 \int \rho^{2m_+}\,\dd\pi
 \le C_\eta\Delta_0^{2m_+-T}
                     \mathfrak m_T(p_{\widehat F_n},p_{F_0}).
\]
On $\{\rho\ge\eta\Delta_0\}$, this follows from $2m_+\le T$
and the same order-$T$ cost bound. On $\{\rho<\eta\Delta_0\}$,
a fitted atom can be coupled only to the center of its own ball.
If that ball contains $h$ fitted atoms, then $h\le m_+$ and
$(\rho/\Delta_0)^{2m_+}\le(\rho/\Delta_0)^{2h}$. Sum
\eqref{eq:freeoverfitballpower} over the nonempty balls, using
the actual counts $h$. This proves the bound when
$\mathfrak m_T(p_{\widehat F_n},p_{F_0})\le c_\eta\Delta_0^T$.
Otherwise the integral over $\{\rho<\eta\Delta_0\}$ is at most
$(\eta\Delta_0)^{2m_+}$, which suffices. Applying
Lemma~\ref{lem:heatlosscomparison} with order $2m_+$ now gives
the second term in each transport bound in
\eqref{eq:freeallocatedgaps}.

If $\sqrt n\,\Delta_0^T\to\infty$, the moment condition holds
with probability tending to one. On the allocation event, apply
the moment version of Theorem~\ref{thm:overfitmulti}(ii) with
$L=1$, $s_1=k_0$ and $K_1=K$. Then $\Delta_1=\Delta_0$ and
$T_1=T$. Each ball has mass at least half its true mass.
In \eqref{eq:unsharedclustererrors} we may replace $h_j$ by $m_j$
because $h_j\le m_j$ and the moment discrepancy divided by
$\Delta_0^T$ is at most one. The linear bound applies when
$m_j=1$. This proves \eqref{eq:freeallocatedconditional}.

If $K=k_0\ge2$, every $m_j$ is one and $T=4k_0-2$.
The moment bounds in Theorem~\ref{thm:unstructured}(i) give
the two transport rates in \eqref{eq:freeallocatedgaps}.
For the masses, use Lemma~\ref{lem:transportpartition} with
$q=T$ and the heat transport estimate in Step~1 of the proof
of Theorem~\ref{thm:unstructured} in Appendix~\ref{proof:unstructured}.
For the individual errors, apply \eqref{eq:unstructuredcoordinates}
with a radius factor smaller than $\min\{\eta,1/4\}$. The
resulting matching agrees with the allocation. If $K=k_0=1$,
then $\Delta_0=1$ and the first two raw moments control the mean
and covariance linearly, as in Proposition~\ref{prop:momentest}.

Markov's inequality for the moment error gives the probability
bounds after adding the probability of allocation failure.
For \eqref{eq:freeallocatedconditional}, the probability that
the moment threshold fails is at most
$C/(\sqrt n\,\Delta_0^T)$. This also proves the stated uniformity.
If the allocation holds on every sample, apply Jensen's
inequality to each power of the moment error and take the
smaller expectation bound in each minimum.

\emph{Part (ii). Upper bounds.}
Fit over $\mathcal K_\Delta$, using zero weight for the $k-k_0$
unused slots. Corollary~\ref{cor:densityLtwo} gives expected
$L^2$ error at most $Cn^{-1/2}$ for the degree-$(4k-2)$ fit.
The proof of Theorem~\ref{thm:statfreecluster}(ii) in
Appendix~\ref{proof:statfreecluster} uses only this density
bound and the fact that the truth and the fit belong to
$\mathcal K_\Delta$. It therefore gives
\eqref{eq:statfreenormalized} and the upper bounds on both
full marginal risks for the larger moment degree as well.

For the joint risk, couple the common mass within each cluster
using the single matching in \eqref{eq:grouploss}. As in
Appendix~\ref{proof:statfreecluster}, the cost per unit mass
in a nonsingleton cluster is bounded by
\[
 L_{\mu,\ell}+L_{\Sigma,\ell}
       + A(\Delta+\Delta^2)L_{w,\ell}.
\]
By \eqref{eq:clusterlossdecomposition} and
\eqref{eq:statfreenormalized}, its expectation is at most
$C\min\{\Delta,n^{-1/2}\Delta^{-(R-1)}\}$ since $R_\ell\le R$
and $\Delta\le1$. In a singleton cluster the true and fitted
parameters are both within $O(\Delta)$ of the prescribed center.
Together with the singleton estimate this bounds the expected
cost by $C\min\{\Delta,n^{-1/2}\}$. The unmatched mass vanishes
when the masses are known. Otherwise its expectation is $O(n^{-1/2})$, and it
travels a bounded distance. This proves the joint upper bound.

\emph{Part (ii). Lower bounds.}
The class $\mathcal K_\Delta$ of possible truths is the same as
in Theorem~\ref{thm:statfreecluster}(ii). The lower bounds for the
full marginals in Appendix~\ref{proof:statfreecluster} apply to
every measurable estimator, irrespective of the fitted budget.
They therefore give both marginal lower bounds in
\eqref{eq:freeprescribedminimax}, including the contributions
from unknown cluster masses.

By \eqref{eq:heatlossjoint}, the joint minimax risk is at least
the larger of the two marginal minimax risks. The mean marginal
gives the lower bound for known masses. If the masses vary and
$L\ge2$, two distinct centers must differ in their means or
their covariances. At least one marginal then contributes the
additional $n^{-1/2}$ lower bound. The maximum of the two bounds
is at least half their sum.
\end{proofbody}

\subsubsection{Proof of Theorem~\ref{thm:fixedtruthrisk}}\label{proof:fixedtruthrisk}
\begin{proofbody}
\emph{Part (i).}
Since $k_0<k$, the true measure belongs to the class over which
we minimize the empirical moment discrepancy. Moreover,
$R_0\le4k-2$, so all the moments required by
Theorem~\ref{thm:freeoverfitglobal}(i) enter the criterion.
Applying the moment version of \eqref{eq:freeoverfitgapheat},
followed by Cauchy--Schwarz and \eqref{eq:momenthighrisk} with
$s=1$, gives
\begin{equation}\label{eq:overfitmomentexpectationdetail}
 \begin{aligned}
 \Delta_0^{4(k_0-1)}
 \E_{F_0} W_{2m_*,\rho}(\widehat F_n,F_0)^{2m_*}
 &\le C\E_{F_0}\mathfrak m_{R_0}(p_{\widehat F_n},p_{F_0})\\
 &\le C\bigl\{\E_{F_0}
       \mathfrak m_{4k-2}(p_{\widehat F_n},p_{F_0})^2\bigr\}^{1/2}
 \le C'n^{-1/2}.
 \end{aligned}
\end{equation}
Dividing by $\Delta_0^{4(k_0-1)}$ proves
\eqref{eq:freegapriskheat}.

For the ordinary transport losses, apply the moment versions of
\eqref{eq:freeoverfitgapjoint} and \eqref{eq:freeoverfitgapcov}.
Each loss is bounded by both terms in its minimum. Take
expectations in each bound separately and apply Jensen's
inequality to the moment discrepancy. The exponents are
$1/R_0$ and $1/(2m_*)$ for joint transport, and $2/R_0$ and
$1/m_*$ for the covariance marginal. All lie in $(0,1]$.
Substituting the moment bound in \eqref{eq:overfitmomentexpectationdetail}
and taking the smaller bound for each loss gives
\eqref{eq:freegaprisk} and \eqref{eq:freegapriskcov}.
Projecting a joint coupling onto the means proves the
mean-marginal bound.

\emph{Part (ii).}
The class of truths is the same as in
Theorem~\ref{thm:globalnonsharedrisk}(ii). The lower bounds in
\eqref{eq:globalseparatedminimax} for the three transport losses
hold for all measurable estimators, hence also for those returning
at most $k$ atoms.

For the upper bounds, apply Proposition~\ref{prop:momentest}
with degree $4k-2$ to $\mathcal P_{k_0}(\Theta_p)\subset
\mathcal P_k(\Theta_p)$. Since $R=4k_0-2\le4k-2$, Cauchy--Schwarz and
\eqref{eq:momenthighrisk} with $s=1$ bound the expected moment
discrepancy through degree $R$ by $Cn^{-1/2}$. The proof of
Theorem~\ref{thm:globalnonsharedrisk}(i) in
Appendix~\ref{proof:globalnonsharedrisk} now gives the joint
and covariance bounds in \eqref{eq:globalseparatedrisks}
and \eqref{eq:globalseparatedcov}. Projecting onto the means and
using $\Delta_{\rm par}(F_0)\ge\delta$ proves the three upper
bounds in \eqref{eq:freeoverfitminimax}.
\end{proofbody}

\subsection{Justification of Remark~\ref{rem:transfer} (rates from density estimates)}\label{app:densitytransfer}

Suppose
$d(\widehat p_n,p_0)=O_P(\varepsilon_n)$. Let $\mathcal A_n$
be the event that the chosen inverse bound applies, with a
constant uniform in $n$, and suppose $\Pr(\mathcal A_n^c)\to0$.
Any additional
allocation or neighborhood conditions must also be verified.

Write the bound for the loss under consideration as
$L_n\le C\Psi_n(d(\widehat p_n,p_0))$ on $\mathcal A_n$.
The functions $\Psi_n$ appearing here are finite sums, minima
or maxima of terms $A_nt^a$ with $A_n\ge0$ and $0<a\le1$.
They are nondecreasing and satisfy $\Psi_n(Kt)\le K\Psi_n(t)$
for $K\ge1$. Thus
\[
 \Pr\{L_n>CK\Psi_n(\varepsilon_n)\}
 \le\Pr(\mathcal A_n^c)+\Pr\{d(\widehat p_n,p_0)>K\varepsilon_n\},
\]
which gives $L_n=O_P(\Psi_n(\varepsilon_n))$.
The substitution applies separately to each loss. For instance,
projection gives the joint transport rate as an upper bound for
the mean marginal. The sharper covariance rate follows from the
bound for that marginal.

For a posterior $\Pi_n$, let $\mathcal A_n$ denote the set of
parameters satisfying the same hypotheses. If, in $P_0$ probability,
\[
 \Pi_n\{d(p,p_0)>K_n\varepsilon_n\mid X_{1:n}\}
 +\Pi_n(\mathcal A_n^c\mid X_{1:n})\longrightarrow0,
\]
then the posterior mass of parameters with loss exceeding
$C\Psi_n(K_n\varepsilon_n)$ also tends to zero, by monotonicity.
This conclusion uses the multiplier $K_n$ in the density premise,
whether fixed or diverging.

\subsection{Likelihood estimation over a finite net}\label{app:net}

We construct the net within the prescribed parameter class and
maximize the likelihood over its points. Using the square roots
of the weights as coordinates keeps the Hellinger comparison
uniform even when some weights vanish.

\subsubsection{Hellinger risk and tail bounds}

\begin{proposition}[Density estimation by likelihood maximization over a finite net]\label{prop:net}
Let $\mathcal K$ be a nonempty compact class of labeled Gaussian
mixtures with at most $b$ slots satisfying Assumption~\ref{ass:parameters}.
For $\vartheta_0\in\mathcal K$ write $p_0=p_{\vartheta_0}$.
The weights are nonnegative and sum to one. Zero weights and repeated
parameter pairs are allowed. The covariance matrices may be shared
or component-specific. There is a measurable finite-net likelihood
estimator $\widehat p_n\in\{p_\vartheta:\vartheta\in\mathcal K\}$
such that, uniformly over $\vartheta_0\in\mathcal K$,
\[
 h(\widehat p_n,p_0)=\bigO_P\!\left(\sqrt{\frac{\log n}{n}}\right)
\]
and, for all $n\ge2$,
\begin{equation}\label{eq:netexpectedrisk}
 \sup_{\vartheta_0\in\mathcal K}
 \E_{\vartheta_0}\!\left[
       h^2(\widehat p_n,p_0)+\|\widehat p_n-p_0\|_2^2\right]
       \le C\frac{\log n}{n}.
\end{equation}
More precisely, for constants $C_0,C_1,C_2$ and a fixed integer $D$,
the same estimator satisfies, for every $r>0$ and $n\ge2$,
\begin{equation}\label{eq:nettail}
 \sup_{\vartheta_0\in\mathcal K}
 \Pr_{\vartheta_0}\!\left\{
 h(\widehat p_n,p_0)\ge r+C_1n^{-2}\right\}
 \le C_0 n^{2D}e^{-nr^2}+C_2n^{-3/2}.
\end{equation}
The constants depend only on the dimension, the bounds in
Assumption~\ref{ass:parameters} and the slot budget. The class may
impose additional compact cluster or local
neighborhood constraints, provided it contains the truth. The net
is constructed inside that class. No preliminary localization or
positive lower bound on individual weights is assumed.
\end{proposition}

The two terms in \eqref{eq:nettail} have different origins.
The first bounds the probability of selecting a distant candidate
when the observations come from a nearby point of the net. The
second accounts for replacing that sampling law by the true one.
For squared $L^2$ loss alone, the moment estimator in
Corollary~\ref{cor:densityLtwo} attains order $1/n$ without the
logarithmic factor.

\subsubsection{Proof of Proposition~\ref{prop:net}}\label{proof:net}
\begin{proofbody}
\textit{Step 1. Construct a net that remains valid at zero weights.}
Use all $b$ square-root weight coordinates
$s_i=\sqrt{w_i}$, all mean coordinates, and all independent
covariance entries. In the shared model one may retain a copy of
the common covariance in each slot and impose equality of these
copies. Thus both models embed in a fixed bounded Euclidean box
of dimension $D=b\{1+p+p(p+1)/2\}$. The transformed feasible
set $K$ is compact because the square-root map is continuous on
the closed simplex and the remaining coordinates are unchanged.
Its inverse in the weight coordinates is $w_i=s_i^2$, so each
point of $K$ specifies a parameter in $\mathcal K$.
All constraints, including $s_i\ge0$, $\sum_i s_i^2=1$, and
any prescribed cluster or covariance identities, are retained.

Partition the surrounding box into half-open cubes of side $n^{-2}$,
with a consistent convention for its outer faces. For every cube
meeting $K$, choose one point of its intersection with $K$, before
observing the data. The number $N_n$ of selected points satisfies
$N_n\le C_0n^{2D}$, where $C_0$ depends only on the surrounding
box. Every point of $K$ is within $\sqrt D\,n^{-2}$ of a
selected point. Equation~\eqref{eq:sqrtweighthellinger} therefore
gives a net of densities $q_1,\ldots,q_{N_n}$ such that
\begin{equation}\label{eq:netapproximation}
 \sup_{\vartheta\in\mathcal K}\min_{1\le i\le N_n}
              h(p_\vartheta,q_i)\le C_1 n^{-2}.
\end{equation}
Every $q_i$ belongs to the stipulated class. No convexity or
positive coordinate margin was used in its selection.

Choose the index maximizing $\sum_{j=1}^n\log q_i(X_j)$,
breaking ties by the smallest index, and let $\widehat p_n$ be
its density. Each $q_i$ is strictly positive everywhere because
its nonnegative weights sum to one and every Gaussian component
is strictly positive. Hence the finite log likelihoods are
well-defined measurable functions. The fixed tie rule makes the
selected index, and therefore the estimator, measurable.

\textit{Step 2. Prove the finite-sample tail inequality.}
Fix any true $p_0$ in the class and choose a net point $q_0$
satisfying \eqref{eq:netapproximation}. First let the observations
have density $q_0$. For a fixed net point $q$ with
$h(q,q_0)\ge r$, Markov's inequality applied to the square
root of its likelihood ratio gives
\begin{align*}
 \Pr_{q_0}\left\{\prod_{j=1}^n\frac{q(X_j)}{q_0(X_j)}\ge1\right\}
 &\le\E_{q_0}\prod_{j=1}^n\sqrt{q(X_j)/q_0(X_j)}\\
 &=\left(\int\sqrt{q q_0}\right)^n
  =(1-h^2(q,q_0))^n\le e^{-nr^2}.
\end{align*}
The factorization uses independence, and the last step uses $1-x\le e^{-x}$. The candidate $q_0$ belongs to the net. Hence if
$h(\widehat p_n,q_0)\ge r$, some point at distance at least $r$
has likelihood no smaller than that of $q_0$. The union bound yields
\[
 \Pr_{q_0}\{h(\widehat p_n,q_0)\ge r\}
       \le C_0n^{2D}e^{-nr^2}.
\]

By the product total-variation bound \eqref{eq:productTV} and
the approximation guarantee \eqref{eq:netapproximation},
\[
 \TV(p_0^{\otimes n},q_0^{\otimes n})
 \le\sqrt{2n}\,h(p_0,q_0)
 \le\sqrt2 C_1 n^{-3/2}.
\]
Thus the probabilities of any sample event under these two laws
differ by at most $C_2n^{-3/2}$, where $C_2=\sqrt2 C_1$.
The Hellinger triangle inequality follows from its representation
as $2^{-1/2}$ times the $L^2$ distance of square roots. Since
$h(p_0,q_0)\le C_1n^{-2}$, it gives the event inclusion
\[
 \{h(\widehat p_n,p_0)\ge r+C_1n^{-2}\}
       \subset\{h(\widehat p_n,q_0)\ge r\}.
\]
Combining this inclusion with the two preceding probability
comparisons proves \eqref{eq:nettail}, with constants independent
of the particular truth and of the closed restrictions defining
$\mathcal K$. Choosing $r=K_0\sqrt{\log n/n}$ with
$K_0^2>2D+1$ makes its first term tend to zero, uniformly over
the class. The approximation term $C_1n^{-2}$ is smaller than
this rate. This proves the asserted uniform $O_P$ conclusion.

\textit{Step 3. Integrate the tail to obtain the expected risks.}
Let $H_n=h(\widehat p_n,p_0)$ and $a_n=C_1n^{-2}$.
Since $0\le H_n\le1$, Tonelli's theorem gives
$\E H_n^2=\int_0^1\Pr\{H_n^2>s\}\,ds$.
For all sufficiently large $n$, put
\[
 s_n=\max\left\{4a_n^2,
                \frac{4(2D+2)\log n}{n}\right\}<1.
\]
If $s\ge s_n$, then $\sqrt s\ge2a_n$ and the choice
$r=\sqrt s/2$ in \eqref{eq:nettail} gives
\[
 \Pr\{H_n^2>s\}
       \le C_0n^{2D}e^{-ns/4}+C_2n^{-3/2}.
\]
Indeed, $\sqrt s\ge r+a_n$, so the event on the left is
contained in the event bounded by that equation. Integration yields
\begin{align*}
 \E H_n^2
 &\le s_n+C_0n^{2D}\int_{s_n}^1e^{-ns/4}\,ds
                         +C_2n^{-3/2}\\
 &\le s_n+4C_0n^{2D-1}e^{-ns_n/4}+C_2n^{-3/2}\\
 &\le s_n+4C_0n^{-3}+C_2n^{-3/2}
 \le C\frac{\log n}{n}.
\end{align*}
The penultimate inequality uses
$ns_n/4\ge(2D+2)\log n$. Enlarging $C$ covers the finitely
many remaining $n\ge2$, because $H_n^2\le1$.
Every density in the class is bounded by
$B_p=(2\pi\underline v)^{-p/2}$. Pointwise factorization gives
\[
 \|\widehat p_n-p_0\|_2^2
 =\int(\sqrt{\widehat p_n}-\sqrt{p_0})^2
             (\sqrt{\widehat p_n}+\sqrt{p_0})^2
 \le8B_p H_n^2.
\]
Taking expectations proves \eqref{eq:netexpectedrisk}.
A neighborhood defined using the truth must still be supplied as
the feasible class. The construction provides no data-driven
localization. All conclusions hold on its boundary, including at
zero mixture weights.
\end{proofbody}
\fi
\ifdefined\ArticleOnly
\else
\section{Gaussian densities, transport distances, and heat expansions}\label{sec:toolkit}

The analytic tools serve two purposes. Upper recovery bounds use
exact polynomial tests and a comparison of their expectations with
density distance. Lower constructions use heat expansions with a
remainder proportional to the parameter difference. We first fix
the neighborhoods on which these estimates are uniform, then prove
the transport and density comparisons, the expansions, and derivative
independence. The final polynomial identities relate observation
moments to heat moments. Raw-moment comparison is proved directly
in dimension $p$; Appendix~\ref{sec:geometrytools} develops the
matrix form of the cluster expansions.

\subsection{Uniform neighborhoods and constants}

Fix a compact center set
\begin{equation}\label{eq:centerbox}
 \mathcal C=[-M_c,M_c]\times[v_c^-,v_c^+],\qquad 0<v_c^-\le v_c^+<\infty.
\end{equation}
For derivative estimates, enlarge the normalized shape box from
$|a_i|,|b_i|\le A$ to $|a_i|,|b_i|\le A+1$, and allow weights
of absolute value at most two. No separation condition is imposed on
this enlarged box, so segments between admissible shapes remain
available for Taylor expansion. Set
\begin{equation}\label{eq:Deltaanalytic}
 \Delta_{\rm an}=\min\left\{1,\sqrt{\frac{v_c^-}{8(A+1)}}\right\}.
\end{equation}
For $|z|\le\Delta_{\rm an}$, every variance $v_c+z^2b$ in this box lies between $7v_c/8$ and $9v_c/8$. In particular it is positive. The enlarged coordinate box is convex. Segments between admissible
shapes therefore stay inside it, even if component separation is
lost along a segment.

For a normalized cluster of size $s$, a constant $C$ may depend on $s,A,w_*,a_*,\mathcal C$, a fixed maximum derivative order, and, in a local theorem, the stated lower singular-value bound. A multicluster constant may also depend on the compact set of separated cluster centers. The constants are fixed before any normalized neighborhood or
analytic radius is reduced. Arguments using density expansions
specify their remainder-absorption conditions explicitly and take
$\Delta_0\le\Delta_{\rm an}$. The polynomial argument in
Lemma~\ref{lem:generaltransfer} applies for all $0<\Delta\le1$
with physical parameters in the fixed compact box.
No constant depends on the
value of a shrinking separation scale.

For labeled normalized shapes, write
\[
 |\theta-\widetilde\theta|_1=\sum_i(|w_i-\widetilde w_i|+|a_i-\widetilde a_i|+|b_i-\widetilde b_i|).
\]
In the shared model, the common $b$ difference is counted once. Taking the minimum over label permutations gives the scalar version
of $e(\theta,\widetilde\theta)$ defined in
Section~\ref{subsec:normalized}. In coordinates with total weight one, removing the last weight gives a coordinate norm equivalent to this full norm: indeed, $|\delta w_s|=|\sum_{i<s}\delta w_i|\le\sum_{i<s}|\delta w_i|$. Thus the two $\ell^1$ norms differ by a factor of at most two.

The heat-adapted separation condition implies a positive separation in ordinary shape coordinates. If $|a_i-a_j|+\sqrt{|b_i-b_j|}\ge a_*$, then at least one summand is at least $a_*/2$, and therefore
\begin{equation}\label{eq:ordinaryshapegap}
 |a_i-a_j|+|b_i-b_j|\ge d_*:=\min\{a_*/2,a_*^2/4\}>0.
\end{equation}
If a matched shape difference is less than $d_*/4$, each candidate pair is within $d_*/4$ of its matched reference pair. It cannot also be within $d_*/4$ of a different reference pair, by the triangle inequality and \eqref{eq:ordinaryshapegap}. Consequently, each differential argument can use a fixed local
labeling. In a subsequence argument, a single permutation can likewise
be selected after passage to a subsequence, since there are only $s!$
possibilities.

\subsection{Transport identities and elementary density comparisons}

The transport arguments serve three purposes. A prescribed coupling
bounds ordinary errors; a common heat-cost comparison converts a
single joint bound into mean and covariance rates; and a localized
test function verifies that a sharpness path moves the marginal
being estimated. We establish these facts before comparing the
density distances. All coupling statements retain the original
probability weights and require no lower bound on them.

\begin{lemma}[One-dimensional transport and finite-support couplings]
\label{lem:transport}
Let $P,Q$ be probability measures on $\R$ with finite first moments,
and let $F_P,F_Q$ be their distribution functions. Then
\begin{equation}\label{eq:KR}
 W_1(P,Q)=\int_\R|F_P(x)-F_Q(x)|\dd x
 =\sup_{\Lip(\psi)\le1}
 \left|\int\psi\dd(P-Q)\right|
 =\sup_{\substack{\psi\in C^\infty(\R)\\ \Lip(\psi)\le1}}
 \left|\int\psi\dd(P-Q)\right|.
\end{equation}
Moreover, if $P=\sum_iw_i\delta_{x_i}$ and
$Q=\sum_i\widetilde w_i\delta_{y_i}$ have finite support, then
\begin{equation}\label{eq:matchedcoupling}
 W_1(P,Q)\le\sum_i\min(w_i,\widetilde w_i)|x_i-y_i|
 +\frac{\operatorname{diam}(\operatorname{supp}P\cup
 \operatorname{supp}Q)}{2}\sum_i|w_i-\widetilde w_i|.
\end{equation}
The latter inequality also holds on any metric space $(E,d)$,
with $d(x_i,y_i)$ in place of $|x_i-y_i|$.
\end{lemma}

\begin{proof}
The first two equalities in \eqref{eq:KR} are the standard
one-dimensional representation of $W_1$ and the
Kantorovich--Rubinstein duality formula, respectively;
see \citet{villani2009}.
The last equality follows by mollification, which preserves
the Lipschitz bound and approximates Lipschitz functions uniformly. To prove \eqref{eq:matchedcoupling}, first transport
$\min(w_i,\widetilde w_i)$ from $x_i$ to $y_i$ for each $i$.
The remaining mass on each side is
\[
 1-\sum_i\min(w_i,\widetilde w_i)
 =\frac12\sum_i|w_i-\widetilde w_i|.
\]
Couple the remaining masses arbitrarily. Each transport distance
is at most $\operatorname{diam}(\operatorname{supp}P\cup
\operatorname{supp}Q)$, which proves \eqref{eq:matchedcoupling}.
The same argument applies on any metric space.
\end{proof}

\begin{lemma}[Heat transport, ordinary losses, and rescaling]
\label{lem:heatlosscomparison}
Let $K\subset\R^p\times\mathbb S_p$ be compact and let
$P,Q$ be finitely supported probability measures on $K$.

\textit{(i) Loss comparison.}
Write
\[
 D_a=\sup_{(a,B),(a',B')\in K}\|a-a'\|_2,\qquad
 D_\rho=\sup_{z,z'\in K}\rho(z,z').
\]
For every $q\ge2$ we have
\begin{align}
 W_1(G_P,G_Q)&\le W_{q,\rho}(P,Q),\qquad
 W_1(V_P,V_Q)\le W_{q,\rho}(P,Q)^2,
 \label{eq:heatlossmarginals}\\
 \max\{W_1(G_P,G_Q),W_1(V_P,V_Q)\}
 &\le W_1^{\rm par}(P,Q)\notag\\
 &\le W_{q,\rho}(P,Q)+W_{q,\rho}(P,Q)^2\notag\\
 &\le (1+D_\rho)W_{q,\rho}(P,Q).
 \label{eq:heatlossjoint}
\end{align}
Conversely,
\begin{equation}\label{eq:ordinarytoheat}
 W_{q,\rho}(P,Q)^q\le
 2\max\{1,D_a\}\max\{1,D_\rho\}^{q-2}
 W_1^{\rm par}(P,Q).
\end{equation}

\textit{(ii) Rescaling.}
For $\delta>0$ and fixed $m\in\R^p$, $S\in\mathbb S_p$,
let $T_\delta(a,B)=(m+\delta a,S+\delta^2B)$ and let
$P^\delta,Q^\delta$ be the image measures.
For every $q\ge1$,
\begin{equation}\label{eq:heatlossscaling}
 W_{q,\rho}(P^\delta,Q^\delta)=\delta W_{q,\rho}(P,Q),\quad
 W_1(G_{P^\delta},G_{Q^\delta})=\delta W_1(G_P,G_Q),\quad
 W_1(V_{P^\delta},V_{Q^\delta})=\delta^2W_1(V_P,V_Q).
\end{equation}
Moreover,
\begin{equation}\label{eq:jointlossscaling}
 \min\{\delta,\delta^2\}W_1^{\rm par}(P,Q)
 \le W_1^{\rm par}(P^\delta,Q^\delta)
 \le\max\{\delta,\delta^2\}W_1^{\rm par}(P,Q).
\end{equation}
\end{lemma}

\begin{proof}
\textit{(i) Loss comparison.}
Let $\pi$ be an optimal coupling for $W_{q,\rho}(P,Q)$, so that
$\int\rho^q\,d\pi=W_{q,\rho}(P,Q)^q$. Write $d_a=\|a-a'\|_2$ and
$d_B=\|B-B'\|_F$. Since $d_a\le\rho$ and $d_B\le\rho^2$,
projection and H\"older's inequality give
\[
\begin{aligned}
 W_1(G_P,G_Q)&\le\int d_a\,d\pi\le W_{q,\rho}(P,Q),\\
 W_1(V_P,V_Q)&\le\int d_B\,d\pi\le W_{q,\rho}(P,Q)^2,\\
 W_1(G_P,G_Q)+W_1(V_P,V_Q)
 &\le W_1^{\rm par}(P,Q)
 \le\int(d_a+d_B)\,d\pi\\
 &\le W_{q,\rho}(P,Q)+W_{q,\rho}(P,Q)^2\le(1+D_\rho)W_{q,\rho}(P,Q).
\end{aligned}
\]
This proves \eqref{eq:heatlossmarginals} and \eqref{eq:heatlossjoint}.
Since $d_a\le D_a$ and $\rho\le D_\rho$,
\[
 \rho^q\le\max\{1,D_\rho\}^{q-2}\rho^2
 \le2\max\{1,D_\rho\}^{q-2}(d_a^2+d_B)
 \le2\max\{1,D_a\}\max\{1,D_\rho\}^{q-2}(d_a+d_B).
\]
Integrating against an optimal coupling for
$W_1^{\rm par}(P,Q)$ proves \eqref{eq:ordinarytoheat}.

\textit{(ii) Rescaling.}
Since $\rho(T_\delta z,T_\delta z')=\delta\rho(z,z')$,
a change of variables in the transport costs gives
\eqref{eq:heatlossscaling} for every $q\ge1$. Similarly,
\[
 \min\{\delta,\delta^2\}(d_a+d_B)
 \le\delta d_a+\delta^2d_B
 \le\max\{\delta,\delta^2\}(d_a+d_B),
\]
which yields \eqref{eq:jointlossscaling}.
\end{proof}

\begin{lemma}[Transport separation along smooth atomic paths]
\label{lem:atomicpath}
Let $\mathcal V$ be $\R^p$, $\mathbb S_p$, or
$\R^p\times\mathbb S_p$, equipped with a fixed norm $\|\cdot\|$,
and let $W_1$ be the induced Wasserstein distance.
Fix $\epsilon>0$. For $i=1,\ldots,s$, let
$w_i^\pm:[-\epsilon,\epsilon]\to\R$ and
$z_i^\pm:[-\epsilon,\epsilon]\to\mathcal V$ be $C^2$ paths such that
\[
 P_t=\sum_{i=1}^s w_i^+(t)\delta_{z_i^+(t)},\qquad
 Q_t=\sum_{i=1}^s w_i^-(t)\delta_{z_i^-(t)}
\]
are probability measures for every $|t|\le\epsilon$. Assume that
\[
 w_i^+(0)=w_i^-(0)=w_i>0,\qquad
 z_i^+(0)=z_i^-(0)=z_i,
\]
where $z_1,\ldots,z_s$ are pairwise distinct. Set
\[
 \dot w_i=(w_i^+)'(0)-(w_i^-)'(0),\qquad
 \dot z_i=(z_i^+)'(0)-(z_i^-)'(0).
\]
There exist $c,C>0$ and $t_0\in(0,\epsilon]$ such that,
for every $|t|\le t_0$,
\begin{equation}\label{eq:atomicpathtransport}
 \begin{cases}
 c|t|\le W_1(P_t,Q_t)\le C|t|,
 &\text{if $(\dot w_i,\dot z_i)\ne(0,0)$ for some $i$},\\
 W_1(P_t,Q_t)\le Ct^2,
 &\text{if $(\dot w_i,\dot z_i)=(0,0)$ for every $i$}.
 \end{cases}
\end{equation}
The constants depend only on $s,\epsilon$, the reference parameters
$(w_i,z_i)$, and the $C^2$ bounds of the paths. In the first case,
$c$ and $t_0$ may also depend on
$\max_i(|\dot w_i|+\|\dot z_i\|)>0$.
\end{lemma}

\begin{proof}
Taylor's formula and \eqref{eq:matchedcoupling} give
\[
 W_1(P_t,Q_t)
 \le C\sum_i\bigl(
 |w_i^+(t)-w_i^-(t)|
 +\|z_i^+(t)-z_i^-(t)\|
 \bigr)
 \le C|t|.
\]
If $(\dot w_i,\dot z_i)=(0,0)$ for every $i$, each difference
is $O(t^2)$, yielding the quadratic bound.

Suppose now that $(\dot w_i,\dot z_i)\ne(0,0)$ for some $i$.
Since the $z_i$ are distinct, smooth cutoffs with disjoint supports
allow us to prescribe the values and gradients of a test function
independently at these points. We can therefore choose
$\psi\in C_c^\infty(\mathcal V)$ with $\Lip(\psi)\le1$ such that
\[
 L:=\sum_i\bigl(
 \dot w_i\psi(z_i)
 +w_i\langle\nabla\psi(z_i),\dot z_i\rangle
 \bigr)>0.
\]
Indeed, a nonzero $\dot w_i$ can be detected by prescribing
$\psi(z_i)$ and setting all other values and gradients to zero;
if all $\dot w_i$ vanish, a nonzero $\dot z_i$ can be detected
by prescribing $\nabla\psi(z_i)$ instead.
Taylor's formula then gives
\[
 \int\psi\,d(P_t-Q_t)=Lt+O(t^2).
\]
Since $\Lip(\psi)\le1$, for sufficiently small $|t|$,
\[
 W_1(P_t,Q_t)
 \ge\left|\int\psi\,d(P_t-Q_t)\right|
 \ge\frac L2|t|,
\]
which proves the lower bound.
\end{proof}

The criterion applies to a marginal only after its reference atoms
are identified. Distinct joint parameter pairs need not have distinct
means or distinct covariances. Accordingly, its applications below
check the marginal support and the corresponding derivative
separately; a nonzero derivative of the full parameter vector alone
does not justify a marginal transport lower bound.

\begin{lemma}[Transport near a finitely supported measure]
\label{lem:transportpartition}
Let $P_0=\sum_{j=1}^{k_0} w_j^0\delta_{z_j^0}$ be a probability measure on a metric space $(X,d)$, with $w_j^0>0$ and distinct $z_j^0$, and let $\Delta>0$ be any lower bound on all pairwise distances
$d(z_i^0,z_j^0)$, $i\ne j$. For $k_0=1$ one may take $\Delta=1$.
Let $P$ be a probability measure supported on at most $k$ points.
For $0<\eta<1/2$ and $q\ge1$, set
\[
 A_j=B_d(z_j^0,\eta\Delta)\quad(1\le j\le k_0),\qquad
 A_0=X\setminus\bigcup_{j=1}^{k_0} A_j,\qquad
 W_j=P(A_j)\quad(0\le j\le k_0).
\]
Then
\begin{align}
 W_0+\sum_{j=1}^{k_0}|W_j-w_j^0|
 &\le2(\eta\Delta)^{-q}W_{q,d}(P,P_0)^q,
 \label{eq:partitionmass}\\
 \sum_{j=1}^{k_0}\int_{A_j}d(z,z_j^0)^q\,dP(z)
 &\le W_{q,d}(P,P_0)^q.
 \label{eq:partitionwithin}
\end{align}
If
$
 W_{q,d}(P,P_0)^q
 \le\frac14(\eta\Delta)^q\min_jw_j^0,
$
then, writing $m_j=\#(\operatorname{supp}P\cap A_j)$,
\[
 W_j\ge\frac{w_j^0}{2},\qquad
 1\le m_j\le k-k_0+1\quad(1\le j\le k_0),\qquad
 \min_jm_j\le\lfloor k/k_0\rfloor.
\]
In particular, if $k=k_0$, each $A_j$ contains exactly one
atom of $P$ and $P(A_0)=0$.
\end{lemma}

\begin{proof}
\textit{Step 1: transport estimates.}
The balls $A_j$ are disjoint since $2\eta<1$.
Fix $\pi\in\Pi(P,P_0)$. Since
$\pi(A_j\times\{z_j^0\})\le\min\{W_j,w_j^0\}$,
\[
 \begin{aligned}
 W_0+\sum_{j=1}^{k_0}|W_j-w_j^0|
 &=2\left(1-\sum_{j=1}^{k_0}\min\{W_j,w_j^0\}\right)\\
 &\le2\sum_{j=1}^{k_0}\pi(A_j^c\times\{z_j^0\})\\
 &\le2(\eta\Delta)^{-q}\int_{X\times X}d(z,z')^q\,d\pi(z,z').
 \end{aligned}
\]
where the last inequality uses
$d(z,z_j^0)\ge\eta\Delta$ on $A_j^c$.

For $z\in A_j$ and $i\ne j$,
\[
 d(z,z_i^0)\ge\Delta-d(z,z_j^0)>d(z,z_j^0).
\]
Thus $z_j^0$ is the nearest atom of $P_0$ to $z$, and
\[
 \sum_{j=1}^{k_0}\int_{A_j}d(z,z_j^0)^q\,dP(z)
 \le\int_{X\times X}d(z,z')^q\,d\pi(z,z').
\]
Taking the infimum over $\pi$ proves
\eqref{eq:partitionmass} and \eqref{eq:partitionwithin}.

\textit{Step 2: atom counts.}
Under the smallness condition, \eqref{eq:partitionmass} gives
\[
 W_j\ge w_j^0-\frac12\min_iw_i^0
 \ge\frac12w_j^0>0.
\]
Hence every $A_j$ contains at least one atom of $P$, so $m_j\ge1$ and, since the balls are disjoint, $\sum_{j=1}^{k_0} m_j\le k$.
It follows that $m_j\le k-k_0+1$ for every $j$ and
$\min_jm_j\le\lfloor k/k_0\rfloor$.
If $k=k_0$, each ball contains exactly one atom,
leaving no atoms in $A_0$.
\end{proof}

\begin{lemma}[Density distances, weighted norms, and moments]\label{lem:distances}
Let $f,g$ be Gaussian mixture densities on $\R^p$ with parameters in $\Theta_p$, and set $B_p=(2\pi\underline v)^{-p/2}$. Then
\begin{equation}\label{eq:HellL2}
 \|f-g\|_2\le\sqrt{8B_p}\,h(f,g).
\end{equation}
If $g\ge cr$ for some positive probability density $r$ and constant $c>0$, then
\begin{equation}\label{eq:Hellweighted}
 h(f,g)\le(2c)^{-1/2}\left(\int_{\R^p}\frac{(f-g)^2}{r}\dd x\right)^{1/2}.
\end{equation}
Moreover, for every integer $R\ge0$, there exists a constant $C_{p,R}$, depending only on $p,R$ and the bounds defining $\Theta_p$, such that
\begin{equation}\label{eq:Hmoment}
 \max_{|\alpha|\le R}\left|\int_{\R^p}x^\alpha(f-g)\dd x\right|\le C_{p,R}h(f,g).
\end{equation}
\end{lemma}

\begin{proof}
Factor $f-g=(\sqrt f-\sqrt g)(\sqrt f+\sqrt g)$.
The upper bound $(\sqrt f+\sqrt g)^2\le4B_p$ gives
\eqref{eq:HellL2}, and the lower bound
$(\sqrt f+\sqrt g)^2\ge g\ge cr$ gives \eqref{eq:Hellweighted}.
Cauchy--Schwarz and the uniform moment bound of order $2R$ yield
\begin{equation}\label{eq:momentCSdetail}
 \left|\int x^\alpha(f-g)\dd x\right|
 \le2h(f,g)\left(\int x^{2\alpha}(f+g)\dd x\right)^{1/2}
 \le C_{p,R}h(f,g),\qquad |\alpha|\le R.
\end{equation}
\end{proof}

%

\begin{lemma}[Hellinger expansion]\label{lem:weightedhellingerexpansion}
Let $\varepsilon>0$ and let $p_t$ be a probability density on $\R^p$ for each $t\in(-\varepsilon,\varepsilon)$, with $p_0>0$. Let $a:(-\varepsilon,\varepsilon)\setminus\{0\}\to(0,\infty)$ satisfy $\lim_{t\to0}a(t)=0$. Suppose that $g$ is measurable, $\int_{\R^p}g^2/p_0\,dx<\infty$, and
\begin{equation}\label{eq:weightedfirstorder}
 \lim_{t\to0}\int_{\R^p}\frac1{p_0}\left(\frac{p_t-p_0}{a(t)}-g\right)^2dx=0.
\end{equation}
Then $\int_{\R^p}g\,dx=0$ and
\begin{equation}\label{eq:sqrtfirstorder}
 \lim_{t\to0}\int_{\R^p}\left(\frac{\sqrt{p_t}-\sqrt{p_0}}{a(t)}-\frac{g}{2\sqrt{p_0}}\right)^2dx=0,\qquad
 \lim_{t\to0}\frac{h^2(p_t,p_0)}{a(t)^2}=\frac18\int_{\R^p}\frac{g^2}{p_0}\,dx.
\end{equation}
\end{lemma}

\begin{proof}
By Cauchy--Schwarz,
\[
 \left|\int_{\R^p}g\,dx\right|^2
 =\left|\int_{\R^p}\left(g-\frac{p_t-p_0}{a(t)}\right)dx\right|^2
 \le\int_{\R^p}\frac1{p_0}\left(g-\frac{p_t-p_0}{a(t)}\right)^2dx
 \longrightarrow0.
\]
Moreover,
\[
 \frac{\sqrt{p_t}-\sqrt{p_0}}{a(t)}-\frac{g}{2\sqrt{p_0}}
 =\frac{(p_t-p_0)/a(t)-g}{\sqrt{p_t}+\sqrt{p_0}}
 +\frac{g}{\sqrt{p_0}}\left(\frac{\sqrt{p_0}}{\sqrt{p_t}+\sqrt{p_0}}-\frac12\right).
\]
The first term on the right-hand side converges to zero in $L^2(dx)$ by \eqref{eq:weightedfirstorder}. For the second term, $p_t/p_0\to1$ in $p_0\,dx$-probability and
\[
 \frac{g^2}{p_0}\left(\frac{\sqrt{p_0}}{\sqrt{p_t}+\sqrt{p_0}}-\frac12\right)^2\le\frac{g^2}{4p_0}.
\]
Dominated convergence along almost surely convergent subsequences therefore proves the first limit in \eqref{eq:sqrtfirstorder}. Taking squared norms gives
\[
 \frac{h^2(p_t,p_0)}{a(t)^2}
 =\frac12\int_{\R^p}\left(\frac{\sqrt{p_t}-\sqrt{p_0}}{a(t)}\right)^2dx
 \longrightarrow\frac18\int_{\R^p}\frac{g^2}{p_0}\,dx,
\]
which is the second limit in \eqref{eq:sqrtfirstorder}.
\end{proof}

\subsection{Raw moments and density distance}

A polynomial is not square integrable on $\R^p$, so ordinary
$L^2$ duality cannot bound raw moments by density distance.
The finite Gaussian structure supplies the missing control.
Lemma~\ref{lem:rawLtwo} proves this comparison independently of
the Hellinger moment bound.
Fourier transforms of Gaussian derivative combinations satisfy
differential equations whose orders and coefficients are uniformly
bounded on the parameter box. These equations control derivatives
at the origin, hence moments, by the $L^2$ norm. The argument is
uniform through collisions and permits arbitrary signed coefficients.

\begin{lemma}[Raw moments controlled by density distance]
\label{lem:rawLtwo}
Fix integers $N\ge1$, $s,T\ge0$. Let
\[
 f(x)=\sum_{i=1}^N\sum_{|\beta|\le s}
 c_{i\beta}\partial_\mu^\beta\ph_p(x;\mu_i,\Sigma_i).
\]
There exists a constant $C_{N,s,T}$, depending only on
$p,N,s,T$ and the bounds defining $\Theta_p$, such that
\begin{equation}\label{eq:rawLtwo}
 \max_{|\alpha|\le T}
 \left|\int_{\R^p}x^\alpha f(x)\,dx\right|
 \le C_{N,s,T}\|f\|_2.
\end{equation}
For two Gaussian mixture densities $p_1,p_2$ with parameters
in $\Theta_p$,
\[
 \max_{|\alpha|\le T}
 \left|\int_{\R^p}x^\alpha(p_1-p_2)\,dx\right|
 \le C_T h(p_1,p_2),
\]
where $C_T$ depends only on $p,T$ and the bounds defining $\Theta_p$.
\end{lemma}

\begin{proof}
\textit{Step 1: a uniform derivative bound for exponential polynomials.}
Consider
\[
 h(t)=\sum_{i=1}^N P_i(t)e^{\alpha_i t+\beta_i t^2/2},\qquad \deg P_i\le r,
\]
where $(\alpha_i,\beta_i)$ range over a fixed compact subset of $\mathbb C^2$. Set $L_i=\frac{d}{dt}-(\alpha_i+\beta_i t)$. Then
\[
 L_i(Pe^{\alpha_jt+\beta_jt^2/2})
 =\bigl(P'+(\alpha_j-\alpha_i+(\beta_j-\beta_i)t)P\bigr)e^{\alpha_jt+\beta_jt^2/2}.
\]
Applying $L_i$ to the $i$th term differentiates its polynomial factor, while increasing the polynomial degree in each other term by at most one. Choose
\[
 m_i=r+1+\sum_{j<i}m_j=(r+1)2^{i-1}.
\]
After applying $L_1^{m_1},\ldots,L_{i-1}^{m_{i-1}}$, the first $i-1$ terms vanish and the polynomial factor in the $i$th term has degree at most $m_i-1$. Applying $L_i^{m_i}$ therefore eliminates this term as well. By induction,
\[
 L_N^{m_N}\cdots L_1^{m_1}h=0.
\]
Equivalently,
\[
 h^{(d_0)}+\sum_{j=0}^{d_0-1}b_j(t)h^{(j)}=0,\qquad d_0=(r+1)(2^N-1),
\]
where the $b_j$ are polynomials in $t$ and the exponent parameters, with uniformly bounded derivatives on $[-1,1]$.

We claim that
\begin{equation}\label{eq:ODEobservation}
 \sum_{j=0}^{d_0-1}|h^{(j)}(0)|^2\le C\|h\|_{L^2(-1,1)}^2.
\end{equation}
Otherwise, there exists a sequence of exponential polynomials
\[
 h_n(t)=\sum_{i=1}^N P_{i,n}(t)
 e^{\alpha_{i,n}t+\beta_{i,n}t^2/2},
 \qquad \deg P_{i,n}\le r,
\]
with exponent parameters in the same compact set, such that,
after normalization,
\[
 \sum_{j=0}^{d_0-1}|h_n^{(j)}(0)|^2=1,\qquad
 \|h_n\|_{L^2(-1,1)}\to0.
\]
By compactness, we may assume that the exponent parameters and initial derivatives converge. Continuous dependence for the ODE then gives $h_n\to h$ in $C^{d_0-1}([-1,1])$. Thus
\[
 h\equiv0,\qquad \sum_{j=0}^{d_0-1}|h^{(j)}(0)|^2=1,
\]
a contradiction. 

\textit{Step 2: control the moments through the Fourier transform.}
With $\widehat f(t)=\int_{\R^p}e^{it^{\mathsf T}x}f(x)\,dx$, we have
\[
 \widehat f(t)=\sum_{i=1}^N P_i(t)e^{it^{\mathsf T}\mu_i-t^{\mathsf T}\Sigma_i t/2},
 \qquad P_i(t)=\sum_{|\beta|\le s}c_{i\beta}(it)^\beta,
\]
and
\[
 \partial^\alpha\widehat f(0)=i^{|\alpha|}\int_{\R^p}x^\alpha f(x)\,dx.
\]
Fix $|\alpha|\le T$ and define, for $0\le j\le p$,
\[
 H_j(t_1,\ldots,t_j)
 =\left(\partial_{t_{j+1}}^{\alpha_{j+1}}\cdots
 \partial_{t_p}^{\alpha_p}\widehat f\right)
 (t_1,\ldots,t_j,0,\ldots,0),
\]
so that $H_0=\partial^\alpha\widehat f(0)$ and $H_p=\widehat f$.
Each $H_j$ retains the same exponential form, with polynomial
degree at most $s+T$. For fixed
$(t_1,\ldots,t_{j-1})\in[-1,1]^{j-1}$, its exponent parameters
as a function of $t_j$ range over a fixed compact set.
Step 1 therefore gives
\[
 |H_{j-1}(t_1,\ldots,t_{j-1})|^2
 =\left|\partial_{t_j}^{\alpha_j}H_j(t_1,\ldots,t_{j-1},0)\right|^2
 \le C\int_{-1}^1|H_j(t_1,\ldots,t_j)|^2\,dt_j,
 \qquad 1\le j\le p.
\]
with a uniform constant $C$. Integrating over the first $j-1$
variables yields
\[
 \|H_{j-1}\|_{L^2([-1,1]^{j-1})}^2
 \le C\|H_j\|_{L^2([-1,1]^j)}^2,
\]
where the norm on the left is understood as $|H_0|$ when $j=1$.
Consequently,
\[
 |\partial^\alpha\widehat f(0)|^2
 \le C^p\int_{[-1,1]^p}|\widehat f(t)|^2\,dt
 \le C^p(2\pi)^p\|f\|_2^2,
\]
by Plancherel's identity. Taking square roots and the maximum
over $|\alpha|\le T$ proves \eqref{eq:rawLtwo}.
The Hellinger bound follows from \eqref{eq:Hmoment}.
\end{proof}

\subsection{The Gaussian heat equation in normed function spaces}\label{app:heatproof}

The heat identity determines the Taylor coefficients pointwise.
To use them in density inequalities, we also need differentiability
and remainder bounds in integral norms. We establish these properties
in $L^2$ and in a Gaussian-weighted space that controls Hellinger
upper bounds.

\subsubsection{Gaussian derivatives and heat expansions}

Write $D=\partial_\mu$ for differentiation of a Gaussian density
with respect to its mean. As in \citet{wu2020}, we use the
monic probabilists' Hermite polynomials
\[
 H_r(y)=(-1)^re^{y^2/2}\frac{\dd^r}{\dd y^r}e^{-y^2/2}.
\]

\begin{lemma}[Derivative formulas and uniform envelopes]
\label{lem:envelopes}
For integers $\alpha,\beta\ge0$, $\mu\in\R$, and $v>0$,
\begin{equation}\label{eq:derivexact}
 \partial_\mu^\alpha\partial_v^\beta\ph(x;\mu,v)
 =2^{-\beta}v^{-(\alpha+2\beta)/2}
 H_{\alpha+2\beta}\left(\frac{x-\mu}{\sqrt v}\right)\ph(x;\mu,v).
\end{equation}
Set $(\mu,v)=(m+za,v_c+z^2b)$,
$f(z,a,b)=\ph(\cdot;\mu,v)$, and
\begin{equation}\label{eq:weightedspace}
 \mathcal H_{m,v_c}
 =L^2\left(\ph(x;m,3v_c/4)^{-1}\dd x\right).
\end{equation}
After reducing $\Delta_{\rm an}$ by a fixed factor if necessary,
for every integer $r\ge0$,
\[
 \max_{\alpha+\beta\le r}
 \|\partial_\mu^\alpha\partial_v^\beta\ph(\cdot;\mu,v)\|_{\mathcal E}
 +\max_{|\gamma|\le r}
 \|\partial_{(z,a,b)}^\gamma f(z,a,b)\|_{\mathcal E}
 \le C_r,
 \qquad
 \mathcal E\in\{L^2(\dd x),\mathcal H_{m,v_c}\},
\]
uniformly on the enlarged shape box and $|z|\le\Delta_{\rm an}$,
where $C_r$ depends only on $r$ and the fixed parameter bounds.
For fixed $(m,v_c)$, both parameter maps are $C^\infty$ into
each $\mathcal E$ on neighborhoods of these parameter sets,
with derivatives given by pointwise differentiation.
\end{lemma}

\begin{proof}
Rodrigues' formula gives \eqref{eq:derivexact} for $\beta=0$.
The identity $\partial_v\ph=\partial_\mu^2\ph/2$ gives the general
case. The chain rule expresses derivatives in $(z,a,b)$ as finite
sums of these derivatives with bounded polynomial coefficients.

For the weighted norm, the exponential factor in the squared
density divided by $\ph(x;m,3v_c/4)$ is
\[
 \exp\left\{-\frac{(x-\mu)^2}{v}+
                  \frac{2(x-m)^2}{3v_c}\right\}.
\]
Since $7v_c/8\le v\le9v_c/8$, the quadratic coefficient in $x-m$
is at most $-2/(9v_c)$. The linear and constant coefficients are
bounded uniformly. Thus each squared derivative, with or without
the weight, is bounded by a fixed polynomial in $|x-m|$ times
$C\exp\{-c(x-m)^2\}$. The strict quadratic bound persists on
a slightly larger open set. Dominated convergence applied there
to the derivative difference quotients proves smoothness in
both norms, with the asserted bounds.
\end{proof}

\begin{lemma}[Heat expansion with parameter-difference remainders]
\label{lem:heat}
For every integer $R\ge0$,
\begin{equation}\label{eq:heatseries}
 \ph(\cdot;m+za,v_c+z^2b)
 =\sum_{r=0}^{R}\frac{z^r}{r!}\poly_r(a,b)
 D^r\ph(\cdot;m,v_c)+\mathcal R_R(z;a,b).
\end{equation}
For a shape $\theta=(w_i,a_i,b_i)_i$, define
\[
 \mathcal R_R(z;\theta)
 :=\sum_iw_i\mathcal R_R(z;a_i,b_i).
\]
For $\mathcal E\in\{L^2(\dd x),\mathcal H_{m,v_c}\}$,
\begin{align}
 \|\mathcal R_R(z;\theta)\|_{\mathcal E}
 &\le C_R|z|^{R+1},
 \label{eq:absremnew}\\
 \|\mathcal R_R(z;\theta)-\mathcal R_R(z;\widetilde\theta)\|_{\mathcal E}
 &\le C_R|z|^{R+1}|\theta-\widetilde\theta|_1.
 \label{eq:diffrem}
\end{align}
The bounds hold uniformly for $|z|\le\Delta_{\rm an}$ and
$\theta,\widetilde\theta$ in the same prescribed shape box,
with a common $(m,v_c)$.
The constants depend only on $R$, the number of components,
and the fixed parameter bounds.
The weights need not sum to one.
\end{lemma}

\begin{proof}
For $f$ from Lemma~\ref{lem:envelopes}, the chain rule and
the heat identity give
\[
 \partial_z^r f(0,a,b)
 =r!\sum_{\alpha+2\beta=r}
 \frac{a^\alpha b^\beta}{\alpha!\beta!2^\beta}
 D^r\ph(\cdot;m,v_c)
 =\poly_r(a,b)D^r\ph(\cdot;m,v_c),
\]
where the last equality is \eqref{eq:heatpolys}.
Taylor's formula in either norm gives
\begin{equation}\label{eq:BanachTaylor}
 f(z,a,b)
 =\sum_{r=0}^{R}\frac{z^r}{r!}\partial_z^r f(0,a,b)
 +\frac{z^{R+1}}{R!}\int_0^1
 (1-t)^R\partial_z^{R+1}f(tz,a,b)\dd t.
\end{equation}
This proves \eqref{eq:heatseries}. Sum the integral remainders
with weights $w_i$. Lemma~\ref{lem:envelopes} bounds the resulting
integrand and each of its first shape derivatives uniformly on
the enlarged convex box. Integration gives \eqref{eq:absremnew}.
Integrating the same derivative bounds along the segment joining
the two labeled shapes gives \eqref{eq:diffrem}.
\end{proof}

The shape-derivative bound permits differentiation of the truncated
heat expansion with its remainder retained. It will be used in the
exceptional tangent construction of Proposition~\ref{prop:exceptional}.

\subsubsection{Proof of Example~\ref{ex:heatcancel}}\label{proof:heatcancel}
\begin{proofbody}
Write $D=u^{\mathsf T}\partial_m$.
By interiority, both paths remain in $\Theta_p$ for small $|t|$.
Lemma~\ref{lem:mdanalytic}, together with
$\ph_p(\cdot;m,3\Sigma_0/4)\le(4/3)^{p/2}f_0$,
justifies the following Taylor expansions in both
$L^2(\dd x)$ and $L^2(f_0^{-1}\dd x)$.

Symmetry removes the odd terms, and the heat identity cancels
the second-order term in the adjusted split. Thus
\[
 g_t-f_0=\frac{t^2}{2}D^2f_0+O(t^4),\qquad
 f_t-f_0=t^4\left(\frac1{24}+\frac18-\frac14\right)D^4f_0
 +O(t^6)
 =-\frac{t^4}{12}D^4f_0+O(t^6).
\]
Here the three fourth-order contributions come from the mean
shift, the covariance change, and their mixed term.

With $\zeta=u^{\mathsf T}\Sigma_0^{-1}u$, the Gaussian derivative
formula and Lemma~\ref{lem:Hermitenorm} give
\[
 \int\frac{(D^jf_0)^2}{f_0}\dd x=j!\zeta^j.
\]
In particular, $D^2f_0,D^4f_0\ne0$, so the expansions yield
$\|g_t-f_0\|_2\asymp t^2$ and $\|f_t-f_0\|_2\asymp t^4$.
Lemma~\ref{lem:weightedhellingerexpansion} further gives
\[
 \frac{h^2(g_t,f_0)}{t^4}
 \longrightarrow\frac18\frac{2!\zeta^2}{4}
 =\frac{\zeta^2}{16},\qquad
 \frac{h^2(f_t,f_0)}{t^8}
 \longrightarrow\frac18\frac{4!\zeta^4}{144}
 =\frac{\zeta^4}{48},
\]
proving \eqref{eq:heatcancelhellingerconstants}.

Finally, transport of either location marginal to $\delta_m$
has cost $|t|$, while the covariance error of the adjusted split
is $\|t^2uu^{\mathsf T}\|_F=t^2$.
\end{proofbody}

\subsubsection{Gaussian lower envelopes}

\begin{lemma}[Gaussian lower envelopes]
\label{lem:lowerenvelope}
After reducing $\Delta_{\rm an}$ by a fixed factor if necessary,
there exists $c>0$, depending only on the fixed parameter bounds,
such that every Gaussian sum
\[
 p(x)=\sum_iw_i\ph(x;m+za_i,v_c+z^2b_i),
 \qquad w_i\ge0,\qquad W:=\sum_iw_i>0,
\]
with parameters in the prescribed boxes and
$|z|\le\Delta_{\rm an}$ satisfies
\begin{equation}\label{eq:lowerenvelope}
 p(x)\ge cW\ph(x;m,3v_c/4),\qquad x\in\R.
\end{equation}
The constant is independent of the weights and the number of
components.

Consequently, for two such sums $p,q$ with the same center
$(m,v_c)$ and total masses $W_p,W_q>0$,
\[
 \frac12\int_\R(\sqrt p-\sqrt q)^2\dd x
 \le\frac{\|p-q\|_{\mathcal H_{m,v_c}}^2}
 {2c(\sqrt{W_p}+\sqrt{W_q})^2}.
\]
In particular, for probability mixtures,
\[
 h^2(p,q)\le\frac1{8c}\|p-q\|_{\mathcal H_{m,v_c}}^2.
\]
\end{lemma}

\begin{proof}
For a component with parameters $\mu=m+za_i$ and $v=v_c+z^2b_i$,
the log ratio to $\ph(\cdot;m,3v_c/4)$ is a quadratic in $x-m$.
Its leading coefficient $2/(3v_c)-1/(2v)$ is uniformly positive
since $v\ge7v_c/8$. Its other coefficients are bounded on the
parameter box. Minimizing the quadratic and summing with the
nonnegative weights gives \eqref{eq:lowerenvelope}.
For the second claim use
\[
 (\sqrt p+\sqrt q)^2\ge
 c(\sqrt{W_p}+\sqrt{W_q})^2\ph(\cdot;m,3v_c/4)
\]
in the identity $(\sqrt p-\sqrt q)^2=(p-q)^2/(\sqrt p+\sqrt q)^2$.
\end{proof}

%

\subsection{Hellinger distance for a vanishing component}\label{app:hellingertails}

The lower-envelope arguments above apply within a suitably chosen
analytic neighborhood. They need not extend uniformly to a component
whose weight vanishes while its covariance remains substantially
larger than the limiting covariance. The following calculation
identifies the precise obstruction for centered Gaussians.

\begin{example}[A vanishing component and the Hellinger upper bound]
\label{ex:hellingertails}
Let $g=\ph_p(\cdot;0,\Sigma_0)$ and
$r=\ph_p(\cdot;0,\Sigma_1)$, with both parameter pairs in
$\Theta_p$, and put $f_t=(1-t)g+tr$ for $0<t<1$.
Define the extended nonnegative integral
$\chi^2(r,g)=\int(r-g)^2/g$. Then
\begin{equation}\label{eq:hellingerdirection}
 \lim_{t\downarrow0}\frac{h^2(f_t,g)}{t^2}
                  =\frac18\chi^2(r,g)\in[0,\infty].
\end{equation}
This integral is finite if and only if $\Sigma_1\prec2\Sigma_0$.
In the finite case,
\begin{equation}\label{eq:Gaussianchisquare}
 1+\chi^2(r,g)
 =\frac{\det\Sigma_0}
        {\sqrt{\det\Sigma_1\det(2\Sigma_0-\Sigma_1)}}.
\end{equation}
If $\Sigma_1\not\prec2\Sigma_0$, then $r\ne g$ and
\[
 \frac{h(f_t,g)}{\|f_t-g\|_2}\longrightarrow\infty,
 \qquad
 \mathfrak m_R(f_t,g)=t\mathfrak m_R(r,g)
       \quad\text{for every fixed }R\ge2.
\]
Thus no uniform linear upper bound for Hellinger distance by
$L^2$ distance or by a fixed finite raw-moment discrepancy holds
on an unshared class containing this path. Such a path exists in
every full class with component budget at least two and
$\overline v\ge2\underline v$.
\end{example}

\begin{proof}
Rationalizing the difference of the square roots gives
\[
 \frac{h^2(f_t,g)}{t^2}
 =\frac12\int\frac{(r-g)^2}{(\sqrt{f_t}+\sqrt g)^2}.
\]
The integrand, including the factor $1/2$, converges pointwise
to $(r-g)^2/(8g)$ and is bounded by $(r-g)^2/(2g)$.
Dominated convergence proves \eqref{eq:hellingerdirection}
when $\chi^2(r,g)$ is finite. Fatou's lemma gives divergence
when it is infinite.

The integral $1+\chi^2(r,g)=\int r^2/g$ is finite precisely when
$2\Sigma_1^{-1}-\Sigma_0^{-1}$ is positive definite, or equivalently
$\Sigma_1\prec2\Sigma_0$. In that case Gaussian integration gives
\[
 \int r^2/g
 =\frac{\sqrt{\det\Sigma_0}}
 {\det\Sigma_1\sqrt{\det(2\Sigma_1^{-1}-\Sigma_0^{-1})}}.
\]
Taking determinants in
$\Sigma_1(2\Sigma_1^{-1}-\Sigma_0^{-1})\Sigma_0
=2\Sigma_0-\Sigma_1$ yields \eqref{eq:Gaussianchisquare}.

Finally, $f_t-g=t(r-g)$ gives the linear scaling of the $L^2$
distance and every finite moment discrepancy. Taking
$\Sigma_0=\underline v I_p$ and $\Sigma_1=2\underline v I_p$
gives the claimed path whenever $\overline v\ge2\underline v$.
\end{proof}
\subsection{Independence and quantitative comparison of Gaussian derivatives}

A finite heat expansion expresses the leading density difference as
a linear combination of Gaussian derivatives. To recover its
coefficients from its norm, we first prove linear independence at
distinct centers. The associated Gram matrix then gives a quantitative
bound, uniform on compact separated sets of centers.

\begin{lemma}[Gaussian derivative independence and Gram constants]\label{lem:jets}
Let $(m_\ell,v_\ell)$, $1\le\ell\le L$, be distinct parameter pairs with positive variances, and let $r_\ell$ be fixed nonnegative integers. The functions
\[
 g_{\ell j}=D^j\ph(\cdot;m_\ell,v_\ell),\qquad0\le j\le r_\ell,
\]
are linearly independent. If $N=\sum_\ell(r_\ell+1)$, there is $\gamma>0$ such that
\begin{equation}\label{eq:Gramellone}
 \left\|\sum_{\ell,j}c_{\ell j}g_{\ell j}\right\|_2
 \ge\gamma\sum_{\ell,j}|c_{\ell j}|.
\end{equation}
The constant can be chosen uniformly when the centers range over a compact set on which their ordinary parameter separation is bounded below.
\end{lemma}

\begin{proof}
We extend the transform argument for Gaussian identifiability
\citep{teicher1963} to mean derivatives. Gaussian tails justify
differentiating the moment generating function under the integral.
Thus a vanishing linear combination has transform
\begin{equation}\label{eq:expindependence}
 \sum_{\ell=1}^L Q_\ell(t)e^{m_\ell t+v_\ell t^2/2}=0,
 \qquad Q_\ell(t)=\sum_{j=0}^{r_\ell}c_{\ell j}t^j.
\end{equation}
Select the largest variance and, among ties, the largest mean.
Divide by the corresponding exponential and let $t\to+\infty$.
All other terms tend to zero, so the selected polynomial must
vanish identically. Iteration proves independence.

The $L^2$ Gram matrix $K$ is therefore positive definite, and
$c^\top Kc\ge\lambda_{\min}(K)\|c\|_1^2/N$ gives \eqref{eq:Gramellone}.
Its entries vary continuously by the uniform Gaussian envelopes.
On the stated compact separated class the smallest eigenvalue
therefore has a positive minimum.
\end{proof}

For the multivariate version, fix distinct centers $c_1,\ldots,c_L$
with positive-definite covariances. At each center $c_\ell=(m_\ell,\Sigma_\ell)$, let $r_\ell$ be
a nonnegative integer specifying the highest order of the mean
derivatives retained at that center. Put
\[
 g_{\ell\alpha}=\partial_m^\alpha
             \ph_p(\cdot;m_\ell,\Sigma_\ell),\quad
 |\alpha|\le r_\ell,\qquad
 N=\sum_\ell\binom{p+r_\ell}{p}.
\]
For $\boldsymbol c=(c_1,\ldots,c_L)$, let $K(\boldsymbol c)$
be the $L^2$ Gram matrix of these functions and define
\begin{equation}\label{eq:macroGram}
 \begin{aligned}
 \gamma(\boldsymbol c)
   &=\sqrt{\lambda_{\min}(K(\boldsymbol c))/N},\\
 K_{(\ell,\alpha),(j,\beta)}
   &=\left.\partial_m^\alpha\partial_{\widetilde m}^\beta
       \ph_p(m;\widetilde m,\Sigma_\ell+\Sigma_j)
                      \right|_{m=m_\ell,\,\widetilde m=m_j}.
 \end{aligned}
\end{equation}
To compute the entries, evaluate the density at zero of the
difference of two independent Gaussian vectors. This gives
\begin{equation}\label{eq:Gaussianoverlap}
 \int\ph_p(x;m,\Sigma)\ph_p(x;\widetilde m,\widetilde\Sigma)\,dx
   =\ph_p(m;\widetilde m,\Sigma+\widetilde\Sigma).
\end{equation}
The Gaussian envelopes justify differentiation under the integral
in the two mean arguments separately, even when $\ell=j$.
This proves \eqref{eq:macroGram}. At distinct centers,
Lemma~\ref{lem:mdanalytic} gives $\gamma(\boldsymbol c)>0$.

For every coefficient vector $a\in\R^N$,
\begin{equation}\label{eq:macrocoercivity}
 \left\|\sum_j a_jg_j\right\|_2^2
 =a^{\mathsf T}Ka
 \ge\lambda_{\min}(K)\|a\|_2^2
 \ge\frac{\lambda_{\min}(K)}{N}\|a\|_1^2
 =\gamma(\boldsymbol c)^2\|a\|_1^2,
\end{equation}
where the second inequality uses $\|a\|_1\le\sqrt N\|a\|_2$.
Taking square roots gives
\[
 \left\|\sum_{\ell,\alpha}u_{\ell\alpha}g_{\ell\alpha}\right\|_2
 \ge\gamma(\boldsymbol c)\sum_{\ell,\alpha}|u_{\ell\alpha}|
\]
for every array of real coefficients. The constant is bounded
away from zero on compact separated classes of centers.

\subsection{Polynomial heat operators and Hermite identities}

On polynomials of bounded degree, the heat operator is a finite sum
with an algebraic inverse. It therefore permits variance comparisons
without requiring an inverse heat operator on densities. We then use
Hermite orthogonality to obtain the positive polynomial bound needed
for shared-covariance recovery and the quadrature construction.

\begin{lemma}[Finite heat transforms]\label{lem:heatoperator}
Fix an integer $R\ge0$. For a scalar polynomial $P$ of degree at most $R$, define
\begin{equation}\label{eq:heatoperator}
 \T_sP=\sum_{j=0}^{\lfloor R/2\rfloor}\frac{s^j}{2^jj!}P^{(2j)},
 \qquad s\in\R.
\end{equation}
Then $\T_s\T_t=\T_{s+t}$, $\T_0=I$, and
$\T_s^{-1}=\T_{-s}$. For $s\ge0$,
$\T_sP(x)=\E P(x+\sqrt sZ)$, where $Z\sim N(0,1)$.
Moreover,
\begin{align}
 \poly_r(a,b)&=\T_b(x^r)(a),\label{eq:heatpolyoperator}\\
 \poly_r(a,b+B)&=\sum_{j=0}^{\lfloor r/2\rfloor}
 \frac{r!B^j}{2^jj!(r-2j)!}\poly_{r-2j}(a,b),\label{eq:triangular}\\
 \T_tP-P&=\frac12\int_0^t\T_sP''\dd s\quad(t\ge0).
                                                    \label{eq:polyheatflow}
\end{align}

In dimension $p$, for any symmetric matrix $C$, including an
indefinite matrix, define on polynomials of total degree at most $R$
\begin{equation}\label{eq:matrixpolynomialheat}
 \mathsf A_C=\sum_{a,b=1}^p C_{ab}\partial_{x_a}\partial_{x_b},
 \qquad
 \mathsf T_C=\sum_{j=0}^{\lfloor R/2\rfloor}
                         \frac{\mathsf A_C^j}{2^jj!}.
\end{equation}
These operators satisfy
$\mathsf T_C\mathsf T_D=\mathsf T_{C+D}$ and
$\mathsf T_C^{-1}=\mathsf T_{-C}$. No commutativity assumption
on the matrices $C,D$ is required. For $C\succeq0$,
$\mathsf T_CP(a)=\E P(a+C^{1/2}Z)$ with $Z\sim N_p(0,I_p)$;
for every symmetric $C$, $\mathsf T_C(x^\alpha)(a)=\poly_\alpha(a,C)$.
The operators and their inverses have uniformly bounded coefficient
norms when $C$ ranges over a compact set.

Write a formal parameter pair as $c=(a,B)$, with coordinatewise
addition and subtraction. Its heat polynomials obey
\begin{align}
 \poly_\alpha(c+d)
 &=\sum_{\beta\le\alpha}\binom\alpha\beta
               \poly_{\alpha-\beta}(c)\poly_\beta(d),
                                              \label{eq:heataddition}\\
 \poly_\alpha(\delta a,\delta^2B)
 &=\delta^{|\alpha|}\poly_\alpha(a,B),\qquad\delta>0,
                                              \label{eq:heathomogeneity}\\
 \partial_a^\beta\poly_\alpha(a,B)
 &=\frac{\alpha!}{(\alpha-\beta)!}\poly_{\alpha-\beta}(a,B)
       \quad(\beta\le\alpha),                 \label{eq:heatAppell}
\end{align}
with derivative zero when $\beta\nleq\alpha$.
In particular, let $\nu$ be any finitely supported real signed
measure on formal pairs, put
$M_\alpha=\int\poly_\alpha\,d\nu$, and let $\nu'$ be its
image under $(a,B)\mapsto((a-m)/\delta,(B-C)/\delta^2)$.
Its moments satisfy the exact identity
\begin{equation}\label{eq:heatmomentrescaling}
 M'_\alpha=\delta^{-|\alpha|}
       \sum_{\beta\le\alpha}\binom\alpha\beta
        \poly_{\alpha-\beta}(-m,-C)M_\beta.
\end{equation}
For $0<\delta\le1$ and $(m,C)$ in a fixed compact set, this gives
\begin{equation}\label{eq:heatmomentnorms}
 \max_{|\alpha|\le R}|M'_\alpha|
     \le C_R\delta^{-R}\max_{|\alpha|\le R}|M_\alpha|,
 \qquad
 \max_{|\alpha|\le R}|M_\alpha|
     \le C_R\max_{|\alpha|\le R}|M'_\alpha|.
\end{equation}
The constants do not depend on the signed coefficients, their total
variation, or their total mass. Moment zero is included in both maxima.
\end{lemma}

\begin{proof}
Each constant-coefficient operator $\mathsf A_C$ lowers the
degree by two. Hence $\mathsf T_C=\exp(\mathsf A_C/2)$ is a finite
sum on this polynomial space. Since the partial derivatives commute,
$\mathsf A_C$ and $\mathsf A_D$ commute for any $C,D$, and their
sum is $\mathsf A_{C+D}$. This proves the composition and inverse
formulas, including their scalar versions. Both coefficient
matrices depend polynomially on $C$ and are uniformly bounded
on compact sets.

Apply $\mathsf T_C$ coefficientwise to the formal series in $z$.
The identity
\[
 \mathsf T_C\{\exp(z^{\mathsf T}x)\}(a)
 =\exp\{z^{\mathsf T}a+z^{\mathsf T}Cz/2\}
\]
identifies the action on every monomial. For $C\succeq0$ the right
side is the moment generating function of $a+C^{1/2}Z$, which
gives the expectation formula. In one dimension the composition
law applied to $x^r$ gives \eqref{eq:triangular}, and integrating
$\partial_s\T_sP=\T_sP''/2$ proves \eqref{eq:polyheatflow}.

Multiplying the generating series for $c$ and $d$, replacing
$z$ by $\delta z$, and differentiating in $a$ give
\eqref{eq:heataddition}--\eqref{eq:heatAppell}, respectively.
Translate by $(-m,-C)$ and rescale by $\delta^{-1}$ before
integrating against $\nu$ to obtain \eqref{eq:heatmomentrescaling}.
Through order $R$ the translation and its inverse have bounded
coefficients on the given compact set. The forward scaling costs
at most $\delta^{-R}$ and the inverse scaling at most one.
This proves \eqref{eq:heatmomentnorms}, including the mass term.
\end{proof}

\begin{lemma}[Monic Hermite projection]\label{lem:Hermitenorm}
For $Z\sim N(0,1)$, the monic Hermite polynomial satisfies
\[
 \E H_m(Z)P(Z)=0\quad(\deg P<m),\qquad\E H_m(Z)^2=m!.
\]
If $Q$ is monic of degree $m$ and $t\ge0$, then for every real $z$,
\begin{equation}\label{eq:monicprojection}
 \E Q(z+\sqrt tZ)^2\ge m!t^m.
\end{equation}
\end{lemma}

\begin{proof}
Let $\gamma(x)=(2\pi)^{-1/2}e^{-x^2/2}$. Rodrigues' formula gives $H_m\gamma=(-1)^m\gamma^{(m)}$. Integrating by parts $m$ times yields
\[
 \int H_m(x)P(x)\gamma(x)\dd x=\int P^{(m)}(x)\gamma(x)\dd x.
\]
Each boundary term vanishes because Gaussian decay dominates the
polynomial factor. For degree below $m$, the derivative on the right is zero. For $P=H_m$, monicity gives $P^{(m)}=m!$, proving the norm identity. Finally,
\[
 Q(z+\sqrt t x)=t^{m/2}H_m(x)+S(x),\qquad\deg S<m,
\]
because the leading coefficients match; for $t=0$ the same formula holds with the first term zero. Orthogonality makes the cross term vanish, so
\[
 \E Q(z+\sqrt tZ)^2=t^m\E H_m(Z)^2+\E S(Z)^2\ge m!t^m.
\]
\end{proof}

\section{Finite moments and parameter recovery}\label{sec:momenttoolkit}

Moment identification alone does not give a uniform inverse near
collisions. The first part of this appendix therefore passes from
sign changes to moment detection, from detection to a quantitative
comparison of finite moment vectors, and then to recovery of
separate group moment vectors. Arbitrary signed coefficients are
allowed throughout; neither individual coefficients nor the
positive and negative group masses are bounded below.

The resulting inverses depend on the support geometry. On a compact
normalized class with separated positive-weight atoms, identification
and differential injectivity give a Lipschitz inverse up to labels.
On arbitrary supports, a second induction combines unequal-mass
transport costs without a separation assumption. Once true atoms
are resolved, the paired comparison yields linear coordinate
bounds with explicit gap powers. The final subsection treats
transport and higher moments when the covariance is shared.
Lemma~\ref{lem:generaltransfer} in Appendix~\ref{sec:geometrytools}
gives the corresponding density comparison for normalized clusters.

\subsection{Sign changes and moment identification}

For a continuous real function $f$, define $S(f)$ as the largest integer $s$ for which there are $x_0<\cdots<x_s$ with $f(x_j)f(x_{j+1})<0$ for all $j$. Set $S(f)=0$ for a nonzero function of one sign. Only changes of sign enter this definition; zeros without a sign
change are not counted. Sign-change bounds pass to pointwise limits at any finite set of nonzero values. Explicitly, if $f_n(x)\to f(x)$ and $f(x_0),\ldots,f(x_s)$ alternate in sign, then all these signs agree with those of $f_n$ for large $n$, so $S(f_n)\ge s$.

For comparison, Proposition~1 of \citet{kalai2010}
(Proposition~7 in its full version) gives a zero bound when the
variances are distinct. We prove the
sign-change bound directly, including repeated variances, and then
establish the limiting statement needed for moment differentials.

\begin{lemma}[An exponential version of Descartes' rule]\label{lem:expdescartes}
If $\lambda_1<\cdots<\lambda_N$ and $c_i\ne0$, then $f(x)=\sum_{i=1}^Nc_ie^{\lambda_ix}$ has no more real zeros, counted with multiplicity, than the number $V(c_1,\ldots,c_N)$ of sign changes in its coefficient sequence.
\end{lemma}

\begin{proof}
We argue by induction on $N$. For $N=1$, the function never vanishes. For the induction step, division by the positive function $e^{\lambda_1x}$ gives
\[
 g(x)=c_1+\sum_{i=2}^Nc_ie^{(\lambda_i-\lambda_1)x},\qquad
 g'(x)=\sum_{i=2}^N(\lambda_i-\lambda_1)c_ie^{(\lambda_i-\lambda_1)x}.
\]
The positive factors $\lambda_i-\lambda_1$ preserve coefficient signs. By induction, $g'$ has at most $V'=V(c_2,\ldots,c_N)$ zeros, counted with multiplicity. If $g$ has distinct zeros $z_1<\cdots<z_q$ of multiplicities $m_1,\ldots,m_q$, its derivative has at least $m_i-1$ zeros at $z_i$ and at least one zero in each interval $(z_i,z_{i+1})$ by Rolle's theorem. Thus it has at least $\sum_im_i-1$ zeros.

Applying this count to any finite collection of zeros also shows that
$g$ has only finitely many zeros, because $g'$ does. Its first zero,
when it exists, is therefore well-defined.

If $c_1c_2<0$, then $V(c_1,\ldots,c_N)=V'+1$. The preceding bound gives $\sum_im_i\le V'+1$, as required.

If $c_1c_2>0$ and $g$ has a zero, then sufficiently far to the left, $g$ has sign $c_1$ and $g'$ has sign $c_2$, since their first nonzero asymptotic terms dominate. Immediately to the left of the first zero $z_1$, the signs of $g'$ and $g$ are opposite. Indeed, Taylor's formula at a zero of multiplicity $m_1$ gives $g'(x)/g(x)=m_1/(x-z_1)+O(1)<0$ there. By continuity, $g'$ has an additional zero strictly to the left of $z_1$. Including this zero improves the derivative count to $\sum_im_i\le V'$. Since $V(c_1,\ldots,c_N)=V'$ in this case, the induction closes.
If $g$ has no zeros, the conclusion holds directly.
\end{proof}

\begin{lemma}[The convolution step]\label{lem:variation}
Let $g$ be an integrable continuous function with finitely many sign changes and isolated zeros, or let $g\equiv0$. Add $a$ signed point masses and define
\[
 \nu(\dd y)=g(y)\dd y+\sum_{j=1}^ad_j\delta_{z_j}(\dd y).
\]
If $g\not\equiv0$, Gaussian convolution satisfies
\[
 S(\ph_{0,t}*\nu)\le S(g)+2a,\qquad t>0.
\]
If $g\equiv0$, the bound is at most $a-1$ when the convolved function is nonzero.
\end{lemma}

\begin{proof}
\textit{Step 1: finite atomic measures.} Combine any atoms at the same point and delete zero coefficients. Write the resulting signed measure as $\sum_{j=1}^Nc_j\delta_{y_j}$ with increasing $y_j$. Completing the square in the Gaussian kernel gives
\[
 (\ph_{0,t}*\nu)(x)
 =\frac{e^{-x^2/(2t)}}{\sqrt{2\pi t}}
 \sum_{j=1}^Nc_je^{-y_j^2/(2t)}e^{xy_j/t}.
\]
The prefactor is positive, the exponents $y_j/t$ are increasing, and the new coefficient signs equal the old ones. Lemma~\ref{lem:expdescartes} bounds the number of zeros, hence the number of sign changes, by $V(c_1,\ldots,c_N)$.

\textit{Step 2: approximate the continuous part while preserving its sign order.} Truncate $g$ to $[-L,L]$. Partition this interval at every sign-changing zero and every atom location inside it. There are finitely many such partition points. On each resulting open interval, $g$ has one sign; isolated zeros without a sign change do not affect this assertion. Approximate $g(y)\dd y$ there by atomic Riemann sums with sample points in that interval and coefficients $g(y_j)$ times the interval lengths. The ordered sequence of nonzero coefficients of the continuous part has at most $S(g)$ sign changes.

A prescribed signed atom adds at most two sign changes when inserted
into the ordered sequence, since only the neighboring comparisons
can change. After inserting all $a$ atoms, the count is at most $S(g)+2a$. Coincident coefficients may be combined; combining adjacent terms of a signed sequence cannot increase its sign-change count.

\textit{Step 3: pass to the limit.} For fixed $L$, Riemann sums converge after convolution at every fixed $x$, because $g(y)\ph(x-y;0,t)$ is continuous on the compact subintervals. The tail error is bounded by
\[
 (2\pi t)^{-1/2}\int_{|y|>L}|g(y)|\dd y\longrightarrow0.
\]
Thus there is a sequence of signed atomic approximants whose convolutions converge pointwise to $\ph_{0,t}*\nu$ and whose sign-change counts have the stated uniform bound. If the limit violated that bound, finitely many alternating nonzero values would persist in the approximants, as explained at the start of the section. This contradicts the uniform bound for the approximants. When $g=0$,
Step 1 applies directly, with at most $a-1$ sign changes in the
coefficient sequence.
\end{proof}

\begin{lemma}[Gaussian sign changes and moment detection]\label{lem:zeros}
A nonzero signed sum of $N$ positive-variance Gaussian densities has at most $2(N-1)$ sign changes. More generally, if a nonzero real-analytic integrable function $f$ has at most $S$ sign changes and $\int|x|^S|f(x)|\dd x<\infty$, then at least one of its moments of orders $0,\ldots,S$ is nonzero.
\end{lemma}

\begin{proof}
\textit{Step 1: induction for Gaussian sums.} For one nonzero term the assertion is immediate. Suppose it holds for fewer than $N$ terms and write
\[
 f(x)=\sum_{i=1}^Nc_i\ph(x;\mu_i,v_i).
\]
Delete zero coefficients and combine coincident pairs; this only reduces $N$. Let $t=\min_iv_i>0$ and let $n_0\ge1$ terms attain this minimum. The Gaussian convolution identity, verified by completing the square in its defining integral, is
\[
 \ph(\cdot;\mu,v)=\ph(\cdot;0,t)*\ph(\cdot;\mu,v-t),\qquad v>t.
\]
Indeed, setting $s=v-t>0$ gives the identity
\[
 \frac{(x-y)^2}{t}+\frac{(y-\mu)^2}{s}
 =\frac{s+t}{st}\left(y-\frac{s x+t\mu}{s+t}\right)^2
      +\frac{(x-\mu)^2}{s+t}.
\]
Integration in $y$ of the product of the two Gaussian densities multiplies its prefactor $(2\pi\sqrt{st})^{-1}$ by $\sqrt{2\pi st/(s+t)}$. The result is exactly $\ph(x;\mu,s+t)$. A component with variance $t$ is the convolution of $\ph(\cdot;0,t)$ with $\delta_\mu$, by the definition of convolution with a point mass. Therefore
\[
 f=\ph_{0,t}*\left(g(y)\dd y+\sum_{i:v_i=t}c_i\delta_{\mu_i}\right),
 \quad g(y)=\sum_{i:v_i>t}c_i\ph(y;\mu_i,v_i-t).
\]
If $g\ne0$, it is real analytic, integrable, and by induction has at most $2(N-n_0-1)$ sign changes. Lemma~\ref{lem:variation} bounds the sign changes of $f$ by
\[
 2(N-n_0-1)+2n_0=2(N-1).
\]
If $g=0$, or if no terms remain in $g$, Lemma~\ref{lem:variation} gives at most $n_0-1\le2(N-1)$ changes. This completes the induction. Real analyticity ensures the isolated-zero hypothesis in Lemma~\ref{lem:variation} for every nonzero $g$.

\textit{Step 2: construct a polynomial of the same sign.} Let $z_1<\cdots<z_s$, $s\le S$, be the zeros of $f$ at which its sign changes. They are finite in number by the definition of $S$; analyticity excludes an interval of zeros for a nonzero $f$. Define $Q(x)=\pm\prod_{j=1}^s(x-z_j)$, choosing the sign to agree with $f$ on one interval outside these roots. Both factors change sign at exactly the listed roots, so $Qf\ge0$ everywhere; zeros without sign change do not alter this conclusion. At a point where $f\ne0$ and $Q\ne0$, continuity gives an interval on which $Qf>0$. Thus
\[
 0<\int Q(x)f(x)\dd x<\infty.
\]
Finiteness follows from the polynomial moment assumption and $\deg Q=s\le S$. If every moment through degree $S$ vanished, expansion of $Q$ in
monomials would make this integral zero, contradicting its strict
positivity.
\end{proof}

\begin{lemma}[Limits of Gaussian differences]\label{lem:tangentzeros}
Let $p_t=\sum_{i=1}^s w_i(t)\ph_1(\cdot;a_i(t),v_i(t))$
have parameter coordinates differentiable at $t=0$, with positive
weights, positive variances, and distinct parameter pairs there.
The weights sum to one for $t$ near zero. If
$g=\partial_tp_t|_{t=0}$ is nonzero, then $S(g)\le4s-2$.
Consequently $g$ has a nonzero moment of some order at most
$4s-2$.
\end{lemma}

\begin{proof}
For each nonzero sufficiently small $t$, $(p_t-p_0)/t$ is a signed sum of at most $2s$ Gaussian terms, so Lemma~\ref{lem:zeros} bounds its sign changes by $2(2s-1)=4s-2$. The pointwise derivative formula implies convergence to $g$ at every $x$. A finite alternating sequence for $g$ would persist for small $t$, proving the same bound for $g$. The derivative is a finite sum of polynomials of degree at most two times Gaussians. It is therefore real analytic and has all absolute polynomial moments finite. The second part of Lemma~\ref{lem:zeros} applies.
\end{proof}

\subsection{Uniform comparison of finite Gaussian moment vectors}

Moment detection asserts that some low-degree moment is nonzero.
The next results compare its size with all moments up to any fixed
higher degree. The comparison constant must be independent of separation and
of the signed coefficients. Compactness of the support box alone
does not provide this conclusion: colliding columns may cancel
while their coefficients grow. We first bound the degree required
for Gaussian derivative combinations, then separate limiting groups
or rescale a common collision. The resulting induction controls
the terms created by precisely this cancellation.

\begin{lemma}[Sign changes for Gaussian derivative combinations]
\label{lem:generaljetsigns}
Let $r_1,\ldots,r_N$ be nonnegative integers. A nonzero function
\[
 g(x)=\sum_{i=1}^N\sum_{j=0}^{r_i}c_{ij}
                  \partial_{a_i}^{j}\ph_1(x;a_i,v_i),\qquad v_i>0,
\]
has at most
\begin{equation}\label{eq:jetbudget}
 R=\sum_{i=1}^N(r_i+2)-2
\end{equation}
sign changes. Consequently its moments through degree $R$ cannot all
vanish. For distinct parameter pairs, the matrix of these moments, with
one column for each displayed derivative, has full column rank.
\end{lemma}

\begin{proof}
\textit{Step 1: bound the sign changes introduced by a derivative block.}
The forward differences
\[
 h^{-j}\sum_{q=0}^{j}(-1)^{j-q}\binom jq
                  \ph_1(x;a+qh,t)
       \longrightarrow\partial_a^j\ph_1(x;a,t)
\]
converge at each $x$. A linear combination of derivatives of orders at
most $r$ can therefore be approximated using the same $r+1$ locations
$a,a+h,\ldots,a+rh$. More explicitly, its coefficient at $a+qh$ is
\[
 d_q(h)=\sum_{j=q}^r c_j h^{-j}(-1)^{j-q}\binom jq,
 \qquad 0\le q\le r.
\]
Interchanging these two finite sums recovers the forward-difference
formula for each derivative separately. Although the coefficients
may diverge as $h\downarrow0$, only their ordered signs enter the
argument. After zero coefficients are deleted, this sequence has
at most $r$ sign changes. Inserting the block into another ordered
coefficient sequence adds at most $r+2$ sign changes: there are at most
$r$ inside the block and two at its endpoints.

The same insertion argument applies when the remaining part is an
integrable analytic function $g_0$ with finitely many sign changes.
For blocks at distinct centers, choose $h>0$ small enough that the
intervals $[a_i-h,a_i+(r_i+1)h]$ are disjoint. Delete $g_0$ on
these intervals. Absolute continuity of its Lebesgue integral shows
that the removed absolute mass tends to zero with $h$. Convolution
by the fixed density $\ph_1(\cdot;0,t)$ changes by at most
\[
 (2\pi t)^{-1/2}
 \int_{\bigcup_i[a_i-h,a_i+(r_i+1)h]}|g_0(y)|\dd y,
\]
uniformly in the observation $x$. This bound tends to zero.
For each fixed $h$, approximate the remaining function by ordered
atomic sums as in Lemma~\ref{lem:variation}, with no atoms in the
deleted intervals. Truncation, followed by Riemann approximation
on each sign interval, gives pointwise convergence of their Gaussian
convolutions. Their nonzero coefficients have at most $S(g_0)$
sign changes. Insert the derivative blocks into these gaps before
passing to the approximation limit. The insertion count above and
Lemma~\ref{lem:expdescartes} bound the sign changes of every
convolved atomic sum by $S(g_0)+\sum_i(r_i+2)$. First pass to the
atomic approximation limit at fixed $h$, then let $h\downarrow0$.
A pointwise limit cannot acquire more sign changes: any larger
number would be witnessed by finitely many points with strictly
alternating nonzero signs, and convergence preserves those signs
for all sufficiently advanced approximations. This proves the bound
$S(g_0)+\sum_i(r_i+2)$. If there is no continuous part, there are
$\sum_i(r_i+1)$ atomic locations, and the bound is instead
$\sum_i(r_i+1)-1$.

\textit{Step 2: remove the smallest variance and induct.}
Combine coincident pairs, deleting zero polynomials; this cannot increase
the proposed bound. Let $t$ be the smallest remaining variance and let
$I$ contain the indices attaining it. Factoring out convolution by $\ph_1(\cdot;0,t)$ reduces every
remaining variance by $t$. The terms in $I$ become the derivative blocks just
considered. Every other term is the same Gaussian derivative with variance
reduced by $t$. If that continuous sum is nonzero, induction on the number
of distinct variances and Step 1 give
\[
 S(g)\le\left\{\sum_{i\notin I}(r_i+2)-2\right\}
                         +\sum_{i\in I}(r_i+2)=R.
\]
If it is zero, the atomic bound is at most
$\sum_{i\in I}(r_i+1)-1\le\sum_{i\in I}(r_i+2)-2\le R$.
This includes the base case in which every variance is equal.

\textit{Step 3: pass from signs to moments and rank.}
The function is analytic and has every absolute polynomial moment.
Lemma~\ref{lem:zeros} gives a nonzero moment of degree at most $R$.
At distinct pairs, derivative independence from Lemma~\ref{lem:jets}
shows that a nonzero coefficient vector gives a nonzero function.
Consequently, a vector in the kernel of the moment matrix must be
zero, which proves full column rank.
\end{proof}

For real $a,b$, write $q_{a,b}(z)=az+bz^2/2$. In the next lemma $b$ is
a formal covariance coordinate and may be negative. The moments of an
entire function $H$ mean its derivatives $H^{(j)}(0)$.

\begin{lemma}[Uniform comparison of higher moments]
\label{lem:uniformhigher}
Fix a compact box of pairs $(a,b)$, the integers $r_1,\ldots,r_N$, and
$T\ge R$, with $R$ as in \eqref{eq:jetbudget}. For every
\[
 H(z)=\sum_{i=1}^NP_i(z)e^{q_{a_i,b_i}(z)},\qquad \deg P_i\le r_i,
\]
with arbitrary real polynomial coefficients, including coincident pairs,
\begin{equation}\label{eq:uniformhigher}
 \max_{0\le j\le T}|H^{(j)}(0)|
       \le C\max_{0\le j\le R}|H^{(j)}(0)|.
\end{equation}
The constant depends on the box, the degree bounds, and $T$, but not on
separation or the polynomial coefficients. In particular, for a signed
sum of $N$ heat exponentials, the lower degree is $2N-2$.
\end{lemma}

\begin{proof}
We induct on the number $N$ of exponential terms. Compactness is
used for their parameter pairs, not for the coefficients of $P_i$,
which may be unbounded. A common collision is removed by exact
translation and heat rescaling. The resulting support has diameter
one, so at least two distinct limiting groups remain, each with
fewer terms. We track the finite moment maxima under these
transformations before applying the induction hypothesis.

\textit{Step 1: remove a common collision.}
For a fixed integer $T$, multiplication by $e^{q_{a,b}}$ acts on
derivatives through degree $T$ by the product rule:
\[
 (e^{q_{a,b}}H)^{(j)}(0)
   =\sum_{u=0}^j\binom ju\poly_{j-u}(a,b)H^{(u)}(0),
       \qquad 0\le j\le T.
\]
This is a lower triangular linear map with diagonal entries one.
Its inverse is multiplication by $e^{-q_{a,b}}$. Since every
$\poly_j$ is a polynomial, both maps have uniformly bounded entries
when $(a,b)$ ranges over a fixed compact box. These uniform bounds justify translating the moment vectors in the
steps below.

If $N=1$, multiplying by the inverse exponential leaves a polynomial
of degree at most $r_1=R$. Its derivatives through degree $R$ determine
all its coefficients, and its higher derivatives vanish. Applying
the forward triangular map proves the assertion. The same argument
handles any $N$ when all its parameter pairs coincide, because
$\max_i r_i\le\sum_i(r_i+2)-2=R$.

Assume the assertion holds for fewer than $N$ terms, for every fixed
compact box and every finite upper degree. The case $T=R$ is immediate, so take $T>R$. If the assertion
fails for $N$, homogeneity of the two moment maxima gives a
sequence $H_n$ for which
\[
 A_n=\max_{0\le j\le R}|H_n^{(j)}(0)|,
 \qquad
 B_n=\max_{0\le j\le T}|H_n^{(j)}(0)|>0,
 \qquad A_n/B_n\longrightarrow0.
\]
Pass to a subsequence on which all parameter pairs converge. When
all limits agree, let $\rho_n$ be their heat diameter. Terms with
$\rho_n=0$ have already been covered. On the remaining subsequence,
$\rho_n\downarrow0$, and the exact identity
\[
 H_n(z)=e^{q_{a_{1n},b_{1n}}(z)}\widehat H_n(\rho_n z)
\]
holds with
\[
 \widehat H_n(u)=\sum_i P_{in}(u/\rho_n)
  \exp\left\{\frac{a_{in}-a_{1n}}{\rho_n}u
       +\frac{b_{in}-b_{1n}}{2\rho_n^2}u^2\right\}.
\]
The rescaled pairs lie in a fixed compact box and have heat diameter
one. The polynomial degrees are unchanged; their coefficients may
grow, as the lemma permits.

Let $\widehat A_n,\widehat B_n$ be the two moment maxima of
$\widehat H_n$. Applying the inverse triangular map through degree
$R$ gives, for every $j\le R$,
\[
 |\rho_n^j\widehat H_n^{(j)}(0)|\le C A_n.
\]
For large $n$, $0<\rho_n\le1$, and hence
$\widehat A_n\le C\rho_n^{-R}A_n$. Applying the forward product
formula through degree $T$ and separating indices $j\le R$ from
$j>R$ gives
\[
 B_n\le C A_n+C\rho_n^{R+1}\widehat B_n.
\]
Indeed, each term of degree at most $R$ is bounded by the preceding
display, whereas each higher term contains a factor $\rho_n^j
\le\rho_n^{R+1}$. Since $A_n/B_n\to0$, the first term is at most
$B_n/2$ for all sufficiently large $n$. It follows that
\[
 \frac{\widehat A_n}{\widehat B_n}
 \le C\rho_n\frac{A_n}{B_n}\longrightarrow0.
\]
Thus the rescaling preserves the failure of the asserted inequality.
After taking a further subsequence, its limiting pairs include at
least two distinct points, because their diameter is one. Consequently,
whether or not a common rescaling was necessary, we may now work with
a counterexample sequence having at least two distinct limiting pairs.

\textit{Step 2: compare the moment vectors of the limiting groups.}
Partition the indices into $I_1,\ldots,I_L$, $L\ge2$, according to
their limiting pair $c_\ell=(a_\ell,b_\ell)$. Each group contains fewer than $N$ terms. No convergence of the
polynomial coefficients is needed. Define
\[
 R_\ell=\sum_{i\in I_\ell}(r_i+2)-2,
 \qquad
 H_{\ell n}(z)=\sum_{i\in I_\ell}P_{in}(z)
                e^{q_{a_{in}-a_\ell,b_{in}-b_\ell}(z)},
\]
and let
$T_{\ell n}=\max_{0\le j\le R_\ell}
|H_{\ell n}^{(j)}(0)|$.
Write $\eta_n$ for the largest heat distance of an atom to its
assigned limiting center. Then $\eta_n\to0$. If $\eta_n>0$,
rescale each local function by considering $H_{\ell n}(u/\eta_n)$.
Its parameter pairs lie in a fixed compact box. The induction
hypothesis, with upper degree $T$, yields
\[
 \eta_n^{-j}|H_{\ell n}^{(j)}(0)|
 \le C\max_{q\le R_\ell}
             \eta_n^{-q}|H_{\ell n}^{(q)}(0)|
 \le C\eta_n^{-R_\ell}T_{\ell n}
\]
for $j>R_\ell$, once $\eta_n\le1$. Thus
\begin{equation}\label{eq:localhigherbound}
 |H_{\ell n}^{(j)}(0)|
       \le C\eta_n^{j-R_\ell}T_{\ell n},
            \qquad R_\ell<j\le T.
\end{equation}
If $\eta_n=0$, each local function is a polynomial of degree at
most $\max_{i\in I_\ell}r_i\le R_\ell$, so these higher derivatives
vanish and the same conclusion holds.

The exact decomposition $H_n=\sum_\ell e^{q_{c_\ell}}H_{\ell n}$
gives
\begin{equation}\label{eq:groupmomentmatrix}
 H_n^{(j)}(0)=\sum_{\ell=1}^L\sum_{q=0}^j
   \binom jq\poly_{j-q}(c_\ell)H_{\ell n}^{(q)}(0).
\end{equation}
Let $v_n$ collect all local derivatives of orders $0,\ldots,R_\ell$,
and let $\mathsf A$ be their coefficient matrix in the global
derivatives of orders $0,\ldots,R$. Its column indexed by $(\ell,q)$ is the moment vector of
$z^q e^{q_{c_\ell}(z)}/q!$: its entry in row $j\ge q$ is
$\binom jq\poly_{j-q}(c_\ell)$, and it is zero for $j<q$.
There are $\sum_\ell(R_\ell+1)=R+2-L$ columns, all retained
within the $R+1$ available rows.
To prove that this matrix has full column rank, add a fixed sufficiently
large constant to every $b_\ell$. This applies an
invertible triangular transformation to its rows and makes all
variances positive. The columns are then moment vectors of Gaussian
derivatives, up to nonzero factorial factors. The centers are distinct,
and their required degree in Lemma~\ref{lem:generaljetsigns} is exactly
\[
 \sum_{\ell=1}^L(R_\ell+2)-2
 =\sum_{i=1}^N(r_i+2)-2=R.
\]
That lemma proves the claimed rank.

Since $\mathsf A$ is a fixed injective matrix, compactness of the
unit sphere gives a constant $c_1>0$ such that
$\|\mathsf A v\|_\infty\ge c_1\|v\|_1$ for every $v$.
The terms omitted from $\mathsf A v_n$ in
\eqref{eq:groupmomentmatrix} have $q>R_\ell$. Their coefficients
are bounded and \eqref{eq:localhigherbound} bounds each of their
local moments by $C\eta_nT_{\ell n}$. Since the number of terms is fixed, summation gives
\[
 A_n\ge c_1\|v_n\|_1-C\eta_n\sum_\ell T_{\ell n}
     \ge(c_1-C\eta_n)\sum_\ell T_{\ell n}.
\]
For all sufficiently large $n$ this gives
$A_n\ge(c_1/2)\sum_\ell T_{\ell n}$.

\textit{Step 3: recover the higher global moments.}
Apply \eqref{eq:groupmomentmatrix} for $0\le j\le T$. Terms with
$q\le R_\ell$ are bounded by $CT_{\ell n}$. Terms with
$q>R_\ell$ obey the same bound by
\eqref{eq:localhigherbound}, because $\eta_n\le1$. Hence
\[
 B_n\le C\sum_\ell T_{\ell n}\le C' A_n.
\]
If the sum of local maxima is zero, the first inequality gives
$B_n=0$, contradicting its definition. Otherwise the last inequality
contradicts $A_n/B_n\to0$. A failure of the uniform bound would necessarily produce such a
sequence. The contradiction therefore completes the induction.
\end{proof}

The preceding comparison also controls the entire Fourier transform,
not only a prescribed finite set of derivatives. The positive lower
bound on covariance eigenvalues is essential for the tail estimate.

\begin{lemma}[Finite moments and the density norm]
\label{lem:finiteLtwo}
Fix integers $N\ge1$, $s\ge0$, and $p\ge1$, and a compact Gaussian
parameter box with covariance eigenvalues in
$[\underline v,\overline v]\subset(0,\infty)$. Put $R=N(s+2)-2$.
For every real combination
\[
 f(x)=\sum_{i=1}^N\sum_{|\beta|\le s}c_{i\beta}
          \partial_{\mu_i}^{\beta}\ph_p(x;\mu_i,\Sigma_i),
\]
including repeated parameter pairs and arbitrary coefficients,
\begin{equation}\label{eq:finiteLtwo}
 c\max_{|\alpha|\le R}\left|\int x^\alpha f(x)\,dx\right|
 \le\|f\|_2
 \le C\max_{|\alpha|\le R}\left|\int x^\alpha f(x)\,dx\right|.
\end{equation}
The constants depend only on the box and $N,s,p$. In particular,
if $p_1,p_2$ are mixture densities with at most $k_1,k_2$ components
in that box, then their $L^2$ distance is comparable to their maximum
raw-moment discrepancy through total degree $2(k_1+k_2)-2$.
No separation or weight lower bound is imposed.
\end{lemma}

\begin{proof}
Write
$\varepsilon=\max_{|\alpha|\le R}|\int x^\alpha f(x)\,dx|$.
Lemma~\ref{lem:rawLtwo} gives the left inequality. For the right
inequality, we first control the Fourier derivatives at the origin,
propagate that control along each ray with a uniform Gaussian
envelope, and integrate. No division by $\varepsilon$ is used,
so the argument includes $\varepsilon=0$.

\textit{Step 1: control the initial derivatives on each Fourier ray.}
For $u\in S^{p-1}$ and $z\in\mathbb C$, let
\[
 H_u(z)=\int e^{zu^{\mathsf T}x}f(x)\,dx
       =\sum_{i=1}^N P_{i,u}(z)e^{a_i z+v_i z^2/2},
 \quad a_i=u^{\mathsf T}\mu_i,\quad
 v_i=u^{\mathsf T}\Sigma_i u,
\]
where
$P_{i,u}(z)=\sum_{|\beta|\le s}c_{i\beta}u^\beta z^{|\beta|}$.
Indeed, differentiation of the Gaussian moment-generating function
with respect to $\mu_i$ gives precisely this polynomial factor.
Each Gaussian derivative is a polynomial times a Gaussian. On every
compact set of complex $z$, the integrands and all their fixed-order
$z$ derivatives are dominated by an integrable polynomial times
$e^{-c\|x\|^2+C\|x\|}$. Differentiation under the integral and the
entire-function identity above are therefore justified for each $f$.
The coefficients of $P_{i,u}$ are real, its degree is at most $s$,
and the pairs $(a_i,v_i)$ range over a fixed compact box with
$v_i\ge\underline v$.

For $0\le j\le R$, the multinomial formula gives
\[
 H_u^{(j)}(0)
 =\sum_{|\alpha|=j}\frac{j!}{\alpha!}u^\alpha
                       \int x^\alpha f(x)\,dx,
 \qquad
 |H_u^{(j)}(0)|
 \le\varepsilon\left(\sum_{r=1}^p|u_r|\right)^j
 \le p^{j/2}\varepsilon.
\]
The last inequality is Cauchy--Schwarz and $\|u\|_2=1$.
Lemma~\ref{lem:uniformhigher}, with all polynomial degree bounds
equal to $s$, now implies
\[
 \max_{0\le j\le T}|H_u^{(j)}(0)|\le C_T\varepsilon
 \quad\text{for every fixed }T\ge R.
\]
This constant is uniform in $u$ and in all collisions. With the
Fourier convention of Lemma~\ref{lem:rawLtwo}, set
$g_u(t)=\widehat f(tu)=H_u(it)$ for real $t$. Its initial
derivatives satisfy the same bounds because
$g_u^{(j)}(0)=i^jH_u^{(j)}(0)$.

\textit{Step 2: propagate the initial bounds with Gaussian decay.}
Put $L_i=D_t-(ia_i-v_i t)$. For every polynomial $P$,
\[
 L_i\{Pe^{ia_jt-v_jt^2/2}\}
 =\{P'+[i(a_j-a_i)-(v_j-v_i)t]P\}
                      e^{ia_jt-v_jt^2/2}.
\]
If $j=i$, the polynomial is differentiated. Otherwise its degree
increases by at most one. Define
\[
 m_i=(s+1)2^{i-1},\qquad
 d=\sum_{i=1}^Nm_i=(s+1)(2^N-1).
\]
The identity $m_i=s+1+\sum_{j<i}m_j$ shows inductively that
$L_i^{m_i}$ kills term $i$ after the preceding operators have been
applied: its polynomial then has degree at most $m_i-1$.
Previously killed terms remain zero. Thus
$L_N^{m_N}\cdots L_1^{m_1}g_u=0$, including when exponent pairs
coincide.

List these $d$ first-order factors in their order of application as
$\widetilde L_1,\ldots,\widetilde L_d$. Set $g_0=g_u$ and
$g_j=\widetilde L_jg_{j-1}$ for $1\le j\le d$, so that $g_d=0$.
For $j<d$, repeated use of the product rule expresses $g_j(0)$ as
a linear combination of $g_u^{(q)}(0)$, $0\le q\le j$, whose
coefficients are polynomials in the bounded $a_i,v_i$. Step 1,
with $T=\max(R,d-1)$, therefore gives
\[
 \max_{0\le j<d}|g_j(0)|\le C\varepsilon.
\]
For each $j<d$ there is an index $i=i(j+1)$ such that
$g_j'-(ia_i-v_i t)g_j=g_{j+1}$. Multiplication by the integrating
factor and integration from zero to $t\ge0$ yield the exact formula
\[
 g_j(t)=e^{ia_it-v_it^2/2}g_j(0)
       +\int_0^t e^{ia_i(t-r)-v_i(t^2-r^2)/2}g_{j+1}(r)\,dr.
\]
For $0\le r\le t$, the modulus of its kernel is at most
$e^{-\underline v(t^2-r^2)/2}$. Descending induction on $j$ gives
\[
 |g_j(t)|\le e^{-\underline v t^2/2}
       \sum_{\ell=j}^{d-1}|g_\ell(0)|
                         \frac{t^{\ell-j}}{(\ell-j)!}.
\]
For $j=d-1$, this follows directly from $g_d=0$. If it holds at
$j+1$, substitute that inequality into the integral formula.
The two Gaussian factors multiply to
$e^{-\underline v t^2/2}$, and each remaining integral is
$\int_0^t r^{\ell-j-1}/(\ell-j-1)!\,dr
=t^{\ell-j}/(\ell-j)!$. The initial term supplies the summand
$\ell=j$, proving the induction. In particular,
\begin{equation}\label{eq:Fouriertailmoment}
 |\widehat f(tu)|\le C\varepsilon e^{-\underline v t^2/2}
                      \sum_{a=0}^{d-1}\frac{t^a}{a!},
       \qquad t\ge0,\quad u\in S^{p-1}.
\end{equation}
Using all directions covers both signs in dimension one. No
coefficient of an individual Gaussian term is bounded in this step;
only the initial derivatives of the combined function are used.

\textit{Step 3: integrate the Fourier bound.}
The function $f$ is a finite sum of Gaussian derivatives and belongs
to $L^1\cap L^2$. Plancherel's identity, with the stated Fourier
convention, and polar integration give
\begin{align*}
 \|f\|_2^2
 &=\frac1{(2\pi)^p}\int_{S^{p-1}}\int_0^\infty
                 |\widehat f(tu)|^2t^{p-1}\,dt\,d\sigma(u)\\
 &\le C\varepsilon^2\int_0^\infty e^{-\underline v t^2}
               \left(\sum_{a=0}^{d-1}\frac{t^a}{a!}\right)^2
                      t^{p-1}\,dt
 \le C'\varepsilon^2.
\end{align*}
Here $\sigma$ is surface measure; for $p=1$ it is counting measure
on $\{-1,1\}$. The last integral is finite: its integrand is
$O(t^{p-1})$ at zero and a polynomial times a decaying Gaussian
at infinity. The factor $(2\pi)^{-p}$ follows from the Fourier
normalization; see, for example, \citet{folland1999}.
Taking square roots proves the right inequality. For the final
assertion, apply the result with $s=0$ and $N=k_1+k_2$ to the
signed difference of the two mixture densities. Missing components
can be represented by zero coefficients.
\end{proof}

\begin{lemma}[Recovering the moment vectors of distinct groups]
\label{lem:groupmomentrecovery}
Fix distinct formal centers $c_1,\ldots,c_L$ in a compact set and positive
integers $N_1,\ldots,N_L$. A signed group $\nu_\ell$ has at most
$N_\ell$ atoms within heat distance $\eta$ of $c_\ell$. Put
\[
 r_\ell=2N_\ell-2,\qquad R=2\sum_\ell N_\ell-2,
 \qquad T_\ell=\max_{j\le r_\ell}
       \left|\int\poly_j(a-a_\ell,b-b_\ell)\,d\nu_\ell(a,b)\right|.
\]
For sufficiently small $\eta$,
\begin{equation}\label{eq:groupmomentrecovery}
 c\sum_\ell T_\ell
 \le\max_{j\le R}\left|\int\poly_j\,d\sum_\ell\nu_\ell\right|
 \le C\sum_\ell T_\ell.
\end{equation}
Constants and the admissible $\eta$ are uniform when the centers range
over a compact class with a positive heat separation. In dimension $p$,
the same assertion holds with all multiindices of the indicated total
degrees and formal symmetric covariance coordinates.
\end{lemma}

\begin{proof}
We work directly in fixed dimension, writing
$c_\ell=(a_\ell,B_\ell)$ and using coordinatewise addition
for mean--matrix pairs. The heat identities are polynomial,
so the matrices may be indefinite. Define
\[
 m_{\ell\beta}=\int\poly_\beta(a-a_\ell,B-B_\ell)\,d\nu_\ell(a,B),
 \qquad M_\alpha=\int\poly_\alpha\,d\sum_\ell\nu_\ell,
 \qquad T_\ell=\max_{|\beta|\le r_\ell}|m_{\ell\beta}|.
\]
We use the maximum norm for moment vectors and the sum norm for
vectors of coefficients. Their dimensions are fixed by $p$ and
the support budgets.

\textit{Step 1: bound the omitted local moments.}
Take $0<\eta\le1$. Translating group $\ell$ to the origin and
rescaling by $(a,B)\mapsto(a/\eta,B/\eta^2)$ puts its support
in the fixed box $\|a\|_2\le1$, $\|B\|_F\le1$. For a unit
vector $u$, the projected signed measure still has at most $N_\ell$
atoms. Lemma~\ref{lem:uniformhigher}, with all polynomial degrees
zero and with terminal degree $R$, gives
\[
 |\widehat m_{\ell,j}(u)|
 \le C\max_{0\le q\le r_\ell}|\widehat m_{\ell,q}(u)|,
 \qquad r_\ell<j\le R.
\]
The constant is independent of $u$: every projected pair belongs
to the same compact scalar box. Combining coincident projected
atoms or including zero coefficients does not invalidate that lemma.
The hats designate moments after rescaling.

The generating identity gives, for every $q$,
\begin{equation}\label{eq:localmomentcontractiondetail}
 m_{\ell,q}(u)
 =\sum_{|\beta|=q}\frac{q!}{\beta!}u^\beta m_{\ell\beta},
 \qquad \widehat m_{\ell,q}(u)=\eta^{-q}m_{\ell,q}(u).
\end{equation}
In particular, $|m_{\ell,q}(u)|\le C_{p,q}T_\ell$ for
$q\le r_\ell$. Since $\eta\le1$, multiplication of the preceding
higher-moment estimate by $\eta^j$ yields
\[
 \sup_{\|u\|_2=1}|m_{\ell,j}(u)|
       \le C\eta^{j-r_\ell}T_\ell,
       \qquad r_\ell<j\le R.
\]
For a homogeneous polynomial of fixed degree, the maximum of the
absolute values of its coefficients is bounded by a fixed multiple
of its supremum on the unit sphere. Here is the needed justification.
If the bound failed, coefficient vectors normalized to maximum norm
one would have a convergent subsequence whose limiting homogeneous
polynomial vanished on the sphere. Homogeneity would make it vanish
on $\R^p$, contrary to its nonzero coefficient vector. Applying this
finite-dimensional bound to \eqref{eq:localmomentcontractiondetail}
proves
\begin{equation}\label{eq:groupomittedmomentsdetail}
 |m_{\ell\beta}|\le C\eta^{|\beta|-r_\ell}T_\ell,
       \qquad r_\ell<|\beta|\le R.
\end{equation}
This also treats $N_\ell=1$, when $r_\ell=0$. If $T_\ell=0$,
the argument gives zero for all its moments through $R$; no division
by a possibly vanishing quantity has been used.

\textit{Step 2: establish injectivity of the finite block matrix.}
Multiplication of the two exponential generating series at $c_\ell$
and at $(a-a_\ell,B-B_\ell)$ gives the exact identity
\begin{equation}\label{eq:multigroupconvolutiondetail}
 M_\alpha=\sum_{\ell=1}^L\sum_{\beta\le\alpha}
 \binom\alpha\beta\poly_{\alpha-\beta}(c_\ell)m_{\ell\beta},
 \qquad |\alpha|\le R.
\end{equation}
Here $\beta\le\alpha$ is coordinatewise and
$\binom\alpha\beta=\alpha!/[\beta!(\alpha-\beta)!]$.
Let $v$ collect the entries $m_{\ell\beta}$ with
$|\beta|\le r_\ell$. Define $\mathsf A(\boldsymbol c)$ by
retaining exactly these entries on the right of
\eqref{eq:multigroupconvolutiondetail}. Thus its $(\ell,\beta)$
column is the Taylor-derivative vector through degree $R$ of
\[
 \frac{z^\beta}{\beta!}
       \exp\{z^{\mathsf T}a_\ell+\tfrac12z^{\mathsf T}B_\ell z\}.
\]
To prove injectivity, suppose $\mathsf A(\boldsymbol c)v=0$.
The entire function
\[
 H(z)=\sum_{\ell=1}^L
 \left(\sum_{|\beta|\le r_\ell}v_{\ell\beta}
                         \frac{z^\beta}{\beta!}\right)
       e^{z^{\mathsf T}a_\ell+z^{\mathsf T}B_\ell z/2}
\]
has every derivative through total degree $R$ equal to zero at the
origin. There is a nonempty open set of unit directions $u$ for
which the scalar centers $(u^{\mathsf T}a_\ell,
 u^{\mathsf T}B_\ell u)$ are pairwise distinct. Indeed,
Lemma~\ref{lem:goodprojection} supplies one such direction, and
the finitely many strict inequalities persist in a neighborhood.
For any such $u$, the function $t\mapsto H(tu)$ has zero derivatives
through degree $R$. Its polynomial at center $\ell$ has degree
at most $r_\ell$. The scalar jet moment matrix is injective by
Lemma~\ref{lem:generaljetsigns}, because its required degree is
\[
 \sum_{\ell=1}^L(r_\ell+2)-2
          =2\sum_{\ell=1}^LN_\ell-2=R.
\]
If a scalar covariance is not positive, first add the same positive
constant to all projected covariances. Multiplication by the resulting
Gaussian exponential is an invertible triangular transformation of
the derivatives through degree $R$, so their vanishing is preserved.
It follows that, for every $\ell$ and $q\le r_\ell$,
\[
 \sum_{|\beta|=q}v_{\ell\beta}\frac{u^\beta}{\beta!}=0
\]
on this open set of directions. Each expression is homogeneous.
It therefore vanishes on an open cone in $\R^p$ and is the zero
polynomial. All $v_{\ell\beta}$ vanish, proving injectivity.
For $p=1$ the scalar jet argument alone gives the conclusion.

\textit{Step 3: obtain uniform constants and absorb the omitted terms.}
For fixed centers, compactness of $\{v:\|v\|_1=1\}$ and the
injectivity just proved give $c_0>0$ with
\[
 \|\mathsf A(\boldsymbol c)v\|_\infty\ge c_0\|v\|_1.
\]
The same $c_0$ works on a compact class of separated centers:
otherwise convergent center lists and unit coefficient vectors would
produce a nonzero kernel vector at a limiting distinct-center list.
The matrix entries are polynomials in the centers, hence continuous
and uniformly bounded on this class.

Write $M=\mathsf A v+E$. All terms in $E$ have
$|\beta|>r_\ell$. Their coefficients in
\eqref{eq:multigroupconvolutiondetail} are bounded, their number is
fixed, and \eqref{eq:groupomittedmomentsdetail} bounds them by
$C\eta T_\ell$. Consequently
\[
 \|E\|_\infty\le C_0\eta\sum_\ell T_\ell,
 \qquad
 \sum_\ell T_\ell\le\|v\|_1\le C_1\sum_\ell T_\ell.
\]
The norm comparison counts the retained entries in each group.
Combining it with the triangle and reverse triangle inequalities gives
\[
 (c_0-C_0\eta)\sum_\ell T_\ell
       \le\|M\|_\infty\le C_2\sum_\ell T_\ell.
\]
Take $\eta\le\min\{1,c_0/(2C_0)\}$, omitting the second
restriction if $C_0=0$. This proves both inequalities, with all
constants uniform on the stated center class. Signed masses,
vanishing coefficients, and unequal positive and negative masses
have been permitted throughout.
\end{proof}

\subsection{Uniform inversion on a compact parameter class}

A uniform Lipschitz inverse on a compact class requires both global
identification and local differential injectivity. The first rules
out distinct shapes with identical moments; the second rules out
undetectable infinitesimal changes. Taylor's formula handles nearby
pairs, and compactness handles pairs that stay apart. The lemma
also records a local version, where only the differential condition
is needed.

\begin{lemma}[A uniform inverse up to relabeling]\label{lem:compactinverse}
Let $K$ be a compact set in a finite-dimensional affine space $E$, invariant under a finite group of coordinate permutations. Let $T$ be twice continuously differentiable on a neighborhood of $K$ and invariant under that group. Suppose:
\begin{enumerate}[label=(\alph*)]
\item $T(x)=T(y)$ for $x,y\in K$ only when $x$ and $y$ differ by a permitted permutation;
\item $DT(x)$ is injective on the direction space of $E$ for every $x\in K$.
\end{enumerate}
Then there is $C<\infty$ such that
\begin{equation}\label{eq:abstractinverse}
 \min_\pi|x-\pi y|_1\le C\|T(x)-T(y)\|_\infty,
 \qquad x,y\in K.
\end{equation}
For the local version, global identification is unnecessary.
Fix a labeled reference $x_0$ with
$\sigma_{\min}(DT(x_0))\ge\kappa>0$. Suppose the domain contains
the closed Euclidean ball $\overline B(x_0,b)$ for a specified
$b>0$, and the second derivative has operator norm at most $H$
on this ball. Then the same comparison holds for any two points
in the ball of radius $r=\min\{b,\kappa/(2H)\}$, with
$\kappa/(2H)=\infty$ when $H=0$. Its radius is uniform when
$b,\kappa,H$ are fixed; the inverse constant also depends on the
fixed coordinate norms and the number of output coordinates.
The corresponding assertion up to relabeling holds
in the union of its permitted label charts.
\end{lemma}

\begin{proof}
In the nontrivial case, compactness and injectivity of $DT$
give $\lambda=\min_{x\in K}\sigma_{\min}(DT(x))>0$.
On a fixed closed neighborhood of $K$ let $H$ bound the Hessian.
Taylor's formula gives, for $x\in K$ and sufficiently small $u$,
\begin{equation}\label{eq:inverseTaylor}
 \|T(x+u)-T(x)\|_2\ge\lambda\|u\|_2-\tfrac12H\|u\|_2^2.
\end{equation}
Choose a permutation minimizing the Euclidean distance. By
invariance, \eqref{eq:inverseTaylor} bounds the moment difference
below by $\lambda/2$ times this distance whenever it is sufficiently
small. On the remaining compact set of pairs, condition~(a)
bounds the moment difference away from zero, whereas the parameter
distance is bounded. Equivalence of norms gives \eqref{eq:abstractinverse}.

For the local assertion, integrate $DT$ on the segment between
$x,y\in\overline B(x_0,r)$. On that segment
$\|DT-DT(x_0)\|_{\rm op}\le Hr\le\kappa/2$. Subtracting
$DT(x_0)(x-y)$ from the increment therefore gives
\[
 \|T(x)-T(y)\|_2\ge(\kappa-Hr)\|x-y\|_2
                    \ge\tfrac12\kappa\|x-y\|_2 .
\]
Permuting both points into this chart gives the last assertion.
\end{proof}

\begin{lemma}[Smooth curves with prescribed moments]\label{lem:inversecurve}
Let $T:U\subset\R^d\to\R^d$ be smooth, $x_0\in U$, and $A=DT(x_0)$ invertible. Every smooth target curve $y(t)$ sufficiently close to $T(x_0)$, with $y(0)=T(x_0)$, has a unique local smooth lift $x(t)$ satisfying $T(x(t))=y(t)$ and $x(0)=x_0$. Its derivative is
\begin{equation}\label{eq:IFTderivative}
 x'(t)=DT(x(t))^{-1}y'(t).
\end{equation}
On compact reference classes contained in one open domain $U$, with
a common positive distance to its complement, a lower singular-value
bound, and bounded derivatives on a common neighborhood, the inverse
neighborhoods and derivative bounds can be chosen uniformly. The
target curves must remain in these inverse neighborhoods; uniform
bounds for their lifts also require the corresponding bounds for
the derivatives of the target curves.
\end{lemma}

\begin{proof}
The inverse function theorem \citep{krantzparks2013} supplies
the local smooth lift, and differentiation of $T(x(t))=y(t)$
gives \eqref{eq:IFTderivative}. To quantify the neighborhood, put
$a=\|A^{-1}\|_{\rm op}$ and choose a closed ball about $x_0$ of
radius $r$ in $U$ on which $\|DT-A\|_{\rm op}\le1/(2a)$.
For $\|y-T(x_0)\|_2<r/(4a)$, the map
\[
 x\longmapsto x+A^{-1}\{y-T(x)\}
\]
has Lipschitz constant at most $1/2$ and moves $x_0$ by less
than $r/4$. Its unique fixed point in the ball is interior,
and $\|DT(x)^{-1}\|_{\rm op}\le2a$ there.

The margin to $U^c$, a common Hessian bound and the upper bound
on $a$ give uniform parameter and target radii. In each successive
derivative of $T(x(t))=y(t)$ the highest derivative of $x$ is
multiplied by $DT(x(t))$. Induction gives the claimed bounds
whenever the target derivatives are uniformly bounded.
\end{proof}

\subsection{Discrete, shared, and unshared moment inverses}

We now apply the compact inverse lemma to three moment maps. A
discrete location measure requires degree $2s-1$; an additional common
variance requires degree $2s$; and the uniform component-specific
model requires degree $4s-2$. For each map, we verify identification
and differential injectivity separately. The smaller regular system
uses only the local part of the inverse lemma.

\begin{lemma}[Discrete, shared-variance, and separate-variance moment inverses]\label{lem:momentinverse}
Fix a component count $s\ge1$ and the compact scalar normalized
classes of Definition~\ref{def:cluster}. Let
$e(\theta,\widetilde\theta)$ be the minimum full coordinate
$\ell^1$ difference over label permutations, as defined in
Appendix~\ref{sec:toolkit}; count a common variance difference
only once, and omit it in the discrete model. Then
\begin{align}
 e(\theta,\widetilde\theta)&\le C\max_{1\le r\le2s-1}|\Mom_r(\theta)-\Mom_r(\widetilde\theta)|
 &&\text{for discrete location measures},\label{eq:discretemomentinverse}\\
 e(\theta,\widetilde\theta)&\le C\max_{1\le r\le2s}|\Mom_r(\theta)-\Mom_r(\widetilde\theta)|
 &&\text{for a common normalized variance},\label{eq:sharedmomentinverse}\\
 e(\theta,\widetilde\theta)&\le C\max_{1\le r\le4s-2}|\Mom_r(\theta)-\Mom_r(\widetilde\theta)|
 &&\text{for separate normalized variances}.\label{eq:momentinverse}
\end{align}
In the first line $\Mom_r=\sum_iw_ia_i^r$. For positive unnormalized weights in a fixed compact interval, include moment zero in each maximum. Under the Jacobian condition of Remark~\ref{rem:freecluster}, the last line holds locally with $3s-1$ in place of $4s-2$.
\end{lemma}

\begin{proof}
The moment maps satisfy the smoothness and compactness assumptions of
Lemma~\ref{lem:compactinverse}. We verify these common assumptions
first, then prove identification and differential injectivity for
each model.

\textit{Step 1: compactness and the discrete moment inverse.} The weights lie in a closed bounded simplex with $w_i\ge w_*$, the remaining coordinates lie in $[-A,A]$, and separation is a closed condition. They are therefore compact. Each heat moment is a polynomial in the coordinates, so it extends smoothly to an open box, with all derivatives of any fixed finite order bounded on the enlarged box. The moment map is invariant under label permutations. Positive unnormalized weights are handled by replacing the simplex with a compact positive-weight box.

\textit{Identify a discrete measure from its moments.} If two discrete measures with at most $s$ atoms have equal moments through degree $2s-1$, their difference is supported on distinct points $z_1,\ldots,z_N$, $N\le2s$. For each $j$, the Lagrange polynomial
\[
 L_j(x)=\prod_{i\ne j}\frac{x-z_i}{z_j-z_i}
\]
has degree $N-1\le2s-1$ and equals one at $z_j$ and zero at the other support points. Integrating $L_j$ against the difference isolates the signed mass at
$z_j$. Moment equality makes this integral zero for every $j$, so
the two measures agree. With positive weights and distinct nodes, equality of measures is equality of shapes up to relabeling.

\textit{The discrete differential is injective.} A tangent $(\dot w_i,\dot a_i)$ acts on a polynomial by
\[
 L(P)=\sum_i\dot w_iP(a_i)+\sum_iw_i\dot a_iP'(a_i).
\]
Let $\ell_i(x)=\prod_{j\ne i}(x-a_j)/(a_i-a_j)$. Define
\[
 U_i(x)=\{1-2\ell_i'(a_i)(x-a_i)\}\ell_i(x)^2,
 \qquad V_i(x)=(x-a_i)\ell_i(x)^2.
\]
Both degrees are at most $2s-1$. Direct substitution and differentiation show
\[
 U_i(a_j)=\1_{\{i=j\}},\quad U_i'(a_j)=0,
 \qquad V_i(a_j)=0,\quad V_i'(a_j)=\1_{\{i=j\}}.
\]
For $j\ne i$, the squared factor has a double zero; at $j=i$, the derivative terms in $U_i$ cancel. If the moment differential vanishes through degree $2s-1$, then $L(U_i)=\dot w_i=0$ and $L(V_i)=w_i\dot a_i=0$. Since $w_i>0$, this also gives $\dot a_i=0$. For a mass-one tangent, $L(1)=\sum_i\dot w_i=0$ is automatic, so moments one through $2s-1$ suffice. This proves the first inverse by Lemma~\ref{lem:compactinverse}.

\textit{Step 2: the shared-variance moment inverse.} Suppose the two common normalized variances satisfy $b\ge\widetilde b$ and put $t=b-\widetilde b$. Let $A,\widetilde A$ be their discrete location measures. Equal heat moments through $2s$ mean equality of the corresponding polynomial functionals. Applying the invertible polynomial transform $\T_{-\widetilde b}$ gives
\[
 \int P\dd(A*N(0,t))=\int P\dd\widetilde A,\qquad\deg P\le2s.
\]
If $Q$ is the monic polynomial vanishing at all nodes of $\widetilde A$, then $\deg Q\le s$ and the right integral for $P=Q^2$ is zero. If $t>0$, each term of $A*N(0,t)$ has a positive density and $A$ has positive total mass, so the integral of the nonzero nonnegative polynomial $Q^2$ is strictly positive. Thus $t>0$ is impossible, and the common variances agree. The
discrete moment argument then identifies the location measures. The same argument works for unnormalized weights, because equal zeroth moments give equal positive total mass.

\textit{Shared-variance differential injectivity.} At a reference common variance $b$, undo the fixed transform $\T_b$ on polynomial arguments. Since it commutes with polynomial differentiation, the differential becomes
\begin{equation}\label{eq:sharedtangentfunctional}
 L(P)=\sum_i\dot w_iP(a_i)+\sum_iw_i\dot a_iP'(a_i)
       +\frac{\dot b}{2}\sum_iw_iP''(a_i).
\end{equation}
Let $Q(x)=\prod_i(x-a_i)$. At each node, $Q^2=0$, $(Q^2)'=2QQ'=0$, and $(Q^2)''=2(Q')^2+2QQ''=2Q'(a_i)^2$. Hence
\[
 L(Q^2)=\dot b\sum_iw_iQ'(a_i)^2.
\]
Every $Q'(a_i)=\prod_{j\ne i}(a_i-a_j)$ is nonzero and every weight is positive. If the differential vanishes on degrees through $2s$, the left side is zero, so $\dot b=0$. The discrete differential argument then forces the weight and location tangent coordinates to vanish. Both hypotheses of Lemma~\ref{lem:compactinverse} now hold, proving
the shared-variance inverse.

\textit{Step 3: the separate-variance moment inverses.} Choose once and for all $B=A+2$. All $B+b_i$ lie in $[2,2A+2]$. By \eqref{eq:triangular}, the first $R$ heat moments are related to the first $R$ ordinary moments of
\[
 p_\theta^B(x)=\sum_iw_i\ph(x;a_i,B+b_i)
\]
by an invertible triangular matrix with diagonal entries one. Thus equality of heat moments through $R=4s-2$ implies equality of ordinary moments through that order. The difference $p_\theta^B-p_{\widetilde\theta}^B$ has at most $2s$ Gaussian terms. Lemma~\ref{lem:zeros} implies that it is identically zero. The order-zero case of Lemma~\ref{lem:jets}, after combining coincident pairs across the two lists, then equates their positive weights at each distinct pair. The two shapes therefore agree up to relabeling.

\textit{Separate-variance differential injectivity.} Let $u$ be a nonzero tangent in the full positive-weight space, or in its mass-zero direction space for normalized weights. The derivative of the auxiliary density is
\begin{equation}\label{eq:freeauxderivative}
 g(x)=\sum_i\left\{\dot w_i\ph(x;a_i,B+b_i)
 +w_i\dot a_iD\ph(x;a_i,B+b_i)
 +\frac{w_i\dot b_i}{2}D^2\ph(x;a_i,B+b_i)\right\}.
\end{equation}
It is nonzero by Lemma~\ref{lem:jets}: otherwise all three coefficients at each distinct pair vanish, and positive weights make $u=0$. For small $t$, the straight parameter curve $\theta+tu$ has positive weights and positive variances.

If mass is normalized, the curve stays on the mass-one affine space. Lemma~\ref{lem:tangentzeros} gives $S(g)\le4s-2$. In the unnormalized case the identical argument applies to positive Gaussian sums; neither its sign-change proof nor its limiting argument uses total mass one.

If the heat-moment differential through order $4s-2$ vanished, the fixed triangular transformation would make every ordinary moment differential of $p_\theta^B$ through that order vanish. Differentiation under those moment integrals is justified by a polynomial-times-Gaussian integrable envelope, as in Lemma~\ref{lem:envelopes}. Thus $\int x^rg(x)\dd x=0$ for all those $r$. Since $g$ is nonzero and has at most $4s-2$ sign changes,
Lemma~\ref{lem:zeros} rules this out. The differential is therefore
injective. Lemma~\ref{lem:compactinverse} now gives \eqref{eq:momentinverse}.

\textit{The local smaller moment system.} Use independent weights
$w_1,\ldots,w_{s-1}$, with $w_s=1-\sum_{i<s}w_i$, together
with all mean and variance coordinates. By the stated rank
assumption, the first $3s-1$ nonconstant moments have derivative
with smallest singular value at least $\kappa$. Let $H$ bound
their second derivative on the enlarged shape box.
Formula~\eqref{eq:inverseTaylor} gives a lower bound
$\kappa\|u\|_2/2$ whenever $\|u\|_2\le\kappa/H$ and the
segment stays in that box; omit the radius restriction when $H=0$.
Choose the matched radius also below $d_*/4$ from
\eqref{eq:ordinaryshapegap} to fix labels. The norm comparisons
in Lemma~\ref{lem:compactinverse} give the
claimed local inverse.
\end{proof}

\subsection{Transportation with unequal total masses}

The full signed measure may have total mass zero while its individual
groups do not. A transport argument within each group must therefore
retain its mass imbalance. We use a partial coupling and charge a
fixed penalty for the unmatched mass. This cost can be rescaled and
combined across groups without normalizing by their possibly small
masses.
Let $P,Q$ be finitely supported positive measures on a fixed compact parameter box,
and let $c(x,y)$ be a nonnegative continuous cost bounded by $K$, with
$c(x,x)=0$. Define
\begin{equation}\label{eq:unbalancedcost}
 \mathcal U_c(P,Q)=
 \min_{\substack{\pi_1\le P,\ \pi_2\le Q\\
              \pi(X\times X)=\min(P(X),Q(X))}}
        \int c(x,y)\,d\pi(x,y)+K|P(X)-Q(X)|.
\end{equation}
The minimum exists because its finite transport polytope is compact.
For a signed measure $\nu$, put
$\mathcal U_c(\nu)=\mathcal U_c(\nu^+,\nu^-)$.
Choose $K\ge1$ to bound all costs on the original box and on the
translated and diameter-one normalized boxes used in the argument.
Only finitely many transport powers occur for a fixed support budget,
so one finite $K$ suffices. Fix that value before any rescaling.
Increasing it by a fixed factor would change comparison constants
only, but the scaling identities below always use the same $K$
on both sides. For equal-mass probability measures, the first
definition is the usual transport cost. In particular, for $c=\rho^q$
it equals $W_{q,\rho}^q$. Moreover,
\begin{equation}\label{eq:cancelcostupper}
 W_{q,\rho}(P,Q)^q\le\mathcal U_{\rho^q}(P-Q)
 \quad\hbox{when }P(X)=Q(X)=1:
\end{equation}
match the common part of $P,Q$ to itself and use a coupling of their
remaining positive and negative parts.

The cost is homogeneous in the signed coefficients:
$\mathcal U_c(\lambda\nu)=|\lambda|\mathcal U_c(\nu)$ for the
symmetric costs used below. For $\lambda>0$, divide or multiply
every feasible coupling by $\lambda$; both its integral and its
unmatched-mass penalty scale by $\lambda$. For $\lambda<0$,
also transpose the coupling, which interchanges the positive and
negative parts without changing a symmetric cost. The case
$\lambda=0$ is immediate. Thus coefficient normalization, when
used, never imposes a lower bound on an individual coefficient.

The induction uses three further properties.
\begin{enumerate}[label=(\roman*)]
\item \emph{Combining groups.} For groups with disjoint parameter
supports,
\begin{equation}\label{eq:costglue}
 \mathcal U_c\left(\sum_\ell P_\ell,\sum_\ell Q_\ell\right)
       \le\sum_\ell\mathcal U_c(P_\ell,Q_\ell).
\end{equation}
For each $\ell$, choose an optimal partial coupling $\pi_\ell$
and put $P_\ell^{\rm rem}=P_\ell-(\pi_\ell)_1$ and
$Q_\ell^{\rm rem}=Q_\ell-(\pi_\ell)_2$. Because $\pi_\ell$
matches the smaller total mass, at least one of these two residual
measures is zero. With $m_\ell=P_\ell(X)-Q_\ell(X)$, their
masses are $(m_\ell)_+$ and $(-m_\ell)_+$, respectively.
Write
\[
 P^{\rm rem}=\sum_\ell P_\ell^{\rm rem},\quad
 Q^{\rm rem}=\sum_\ell Q_\ell^{\rm rem},\quad
 A=P^{\rm rem}(X),\quad B=Q^{\rm rem}(X),\quad s=\min(A,B).
\]
If $s=0$, take the residual coupling to be zero. Otherwise,
\[
 \pi^{\rm rem}=\frac{s}{AB}\,P^{\rm rem}\otimes Q^{\rm rem}
\]
has mass $s$ and marginals at most $P^{\rm rem},Q^{\rm rem}$.
Thus $\sum_\ell\pi_\ell+\pi^{\rm rem}$ is feasible for the
left side of \eqref{eq:costglue}. Indeed, its mass is
\[
 \sum_\ell\min\{P_\ell(X),Q_\ell(X)\}+s
       =\min\Bigl\{\sum_\ell P_\ell(X),\sum_\ell Q_\ell(X)\Bigr\}.
\]
The new transport costs at most $Ks$. Since
$A+B=\sum_\ell|m_\ell|$ and $A-B=\sum_\ell m_\ell$,
the residual transport and final unmatched penalty together satisfy
\[
 Ks+K|A-B|
   =K\max(A,B)
   \le K(A+B)=K\sum_\ell|m_\ell|.
\]
The right side is precisely the sum of the penalties already paid
in the separate groups. Adding their optimal transport integrals
proves \eqref{eq:costglue}. This construction uses only $c\le K$,
not a triangle inequality for $c$. For signed measures with disjoint
group supports, the positive and negative parts of their sum are
the sums of their respective parts, so the same proof applies.
\item \emph{Comparing powers.} On a bounded box, for $1\le q\le R$,
\begin{equation}\label{eq:costpowercompare}
 \mathcal U_{\rho^R}(\nu)\le C\mathcal U_{\rho^q}(\nu),
\end{equation}
To verify the penalty as well as the integral, let $D_*$ bound
$\rho$ on the box and put $C_* =\max\{1,D_*^{R-q}\}$.
For every feasible partial coupling,
\[
 \int\rho^R\,d\pi+K|\nu(X)|
 \le C_*\left\{\int\rho^q\,d\pi+K|\nu(X)|\right\}.
\]
Use a minimizing coupling for the right side. The left minimum is
no larger than the value at this coupling, which proves
\eqref{eq:costpowercompare}. In particular, the constant is
independent of the positive and negative total masses.

\item \emph{Heat rescaling.} Under the affine heat rescaling
$(a,b)=(a_0+\varrho a',b_0+\varrho^2b')$, $0<\varrho\le1$, the cost
between parameter pairs is multiplied by $\varrho^q$. With the same
unmatched penalty $K$ in both coordinates, this gives the exact identity
\begin{equation}\label{eq:costscaling}
 \mathcal U_{\rho^q}(\nu)
 =\varrho^q\mathcal U_{\rho^q}(\nu')
                    +K(1-\varrho^q)|\nu(X)|.
\end{equation}
In subsequent proofs write $\mathcal U_q=\mathcal U_{\rho^q}$.
Ordinary covariance cost scales by $\varrho^2$, and ordinary joint
parameter cost is at most $\varrho$ times its rescaled cost. The
corresponding identities or upper inequalities include the same
unmatched-mass term. To verify the equality \eqref{eq:costscaling}, note that the
invertible affine map gives a bijection between the two feasible
partial-coupling polytopes. Their matched masses are the same.
Every transport integral scales by $\varrho^q$, whereas the
unmatched penalty remains $K|\nu(X)|$. Minimizing the integrals
and then adding this penalty gives
$\varrho^q\{\mathcal U_q(\nu')-K|\nu(X)|\}
+K|\nu(X)|$, which is the displayed identity. The ordinary-cost
comparisons follow by the same coupling bijection and the stated
pointwise bounds.
\end{enumerate}

\begin{lemma}[Global moment bound for heat transportation]
\label{lem:globalheatmoment}
Let $\nu$ be any real signed measure supported on at most $N$ formal
pairs $(a,b)$ in a compact box. If $N\ge2$ and $R=2N-2$, then
\begin{equation}\label{eq:globalheatmoment}
 \mathcal U_R(\nu)
       \le C\max_{0\le j\le R}\left|\int\poly_j(a,b)\,d\nu(a,b)\right|.
\end{equation}
In every fixed dimension the same assertion holds for formal pairs
$(a,B)$, with the maximum over multiindices $|\alpha|\le R$,
Euclidean mean distance, and Frobenius covariance distance.
No bound on its coefficients or their signs is required. For $N=1$,
the analogous conclusion for every fixed transport power follows from
moment zero alone.
\end{lemma}

\begin{proof}
The induction has two reductions. If the whole support collapses,
we rescale it to diameter one while controlling the unmatched-mass
penalty through moment zero. Once distinct limiting groups remain,
their moments can be recovered separately and the induction applies
to each smaller support. This keeps the constant independent of
all signed coefficients.

\textit{Step 1: reduce a failure to at least two limiting groups.}
The zero measure has zero cost and moments. For one nonzero
support point, $\mathcal U_q(\nu)=K|\nu(X)|$, which proves
the base case for any coefficient. Induct on $N$, combining equal
atoms and deleting zero coefficients. A counterexample sequence
can have exactly $N$ distinct atoms: for smaller supports, the
induction hypothesis and \eqref{eq:costpowercompare} already apply.

Write $\varepsilon_n$ for the moment maximum through $R$ and
$U_n=\mathcal U_R(\nu_n)>0$, so that
$\varepsilon_n/U_n\to0$. Moment zero gives
$|m_n|\le\varepsilon_n$ for the total mass $m_n$.
Thus the mass imbalance is negligible relative to $U_n$ along
this sequence. This fact will control the correction term in the
rescaling identity, whose unmatched-mass penalty does not scale
like the transport cost.
Pass to a subsequence along which all support points converge.
This uses compactness of the parameter box and places no bound
on the coefficients.

If all support limits coincide, let $\varrho_n$ be the heat
diameter. It is positive because the support has exactly $N\ge2$
distinct points, and it tends to zero. Translate the first point
to the origin and divide mean and covariance increments by
$\varrho_n$ and $\varrho_n^2$, respectively. The new support
lies in a fixed box and has heat diameter one. The triangular
moment transform gives
$\varepsilon_n'\le C\varrho_n^{-R}\varepsilon_n$.
For large $n$, $\varrho_n\le1$ and
$K\varepsilon_n\le U_n/2$, since $\varepsilon_n/U_n\to0$.
Using $|m_n|\le\varepsilon_n$ in \eqref{eq:costscaling}, we obtain
\[
 U_n'=\varrho_n^{-R}\{U_n-K(1-\varrho_n^R)|m_n|\}
 \ge\varrho_n^{-R}(U_n-K\varepsilon_n)
 \ge\tfrac12\varrho_n^{-R}U_n.
\]
In particular $U_n'>0$, and division gives
$\varepsilon_n'/U_n'\le 2C\varepsilon_n/U_n\to0$.
The rescaled sequence therefore still violates a uniform bound;
the unmatched mass has been controlled before taking this ratio.
After rescaling when necessary and passing to a further subsequence,
we may therefore assume that the limiting support contains $L\ge2$
distinct pairs. Let $I_\ell$ be their groups, with $N_\ell<N$ atoms.

\textit{Step 2: recover local moments and apply the smaller-support bounds.}
Let $T_{\ell n}$ be the shifted local moment maximum through
$r_\ell=2N_\ell-2$. The group radii tend to zero, so
Lemma~\ref{lem:groupmomentrecovery} gives
\[
 \varepsilon_n\ge c\sum_\ell T_{\ell n}.
\]
Its required global degree is exactly
$2\sum_\ell N_\ell-2=2N-2=R$; no extra moments are used.
The distinct limiting centers determine a positive recovery constant
for this subsequence. It need not be uniform over all possible limits:
a single fixed constant already contradicts
$\varepsilon_n/U_n\to0$. Thus this compactness argument proves a
uniform inequality on the original box without assuming a uniform
gap in the sequence. The constant never depends on a signed
coefficient.
If $N_\ell\ge2$, the induction hypothesis, applied in the translated
compact box, yields
$\mathcal U_{r_\ell}(\nu_{\ell n})\le C T_{\ell n}$.
By \eqref{eq:costpowercompare} the same upper bound holds for
$\mathcal U_R(\nu_{\ell n})$. If $N_\ell=1$, its cost is its mass
penalty and is bounded by $KT_{\ell n}$.

\textit{Step 3: join the group couplings.}
Equation~\eqref{eq:costglue} gives
\[
 U_n\le\sum_\ell\mathcal U_R(\nu_{\ell n})
       \le C\sum_\ell T_{\ell n}\le C'\varepsilon_n,
\]
contradicting the chosen sequence. This excludes every sequence violating a uniform bound on the
compact box and completes the scalar induction.

For the multivariate assertion, apply Lemma~\ref{lem:goodprojection}
to the nonzero mean and covariance differences in the signed support.
There are at most $\binom N2$ in each list. The resulting map
$\pi_u$ is injective and satisfies
$\rho(\theta,\theta')\le c_*^{-1}
\rho(\pi_u\theta,\pi_u\theta')$, with $0<c_*\le1$
depending only on $p,N$. All projected pairs lie in one fixed scalar
box. Fix the same penalty $K$ to dominate the original and projected
costs, as permitted in \eqref{eq:unbalancedcost}. The signed
partial-coupling comparison in Lemma~\ref{lem:projectiontransport}
and the moment comparison \eqref{eq:projectionmomentbound} give
\[
 \mathcal U_R(\nu)
 \le c_*^{-R}\mathcal U_R(\pi_{u\#}\nu)
 \le c_*^{-R}C p^{R/2}
       \max_{|\alpha|\le R}\left|\int\poly_\alpha\,d\nu\right|.
\]
The scalar constant is uniform on that projected box. Injectivity
preserves the signed parts and their masses, so the argument requires
neither coefficient normalization nor a coefficient lower bound.
The one-atom case remains the zeroth-moment identity in every
dimension.
\end{proof}

\subsection{Linear comparison when the true atoms are resolved}

Write $\mathcal U_{\rm par}$ for \eqref{eq:unbalancedcost} with cost
$|a-a'|+|b-b'|$, and $\mathcal U_b$ for its covariance cost $|b-b'|$.
The latter is a pseudometric on pairs; the coupling arguments above do
not require it to distinguish different means.

\begin{lemma}[Separated matched moment comparison]
\label{lem:separatedmatchedmoments}
Fix $s\ge1$, a compact formal parameter box, positive weight bounds
$w_*\le w_i,\widetilde w_i\le w^*$, and $0<\eta<1/4$.
Let $P,\widetilde P$ have $s$ labeled atoms and put
$\delta=1\wedge\min_{i\ne j}\rho(\theta_i,\theta_j)$, with
$\delta=1$ for $s=1$. Suppose
$\rho(\theta_i,\widetilde\theta_i)\le\eta\delta$ for every $i$.
Set $R_s=4s-2$, let $A_w,A_a,A_b$ be the three summed coordinate
differences under this labeling, and let $\varepsilon$ be the heat-moment
discrepancy through degree $R_s$, including moment zero. Then
\begin{align}\label{eq:separatedmatchedmoments}
 &\delta^{R_s}A_w+\delta^{R_s-1}A_a+\delta^{R_s-2}A_b
       +\delta^{R_s-1}\mathcal U_{\rm par}(P,\widetilde P)
       +\delta^{R_s-2}\mathcal U_b(P,\widetilde P)
       \le C\varepsilon.
\end{align}
The constant is independent of all internal collision scales. The
weights need not sum to one, and the two total masses may differ.
\end{lemma}

\begin{proof}
\textit{Step 1: the base case and sequences with positive limiting separation.}
For one atom the first three moments are $w$, $wa$, and $w(a^2+b)$.
The identity
$w(a-\widetilde a)=(wa-\widetilde w\widetilde a)
-(w-\widetilde w)\widetilde a$, followed by the analogous identity
for $a^2+b$, bounds all three coordinate differences by $C\varepsilon$.
Division by $w$ is valid because $w\ge w_*$, and the remaining
factors are uniformly bounded on the compact box. A matched coupling bounds both transport
costs by these differences. This proves $s=1$.

Induct on $s$. Suppose the stated inequality fails, with its left side
denoted by $Z_n$ and $\varepsilon_n/Z_n\to0$. All coordinates and weights
are bounded, so $Z_n$ is bounded and $\varepsilon_n\to0$. If the true
separations have a positive lower bound along a subsequence, candidate
separations do too, by the triangle inequality and $2\eta<1$.
The finite moment inverse in Lemma~\ref{lem:momentinverse}, including
its unnormalized-weight version, applies on this compact class.
The prescribed heat balls of radius $\eta\delta$ are disjoint,
which identifies the local labeling. Moment equality at any subsequential
limit identifies the pairs and weights, and only that labeling can
match them. The local differential inverse therefore controls the
given coordinate loss for all sufficiently large $n$.
The matched coupling controls both transport costs as well, a
contradiction. It remains to consider $\delta_n\to0$.

\textit{Step 2: rescale a common collision if necessary.}
Suppose all true pairs tend to one limit. Let $\varrho_n$ be their heat
diameter. The matched candidates are within $\eta\delta_n\le\eta\varrho_n$,
so they lie in the same bounded box after rescaling by $\varrho_n$.
The true rescaled diameter is one, its separation is
$\delta_n'=\delta_n/\varrho_n$, and the pair condition is unchanged.
The first three terms of $Z_n$ are multiplied exactly by $\varrho_n^{-R_s}$
under this rescaling. Write $m_n=P_n(X)-\widetilde P_n(X)$.
For the last two terms, the transport scaling discussed after
\eqref{eq:costscaling} gives
\begin{align*}
 \mathcal U_{\rm par}(P_n',\widetilde P_n')
       &\ge\varrho_n^{-1}
             \{\mathcal U_{\rm par}(P_n,\widetilde P_n)-K|m_n|\},\\
 \mathcal U_b(P_n',\widetilde P_n')
       &\ge\varrho_n^{-2}
             \{\mathcal U_b(P_n,\widetilde P_n)-K|m_n|\}.
\end{align*}
Since $|m_n|\le\varepsilon_n$ and every nonnegative power of
$\delta_n$ is at most one, these inequalities give
\[
 Z_n'\ge\varrho_n^{-R_s}(Z_n-2K\varepsilon_n).
\]
The true atoms are distinct, so $\varrho_n>0$; in the present
case $\varrho_n\to0$. The contradiction premise permits us to
take $n$ large enough that $2K\varepsilon_n\le Z_n/2$.
Consequently $Z_n'\ge\tfrac12\varrho_n^{-R_s}Z_n>0$.
The translated and rescaled moment discrepancy satisfies
$\varepsilon_n'\le C\varrho_n^{-R_s}\varepsilon_n$ by
\eqref{eq:heatmomentnorms}, and therefore
\[
 \frac{\varepsilon_n'}{Z_n'}
       \le 2C\frac{\varepsilon_n}{Z_n}\longrightarrow0.
\]
Thus the rescaled sequence still violates the desired comparison.
Its true support has diameter one in a fixed compact box, so a
subsequential limit contains at least two distinct true centers. The preceding positive-separation argument
already handles the case where its rescaled separation stays positive.

\textit{Step 3: use the smaller groups, including their unequal masses.}
Let $I_1,\ldots,I_L$ be the distinct limiting-center groups. Their true
and candidate atoms have the same assignment because
$\rho(\theta_i,\widetilde\theta_i)\le\eta\delta_n\to0$.
Each group has $s_\ell<s$ true atoms. Apply
Lemma~\ref{lem:groupmomentrecovery} with $N_\ell=2s_\ell$ to the
signed differences in these groups. If $T_{\ell n}$ is the shifted
moment maximum through $R_\ell=4s_\ell-2$, then
$\varepsilon_n\ge c\sum_\ell T_{\ell n}$.

The true group separation $\delta_{\ell n}$ is at least $\delta_n$,
and the pair condition remains valid with $\delta_{\ell n}$.
Apply the induction hypothesis to its unnormalized positive measures.
For $j=0,1,2$,
\[
 \delta_n^{R_s-j}\le\delta_{\ell n}^{R_\ell-j},
\]
because $R_\ell\ge2$, $\delta_n\le\delta_{\ell n}\le1$, and
$R_s\ge R_\ell$. Thus the coordinate terms of $Z_n$ are bounded by
$C\sum_\ell T_{\ell n}$. Gluing the local couplings by \eqref{eq:costglue} gives the same
bound for the transport terms. The induction hypothesis includes
the local mass penalties, which are controlled by moment zero. Consequently
$Z_n\le C\sum_\ell T_{\ell n}\le C'\varepsilon_n$, the required
contradiction. This proves the lemma for every $s$.
\end{proof}

\begin{lemma}[Unstructured scalar moment inversion]
\label{lem:scalarunstructured}
Let $P,Q$ be probability measures with at most $k_0\ge2$ formal parameter
pairs in a compact box, put $R=4k_0-2$, and set
$\varepsilon=\max_{j\le R}|\int\poly_j\,d(P-Q)|$.
Then
\begin{equation}\label{eq:sharpglobalmoment}
 W_{R,\rho}(P,Q)^R\le C\varepsilon,
 \qquad W_1^{\rm par}(P,Q)\le C\varepsilon^{1/R},
 \qquad W_1(V_P,V_Q)\le C\varepsilon^{2/R}.
\end{equation}
If $P$ has exactly $k_0$ distinct atoms with weights at least $w_*$ and
$\Delta=1\wedge\min_{i\ne j}\rho(\theta_i,\theta_j)$, then also
\begin{align}\label{eq:sharpseparatedmoment}
 W_1^{\rm par}(P,Q)&\le C\varepsilon\Delta^{-(R-1)},&
 W_1(V_P,V_Q)&\le C\varepsilon\Delta^{-(R-2)},&
 E^{\rm phys}(P,Q)&\le C\varepsilon\Delta^{-R}.
\end{align}
If $\varepsilon\le c_0\Delta^R$, the candidate has exactly $k_0$ atoms
and a unique nearby matching, under which
$\Delta^RL_w+\Delta^{R-1}L_\mu+\Delta^{R-2}L_\Sigma\le C\varepsilon$.
\end{lemma}

\begin{proof}
The signed measure $P-Q$ has support size at most $2k_0$.
Lemma~\ref{lem:globalheatmoment}, \eqref{eq:cancelcostupper} and
\eqref{eq:costpowercompare} imply $W_{R,\rho}(P,Q)^R\le C_H\varepsilon$.
Lemma~\ref{lem:heatlosscomparison} now gives both remaining bounds
in \eqref{eq:sharpglobalmoment} on the fixed formal box.

Under the true separation and weight assumptions, take
$0<\eta<1/4$. If $\varepsilon\le c_0\Delta^R$ with
$2C_H\eta^{-R}c_0\le w_*/2$, Lemma~\ref{lem:transportpartition}
gives one atom of $Q$ in each ball $B_\rho(\theta_i,\eta\Delta)$,
of mass at least $w_*/2$. The budget excludes additional atoms.
Apply Lemma~\ref{lem:separatedmatchedmoments} under this matching.
Both measures have mass one, and merging or splitting atoms
with equal covariance preserves the covariance cost. This gives
the asserted coordinate and transport inequalities.

Otherwise $\varepsilon>c_0\Delta^R$, and for $j=1,2$ we have
$\varepsilon^{j/R}\le C\varepsilon\Delta^{-(R-j)}$.
Thus \eqref{eq:sharpglobalmoment} implies the separated transport
bounds. The compact box bounds the matched loss under every
padding by a constant, hence by $C\varepsilon\Delta^{-R}$.
In the small-error case the same estimate follows directly from
the three coordinate bounds since $\Delta\le1$.
\end{proof}

\subsection{Moment comparison under covariance sharing}\label{app:poweredtransport}

\begin{lemma}[Powered transport and higher moments under covariance sharing]
\label{lem:sharedpowered}
Consider shared-covariance mixtures $(G_1,\Sigma_1)$ and
$(G_2,\Sigma_2)$ satisfying Assumption~\ref{ass:parameters}, each
with at most $K$ atoms. For every fixed integer $S\ge2K$,
\[
 \begin{aligned}
 W_{2K}(G_1,G_2)^{2K}+\|\Sigma_1-\Sigma_2\|_F^K
 &\le C\mathfrak m_{2K}(p_{G_1,\Sigma_1},p_{G_2,\Sigma_2}),\\
 \mathfrak m_S(p_{G_1,\Sigma_1},p_{G_2,\Sigma_2})
 &\le C_S\mathfrak m_{2K}(p_{G_1,\Sigma_1},p_{G_2,\Sigma_2}).
 \end{aligned}
\]
If $\Sigma_1\preceq\Sigma_2$ and $G_1$ has at most $q\le K$ atoms, then
$W_{2q}(G_1,G_2)^{2q}+\|\Sigma_1-\Sigma_2\|_F^{q}\le C\mathfrak m_{2q}(p_{G_1,\Sigma_1},p_{G_2,\Sigma_2})$.
\end{lemma}
\begin{proof}
First work on the line. Multiplying both moment generating functions by
$e^{-vz^2/2}$ removes the smaller variance $v$. One law becomes a discrete
probability $D$ on at most $q$ nodes in $[-M,M]$ and the other becomes
$H=G*N(0,\tau)$, where $\tau$ is the variance difference. Take $q=K$
unless the narrower law has the smaller specified budget. The coefficients
of the triangular transformation are uniformly bounded, so
$b=\max_{j\le2q}|\int x^j\dd(D-H)|\le C\mathfrak m_{2q}(p_{G_1,\Sigma_1},p_{G_2,\Sigma_2})$.

Suppose $\tau>0$. Between consecutive nodes of $D$ the function
$F_D-F_H$ decreases strictly. It is negative on the left tail and
positive on the right. There are at most $q$ upward switches at jumps
and at most $q-1$ downward switches between jumps. Hence its number $s$
of sign switches is odd and at most $2q-1$, and their locations $z_h$
lie in $[-M,M]$. Choose the sign of
\[
 P(x)=\pm(1+x^2)^{(2q-1-s)/2}\prod_{h=1}^s(x-z_h)
\]
to agree almost everywhere with $F_D-F_H$. Its coefficients are bounded
and its leading coefficient has modulus one. Integration by parts with an
antiderivative of $P$ gives
$\int |P(x)|\,|F_D(x)-F_H(x)|\dd x\le Cb$. For the quantile coupling
$(U,V)$ of $D,H$, the crossing probability at any cut $x$ equals
$|F_D(x)-F_H(x)|$ (up to an immaterial endpoint convention). The integral
therefore equals $\E\int_{U\wedge V}^{U\vee V}|P(x)|\dd x$. On an interval
of length $h>0$, this inner integral is at least $c_q h^{2q}$.
Indeed, after rescaling to $[0,1]$, the leading coefficient has modulus
$h^{2q-1}$, and the leading-coefficient functional is continuous for the
$L^1[0,1]$ norm on polynomials of degree at most $2q-1$. It follows that
$W_{2q}(D,H)^{2q}\le Cb$.

Let $B$ be monic of degree $q$ and vanish at all nodes of $D$, repeating
nodes as needed. Its coefficients are bounded. Since $\int B^2\dd D=0$,
\[
 q!\,\tau^q\le\int B^2\dd H\le Cb .
\]
For the lower bound, condition on the mean $\mu$ in $H$ and put
$X=\mu+\sqrt\tau Z$ with $Z\sim N(0,1)$. The degree-$q$ monic Hermite
term of $B(X)$ has coefficient $\tau^{q/2}$ and squared norm $q!$ before
multiplication by that coefficient. Coupling $G$ to $H$ by adding this
Gaussian costs $\E|\sqrt\tau Z|^{2q}\le C_q\tau^q$. The triangle
inequality now bounds $W_{2q}(D,G)^{2q}$ by $Cb$. Equal variances follow
by increasing the designated wider variance by $h\downarrow0$ and taking
limits in the moments.

In dimension $p$, Lemma~\ref{lem:goodprojection} supplies one direction
preserving distances in the finite union of mean supports up to a fixed
factor. The multinomial formula bounds its projected moment errors by
$C\mathfrak m_{2q}(p_{G_1,\Sigma_1},p_{G_2,\Sigma_2})$. Lift the projected coupling by
Lemma~\ref{lem:projectiontransport}. For the covariance term use the
scalar variance comparison in an extremal eigendirection of
$\Sigma_1-\Sigma_2$. Under the stated Loewner ordering the same side is
narrower in every direction, so its budget $q$ suffices in both steps.

For the higher-moment assertion take $q=K$ and return to the scalar
deconvolution. For $2K<j\le S$, divide by $B^2$ to obtain
\[
 x^j=A_j(x)B(x)^2+U_j(x),\qquad \deg U_j<2K .
\]
The divisor is monic with bounded coefficients, so the quotient and
remainder have uniformly bounded coefficients for fixed $S$.
Integrating $U_j$ against $H-D$ costs at most $Cb$. The multiple of
$B^2$ vanishes on $D$. Under $H$, $|A_j(X)|\le C(1+|Z|^S)$ since
$\mu,\tau$ are bounded. On polynomials $P$ of degree at most $K$,
finite dimensionality gives
$\E[(1+|Z|^S)P(Z)^2]\le C_{K,S}\E P(Z)^2$.
Apply this to $P(Z)=B(\mu+\sqrt\tau Z)$ and average over $\mu$.
Thus $\int |A_j|B^2\dd H\le C\int B^2\dd H\le Cb$. Restoring $v$ is
another bounded triangular transformation. Apply the scalar comparison
in every unit direction and recover the mixed moments by polarization.
The constants are uniform in the direction, which proves the assertion.
\end{proof}

\section{Polynomial interpolation and Gaussian quadrature}\label{sec:interpolation}

\subsection{Interpolation for transport bounds}\label{app:interpolation}

The scalar shared-covariance proof tests location transport against
Lipschitz functions. On the finite union of the two supports, an
interpolating polynomial has the same values and hence the same
integral against the difference of the location measures. Its
coefficients determine the moment term and its derivatives enter
the heat correction. We use the classical interpolation formulas
of \citet[Sections~1, 5, 7, and 8]{deboor2005} to retain the
individual gap products needed in Appendix~\ref{app:sharedglobal}.

\begin{lemma}[Hermite interpolation and divided differences]\label{lem:Hermiteinterp}
Let $y_0,\ldots,y_n$ be real nodes, with repeated nodes interpreted as derivative conditions, and let $f\in C^n$ on an interval containing them. There is a unique polynomial $I_nf$ of degree at most $n$ matching these conditions. Its leading coefficient, denoted $[y_0,\ldots,y_n]f$, is symmetric in the nodes. If $y_0\ne y_n$, then
\begin{equation}\label{eq:DDrecursion}
 [y_0,\ldots,y_n]f
 =\frac{[y_1,\ldots,y_n]f-[y_0,\ldots,y_{n-1}]f}{y_n-y_0}.
\end{equation}
If all nodes equal $y$, the divided difference is $f^{(n)}(y)/n!$. For arbitrary nodes there is a point $\xi$ in their convex hull such that
\begin{equation}\label{eq:DDmeanvalue}
 [y_0,\ldots,y_n]f=f^{(n)}(\xi)/n!.
\end{equation}
The interpolation polynomial has Newton form
\begin{equation}\label{eq:Newtonform}
 I_nf(x)=\sum_{r=0}^n[y_0,\ldots,y_r]f\prod_{j=0}^{r-1}(x-y_j).
\end{equation}
\end{lemma}

\begin{proof}
A polynomial satisfying the homogeneous interpolation conditions
is divisible by $\prod_{j=0}^n(x-y_j)$, counting multiplicities.
The interpolation map between spaces of dimension $n+1$ is
therefore bijective. Uniqueness gives symmetry, and a single
repeated node gives the Taylor polynomial.

For $y_n\ne y_0$, let $P_0,P_n$ be the interpolants obtained by
omitting $y_0,y_n$, respectively. Then
\[
 I_nf(x)=\frac{(x-y_0)P_0(x)-(x-y_n)P_n(x)}{y_n-y_0}.
\]
Indeed, each omitted condition is restored by the corresponding
linear factor in the interpolation error. Comparing the coefficients
of $x^n$ gives \eqref{eq:DDrecursion}. Repeated Rolle's theorem
applied to $f-I_nf$ with its $n+1$ zeros counted with multiplicity
gives \eqref{eq:DDmeanvalue}. Finally, for $1\le r\le n$, the
difference $I_rf-I_{r-1}f$ vanishes at the first $r$ nodes,
counting multiplicities, and its coefficient of $x^r$ is
$[y_0,\ldots,y_r]f$. Summing these differences gives
\eqref{eq:Newtonform} for arbitrary nodes.
\end{proof}

\begin{lemma}[Smoothed Lipschitz Hermite interpolation]\label{lem:smoothinterp}
Let $x_1,\ldots,x_m\in[-M,M]$ be distinct, with no lower separation bound. Put $Q(x)=\prod_{j=1}^m(x-x_j)$. For every 1-Lipschitz $\psi$ with $\psi(0)=0$ and every $h\in(0,1]$, there is a smooth function $\psi_h$ and a polynomial $P_h$ of degree at most $2m-1$ such that
\begin{align}
 \|\psi_h-\psi\|_\infty&\le C h,\label{eq:mollifiererror}\\
 \|P_h\|_{\rm coef}&\le C h^{-(2m-2)},\label{eq:smoothinterpcoef}\\
 |\psi_h(x)-P_h(x)|&\le C h^{1-2m}Q(x)^2\quad(x\in\R),\label{eq:smoothinterprem}
\end{align}
and $P_h(x_j)=\psi_h(x_j)$, $P_h'(x_j)=\psi_h'(x_j)$. The constant depends only on $m,M$ and a fixed smoothing kernel.
\end{lemma}

\begin{proof}
Let $\kappa_h(y)=h^{-1}\kappa(y/h)$ for a smooth probability
kernel supported on $[-1,1]$ at unit scale. Put
$\psi_h=\psi*\kappa_h$. The Lipschitz bound gives
$\|\psi_h-\psi\|_\infty\le\int|y|\kappa_h(y)\dd y\le h$.
For $r\ge1$, subtract $\psi(x)$ inside the convolution with
$\kappa_h^{(r)}$, whose integral is zero. Thus
\begin{equation}\label{eq:mollifierderivative}
 \|\psi_h^{(r)}\|_\infty
 \le\int|y||\kappa_h^{(r)}(y)|\dd y
 =h^{1-r}\int|u||\kappa^{(r)}(u)|\dd u=:C_rh^{1-r}.
\end{equation}
Let $P_h$ interpolate $\psi_h$ on the doubled list of nodes.
By Lemma~\ref{lem:Hermiteinterp}, its Newton coefficients of
order $r\ge1$ are bounded by $C_rh^{1-r}/r!$, while the
constant coefficient in the Newton expansion is at most $M+1$
in absolute value. Each Newton product of degree $r$ has
coefficient norm at most $(1+M)^r$, proving \eqref{eq:smoothinterpcoef}.
Appending $x$ to the list expresses the error as $Q(x)^2$
times a divided difference of order $2m$. Use
\eqref{eq:DDmeanvalue} and \eqref{eq:mollifierderivative} again
to get \eqref{eq:smoothinterprem}.
\end{proof}

\begin{lemma}[Interpolation at paired nodes]\label{lem:pairedinterp}
Let $k_0\ge2$, $0<\delta\le1$, and $0<\eta\le1/8$. Suppose $x_j,z_j\in[-M,M]$ satisfy
\[
 |x_i-x_j|\ge\delta\quad(i\ne j),\qquad |z_j-x_j|\le\eta\delta.
\]
For a smooth 1-Lipschitz $\psi$ with $\psi(0)=0$, let $P$ interpolate at $x_j,z_j$, using the first derivative when the two nodes of a pair coincide. Then
\begin{align}
 \|P\|_{\rm coef}&\le C\delta^{-(2k_0-2)},\label{eq:Pcoef}\\
 |P''(y)|&\le C\Gamma_j^2\delta^{-(2k_0-1)}
       (1+|y-x_j|/\delta)^{2k_0},\quad
 \Gamma_j=\prod_{\ell\ne j}|x_j-x_\ell|.\label{eq:Psecond}
\end{align}
If $0\le s\le\eta^2\delta^2$, then
\begin{equation}\label{eq:heatPsecond}
 \E|P''(z_j+\sqrt sZ)|\le C\Gamma_j^2\delta^{-(2k_0-1)}.
\end{equation}
All constants depend only on $k_0,M$ and the fixed upper bound on $\eta$.
\end{lemma}

\begin{proof}
\textit{Step 1: bound the divided differences and coefficients.} Every first divided difference is at most one in absolute value by the Lipschitz condition; at a repeated node it is $\psi'$ and has the same bound. In any sublist of at least three nodes there are nodes from at least two distinct pairs, since each pair contributes at most two entries counting multiplicity. Such a sublist has diameter at least $(1-2\eta)\delta\ge3\delta/4$. By symmetry, the sublist may be sorted before
\eqref{eq:DDrecursion} is applied. Induction on $r\ge1$ gives
\begin{equation}\label{eq:DDpaired}
 |[y_0,\ldots,y_r]\psi|\le (8/3)^{r-1}\delta^{-(r-1)}.
\end{equation}
For the induction step, the numerator of \eqref{eq:DDrecursion} is bounded by twice the order-$(r-1)$ bound, and the denominator is at least $3\delta/4$. The recursion never divides by a within-pair distance at order $r\ge2$, which is the reason the estimate remains uniform when paired nodes coalesce.

The zeroth interpolation value is at most $M$, and each Newton product has coefficient norm at most $(1+M)^r$. Thus
\[
 \|P\|_{\rm coef}\le M+\sum_{r=1}^{2k_0-1}(8/3)^{r-1}\delta^{-(r-1)}(1+M)^r
 \le C\delta^{-(2k_0-2)},
\]
which proves \eqref{eq:Pcoef}.

\textit{Step 2: retain the products of the gaps at one pair.} Fix $j$, and order the Newton nodes so that $x_j,z_j$ are first. Formula~\eqref{eq:DDpaired} still holds because divided differences are symmetric. A term of degree $r\ge2$ has two factors from pair $j$ and $r-2$ factors from other pairs. Its second derivative is a sum over $r(r-1)$ ordered choices of two distinct differentiated factors; a factor's second derivative is zero. Let $q\in\{0,1,2\}$ be the number of chosen factors from pair $j$. The remaining $2-q$ factors from that pair have product bounded by
\[
 \delta^{2-q}(1+|y-x_j|/\delta)^{2-q},
\]
since $|y-z_j|\le|y-x_j|+\eta\delta$. The number of remaining factors from other pairs is $r-4+q$; if it is negative, the corresponding choice does not occur.

For a remaining factor from pair $\ell\ne j$, either node $u\in\{x_\ell,z_\ell\}$ satisfies
\[
 |y-u|\le|y-x_j|+|x_j-x_\ell|+\eta\delta
 \le(1+\eta)|x_j-x_\ell|(1+|y-x_j|/\delta).
\]
The complete product $\Gamma_j^2$ contains two copies of each other-pair gap. Every omitted copy is at least $\delta$. Therefore the product of the $r-4+q$ remaining other-pair gaps is at most
\[
 \Gamma_j^2\delta^{-\{2k_0-2-(r-4+q)\}}.
\]
Multiplication by the Newton coefficient bound
$C_r\delta^{-(r-1)}$ gives the total power
\[
 (2-q)-\{2k_0-2-(r-4+q)\}-(r-1)=1-2k_0.
\]
The growth factor has degree $(2-q)+(r-4+q)=r-2\le2k_0-3$, so it is bounded by the larger power $2k_0$ used in \eqref{eq:Psecond}. Summing the finitely many differentiation terms and $r=2,\ldots,2k_0-1$ proves that inequality. The constant and linear Newton terms contribute zero.

\textit{Step 3: average along the short heat flow.} If $s\le\eta^2\delta^2$, then
\[
 \frac{|z_j+\sqrt sZ-x_j|}{\delta}\le\eta+\eta|Z|.
\]
The expectation of $(1+\eta+\eta|Z|)^{2k_0}$ is bounded by a constant depending only on $k_0$ and the prescribed upper bound on $\eta$. Taking expectations in \eqref{eq:Psecond} therefore gives
\eqref{eq:heatPsecond}, as required.
\end{proof}

\subsection{Gaussian quadrature}\label{app:quadrature}

\begin{lemma}[Quadrature for a Gaussian-smoothed atomic law]
Let $H$ be a probability measure with finite support on $\R$, and
let $\nu=H*N(0,1)$.\label{lem:smoothedquadrature}
For every integer $b\ge1$, there are distinct
real nodes $x_1,\ldots,x_b$ and positive weights $q_i$ summing to
one such that
\begin{equation}\label{eq:smoothedquadrature}
 \sum_{i=1}^b q_i P(x_i)=\int P\,d\nu\qquad(\deg P\le2b-1).
\end{equation}
If $Q_b$ is the monic degree-$b$ orthogonal polynomial for $\nu$,
then
\begin{equation}\label{eq:smoothedquadraturedefect}
 \sum_iq_i x_i^{2b}-\int x^{2b}\,d\nu
       =-\int Q_b^2\,d\nu<0.
\end{equation}
\end{lemma}

\begin{proof}
We use the classical Gaussian quadrature argument
\citep{gautschi2004}. The positive density and finite
moments of $\nu$ give a positive definite polynomial inner product,
hence a unique monic orthogonal polynomial $Q_b$. If it changed
sign at fewer than $b$ points, multiplication by the product of
the linear factors at those points would give a nonzero integral
of constant sign, contradicting orthogonality. Thus the roots
$x_i$ are real and simple.

Let $\ell_i$ be the Lagrange polynomials at the roots and put
$q_i=\int\ell_i\,d\nu$. Dividing $P$ by $Q_b$ when $\deg P\le2b-1$
gives a quotient of degree at most $b-1$, whose product with $Q_b$
integrates to zero. Interpolating the remainder proves
\eqref{eq:smoothedquadrature}. Testing $1$ and $\ell_i^2$ gives
$\sum_iq_i=1$ and $q_i=\int\ell_i^2\,d\nu>0$.
Exactness for $x^{2b}-Q_b(x)^2$ gives \eqref{eq:smoothedquadraturedefect}.
\end{proof}

For the sharpness construction, we use Gauss--Hermite quadrature
as in \citet{wu2020}. \citet[Lemma~B.14]{zhangzhang2026} compute
the scalar chi-square coefficient along the same path.
We include the construction to specify the positive weights and
admissibility conditions, and derive its Hellinger coefficient below
in every direction of the full-covariance model.

\begin{lemma}[Hermite quadrature]\label{lem:quadrature}
Let $N\sim N(0,1)$ and let $H_m$ be the monic probabilists'
Hermite polynomial of degree $m\ge1$. Its roots
$z_1<\cdots<z_m$ are real and distinct. There are positive
weights $q_j$ summing to one such that
\begin{equation}\label{eq:quadratureexact}
 \sum_jq_jP(z_j)=\E P(N),\qquad\deg P\le2m-1.
\end{equation}
The nodes and weights are symmetric about zero. At the next moment,
\begin{equation}\label{eq:quadraturedefect}
 \sum_jq_jz_j^{2m}-\E N^{2m}=-m!.
\end{equation}
\end{lemma}

\begin{proof}
Apply Lemma~\ref{lem:smoothedquadrature} with $H=\delta_0$ and
$b=m$. By Lemma~\ref{lem:Hermitenorm}, the monic orthogonal
polynomial is $H_m$ and its squared norm is $m!$. Thus
\eqref{eq:smoothedquadrature} and \eqref{eq:smoothedquadraturedefect}
give \eqref{eq:quadratureexact} and \eqref{eq:quadraturedefect}.
Since $H_m(-x)=(-1)^mH_m(x)$, reflection preserves the nodes.
It also preserves the weights, which are uniquely determined by
testing the Lagrange polynomials at these nodes.
\end{proof}

\subsection{Sharpness by splitting a Gaussian}\label{proof:sharedquadrature}

We use a single construction for the uniform H\"older exponents
in Theorem~\ref{thm:sharedglobal} and the two powers in
Remark~\ref{rem:overfit}. Fix $m\ge2$. We displace the means
by $\rho$ times the quadrature nodes and decrease the variance
in the direction of the split by $\rho^2$. With the quadrature
weights, all terms through degree $2m-1$ in the expansion of
the density difference vanish.

\textit{Step 1: construct the family and compute its heat moments.}
First fix an interior scalar pair $(\mu_0,v_0)$ and use the nodes
and weights of Lemma~\ref{lem:quadrature}. For $\rho>0$ define
\[
 p_\rho(x)=\sum_{i=1}^m q_i\ph(x;\mu_0+\rho z_i,v_0-\rho^2),
 \qquad p_0(x)=\ph(x;\mu_0,v_0).
\]
Choose $\rho\max_i|z_i|<M-|\mu_0|$ and
$\rho^2<v_0-\underline v$. All fitted means then belong to the
mean interval, and their shared variance lies in
$(\underline v,\overline v)$. The reference pair is admissible
by its choice. No fitted weight restriction is needed for
Remark~\ref{rem:overfit}.
If an application imposes an additional lower bound on fitted weights,
this construction is admissible whenever that bound is at most
$\min_iq_i$.

In the normalized variables $a_i=z_i,b_i=-1$, the moment generating series is
\[
 \sum_iq_i e^{z_it-t^2/2}
 =e^{-t^2/2}\sum_iq_i e^{z_it}.
\]
Equation \eqref{eq:quadratureexact} says that the Taylor coefficients of $\sum_iq_ie^{z_it}$ and $e^{t^2/2}$ agree through degree $2m-1$. Equation \eqref{eq:quadraturedefect} says their coefficient difference at degree $2m$ is $-m!/(2m)!$. Multiplication by $e^{-t^2/2}$ preserves the first nonzero coefficient, since its constant coefficient is one. Thus the heat moments satisfy
\[
 M_r=0\quad(1\le r<2m),\qquad M_{2m}=-m!.
\]
Symmetry of nodes and weights makes the generating series even, so
$M_{2m+1}=0$ as well.

\textit{Step 2: derive the density orders and the necessary loss powers.}
The norm-valued expansion through degree $2m+1$ gives
\begin{equation}\label{eq:quadraturedensity}
 p_\rho-p_0
 =-\frac{m!}{(2m)!}\rho^{2m}D_\mu^{2m}\ph_0
          +O_{L^2}(\rho^{2m+2}).
\end{equation}
The remainder has the same order in
$L^2(g_*^{-1}dx)$, where $g_* =\ph(\cdot;\mu_0,3v_0/4)$.
Dividing \eqref{eq:quadraturedensity} by $\rho^{2m}$ gives
convergence in $L^2$ to the nonzero function
$-m!D_\mu^{2m}\ph_0/(2m)!$. In particular,
\[
 \frac{\|p_\rho-p_0\|_2}{\rho^{2m}}
 \longrightarrow\frac{m!}{(2m)!}\|D_\mu^{2m}\ph_0\|_2>0.
\]
For Hellinger distance, Lemma~\ref{lem:lowerenvelope} gives
$p_0\ge c g_*$. Therefore convergence in $L^2(g_*^{-1}dx)$
implies convergence in $L^2(p_0^{-1}dx)$. Apply
Lemma~\ref{lem:weightedhellingerexpansion} with $a_\rho=\rho^{2m}$.
The derivative formula and Hermite norm give
\[
 \int\frac{(D_\mu^{2m}\ph_0)^2}{p_0}\,dx
 =v_0^{-2m}\E H_{2m}(N)^2=v_0^{-2m}(2m)!.
\]
Consequently,
\begin{equation}\label{eq:quadraturehellingerconstant}
 \frac{h(p_\rho,p_0)}{\rho^{2m}}
 \longrightarrow\frac{m!}{\sqrt{8(2m)!}\,v_0^m}>0.
\end{equation}
This proves $d(p_\rho,p_0)\asymp\rho^{2m}$ for both choices
of $d$ and identifies the leading Hellinger coefficient. The
weighted remainder is essential here: an unweighted $L^2$
expansion alone would not justify this limit.

The location mixing measure at the reference is a point mass. There is only one possible coupling to a point mass, so
\[
 W_1\left(\sum_iq_i\delta_{\mu_0+\rho z_i},\delta_{\mu_0}\right)
 =\rho\sum_iq_i|z_i|.
\]
For $m\ge2$, the nodes are distinct, so at least one is nonzero; positivity of the weights makes the last sum strictly positive. The variance marginal is the point mass at $v_0-\rho^2$, at distance exactly $\rho^2$ from the reference variance. Also
\[
 \sum_iq_i(|\rho z_i|^{2m}+|{-\rho^2}|^m)
 =\rho^{2m}\left(1+\sum_iq_i|z_i|^{2m}\right).
\]
A proposed lower loss with a location exponent $r<2m$ would contain a positive multiple of $\rho^r$, and one with variance exponent $s<m$ would contain $\rho^{2s}$. Neither can be bounded above by $C\rho^{2m}$ as $\rho\downarrow0$. Both powers in the splitting inequality are therefore necessary.

For the shared-variance H\"older statement, take $m=k_0$ and compare the $k_0$-atom mixture just constructed with the one-atom reference. Both have at most $k_0$ atoms. If a uniform location H\"older exponent $\alpha>1/(2k_0)$ held, it would imply $c\rho\le C\rho^{2k_0\alpha}$, a contradiction. A variance exponent $\beta>1/k_0$ similarly gives $\rho^2\le C\rho^{2k_0\beta}$, also impossible. For Theorem~\ref{thm:sharedglobal}, take the $k_0$-atom
measure as the truth and the one-atom reference as the fit.
If $w_*\le\min_i q_i$, this pair satisfies the hypotheses
and proves sharpness of the H\"older terms in \eqref{eq:sharedW}
and \eqref{eq:sharedv}.
The separation powers follow from the curve in the proof of
Theorem~\ref{thm:sharedmulti}(iii).

\textit{Step 3: derive the full-covariance construction in any direction.}
Fix an interior pair $(m_0,\Sigma_0)\in\Theta_p$ and any unit
vector $u$. Define
\[
 f_\rho=\sum_{i=1}^m q_i
   \ph_p(\cdot;m_0+\rho z_i u,\Sigma_0-\rho^2uu^{\mathsf T}),
 \qquad f_0=\ph_p(\cdot;m_0,\Sigma_0).
\]
Choose $a_0>0$ such that
$\|m_0\|_2\le M-a_0$ and
$(\underline v+a_0)I_p\preceq\Sigma_0
\preceq(\overline v-a_0)I_p$. For
$\rho\max_i|z_i|<a_0$ and $\rho^2<a_0$, the triangle
inequality keeps every mean in the mean ball. Since
$0\preceq uu^{\mathsf T}\preceq I_p$, the fitted covariance
satisfies
\[
 \underline v I_p\prec\Sigma_0-\rho^2uu^{\mathsf T}
       \preceq\Sigma_0\preceq(\overline v-a_0)I_p.
\]
All fitted pairs are therefore admissible, all covariances are
shared, and the distinct nodes give distinct pairs. The vector $u$
need not be an eigenvector of $\Sigma_0$.

Set $D_u=u^{\mathsf T}\nabla_m$. In the multivariate heat
series, the scalar variable of Step 1 is replaced by
$u^{\mathsf T}z$. Thus the first nonzero term is
$-m!(u^{\mathsf T}z)^{2m}/(2m)!$, and every odd term
vanishes. Lemma~\ref{lem:mdanalytic} gives
\[
 f_\rho-f_0
 =-\frac{m!}{(2m)!}\rho^{2m}D_u^{2m}f_0
                         +O(\rho^{2m+2})
\]
in $L^2$ and in $L^2(r^{-1}dx)$, where
$r=\ph_p(\cdot;m_0,3\Sigma_0/4)$. The inequality
$f_0\ge c r$ transfers the weighted convergence to denominator
$f_0$. Put $\zeta=u^{\mathsf T}\Sigma_0^{-1}u>0$.
The directional derivative identity established in the proof of
Example~\ref{ex:heatcancel} gives
\[
 \int\frac{(D_u^{2m}f_0)^2}{f_0}\,dx
       =\zeta^{2m}(2m)!.
\]
Lemma~\ref{lem:weightedhellingerexpansion} consequently yields
\begin{equation}\label{eq:quadraturemultivariateconstant}
 \lim_{\rho\downarrow0}\frac{h(f_\rho,f_0)}{\rho^{2m}}
       =\frac{m!\,\zeta^m}{\sqrt{8(2m)!}}>0.
\end{equation}
The same nonzero derivative gives
$\|f_\rho-f_0\|_2\asymp\rho^{2m}$ by the unweighted
norm expansion. Both density orders are therefore valid in any
chosen direction at every interior covariance matrix.

Finally, the mean offsets have norm $\rho|z_i|$, and
$\|\rho^2uu^{\mathsf T}\|_F=\rho^2$. The unique couplings
to the true mean and covariance point masses give exactly the loss
expressions in Step 2. Their positivity and the resulting
contradictions for smaller loss powers are unchanged. This proves
sharpness at every interior full-covariance pair, without imposing
a diagonal structure or a principal-axis direction.

\subsection{Completing a fitted component budget}\label{app:completingbudget}

\begin{lemma}[Completing a fitted component budget]
\label{lem:budgetcompletion}
Let a family of fitted mixtures have $s\le k$ distinct
positive-mass atoms in $\Theta_p$, where the mean-ball radius
$M$ is positive. By splitting any one atom into sufficiently
close means with the same covariance, one can obtain exactly
$k$ distinct positive-mass fitted atoms while changing
Hellinger distance, $L^2$ distance, every fixed finite moment vector,
and ordinary mean or joint transport by at most $C\xi$, where
$\xi>0$ can be chosen arbitrarily small. The covariance marginal
is unchanged. The original mean may lie on the boundary of the
mean ball; no covariance-interiority condition is needed. The
construction preserves a shared covariance. It can be performed
separately within prescribed groups whenever each atom selected for
splitting lies strictly inside its assigned neighborhood. If the
original positive weights are fixed, the new weights may also be
chosen fixed and positive.
\end{lemma}

\begin{proof}
If $s<k$, split an atom $(\mu,\Sigma)$ of mass $w$ into
$q=k-s+1$ atoms of equal mass $w/q$ with means
$\mu+\xi b_j e$, where $0<b_1<\cdots<b_q<1$. Keep $\Sigma$
fixed. At an interior mean take any unit vector $e$, and at a
boundary mean take $e=-\mu/M$. For sufficiently small $\xi$
all means are admissible and the new pairs avoid the finitely
many retained atoms. A positive margin to an assigned neighborhood
boundary allows the same construction within that group.

The splitting coupling moves mass $w$ by at most $\xi$ and
preserves the covariance marginal. Hence the changes in mean,
joint and heat transport of any fixed order are at most $\xi$.
Bounded derivatives of the moment polynomials and of the Gaussian
density in $L^2$ give changes at most $Cw\xi$. For Hellinger
distance use $q$ identical copies of the original component
and joint convexity of squared Hellinger distance. A Gaussian
mean shift $v$ at covariance $\Sigma$ has squared Hellinger
distance $1-\exp(-v^{\mathsf T}\Sigma^{-1}v/8)
\le\|v\|_2^2/(8\underline v)$. Thus the mixture distance is
at most $C\sqrt w\,\xi$.

For a discrepancy of order $O(t^R)$ and finitely many positive
transport lower bounds of orders $\ell_j(t)$, take
$\xi(t)=t\min\{t^R,\min_j\ell_j(t),h(t)\}$, omitting the middle
term if unnecessary. Here $h(t)>0$ respects the support gaps,
mean constraints and neighborhood margins at $t$. The triangle
and reverse triangle inequalities preserve all stated orders.
Repeat within each group as needed. The split weights are fixed
when the original weights are fixed.
\end{proof}

\section{Projection and multivariate moment inequalities}\label{sec:geometrytools}

To transfer a scalar inverse to full covariance matrices, we must
preserve both geometry and moments. We choose a projection that
separates every relevant mean and covariance difference, lift its
couplings to the original supports, and bound its scalar moments
by the multivariate moment vector. Although the direction depends
on the compared measures, the constants depend only on dimension,
support size, and the fixed parameter bounds. This is why the
scalar separation powers survive the projection.

The covariance comparison applies to indefinite differences as well
as definite ones. Density distance is handled in the original
dimension through Lemma~\ref{lem:rawLtwo}; no contraction of
$L^2$ distance under projection is required. Matrix heat identities
then give the bounds for normalized clusters.

\subsection{Projection and transport}

A fixed projection can merge distinct components. For two finite
supports, however, one can choose a direction that preserves all their
mean and covariance differences up to a common positive factor.
The direction may depend on the measures, but the factor depends only
on dimension and the number of differences.

\begin{lemma}[Simultaneous projection separation]\label{lem:goodprojection}
For fixed $p$ and $J$ there is $c_{p,J}>0$ with the following property. Given at most $J$ nonzero vectors $v_j\in\R^p$ and at most $J$ nonzero symmetric matrices $A_j$, there is a unit vector $u$ such that, for every listed item,
\[
 |u^\mathsf Tv_j|\ge c_{p,J}\|v_j\|_2,
 \qquad |u^\mathsf TA_ju|\ge c_{p,J}\|A_j\|_F.
\]
Consequently, for any set of at most $2k$ parameter pairs, one direction makes the map
$\pi_u(\mu,\Sigma)=(u^\mathsf T\mu,u^\mathsf T\Sigma u)$
injective on that set and bounded below by a fixed positive multiple of both its ordinary and heat-metric pair distances. The analogous assertion holds for a set of at most $2k$ mean vectors under $\mu\mapsto u^\mathsf T\mu$.
\end{lemma}

\begin{proof}
Normalize each vector and matrix to unit norm. For a fixed
nonempty list, the product of the forms $u^{\mathsf T}v_j$
and $u^{\mathsf T}A_j u$ is a nonzero homogeneous polynomial.
Indeed, each factor is nonzero as a polynomial by symmetry of
the matrices. Thus some unit vector makes every factor nonzero.
The maximum over the unit sphere of the minimum absolute value
of the factors is positive. It depends continuously on the list,
since the forms are jointly continuous on compact sets. Its
minimum over the product of the unit spheres for the normalized
inputs is therefore positive. Take the smallest such constant
over the finitely many list sizes, reducing it to at most one.
An empty list imposes no restriction.

Apply the bounds to all nonzero pairwise mean and covariance
differences. The projected absolute differences are also bounded
above by the original norms. Adding gives the ordinary metric
comparison, and taking the square root of the covariance term
before adding gives the heat comparison since
$\sqrt{c_{p,J}}\ge c_{p,J}$. Both bounds survive capping at one.
Using only vector differences gives the mean assertion.
\end{proof}

\begin{lemma}[Transport lifting and Hellinger contraction]\label{lem:projectiontransport}
Let $P,Q$ be finitely supported probability measures and let $T$
be injective on the union of their supports. Suppose that, on this
union, the original and projected metrics satisfy
$d_0(x,y)\le C d_1(Tx,Ty)$ with $C\ge1$. For every
$1\le q<\infty$,
\[
 W_{q,d_0}(P,Q)\le C W_{q,d_1}(T_\#P,T_\#Q),
 \qquad
 W_{q,d}(P,Q)^q:=\min_{\pi\in\Pi(P,Q)}\int d(x,y)^q\,d\pi.
\]
The same coupling comparison holds for the unequal-mass costs
\eqref{eq:unbalancedcost}, with factor $C^q$ when the cost is
$d_i^q$ and the same admissible penalty $K$ is used on both sides.
For equal support sizes, each matched distance sum obeys its
entrywise comparison under the same permutation; weight differences
are unchanged. For a Euclidean projection of densities,
$h(p_u,q_u)\le h(p,q)$.
\end{lemma}

\begin{proof}
Injectivity identifies the original and projected coupling
matrices, including their marginal inequalities when the masses
differ. Each entry of the original cost matrix is at most $C^q$
times its projected counterpart. The penalty for unmatched mass
is unchanged, so minimizing proves both comparisons. For a
signed measure, injectivity also gives
$(T_\#\nu)^\pm=T_\#(\nu^\pm)$. The entrywise comparison applies
to any one permutation, including a minimizer of the projected
matched loss, and preserves its weight differences.

For the Hellinger bound, complete the projection coordinate
$t=u^{\mathsf T}x$ to orthonormal coordinates $(t,y)$. By
Cauchy--Schwarz on each fiber,
\[
 \int\sqrt{p(t,y)q(t,y)}\,dy\le\sqrt{p_u(t)q_u(t)}.
\]
Integration in $t$ proves the claim since $h^2(p,q)=1-\int\sqrt{pq}$.
For $p=1$, the projection is a change of sign or the identity,
so equality holds.
\end{proof}

The moment comparison does not require separation or positive
definiteness of a formal covariance increment. For a unit vector
$u$, the generating identity \eqref{eq:mdheatpoly} gives
\begin{equation}\label{eq:projectionheatidentity}
 \poly_j(u^{\mathsf T}a,u^{\mathsf T}Bu)
  =\sum_{|\alpha|=j}\frac{j!}{\alpha!}u^\alpha\poly_\alpha(a,B).
\end{equation}
Indeed, substitute $z=tu$ into the multivariate generating series
and compare the coefficient of $t^j$. The sum of the absolute
coefficients is
$\sum_{|\alpha|=j}(j!/\alpha!)|u^\alpha|
=(\sum_{r=1}^p|u_r|)^j\le p^{j/2}$, by the multinomial
theorem and Cauchy--Schwarz. Hence, for a finite signed measure
$\nu$ on a compact formal parameter box and an integer $R\ge0$,
\begin{equation}\label{eq:projectionmomentbound}
 \max_{0\le j\le R}\left|\int\poly_j\,d(\pi_{u\#}\nu)\right|
 \le p^{R/2}\max_{|\alpha|\le R}
                         \left|\int\poly_\alpha\,d\nu\right|.
\end{equation}
The identical coefficient calculation with $(u^{\mathsf T}x)^j$
gives the same bound for observation moments. In particular, for
two physical Gaussian mixtures, Lemma~\ref{lem:rawLtwo} bounds
the multivariate raw-moment maximum by either density distance
before any projection is taken. This proves the $L^2$ transfer
directly from the full-dimensional norm. The projection direction
may depend on both measures because the coefficient bound is
uniform over all unit $u$.

The distinction between the two density distances can be seen
directly when $p\ge2$. Let $f,g$ be distinct scalar Gaussian
densities and let $r$ be the standard Gaussian density on
$\R^{p-1}$. Fubini's theorem gives
\[
 \|(f-g)\otimes r\|_{L^2(\R^p)}
   =\|f-g\|_{L^2(\R)}\|r\|_{L^2(\R^{p-1})},
 \qquad \|r\|_2=(4\pi)^{-(p-1)/4}<1.
\]
Projection onto the first coordinate removes the factor $\|r\|_2$
and therefore increases this $L^2$ distance. The preceding moment
argument supplies the needed uniform comparison without asserting
an $L^2$ contraction under projection.

\subsection{Moment inversion on a multivariate parameter box}

After heat rescaling, covariance coordinates are formal symmetric
increments and may be indefinite. The following moment inverse is
therefore proved on a compact box of such increments, before imposing
any density interpretation. This is the form required to normalize
the groups in Theorem~\ref{thm:sharpmulti}.

\begin{lemma}[Multivariate unstructured moment inversion]
\label{lem:multivariateunstructured}
Let $F,\widetilde F$ have at most $k_0\ge2$ atoms in a fixed compact box
of pairs $(a,B)\in\R^p\times\mathbb S_p$, with probability weights.
The matrices $B$ need not be positive definite. Put $R=4k_0-2$ and
\[
 \varepsilon_p=\max_{|\alpha|\le R}
       \left|\int\poly_\alpha(a,B)\,d(F-\widetilde F)(a,B)\right|.
\]
Then every assertion of Lemma~\ref{lem:scalarunstructured} holds in
dimension $p$, with Euclidean mean loss, Frobenius covariance loss,
heat metric \eqref{eq:rho}, and $\varepsilon_p$ in place of $\varepsilon$.
Constants may depend on $p$ and the compact box, but not on separation.
\end{lemma}

\begin{proof}
\textit{Step 1: preserve the finite parameter geometry under projection.}
Apply Lemma~\ref{lem:goodprojection} to every nonzero mean difference
and covariance difference in the union of the supports. The number of
these differences is bounded by a constant depending only on $k_0$.
The resulting projection is injective on that union, and for a uniform
$c_*>0$ it satisfies
\[
 c_*\rho(\theta,\theta')\le
       \rho(\pi_u\theta,\pi_u\theta')\le\rho(\theta,\theta').
\]
The analogous inequalities hold for ordinary joint cost, mean cost,
and covariance cost separately. In particular the capped true
separation of the projected measure is at least $c_*\Delta$.

Every projected pair lies in one fixed scalar box: the unit-vector
bounds give $|u^{\mathsf T}a|\le\|a\|_2$ and
$|u^{\mathsf T}Bu|\le\|B\|_F$. Thus the scalar inverse
has a constant independent of the selected direction. By
\eqref{eq:projectionmomentbound}, its moment discrepancy
$\varepsilon_u$ satisfies
\[
 \varepsilon_u\le p^{R/2}\varepsilon_p.
\]
Both this bound and the geometric factor $c_*$ depend only on
the fixed dimension, budget, and parameter box.

\textit{Step 2: lift transport bounds.}
Apply Lemma~\ref{lem:scalarunstructured} to the two projected measures.
Lemma~\ref{lem:projectiontransport}, with $q=R$ and
$C=c_*^{-1}$, gives
\[
 W_{R,\rho}(F,\widetilde F)^R
 \le c_*^{-R}W_{R,\rho}(\pi_{u\#}F,\pi_{u\#}\widetilde F)^R
 \le c_*^{-R}C_0p^{R/2}\varepsilon_p.
\]
The same lemma with $q=1$ lifts ordinary joint transport.
For the covariance bound, apply the lifting lemma directly to
the covariance marginals. Let $V,\widetilde V$ denote these
probability measures and set
$T_u(B)=u^{\mathsf T}Bu$. Step 1 makes $T_u$ injective on
the union of their distinct supports and gives
$\|B-B'\|_F\le c_*^{-1}|T_u(B)-T_u(B')|$ there. Hence
\[
 W_1(V,\widetilde V)
 \le c_*^{-1}W_1(T_{u\#}V,T_{u\#}\widetilde V).
\]
The two pushforwards are precisely the variance marginals of the
projected parameter measures. The scalar covariance bound therefore
applies to their distance. This preserves the possibly stronger
covariance exponent without assuming that one coupling minimizes
both marginal costs.

Write $\Delta_u$ for the capped projected true gap when the
true support and weight conditions are imposed. For either
separation power $a=R-1$ or $a=R-2$, substitution gives
\[
 \varepsilon_u\Delta_u^{-a}
       \le p^{R/2}c_*^{-a}\varepsilon_p\Delta^{-a}.
\]
Consequently all transport assertions, both separated and
separation-free, have the claimed powers and uniform constants.

\textit{Step 3: recover one common matching and its coordinate losses.}
Assume now that $F$ has exactly $k_0$ atoms with weights
$w_i\ge w_*>0$, as required for the matched assertions. Fix
$0<\eta<1/4$, choose $0<\eta'<c_*\eta$, and put
$A_i=B_\rho(\theta_i,\eta'\Delta)$. Let $C_H$ be the heat-cost constant from Step 2. The metric
version of Lemma~\ref{lem:transportpartition}, with truth $F$,
candidate $\widetilde F$, radius factor $\eta'$, and power $R$,
gives
\[
 \widetilde F(A_0)+\sum_i|\widetilde F(A_i)-w_i|
       \le 2C_H(\eta')^{-R}\varepsilon_p\Delta^{-R}.
\]
Here $A_0$ is the complement of the displayed balls. Choose
$c_0>0$ with $2C_H(\eta')^{-R}c_0\le w_*/2$.
If $\varepsilon_p\le c_0\Delta^R$, the conclusion of that lemma in the
exact-specified setting supplies one atom per ball, no outside
atom, and weights at least $w_*/2$. This identifies the common
matching in the original parameter space before it is projected.

Projection is nonexpansive for the heat distance, so each matched
projected pair has distance less than
$\eta'\Delta<\eta c_*\Delta\le\eta\Delta_u$.
Lemma~\ref{lem:separatedmatchedmoments} applies with weight floor
$w_*/2$. Under the same permutation, let
$L_{\mu,u},L_{\Sigma,u}$ be its scalar coordinate losses.
Step 1 gives $L_{\mu,u}\ge c_*L_\mu$ and
$L_{\Sigma,u}\ge c_*L_\Sigma$, while the weight loss is unchanged.
Since $c_*\le1$ and $R\ge2$,
\begin{align*}
 c_*^R\{\Delta^RL_w+\Delta^{R-1}L_\mu
                         +\Delta^{R-2}L_\Sigma\}
 &\le\Delta_u^RL_w+\Delta_u^{R-1}L_{\mu,u}
                         +\Delta_u^{R-2}L_{\Sigma,u}\\
 &\le C\varepsilon_u\le Cp^{R/2}\varepsilon_p.
\end{align*}
This is the required scaled coordinate bound. Since $\Delta\le1$,
it also bounds the physical matched loss by
$C\varepsilon_p\Delta^{-R}$ in this regime. If
$\varepsilon_p>c_0\Delta^R$, the same physical conclusion
follows from boundedness of every padded loss on the compact box
and $\varepsilon_p\Delta^{-R}>c_0$. The entire argument used
formal moment identities and metric comparisons; it imposes no
positive-definiteness condition on $B$.
\end{proof}

\subsection{Heat expansions and moment inversion}

The multivariate arguments require a matrix heat expansion with
controlled norm remainders and a finite moment inverse. We establish the expansion directly and
obtain the inverse by projection. Exact polynomial tests then give
the density recovery inequality, while the expansion supplies the
sharpness comparisons. A separate embedding lemma shows how scalar
sharpness examples extend to full covariance matrices.

\begin{lemma}[Matrix heat expansion and derivative independence]\label{lem:mdanalytic}
For each fixed $R$ and compact shape and center boxes,
there is $z_{\rm an}>0$, depending only on those boxes, such that
the following expansion and remainder bounds hold for
$|z|\le z_{\rm an}$:
\begin{equation}\label{eq:mdheatexpansion}
 \ph_p(\cdot;m+za,\Sigma_c+z^2B)
 =\sum_{|\alpha|\le R}\frac{z^{|\alpha|}}{\alpha!}
       \poly_\alpha(a,B)\partial_m^\alpha\ph_p(\cdot;m,\Sigma_c)
       +\mathcal R_R.
\end{equation}
Its absolute remainder is at most $C|z|^{R+1}$ and its shape-difference remainder at most $C|z|^{R+1}|\theta-\widetilde\theta|_1$, in $L^2$ and in $L^2(\ph_p(\cdot;m,3\Sigma_c/4)^{-1}dx)$. Nearby probability mixtures with arbitrary nonnegative weights have
a uniform lower envelope proportional to that reference Gaussian.
For positive sums of total mass $W$, the envelope is multiplied by $W$.
For distinct full Gaussian parameter pairs $(m_\ell,\Sigma_\ell)$
and fixed nonnegative orders $r_\ell$, the family
$\{\partial_m^\beta\ph_p(\cdot;m_\ell,\Sigma_\ell):
|\beta|\le r_\ell\}_{\ell}$ is linearly independent.
This assertion concerns mean derivatives; covariance derivatives are
first reduced to them by the heat equation. All corresponding Gram
constants are positive, uniformly on compact classes of separated centers.
\end{lemma}

\begin{proof}
\textit{Step 1: derive the heat identity and its Taylor coefficients.}
Put $y=x-\mu$. Differentiating the inverse matrix and determinant gives
\[
 D_\Sigma[H]\log\ph_p
 =-\tfrac12\operatorname{tr}(\Sigma^{-1}H)
   +\tfrac12y^\mathsf T\Sigma^{-1}H\Sigma^{-1}y.
\]
Differentiating $\Sigma\Sigma^{-1}=I_p$ gives the inverse
derivative. For the determinant, use multilinearity, equivalently
$\det(I_p+t\Sigma^{-1}H)=1+t\operatorname{tr}(\Sigma^{-1}H)+O(t^2)$.
Direct differentiation in the mean gives
\[
 \partial_{\mu_r}\partial_{\mu_s}\ph_p
 =\{(\Sigma^{-1}y)_r(\Sigma^{-1}y)_s-(\Sigma^{-1})_{rs}\}\ph_p.
\]
Contraction with $H_{rs}/2$ proves \eqref{eq:matrixheat}. Repeated derivatives commute because all entries are smooth on the positive-definite cone.

To identify the Taylor coefficients, observe that the two constant
differential operators
\[
 a^{\mathsf T}\partial_m,
 \qquad \frac12\sum_{r,s}B_{rs}\partial_{m_r}\partial_{m_s}
\]
commute. In a finite Taylor expansion in $z$, a mean increment has
degree one and a covariance increment has degree two. Expanding the
operator powers and collecting monomials in $\partial_m$ therefore
gives the polynomials in \eqref{eq:mdheatpoly}. More explicitly, the
coefficient of $z^j$ in
$\exp(z a^{\mathsf T}t+z^2t^{\mathsf T}Bt/2)$ is a polynomial in
$t$. Substituting the commuting derivatives $\partial_m$ for $t$
gives exactly the coefficient in \eqref{eq:mdheatexpansion}.

\textit{Step 2: prove the norm bounds and difference remainder.}
Let $\lambda_->0$ bound the center eigenvalues below and choose
$A_1\ge1$ with $\|B\|_F\le A_1$ on the enlarged shape box.
The explicit choice
\[
 z_{\rm an}=\min\{1,\sqrt{\lambda_-/(8A_1)}\}
\]
ensures $\|z^2B\|_{\rm op}\le z^2\|B\|_F
\le\lambda_-/8\le\lambda_{\min}(\Sigma_c)/8$.
For every vector $v$, this implies
$|v^{\mathsf T}z^2Bv|\le v^{\mathsf T}\Sigma_cv/8$.
Hence $7\Sigma_c/8\preceq\Sigma_c+z^2B\preceq9\Sigma_c/8$. Any fixed derivative is a polynomial in $x-m$, with uniformly bounded coefficients, times a Gaussian, because the covariance and its inverse range over compact sets. Its unweighted square has an integrable Gaussian envelope. For the weighted square, the quadratic exponent is bounded above by
\[
 -y^\mathsf T\{\Sigma^{-1}-\tfrac23\Sigma_c^{-1}\}y+C\|y\|_2+C
 \le-\tfrac29 y^\mathsf T\Sigma_c^{-1}y+C\|y\|_2+C,
\]
using $\Sigma^{-1}\succeq8\Sigma_c^{-1}/9$. Completing the square, or applying $C\|y\|\le c\|y\|^2/2+C^2/(2c)$, leaves an integrable Gaussian bound times a fixed polynomial. This justifies norm differentiation by dominated convergence. The norm-valued Taylor formula \eqref{eq:BanachTaylor}, applied in
$z$, gives the absolute remainder. Integrating its shape derivative
along the segment between the two shapes gives the difference
remainder, as in \eqref{eq:diffrem}. The resulting constants are uniform without requiring that intermediate shapes stay separated.

For the lower envelope, put $u=\mu-m$ and $y=x-m$.
The log ratio of a component to $\ph_p(x;m,3\Sigma_c/4)$ is
\[
 \frac12\log\frac{\det(3\Sigma_c/4)}{\det\Sigma}
 +y^\mathsf T\left(\frac23\Sigma_c^{-1}
                         -\frac12\Sigma^{-1}\right)y
 +u^\mathsf T\Sigma^{-1}y-\frac12u^\mathsf T\Sigma^{-1}u.
\]
The upper bound $\Sigma^{-1}\preceq8\Sigma_c^{-1}/7$ implies
\[
 \frac23\Sigma_c^{-1}-\frac12\Sigma^{-1}
       \succeq\left(\frac23-\frac47\right)\Sigma_c^{-1}
       =\frac2{21}\Sigma_c^{-1}.
\]
The right side has a uniform positive least eigenvalue. The
coefficients of the linear term and the constant term are uniformly
bounded on the compact parameter boxes.
For $y^\mathsf TAy+b^\mathsf Ty+c$ with $A\succeq aI_p$,
completion of the square gives minimum
$c-b^\mathsf TA^{-1}b/4\ge c-\|b\|_2^2/(4a)$.
The log ratio therefore has a uniform lower bound. Exponentiating
bounds every component below by the same positive multiple of the
reference Gaussian. Summing with its nonnegative weights proves
the envelope with factor $\sum_iw_i=W$. In particular $W=1$
suffices, even if some weights vanish; an individual weight floor
is unnecessary.

\textit{Step 3: prove joint independence.}
A zero $L^2$ combination of Gaussian derivatives is zero everywhere by continuity. Its moment generating transform exists for every $t\in\R^p$ and equals
\[
 \sum_\ell P_\ell(t)
                 e^{m_\ell^\mathsf Tt+t^\mathsf T\Sigma_\ell t/2}=0,
\]
where $P_\ell$ is the polynomial whose coefficients are the derivative coefficients. The transform and differentiation under it are justified by polynomial Gaussian tails. For every direction $u$ outside the finite union of projected-collision sets, the scalar pairs $(u^\mathsf Tm_\ell,u^\mathsf T\Sigma_\ell u)$ are distinct. Their complement is a nonempty open dense set by the polynomial-zero argument of Lemma~\ref{lem:goodprojection}. Restricting to $t=su$ gives a scalar exponential-polynomial identity. The scalar exponential-polynomial independence proof in Lemma~\ref{lem:jets} forces $P_\ell(su)=0$ for all $s$ and all $\ell$. Thus every homogeneous coefficient polynomial of $P_\ell$ vanishes on an open cone, and is zero identically; the polynomial-zero argument again applies. All derivative coefficients vanish. The Gram-matrix argument of Lemma~\ref{lem:jets} now applies: its entries are continuous by the envelopes, its minimum eigenvalue is positive by independence, and a zero limiting eigenvalue on a separated compact class would contradict independence at the limit.
\end{proof}

\begin{lemma}[Scalar equal-variance moment differential]\label{lem:scalarconfluent}
Consider the component-specific variance model at a reference with
$s$ distinct scalar normalized means, positive weights, and a common
normalized variance. The Jacobian of moments one through $3s-1$
with respect to its $s-1$ independent weights, $s$ means, and $s$
separate variances is invertible. The equality of variances is an
assumption on the reference point, not a restriction on the tangent
space. The full unnormalized-weight determinant, including moment
zero, is \eqref{eq:confluent}, up to the ordering sign.
\end{lemma}
\begin{proof}
First allow all $s$ weights to vary independently and include moment zero. At a common normalized variance $b$, applying $\T_{-b}$ to the polynomial arguments is a triangular row operation with diagonal entries one. It commutes with polynomial differentiation. Thus it reduces the determinant to $b=0$ without changing it. At $b=0$, the three columns for component $i$ act on a polynomial $P$ as
\[
 P(a_i),\qquad w_iP'(a_i),\qquad \tfrac12w_iP''(a_i).
\]
To compute the determinant, let $V(x)=(1,x,\ldots,x^{3s-1})^\mathsf T$. Begin with the ordinary Vandermonde matrix whose columns are $V(a_i),V(a_i+\varepsilon),V(a_i+2\varepsilon)$, grouped by $i$. For all sufficiently small positive $\varepsilon$, its nodes are distinct. In each triple replace its columns by
\[
 V(a_i),\quad \frac{V(a_i+\varepsilon)-V(a_i)}\varepsilon,
 \quad\frac{V(a_i+2\varepsilon)-2V(a_i+\varepsilon)+V(a_i)}{2\varepsilon^2}.
\]
The determinant of this column transformation is $1/(2\varepsilon^3)$.
As $\varepsilon\downarrow0$, the transformed columns converge to $V(a_i)$,
$V'(a_i)$, and $V''(a_i)/2$. The within-triple Vandermonde factors
multiply to $\varepsilon\cdot2\varepsilon\cdot\varepsilon=2\varepsilon^3$ and
cancel this denominator. For each $i<j$, the nine cross-triple factors
converge to $(a_j-a_i)^9$. Multiplying the last two columns of triple
$i$ by $w_i$ then gives
\begin{equation}\label{eq:confluent}
 \det D\Mom_{0:3s-1}
 =\left(\prod_iw_i^2\right)\prod_{i<j}(a_j-a_i)^9,
\end{equation}
up to the fixed ordering sign. To justify the Vandermonde formula, its determinant is alternating
and vanishes when two nodes coincide. It is therefore divisible by
the product of node differences. Both polynomials have degree
$\binom{3s}{2}$, and comparison of their leading monomial
coefficients fixes the remaining factor.

To return to normalized weights, use coordinates
\[
 (m,w_1,\ldots,w_{s-1},a,b),\qquad
 w_s=m-\sum_{i<s}w_i.
\]
This linear coordinate change is invertible and its determinant has
absolute value one. In these coordinates the row for $\Mom_0$ is
$(1,0,\ldots,0)$. Expanding the determinant along that row identifies
the remaining minor with $J_{3s-1}$ on $m=1$, so
\eqref{eq:confluent} makes the minor nonzero. Uniformity follows from
continuity of the smallest singular value. Indeed, the triangle
inequality gives
\[
 |\sigma_{\min}(A)-\sigma_{\min}(B)|
       \le\|A-B\|_{\rm op}.
\]
Its smallest singular value consequently has a positive minimum on any compact
equal-variance reference class with the stated weight and location
gaps. This proves the scalar full-rank assertion.
\end{proof}

\begin{lemma}[Multivariate finite moment inverses]\label{lem:mdmomentinverse}
On compact separated classes of $s$-component normalized shapes, the moment vector of total degrees at most $2s$ has a Lipschitz inverse up to relabeling in the shared-covariance model, and the vector of total degrees at most $4s-2$ has one in the separate-covariance model. The discrete location vector through degree $2s-1$ has the corresponding inverse. At an equal-covariance reference, the separate-covariance moment differential through total degree $3s-1$ is injective. Positive unnormalized weights are allowed if moment zero is included.
\end{lemma}

\begin{proof}
The moment maps are polynomial and the normalized shape classes
are compact. To apply Lemma~\ref{lem:compactinverse}, it remains
to prove identification and differential injectivity.

\textit{Step 1: identify parameters from projected moments.}
For a unit vector $u$, the projected heat moments are
\begin{equation}\label{eq:projectedheatmoments}
 \sum_iw_i\poly_r(u^\mathsf Ta_i,u^\mathsf TB_iu)
 =\sum_{|\alpha|=r}\frac{r!}{\alpha!}u^\alpha\Mom_\alpha(\theta).
\end{equation}
This follows by substituting $t=\lambda u$ in \eqref{eq:mdheatpoly} and comparing the coefficient of $\lambda^r$.

Suppose two moment vectors agree. Lemma~\ref{lem:goodprojection}
gives a direction separating every pair in the union of their
normalized supports. For separate covariances,
Lemma~\ref{lem:momentinverse} identifies the projected measures
from moments through $4s-2$. Injectivity of the projection on
that union then identifies the masses at every original pair.

In the shared model, include the difference of the two common covariance matrices among
the matrices preserved by the projection, whenever that difference
is nonzero. The scalar shared moment inverse through $2s$ first forces the projected common variances to agree, which, by the projection bound, forces the common covariance matrices
themselves to agree. With common matrices equal, a direction injective on the union of means identifies the locations and weights.

The discrete argument uses the degree $2s-1$ scalar inverse and the same injective projection. Thus all three maps are injective up to relabeling. The argument also allows positive unnormalized weights: equality of the zeroth moments fixes their common total mass.

\textit{Step 2: identify every tangent from its projections.}
Fix a tangent annihilating the stated multivariate moments. For every direction in the open dense set separating the reference pairs, \eqref{eq:projectedheatmoments} shows that its scalar projected tangent annihilates the scalar moment vector. The scalar differential inverse gives
\[
 \dot w_i=0,\qquad u^\mathsf T\dot a_i=0,\qquad
 u^\mathsf T\dot B_i u=0
\]
in the separate model; the same equations with a common $\dot B$ hold in the shared model. In the discrete model omit the last equation. A linear or quadratic polynomial zero on an open cone has all coefficients zero, so every tangent coordinate is zero.

For common reference matrices, every such projection has common scalar normalized variance. Lemma~\ref{lem:scalarconfluent} makes the projected differential
injective through degree $3s-1$. The polynomial argument above
therefore proves injectivity of $J_{3s-1}^{(p)}$.

\textit{Step 3: apply the compact inverse.}
Having verified identification and differential injectivity, we may
apply Lemma~\ref{lem:compactinverse} to obtain the uniform normalized
inverse bounds.

At any order $R$ with $\sigma_{\min}(J_R^{(p)}(\theta))\ge\kappa>0$,
\eqref{eq:inverseTaylor} bounds the Euclidean moment difference
below by $\kappa\|v\|_2/2$ for a sufficiently small matched
displacement $v$. This argument also applies to rectangular
Jacobians. Equivalence of the coordinate norms gives a local
inverse constant $C/\kappa$, with $C$ independent of $\kappa$.
On compact equal-covariance reference classes, continuity gives
a uniform positive lower bound on the smallest singular value
at order $3s-1$.
\end{proof}

A nonzero Jacobian minor gives a quantitative certificate for a
smaller local order. The next lemma converts that minor and a
Hessian bound into a singular-value bound and an explicit
neighborhood radius.

\begin{lemma}[A finite certificate for local regularity]
\label{lem:rankcertificate}
Fix $s\ge2$ and work in the $d=d_{s,p}$ independent
normalized coordinates. Let
$\Phi_R=(\Mom_\alpha:1\le|\alpha|\le R)$ have $q$ entries.
Let $\theta_0$ be a reference, and let $\mathcal B$ be a convex
coordinate box containing a closed Euclidean ball of radius $b>0$
about $\theta_0$. Suppose a $d\times d$ row submatrix $A$ of
$J_R^{(p)}(\theta_0)$ has nonzero determinant. Define
\begin{equation}\label{eq:rankcertificate}
 U=\max\{1,\|A\|_F\},\qquad
 \kappa_0=\frac{|\det A|}{U^{d-1}},\qquad
 r=\min\{b,\kappa_0/(2H)\},
\end{equation}
where $H$ is any upper bound for the bilinear operator norm of
$D^2\Phi_R$ on $\mathcal B$; take $\kappa_0/(2H)=\infty$
if $H=0$. For all $x,y\in\overline B(\theta_0,r)$,
\begin{equation}\label{eq:certifiedlocalinverse}
 \sigma_{\min}(J_R^{(p)}(x))\ge\kappa_0/2,\qquad
 \|\Phi_R(x)-\Phi_R(y)\|_\infty
       \ge\frac{\kappa_0}{2\sqrt q}\|x-y\|_2.
\end{equation}
Both $H$ and the resulting radius can be bounded by finite
calculations using the polynomial coefficients of $\Phi_R$.
On admissible configurations in this ball, the second inequality
controls the normalized matched loss, up to a constant depending
only on $s,p$. It yields the local density bound of order $R$
by Lemma~\ref{lem:generaltransfer}.
\end{lemma}

\begin{proof}
The singular values of $A$ are at most $U$ and their product
is $|\det A|$. Hence $\sigma_{\min}(A)\ge\kappa_0$.
Adding rows can only increase the norm of the image of each
vector, so the same bound holds for $J_R^{(p)}(\theta_0)$.
Throughout the ball the Jacobian differs from this reference
matrix in operator norm by at most $Hr\le\kappa_0/2$.
This gives the singular value bound. Subtract the reference
derivative from the integrand along the segment from $y$ to $x$
as in Lemma~\ref{lem:compactinverse}. The resulting Euclidean
lower bound is $\kappa_0\|x-y\|_2/2$, which gives
\eqref{eq:certifiedlocalinverse} by norm comparison.

Write a coordinate polynomial as
$\Phi_{R,j}(x)=\sum_\beta c_{j\beta}x^\beta$, and choose
$B\ge1$ with $|x_a|\le B$ on $\mathcal B$. For coordinate
indices $a,b$, set
\[
 h_{jab}=\sum_{\beta:\,\beta_a(\beta_b-\1_{\{a=b\}})>0}
 |c_{j\beta}|\,\beta_a(\beta_b-\1_{\{a=b\}})
                    B^{|\beta|-2},\qquad
 H=\left(\sum_{j=1}^q\sum_{a,b=1}^d h_{jab}^2\right)^{1/2}.
\]
Termwise differentiation bounds each Hessian entry by $h_{jab}$.
Cauchy--Schwarz shows that the displayed $H$ bounds the bilinear
operator norm. The omitted weight changes by at most the sum of
the changes in the other weights, and the Frobenius norm costs
at most $\sqrt2$ times the norm of the independent entries.
Thus the normalized matched loss is at most $C_{s,p}\|x-y\|_2$.
Lemma~\ref{lem:generaltransfer} applies to admissible endpoints
because the polynomial argument holds on the whole box.

For applications that require the whole ball to consist of positive,
distinct configurations, the radius can be decreased explicitly.
Let $w_{min}=\min_i w_i(\theta_0)>0$ and let $d_0>0$ be
the minimum reference gap for the ordinary normalized pair cost
$\|a-a'\|_2+\|B-B'\|_F$. A coordinate displacement of norm
at most $r$ changes any weight by at most $\sqrt{s-1}\,r$
and any one pair by at most $(1+\sqrt2)r$. Consequently,
\[
 r\le\min\left\{
 \frac{w_{min}}{2\sqrt{s-1}},\,
 \frac{d_0}{4(1+\sqrt2)}\right\}
\]
keeps every weight at least $w_{min}/2$ and every pair gap
at least $d_0/2$.
For a heat-gap margin $\xi>0$, also require
$2(t+\sqrt t)<\xi$ with $t=(1+\sqrt2)r$, since each pair
moves by heat distance at most $t+\sqrt t$. These additional
radius conditions are needed only to retain the constraints
throughout the ball.
\end{proof}

\begin{lemma}[From multivariate moments to density bounds]\label{lem:generaltransfer}
Suppose a compact normalized class has a Lipschitz inverse up to
relabeling for its heat moments of total degrees through $R$, either
globally on that class or in a specified regular matched neighborhood.
For two such mixtures $F,\widetilde F$ we have
\[
 \begin{aligned}
 d(p_F,p_{\widetilde F})&\ge c\Delta^R E_\Delta(F,\widetilde F),\\
 d(p_F,p_{\widetilde F})&\ge c\Delta^{R-1}W_1^{\rm par}(F,\widetilde F)
 \end{aligned}
\]
for every $0<\Delta\le1$ for which both physical parameter lists
belong to $\Theta_p$. Both conclusions also hold with
$\mathfrak m_R(p_F,p_{\widetilde F})$ in place of
$d(p_F,p_{\widetilde F})$. In the shared model use
$E_\Delta^{\rm sh}$ and the associated joint mixing measure. If $C_M$ is the moment-inverse
constant, the first constant can be chosen as $c_0/C_M$, where
$c_0>0$ depends only on the fixed moment degree, component budget,
physical box, and center box. No additional scale restriction depends
on the moment conditioning or on a Gaussian derivative Gram matrix.
\end{lemma}

\begin{proof}
For $|\alpha|\le R$ use the polynomial
\begin{equation}\label{eq:exactheattest}
 Q_\alpha(x)=\poly_\alpha(x-m,-\Sigma_c)
            =\mathsf T_{-\Sigma_c}[(x-m)^\alpha].
\end{equation}
Lemma~\ref{lem:heatoperator} bounds its coefficients uniformly.
Under a component with mean $m+\Delta a$ and covariance
$\Sigma_c+\Delta^2 B$, its expectation equals
$\Delta^{|\alpha|}\poly_\alpha(a,B)$ by the composition law
and homogeneity. This calculation allows indefinite $B$ because
the operators act on polynomials. Writing $p=p_F$ and
$\widetilde p=p_{\widetilde F}$ gives
\begin{equation}\label{eq:exactscaledtest}
 \int Q_\alpha(x)(p-\widetilde p)(x)\,dx
       =\Delta^{|\alpha|}A_\alpha,
 \qquad A_\alpha=\Mom_\alpha(\theta)
                       -\Mom_\alpha(\widetilde\theta).
\end{equation}
Let $e$ denote the appropriate normalized matched loss.
Since $A_0=0$ and $0<\Delta\le1$, the moment inverse implies
\begin{equation}\label{eq:mdtransfercoefficientdetail}
 C_M^{-1}\Delta^R e
 \le \Delta^R\max_{1\le|\alpha|\le R}|A_\alpha|
 \le \max_{1\le|\alpha|\le R}\Delta^{|\alpha|}|A_\alpha|
 \le C\mathfrak m_R(p,\widetilde p).
\end{equation}
The last inequality uses the bounded coefficients of the tests.
Lemma~\ref{lem:rawLtwo} gives both density versions, with constants
independent of the conditioning of the moment inverse.

Under a minimizing matching, transport the common mass of each
pair between its two atoms. This costs at most $\Delta e$ since
mean and covariance errors scale by $\Delta$ and $\Delta^2$.
A shared covariance error is counted once because the matched
mass is at most one. The residual mass on each side equals
$\tfrac12\sum_i|w_i-\widetilde w_i|$, and the cluster diameter
is at most $C\Delta$. Thus $W_1^{\rm par}(F,\widetilde F)\le
C\Delta e$, giving the second claim.
\end{proof}

\begin{lemma}[Embedding scalar subfamilies]\label{lem:embedding}
A scalar Gaussian mixture subfamily embeds into the diagonal-covariance,
and hence full-covariance, model in every fixed dimension. Hellinger
distances remain equal, $L^2$ distances are multiplied by a fixed
positive constant, and the mean and covariance parameter losses on
the embedded line agree with their scalar counterparts.
More generally, let $(m_0,\Sigma_0)$ be any interior full-covariance
pair and let $\lambda$ be an eigenvalue of $\Sigma_0$ with unit
eigenvector $u$. A scalar family sufficiently close to $(0,\lambda)$
embeds about this pair by
\[
 (a,v)\longmapsto
       (m_0+a u,\Sigma_0+(v-\lambda)uu^{\mathsf T}),
\]
with the same distance and loss conclusions. A common scalar variance
becomes a common full covariance.
\end{lemma}
\begin{proof}
For the diagonal embedding, use the first coordinate for the
scalar family and append independent centered Gaussian coordinates
with fixed admissible variances. For an interior pair, translate
by $m_0$ and use an orthonormal eigenbasis of $\Sigma_0$ beginning
with $u$. In these coordinates the embedded density is
\[
 \ph_1(y_1;a,v)r_0(y_2,\ldots,y_p),\qquad
 r_0(y_2,\ldots,y_p)=\prod_{j=2}^p\ph_1(y_j;0,\lambda_j),
\]
where $\lambda_2,\ldots,\lambda_p$ are the remaining eigenvalues.
Interiority ensures admissibility for small $|a|$ and
$|v-\lambda|$. Both constructions preserve covariance sharing.

The change of variables has unit absolute Jacobian. Since the
factor $r_0$ is common and integrates to one, the Hellinger
affinity is unchanged and the $L^2$ distance is multiplied by
$\|r_0\|_2$. For $p=1$ the factor is one. Finally,
$\|u\|_2=\|uu^{\mathsf T}\|_F=1$, so both parameter distances
are preserved entrywise. The same permutations and coupling
matrices therefore give the same matched and transport losses.
\end{proof}

\section{Extensions to arbitrary within-cluster geometry}\label{app:arbitrarygroups}

In this appendix we retain the assignment of atoms to clusters
but relax the conditions of Section~\ref{subsec:freemulti}.
We allow at most $s_\ell$ atoms in each of the two groups assigned
to center $c_\ell$. The gaps within a group may be of different
orders, and its individual weights may approach zero. The distance
between centers may also tend to zero.

\subsection{Transport and coordinate recovery}

Consider a cluster of three components. Two of them may approach
each other much faster than either approaches the third.
Theorem~\ref{thm:sharpmulti} allows such configurations in every
cluster. For a cluster with at most $s_\ell$ components,
moments through degree $4s_\ell-2$ suffice once we have
separated its contribution from those of the other clusters.

Let $\dout\in(0,1]$ be the scale of the pairwise heat distances
between centers, and write $B_\rho(c,r)$ for the ball of radius
$r$ about $c$ in the heat distance. Both groups assigned to a
center lie in a ball of radius at most a small multiple of $\dout$.
Write $W_\ell$ for the mass of group $\ell$ and $F_\ell$ for
the conditional mixing measure within that group. The proof
first recovers the moments of $W_\ell F_\ell$, including its
mass $W_\ell$. To bound the error after division by $W_\ell$,
we assume that the group mass is bounded away from zero. The
weight of an individual atom may still tend to zero.

\begin{theorem}[Unshared groups with arbitrary internal geometry]
\label{thm:sharpmulti}
Fix $L\ge2$, group bounds $s_1,\ldots,s_L\ge1$, and put
\[
 k_0=\sum_\ell s_\ell,\qquad R=4k_0-2,\qquad R_\ell=4s_\ell-2.
\]
Let $(a_\ell,B_\ell)_{\ell=1}^L$ range over a compact class of
formal parameter pairs with pairwise heat distances at least $a_*>0$.
For $0<\dout\le1$, define physical centers
\[
 c_\ell=(m+\dout a_\ell,\Sigma_c+\dout^2B_\ell),
\]
where $(m,\Sigma_c)$ ranges over a fixed compact set. Consider
\[
 F=\sum_{\ell=1}^L W_\ell F_\ell,\qquad
 \widetilde F=\sum_{\ell=1}^L\widetilde W_\ell\widetilde F_\ell,
 \qquad W_\ell,\widetilde W_\ell\ge w_0>0.
\]
The group masses satisfy $\sum_\ell W_\ell=
\sum_\ell\widetilde W_\ell=1$. Suppose $F$ and $\widetilde F$
satisfy Assumption~\ref{ass:parameters}. The conditional laws $F_\ell$
and $\widetilde F_\ell$ are probability measures, each supported
on at most $s_\ell$ points in $B_\rho(c_\ell,\eta\dout)$.
Let $V_\ell=V_{F_\ell}$ and $\widetilde V_\ell=V_{\widetilde F_\ell}$
denote their respective covariance marginals. Thus, for every
Borel set $A\subseteq\mathbb S_p$,
\[
 V_\ell(A)=F_\ell(\R^p\times A),\qquad
 \widetilde V_\ell(A)=\widetilde F_\ell(\R^p\times A).
\]
Each marginal assigns to a covariance matrix the sum of the
conditional weights of the atoms with that covariance. We use
the Frobenius norm as the transport cost between covariance matrices.

There are uniform constants
$\eta_0,c,C>0$ such that, for $0<\eta\le\eta_0$ and either density
distance $d$, the following assertions hold.
\begin{enumerate}[label=(\roman*)]
\item \emph{Group masses and heat transport.} Without lower bounds
on conditional atom weights,
\begin{equation}\label{eq:sharpmultiheat}
 d(p_F,p_{\widetilde F})\ge c\left\{\dout^R\sum_\ell|W_\ell-\widetilde W_\ell|
  +\sum_\ell\dout^{R-R_\ell}
             W_{R_\ell,\rho}(F_\ell,\widetilde F_\ell)^{R_\ell}
                  \right\}.
\end{equation}
In particular, for each $\ell$,
\begin{equation}\label{eq:sharpmulticovholder}
 W_1(V_\ell,\widetilde V_\ell)\le C \left(\frac{d(p_F,p_{\widetilde F})}{\dout^{R-R_\ell}}\right)^{2/R_\ell}.
\end{equation}

\item \emph{Transport and matching within a separated true group.} Suppose $s_\ell\ge2$ and the
conditional law $F_\ell$ satisfies Assumption~\ref{ass:trueweights}
with $s_\ell$ in place of $k_0$. For its atoms
$\theta_i=(\mu_i,\Sigma_i)$, put
\[
 \Delta_\ell=\min_{i\ne j\text{ in group }\ell}
                              \rho(\theta_i,\theta_j).
\]
We choose $\eta_0\le1/4$, so that $\Delta_\ell\le\dout$.
The conditional transport bounds are
\begin{equation}\label{eq:sharpmultiseparated}
 \begin{aligned}
 W_1^{\rm par}(F_\ell,\widetilde F_\ell)
   &\le C\min\left\{\frac{d(p_F,p_{\widetilde F})}{\dout^{R-R_\ell}\Delta_\ell^{R_\ell-1}},
              \left(\frac{d(p_F,p_{\widetilde F})}{\dout^{R-R_\ell}}\right)^{1/R_\ell}\right\},\\
 W_1(V_\ell,\widetilde V_\ell)
   &\le C\min\left\{\frac{d(p_F,p_{\widetilde F})}{\dout^{R-R_\ell}\Delta_\ell^{R_\ell-2}},
              \left(\frac{d(p_F,p_{\widetilde F})}{\dout^{R-R_\ell}}\right)^{2/R_\ell}\right\}.
 \end{aligned}
\end{equation}
The separated bounds impose no additional condition on the candidate
weights or on the relative sizes of gaps inside the group.

For the conditional laws, let $E_\ell^{\rm phys}$ denote the
matching loss in \eqref{eq:physicalmatchedloss} with $s_\ell$
slots. Place all zero-weight slots inside the assigned group ball.
Then
\begin{equation}\label{eq:multiphysicalloss}
 E_\ell^{\rm phys}\le
 C d(p_F,p_{\widetilde F})\,\dout^{-(R-R_\ell)}\Delta_\ell^{-R_\ell}.
\end{equation}
If $d(p_F,p_{\widetilde F})\le c\dout^{R-R_\ell}\Delta_\ell^{R_\ell}$,
the fitted group has exactly $s_\ell$ atoms, each of conditional
weight at least $w_*/2$. Each heat ball of radius $\Delta_\ell/8$
about a true atom contains exactly one fitted atom. Under this
matching, the conditional weight, mean, and covariance errors
in \eqref{eq:coordinatelosses} satisfy
\begin{equation}\label{eq:multicoordinateloss}
 \Delta_\ell^{R_\ell}L_{w,\ell}
 +\Delta_\ell^{R_\ell-1}L_{\mu,\ell}
 +\Delta_\ell^{R_\ell-2}L_{\Sigma,\ell}
 \le C d(p_F,p_{\widetilde F})\,\dout^{-(R-R_\ell)}.
\end{equation}

\item \emph{Singleton groups.} If $s_\ell=1$, write
$F_\ell=\delta_{(\mu_\ell,\Sigma_\ell)}$ and
$\widetilde F_\ell=\delta_{(\widetilde\mu_\ell,\widetilde\Sigma_\ell)}$.
Then
\begin{equation}\label{eq:sharpmultisingle}
 \dout^{R-1}\|\mu_\ell-\widetilde\mu_\ell\|_2+
 \dout^{R-2}\|\Sigma_\ell-\widetilde\Sigma_\ell\|_F\le C d(p_F,p_{\widetilde F}).
\end{equation}
\end{enumerate}
The constants depend only on $p$, the group sizes, the center and
parameter bounds, $a_*$ and $w_0$. In part~(ii) they also depend
on $w_*$. They are independent of $\dout$, the internal
gaps, and the conditional fitted weights. Every upper bound also
holds with $\mathfrak m_R(p_F,p_{\widetilde F})$ in place of $d(p_F,p_{\widetilde F})$.
For fixed separated centers, one may take $\dout=1$.

\emph{Sharpness.} For each
nonsingleton group, the mean and joint separation power $R_\ell-1$
and H\"older exponent $1/R_\ell$, and the covariance separation
power $R_\ell-2$ and H\"older exponent $2/R_\ell$, are sharp on
classes admitting the constructed positive weights. For moving centers,
the outer covariance power $R-R_\ell=4(k_0-s_\ell)$ cannot be reduced
uniformly over classes containing the common-mean configurations used
in the proof, including the singleton case. This outer construction
is admissible whenever $w_0<1/L$ and any imposed conditional weight
floor in a nonsingleton group $\ell$ is strictly below $1/s_\ell$.
Sharpness is understood over classes containing these lower
constructions. The saturated constraint $w_0=1/L$ fixes the group
masses and is not covered by the outer lower bound; neither are
saturated conditional weight constraints in nonsingleton groups.
The upper inequalities remain valid in both cases.
\end{theorem}

The proof of Theorem~\ref{thm:sharpmulti} is given in
Appendix~\ref{proof:sharpmulti}.

Part~(i) separates the error in the mass of a group from the error
in the distribution of its components. The former is bounded by
$C d(p_F,p_{\widetilde F})\dout^{-R}$. For the latter, the cost of
distinguishing group $\ell$ from the other groups enters through
$\dout^{-(R-R_\ell)}$. The conditional heat distance then has exponent
$1/R_\ell$, and the covariance marginal has exponent $2/R_\ell$.
The lower bound on group masses permits conditioning even when
an individual atom has arbitrarily small weight.

Part~(ii) makes the effect of the gaps within a group explicit.
For a nonsingleton group $\ell$, the linear bounds contain the
same outer factor $\dout^{-4(k_0-s_\ell)}$. The additional factor
is $\Delta_\ell^{-(4s_\ell-3)}$ for joint transport and
$\Delta_\ell^{-(4s_\ell-4)}$ for the covariance marginal. Thus,
for fixed separated centers, only the size of the selected group
enters the internal separation powers. If
$\Delta_\ell\asymp\dout$, the powers add to $4k_0-3$ and
$4k_0-4$, respectively, as in Theorem~\ref{thm:unstructured}.

For example, consider two groups of two components each. The
conditional covariance bound in either group is
\[
 W_1(V_\ell,\widetilde V_\ell)
 \le C\min\left\{
 \frac{d(p_F,p_{\widetilde F})}{\dout^8\Delta_\ell^4},
 \left(\frac{d(p_F,p_{\widetilde F})}{\dout^8}\right)^{1/3}
 \right\}.
\]
The two terms coincide when
$d(p_F,p_{\widetilde F})=\dout^8\Delta_\ell^6$.
More generally, the transition in both bounds occurs at
$\dout^{R-R_\ell}\Delta_\ell^{R_\ell}$. A density distance
below a sufficiently small multiple of this quantity resolves
the individual atoms and gives the coordinate bounds in
\eqref{eq:multicoordinateloss}.

Part~(iii) treats a singleton group. Its conditional law is a
point mass, so both coordinates are recovered linearly for fixed
separated centers. If the centers approach one another, the
bounds still incur the outer powers $R-1$ for the mean and
$R-2$ for the covariance. The common-mean examples in the proof
show why the latter power is needed even for a singleton.
The outer sharpness claim requires room to vary the group
masses and the specified conditional weights.

Throughout the theorem, the group memberships are prescribed.
Theorem~\ref{thm:unstructured} removes this restriction.

\subsection{Proof of Theorem~\ref{thm:sharpmulti}}\label{app:arbitraryproofs}\label{proof:sharpmulti}

\begin{proofbody}
Recovering the moments of each group costs $\dout^{-R}$.
Returning the transport cost to physical units contributes
$\dout^{R_\ell}$. Together these steps give the factor
$\dout^{-(R-R_\ell)}$ in the conditional bounds.

\textit{Step 1: recover each group's moments at the outer scale.}
By Lemma~\ref{lem:rawLtwo},
$\mathfrak m_R(p_F,p_{\widetilde F})\le C d(p_F,p_{\widetilde F})$
for either density distance. Apply the inverse heat polynomial transform about
$(m,\Sigma_c)$, then divide a moment of total degree $j$ by
$\dout^j$. Equations~\eqref{eq:heatmomentrescaling}--\eqref{eq:heatmomentnorms}
give a uniformly bounded translation matrix, and $\dout\le1$.
Thus the resulting normalized signed
measure has moment discrepancy at most $C\dout^{-R}\mathfrak m_R(p_F,p_{\widetilde F})$
through degree $R$. This is a finite triangular polynomial identity,
valid for the formal covariance coordinates even when $B_\ell$ is
indefinite; see Lemma~\ref{lem:heatoperator} and
\eqref{eq:mdheatpoly}.

The normalized group centers are $(a_\ell,B_\ell)$ and each radius is
at most $\eta$. Each signed group contains at most $2s_\ell$ atoms.
Let $M_{\ell,\alpha}$ be its signed moments after subtracting its
own normalized center, and put
$T_\ell=\max_{|\alpha|\le R_\ell}|M_{\ell,\alpha}|$.
Lemma~\ref{lem:groupmomentrecovery} yields
\begin{equation}\label{eq:multimomentbudget}
 \sum_\ell T_\ell\le C\dout^{-R}\mathfrak m_R(p_F,p_{\widetilde F})\le C\dout^{-R}d(p_F,p_{\widetilde F}).
\end{equation}
Its radius condition is precisely $\eta\le\eta_0$, independent of
$\dout$. The zeroth local moment is
$M_{\ell,0}=W_\ell-\widetilde W_\ell$.

Write $m_{\ell,\alpha},\widetilde m_{\ell,\alpha}$ for the
conditional centered normalized moments. Their difference satisfies
\[
 W_\ell(m_{\ell,\alpha}-\widetilde m_{\ell,\alpha})
 =M_{\ell,\alpha}-(W_\ell-\widetilde W_\ell)
                                      \widetilde m_{\ell,\alpha}.
\]
The conditional moments are uniformly bounded on the compact
offset box. Since $W_\ell\ge w_0$ and
$|W_\ell-\widetilde W_\ell|=|M_{\ell,0}|\le T_\ell$, we obtain
\[
 \max_{|\alpha|\le R_\ell}
 |m_{\ell,\alpha}-\widetilde m_{\ell,\alpha}|\le C T_\ell .
\]
This step requires a lower bound only on the group mass.


\textit{Step 2: apply the group inverses and restore physical units.}
For $s_\ell\ge2$, the moment assertions of
Lemma~\ref{lem:multivariateunstructured} give
\[
 W_{R_\ell,\rho}(F_\ell^{\rm norm},
                         \widetilde F_\ell^{\rm norm})^{R_\ell}
 \le CT_\ell.
\]
For $s_\ell=1$, denote the two centered normalized pairs by
$(a,B)$ and $(\widetilde a,\widetilde B)$, and their first- and
second-moment discrepancies by $z$ and $H$. The heat-moment
identities give
\[
 z=a-\widetilde a,\qquad
 H=B-\widetilde B+aa^{\mathsf T}
                         -\widetilde a\widetilde a^{\mathsf T}.
\]
The conditional bound controls every entry of $z$ and $H$ by
$CT_\ell$. The identity
\[
 aa^{\mathsf T}-\widetilde a\widetilde a^{\mathsf T}
  =(a-\widetilde a)a^{\mathsf T}
       +\widetilde a(a-\widetilde a)^{\mathsf T}
\]
and the fixed coordinate bounds imply
$\|a-\widetilde a\|_2+\|B-\widetilde B\|_F\le CT_\ell$.
Finally, $\rho^2\le2\|a-\widetilde a\|_2^2+
2\|B-\widetilde B\|_F\le CT_\ell$ on this box. This proves
the heat-cost bound with $R_\ell=2$.

The rescaling map is a bijection between the normalized and
physical supports. It identifies their coupling polytopes and
multiplies every heat distance by $\dout$. Hence
\[
 W_{R_\ell,\rho}(F_\ell,\widetilde F_\ell)^{R_\ell}
   =\dout^{R_\ell}
     W_{R_\ell,\rho}(F_\ell^{\rm norm},
                  \widetilde F_\ell^{\rm norm})^{R_\ell}
   \le C\dout^{R_\ell}T_\ell.
\]
Multiply each inequality by $\dout^{R-R_\ell}$, add
$\dout^R\sum_\ell|W_\ell-\widetilde W_\ell|
\le\dout^R\sum_\ell T_\ell$, and use
\eqref{eq:multimomentbudget}. This gives
\eqref{eq:sharpmultiheat} with a single uniform constant.
The covariance comparison in
Lemma~\ref{lem:heatlosscomparison}, with $q=R_\ell\ge2$,
gives
$W_1(V_\ell,\widetilde V_\ell)\le W_{R_\ell,\rho}
(F_\ell,\widetilde F_\ell)^2$. Both conditional laws are
probability measures, so there is no additional group-mass factor.
This proves \eqref{eq:sharpmulticovholder}.

For a separated true nonsingleton group, its normalized separation is
$\delta_\ell=\Delta_\ell/\dout\le1$.
The separated moment comparisons give
\[
 T_\ell\ge c\{\delta_\ell^{R_\ell-1}
                W_1^{\rm par}(F_\ell^{\rm norm},
                              \widetilde F_\ell^{\rm norm})
       +\delta_\ell^{R_\ell-2}
                W_1(V_\ell^{\rm norm},(\widetilde V_\ell)^{\rm norm})\}.
\]
Ordinary joint cost in physical units is at most $\dout$ times
normalized joint cost, because its covariance term scales by
$\dout^2\le\dout$. Covariance marginal cost scales exactly by
$\dout^2$. Consequently the last display bounds from below
\[
 c\dout^{-R_\ell}
 \{\Delta_\ell^{R_\ell-1}W_1^{\rm par}(F_\ell,\widetilde F_\ell)
       +\Delta_\ell^{R_\ell-2}W_1(V_\ell,\widetilde V_\ell)\}.
\]
Multiplying by $\dout^R$ and applying
\eqref{eq:multimomentbudget} proves the separated term in each
bound of
\eqref{eq:sharpmultiseparated}. The H\"older terms follow from the
heat-transport bound just established. By
Lemma~\ref{lem:heatlosscomparison}, the conditional ordinary
joint loss and covariance loss are bounded by its powers
$1/R_\ell$ and $2/R_\ell$, respectively. All these laws lie
in the fixed physical compact box, so the conversion constant is
independent of both separation scales. Taking the smaller bound in
each pair gives the stated minima.

For the coordinate bounds in part~(ii),
Lemma~\ref{lem:multivariateunstructured} bounds the matching loss
of the normalized conditional laws by $C T_\ell\delta_\ell^{-R_\ell}$.
Rescaling leaves the weights unchanged and multiplies the mean
and covariance errors by $\dout$ and $\dout^2$, respectively.
Since $\dout\le1$, \eqref{eq:multimomentbudget} gives
\eqref{eq:multiphysicalloss}.

Under the threshold in part~(ii), \eqref{eq:multimomentbudget}
gives $T_\ell\le Cc\delta_\ell^{R_\ell}$. For sufficiently small
$c$, Step~3 of the proof of Lemma~\ref{lem:multivariateunstructured}
gives one fitted atom of weight at least $w_*/2$ in each
normalized heat ball of radius $\delta_\ell/8$. The physical
radius is $\Delta_\ell/8$. Under this matching,
\[
 \delta_\ell^{R_\ell}L_{w,\ell}
 +\delta_\ell^{R_\ell-1}\dout^{-1}L_{\mu,\ell}
 +\delta_\ell^{R_\ell-2}\dout^{-2}L_{\Sigma,\ell}
 =\dout^{-R_\ell}
  \{\Delta_\ell^{R_\ell}L_{w,\ell}
   +\Delta_\ell^{R_\ell-1}L_{\mu,\ell}
   +\Delta_\ell^{R_\ell-2}L_{\Sigma,\ell}\}.
\]
Multiplying its upper bound $C d(p_F,p_{\widetilde F})\,\dout^{-R}$ by $\dout^{R_\ell}$
proves \eqref{eq:multicoordinateloss}.

%

For part~(iii), the linear inverse for the first two moments
of a singleton, rescaled in the same way, gives
\eqref{eq:sharpmultisingle}.

\textit{Step 3: prove the internal transport and outer covariance sharpness.}
For fixed separated centers, insert the $s_\ell$-component pair
from Lemma~\ref{lem:allcountmatching} into a chosen nonsingleton
group, at a scale $\Delta_\ell\downarrow0$. Hold its positive
group mass and all other groups fixed. Its conditional density
distance is at most $C\Delta_\ell^{R_\ell}$, its conditional
mean and joint distances are at least $c\Delta_\ell$, and its
conditional covariance distance is at least $c\Delta_\ell^2$.
Its minimum true heat gap is comparable to $\Delta_\ell$.
All group-radius conditions hold for sufficiently small scale, and
the conditional weights have a fixed positive minimum.
Equation~\eqref{eq:freeclustercomparison} gives the same density
upper bound for the full mixtures, since its proof uses only the
common mass and the equality of the other groups.
If a mean or joint H\"older exponent exceeded $1/R_\ell$, these pairs would imply
$c\Delta_\ell\le C\Delta_\ell^{aR_\ell}$ with $aR_\ell>1$,
which is impossible as the scale tends to zero. A separation power
$b<R_\ell-1$ would imply
$c\Delta_\ell\le C\Delta_\ell^{R_\ell-b}$ and fail in the
same way. Replacing the left side by $c\Delta_\ell^2$ proves
necessity of the covariance exponents $2/R_\ell$ and $R_\ell-2$.

For the outer power, begin with a scalar common-mean construction.
To verify the weight constraints, suppose $w_0<1/L$ and initialize
each group with mass $1/L$ and equal conditional weights
$1/s_\ell$. Thus an atom in group $\ell$ has weight
$1/(Ls_\ell)$. Every group constraint has the positive margin
$1/L-w_0$. If a conditional floor $w_{*,\ell}$ is imposed in
a nonsingleton group, assume $w_{*,\ell}<1/s_\ell$; that constraint
then has the positive margin $1/s_\ell-w_{*,\ell}$. A singleton's
conditional weight is identically one, so its feasible conditional
constraint requires no margin. The construction below is carried
out at these initial weights.

Choose $k_0$ distinct normalized variance nodes $b_i$, divided
into the specified groups; their group centers have fixed gaps, and
each group's nodes lie in an arbitrarily small fixed neighborhood of
its center. Let $Q(x)=\prod_i(x-b_i)$. The variance moment curve
preserves moments of degrees $0,\ldots,2k_0-2$ and varies moment
$2k_0-1$ at unit speed. Differentiating at zero gives
\[
 \sum_i\dot w_i f(b_i)+\sum_iw_i\dot b_i f'(b_i)
       =[x^{2k_0-1}]f(x),\qquad \deg f\le2k_0-1.
\]
Take
\[
 f(x)=(x-b_i)\prod_{j\ne i}
                         \left(\frac{x-b_j}{b_i-b_j}\right)^2.
\]
It vanishes at every node, has derivative one at $b_i$ and zero at
all other nodes, and has leading coefficient $Q'(b_i)^{-2}$.
Therefore
\begin{equation}\label{eq:variancevelocity}
 \dot b_i=\{w_i Q'(b_i)^2\}^{-1}>0
                  \quad\hbox{for every }i.
\end{equation}
The curve exists by the same moment inversion as in the proof of
Lemma~\ref{lem:commonmeansharp}. Its weights remain
positive and its nodes remain in their assigned neighborhoods for
small $|t|$. More precisely, the group mass
$W_\ell(t)=\sum_{i\in\ell}w_i(t)$ is continuous and equals
$1/L$ at zero. It is therefore positive on a fixed interval about
zero, on which each conditional weight $w_i(t)/W_\ell(t)$ is
also continuous. Reduce this interval so that the change in every
group mass and every constrained nonsingleton conditional weight is less than
half its corresponding margin. The finitely many weight constraints
are then all satisfied. Choose the initial nodes strictly inside
their assigned neighborhoods, and reduce the interval again to
preserve membership and distinctness. These choices are made before
the physical scale $\dout$ varies. If a weight constraint is
saturated, this continuity argument supplies no admissible interval;
the stated outer lower bound makes no claim in that case.

For group $\ell$, consider its conditional variance path
$H_{\ell,t}=\sum_{i\in\ell}\{w_i(t)/W_\ell(t)\}
\delta_{b_i(t)}$. Its weights are smooth because $W_\ell(t)$
stays positive, its initial weights are $1/s_\ell$, and its
initial nodes are distinct. Equation~\eqref{eq:variancevelocity}
gives a nonzero velocity at every node. Lemma~\ref{lem:atomicpath}
applied to $H_{\ell,t}$ and its constant reference therefore gives
$W_1(H_{\ell,t},H_{\ell,0})\asymp|t|$, including singleton
groups. There are finitely many groups, so one shortened interval
and positive lower constant work for all of them.

Now put the physical variances equal to $v_c+\dout^2b_i(t)$.
For a fixed sufficiently small nonzero $t$, the density distance is
at most $C\dout^R$, each nonsingleton separation is comparable to
$\dout$, and every conditional covariance distance is at least
$c\dout^2$. Replacing $R-R_\ell$ in the covariance term by any
smaller $A$ would force
$\dout^R\gtrsim\dout^{A+R_\ell}$, which fails as
$\dout\downarrow0$. In the covariance H\"older bound the same
substitution would force
$\dout^2\lesssim\dout^{2(R-A)/R_\ell}$, also impossible.
For a singleton the argument gives the necessary outer covariance
power $R-2$. The scalar construction embeds in every fixed dimension
by Lemma~\ref{lem:embedding}. This proves the asserted uniform sharpness of the outer covariance
power, including singleton groups.
\end{proofbody}
\fi

\bibliographystyle{apalike}
\bibliography{references}

@article{agostini2020,
  author = {Agostini, D. and Am{\'e}ndola, C. and Ranestad, K.},
  title = {Moment Identifiability of Homoscedastic {Gaussian} Mixtures},
  journal = {Foundations of Computational Mathematics},
  year = {2021}, volume = {21}, pages = {695--724},
  doi = {10.1007/s10208-020-09469-6}
}

@article{amendola2016,
  author = {Am{\'e}ndola, C. and Faug{\`e}re, J.-C. and Sturmfels, B.},
  title = {Moment Varieties of {Gaussian} Mixtures},
  journal = {Journal of Algebraic Statistics},
  year = {2016}, volume = {7}, number = {1}, pages = {14--28},
  doi = {10.18409/jas.v7i1.42}
}

@article{amendola2017,
  author = {Am{\'e}ndola, C. and Ranestad, K. and Sturmfels, B.},
  title = {Algebraic Identifiability of {Gaussian} Mixtures},
  journal = {International Mathematics Research Notices},
  year = {2018}, volume = {2018}, number = {21}, pages = {6556--6580},
  doi = {10.1093/imrn/rnx090}
}

@misc{bariletto2026,
  author = {Bariletto, N. and Le, D. and Rinaldo, A. and Ho, N.},
  title = {Convergence Rates for Latent Mixing Measures in Infinite Homoscedastic Location-Scale Mixture Models},
  year = {2026},
  howpublished = {\emph{\href{https://arxiv.org/abs/2605.06845}{arXiv preprint arXiv:2605.06845}}}
}

@article{basu2024,
  author = {Basu, S. and Mohammad-Nezhad, A.},
  title = {Improved Effective {{\L}ojasiewicz} Inequality and Applications},
  journal = {Forum of Mathematics, Sigma},
  year = {2024}, volume = {12}, pages = {e115},
  doi = {10.1017/fms.2024.66}
}

@book{basu2006,
  author = {Basu, S. and Pollack, R. and Roy, M.-F.},
  title = {Algorithms in Real Algebraic Geometry},
  edition = {Second}, publisher = {Springer}, address = {Berlin}, year = {2006},
  doi = {10.1007/3-540-33099-2}
}

@article{belkin2015,
  author = {Belkin, M. and Sinha, K.},
  title = {Polynomial Learning of Distribution Families},
  journal = {SIAM Journal on Computing},
  year = {2015}, volume = {44}, number = {4}, pages = {889--911},
  doi = {10.1137/13090818X}
}

@article{chenchen2003,
  author = {Chen, H. and Chen, J.},
  title = {Tests for Homogeneity in Normal Mixtures in the Presence of a Structural Parameter},
  journal = {Statistica Sinica}, year = {2003}, volume = {13}, pages = {351--365},
  url = {https://www3.stat.sinica.edu.tw/statistica/j13n2/j13n25/j13n25.html}
}

@article{chen1995,
  author = {Chen, J.},
  title = {Optimal Rate of Convergence for Finite Mixture Models},
  journal = {The Annals of Statistics},
  year = {1995}, volume = {23}, number = {1}, pages = {221--233},
  doi = {10.1214/aos/1176324464}
}

@article{dacunha1997,
  author = {Dacunha-Castelle, D. and Gassiat, E.},
  title = {Testing in Locally Conic Models, and Application to Mixture Models},
  journal = {ESAIM: Probability and Statistics},
  year = {1997}, volume = {1}, pages = {285--317},
  doi = {10.1051/ps:1997111}
}

@article{deboor2005,
  author = {de Boor, C.},
  title = {Divided Differences},
  journal = {Surveys in Approximation Theory},
  year = {2005}, volume = {1}, pages = {46--69},
  url = {https://pages.cs.wisc.edu/~deboor/sat/papers/2/2.pdf}
}

@article{doss2023,
  author = {Doss, N. and Wu, Y. and Yang, P. and Zhou, H. H.},
  title = {Optimal Estimation of High-Dimensional {Gaussian} Location Mixtures},
  journal = {The Annals of Statistics},
  year = {2023}, volume = {51}, number = {1}, pages = {62--95},
  doi = {10.1214/22-AOS2207}
}

@book{gautschi2004,
  author = {Gautschi, W.},
  title = {Orthogonal Polynomials: Computation and Approximation},
  publisher = {Oxford University Press}, address = {Oxford}, year = {2004},
  doi = {10.1093/oso/9780198506720.001.0001}
}

@article{genovese2000,
  author = {Genovese, C. R. and Wasserman, L.},
  title = {Rates of Convergence for the {Gaussian} Mixture Sieve},
  journal = {The Annals of Statistics},
  year = {2000}, volume = {28}, number = {4}, pages = {1105--1127},
  doi = {10.1214/aos/1015956709}
}

@article{ghosal2001,
  author = {Ghosal, S. and van der Vaart, A. W.},
  title = {Entropies and Rates of Convergence for Maximum Likelihood and {Bayes} Estimation for Mixtures of Normal Densities},
  journal = {The Annals of Statistics},
  year = {2001}, volume = {29}, number = {5}, pages = {1233--1263},
  doi = {10.1214/aos/1013203453}
}

@inproceedings{hardt2015,
  author = {Hardt, M. and Price, E.},
  title = {Tight Bounds for Learning a Mixture of Two {Gaussians}},
  booktitle = {Proceedings of the Forty-Seventh Annual ACM Symposium on Theory of Computing},
  year = {2015}, pages = {753--760}, publisher = {ACM},
  url = {https://arxiv.org/abs/1404.4997}
}

@article{heinrich2018,
  author = {Heinrich, P. and Kahn, J.},
  title = {Strong Identifiability and Optimal Minimax Rates for Finite Mixture Estimation},
  journal = {The Annals of Statistics},
  year = {2018}, volume = {46}, number = {6A}, pages = {2844--2870},
  doi = {10.1214/17-AOS1641}
}

@article{ho2016,
  author = {Ho, N. and Nguyen, X.},
  title = {Convergence Rates of Parameter Estimation for Some Weakly Identifiable Finite Mixtures},
  journal = {The Annals of Statistics},
  year = {2016}, volume = {44}, number = {6}, pages = {2726--2755},
  doi = {10.1214/16-AOS1444}
}

@article{ho2016strong,
  author = {Ho, N. and Nguyen, X.},
  title = {On Strong Identifiability and Convergence Rates of Parameter Estimation in Finite Mixtures},
  journal = {Electronic Journal of Statistics},
  year = {2016}, volume = {10}, number = {1}, pages = {271--307},
  doi = {10.1214/16-EJS1105}
}

@article{ho2019,
  author = {Ho, N. and Nguyen, X.},
  title = {Singularity Structures and Impacts on Parameter Estimation in Finite Mixtures of Distributions},
  journal = {SIAM Journal on Mathematics of Data Science},
  year = {2019}, volume = {1}, number = {4}, pages = {730--758},
  doi = {10.1137/18M122947X}
}

@techreport{hummel1984,
  author = {Hummel, R. A. and Gidas, B. C.},
  title = {Zero Crossings and the Heat Equation},
  institution = {Courant Institute of Mathematical Sciences, New York University},
  year = {1984}, number = {111}
}

@inproceedings{kalai2010,
  author = {Kalai, A. T. and Moitra, A. and Valiant, G.},
  title = {Efficiently Learning Mixtures of Two {Gaussians}},
  booktitle = {Proceedings of the Forty-Second ACM Symposium on Theory of Computing},
  year = {2010}, pages = {553--562}, publisher = {ACM},
  doi = {10.1145/1806689.1806765},
  url = {https://people.csail.mit.edu/moitra/docs/2g-full.pdf},
  note = {Full version: Proposition 7 corresponds to Proposition 1 in the proceedings}
}

@book{karlin1968,
  author = {Karlin, S.},
  title = {Total Positivity},
  volume = {I},
  publisher = {Stanford University Press}, address = {Stanford}, year = {1968}
}

@book{krantzparks2013,
  author = {Krantz, S. G. and Parks, H. R.},
  title = {The Implicit Function Theorem: History, Theory, and Applications},
  series = {Modern Birkh{\"a}user Classics},
  publisher = {Birkh{\"a}user}, address = {New York}, year = {2013},
  doi = {10.1007/978-1-4614-5981-1}
}

@misc{le2026partial,
  author = {Le, D. and Nguyen, H. and Pham, T. and Rinaldo, A. and Ho, N.},
  title = {Characterizing Heterogeneous Rates in Finite Mixture Estimation via Partial Optimal Transport},
  year = {2026},
  howpublished = {\emph{\href{https://arxiv.org/abs/2609.16622}{arXiv preprint arXiv:2609.16622}}}
}

@article{lindberg2025,
  author = {Lindberg, J. and Am{\'e}ndola, C. and Rodriguez, J. I.},
  title = {Estimating {Gaussian} Mixtures Using Sparse Polynomial Moment Systems},
  journal = {SIAM Journal on Mathematics of Data Science},
  year = {2025}, volume = {7}, number = {1}, pages = {224--252},
  doi = {10.1137/23M1610082}
}

@book{lindsay1995,
  author = {Lindsay, B. G.},
  title = {Mixture Models: Theory, Geometry and Applications},
  series = {NSF-CBMS Regional Conference Series in Probability and Statistics},
  volume = {5},
  publisher = {Institute of Mathematical Statistics and American Statistical Association},
  year = {1995}
}

@book{mclachlan2000,
  author = {McLachlan, G. J. and Peel, D.},
  title = {Finite Mixture Models},
  publisher = {Wiley}, address = {New York}, year = {2000},
  doi = {10.1002/0471721182}
}

@inproceedings{moitra2010,
  author = {Moitra, A. and Valiant, G.},
  title = {Settling the Polynomial Learnability of Mixtures of {Gaussians}},
  booktitle = {Proceedings of the 51st Annual IEEE Symposium on Foundations of Computer Science},
  year = {2010}, pages = {93--102}, publisher = {IEEE},
  url = {https://arxiv.org/abs/1004.4223}
}

@misc{nguyen2026geometry,
  author = {Nguyen, H. and Le, D. and Rinaldo, A. and Ho, N.},
  title = {On the Geometry of Separation in Finite {Gaussian} Mixtures},
  year = {2026},
  howpublished = {\emph{\href{https://arxiv.org/abs/2606.16179}{arXiv preprint arXiv:2606.16179}}}
}

@article{nguyen2013,
  author = {Nguyen, X.},
  title = {Convergence of Latent Mixing Measures in Finite and Infinite Mixture Models},
  journal = {The Annals of Statistics},
  year = {2013}, volume = {41}, number = {1}, pages = {370--400},
  doi = {10.1214/12-AOS1065}
}

@article{pearson1894,
  author = {Pearson, K.},
  title = {Contributions to the Mathematical Theory of Evolution},
  journal = {Philosophical Transactions of the Royal Society of London. A},
  year = {1894}, volume = {185}, pages = {71--110},
  doi = {10.1098/rsta.1894.0003}
}

@article{teicher1963,
  author = {Teicher, H.},
  title = {Identifiability of Finite Mixtures},
  journal = {The Annals of Mathematical Statistics},
  year = {1963}, volume = {34}, number = {4}, pages = {1265--1269},
  doi = {10.1214/aoms/1177703862}
}

@book{tsybakov2009,
  author = {Tsybakov, A. B.},
  title = {Introduction to Nonparametric Estimation},
  publisher = {Springer}, address = {New York}, year = {2009},
  doi = {10.1007/b13794}
}

@book{vdvaart1998,
  author = {van der Vaart, A. W.},
  title = {Asymptotic Statistics},
  publisher = {Cambridge University Press}, address = {Cambridge}, year = {1998},
  doi = {10.1017/CBO9780511802256}
}

@book{villani2009,
  author = {Villani, C.},
  title = {Optimal Transport: Old and New},
  series = {Grundlehren der mathematischen Wissenschaften}, volume = {338},
  publisher = {Springer}, address = {Berlin}, year = {2009},
  doi = {10.1007/978-3-540-71050-9}
}

@article{wongshen1995,
  author = {Wong, W. H. and Shen, X.},
  title = {Probability Inequalities for Likelihood Ratios and Convergence Rates of Sieve {MLEs}},
  journal = {The Annals of Statistics},
  year = {1995}, volume = {23}, number = {2}, pages = {339--362},
  doi = {10.1214/aos/1176324524}
}

@article{wu2020,
  author = {Wu, Y. and Yang, P.},
  title = {Optimal Estimation of {Gaussian} Mixtures via Denoised Method of Moments},
  journal = {The Annals of Statistics},
  year = {2020}, volume = {48}, number = {4}, pages = {1981--2007},
  url = {https://arxiv.org/abs/1807.07237}
}

@article{yakowitz1968,
  author = {Yakowitz, S. J. and Spragins, J. D.},
  title = {On the Identifiability of Finite Mixtures},
  journal = {The Annals of Mathematical Statistics},
  year = {1968}, volume = {39}, number = {1}, pages = {209--214},
  doi = {10.1214/aoms/1177698520}
}

@misc{zhangzhang2026,
  author = {Zhang, Yuyang and Zhang, Qihuang},
  title = {Solving the {Ho--Nguyen} Conjecture for {Gaussian} Mixtures: Applications to Mixtures of Experts},
  year = {2026},
  howpublished = {\emph{\href{https://arxiv.org/abs/2610.27265v1}{arXiv preprint arXiv:2610.27265v1}}},
  note = {Submitted October 19, 2026}
}

@book{folland1999,
  author = {Folland, Gerald B.},
  title = {Real Analysis: Modern Techniques and Their Applications},
  edition = {Second},
  publisher = {Wiley},
  year = {1999},
  isbn = {9780471317166}
}

@unpublished{gandhi2016,
  author = {Gandhi, Kavish and Borns-Weil, Yonah},
  title = {Moment-Based Learning of Mixture Distributions},
  year = {2016},
  note = {SPUR final paper, Massachusetts Institute of Technology, August 4},
  url = {https://math.mit.edu/documents/spur/2016Gandhi-Borns-Weil.pdf}
}

@misc{giard2025,
  author = {Giard, Romane and {de Castro}, Yohann and Marteau, Cl{\'e}ment},
  title = {{Gaussian} Mixture Model with Unknown Diagonal Covariances via Continuous Sparse Regularization},
  year = {2025},
  howpublished = {\emph{\href{https://arxiv.org/abs/2509.12889}{arXiv preprint arXiv:2509.12889}}},
  url = {https://arxiv.org/abs/2509.12889}
}

@article{blomenhofer2025,
  author = {Taveira Blomenhofer, Alexander},
  title = {{Gaussian} Mixture Identifiability from Degree-6 Moments},
  journal = {Algebraic Statistics},
  volume = {16},
  number = {1},
  pages = {1--28},
  year = {2025},
  doi = {10.2140/astat.2025.16.1}
}

@misc{hundrieser2026npmle,
  author = {Hundrieser, Shayan and Manole, Tudor},
  title = {Minimax Optimality of the {NPMLE} for {Gaussian} Mixtures in {Hellinger} Distance},
  year = {2026},
  howpublished = {\emph{\href{https://arxiv.org/abs/2610.30109}{arXiv preprint arXiv:2610.30109}}}
}

@misc{nguyen2026locallatent,
  author = {Nguyen, TrungTin and Le, Dung and Bariletto, Nicola and Ho, Nhat},
  title = {Local Latent Recovery in Infinite {Gaussian} Mixtures: Sharp Near-Polynomial Rates},
  year = {2026},
  howpublished = {\emph{\href{https://arxiv.org/abs/2612.13478}{arXiv preprint arXiv:2612.13478}}}
}

@misc{le2026barriers,
  author = {Le, Dung and Bariletto, Nicola and Rinaldo, Alessandro and Ho, Nhat},
  title = {Partial Differential Equation Barriers to Identifiability in Infinite Mixture Models},
  year = {2026},
  howpublished = {\emph{\href{https://arxiv.org/abs/2608.08597}{arXiv preprint arXiv:2608.08597}}}
}

@misc{gassiat2026order,
  author = {Gassiat, Elisabeth and Naulet, Zacharie},
  title = {Minimax Estimation of the Order of Separated {Gaussian} Location Mixtures},
  year = {2026},
  howpublished = {\emph{\href{https://arxiv.org/abs/2612.04129}{arXiv preprint arXiv:2612.04129}}}
}

@misc{liu2026selection,
  author = {Liu, Xinyu and Zhang, Hai},
  title = {Model Selection and Parameter Estimation for Multidimensional {Gaussian} Mixture Models with a Common Covariance Matrix},
  year = {2026},
  howpublished = {\emph{\href{https://arxiv.org/abs/2603.19657}{arXiv preprint arXiv:2603.19657}}}
}

@misc{nguyen2026routing,
  author = {Nguyen, H. and Le, D. and Rinaldo, A. and Ho, N.},
  title = {When Does Sparse Routing Help? {The} Geometry of Expert Separation in Mixture of Experts},
  year = {2026},
  howpublished = {\emph{\href{https://arxiv.org/abs/2611.01602}{arXiv preprint arXiv:2611.01602}}}
}

@misc{hundrieser2025local,
  author = {Hundrieser, Shayan and Manole, Tudor and Litskevich, Danila and Munk, Axel},
  title = {Local {Poisson} Deconvolution for Discrete Signals},
  year = {2025},
  howpublished = {\emph{\href{https://arxiv.org/abs/2508.00824}{arXiv preprint arXiv:2508.00824}}}
}

\end{document}